\documentclass[10pt]{amsart}
\usepackage{amssymb,amsmath,amsfonts,amsthm,graphics,mathrsfs,amscd,hyperref}
\usepackage[makeroom]{cancel}
\usepackage[hmargin=1in,vmargin=1in]{geometry}
\usepackage[all,cmtip]{xy}
\usepackage{cmap}
\usepackage[T1]{fontenc}
\usepackage[utf8]{inputenc}

\theoremstyle{plain}

\newtheorem{definition}[equation]{Definition}
\newtheorem{corollary}[equation]{Corollary}

\newtheorem{proposition}[equation]{Proposition}
\newtheorem{theorem}[equation]{Theorem}

\newtheorem{example}{Example}

\newtheorem{remark}[equation]{Remark}

\numberwithin{equation}{subsection}

\title[Deformations of foliated invertible sheaves and foliated vector bundles]{On deformations of foliated complex analytic structures V: Deformations of foliated invertible sheaves and foliated vector bundles}
\author{Chunghoon Kim}

\begin{document}

\maketitle
\begin{abstract}
We define a notion of foliated modules on foliated nonsingular varieties. We study deformations of foliated invertible sheaves and foliated vector bundles on foliated nonsingular varieties defined by locally free subsheaves of tangent sheaves, which extend flat deformation theory of invertible sheaves and vector bundles on nonsingular varieties. We identify first-order deformations and obstructions. 
\end{abstract}

\tableofcontents

\section{Foliated modules associated to foliated nonsingular varieties}\label{i5}

\begin{definition}[compare \cite{Pol97} on Poisson modules]
Let $\left(X, T_{\mathcal{F}_0}\right)$ be a foliated nonsingular variety over $k=\mathbb{C}$ where $T_{\mathcal{F}_0}$ is a coherent subsheaf of $T_X$ such that $\left[ T_{\mathcal{F}_0}, T_{\mathcal{F}_0} \right]\subset T_{\mathcal{F}_0}$ under the Lie bracket, and $\frac{T_X}{T_{\mathcal{F}_0}}$ is a torsion-free $\mathcal{O}_X$-module.  A foliated connection on a $\mathcal{O}_X$-module $G$ is a $k$-linear bracket
\begin{align*}
\left\{-,- \right\}_G:T_{\mathcal{F}_0} \times G \to G
\end{align*}
such that 
\begin{align*}
\left\{fT, a \right\}_G&= f\left\{T,a\right\}_G \\
\left\{T, fa\right\}_G&=\left[T,f \right]a+f \left\{T, a \right\}_G\\
\end{align*}
where $T\in T_{\mathcal{F}_0}, f\in \mathcal{O}_X,a\in G$. Equivalently, a foliated connection is given by a homomorphism $\nabla_G^0 :G\to \mathscr{H}om_{\mathcal{O}_X}\left(T_{\mathcal{F}_0}, G \right)$ which satisfies the identity
\begin{align*}
\nabla_G^0(fa)(T)=\left[T, f\right]a + f\nabla_G^0(a)(T)
\end{align*}
 and the bracket is defined by the formula $\nabla_G^0(a)(T)=\{T,a\}_G$. A foliated connection $\nabla_G:=\nabla_G^0$ is called flat if it satisfies the Jacobi identity
\begin{align*}
\left\{T_1,\left\{T_2,a\right\}_G\right\}_G = \left\{\left[T_1,T_2\right], a\right\}_G+\left\{T_2, \left\{T_1,a\right\}_G\right\}_G,\,\,\,\,\,\,\,\,\,T_1,T_2\in T_{\mathcal{F}_0} ,\,\,\, a\in G.
\end{align*}
An $\mathcal{O}_X$-module $G$ equipped with a flat foliated connection $\nabla_G$ is called a foliated $\mathcal{O}_X$-module. We will denote the foliated $\mathcal{O}_X$-module by $\left(G, \nabla_G \right)$ or $\left( G, \left\{ -,- \right\}_G \right)$.
\end{definition}

\begin{definition}
Let $\left(G_1,\nabla_{G_1}\right)$ with the bracket $\left\{-,- \right\}_{G_1}$ and $\left(G_2, \nabla_{G_2}\right)$ with the bracket $\left\{-,- \right\}_{G_2}$ be foliated $\mathcal{O}_X$-modules and $r:G_1\to G_2$ be a $\mathcal{O}_X$-module homomorphism on a foliated nonsingular variety $\left( X , T_{\mathcal{F}_0} \right)$. Then $r$ is called a foliated $\mathcal{O}_X$-module homomorphism if the following holds
\begin{align*}
r \left( \left\{T, a \right\}_{G_1} \right)= \left\{T, r(a) \right\}_{G_2}\,\,\,\,\,\,\,\,\,\,\textnormal{for}\,\,\,T \in T_{\mathcal{F}_0},\,\,\, a \in G_1
 \end{align*}
\end{definition}

Let $\left(X, T_{\mathcal{F}_0}\right)$ be a foliated nonsingular variety and let $\left(G, \nabla_G\right)$ be a foliated $\mathcal{O}_X$-module associated to $\left(X, T_{\mathcal{F}_0}\right)$ with the bracket $\left\{-,- \right\}_G$. We shall define a complex of sheaves $G^\bullet$ associated to $\left(G,\{-,-\}_G \right)$ on $\left(X, T_{\mathcal{F}_0} \right)$ in the following way:
\begin{align*}
G^\bullet: G\xrightarrow{ \nabla_G=\nabla_G^0} \mathscr{H}om_{\mathcal{O}_X}\left(T_{\mathcal{F}_0}, G \right) \xrightarrow{\nabla_G^1} \mathscr{H}om_{\mathcal{O}_X}\left( \bigwedge^2 T_{\mathcal{F}_0}, G  \right) \xrightarrow{\nabla_G^2} \mathscr{H}om_{\mathcal{O}_X}\left( \bigwedge^3 T_{\mathcal{F}_0}, G \right) \xrightarrow{\nabla_G^3} \cdots
\end{align*}
where if $a\in G$, then we define as above
\begin{align*}
\nabla_G^0(a)(T)=\left\{T,a \right\}_G \,\,\,\,\,\,\,\,\,\textnormal{for}\,\,\,a\in \mathcal{O}_X,\,\,\, T\in T_{\mathcal{F}_0}
\end{align*}

For $r \geq 1$, we define $\nabla_G^r:\mathscr{H}om_{\mathcal{O}_X}\left(  \bigwedge^r T_{\mathcal{F}_0}, G \right) \to \mathscr{H}om_{\mathcal{O}_X}\left( \bigwedge^{r+1} T_{\mathcal{F}_0}, G \right) $ in the following way: for $\phi\in \mathscr{H}om_{\mathcal{O}_X}\left( \bigwedge^r T_{\mathcal{F}_0}, G \right)$  and  $T_1,...,T_{r+1} \in T_{\mathcal{F}_0}$ we define
\begin{align*}
\nabla_G^r\left(\phi\right)\left(T_1,...,T_{r+1}\right)= \sum_{i=1}^{r+1} (-1)^{i+1} \left\{T_i, \phi\left(T_1,..., \hat{T}_i,...,T_{r+1}\right) \right\}_G+ \sum_{i<j} (-1)^{i+j} \phi\left( \left[T_i,T_j \right], T_1,...,\hat{T}_i,...,\hat{T}_j,...,T_{r+1} \right)
\end{align*}
In particular, for $\phi\in \mathscr{H}om_{\mathcal{O}_X}\left( T_{\mathcal{F}_0} , G     \right)$, we have
\begin{align*}
\nabla_G^1\left(\phi \right)\left(T_1,T_2 \right)= \left\{T_1, \phi\left(T_2\right) \right\}_G- \left\{T_2, \phi\left(T_1\right) \right\}_G- \phi\left( \left[T_1,T_2 \right] \right)
\end{align*}
Then for $g\in G$, we have
\begin{align*}
\nabla_G^1\left(\nabla_G^0\left(g\right)\right)\left(T_1,T_2\right)&= \left\{T_1, \nabla_G^0\left(g\right)\left(T_2\right) \right\}_G- \left\{T_2, \nabla_G^0\left(g\right)\left(T_1 \right)\right\}_G- \nabla_G^0\left(g\right)\left( \left[T_1,T_2 \right] \right) \\
                                                        &=\left\{T_1,\left\{T_2, g \right\}_G\right\}_G - \left\{T_2, \left\{T_1,g \right\}_G \right\}_G -  \left\{ \left[T_1,T_2 \right], g \right\}_G
\end{align*}
Then the Jacobi identity implies that $\nabla_G^1 \circ \nabla_G^0=0$. More generally, for $\phi\in \mathscr{H}om_{\mathcal{O}_X}\left( \bigwedge^{r-1} T_{\mathcal{F}_0}, G \right) , r \geq 2$, we have $\nabla_G^r\circ \nabla_G^{r-1}\left(\phi \right)=0$ (for the proof, see Appendix \ref{i4}). Hence $G^\bullet$ defines a complex of sheaves.

\begin{example}\label{i6}
Let $\left( X, T_{\mathcal{F}_0} \right)$ be a foliated nonsingular variety. Then $\mathcal{O}_X$ is a foliated $\mathcal{O}_X$-module in the following way $:$
\begin{align*}
\left\{-.-  \right\}_0:T_{\mathcal{F}_0} \times \mathcal{O}_X&\to \mathcal{O}_X\\
                                           \left(T, f \right)&\mapsto \left[T,f \right]
\end{align*}
We denote the foliated connection on $\mathcal{O}_X$ by $\nabla_0^0:\mathcal{O}_X \to \mathscr{H}om_{\mathcal{O}_X}\left( T_{\mathcal{F}_0}, \mathcal{O}_X \right)$. Then we have the complex of sheaves
\begin{align}\label{ab1}
\mathcal{O}_X^\bullet: \mathcal{O}_X \xrightarrow{\nabla_0^0} \mathscr{H}om_{\mathcal{O}_X}\left( T_{\mathcal{F}_0}, \mathcal{O}_X \right) \xrightarrow{\nabla_0^1} \mathscr{H}om_{\mathcal{O}_X}\left( \bigwedge^2 T_{\mathcal{F}_0}, \mathcal{O}_X \right)  \xrightarrow{\nabla_0^2} \mathscr{H}om_{\mathcal{O}_X}\left( \bigwedge^3 T_{\mathcal{F}_0}, \mathcal{O}_X \right) \xrightarrow{\nabla_0^3} \cdots
\end{align}
We will denote the $i$-th cohomology group of $\mathcal{O}_X^\bullet$ by $\mathbb{H}^i\left(X, \mathcal{O}_X^\bullet \right)$.
\end{example}

\begin{example} \label{i13}
Let $\left(G_1, \left\{ - , - \right\}_{G_1} \right)$ and $\left( G_2 , \left\{ - , - \right\}_{G_2} \right)$ be foliated $\mathcal{O}_X$-modules on a foliated nonsingular variety $\left(X, T_{\mathcal{F}_0}\right)$. Then $G_1\otimes_{\mathcal{O}_X} G_2$ is a foliated $\mathcal{O}_X$-module in the following way $:$ for $T\in T_X, a_1\in G_1, a_2\in G_2$, we define
\begin{align*}
\left\{T, a_1\otimes a_2 \right\}_{G_1\otimes G_2}= \left\{T, a_1\right\}_{G_1}\otimes a_2 + a_1\otimes \left\{T, a_2 \right\}_{G_2}
\end{align*}

\end{example}

\begin{example} \label{i7}
Let $\left(G_1 , \left\{-, - \right\}_{G_1} \right)$ and $\left( G_2 , \left\{ -,-  \right\}_{G_2}\right)$ be  foliated $\mathcal{O}_X$-modules on a foliated nonsingular variety $\left(X, T_{\mathcal{F}_0} \right)$. Then $\mathscr{H}om_{\mathcal{O}_X}\left( G_1, G_2 \right)$ is a foliated $\mathcal{O}_X$-module in the following way $:$ for $T\in T_{\mathcal{F}_0}, \phi\in \mathscr{H}om_{\mathcal{O}_X}\left( G_1, G_2 \right),a\in G_1$, we define the foliated bracket by
\begin{align*}
\left\{T, \phi\right\}_{\mathscr{H}om}(a)= \left\{T, \phi(a)\right\}_{G_2}-\phi\left( \left\{T,a \right\}_{G_1}\right)
\end{align*}

\end{example}

\begin{example}[Dual foliated modules]  \label{i9}
Let $\left(G, \left\{-.- \right\}_G \right) $ be a foliated $\mathcal{O}_X$-module on a foliated nonsingular variety $\left(X, T_{\mathcal{F}_0}\right)$. Then in particular, by \textnormal{Example \ref{i6}} and \textnormal{Example \ref{i7}}, $G^*:=\mathscr{H}om_{\mathcal{O}_X}\left(G, \mathcal{O}_X \right)$ is a foliated $\mathcal{O}_X$-module in the following way: for $T\in T_{\mathcal{F}_0}, \phi\in G^*, a\in G$, we define
\begin{align*}
\left\{T,\phi \right\}_{G^*}(a)=\left[T, \phi(a)\right] - \phi\left( \left\{T, a\right\}_G\right)
\end{align*}
\end{example}

\begin{example} \label{i8}
Let $\left(X, T_{\mathcal{F}_0} \right)$ be a foliated nonsingular variety. Then $\frac{T_X}{ T_{\mathcal{F}_0}}$ is a foliated $\mathcal{O}_X$ in the following way:
\begin{align*}
\left\{-,- \right\}_{\frac{T_X}{T_{\mathcal{F}_0}} } :T_{\mathcal{F}_0}\times \frac{T_X}{T_{\mathcal{F}_0}} \to  \frac{T_X}{T_{\mathcal{F}_0} }
\end{align*}
defined by
\begin{align*}
\left\{T, \overline{V} \right\}_{\frac{T_X}{T_{\mathcal{F}_0} } } = \overline{ \mathcal{L}_T(V)} = \overline{\left[ T, V \right]}
\end{align*}
for $T\in T_{\mathcal{F}_0}$ and $\overline{V}$ is the image in $T_X/T_{\mathcal{F}_0}$ of $V\in T_X$. Then we have the associated complex of sheaves
\begin{align*}
\frac{T_X}{T_{\mathcal{F}_0}} \xrightarrow{\tilde{D}_0} \mathscr{H}om_{\mathcal{O}_X}\left( T_{\mathcal{F}_0}, \frac{T_X}{ T_{\mathcal{F}_0} } \right) \xrightarrow{D_1} \mathscr{H}om_{\mathcal{O}_X}\left(  \bigwedge^2 T_{\mathcal{F}_0}, \frac{T_X}{T_{\mathcal{F}_0}} \right) \xrightarrow{D_2} \mathscr{H}om_{\mathcal{O}_X}\left(  \bigwedge^3 T_{\mathcal{F}_0}, \frac{ T_X}{T_{\mathcal{F}_0}} \right) \xrightarrow{D_3} \cdots
\end{align*}
Then by taking $D_0$ by the composition $T_X\to \frac{T_X}{T_{\mathcal{F}_0}}$ with $- \tilde{D}_0$, we have 
\begin{align*}
T_X \xrightarrow{D_0} \mathscr{H}om_{\mathcal{O}_X}\left( T_{\mathcal{F}_0}, \frac{T_X }{ T_{\mathcal{F}_0}} \right) \xrightarrow{D_1} \mathscr{H}om_{\mathcal{O}_X}\left(  \bigwedge^2 T_{\mathcal{F}_0}, \frac{T_X}{T_{\mathcal{F}_0}} \right) \xrightarrow{D_2} \mathscr{H}om_{\mathcal{O}_X}\left(  \bigwedge^3 T_{\mathcal{F}_0},  \frac{T_X}{T_{\mathcal{F}_0}} \right) \xrightarrow{D_3} \cdots
\end{align*}
which is the leaf complex $($see \textnormal{Part I}$)$.
\end{example}

\begin{example}
Let $\left(X, T_{\mathcal{F}_0} \right)$ be a foliated nonsingular variety. Let $\mathcal{N}_{\mathcal{F}_0}^* \subset \Omega_X^1$ be the dual of $\frac{T_X}{T_{\mathcal{F}_0}}$ and assume that $\mathcal{N}_{\mathcal{F}_0}^*$ is locally free. Then $\mathcal{N}_{\mathcal{F}_0}^*$ is a foliated $\mathcal{O}_X$-module defined by
\begin{align*}
\left\{T, \omega \right\}_{\mathcal{N}_{\mathcal{F}_0}^*}= \mathcal{L}_T (\omega)= \partial i_T(\omega)+ i_T\left(\partial \omega\right)= i_T\left(\partial \omega \right)\,\,\,\,\,\,\,\,\,\, \textnormal{for}\,\,\, T \in T_{\mathcal{F}_0},\,\,\,\omega\in \mathcal{N}_{\mathcal{F}_0}^*
\end{align*}
This is well-defined. In fact, let $\mathcal{N}_{\mathcal{F}_0}^*$ be generated by $\omega_1,...,\omega_q$ on an open set $U$ of $X$. Then $\partial \omega_\alpha =\sum_{\alpha=1}^q a_\alpha^\beta \wedge \omega_\beta$ locally on $U-S=U-\textnormal{Sing}\left( \mathcal{F}_0 \right)$ for some $a_\alpha^\beta\in \Gamma\left(U_x, \Omega_X^1 \right)$ where $x\in U_x \subset U-S$. Then $i_T\left(\partial \omega_\alpha \right)= \sum_{\beta=1}^q i_T\left(a_\alpha^\beta\right) \omega_\beta\in \Gamma\left(U-S, \mathcal{N}_{\mathcal{F}_0}^* \right)$. Since $\mathcal{N}_{\mathcal{F}_0}^*$ is reflexive, $i_T\left(\partial \omega\right)\in \Gamma\left(U, \mathcal{N}_{\mathcal{F}_0}^*\right)$. We have
\begin{align*}
\left\{f T, \omega \right\}_{\mathcal{N}_{\mathcal{F}_0}^*}&= i_{fT}\left(\partial \omega \right)= fi_T \left(\partial \omega \right)=f \left\{T, \omega \right\}_{\mathcal{N}_{\mathcal{F}_0}^*}\,\,\,\,\,\,\,\textnormal{for}\,\,\, f\in \mathcal{O}_X\\
\left\{   T, f\omega              \right\}_{\mathcal{N}_{\mathcal{F}_0}^*}&= i_T\left(\partial \left(f\omega \right) \right)= i_T \left(df\wedge\omega+ f\partial w\right)= \left[T, f\right]\omega+ f\left\{T, \omega\right\}_{\mathcal{N}_{\mathcal{F}_0}^*}\\
\left\{T_1,\left\{T_2,\omega\right\}_{\mathcal{N}_{\mathcal{F}_0}^*} \right\}_{\mathcal{N}_{\mathcal{F}_0}^*}&= \mathcal{L}_{T_1} \mathcal{L}_{T_2}\left(\omega\right)=  \mathcal{L}_{T_2}\mathcal{L}_{T_11}\left(\omega \right) + \mathcal{L}_{\left[T_1,T_2\right]} (\omega) = \left\{T_2, \left\{T_1,\omega \right\}_{\mathcal{N}_{\mathcal{F}_0}^*} \right\}_{\mathcal{N}_{\mathcal{F}_0}^*} +  \left\{ \left[T_1,T_2 \right] , \omega \right\}_{\mathcal{N}_{\mathcal{F}_0}^*}
\end{align*}
We remark that the foliated bracket $\left\{ -, - \right\}_{\mathcal{N}_{\mathcal{F}_0}^*}$ on $\mathcal{N}_{\mathcal{F}_0}^*$ coincides with the foliated bracket induced on the dual $\mathscr{H}om_{\mathcal{O}_X}\left(\frac{T_X}{T_{\mathcal{F}_0}}, \mathcal{O}_X \right)$ by the foliated $\mathcal{O}_X$-module $\frac{T_X}{T_{\mathcal{F}_0}}$ in \textnormal{Example \ref{i8}} and the dual foliated $\mathcal{O}_X$-module in \textnormal{Example \ref{i9}}.  In fact, we simply note that $\left[ T, i_{V}\left( \omega \right)\right] - i_{\left[T, V \right]}\left( \omega \right)= i_{V}\left( \mathcal{L}_{T}\left( \omega \right) \right)$ for $T\in T_{\mathcal{F}_0}$ and $V \in T_X$.
Then we have the associated complex of sheaves
\begin{align*}
\mathcal{N}_{\mathcal{F}_0}^* \to \mathscr{H}om_{\mathcal{O}_X }\left( T_{\mathcal{F}_0}, \mathcal{N}_{\mathcal{F}_0}^*   \right) \to  \mathscr{H}om_{\mathcal{O}_X}\left( \bigwedge^2 T_{\mathcal{F}_0}, \mathcal{N}_{\mathcal{F}_0}^* \right) \to \mathscr{H}om_{\mathcal{O}_X}\left(\bigwedge^3 T_{\mathcal{F}_0}, \mathcal{N}_{\mathcal{F}_0}^* \right) \to \cdots
\end{align*}
On other hand, we have the associated foliated dual module $\left(\mathcal{N}_{\mathcal{F}_0}^*\right)^* $ by \textnormal{Example \ref{i9}}
\begin{align*}
\left\{-,- \right\}_{\left(\mathcal{N}_{\mathcal{F}_0}^*\right)^*} T_{\mathcal{F}_0}\times \left(\mathcal{N}_{\mathcal{F}_0}^* \right)^* \to  \left(\mathcal{N}_{\mathcal{F}_0}^* \right)^*
\end{align*}
defined by
\begin{align*}
\left\{T, \phi \right\}_{\left(\mathcal{N}_{\mathcal{F}_0}^*\right)^*} \left(\omega\right) = \left[T, \phi\left(\omega\right) \right] - \phi\left( \mathcal{L}_T\left(\omega\right) \right)
\end{align*}
for $T\in T_{\mathcal{F}_0}, \phi\in \mathscr{H}om_{\mathcal{O}_W}\left( \mathcal{N}_{\mathcal{F}_0}^*, \mathcal{O}_X \right) , \omega\in \mathcal{N}_{\mathcal{F}_0}^*$. Then we have the associated complex of sheaves
{\small{\begin{align}\label{i11}
\mathscr{H}om_{\mathcal{O}_X}\left( \mathcal{N}_{\mathcal{F}_0}^*, \mathcal{O}_X \right) \xrightarrow{E_0'}  \mathscr{H}om_{\mathcal{O}_X}\left(  T_{\mathcal{F}_0}, \left(\mathcal{N}_{\mathcal{F}_0}^*\right)^* \right) \xrightarrow{E_1'} \mathscr{H}om_{\mathcal{O}_X}\left( \bigwedge^2 T_{\mathcal{F}_0}, \left(\mathcal{N}_{\mathcal{F}_0}^*\right)^*   \right) \xrightarrow{E_2'} \mathscr{H}om_{\mathcal{O}_X}\left( \bigwedge^3 T_{\mathcal{F}_0}, \left(\mathcal{N}_{\mathcal{F}_0}^* \right)^* \right) \xrightarrow{E_3'} \cdots
\end{align}}}
which induces
{\small{\begin{align} \label{i10}
\mathscr{H}om_{\mathcal{O}_X}\left( \mathcal{N}_{\mathcal{F}_0}^*, \mathcal{O}_X \right) \to \mathscr{H}om_{\mathcal{O}_X}\left( \mathcal{N}_{\mathcal{F}_0}^*, T_{\mathcal{F}_0}^* \right) \to \mathscr{H}om_{\mathcal{O}_X}\left( \mathcal{N}_{\mathcal{F}_0}^*, \left( \bigwedge^2 T_{\mathcal{F}_0}\right)^* \right)\to \mathscr{H}om_{\mathcal{O}_X}\left( \mathcal{N}_{\mathcal{F}_0}^*, \left( \bigwedge^3 T_{\mathcal{F}_0}  \right)^*   \right) \to \cdots
\end{align}}}
We note that we have a map $T_X \xrightarrow{E_0} \mathscr{H}om_{\mathcal{O}_X}\left( \mathcal{N}_{\mathcal{F}_0}^*,  \frac{\Omega_X^1}{\mathcal{N}_{\mathcal{F}_0}^*} \right)$ defined by $E_0(T)\left(\omega \right)=\overline{\mathcal{L}_T(\omega)}$ and the inclusion  $\frac{\Omega_X^1}{\mathcal{N}_{\mathcal{F}_0}^*}\hookrightarrow T_{\mathcal{F}_0}^*$, so that we have $T_X \xrightarrow{E_0} \mathscr{H}om_{\mathcal{O}_X } \left(\mathcal{N}_{\mathcal{F}_0}^*, \frac{\Omega_X^1}{\mathcal{N}_{\mathcal{F}_0}^* } \right)\to \mathscr{H}om_{\mathcal{O}_X}\left( \mathcal{N}_{\mathcal{F}_0}^*, T_{\mathcal{F}_0}^* \right)$. By combining with $(\ref{i10})$, we obtain
\begin{align*}
T_X \to \mathscr{H}om_{\mathcal{O}_X}\left( \mathcal{N}_{\mathcal{F}_0}^*, \frac{\Omega_X^1 }{ \mathcal{N}_{\mathcal{F}_0}^* } \right) \to \mathscr{H}om_{\mathcal{O}_X}\left(  \mathcal{N}_{\mathcal{F}_0}^*, \left( \bigwedge^2 T_{\mathcal{F}_0} \right)^* \right) \to  \mathscr{H}om_{\mathcal{O}_X}\left( \mathcal{N}_{\mathcal{F}_0}^*, \left( \bigwedge^3 T_{\mathcal{F}_0} \right)^* \right) \to \cdots
\end{align*}
which is the dual leaf complex $($see \textnormal{Part I}$)$. Let us explicitly describe $(\ref{i11})$. For $\phi\in \mathscr{H}om_{\mathcal{O}_X}\left(\bigwedge^r T_{\mathcal{F}_0}, \left(\mathcal{N}_{\mathcal{F}_0}^* \right)^*  \right)$ and $T_1,..., T_{r+1}$ for $r\geq 1$ and $w\in \mathcal{N}_{\mathcal{F}_0}^*$, we have
{\Small{\begin{align*}
&E_r' \left(\phi\right)\left(T_1,..., T_{r+1}\right)\left(w\right)= \sum_{i=1}^{r+1}(-1)^{i-1} \left\{T_i,  \phi\left(T_1,..., \hat{T}_i, ..., T_{r+1}\right)\right\}_{\left(\mathcal{N}_\mathcal{F}^*\right)^*}(w) + \sum_{i<j}  (-1)^{i+j} \phi\left( \left[T_i,T_j \right],..., \hat{T}_i, ...., \hat{T}_j,..., T_{r+1}    \right)(w)\\
&=\sum_{i=1}^{r+1} (-1)^{i-1}\left[ T_i, \phi \left(T_1,..., \hat{T}_i,..., T_{r+1}\right) (w) \right] - \sum_{i=1}^{r+1}(-1)^{i-1} \phi\left(T_1,...,\hat{T}_i, ..., T_{r+1}\right)\left(\mathcal{L}_{T_i}(w) \right)+ \sum_{i<j}  (-1)^{i+j} \phi\left( \left[T_i,T_j\right],..., \hat{T}_i, ...., \hat{T}_j,..., T_{r+1}    \right)(w)\\
&=\sum_{i=1}^{r+1} (-1)^{i-1}\left[ T_i, \phi\left(T_1,..., \hat{T}_i,..., T_{r+1}\right) (w) \right] - \sum_{i=1}^{r+1}(-1)^{i-1} \phi\left(T_1,...,\hat{T}_i, ..., T_{r+1}\right)\left(i_{T_i}\left(dw \right) \right)+ \sum_{i<j}  (-1)^{i+j} \phi\left( \left[T_i,T_j \right],..., \hat{T}_i, ...., \hat{T}_j,..., T_{r+1}    \right)(w)\\
\end{align*}}}
\end{example}

\subsection{Foliated invertible sheaves}

\begin{definition}
Let $\left(X, T_{\mathcal{F}_0} \right)$ be a foliated nonsingular variety with $T_{\mathcal{F}_0}$ locally free. A foliated invertible sheaf $L$ on $(X, T_{\mathcal{F}_0})$ is an invertible foliated $\mathcal{O}_X$-module. In other words, $L$ is equipped with a flat foliated connection $\nabla_L$. In this case, we denote the foliated invertible sheaf by $\left(L, \nabla_L \right)$.
\end{definition}

\begin{remark}\label{i12}
Let $\left(X, T_{\mathcal{F}_0} \right)$ be a foliated nonsingular variety with $T_{\mathcal{F}_0}$ locally free. A flat foliated connection on $\mathcal{O}_X$ is same to giving an element $\phi\in \Gamma(X, \mathscr{H}om_{\mathcal{O}_X}\left( T_{\mathcal{F}_0}, \mathcal{O}_X \right) )$ with $\nabla_0^1(\phi)=0$ from $(\ref{ab1})$. In fact, let $\nabla:\mathcal{O}_X \to \mathscr{H}om_{\mathcal{O}_X}\left( T_{\mathcal{F}_0}, \mathcal{O}_X\right)$ be a flat foliated connection on $\mathcal{O}_X$ with the associated bracket $\left\{-,- \right\}_\nabla$. Let $\nabla(1)=-\phi\in \Gamma\left(X, \mathscr{H}om_{\mathcal{O}_X}\left( T_{\mathcal{F}_0}, \mathcal{O}_X \right) \right)$. Then $\left\{T, s \right\}_\nabla= \left\{T, s\cdot 1\right\}_\nabla= \left[T, s \right]+s \left\{T, 1 \right\}_\nabla= \left[T,s \right]+s\nabla(1)\left(T \right)= \left[T, s \right]-s \phi(T)$ for $T\in T_{\mathcal{F}_0}, s\in \mathcal{O}_X$. Since $\nabla$ is flat, we have $\left[ T_1, \phi\left( T_2\right)\right]- \left[ T_2, \phi\left( T_1 \right)\right]- \phi\left( \left[ T_1, T_2 \right] \right)=0$ for $T_1,T_2\in T_{\mathcal{F}_0}$. In particular, if $\nabla(1)=0$, then the foliated connection on $\mathcal{O}_X$ is the connection defined by \textnormal{Example \ref{i6}}.
\end{remark}

Let $\left(X, T_{\mathcal{F}_0}\right)$ be a foliated nonsingular variety with $T_{\mathcal{F}_0}$ locally free. Let $\left\{f_{ij}\right\}$ be the transition functions defining an invertible sheaf $L$ for an affine open covering $\mathcal{U}= \left\{U_i\right\}$ of $X$. The flat foliated connection $\nabla_L$ on $L$, $\left\{-,- \right\}_L: T_{\mathcal{F}_0}\otimes_k L\to L$ is locally expressed as a flat foliated connection on $U_i$ which is equivalent to giving an element $\phi_i\in \Gamma\left(U_i, \mathscr{H}om_{\mathcal{O}_X}\left( T_{\mathcal{F}_0}, \mathcal{O}_X \right) \right)$ with $\nabla_0^1\left(\phi_i\right)=0$ by \textnormal{Remark} \ref{i12}. Given a non-vanishing section $s\in \Gamma\left(U_{ij}, L\right)$ which is locally defined by $s_i$ on $U_i$ and $s_j$ on $U_j$ with $s_i=f_{ij}s_j$, and for any $T \in T_{\mathcal{F}_0}$, we have $\left\{T, s_i \right\}_L= \left[T, s_i \right]-s_i \phi_i\left(T\right)$ on $U_i$, so that we have $\left[T,s_i\right]-s_i\phi_i \left(T \right)= f_{ij}\left( \left[T, s_j \right] -s_j\phi_j \left(T \right) \right)$. Then 
\begin{align*}
&f_{ij}\left( \left[T, s_j \right]-s_j\phi_j \left(T \right) \right)= \left[T, f_{ij} s_j \right]-f_{ij}s_j\phi_i \left(T \right)= \left[T, f_{ij} \right]s_j+ f_{ij}\left[T, s_j \right]- f_{ij}s_j\phi_i\left(T \right)\\
&\iff -f_{ij} s_j\phi_j \left(T \right)= \left[T, f_{ij}\right] s_j - f_{ij} s_j\phi_i \left(T \right) \iff -f_{ij}\phi_j(T)= \left[T, f_{ij} \right] - f_{ij} \phi_i \left(T \right)\\
& \iff \phi_j \left(T \right)-\phi_i \left(T \right) + \left[T, \log f_{ij} \right]=0 \iff \phi_j-\phi_i+ \nabla_0^0\left(\log f_{ij} \right)  =    0
\end{align*}
This shows that a foliated invertible sheaf $\left(L, \nabla_L \right)$ gives a $1$-cocycle  
\begin{align*}
\left( \left\{\phi_i\right\}, \left\{f_{ij} \right\} \right)\in C^0 \left(\mathcal{U}, \mathscr{H}om_{\mathcal{O}_X}\left( T_{\mathcal{F}_0}, \mathcal{O}_X \right)\right) \bigoplus C^1\left( \mathcal{U}, \mathcal{O}_X^* \right)
\end{align*}
in the following \v Cech resolution
{\Small{\begin{center}
$\begin{CD}
\cdots \\
@A\nabla_0^2 AA \\
C^0\left( \mathcal{U}, \mathscr{H}om_{\mathcal{O}_X}\left(   \bigwedge^2 T_{\mathcal{F}_0}, \mathcal{O}_X \right) \right) @>-\delta >> \cdots \\
@A\nabla_0^1 AA @A\nabla_0^1 AA \\
C^1\left(\mathcal{U},\mathscr{H}om_{\mathcal{O}_X}\left( T_{\mathcal{F}_0}, \mathcal{O}_X \right) \right)@>\delta >> C^1\left(\mathcal{U}, \mathscr{H}om_{\mathcal{O}_X}\left( T_{\mathcal{F}_0}, \mathcal{O}_X \right)\right) @>-\delta >> \cdots \\
@A\nabla_0^0\circ \log AA @A\nabla_0^0\circ \log AA @A \nabla_0^0 \circ \log AA \\
C^0\left(\mathcal{U}, \mathcal{O}_X^* \right) @>-\delta>> C^1\left(\mathcal{U}, \mathcal{O}_X^* \right) @>\delta>> C^2\left(\mathcal{U}, \mathcal{O}_X^*\right) @>-\delta>> \cdots
\end{CD}$
\end{center}}}
of the complex of sheaves $\mathcal{O}_X^{*\bullet}: \mathcal{O}_X^*\xrightarrow{\nabla_0^0\circ \log- } \mathscr{H}om_{\mathcal{O}_X}\left( T_{\mathcal{F}_0}, \mathcal{O}_X \right) \xrightarrow{\nabla_0^1} \mathscr{H}om_{\mathcal{O}_X}\left(\bigwedge^2 T_{\mathcal{F}_0}, \mathcal{O}_X \right) \xrightarrow{\nabla_0^2} \mathscr{H}om_{\mathcal{O}_X}\left(\bigwedge^3 T_{\mathcal{F}_0 } , \mathcal{O}_X \right) \xrightarrow{\nabla_0^3} \cdots$. We will denote the $i$-th cohomology group of $\mathcal{O}_X^{*\bullet}$ by $\mathbb{H}^i \left(X, \mathcal{O}_X^{*\bullet}\right)$.

Conversely, a $1$-cocycle $\left( \left\{\phi_i \right\}, \left\{f_{ij}\right\} \right)$ defines a foliated invertible sheaf $\left(L, \nabla_L\right)$. Assume that $\left(\left\{\phi_i\right\}, \left\{f_{ij} \right\}\right)$ is cohomologous to $\left( \left\{\phi_i' \right\}, \left\{f_{ij}' \right\} \right)$. Then there exists $\left\{b_i \right\}\in C^0 \left(\mathcal{U}, \mathcal{O}_X^* \right)$ such that $\phi_i-\phi_i'=\nabla_0^0 \left(\log b_i \right)$ and $\frac{b_i}{b_j}=\frac{f_{ij}}{f_{ij}'}$. Let $\left(L, \nabla_L \right)$ be the foliated invertible sheaf defined by $\left( \left\{\phi_i \right\}, \left\{f_{ij} \right\}\right)$ and $\left(L', \nabla_{L'} \right)$ be the foliated invertible sheaf defined by $\left( \left\{\phi_i' \right\}, \left\{f_{ij}' \right\} \right)$. We claim that there is an isomorphism $\left(L', \nabla_{L'}\right) \to \left(L,\nabla_{L}\right)$ as foliated $\mathcal{O}_X$-modules. In fact, on each $U_i$, we define $\Gamma \left(U_i, \mathcal{O}_X \right)\xrightarrow{\cdot b_i} \Gamma \left(U_i, \mathcal{O}_X\right) $ which define an isomorphism $L'\to L$ as $\mathcal{O}_X$-modules by the condition $\frac{b_i}{b_j}=\frac{f_{ij}}{f_{ij}'}$. On the other hand, we note that for $T\in T_{\mathcal{F}_0}$ and $s\in \Gamma \left(U_i, \mathcal{O}_X \right)$, we have
\begin{align*}
b_i\cdot \left\{T, s \right\}_{L'}&= b_i\cdot \left( \left[T,s \right]-s\phi_i' \left(T \right)  \right)=b_i\cdot\left( \left[T, s \right]-s\phi_i \left(T \right)+s\left[T, \log b_i\right] \right)=b_i \left[T,s \right]+s \left[T, b_i \right]-b_is\phi_i \left(T \right)\\
                           &= \left[T, b_is_i \right]-b_is_i\phi_i \left(T \right)= \left\{T, b_is_i \right\}_L
\end{align*}
which implies $\cdot b_i$ is a foliated $\mathcal{O}_X$-module homomorphism. This shows that we can identify $\mathbb{H}^1\left(X, \mathcal{O}_X^{*\bullet}\right)$ with isomorphism classes of foliated invertible sheaves on $\left(X, T_{\mathcal{F}_0}\right)$. Moreover $\mathbb{H}^1\left(X, \mathcal{O}_X^{*\bullet}\right)$ forms a group. We note that given two foliated invertible sheaves $\left(L, \nabla_L \right)$ and $\left(L', \nabla_{L'}\right)$ which are represented by $\left( \left\{\phi_i \right\}, \left\{f_{ij} \right\} \right)$ and $\left( \left\{ \phi_i' \right\}, \left\{f_{ij}' \right\} \right)$ respectively, we define $\left(L\otimes L', \nabla_{L\otimes L'}\right)$ by $\left( \left\{\phi_i+\phi_i'\right\}, \left\{f_{ij}f_{ij}' \right\}\right)$ and $\left(L^{-1}, \nabla_{L^{-1}}\right)$ by $\left( \left\{-\phi_i \right\}, \left\{f_{ij}^{-1} \right\}\right)$. The foliated module structure on $\mathcal{O}_X$ in Example \ref{i6} defines the $0$ element. We remark that $\left( L\otimes L', \nabla_{L\otimes L'} \right)$ is equivalent to the one given by Definition \ref{i13}. In fact, for local section $s_1\in \Gamma\left( U_i , \mathcal{O}_X \right)$ of $L$ and local section $s_2\in \Gamma\left( U_i ,\mathcal{O}_X \right)$ of $L'$ and $ T\in T_{\mathcal{F}_0}$, we have
\begin{align*}
\left\{T, s_1\otimes s_2 \right\}_{L_1\otimes L_2} &= \left\{T, s_1s_2 \right\}_{L_1\otimes L_2}= \left[T, s_1s_2\right]-s_1s_2 \left(\phi_i+\phi_i' \right)\left(T \right)= s_1\left[T, s_2\right]+ s_2 \left[T, s_1\right] -s_1s_2\phi_i \left(T \right) -s_1s_2\phi_i' \left(T \right)\\
  &= s_1\left( \left[T,s_2 \right]-s_2\phi_i' \left(T \right) \right) + s_2\left( \left[T, s_1\right]-s_1\phi_i \left( T \right) \right)= s_1 \cdot \left\{T, s_2 \right\}_{L_2} + \left\{T, s_1\right\}_{L_1} \cdot s_2
\end{align*}

\begin{definition}
We call $\mathbb{H}^1\left(X, \mathcal{O}_X^{*\bullet} \right)$ the foliated Picard group of $\left(X, T_{\mathcal{F}_0}\right)$ and denote it by $\textnormal{Pic}_k \left( X, T_{\mathcal{F}_0}\right)$.
\end{definition}

\begin{example}\label{es2}
Let us consider the Jouanolou foliation $T_{\mathcal{F}_0}\cong \mathcal{O}_{\mathbb{P}_\mathbb{C}^2}(1-k)$ of degree $k$ on $\mathbb{P}_\mathbb{C}^2$ defined by $T=\xi_1^k \frac{\partial}{\partial \xi_0} + \xi_2^k\frac{\partial}{\partial \xi_1} + \xi_0^k \frac{\partial}{\partial \xi_2}$ where $\left[\xi_0: \xi_1 : \xi_2\right]$ is the homogeneous coordinates on $\mathbb{P}_\mathbb{C}^2$. Let $\mathcal{U}=\left\{ U_0, U_1, U_2 \right\}$ be an affine open covering of $\mathbb{P}_\mathbb{C}^2$, where $U_0=\left\{ \left( X_1, X_2 \right)\in \mathbb{C}^2 | \xi_0\ne 0, X_1= \frac{\xi_1}{\xi_0}, X_2= \frac{\xi_2}{\xi_0} \right\}$, $U_1=\left\{\left( Y_0, Y_2 \right)\in \mathbb{C}^2  |\xi_1\ne 0,\right.$ $\left.  Y_0=\frac{\xi_0}{\xi_1}, Y_2= \frac{\xi_2}{\xi_1} \right\}$ and $U_2=\left\{\left( Z_0, Z_1 \right)\in \mathbb{C}^2 | \xi_2\ne 0, Z_0= \frac{\xi_0}{\xi_2}, Z_1= \frac{\xi_1}{\xi_2} \right\}$. Then $T_{\mathcal{F}_0}$ is generated by 
\begin{align*}
T_0 &= \left(X_2^k - X_1^{k+1} \right)\frac{\partial}{\partial X_1} + \left( 1- X_2X_1^k \right) \frac{\partial}{\partial X_2} \,\,\,\,\, \textnormal{on}\,\,\, U_0\\
T_1 &= \left( 1 - Y_0Y_2^k \right) \frac{\partial}{\partial Y_0} + \left( Y_0^k- Y_2^{k+1} \right) \frac{\partial}{\partial Y_2}\,\,\,\,\, \textnormal{on}\,\,\, U_1 \\
T_2  & = \left( Z_1^k- Z_0^{k+1}\right) \frac{\partial}{\partial Z_0} + \left( 1 - Z_0^k Z_1 \right)\frac{\partial}{\partial Z_1} \,\,\,\,\, \textnormal{on}\,\,\, U_2  \\
\end{align*}
On the other hand, we note that the Picard group of $\mathbb{P}_\mathbb{C}^2$ is isomorphic to $\mathbb{Z}$, and $m\in \mathbb{Z}$ corresponds to $\mathcal{O}_{\mathbb{P}_\mathbb{C}^2}(m)$ defined by the transition functions
\begin{align*}
\left\{ f_{01}= X_1^m, f_{02}= X_2^m, f_{12}= Y_2^m \right\} \in C^1\left( \mathcal{U}, \mathcal{O}_{\mathbb{P}_\mathbb{C}^2}^* \right)
\end{align*}
where a local section $s_i\in \Gamma\left(U_i, \mathcal{O}_{\mathbb{P}_\mathbb{C}^2} \right)$ of $\mathcal{O}_{\mathbb{P}_\mathbb{C}^2}(m)$ is identified with a local section $s_j\in \Gamma\left( U_j, \mathcal{O}_{\mathbb{P}_\mathbb{C}^2} \right)$ if $s_i= f_{ij}s_j$ on $U_i\cap U_j$. We will describe the foliated Picard group of $\left( \mathbb{P}_\mathbb{C}^2, T  \right)$. First we claim that $\mathcal{O}_{\mathbb{P}_\mathbb{C}^2}(1)$ admits a foliated $\mathcal{O}_{\mathbb{P}_\mathbb{C}^2}$-module structure. In fact, we note that
\begin{align*}
\left[\xi_1^k\frac{\partial}{\partial \xi_0}+ \xi_2^k\frac{\partial}{\partial \xi_1}+ \xi_0^k\frac{\partial}{\partial \xi_2}, \log \xi_0 \right]=\frac{\xi_1^k}{\xi_0}\\
\left[\xi_1^k\frac{\partial}{\partial \xi_0}+ \xi_2^k\frac{\partial}{\partial \xi_1}+ \xi_0^k\frac{\partial}{\partial \xi_2}, \log \xi_1 \right]=\frac{\xi_2^k}{\xi_1}\\
\left[\xi_1^k\frac{\partial}{\partial \xi_0}+ \xi_2^k\frac{\partial}{\partial \xi_1}+ \xi_0^k\frac{\partial}{\partial \xi_2}, \log \xi_2 \right]=\frac{\xi_0^k}{\xi_2}\\
\end{align*}
Then we set $\left\{\phi_0,\phi_1,\phi_2 \right\}\in C^0\left(\mathcal{U}, \mathscr{H}om_{\mathcal{O}_{\mathbb{P}_\mathbb{C}^2}}\left(\mathcal{O}_{\mathbb{P}_{\mathbb{C}^2}}(1-k), \mathcal{O}_{\mathbb{P}_\mathbb{C}^2}\right)\right)=C^0\left(\mathcal{U}, \mathcal{O}_{\mathbb{P}_\mathbb{C}^2}(k-1)\right)$ with $\phi_0\left(T_0\right)=-X_1^k$ on $U_0$, $\phi_1\left(T_1 \right)=-Y_2^k$ on $U_1$, $\phi_2 \left(T_2 \right)=-Z_0^k$ on $U_2$, and $\left\{ f_{01}=X_1, f_{02}=X_2, f_{12}=Y_2    \right\}\in C^1\left(\mathcal{U}, \mathcal{O}_{\mathbb{P}_\mathbb{C}^2}^* \right)$ which defines an element in $\mathbb{H}^1\left( \mathbb{P}_\mathbb{C}^2, \mathcal{O}_{\mathbb{P}_{\mathbb{C}^2}}^{*\bullet }  \right)$ where $\mathcal{O}_{\mathbb{P}_\mathbb{C}^2}^{*\bullet} : \mathcal{O}_{\mathbb{P}_\mathbb{C}^2}^* \xrightarrow{\nabla_0^0 \circ \log } \mathscr{H}om_{\mathcal{O}_{\mathbb{P}_\mathbb{C}^2}}\left( \mathcal{O}_{\mathbb{P}_{\mathbb{C}^2}}(1-k), \mathcal{O}_{\mathbb{P}_\mathbb{C}^2} \right)\cong \mathcal{O}_{\mathbb{P}_\mathbb{C}^2}(k-1) \to 0$. This proves the claim. Then we have an isomorphism
\begin{align*}
\mathbb{C}^{\binom{k+1}{2}}\bigoplus \mathbb{Z} &\cong H^0\left( \mathbb{P}_\mathbb{C}^2, \mathcal{O}_{\mathbb{P}_\mathbb{C}^2}(k-1) \right) \bigoplus H^1\left( \mathbb{P}_\mathbb{C}^2, \mathcal{O}_{\mathbb{P}_\mathbb{C}^2}^* \right) \cong \mathbb{H}^1\left(\mathbb{P}_\mathbb{C}^2, \mathcal{O}_{\mathbb{P}_\mathbb{C}^2}^{* \bullet} \right) \\
&\left( \psi, m \right) \mapsto \left( \psi, \left\{ f_{ij}^m \right\} \right) \mapsto \left( \left\{ \psi+ m\phi_i \right\}, \left\{ f_{ij}^m \right\}    \right)
\end{align*}
\end{example}

\begin{definition}\label{i15}
Let $X$ be an algebraic scheme which is smooth over an algebraic scheme $S$. Let $T_\mathcal{F}$ be a locally free subsheaf of $T_{X/S}$ such that $\left[T_\mathcal{F}, T_\mathcal{F} \right]\subset T_\mathcal{F}$. We define a foliated $\mathcal{O}_X$-module over $S$ on $\left(X, T_\mathcal{F}\right)$ in the following way. A $T_\mathcal{F}$-connection on a $\mathcal{O}_X$-module $G$ is a $\mathcal{O}_S$-linear bracket
\begin{align*}
\left\{-,- \right\}_G:T_\mathcal{F}\times G\to G
\end{align*}
such that  $\left\{T, fa \right\}_G= \left[T, f \right]a+f \left\{T,a \right\}_G$ for $T\in T_\mathcal{F}, f\in \mathcal{O}_X, a\in G$. Equivalently a $T_\mathcal{F}$-connection is given by a homomorphism $\nabla_G^0:G \to \mathscr{H}om_{\mathcal{O}_X}\left( T_\mathcal{F}, G \right)$ which satisfies $\nabla_G^0 \left(a \right)\left(fT \right)= \left[T,f \right]a+f\nabla_G^0\left(a\right)\left(T \right)$ and the bracket is defined by the formula $\nabla_G^0\left(a\right)\left(T\right)=\left\{T, a\right\}_G$.  A $T_\mathcal{F}$-connection $\nabla_G$ is called flat if it satisfies the Jacobi identity $\left\{T_1,\left\{T_2,a\right\}_G \right\}_G=\left\{\left[T_1,T_2\right], a\right\}_G+ \left\{T_2,\left\{T_1, a \right\}_G \right\}_G$ for $T_1,T_2\in T_\mathcal{F}, a\in G$.  An $\mathcal{O}_X$-module equipped with a flat 
$T_\mathcal{F}$-connection is called a foliated $\mathcal{O}_X$-module over $S$. Then we have a complex of sheaves

\begin{align*}
G \xrightarrow{\nabla_G^0} \mathscr{H}om_{\mathcal{O}_X}\left( T_\mathcal{F}, G \right) \xrightarrow{\nabla_G^1} \mathscr{H}om_{\mathcal{O}_X}\left( \bigwedge^2 T_\mathcal{F}, G \right) \xrightarrow{\nabla_G^2} \mathscr{H}om_{\mathcal{O}_X}\left( \bigwedge^3 T_\mathcal{F} , G \right) \xrightarrow{\nabla_G^3} \cdots
\end{align*}
Let $\left( G_1, \left\{ -. - \right\}_{G_1} \right)$ and $\left( G_2, \left\{ -, - \right\}_{G_2} \right)$ be a foliated $\mathcal{O}_X$-modules over $S$ on $\left( X, T_\mathcal{F} \right)$ and $r:G_1\to G_2$ be a $\mathcal{O}_X$-module homomorphism on $\left( X, T_\mathcal{F}\right)$ over $S$. Then $r$ is called a foliated $\mathcal{O}_X$-module homomorphism over $S$ if $r \left( \left\{ T, a \right\}_{G_1} \right)=\left\{ T, r(a)\right\}_{G_2}$ for $T\in T_\mathcal{F}$ and $a\in G_1$.
\end{definition}

\begin{remark}
Let $X$ be an algebraic scheme smooth over an algebraic scheme $S$ and let $T_\mathcal{F}$ be a locally free subsheaf of $T_{X/S}$ such that $\left[T_\mathcal{F}, T_\mathcal{F}\right]\subset T_\mathcal{F}$. Then we can identify the first cohomology group of the following complex of sheaves
\begin{align*}
\mathcal{O}_X^* \xrightarrow{\nabla_0^0\circ  \log  } \mathscr{H}om_{\mathcal{O}_X } \left(  T_\mathcal{F}, \mathcal{O}_X \right) \xrightarrow{\nabla_0^1} \mathscr{H}om_{\mathcal{O}_X}\left( T_\mathcal{F}, \mathcal{O}_X \right) \xrightarrow{\nabla_0^2} \mathscr{H}om_{\mathcal{O}_X}\left( T_\mathcal{F}, \mathcal{O}_X \right)  \xrightarrow{\nabla_0^3} \cdots
\end{align*}
with isomorphism classes of foliated $\mathcal{O}_X$-invertible sheaves over $S$ on $\left(X, T_\mathcal{F}\right)$ and we will denote the group by $\textnormal{Pic}_S\left(X, T_\mathcal{F}\right)$.
\end{remark}

\begin{remark}
Let $\left(X, T_{\mathcal{F}_0}\right)$ be a compact K\"ahler foliated complex manifold with $T_{\mathcal{F}_0}$ locally free. We have the following commutative diagram
\begin{center}
$\begin{CD}
@. \cdots @. \cdots @. \cdots \\
@. @AAA @A\nabla_0^2 AA @A\nabla_0^2 AA \\
0@>>> 0 @>>> \mathscr{H}om_{\mathcal{O}_X}\left( \bigwedge^2 T_{\mathcal{F}_0}, \mathcal{O}_X \right) @>>> \mathscr{H}om_{\mathcal{O}_X}\left( \bigwedge^2 T_{\mathcal{F}_0}, \mathcal{O}_X   \right) @>>> 0 \\
@. @AAA @A\nabla_0^1 AA @A\nabla_0^1AA \\
0@>>>0 @>>> \mathscr{H}om_{\mathcal{O}_X}\left( T_{\mathcal{F}_0}, \mathcal{O}_X \right) @>>> \mathscr{H}om_{\mathcal{O}_X}\left( T_{\mathcal{F}_0}, \mathcal{O}_X \right) @>>> 0 \\
@. @AAA @A\nabla_0^0 AA @A\nabla_0^0\circ \log AA \\
0 @>>> \mathbb{Z} @>>> \mathcal{O}_X @>\textnormal{exp}>> \mathcal{O}_X^* @>>> 0
\end{CD}$
\end{center}
This gives the long exact sequence
\begin{align*}
 \cdots  \to H^1\left(X, \mathbb{Z} \right) \to \mathbb{H}^1\left(X, \mathcal{O}_X^\bullet\right) \to \mathbb{H}^1\left(X, \mathcal{O}_X^{*\bullet}\right)\to H^2 \left(X, \mathbb{Z} \right)\to \mathbb{H}^2\left(X, \mathcal{O}_X^\bullet\right) \to \cdots
\end{align*}
\end{remark}

\begin{definition}
Let $\left(X, T_{\mathcal{F}_0}\right)$ be a compact K\"ahler foliated manifold with $ T_{\mathcal{F}_0}$ locally free and $d:\mathcal{O}_X \to \Omega_X^1$ is the canonical differential. Then we have the following commutative diagram
{\small{\begin{center}
$\begin{CD}
\mathcal{O}_X^{*\bullet}: @.\mathcal{O}_X^*  @>\nabla_0^0 \circ \log >> \mathscr{H}om_{\mathcal{O}_X}\left(T_{\mathcal{F}_0}, \mathcal{O}_X \right) @>\nabla_0^1>> \mathscr{H}om_{\mathcal{O}_X}\left(\bigwedge^2 T_{\mathcal{F}_0},  \mathcal{O}_X \right) @> \nabla_0^2>> \mathscr{H}om_{\mathcal{O}_X}\left( \bigwedge^3 T_{\mathcal{F}_0}, \mathcal{O}_X \right) @>\nabla_0^3>> \cdots \\
@. @Vd\log VV @V \textnormal{Id} VV @VVV @VVV \\
\Omega_X^{1\bullet}: @.\Omega_X^1 @> F >> \mathscr{H}om_{\mathcal{O}_X}\left( T_{\mathcal{F}_0}, \mathcal{O}_X \right) @>>> 0@> >> 0 @> >> \cdots
\end{CD}$  
\end{center}}}
where $F$ is defined as $F(w)(T)=i_T(w)$ for $w\in \Omega_X^1$ and  $T \in T_{\mathcal{F}_0}$. So we have the induced group homomorphism
\begin{align*}
c: \mathbb{H}^1\left(X, \mathcal{O}_X^{*\bullet}\right)\to \mathbb{H}^1\left(X, \Omega_X^1 \xrightarrow{F}  \mathscr{H}om_{\mathcal{O}_X}\left( T_{\mathcal{F}_0}, \mathcal{O}_X \right)\right)  = \mathbb{H}^1\left(X, \Omega_X^{1\bullet} \right)
\end{align*}
Let $\left(L, \nabla_L\right)$ be a foliated invertible sheaf on $\left(X, T_{\mathcal{F}_0}\right)$ and $\left[L,\nabla_L \right]$ be the associated element of $\mathbb{H}^1\left(X, \mathcal{O}_X^{*\bullet}\right)$. We call $c\left(L,\nabla_L\right):=c\left(\left[L, \nabla_L\right]\right)\in \mathbb{H}^1\left(X, \Omega_X^{1\bullet}\right)$ the foliated Chern class of $\left(L, \nabla_L\right)$.
\end{definition}

\begin{remark}
Let $\left(X,T_{\mathcal{F}_0}\right)$ be a compact K\" ahler foliated complex manifold with $T_{\mathcal{F}_0}$ locally free. Let $\left(L, \nabla_L\right)$ be a foliated invertible sheaf on $\left(X, T_{\mathcal{F}_0}\right)$ defined by the $1$-cocycle $\left\{f_{ij}\right\}\in C^1\left( \mathcal{U}, \mathcal{O}_X^* \right)$ and $\left\{\phi_j \right\}\in C^0\left(\mathcal{U}, \mathscr{H}om_{\mathcal{O}_X}\left( T_{\mathcal{F}_0}, \mathcal{O}_X \right) \right)$ for a Stein open covering $\mathcal{U}=\left\{U_i \right\}$ of $M$ with local coordinates $\left( z_i^1,..., z_i^n \right)$ on $U_i$. We will describe $c\left(\left\{f_{ij}\right\}, \left\{\phi_j \right\} \right)=\left(\left\{ d\log f_{ij} \right\}, \left\{\phi_j \right\} \right)$ under the map $c:\mathbb{H}^1\left(  X, \mathcal{O}_X^{*\bullet} \right)\to \mathbb{H}^1\left(X, \Omega_X^{1\bullet} \right)$ in terms of the Dolbeault resolution. Given the K\" ahler form, choose a Hermitian form $\langle -,- \rangle$ on the fibers of $L$ so that $\langle \xi, \xi \rangle=a_j|\xi_j|^2$, where $\xi_j$ is a fiber coordinate of $\xi$, and $a_j(z)$ is a real positive $C^\infty$ function on $U_j$. Since $a_j|\xi_j|^2=a_k|\xi_k|^2$ and $\xi_j= f_{jk}\xi_k$, we have $\left|f_{jk}\right|^2=\frac{a_k}{a_j}$. Then $-\delta\left(\left\{-\partial \log a_i \right\} \right)=\left\{ d\log f_{ij} \right\}$, where $\{ - \partial \log a_i\}\in C^0\left(\mathcal{U}, \mathscr{A}^{0,0}\left(\Omega_X^1\right) \right)$\footnote{$\mathscr{A}^{0,0}(\Omega_X^1)$ is the sheaf of germs of $C^\infty$-sections of $\Omega_X^1$.}. We note that $F\left(-\partial \log a_i\right)(T)= - i_T\left(\partial \log a_i\right)= -\left[T, \log a_i\right]$ for $T\in T_{\mathcal{F}_0}$. Hence in the following two \v Cech and Dolbeault resolutions of $\Omega_X^{1\bullet}:\Omega_X^1\xrightarrow{F} \mathscr{H}om_{\mathcal{O}_X}\left( T_{\mathcal{F}_0}, \mathcal{O}_X \right)\to 0 \to 0 \to \cdots$$:$
{\small{\begin{center}
$\begin{CD}
0 @. 0\\
@AAA @AAA \\
C^0\left(\mathcal{U}, \mathscr{H}om_{\mathcal{O}_X}\left( T_{\mathcal{F}_0}, \mathcal{O}_X \right) \right) @>\delta>> C^1\left( \mathcal{U}, \mathscr{H}om_{\mathcal{O}_X}\left( T_{\mathcal{F}_0}, \mathcal{O}_X \right)  \right) @>-\delta>> \cdots \\
@AFAA @AFAA \\
C^0\left( \mathcal{U}, \Omega_X^1 \right) @>-\delta>>  C^1\left( \mathcal{U}, \Omega_X^1 \right) @>\delta >> \cdots
\end{CD}$
\end{center}}}

\,

\,

\,
{\small{\begin{center}
$\begin{CD}
0 @. 0\\
@AAA @AAA \\
A^{0,1}\left(X, \mathscr{H}om_{\mathcal{O}_X}\left( T_{\mathcal{F}_0}, \mathcal{O}_X \right) \right) @> - \bar{\partial} >> A^{0,1}\left( X, \mathscr{H}om_{\mathcal{O}_X}\left( T_{\mathcal{F}_0}, \mathcal{O}_X \right)  \right) @> \bar{\partial}  >> \cdots \\
@AFAA @AFAA \\
A^{0,0}\left( X, \Omega_X^1 \right) @>\bar{\partial}>>  A^{0,1}\left( X , \Omega_X^1 \right) @>-\bar{\partial} >> \cdots
\end{CD}$
\end{center}}}
$\left( \left\{d \log f_{ij}\right\}, \left\{\phi_j \right\} \right)\in C^1\left(\mathcal{U}, \Omega_X^1 \right)\bigoplus C^0\left( \mathcal{U},  \mathscr{H}om_{\mathcal{O}_X}\left( T_{\mathcal{F}_0}, \mathcal{O}_X \right) \right)$ in \v Cech resolution of $\Omega_X^{1\bullet}$ corresponds to 
\begin{align}\label{iv22}
\left(\left\{ F\left(\partial \log a_i \right)  + \phi_i \right\}, \left\{ - \bar{\partial}\partial \log a_i \right\}  \right) \in A^{0,0}\left( X, \mathscr{H}om_{\mathcal{O}_X}\left( T_{\mathcal{F}_0} , \mathcal{O}_X \right) \right)\bigoplus A^{0,1}\left( X, \Omega_X^1 \right)
\end{align}
in Dolbeault resolution of $\Omega_X^{1\bullet}$.
\end{remark}

\begin{remark}\label{iv2}
Let $\left(X, T_{\mathcal{F}_0}\right)$ be a compact K\"ahler foliated complex manifold with $T_{\mathcal{F}_0}$ locally free. We have the commutative diagram
{\small{\begin{center}
$\begin{CD}
\mathcal{O}_X @>\partial>> \Omega_X^1 @>\partial >> \bigwedge^2 \Omega_X^1 @>\partial >> \bigwedge^3 \Omega_X^1 @>\partial >> \cdots\\
@V l_0= \textnormal{Id} VV @V l_1VV @V l_2VV @Vl_3VV\\
\mathcal{O}_X @>\nabla_0^0 >> \mathscr{H}om_{\mathcal{O}_X}\left( T_{\mathcal{F}_0}, \mathcal{O}_X \right) @>\nabla_0^1>> \mathscr{H}om_{\mathcal{O}_X} \left( \bigwedge^2 T_{\mathcal{F}_0}, \mathcal{O}_X   \right) @>\nabla_0^2 >>  \mathscr{H}om_{\mathcal{O}_X}\left( \bigwedge^3 T_{\mathcal{F}_0}, \mathcal{O}_X   \right) @>\nabla_0^3 >> \cdots
\end{CD}$
\end{center}}}
where each vertical map $l_i(i\geq 1)$ is defined by the contraction. In fact, for $\omega\in \bigwedge^r \Omega_X^1$ and $T_1,..., T_{r+1}\in T_{\mathcal{F}_0}$, we have $($by using $\mathcal{L}_Xi_Y-i_Y\mathcal{L}_X= i_{\left[X,Y\right]}$ for $X,Y\in T_X)$
\begin{align*}
&l_{r+1}(\partial \omega) \left(T_1,..., T_{r+1}\right)\\
&=i_{T_1\wedge \cdots \wedge T_{r+1}}(\partial \omega)= i_{T_{r+1}}i_{T_r}\cdots i_{T_2} i_{T_1}\left(\partial \omega\right)=i_{T_{r+1}}\cdots i_{T_2}\left(\mathcal{L}_{T_1}(\omega)-\partial i_{T_1}\left(\omega\right)\right) \\
&= i_{T_{r+1}}\cdots i_{T_3}\left( \mathcal{L}_{T_1}i_{T_2}\left(\omega\right)- i_{\left[T_1,T_2\right]}\left(\omega\right) \right)  - i_{T_{r+1}}\cdots \left(i_{T_2} \partial \right)  i_{T_1} \left(\omega\right)              \\
&= i_{T_{r+1}}\cdots i_{T_4}\left( \mathcal{L}_{T_1}i_{T_3} - i_{\left[T_1,T_3\right]} \right) i_{T_2}\left(\omega \right) - i_{\left[T_1,T_2\right]\wedge T_3\wedge \cdots \wedge T_{r+1}}\left(\omega\right) - i_{T_{r+1}} \cdots i_{T_3}(\mathcal{L}_{T_2} - \partial i_{T_2})i_{T_1}\left(\omega\right) \\
&= i_{T_{r+1}}\cdots i_{T_5}\left( \mathcal{L}_{T_1} i_{T_4}- i_{\left[T_1,T_4\right]}\right)i_{T_3}i_{T_2}(\omega) + i_{\left[T_1,T_3\right]\wedge T_2\wedge  \widehat{T}_3\cdots \wedge T_{r+1}}(\omega)  - i_{\left[T_1,T_2\right]\wedge T_3\wedge \cdots \wedge T_{r+1}}\left(\omega\right)\\
& - i_{T_{r+1}}\cdots i_{T_4}\left(\mathcal{L}_{T_2} i_{T_3}- i_{\left[T_2,T_3 \right]} \right) i_{T_1}\left(\omega\right) +i_{T_{r+1}}\cdots i_{T_4}( \mathcal{L}_{T_3} - \partial i_{T_3})i_{T_2}i_{T_1}\left(\omega\right) \\
&= \mathcal{L}_{T_1}\left(i_{T_2\wedge \cdots \wedge T_{r+1}}\left(\omega\right)\right)+ \sum_{i=2}^{r+1} (-1)^{1+i } i_{\left[T_1, T_i\right]\wedge T_2\wedge \cdots \wedge \hat{T}_i \wedge \cdots \wedge T_{r+1}}\left(\omega\right) - \mathcal{L}_{T_2}\left(i_{T_1\wedge \widehat{T}_2\wedge \cdots \wedge T_{r+1}}\left(\omega\right) \right)\\
& + \sum_{i=3}^{r+1}(-1)^{2+i} i_{\left[T_2, T_i \right]\wedge T_1 \wedge \widehat{T}_2 \wedge \cdots \wedge \widehat{T}_i \wedge \cdots \wedge T_{r+1}}(\omega)+ \cdots \\
&=\sum_{i=1}^{r+1}(-1)^{i+1}\left[T_i, i_{T_1\wedge \cdots \wedge \hat{T}_i \wedge \cdots \wedge T_{r+1}}\left(\omega\right) \right] + \sum_{i<j} (-1)^{i+j} i_{\left[T_i,T_j\right]\wedge \cdots \wedge \hat{T}_i \wedge \cdots \wedge \hat{T}_j\wedge \cdots \wedge T_{r+1}}(\omega)
\end{align*}
On the other hand,
\begin{align*}
\nabla_0^r\left(l_r(\omega)\right)\left(T_1,..., T_{r+2}\right)&=\sum_{i=1}^{r+1} (-1)^{i+1} \left[T_i, l_r\left(\omega\right)\left(T_1,,,.,\hat{T}_i,...,T_{r+1}\right)\right] + \sum_{i<j} (-1)^{ i+ j } l_r \left(\omega\right)\left(\left[T_i,T_j\right],...,\hat{T}_i,...,\hat{T}_j,...,T_{r+1}\right)\\
&=\sum_{i=1}^{r+1}(-1)^{r+1}\left[T_i, i_{T_1\wedge \cdots \wedge \hat{T}_i \wedge \cdots \wedge T_{r+1}}\left(\omega\right) \right] + \sum_{i<j} (-1)^{i+j} i_{ \left[T_i,T_j\right]\wedge \cdots \wedge \hat{T}_i \wedge \cdots \wedge \hat{T}_j\wedge \cdots \wedge T_{r+1}}\left(\omega\right)
\end{align*}
Then the above commutative diagram induces $l:H^i(X, \mathbb{C})\to \mathbb{H}^i(X, \mathcal{O}_X^\bullet)$. In particular we have $l:H^2(X, \mathbb{C})\to \mathbb{H}^2(X, \mathcal{O}_X^\bullet)$. Let $\omega$ be a K\"ahler form on $X$. Then there is a differentiable function $K_j$ on $U_j$ such that $\omega=\partial\bar{\partial} K_j=\bar{\partial}\partial\left( -K_j\right)$ where $\{U_j\}$ is an open covering of $X$ with $U_j=\{z_j=(z_j^1,...,z_j^n)||z_j|<1\}$ which define an element in $A^{0,1}(X, \Omega_X^1)$ with $d$-closed and so a class $[\omega]$ in $H^2(X, \mathbb{C})$. If $l([\omega])=0$ under $l: H^2(X, \mathbb{C})\to \mathbb{H}^2(X, \mathcal{O}_X)$, we shall say that $\omega$ is a foliated K\"ahler form on $(X, T_{\mathcal{F}_0})$. Then from the following Dolbeault resolution of $\mathcal{O}_X^\bullet:$
\begin{center}
$\begin{CD}
\cdots \\
@A\nabla_0^2AA \\
A^{0,0}\left( X, \mathscr{H}om_{\mathcal{O}_X}\left( \bigwedge^2 T_{\mathcal{F}_0}, \mathcal{O}_X \right) \right) @>\bar{\partial} >> \cdots \\
@A\nabla_0^1AA @A\nabla_0^1AA  \\
A^{0,0}(X, \mathscr{H}om_{\mathcal{O}_X}\left(T_{\mathcal{F}_0}, \mathcal{O}_X \right)) @>-\bar{\partial}>> A^{0,1}(X, \mathscr{H}om_{\mathcal{O}_X}\left( T_{\mathcal{F}_0}, \mathcal{O}_X ) \right) @>\bar{\partial}>> \cdots \\
@A\nabla_0^0AA @A\nabla_0^0 AA @A\nabla_0^0AA\\
A^{0,0}(X, \mathcal{O}_X) @>\bar{\partial}>> A^{0,1}(X, \mathcal{O}_X) @>-\bar{\partial}>> A^{0,2}(X, \mathcal{O}_X) @>\bar{\partial}>> \cdots
\end{CD}$
\end{center}
 there exists $\psi\in A^{0,0}\left(X, \mathscr{H}om_{\mathcal{O}_X}\left( T_{\mathcal{F}_0}, \mathcal{O}_X\right)\right)$ and $P\in A^{0,1}\left(X, \mathcal{O}_X\right)$ such that $-\left[T_j^\alpha, \bar{\partial} K_j \right]=-\bar{\partial}\left[T_j^\alpha , K_j\right] =-\bar{\partial}\psi \left(T_j^\alpha\right) + \left[T_j^\alpha,P\right]$ on $U_j(\iff l_1(\omega)=-\bar{\partial} \psi+ \nabla_0^0(P) )$ with $\nabla_0^1(\psi)=0$ and $\bar{\partial} P=0$, where $\Gamma\left( U_j, T_{\mathcal{F}_0}\right)$ is generated by $T_j^1,..., T_j^p$.

\end{remark}

\begin{theorem}\label{iv1}
A foliated projective space $\left(\mathbb{P}_{\mathbb{C}}^n, T_{\mathcal{F}_0}\right)$ with $T_{\mathcal{F}_0}$ of dimension $1$ defined by a homogeneous vector field on $\mathbb{C}^{n+1}$ admits a foliated K\"ahler metric.
\end{theorem}

\begin{proof}
Let $T_{\mathcal{F}_0}$ be defined by a homogeneous vector field on $\mathbb{C}^{n+1}$ with coordinates $\xi=\left(\xi_0,..., \xi_n \right)$ of the form
\begin{align*}
T=\sum_{\alpha=0}^n T_\alpha\left(\xi_0,..., \xi_n \right)\frac{\partial}{\partial \xi_\alpha}
\end{align*}
where $\deg T_\alpha\left( \xi \right) =d$ for $\alpha=1,...,n$. Let $\mathcal{U}=\left\{ U_i\right\}$ be an open covering of $\mathbb{P}_\mathbb{C}^n$ where $U_i=\left\{ \xi_i\ne 0 \right\}$. Then $T$ induces $T^i \in \Gamma\left( U_i, T_{\mathbb{P}_\mathbb{C}^n} \right)$ such that $T^i = \left(\frac{\xi_j}{\xi_i}\right)^{d-1} T^j$, so that $\left\{ T^i \right\} \in H^0\left( \mathbb{P}_\mathbb{C}^n, T_{\mathbb{P}_\mathbb{C}^n}(d-1) \right)$.

Let us consider the Fubini-Study metric $\omega$ on $\mathbb{P}_\mathbb{C}^n$ defined by
\begin{align*}
\omega=i\partial \bar{\partial }K_j,\,\,\,\,\,\,\,\,\,\,\,\,K_j= \log \left(\sum_{k=0}^n \left| \xi_k \right|^2 \right) - \log |\xi_j|^2\,\,\,\,\,\,\,\textnormal{on}\,\,\, U_j
\end{align*}
We shall define a section $\phi\in A^{0,0}\left(\mathbb{P}_\mathbb{C}^n, \mathscr{H}om_{\mathcal{O}_{\mathbb{P}_\mathbb{C}^n}}\left( T_{\mathcal{F}_0}, \mathcal{O}_{\mathbb{P}_\mathbb{C}^n} \right) \right)$ in the following way: let $z_j=\left( z_j^0,..., z_j^{j-1}, z_j^{j+1},..., z_j^n \right)$ be coordinates on $U_j$, where $z_j^\alpha = \frac{\xi_\alpha}{\xi_j}$. Then we have
\begin{align*}
&\left[ T, \log\left( \left|\xi_0 \right|^2 + \cdots \left| \xi_n \right|^2 \right) \right]= \sum_{\alpha=0}^n \frac{\bar{\xi}_\alpha T_\alpha(\xi)}{\left|\xi_0\right|^2 + \cdots + \left|\xi_n \right|^2 } = \sum_{\alpha=0}^n \frac{\xi_j^d}{\xi_j}\frac{\bar{z}_j^\alpha T_\alpha\left(z_j^0,..., z_j^{j-1}, 1, z_j^{j+1},..., z_j^n\right) }{\left| z_j^0\right|^2 + \cdots + \left|  z_j^{j-1}\right|^2 +1+ \left|z_j^{j+1}\right|^2 + \cdots + \left| z_j^n \right|^2}\\
&= \xi_j^{d-1}\left( \frac{T_j\left(z_j^0,..., z_j^{j-1},1,z_j^{j+1},..., z_j^nn\right) }{\left| z_j^0 \right|^2+ \cdots+ \left| z_j^{j-1}\right|^2 +1 +\left| z_j^{j+1}\right|^2 + \cdots + \left|z_j^n \right|^2}   +\sum_{\alpha\ne j} \frac{\bar{z}_\alpha T_\alpha\left(z_j^0,..., z_j^{j-1},1, z_j^{j+1},..., z_j^n \right) }{\left| z_j^0 \right|^2+ \cdots+ \left| z_j^{j-1}\right|^2 +1 +\left| z_j^{j+1}\right|^2 + \cdots + \left|z_j^n \right|^2}  \right)
\end{align*}
Here we set $z_j^j=1$. Then we define an element $\phi_j\in \Gamma\left( U_j, \mathcal{A}^{0,0}\left(\mathscr{H}om_{\mathcal{O}_{\mathbb{P}_\mathbb{C}^n}}\left( T_{\mathcal{F}_0}, \mathcal{O}_{\mathbb{P}_\mathbb{C}^n} \right) \right) \right)$ by
\begin{align*}
\phi_j: \Gamma\left( U_j, T_{\mathcal{F}_0} \right) &\to \Gamma\left( U_j, \mathcal{A}^{0,0} \right)\\
 T^j &\mapsto  \frac{T_j\left(z_j^0,..., z_j^{j-1},1,z_j^{j+1},..., z_j^nn\right) }{\left| z_j^0 \right|^2+ \cdot+ \left| z_j^{j-1}\right|^2 +1 +\left| z_j^{j+1}\right|^2 + \cdots + \left|z_j^n \right|^2}   +\sum_{\alpha\ne j} \frac{\bar{z}_\alpha T_\alpha\left(z_j^0,..., z_j^{j-1},1, z_j^{j+1},..., z_j^n \right) }{\left| z_j^0 \right|^2+ \cdot+ \left| z_j^{j-1}\right|^2 +1 +\left| z_j^{j+1}\right|^2 + \cdots + \left|z_j^n \right|^2} 
\end{align*}
Then we have $\phi_i\left( T^i\right)= \left(\frac{\xi_j}{\xi_i}\right)^{d-1} \phi_j\left( T^j\right) =\phi_j\left( T^i\right)$, so that we have $\phi:=\left\{ \phi_j \right\} \in A^{0,0}\left(  \mathbb{P}_\mathbb{C}^n , \mathscr{H}om_{\mathcal{O}_{\mathbb{P}_\mathbb{C}^n}}\left( T_{\mathcal{F}_0}, \mathcal{O}_{\mathbb{P}_\mathbb{C}^n} \right)\right)$. Let us explicitly describe $T^j$ on $U_j$. Since $\left(\xi_0,..., \xi_n \right)\mapsto\left(z_j^0= \frac{\xi_0}{\xi_j}, ..., z_j^{j-1}=\frac{\xi_{j-1}}{\xi_j},1, z_j^{j+1}=\frac{\xi_{j+1}}{\xi_j},..., z_j^n= \frac{\xi_n}{\xi_j} \right)$. Then
\begin{align*}
\frac{\partial}{\partial \xi_j}&\mapsto \sum_{\alpha\ne j} - \frac{\xi_\alpha}{\xi_j^2}\frac{\partial}{\partial z_j^\alpha} \\
\frac{\partial}{\partial \xi_\alpha}&\mapsto  \frac{1}{\xi_j}\frac{\partial}{\partial z_j^\alpha },\,\,\,\,\,\,\,\,\,\alpha \ne j
\end{align*}
Then we have
\begin{align*}
T= \sum_{\alpha=0}^n T_\alpha(\xi_0,..., \xi_n)\frac{\partial}{\partial \xi_\alpha}\mapsto  &\sum_{\alpha\ne j}^n \left( \frac{1}{\xi_j}T_\alpha\left(\xi_0,..., \xi_n \right)- \frac{\xi_\alpha}{\xi_j^2}T_j\left(\xi_0,..., \xi_n\right) \right)\frac{\partial}{\partial z_j^\alpha}\\
&= \sum_{\alpha \ne j}^n \left(\frac{\xi_j^d}{\xi_j}T_\alpha\left(z_j^0,..., z_j^{j-1},1 z_j^{j+1},..., z_j^n \right)- \frac{\xi_j^d \xi_\alpha}{\xi_j^2} T_j\left(z_j^0,..., z_j^{j-1},1, z_j^{j+1},...,z_j^n\right)    \right)\frac{\partial}{\partial z_j^\alpha}\\
&=\xi_j^{d-1}\sum_{\alpha \ne j}^n \left( T_\alpha \left(z_j^0,..., z_j^{j-1},1, z_j^{j+1}..., z_j^n \right) - z_j^\alpha T_j\left(z_j^0 , ..., z_j^{j-1}, 1, z_j^{j+1},..., z_j^n \right)  \right)\frac{\partial}{\partial z_j^\alpha}
\end{align*}
Hence we take 
\begin{align*}
T^j = \sum_{\alpha\ne j}^n \left( T_\alpha \left(z_j^0,..., z_j^{j-1},1, z_j^{j+1}..., z_j^n \right) - z_j^\alpha T_j\left(z_j^0 , ..., z_j^{j-1}, 1, z_j^{j+1},..., z_j^n \right)  \right)\frac{\partial}{\partial z_j^\alpha}
\end{align*}

We claim that $\bar{\partial}\phi_j\left( T^j\right)= i_{T^j }\left(\partial \bar{\partial} K_j \right)$, which implies that the Fubini-Study metric $\omega$ admits a foliated K\"ahler metric. In fact, take $j=0$ and let $z_\alpha= z_0^\alpha$. Then we have
\begin{align*}
\bar{\partial} \phi_0\left(T^0\right)&=\bar{\partial}\left(  \frac{T_0\left(1,z_1,..., z_n\right) }{1+ \left|z_1\right|^2 + \cdots + \left|z_n\right|^2}   +\sum_{\alpha=1}^n \frac{\bar{z}_\alpha T_\alpha\left(1,z_1,..., z_n\right) }{1+ \left|z_1\right|^2 + \cdots + \left|z_n\right|^2}    \right)=\bar{\partial}\left( \frac{T_0+ \sum \bar{z}_\alpha T_\alpha}{1+ \sum \left|z_\alpha\right|^2 } \right)\\
&= \frac{ \sum T_\alpha d\bar{z}_\alpha }{1+ \sum \left|z_\alpha \right|^2} - \left(T_0 + \sum \bar{z}_\beta T_\beta \right) \frac{\sum z_\alpha d\bar{z}_\alpha }{\left(1+ \sum \left|z_\alpha\right|^2 \right)^2}
\end{align*}

On the other hand, since we have (see \cite{MK06} p.87)
\begin{align*}
&\partial \bar{\partial} K_0= \frac{\sum dz_\alpha \wedge d\bar{z}_\alpha}{1+ \sum \left|z_\alpha \right|^2}- \frac{\left(\sum \bar{z}_\beta dz_\beta \right) \wedge \left(\sum z_\alpha d\bar{z}_\alpha\right)}{\left( 1 + \sum \left|z_\alpha \right|^2\right)^2}\\
&\Longrightarrow i_{T^0}\left(\partial \bar{\partial} K_0 \right) = \frac{\sum \left(T_\alpha- z_\alpha T_0 \right)d\bar{z}_\alpha }{1+ \sum \left|z_\alpha \right|^2} - \frac{\sum \bar{z}_\beta\left( T_\beta- z_\beta T_0\right)(\sum z_\alpha d\bar{z}_\alpha)}{ \left(1+\sum \left|z_\alpha\right|^2 \right)^2}\\
&\,\,\,\,\,\,\,\,\,\,\,= \frac{\sum T_\alpha \bar{z}_\alpha }{1+ \sum \left|z_\alpha \right|^2} -  \frac{\left(1+ \sum \left|z_\beta \right|^2\right)\left(\sum z_\alpha T_0 d\bar{z}_\alpha\right)}{\left(1+ \sum \left|z_\alpha \right|^2\right)^2} - \frac{\left(\sum \bar{z}_\beta T_\beta\right)\left(\sum z_\alpha d\bar{z}_\alpha \right)}{\left(1+ \sum \left|z_\alpha\right|^2 \right)^2} + \frac{\left(\sum \left|z_\beta \right|^2 T_0\right)\left(\sum z_\alpha d\bar{z}_\alpha\right) }{\left(1+ \sum \left|z_\alpha \right|^2 \right)^2}\\
&\,\,\,\,\,\,\,\,\,\,\,=  \frac{\sum T_\alpha \bar{z}_\alpha }{1+ \sum \left|z_\alpha \right|^2} - T_0 \frac{\sum z_\alpha d\bar{z}_\alpha }{ \left(1+ \sum \left|z_\alpha \right|^2 \right)^2} - \frac{\left(\sum \bar{z}_\beta T_\beta\right)\left(\sum z_\alpha d\bar{z}_\alpha \right)}{ \left(1+ \sum \left|z_\alpha \right|^2 \right)^2} = \bar{\partial} \phi_0\left(T^0 \right)
\end{align*}
This proves the claim.
\end{proof}

\begin{theorem}
Let $(X, T_{\mathcal{F}_0})$ be a compact foliated K\"ahler manifold with $T_{\mathcal{F}_0}$ locally free and a folited-K\"ahler metric $\omega$ on $X$. Let $Y$ be a non-degenerate invariant complex submanifold of $\left(X, T_{\mathcal{F}_0}\right)$ such that the exact sequence $0 \to T_{\mathcal{F}_0} \to T_X \to \frac{T_X}{T_{\mathcal{F}_0}}\to 0$ induces the injection $0\to T_{\mathcal{F}_0}|_Y \to T_X|_Y$ so that $T_{\mathcal{F}_{Y_0}}:=T_{\mathcal{F}_0}|_Y\subset T_Y$ defines a singular foliation with same dimension with $T_{\mathcal{F}_0}$. Then $\omega$ induces a foliated-K\"ahler metric $\omega |_Y$ on $\left(Y, T_{\mathcal{F}_{Y_0}}\right)$. 
\end{theorem}

\begin{proof}
Let $\mathcal{I}$ be the ideal sheaf of $\mathcal{O}_X$ defining $Y$. Then $\mathcal{I}$ is a foliated $\mathcal{O}_X$-module with the foliated bracket defined by
\begin{align*}
\{-,-\}_\mathcal{I}:  T_{\mathcal{F}_0}\times \mathcal{I}&\to \mathcal{I},\\
                                               \left(T, a\right) &\mapsto  \left[ T, a\right]
\end{align*}
so that we have the associated complex of sheaves
\begin{align*} 
\mathcal{I}^\bullet: \mathcal{I} \xrightarrow{\nabla_\mathcal{I}^0} \mathscr{H}om_{\mathcal{O}_X}\left( T_{\mathcal{F}_0}, \mathcal{I} \right) \xrightarrow{\nabla_\mathcal{I}^1} \mathscr{H}om_{\mathcal{O}_X}\left( \bigwedge^2 T_{\mathcal{F}_0}, \mathcal{I} \right) \xrightarrow{\nabla_\mathcal{I}^2} \mathscr{H}om_{\mathcal{O}_X}\left( \bigwedge^3 T_{\mathcal{F}_0}, \mathcal{I} \right) \xrightarrow{\nabla_\mathcal{I}^3} \cdots
\end{align*}
We note that we have an exact sequence of complexes of sheaves
{\small{\begin{center}
$\begin{CD}
@. \cdots @. \cdots @. \cdots \\
@. @A\nabla_\mathcal{I}^3 AA @A\nabla_0^3 AA @A\nabla_0^3|_YAA \\
0 @>>> \mathscr{H}om_{\mathcal{O}_X}\left(\bigwedge^3 T_{\mathcal{F}_0}, \mathcal{I}  \right) @>>> \mathscr{H}om_{\mathcal{O}_X}\left( \bigwedge^3 T_{\mathcal{F}_0}, \mathcal{O}_X \right) @>>> \mathscr{H}om_{\mathcal{O}_Y}\left( \bigwedge^3 T_{\mathcal{F}_{Y_0}}, \mathcal{O}_Y\right) @>>> 0\\
@. @A\nabla_\mathcal{I}^2 AA @A\nabla_0^2 AA @A\nabla_0^2|_YAA \\
0 @>>> \mathscr{H}om_{\mathcal{O}_X}\left(\bigwedge^2 T_{\mathcal{F}_0}, \mathcal{I}  \right) @>>> \mathscr{H}om_{\mathcal{O}_X}\left( \bigwedge^2 T_{\mathcal{F}_0}, \mathcal{O}_X  \right) @>>> \mathscr{H}om_{\mathcal{O}_Y}\left( \bigwedge^2 T_{\mathcal{F}_{Y_0}}, \mathcal{O}_Y\right) @>>> 0\\
@. @A\nabla_\mathcal{I}^1 AA @A\nabla_0^1 AA @A\nabla_0^1|_YAA \\
0 @>>> \mathscr{H}om_{\mathcal{O}_X}\left(T_{\mathcal{F}_0}, \mathcal{I}  \right) @>>> \mathscr{H}om_{\mathcal{O}_X}\left(T_{\mathcal{F}_0},\mathcal{O}_X \right) @>>> \mathscr{H}om_{\mathcal{O}_Y}\left( T_{\mathcal{F}_{Y_0}}, \mathcal{O}_Y\right) @>>> 0\\
@. @A\nabla_\mathcal{I}^0  AA @A\nabla_0^0 AA @A\nabla_0^0|_YAA \\
0 @>>> \mathcal{I} @>>> \mathcal{O}_X @>>> \mathcal{O}_Y @>>> 0
\end{CD}$
\end{center}}}

Then we have the commutative diagram from \textnormal{Remark \ref{iv2}}
\begin{center}
$\begin{CD}
H^2\left(X, \mathbb{C}\right) @>l>> \mathbb{H}^2\left( X, \mathcal{O}_X^\bullet \right)\\
@VVV @VVV\\
H^2 \left(Y, \mathbb{C} \right) @>l|_Y>> \mathbb{H}^2 \left( Y, \mathcal{O}_Y^\bullet   \right)
\end{CD}$
\end{center}
Hence the image of the K\"ahler form $\omega|_Y$ on $Y$ under $l |_Y$ is $0$, and so $\omega|_Y$ defines a foliated K\"ahler form.
\end{proof}

Then by Theorem \ref{iv1}, we have
\begin{corollary}
Let $Y$ be a non-degnerate invariant complex submanifold of $\left( \mathbb{P}_\mathbb{C}^n, T_{\mathcal{F}_0} \right)$ with $T_{\mathcal{F}_0}$ of dimension $1$ defined by a homogeneous vector field on $\mathbb{C}^{n+1}$. Then $\left( Y, T_{\mathcal{F}_{Y_0}} \right) $ admits a foliated \" Kahler metric on $Y$.
\end{corollary}

Since $\mathbb{Z}\subset \mathbb{C}$, we have $H^2(X, \mathbb{Z})\to H^2\left(X, \mathbb{C}\right)\xrightarrow{l} \mathbb{H}^2 \left(X, \mathcal{O}_X^\bullet \right)$ from \textnormal{Remark \ref{iv2}}. We shall say that a foliated K\"ahler metric $\omega$ is a foliated Hodge metric if the class $[\omega]\in H^2(X, \mathbb{C})$ comes from $H^2\left(X, \mathbb{Z}\right)$. We recall that
\begin{definition}
A complex line bundle $F$ over any compact complex manifold is said to be positive if there is a real $(1,1)$-form $\gamma=\frac{1}{2\pi i}\sum_{\lambda,\mu=1}^n X_{\lambda\bar{\mu}}(z)dz^\lambda\wedge d\bar{z}^\mu$ and $\left[\gamma \right]=c(F)_\mathbb{C}$ such that $X_{\lambda\bar{\mu}}(z)$ is positive definite at every point $z\in X$, where $c\left(F \right)\in H^2\left( X, \mathbb{Z}\right)$ is the Chern class of $F$ and $c\left( F \right)_\mathbb{C}$ is the image of $c(F)$ under $H^2\left(X, \mathbb{Z} \right)\to H^2\left( X, \mathbb{C} \right)$.
\end{definition}

\begin{theorem}[compare \cite{MK06} Theorem 8.1 p.134]
Let $\left(X, T_{\mathcal{F}_0}\right)$ be a compact K\"ahler manifold with a singular holomorphic foliation defined by a locally free subsheaf  $T_{\mathcal{F}_0}$. Then $\left(X, T_{\mathcal{F}_0}\right)$ admits a foliated Hodge metric if and only if there exists a positive foliated line bundle $\left(F, \nabla_F\right)\in \mathbb{H}^1\left(X, \mathcal{O}_X^{*\bullet}\right)$.
\end{theorem}

\begin{proof}
Suppose $\left(F, \nabla_F\right)\in \mathbb{H}^1\left(X, \mathcal{O}_X^{*\bullet}\right)$ is positive. Let $\left( F, \nabla_F \right)$ be represented by $1$-cocycle $\left(\left\{ f_{ij}\right\}, \left\{ \phi_i\right\}\right)\in C^1\left( \mathcal{U}, \mathcal{O}_X^*\right)\bigoplus C^0\left(\mathcal{U}, \mathscr{H}om_{\mathcal{O}_X}\left( T_{\mathcal{F}_0}, \mathcal{O}_X  \right) \right)$ for a Stein open covering $\left\{ U_i \right\}$ of $X$.  Then $c(F)\in H^2\left( X, \mathbb{Z}\right)$ is cohomologous to $\frac{1}{2\pi i }X$ where $X=-\partial \bar{\partial} \log a_j= \sum X_{\lambda \bar{\mu}} dz^\lambda \wedge d\bar{z}^\mu$ and $\left(X_{\lambda \bar{\mu}} \right)$ is positive definite, where $a_j$ is a $C^\infty$ functions on $U_j$ with $a_j>0$ satisfying $a_j|f_{jk}|^2 = a_k$. Let $\omega:= i \sum \frac{1}{2\pi} X_{\lambda \bar{\mu}} dz^\lambda \wedge d \bar{z}^\mu =- \frac{i}{2\pi}\partial \bar{\partial} \log a_i$. Then $\Phi:=\left\{ l_1\left( \partial \log a_i\right)+ \phi_i \right\} \in A^{0,0}\left(X, \mathscr{H}om_{\mathcal{O}_X}\left( T_{\mathcal{F}_0}, \mathcal{O}_X \right) \right)$ and $\bar{\partial} \left(\frac{i}{2\pi}\Phi \right)=l_1\left(-\frac{i}{2\pi} \partial \bar{\partial} \log a_i \right)$. This implies that $l_1\left( - \frac{i}{2\pi} \partial \bar{\partial} \log a_i \right)$ defines $0$ class in $\mathbb{H}^2\left( X, \mathcal{O}_X^\bullet \right)$. Hence $\omega$ is a foliated K\"ahler metric, so that $\omega$ defines a foliated Hodge metric.

Conversely assume that $X$ admits a foliated Hodge metric. Then there is a foliated K\"ahler form, that is, $\omega= i \sum g_{\alpha\beta} dz^\alpha \wedge d\bar{z}^\beta$ such that $\omega$ is cohomologous to $c_\mathbb{C}$ for $c\in \mathbb{H}^2\left( M, \mathbb{Z} \right)$, and $\left( g_{\alpha\beta} \right)$ is positive definite, and there exists $\Phi \in A^{0,0}\left(X, \mathscr{H}om_{\mathcal{O}_X}\left( T_{\mathcal{F}_0}, \mathcal{O}_X \right) \right)$ and $P\in A^{0,1}\left( X, \mathcal{O}_X\right)$ such that $l_1\left(\omega \right)= -\bar{\partial} \Phi + \nabla_0^0(P)$ and $\nabla_0^1\left( \Phi \right)=0$ and $\bar{\partial} P=0$. It suffices to show that there is a foliated line bundle $\left( F, \nabla_F \right)$ such that $c\left(F \right)=c$. From the exact sequence
\begin{align*}
\cdots \to \mathbb{H}^1 \left( X, \mathcal{O}_X^{*\bullet} \right) \to H^2 \left( X, \mathbb{Z} \right)\xrightarrow{\mu} \mathbb{H}^2\left( X, \mathcal{O}_X^\bullet \right)\to \cdots
\end{align*}
it suffices to show $\mu(c)=0$. Let $c$ be defined by the $2$-cocycle $c=\left\{ c_{ijk}\right\}$ associated to a Stein coordinate covering $\mathcal{U}= \left\{ U_i \right\}$ of $X$. Then we can find $C^\infty$ functions $\lambda_{ij}$ such that $c_{ijk}=\lambda_{jk}+\lambda_{ki}+\lambda_{ij}$. Then we can find  differentiable $1$-forms $\psi_j$ such that $d\lambda_{jk}= \psi_k- \psi_j$. We can decompose $\psi:=d\psi_k=d\psi_j$ into $\psi=\psi^{2,0}+ \psi^{1,1}+ \psi^{0,2}\in A^{0,0}\left( X, \bigwedge^2 \Omega_X^1 \right) \bigoplus  A^{0,1}\left( X,  \Omega_X^1 \right)\bigoplus A^{0,2}\left(X, \mathcal{O}_X \right)$. Then $c_\mathbb{C}$ corresponds to the cohomology class of $\psi$ in the following resolution of $\mathbb{C}$:
{\small{\begin{center}
$\begin{CD}
\cdots \\
@A \partial AA \\
A^{0,0}\left( X, \bigwedge^2 \Omega_X^1\right) @>\bar{\partial}>> \cdots \\
@A\partial AA @A \partial AA \\
A^{0,0}\left( X, \Omega_X^1 \right) @>\bar{\partial}>> A^{0,1}\left( X, \Omega_X^1 \right) @>\bar{\partial}>> \cdots \\
@A\partial AA @A\partial AA @A\partial AA \\
A^{0,0}\left( X, \mathcal{O}_X \right) @>\bar{\partial}>> A^{0,1}\left( X, \mathcal{O}_X \right) @>\bar{\partial}>> A^{0,2}\left( X, \mathcal{O}_X \right) @>\bar{\partial}>> \cdots
\end{CD}$
\end{center}}}
Since $\psi$ is cohomologous to $\omega\in A^{0,1}\left( X, \Omega_X^1\right)$, $\psi- \omega= \psi^{2,0} + \left( \psi^{1,1}- \omega \right) + \psi^{0,2}$ defines $0$ class. Hence there exists $\eta^{1,0}+\eta^{0,1}\in A^{0,0}\left( X, \Omega_X^1 \right) \bigoplus A^{0,1}\left( X, \mathcal{O}_X \right)$ such that $\partial \eta^{1,0}= \psi^{2,0}$ and $\bar{\partial} \eta^{1,0}+ \partial \eta_{0,1}= \psi^{1,1}- \omega$ and $\bar{\partial} \eta^{0,1}= \psi^{0,2}$. On the other hand, $\mu(c)$ corresponds to the cohomology class of $\left( l_2\left(\psi^{2,0} \right), l_1\left(\psi^{1,1} \right), \psi^{0,2} \right)\in A^{0,0}\left( X, \mathscr{H}om_{\mathcal{O}_X}\left(\bigwedge^2 T_{\mathcal{F}_0}, \mathcal{O}_X \right)\right) \bigoplus A^{0,1}\left(X, \mathscr{H}om_{\mathcal{O}_X}\left( T_{\mathcal{F}_0}, \mathcal{O}_X \right) \right) \bigoplus A^{0,2}\left( X, \mathcal{O}_X \right)$ in the following resolution of $\mathcal{O}_X^\bullet$:
{\Small{\begin{center}
$\begin{CD}
\cdots \\
@A\nabla_0^2AA \\
A^{0,0}\left( X , \mathscr{H}om_{\mathcal{O}_X}\left( \bigwedge^2 T_{\mathcal{F}_0}, \mathcal{O}_X \right) \right) @>\bar{\partial}>> \cdots \\
@A\nabla_0^1AA @A \nabla_0^1 AA \\
A^{0,0}\left( X, \mathscr{H}om_{\mathcal{O}_X}\left( T_{\mathcal{F}_0}, \mathcal{O}_X \right) \right) @>-\bar{\partial}>> A^{0,1}\left( X , \mathscr{H}om_{\mathcal{O}_X}\left( T_{\mathcal{F}_0}, \mathcal{O}_X \right) \right) @>  \bar{\partial}>> \cdots \\
@A\nabla_0^0 AA @A\nabla_0^0 AA @A\nabla_0^0 AA \\
A^{0,0}\left( X , \mathcal{O}_X \right) @> \bar{\partial}>> A^{0,1}\left( X, \mathcal{O}_X \right) @> - \bar{\partial}>> A^{0,2}\left( X, \mathcal{O}_X \right) @>  \bar{\partial} >> \cdots
\end{CD}$
\end{center}}}
We note that since $\left( l_1\left( \eta^{1,0}\right)+ \Phi  , \eta^{0,1} + P \right) \in A^{0,0}\left( X, \mathscr{H}om_{\mathcal{O}_X}\left(T_{\mathcal{F}_0}, \mathcal{O}_X \right) \right) \bigoplus A^{0,1}\left( X, \mathcal{O}_X \right)$ is mapped to $\left(l_2\left( \psi^{2,0} \right), l_1\left( \psi^{1,1} \right), \psi^{0,2} \right)$, we see that $\left(l_2\left( \psi^{2,0} \right), l_1\left( \psi^{1,1} \right), \psi^{0,2} \right)$ defines $0$ class in $\mathbb{H}^2\left( X , \mathcal{O}_X^\bullet \right)$, i.e. $\mu(c)=0$.
\end{proof}

\section{Deformations of a foliated invertible sheaf $\left( L, \nabla_L \right)$ under the trivial foliated deformation}

\begin{definition}
Let $\left(L,\nabla_L\right)$ be a foliated invertible sheaf on a foliated nonsingular  variety $\left(X, T_{\mathcal{F}_0}\right)$ with $T_{\mathcal{F}_0}$ locally free. An infinitesimal deformation of a foliated invertible sheaf $\left(L, \nabla_L\right)$ over $A\in \bold{Art}$ consists of the trivial foliated deformation $\left(X\times_{\textnormal{Spec}(k)} A,T_{\mathcal{F}_0}\right)$ and a $T_{\mathcal{F}_0}$-invertible sheaf $\left(\mathcal{L}, \nabla_\mathcal{L}\right)$ over $A$ on $\left(X\times_{\textnormal{Spec}(k)} A, T_{\mathcal{F}_0}\right)$ such that $\left(L, \nabla_L\right)= \left(\mathcal{L}, \nabla_\mathcal{L}\right)|_{\left(X, T_{\mathcal{F}_0}\right)}$. Two infinitesimal deformations $\left(\mathcal{L}, \nabla_\mathcal{L}\right)$ and $\left(\mathcal{L}', \nabla_{\mathcal{L}'}\right)$ of $\left( L, \nabla_L \right)$ over $A$ are called isomorphic if there is an isomorphism $\left( \mathcal{L}, \nabla_\mathcal{L} \right)\cong \left(  \mathcal{L}', \nabla_{\mathcal{L}'}\right)$
as foliated $\mathcal{O}_{X\times \textnormal{Spec}(A)}$-modules inducing the identity on $\left( L, \nabla_L \right)$. Then we can define a functor of Artin ring
\begin{align*}
\textnormal{Def}_{\left( L, \nabla_L \right)} : \bold{Art} &\to  \textnormal{(Sets)}\\
 A &\mapsto \left\{\textnormal{infinitesimal deformations of $\left( L, \nabla_L\right)$ over $A$}   \right\}/\textnormal{isomorphisms}
\end{align*}
When $A=k[\epsilon]$, we speak of a first-order deformation of $\left( L, \nabla_L \right)$.
\end{definition}

\begin{proposition}\label{mt5}
Let $\left(X, T_{\mathcal{F}_0}\right)$ be a foliated nonsingular variety with $T_{\mathcal{F}_0}$ locally free, and $\left( L, \nabla_L \right)$ be a foliated invertible sheaf on $\left( X, T_{\mathcal{F}_0} \right)$. Then
\begin{enumerate}
\item There is a $1-1$ correspondence 
\begin{align*}
\kappa:\textnormal{Def}_{\left(L, \nabla_L\right)}(k[\epsilon])=\{\textnormal{isomorphism classes of first-order deformations of $(L, \nabla_L)$} \}\cong  \mathbb{H}^1\left(X, \mathcal{O}_X^{\bullet}\right)
\end{align*}
\item Let $\eta=\left(\mathcal{L}, \nabla_\mathcal{L}\right)$ be an infinitesimal deformation of $\left(\mathcal{L}, \nabla_{\mathcal{L}}\right)$ of $\left( L, \nabla_L \right)$ over $A\in \bold{Art}$. Then, to every small extension $e : 0 \to (t) \to \tilde{A} \to A \to 0$ in $\bold{Art}$, we can associate an element $o_\eta(e) \in \mathbb{H}^2 \left(X, \mathcal{O}_X^\bullet\right)$ called the obstruction lifting of $\eta$ to $\tilde{A}$, which is $0$ if and only if a lifting of $\eta$ exists.
\end{enumerate}
\end{proposition}

\begin{proof}
Let $\mathcal{U}=\left\{U_i\right\}$ be an affine open covering such that $\Gamma\left(U_i, T_{\mathcal{F}_0}\right)$ is generated by $T_{0i}^1,..., T_{0i}^p\in \Gamma\left(U_i, T_X\right)$ with $T_{0i}^\alpha= \sum_{\beta=1}^p r_{0ij}^{\alpha\beta} T_{0j}^\beta$ for some $r_{0ij}^{\alpha\beta}\in \Gamma\left( U_{ij}, \mathcal{O}_X \right),\alpha=1,...,p$ and $\left[ T_{0i}^\alpha ,T_{0i}^\beta\right]= \sum_{\gamma=1}^p g_{0i\alpha\beta}^\gamma T_{0i}^\gamma$ for some $g_{0i\alpha\beta}^\gamma\in \Gamma\left( U_i, \mathcal{O}_X \right),\alpha, \beta=1,...,p$, and  $\left(L,\nabla_L \right)$ is given by a system of transition functions $\{f_{ij}\}\in C^1\left(\mathcal{U}, \mathcal{O}_X^* \right)$ and $\{\phi_i\}\in C^0\left(\mathcal{U}, \mathscr{H}om_{\mathcal{O}_X}\left(T_{\mathcal{F}_0}, \mathcal{O}_X \right) \right)$ such that $f_{ij}f_{jk}=f_{ik}$, $\left[T_{0i}^\alpha, \phi_i\left(T_{0i}^\beta\right)   \right]  -\left[ T_{0i}^\beta, \phi_i\left(T_{0i}^\alpha\right) \right] - \phi_i\left(\left[ T_{0i}^\alpha, T_{0i}^\beta\right]\right)=0$ and $\phi_j\left(T_{0i}^\alpha\right)- \phi_i\left(T_{0i}^\alpha\right)+\left[T_{0i}^\alpha, \log f_{ij} \right]=0$. Then a first-order deformation $\left(\mathcal{L}, \nabla_{\mathcal{L}}\right)$ of $\left(L, \nabla_L\right)$ over $k\left[\epsilon\right]$ is given by the transition functions $\left\{ F_{ij}=f_{ij}+ \epsilon g_{ij}   \right\}\in C^0\left(\mathcal{U}, \mathcal{O}_{X\times \textnormal{Spec}(k[\epsilon])}^* \right)$ and $\left\{ \Phi_i= \phi_i+ \epsilon \psi_i   \right\} \in C^0\left(\mathcal{U}, \mathscr{H}om_{\mathcal{O}_{X\times \textnormal{Spec}\left(k[\epsilon]\right)}} \left( T_{\mathcal{F}_0}\otimes_\mathbb{C} k[\epsilon], \mathcal{O}_{X\times \textnormal{Spec}(k[\epsilon])} \right) \right)=C^0\left(\mathcal{U}, \mathscr{H}om_{\mathcal{O}_X}\left( T_{\mathcal{F}_0}, \mathcal{O}_X \right)\otimes k[\epsilon]\right)$ such that
{\small{\begin{align}
&F_{ij}F_{jk}=F_{ik}  \Longrightarrow \left(f_{ij}+\epsilon g_{ij} \right)\left(f_{jk}+ \epsilon g_{jk} \right)=f_{ik}+\epsilon g_{ik} \Longrightarrow  \frac{g_{ij}}{f_{ij}}+\frac{g_{jk}}{f_{jk}}=\frac{g_{ik}}{f_{ik}} \label{m1}\\
&\left[ T_{0i}^\alpha, \left(\phi_i+ \epsilon \psi_i\right)\left(T_{0i}^\beta\right) \right] -\left[ T_{0i}^\beta, \left( \phi_i+ \epsilon \psi_i\right)\left(T_{0i}^\alpha\right) \right] - \left(\phi_i+\epsilon \psi_i\right)\left(\left[ T_{0i}^\alpha, T_{0i}^\beta\right] \right)=0 \Longrightarrow \left[ T_{0i}^\alpha, \psi_i\left(T_{0i}^\beta\right)\right] - \left[ T_{0i}^\beta, \psi\left(T_{0i}^\alpha \right)  \right]- \psi_i\left(\left[ T_{0i}^\alpha, T_{0i}^\beta\right] \right)=0 \label{m2} \\
&\left(\phi_j+ \epsilon \psi_j \right)(T_{0i}^\alpha)- \left( \phi_i+ \epsilon \psi_i \right)\left(T_{0i}^\alpha\right)+ \left[ T_{0i}^\alpha, \log F_{ij} \right]=0 \Longrightarrow \left(\phi_j+ \epsilon \psi_j \right)\left(T_{0i}^\alpha\right)- \left( \phi_i+ \epsilon \psi_i \right)\left(T_{0i}^\alpha\right)+ \frac{f_{ij}-\epsilon g_{ij}}{f_{ij}^2} \left[ T_{0i}^\alpha, f_{ij}+\epsilon g_{ij} \right]=0 \label{m3}\\
&\Longrightarrow \psi_j\left(T_{0i}^\alpha\right)- \psi_i \left(T_{0i}^\alpha \right) - \frac{g_{ij}}{f_{ij}^2}\left[ T_{0i}^\alpha, f_{ij}\right] +  \frac{1}{f_{ij}}\left[ T_{0i}^\alpha, g_{ij}\right] \Longrightarrow \psi_j\left(T_{0i}^\alpha \right)-\psi_i \left(T_{0i}^\alpha \right)+\left[ T_{0i}^\alpha, \frac{g_{ij}}{f_{ij}}\right] = 0   \notag
\end{align}}}
 Then $(\ref{m1}),(\ref{m2})$ and $(\ref{m3})$ implies that $\left(\left\{\frac{g_{ij}}{f_{ij}} \right\}, \left\{ \psi_i \right\} \right)\in C^1\left( \mathcal{U}, \mathcal{O}_X \right) \bigoplus C^0\left( \mathcal{U}, \mathscr{H}om_{\mathcal{O}_X}\left( T_{\mathcal{F}_0}, \mathcal{O}_X \right) \right)$ define an element of $\mathbb{H}^1\left( X, \mathcal{O}_X^\bullet \right)$ in the following \v Cech resolution
\begin{center}
$\begin{CD}
\cdots \\
@A\nabla_0^2  AA\\
C^0\left( \mathcal{U}, \mathscr{H}om_{\mathcal{O}_X}\left(  \bigwedge^2 T_{\mathcal{F}_0}, \mathcal{O}_X \right) \right) @>-\delta>> \cdots \\
@A\nabla_0^1 AA @A\nabla_0^1AA \\
C^0\left(\mathcal{U}, \mathscr{H}om_{\mathcal{O}_X}\left( T_{\mathcal{F}_0}, \mathcal{O}_X \right) \right) @>\delta>> C^1\left( \mathcal{U}, \mathscr{H}om_{\mathcal{O}_X}\left( T_{\mathcal{F}_0}, \mathcal{O}_X \right)\right) @>-\delta>>\cdots \\
@A\nabla_0^0 AA @A\nabla_0^0AA @A\nabla_0^0AA \\
C^0\left(\mathcal{U}, \mathcal{O}_X\right) @>-\delta>> C^1\left(\mathcal{U}, \mathcal{O}_X \right) @>\delta>> C^2 \left(\mathcal{U}, \mathcal{O}_X\right) @>-\delta>> \cdots
\end{CD}$
\end{center}

Given two equivalent first-order deformations $(\mathcal{L}, \nabla_\mathcal{L})$ and $(\mathcal{L}', \nabla_{\mathcal{L}'})$ of $(L, \nabla_L)$ over $k[\epsilon]$ which are represented by $\left( \left\{ \phi_i + \epsilon \psi_i \right\}, \left\{ f_{ij} + \epsilon g_{ij} \right\} \right), \left( \left\{\phi_i+ \epsilon \psi_i' \right\}, \left\{ f_{ij} + \epsilon g_{ij}'\right\}  \right)$ respectively, so that we have a $\left\{a_i\right\}\in C^0\left(\mathcal{U}, \mathcal{O}_X\right)$ such that $\left(1+ \epsilon a_i \right)\left( f_{ij} + \epsilon g_{ij} \right)=\left( f_{ij} + \epsilon g_{ij}' \right)\left( 1+ \epsilon a_j\right)$, equivalently $a_i- a_j= \frac{g_{ij}'}{f_{ij}}- \frac{g_{ij}}{f_{ij}}$. On the other hand, since multiplication by $1+\epsilon a_i$ is a foliated $\mathcal{O}_X$-module homomorphism, we have $\left(\phi_i + \epsilon \psi_i \right)(T) - \left( \phi_i + \epsilon \psi_i'\right)(T) + \left[ T, \log \left( 1+ \epsilon a_i \right) \right]=0$ for $T\in \Gamma\left( U_i, T_{\mathcal{F}_0} \right)$, so that $\psi_i(T)- \psi_i'(T) + \left[ T, a_i \right]=0$. Hence $\left( \left\{ \frac{g_{ij}}{f_{ij}} \right\}, \left\{ \psi_i \right\}  \right)$ and $\left( \left\{ \frac{g_{ij}'}{f_{ij}} \right\} , \left\{ \psi_i' \right\} \right)$ are cohomologous. 

We define the inverse map. Given an element in $\mathbb{H}^1\left( X, \mathcal{O}_X^\bullet \right)$, we represent it by a \v Cech $1$-cocycle for the affine open covering $\mathcal{U}$ of $X$ satisfying $(\ref{m1})-(\ref{m3})$. By reversing the above process, we obtain a first-order deformation of $\left( L, \nabla_L \right)$.

Next we identify obstructions. Let $e: 0 \to (t)\to \tilde{A}\to A\to 0$ be a small extension in $\bold{Art}$ and $\eta=\left(\mathcal{L}, \nabla_\mathcal{L}\right)$ be an infinitesimal deformation of $\left(L, \nabla_L\right)$ over $\textnormal{Spec}(A)$. Let $\left(\mathcal{L},\nabla_\mathcal{L}\right)$ be represented by $\{F_{ij}\}$, where $F_{ij} \in \Gamma\left(U_{ij}, \mathcal{O}_{X\times \textnormal{Spec}(A)}^*\right)$ and $\{\Phi_i\}$, where $\Phi_i\in \Gamma\left(U_i,  \mathscr{H}om_{\mathcal{O}_X}\left(T_{\mathcal{F}_0}, \mathcal{O}_X   \right)\right)\otimes_k A$. In order to see if a lifting $\tilde{\eta}$ of $\eta$ exists, we choose an arbitrary collection $\left\{ \tilde{F}_{ij}\right\}$, where $\tilde{F}_{ij}\in \Gamma\left( U_i, \mathcal{O}_{X\times \textnormal{Spec}(\tilde{A})}^* \right)$ which restricts to $F_{ij}$ on $U_{ij}\times \textnormal{Spec}(A)$, and $\left\{\tilde{\Phi}_i\right\}$, where $\tilde{\Phi}_i\in \Gamma\left( U_i, \mathscr{H}om_{\mathcal{O}_X}\left( T_{\mathcal{F}_0}, \mathcal{O}_X \right)\right)\otimes \tilde{A} $ which restricts to $\Phi_i$. Then $\tilde{F}_{ij}\tilde{F}_{jk}\tilde{F}_{ik}^{-1}= 1+ t h_{ijk}$ for some $h_{ijk}\in \Gamma\left(U_{ijk}, \mathcal{O}_X\right)$, and 
\begin{align*}
\left[T_{0i}^\alpha,  \tilde{\Phi}_i \left(T_{0i}^\beta\right)\right]-\left[ T_{0i}^\beta, \tilde{\Phi}_i \left(T_{0i}^\alpha \right) \right]-\sum_{\gamma=1}^p g_{0i\alpha\beta}^\gamma \tilde{\Phi}_i \left(T_{0i}^\gamma\right)= t S_i^{\alpha\beta},\,\,\,\,\,\,\,\,\text{for some $S_i^{\alpha\beta}\in \Gamma\left(U_i, \mathcal{O}_X\right)$}
\end{align*}
\begin{align*}
\tilde{\Phi}_j \left(T_{0i}^\alpha \right)-\tilde{\Phi}_i \left(T_{0i}^\alpha \right) + \left[T_{0i}^\alpha, \log \tilde{F}_{ij} \right]= t Q_{ij}^\alpha,\,\,\,\,\,\,\,\,\,\text{for some $Q_{ij}^\alpha\in \Gamma\left(U_i, \mathcal{O}_X \right)$}
\end{align*}
We define $S_i\in \Gamma\left( U_i, \mathscr{H}om_{\mathcal{O}_X}\left( \bigwedge^2  T_{\mathcal{F}_0}, \mathcal{O}_X \right) \right)$ by
\begin{align*}
S_i:\Gamma\left(U_i, \bigwedge^2 T_{\mathcal{F}_0}\right)\to \Gamma\left(U_i, \mathcal{O}_X\right) \\
                                   T_{0i}^\alpha \wedge T_{0i}^\beta \mapsto S_i^{\alpha\beta}
\end{align*}
and linearly extends to $\Gamma\left( U_i, \bigwedge^2 T_{\mathcal{F}_0} \right)$, and we define $Q_{ij} \in \Gamma\left(U_{ij}, \mathscr{H}om_{\mathcal{O}_X}\left( T_{\mathcal{F}_0}, \mathcal{O}_X \right) \right)$ by
\begin{align*}
Q_{ij}:\Gamma\left(U_{ij}, T_{\mathcal{F}_0}\right)&\to \Gamma\left(U_i, \mathcal{O}_X\right)\\
                         T_{0i}^\alpha &\mapsto Q_{ij}^\alpha
\end{align*}
and linearly extends to $\Gamma\left(U_{ij}, T_{\mathcal{F}_0} \right)$. Then we claim that $\left( \left\{S_i\right\}, \left\{Q_{ij}\right\}, \left\{h_{ijk} \right\} \right)\in  C^0\left(\mathcal{U}, \mathscr{H}om_{\mathcal{O}_X}\left(\bigwedge^2 T_{\mathcal{F}_0}, \mathcal{O}_X \right) \right) $ $\bigoplus C^1\left(\mathcal{U}, \mathscr{H}om_{\mathcal{O}_X}\left( T_{\mathcal{F}_0}, \mathcal{O}_X \right) \right)\bigoplus C^2\left(\mathcal{U}, \mathcal{O}_X \right)$ defines a $2$-cocycle in the above \v Cech resolution of $\mathcal{O}_X^\bullet$. In fact, first we recall from Part II that
\begin{align}\label{iv5}
\sum_{\delta=1}^p g_{0i\alpha \gamma}^\delta g_{0i\delta\beta}^\xi- T_{0i}^\beta\left( g_{0i\alpha\gamma}^\xi \right) + \sum_{\delta=1}^p g_{i\beta \gamma}^\delta g_{0i\alpha \delta}^\xi + T_{0i}^\alpha \left(g_{i\beta \gamma}^\xi \right) - \sum_{\delta=1}^p g_{0i\alpha\beta}^\delta g_{0i\delta \gamma}^\xi + T_{0i}^\gamma \left( g_{0i\alpha\beta}^\xi\right)=0
\end{align}
Then from $(\ref{iv5})$ we have
{\small{\begin{align*}
&t\nabla_0^2\left(S_i\right)\left(T_{0i}^\alpha \wedge T_{0i}^\beta\wedge T_{0i}^\gamma \right)\\
&=\left[ T_{0i}^\alpha, t S_i^{\beta \gamma}\right]- \left[ T_{0i}^\beta, t S_i^{\alpha \gamma} \right] + \left[ T_{0i}^\gamma, t S_i^{\alpha\beta}\right] - t S_i\left(\left[T_{0i}^\alpha, T_{0i}^\beta \right], T_{0i}^\gamma \right) + t S_i\left( \left[ T_{0i}^\alpha, T_{0i}^\gamma\right], T_{0i}^\beta \right) - t S_i\left(\left[T_{0i}^\beta, T_{0i}^\gamma \right], T_{0i}^\alpha \right)\\
&=\left[ T_{0i}^\alpha, t S_i^{\beta \gamma}\right] - \left[ T_{0i}^\beta, t S_i^{\alpha \gamma}    \right] +\left[ T_{0i}^\gamma, tS_i^{\alpha\beta}\right] - \sum_{\xi=1}^p g_{0i\alpha \beta}^\xi t S_i^{\xi \gamma} + \sum_{\xi=1}^p g_{0i\alpha \gamma}^\xi t S_i^{\xi \beta}- \sum_{\xi=1}^p g_{0i\beta \gamma} S_i^{\xi \alpha}\\
&= \left[ T_{0i}^\alpha, \left[T_{0i}^\beta,  \tilde{\Phi}_i\left(T_{0i}^\gamma\right)\right]-\left[ T_{0i}^\gamma, \tilde{\Phi}_i \left(T_{0i}^\beta\right) \right]-\sum_{\xi=1}^p g_{0i\beta\gamma}^\xi \tilde{\Phi}_i\left(T_{0i}^\xi\right) \right] -\left[ T_{0i}^\beta, \left[T_{0i}^\alpha,  \tilde{\Phi}_i\left(T_{0i}^\gamma\right)\right]-\left[ T_{0i}^\gamma, \tilde{\Phi}_i\left(T_{0i}^\alpha\right) \right]-\sum_{\xi=1}^p g_{0i\alpha\gamma}^\xi \tilde{\Phi}_i\left(T_{0i}^\xi\right)\right]\\
&+ \left[ T_{0i}^\gamma, \left[T_{0i}^\alpha,  \tilde{\Phi}_i \left(T_{0i}^\beta\right)\right]-\left[ T_{0i}^\beta, \tilde{\Phi}_i \left(T_{0i}^\alpha \right) \right]-\sum_{\xi=1}^p g_{0i\alpha\beta}^\xi \tilde{\Phi}_i \left(T_{0i}^\xi \right)\right] - \sum_{\xi=1}^p g_{0i\alpha\beta}^\xi \left(\left[T_{0i}^\xi,  \tilde{\Phi}_i \left(T_{0i}^\gamma\right)\right]-\left[ T_{0i}^\gamma, \tilde{\Phi}_i\left(T_{0i}^\xi\right) \right]-\sum_{\delta=1}^p g_{0i\xi\gamma}^\delta \tilde{\Phi}_i\left(T_{0i}^\delta\right) \right)\\
&+ \sum_{\xi=1}^p g_{0i\alpha \gamma}^\xi \left(\left[T_{0i}^\xi,  \tilde{\Phi}_i \left(T_{0i}^\beta\right)\right]-\left[ T_{0i}^\beta, \tilde{\Phi}_i \left(T_{0i}^\xi \right) \right]-\sum_{\delta=1}^p g_{0i\xi\beta}^\delta \tilde{\Phi}_i\left(T_{0i}^\delta\right) \right) - \sum_{\xi=1}^p g_{0i\beta\gamma}^\xi\left(\left[T_{0i}^\xi,  \tilde{\Phi}_i \left(T_{0i}^\alpha\right)\right]-\left[ T_{0i}^\alpha, \tilde{\Phi}_i \left(T_{0i}^\xi \right) \right]-\sum_{\delta=1}^p g_{0i\xi\alpha}^\delta \tilde{\Phi}_i \left(T_{0i}^\delta\right) \right)\\
&=- \sum_{\xi=1}^p T_{0i}^\alpha \left( g_{0i\beta \gamma}^\xi \right) \tilde{\Phi}_i \left(T_{0i}^\xi\right) +\sum_{\xi=1}^p T_{0i}^\beta\left( g_{0i\alpha\gamma}^\xi \right) \tilde{\Phi}_i \left(T_{0i}^\xi \right) - \sum_{\xi=1}^p T_{0i}^\gamma\left( g_{0i\alpha\beta}^\xi \right) \tilde{\Phi}_i\left(T_{0i}^\xi \right) \\ 
&+ \sum_{\xi, \delta=1}^p g_{0i\alpha\beta}^\delta g_{0i\delta \gamma}^\xi \tilde{\Phi}_i\left(T_{0i}^\xi\right) - \sum_{\xi, \delta=1}^p g_{0i\alpha \gamma}^\delta g_{0i\delta \beta}^\xi \tilde{\Phi}_i\left(T_{0i}^\xi\right) + \sum_{\xi, \delta=1}^p g_{0i\beta\gamma}^\delta g_{0i\delta \alpha}^\xi \tilde{\Phi}_i \left(T_{0i}^\xi \right)=0
\end{align*}}}
which implies $\nabla_0^2\left(\left\{S_i\right\}\right)=0$. Next we recall from Part II that
\begin{align}\label{mt1}
\sum_{\eta,\gamma=1}^p r_{0ij}^{\alpha\eta} r_{0ij}^{\beta\gamma} g_{0j\eta\gamma}^\xi + T_{0i}^\alpha\left(r_{0ij}^{\beta\xi}\right)- T_{0i}^\beta \left(r_{0ij}^{\alpha \xi}\right)- \sum_{\gamma=1}^p g_{0i\alpha\beta}^\gamma r_{0ij}^{\gamma\xi}=0
\end{align}
Then we have from $(\ref{mt1})$
{\small{\begin{align*}
&t\left(S_j- S_i \right)\left(T_{0i}^\alpha\wedge T_{0i}^\beta\right)\\
&= \sum_{\sigma, \eta=1}^q r_{0ij}^{\alpha\sigma}r_{0ij}^{\beta \eta}\left( \left[ T_{0j}^{\sigma} ,  \tilde{\Phi}_j\left(  T_{0j}^\eta\right) \right] - \left[ T_{0j}^\eta, \tilde{\Phi}_j \left(T_{0j}^\sigma \right) \right]  - \sum_{\xi=1}^p g_{0j\sigma\delta}^\xi \tilde{\Phi}_j\left(T_{0j}^\xi\right) \right) - \left(\left[ T_{0i}^\alpha, \tilde{\Phi}_i \left(T_{0i}^\beta\right) \right]  - \left[ T_{0i}^\beta, \tilde{\Phi}_i \left(T_{0i}^\alpha\right)  \right] - \sum_{\gamma=1}^p g_{0i\alpha\beta}^\gamma \tilde{\Phi}_i \left( T_{0i}^\gamma\right) \right)\\
&=\left[ T_{0i}^\alpha, \tilde{\Phi}_j\left(T_{0i}^\beta\right) \right] - \sum_{\eta=1}^p T_{0i}^\alpha\left(r_{0ij}^{\beta\eta}\right) \tilde{\Phi}_j\left(T_{0j}^\eta\right) - \left[ T_{0i}^\beta, \tilde{\Phi}_j \left(T_{0i}^\alpha\right)\right]+ \sum_{\sigma=1}^p T_{0i}^\beta\left(r_{0ij}^{\alpha \sigma} \right) \tilde{\Phi}_j\left(T_{0j}^\sigma\right) - \sum_{\sigma,\eta,\xi=1}^p r_{0ij}^{\alpha \sigma} r_{0ij}^{\beta \eta} g_{0j\sigma \delta}^\xi \tilde{\Phi}_j\left(T_{0j}^\xi\right) \\
&-\left[ T_{0i}^\alpha, \tilde{\Phi}_i \left(T_{0i}^\beta \right) \right]  + \left[ T_{0i}^\beta, \tilde{\Phi}_i\left(T_{0i}^\alpha\right)  \right] + \sum_{\gamma=1}^p g_{0i\alpha\beta}^\gamma \tilde{\Phi}_i \left( T_{0i}^\gamma\right) \\
&= \left[ T_{0i}^\alpha, \tilde{\Phi}_j\left(T_{0i}^\beta\right)- \tilde{\Phi}_i\left(T_{0i}^\beta\right) \right] -\left[ T_{0i}^\beta, \tilde{\Phi}_j\left(T_{0i}^\alpha\right)- \tilde{\Phi}_j \left(T_{0i}^\alpha\right)\right] - \sum_{\gamma=1}^p g_{0i\alpha\beta}^\gamma \tilde{\Phi}_j \left(T_{0i}^\gamma\right)+ \sum_{\gamma=1}^p g_{0i\alpha\beta}^\gamma \tilde{\Phi}_i\left(T_{0i}^\gamma\right)\\
& = \left[ T_{0i}^\alpha, t Q_{ij}^\beta- \left[ T_{0i}^\beta, \log \tilde{F}_{ij}\right] \right] - \left[ T_{0i}^\beta, t Q_{ij}^\alpha - \left[ T_{0i}^\alpha, \log \tilde{F}_{ij}\right]  \right] - \sum_{\gamma=1}^p g_{0i\alpha\beta}^\gamma \tilde{\Phi}_j\left(T_{0i}^\gamma\right)+ \sum_{\gamma=1}^p g_{0i\alpha\beta}^\gamma \tilde{\Phi}_i\left(T_{0i}^\gamma\right)\\
&= t\left[ T_{0i}^\alpha,  Q_{ij}^\beta \right] - t \left[ T_{0i}^\beta, Q_{ij}^\alpha \right] -  \sum_{\gamma=1}^p g_{0i\alpha\beta}^\gamma \left[T_{0i}^\gamma, \log \tilde{F}_{ij} \right] - \sum_{\gamma=1}^p g_{0i\alpha\beta}^\gamma \tilde{\Phi}_j\left(T_{0i}^\gamma\right)+ \sum_{\gamma=1}^p g_{0i\alpha\beta}^\gamma \tilde{\Phi}_i \left(T_{0i}^\gamma\right) \\
&=t \left( \left[ T_{0i}^\alpha, Q_{ij}^\beta \right] - \left[ T_{0i}^\beta, Q_{ij}^\alpha \right] - \sum_{\gamma=1}^p g_{0i\alpha\beta}^\gamma Q_{ij}^\gamma   \right) = t \nabla_0^1\left(Q_{ij}\right)\left(T_{0i}^\alpha \wedge T_{0i}^\beta\right)
\end{align*}}}
which implies that $-\delta \left( \left\{S_i \right\} \right)+ \nabla_0^1\left(\left\{Q_{ij} \right\} \right)=0$. We note that
\begin{align*}
&t(Q_{ij} - Q_{ik}+ Q_{jk})\left(T_{0i}^\alpha\right)\\
&=\tilde{\Phi}_j \left(T_{0i}^\alpha\right)- \tilde{\Phi}_i\left(T_{0i}^\alpha\right) + \left[ T_{0i}^\alpha, \log \tilde{F}_{ij} \right] -\tilde{\Phi}_k \left(T_{0i}^\alpha\right)+ \tilde{\Phi}_i\left(T_{0i}^\alpha \right) - \left[ T_{0i}^\alpha, \log \tilde{F}_{ik} \right] + \tilde{\Phi}_k\left(T_{0i}^\alpha\right)- \tilde{\Phi}_j\left(T_{0i}^\alpha\right) + \left[ T_{0i}^\alpha, \log \tilde{F}_{jk} \right]\\
&=\left[ T_{0i}^\alpha, \log \left(1+ t h_{ijk} \right)\right]= \left(1-t h_{ijk}\right)\left[ T_{0i}^\alpha, 1+ t h_{ijk} \right]= t\left[ T_{0i}^\alpha, h_{ijk}\right]
\end{align*}
which implies $-\delta\left(\left\{Q_{ij}\right\}\right)+ \nabla_0^0\left(\left\{h_{ijk}\right\}\right)=0$. We also have $-\delta\left(\left\{h_{ijk}\right\}\right)=0$.

Let $\left\{ \tilde{F}_{ij}'\right\}, \left\{ \tilde{\Phi}_i'\right\}$ be another arbitrary collection inducing $\left\{F_{ij}\right\}, \left\{\Phi_i\right\}$. Then we claim that the $2$-cocycle $\beta:=\left( \left\{S_i' \right\}, \left\{Q_{ij}' \right\}, \left\{h_{ijk}' \right\} \right)$ associated with $\left( \left\{\tilde{F}_{ij}' \right\}, \left\{\tilde{\Phi}'_i \right\}\right)$ is cohomologous to the $2$-cocycle $\alpha=\left( \left\{ S_i  \right\}, \left\{ Q_{ij} \right\} , \left\{ h_{ijk} \right\} \right)$ associated with $\left(\left\{ \tilde{F}_{ij}\right\},\left\{  \tilde{\Phi}_i \right\} \right)$. We have $\tilde{F}_{ij}'=\tilde{F}_{ij}+ t F_{ij}'$ for some $F_{ij}'\in \Gamma(U_{ij}, \mathcal{O}_X)$ and $\tilde{\Phi}_i'(T_{0i}^\alpha)=\tilde{\Phi}_i (T_{0i}^\alpha)+ t Q_i'^\alpha$ for some $Q_i'^\alpha\in \Gamma\left( U_i, \mathcal{O}_X \right)$. We define  $\Phi_i'\in \Gamma\left(U_i, \mathscr{H}om_{\mathcal{O}_X}\left( T_{\mathcal{F}_0}, \mathcal{O}_X \right)\right)$ by
\begin{align*}
\Phi_i':\Gamma\left(U_i, T_{\mathcal{F}_0}\right)&\to \Gamma\left(U_i, \mathcal{O}_X\right)\\
                      T_{0i}^\alpha &\mapsto Q_i'^\alpha
\end{align*}
and linearly extends to $\Gamma\left( U_i, T_{\mathcal{F}_0} \right)$. Then we have
\begin{align}
t S_i'^{\alpha\beta} &= \left[ T_{0i}^\alpha, \tilde{\Phi}_i' \left(T_{0i}^\beta\right)    \right] - \left[ T_{0i}^\beta, \tilde{\Phi}_i' \left(T_{0i}^\alpha\right) \right]  - \sum_{\gamma=1}^p g_{0i\alpha\beta}^\gamma \tilde{\Phi}_i'^\gamma\left(T_{0i}^\alpha\right) \\
 &=\left[ T_{0i}^\alpha, \tilde{\Phi}_i \left(T_{0i}^\beta \right)  +t Q_i'^\beta \right] -\left[ T_{0i}^\beta, \tilde{\Phi}_i \left(T_{0i}^\alpha \right) + t Q_i'^\alpha    \right] - \sum_{\gamma=1}^p g_{0i\alpha\beta}^\gamma \left(  \tilde{\Phi}_i^\gamma \left( T_{0i}^\alpha \right) + t Q_i'^\gamma    \right)\notag \\
 &= tS_i^{\alpha\beta} + t \nabla_0^1\left(\Phi_i' \right)\left(T_{0i}^\alpha\wedge T_{0i}^\beta\right)\notag
\end{align}
\begin{align}
tQ_{ij}'^\alpha &= \tilde{\Phi}'_j\left(T_{0i}^\alpha\right)- \tilde{\Phi}'_i\left(T_{0i}^\alpha\right)+ \left[T_{0i}^\alpha, \log \tilde{F}_{ij}' \right] \\
                       &=\left( \tilde{\Phi}_j + t\Phi_j' \right)\left(T_{0i}^\alpha\right) -\left( \tilde{\Phi}_i + t\Phi_i' \right)\left(T_{0i}^\alpha\right) +\left[ T_{0i}^\alpha, \log \left(\tilde{F}_{ij}+ tF_{ij}' \right) \right] \notag\\
                       &=\left( \tilde{\Phi}_j + t\Phi_j' \right)\left(T_{0i}^\alpha\right) -\left( \tilde{\Phi}_i + t\Phi_i' \right)\left(T_{0i}^\alpha\right) + \frac{\tilde{F}_{ij}-t F_{ij}'}{\tilde{F}_{ij}^2}\left[T_{0i}^\alpha, \tilde{F}_{ij}+ t F_{ij}'  \right] \notag \\
                       &=t Q_{ij}^\alpha + t \left( \Phi_j'\left( T_{0i}^\alpha \right)- \Phi_i'
                       \left( T_{0i}^\alpha \right) +\left[ T_{0i}^\alpha, \frac{F_{ij}'}{f_{ij}}\right] \right) \notag
\end{align}
\begin{align}
1+ t h_{ijk}'&= \tilde{F}_{ij}'\tilde{F}_{jk}'\tilde{F}_{ik}^{-1}= \left( \tilde{F}_{ij} + t F_{ij}'\right)\left(\tilde{F}_{jk} + t F_{jk}' \right)\left(\tilde{F}_{ik} + t F_{ik}' \right)^{-1}\\
&= \left( \tilde{F}_{ij} + t F_{ij}'\right)\left(\tilde{F}_{jk} + t F_{jk}' \right)\frac{\tilde{F}_{ik} - t F_{ik}' }{\tilde{F}_{ik}^2} = 1+ t h_{ijk} + t F_{ij}' f_{jk}f_{ki}+ t f_{ij}  F_{jk}' f_{ki} - t f_{ij}f_{jk} \frac{F_{ik}'}{f_{ik}^2}\notag\\
&= 1 + t h_{ijk}+ t \left( \frac{F_{ij}'}{f_{ij}} - \frac{F_{ik}'}{f_{ik}} + \frac{F_{jk}'}{f_{jk}} \right) \notag
\end{align}

This proves that $\alpha$ is cohomologous to $\beta$. So given a small extension $e:0\to (t) \to \tilde{A}\to A \to 0$ and an infinitesimal deformation $\eta$ of $(L, \nabla_L)$ over $A$, we can associate an element $o_\eta(e):=$ the cohomology class of $\alpha\in \mathbb{H}^2\left( X, \mathcal{O}_X^\bullet \right)$. We note that $o_\eta(e)=0$ if and only if there exists a collection $\left\{ \tilde{F}_{ij} \right\}$ and $\left\{\tilde{\Phi}_i \right\}$ such that the associated cohomology class $\left( \left\{S_i \right\}, \left\{Q_{ij} \right\}, \left\{h_{ijk} \right\}\right)$ is $0$. This implies that there exists $\left\{\Psi_i \right\}\in C^0\left(\mathcal{U}, \mathscr{H}om_{\mathcal{O}_X}\left(T_{\mathcal{F}_0}, \mathcal{O}_X \right) \right)$ and $\left\{G_{ij} \right\}\in C^1\left(\mathcal{U}, \mathcal{O}_X \right)$ such that $\nabla_0^1\left(\Psi_i\right)=S_i$, $\delta\left( \left\{\Psi_i \right\} \right) + \nabla_0^0\left(\left\{G_{ij} \right\}\right)= \left\{Q_{ij} \right\}$, and $\delta \left(\left\{G_{ij}\right\}\right)= \left\{h_{ijk}\right\}$. Then
\begin{align*}
&t G_{ij}- tG_{ik}+ tG_{jk}= t h_{ijk}\\
\Longrightarrow &\left(\tilde{F}_{ij}- tf_{ij}G_{ij} \right)\left( \tilde{F}_{jk}- t f_{jk}G_{jk}\right)\left(\tilde{F}_{ik}- t f_{ik}G_{ik} \right)^{-1}= \left(\tilde{F}_{ij}- tf_{ij}G_{ij} \right)\left( \tilde{F}_{jk}- t f_{jk}G_{jk}\right)\left(\frac{1}{\tilde{F}_{ik}}+ t \frac{G_{ik}}{f_{ik}} \right) \\
&= 1+ th_{ijk} + t G_{ik} - tG_{ij}- t G_{jk} = 1
\end{align*}
\begin{align*}
&t\Psi_j \left(T_{0i}^\alpha \right)-t \Psi_i \left(T_{0i}^\alpha \right) + t\left[ T_{0i}^\alpha,  G_{ij}\right] =t Q_{ij}^\alpha=\tilde{\Phi}_j\left(T_{0i}^\alpha\right)- \tilde{\Phi}_i \left(T_{0i}^\alpha \right)+ \left[ T_{0i}^\alpha, \log \tilde{F}_{ij}\right] \\
\Longrightarrow 0&= \left(\tilde{\Phi}_j  - t\Psi_j\right) \left(T_{0i}^\alpha \right)  -\left( \tilde{\Phi}_i- t\Psi_i\right) \left(T_{0i}^\alpha \right) +\frac{1}{\tilde{F}_{ij}} \left[ T_{0i}^\alpha,  \tilde{F}_{ij} \right] -\frac{1}{\tilde{F}_{ij}}\left[ T_{0i}^\alpha,  t f_{ij}G_{ij}\right]+ t\frac{G_{ij}}{f_{ij}}\left[ T_{0i}^\alpha, f_{ij}\right]\\
&=  \left(\tilde{\Phi}_j  - t\Psi_j\right) \left(T_{0i}^\alpha\right)  -\left( \tilde{\Phi}_i- t\Psi_i\right) \left(T_{0i}^\alpha\right) +\frac{1}{\tilde{F}_{ij}- t f_{ij} G_{ij}} \left[ T_{0i}^\alpha,  \tilde{F}_{ij}- tf_{ij} G_{ij} \right] = 0
\end{align*}
\begin{align*}
&t\nabla_0^1\left(\Psi_i \right)\left(T_{0i}^\alpha \wedge T_{0i}^\beta \right)= \left[ T_{0i}^\alpha, t\Psi_i\left(T_{0i}^\beta \right)\right]- \left[ T_{0i}^\beta, t \Psi_i\left(T_{0i}^\alpha \right)\right]- t\Psi_i\left( \left[ T_{0i}^\alpha, T_{0i}^\beta\right] \right)\\
&=tS_i^{\alpha\beta}= \left[ T_{0i}^\alpha, \tilde{\Phi}_i\left(T_{0i}^\beta\right) \right] - \left[ T_{0i}^\beta, \tilde{\Phi}_i\left(T_{0i}^\alpha\right)  \right] - \tilde{\Phi}_i\left( \left[ T_{0i}^\alpha, T_{0i}^\beta\right] \right)\\
&\Longrightarrow \left[ T_{0i}^\alpha, \left( \tilde{\Phi}_i- t \Psi_i \right)\left(T_{0i}^\beta\right)\right] - \left[ T_{0i}^\beta, \left( \tilde{\Phi}_i- t\Psi_i \right)\left(T_{0i}^\alpha\right) \right]- \left( \tilde{\Phi}_i- t\Psi_i \right) \left( \left[ T_{0i}^\alpha, T_{0i}^\beta\right] \right) =0
\end{align*}
Hence $\left\{ \tilde{F}_{ij}- tf_{ij}G_{ij}\right\}, \left\{ \tilde{\Phi}_i - t\Psi_i \right\}$ defines a lifting of $\eta$. This completes the proof of Proposition \ref{mt5}.

\end{proof}

\begin{proposition}\label{iv3}
Let $e:0\to (t)\to \tilde{A} \xrightarrow{\mu} A \to 0$ be a small extension in $\bold{Art}$. Let $p:=\textnormal{Def}_{\left(L, \nabla_L \right)}\left( \mu\right): \textnormal{Def}_{\left(L, \nabla_L \right)}\left( \tilde{A} \right) \to \textnormal{Def}_{\left( L, \nabla_L \right)}\left( A \right)$. Then given $\eta=\left( \mathcal{L}, \nabla_{\mathcal{L}} \right)\in \textnormal{Def}_{\left( L, \nabla_L \right)}\left( A \right)$, there is a transitive action of $\mathbb{H}^1\left( X, \mathcal{O}_X^\bullet \right)$ on $p^{-1}(\eta)$. Moreover, if $\mathbb{H}^0\left(X\times \textnormal{Spec}\left(\tilde{A} \right) , \mathcal{O}_{X\times \textnormal{Spec}\left( \tilde{A} \right)}^{*\bullet} \right)\to \mathbb{H}^0\left( X\times \textnormal{Spec}(A), \mathcal{O}_{X\times \textnormal{Spec}(A)}^{*\bullet} \right)$ is surjective, the action is free.
\end{proposition}

\begin{proof}
We will define a map $G:\mathbb{H}^1\left( X , \mathcal{O}_X^\bullet \right) \times p^{-1}(\eta) \to p^{-1}(\eta)$. Let $\tilde{\eta}= \left( \tilde{\mathcal{L}}, \nabla_{\tilde{\mathcal{L}}} \right)\in p^{-1}(\eta)$, which is represented by $\tilde{F}_{ij}\in \Gamma\left( U_{ij}, \mathcal{O}_{X\times \textnormal{Spec}\left( \tilde{A}\right)}^* \right)$ and $\tilde{\Phi}_i\in \Gamma\left(U_i, \mathscr{H}om_{\mathcal{O}_X}\left (T_{\mathcal{F}_0}, \mathcal{O}_X \right) \right)\otimes \tilde{A}$ (we keep the notations in the proof of Proposition \ref{mt5}) such that $\tilde{F}_{ij}\tilde{F}_{jk}= \tilde{F}_{ik}$, $\left[ T_{0i}^\alpha, \tilde{\Phi}_i\left( T_{0i}^\beta\right) \right]-\left[ T_{0i}^\beta, \tilde{\Phi}_i\left( T_{0i}^\alpha \right) \right] - \sum_{\gamma=1}^p g_{0i\alpha\beta}^\gamma \tilde{\Phi}_i\left( T_{0i}^\gamma \right)=0$ and $\tilde{\Phi}_j\left(T_{0i}^\alpha \right)- \tilde{\Phi}_i\left( T_{0i}^\alpha \right) + \left[ T_{0i}^\alpha,  \log \tilde{F}_{ij}\right]=0$. Let $v=\left( \left\{ \psi_i \right\}, \left\{ \frac{g_{ij}}{f_{ij}} \right\} \right)\in \mathbb{H}^1\left( X , \mathcal{O}_X^\bullet \right)$. We define another lifting $\tilde{\eta}'$, which is represented by $\tilde{F}_{ij}':= \tilde{F}_{ij} + t g_{ij}$ and $\tilde{\Phi}_i':= \tilde{\Phi}_i + t \psi_i$. Set $\tilde{\eta}':=G\left( v, \tilde{\eta} \right)$. Then we can show that $G$ is well-defined and transitive.

Now assume that $\mathbb{H}^0\left(X\times \textnormal{Spec}\left(\tilde{A} \right) , \mathcal{O}_{X\times \textnormal{Spec}\left( \tilde{A} \right)}^{*\bullet} \right)\to \mathbb{H}^0\left( X\times \textnormal{Spec}(A), \mathcal{O}_{X\times \textnormal{Spec}(A)}^{*\bullet} \right)$ is surjective. We show that the group action $G$ is free. Assume that for  $v=\left( \left\{ \frac{g_{ij}}{ f_{ij}} \right\}, \left\{\psi_i \right\}\right)\in \mathbb{H}^1\left( X , \mathcal{O}_X^\bullet \right)$, we have $G\left(v,\tilde{\eta} \right)=\tilde{\eta}$. Let $\tilde{\eta}$ be represented by $\left(\tilde{\mathcal{L}}, \nabla_{\tilde{\mathcal{L}}} \right)$ as above. Then since $G\left( v, \tilde{\eta} \right)=\tilde{\eta}$, we have foliated $\mathcal{O}_{X\times \textnormal{Spec}\left( \tilde{A}\right)}$-module isomorphisms defined by multiplication $\cdot \tilde{a}_i:\Gamma\left( U_i, \mathcal{O}_X \right)\otimes \tilde{A}\to \Gamma\left( U_i, \mathcal{O}_X \right)\otimes \tilde{A}$ for some $\tilde{a}_i\in \Gamma\left( U_i, \mathcal{O}_{X\times \textnormal{Spec}\left( \tilde{A}\right)}^* \right)$ such that $\tilde{a}_i \cdot \left(\tilde{F}_{ij} + t g_{ij} \right)= \tilde{F}_{ij}\cdot \tilde{a}_j$ and $\tilde{\Phi}_i\left( T_{0i}^\alpha \right) - \left( \tilde{\Phi}_i+ t \psi_i\right)\left( T_{0i}^\alpha \right)+ \left[ T_{0i}^\alpha, \log \tilde{a}_i\right]=0 \iff t\psi_i\left( T_{0i}^\alpha \right)= \left[ T_{0i}^\alpha, \log \tilde{a}_i \right]$, so that $\left\{ \tilde{a}_i\right\}$ induces $a \in \mathbb{H}^0\left( X\times \textnormal{Spec}\left(A \right), \mathcal{O}_{X\times \textnormal{Spec}\left( A \right)}^{*\bullet} \right)$. By the assumption, there is a lifting $\tilde{b} \in \mathbb{H}^0\left( X\times \textnormal{Spec}\left( \tilde{A} \right), \mathcal{O}_{X\times \textnormal{Spec}\left( \tilde{A} \right)}^{*\bullet} \right)$ of $a^{-1}$. Then $\tilde{b}\tilde{a}_j$ induces the identity on $\eta$, so that $\tilde{b}\tilde{a}_j= 1 + t b_j$ for some $b_j\in \Gamma\left( U_i, \mathcal{O}_X \right)$. Then we have $\left( 1 + t b_j \right) \cdot \left( \tilde{F}_{ij} + t g_{ij} \right) = \tilde{F}_{ij} \cdot \left( 1 + t b_i \right)$ and $t\psi_i\left( T_{0i}^\alpha \right)= \left[ T_{0i}^\alpha, \log \left( 1 + t b_i \right)\right]$, so that $b_j \cdot f_{ij}+ b_j\cdot g_{ij}= f_{ij}\cdot b_i\iff b_i- b_j = \frac{g_{ij}}{f_{ij}}$ and $\psi_i\left( T_{0i}^\alpha \right)= \left[ T_{0i}^\alpha, b_i \right]$. Hence $v=0 \in \mathbb{H}^1\left( X,\mathcal{O}_X^\bullet \right)$. This completes the proof of Proposition \ref{iv3}.
\end{proof}

\begin{theorem}\label{iv4}
Let $\left( L, \nabla_L \right)$ be a foliated invertible sheaf on a foliated nonsingular projective variety $\left( X, T_{\mathcal{F}_0} \right)$ with $T_{\mathcal{F}_0}$ locally free. Then $\textnormal{Def}_{\left( L, \nabla_L \right)}$ is pro-representable.
\end{theorem}

\begin{proof}
We check Schlessinger's criterion for $\textnormal{Def}_{\left(L, \nabla_L \right)}$ (see \cite{Har10} Theorem 16.2 p.113). $\textnormal{Def}_{\left(L, \nabla_L \right)}(k)=\left( L, \nabla_L \right)$, so $(\textnormal{H}_0)$ is satisfied. Let $\mathcal{U}=\left\{ U_i \right\}$ be an affine open covering such that $\Gamma\left( U_i, T_{\mathcal{F}_0}\right)$ is generated by $T_{0i}^1,..., T_{0i}^p\in \Gamma\left( U_i, T_X \right)$ such that $T_{0i}^\alpha= \sum_{\beta=1}^p r_{0ij}^{\alpha\beta} T_{0j}^\beta$ for some $r_{0ij}^{\alpha\beta}\in \Gamma\left( U_i, \mathcal{O}_X \right)$ and $\left[ T_{0i}^\alpha, T_{0i}^\beta \right]= \sum_{\gamma=1}^p g_{0i\alpha\beta}^\gamma T_{0i}^\gamma$, and $\left( L, \nabla_L \right)$ is represented by a system of transition functions $\left\{ f_{ij} \right\}\in C^1\left(\mathcal{U}, \mathcal{O}_X^* \right)$ and $\left\{ \phi_i \right\} \in C^0\left( \mathcal{U}, \mathscr{H}om_{\mathcal{O}_X}\left( T_{\mathcal{F}_0}, \mathcal{O}_X \right) \right)$ which satisfy the cocycle conditions $f_{ij}f_{jk}=f_{ik}$, $\left[T_{0i}^\alpha, \phi_i\left(T_{0i}^\beta\right)   \right]  -\left[ T_{0i}^\beta, \phi_i\left(T_{0i}^\alpha\right) \right] - \phi_i\left(\left[ T_{0i}^\alpha, T_{0i}^\beta\right]\right)=0$ and $\phi_j\left(T_{0i}^\alpha\right)- \phi_i\left(T_{0i}^\alpha\right)+\left[T_{0i}^\alpha, \log f_{ij} \right]=0$.

Let $A'\to A$ in $\bold{Art}$ and $A''\to A$ be a small extension in $\bold{Art}$. Let $\left(\mathcal{L}, \nabla_\mathcal{L} \right)$ be a deformation of $\left( L, \nabla_L \right)$ over $A$ and $\left( \mathcal{L}' , \nabla_{\mathcal{L}'}\right)$ be a deformation of $\left( L, \nabla_L \right)$ over $A'$ which induces $\left(\mathcal{L}, \nabla_\mathcal{L} \right)$, and $\left(\mathcal{L}'' , \nabla_{\mathcal{L}''}\right)$ be a deformation of $\left( L, \nabla_L \right)$ over $A''$ which induces $\left(\mathcal{L}, \nabla_\mathcal{L} \right)$. We may assume that $\left(\mathcal{L}, \nabla_\mathcal{L} \right)$ be represented by $\left\{ F_{ij}\right\}$ where $F_{ij} \in \Gamma\left( U_{ij}, \mathcal{O}_X \right)\otimes A$ which induces $f_{ij}$, and $\left\{ \Phi_i\right\}$ where $\Phi_i\in \Gamma\left( U_i, \mathscr{H}om_{\mathcal{O}_X}\left(T_{\mathcal{F}_0}, \mathcal{O}_X \right) \right)\otimes A$ which induces $\phi_i$ such that $\left(\left\{ F_{ij} \right\}, \left\{\Phi_i \right\} \right)$ satisfy the cocycle conditions, and $\left(\mathcal{L}' , \nabla_{\mathcal{L}'}\right)$ is represented by $\left(\left\{ F_{ij}' \right\}, \left\{ \Phi_i'\right\} \right)$ where $F_{ij}'\in \Gamma\left( U_{ij},  \mathcal{O}_X \right)\otimes A'$ which induces $F_{ij}$, and $\Phi_i' \in \Gamma\left( U_{ij}, \mathscr{H}om_{\mathcal{O}_X}\left(T_{\mathcal{F}_0}, \mathcal{O}_X \right)\right)\otimes A'$ which induces $\Phi$ such that $\left( \left\{ F_{ij}' \right\}, \left\{ \Phi_i'\right\} \right)$ satisfy cocycle condition, and $\left(\mathcal{L}'' , \nabla_{\mathcal{L}''}\right)$ is represented by $\left(\left\{ F_{ij}'' \right\}, \left\{ \Phi_i''\right\} \right)$ where $F_{ij}'' \in \Gamma\left( U_{ij},  \mathcal{O}_X \right)\otimes A''$ which induces $F_{ij}$, and $\Phi_i'' \in \Gamma\left( U_{ij}, \mathscr{H}om_{\mathcal{O}_X}\left(T_{\mathcal{F}_0}, \mathcal{O}_X \right)\right)\otimes A''$ which induces $\Phi$ such that $\left( \left\{ F_{ij}'' \right\}, \left\{ \Phi_i''\right\} \right)$ satisfy cocycle condition. Let $A^*= A'\times_A A''$. Then we define a $T_{\mathcal{F}_0}$-invertible sheaf $\left(\mathcal{L}^*=\mathcal{L}'\times_\mathcal{L} \mathcal{L}'' , \nabla_{\mathcal{L}^*}\right) $ on $X\times_k A^*$ which is represented by $\left\{ F_{ij}^*:=\left(F_{ij}' , F_{ij}'' \right) \right\}$ where $\left(F_{ij}', F_{ij}'' \right) \in \Gamma\left( U_{ij}, \mathcal{O}_X \right)\otimes_k\left( A'\times_A A'' \right)=\left(\Gamma\left( U_{ij}, \mathcal{O}_X\right)\otimes A' \right)\times_{\Gamma\left( U_{ij}, \mathcal{O}_X\right)\otimes A}\left( \Gamma\left(U_{ij}, \mathcal{O}_X \right) \otimes A'' \right)$ (see \cite{Ser06} p.139), and $\left\{ \Phi_i^*:=\left( \Phi_i', \Phi''\right) \right\}$ where $\left(\Phi_i^*:= \left( \Phi_i', \Phi_i'' \right) \right)$ where $\left(\Phi_i', \Phi_i'' \right)\in \Gamma\left(U_{ij}, \mathscr{H}om_{\mathcal{O}_X}\left(T_{\mathcal{F}_0},\mathcal{O}_X \right) \right)\otimes_k \left(A'\times_A A'' \right)= \left(\Gamma\left(U_{ij}, \mathscr{H}om_{\mathcal{O}_X}\left( T_{\mathcal{F}_0} , \mathcal{O}_X \right) \right)\otimes_k A' \right)\times_{\Gamma\left(U_{ij}, \mathscr{H}om_{\mathcal{O}_X}\left( T_{\mathcal{F}_0}, \mathcal{O}_X \right) \right)\otimes A}\left( \Gamma\left( U_{ij}, \mathscr{H}om_{\mathcal{O}_X}\left( T_{\mathcal{F}_0}, \mathcal{O}_X \right) \right)\otimes A'' \right)$. Then we see that since $\left(\left\{ F_{ij}' \right\}, \left\{ \Phi_i'' \right\} \right)$ and $\left(\left\{ F_{ij}\right\} , \left\{ \Phi_i^* \right\} \right)$ satisfy the cocycle condition,
{\small{\begin{align*}
&F_{ij}^*F_{jk}^*=\left(F_{ij}', F_{ij}'' \right)\cdot\left( F_{jk}', F_{jk}''\right)= \left( F_{ij}' F_{jk}', F_{ij}'' F_{jk}'' \right)= \left(F_{ik}', F_{ik}'' \right)= F_{ik}^*\\
&\left[ T_{0i}^\alpha, \Phi_i^*\left( T_{0i}^\beta \right)\right] - \left[ T_{0i}^\beta, \Phi_i^*\left( T_{0i}^\alpha \right)\right]- \Phi_i^*\left(\left[ T_{0i}^\alpha, T_{0i}^\beta \right] \right)\\\
&=\left[ T_{0i}^\alpha, \left(\Phi_i'\left( T_{0i}^\beta \right) , \Phi_i''\left( T_{0i}^\beta\right) \right)\right] - \left[ T_{0i}^\beta, \left( \Phi_i'\left( T_{0i}^\alpha \right) , \Phi_i''\left(T_{0i}^\alpha \right) \right)\right]- \left( \Phi_i'\left(\left[ T_{0i}^\alpha, T_{0i}^\beta \right] \right) , \Phi_i''\left( \left[ T_{0i}^\alpha, T_{0i}^\beta \right] \right) \right)\\
&=\left( \left[ T_{0i}^\alpha, \Phi_i'\left( T_{0i}^\beta \right)\right] - \left[ T_{0i}^\beta, \Phi_i'\left( T_{0i}^\alpha \right)\right]- \Phi_i'\left(\left[ T_{0i}^\alpha, T_{0i}^\beta \right] \right), \left[ T_{0i}^\alpha, \Phi_i''\left( T_{0i}^\beta \right)\right] - \left[ T_{0i}^\beta, \Phi_i''\left( T_{0i}^\alpha \right)\right]- \Phi_i''\left(\left[ T_{0i}^\alpha, T_{0i}^\beta \right] \right)     \right)=0\\
&\Phi_j^*\left( T_{0i}^\alpha \right)- \Phi_i^*\left(T_{0i}^\alpha \right)+ \left[ T_{0i}^\alpha, \log F_{ij}^*\right]= \left( \Phi_j'\left(T_{0i}^\alpha \right), \Phi_j''\left( T_{0i}^\alpha \right)    \right) -\left( \Phi_i'\left( T_{0i}^\alpha \right), \Phi_i''\left( T_{0i}^\alpha \right)\right)  + \frac{1}{\left(F_{ij}, F_{ij}'' \right)}\left(\left[ T_{0i}^\alpha, F_{ij}\right],\left[ T_{0i}^\alpha F_{ij}'' \right] \right)\\
&=\left( \Phi_j'\left( T_{0i}^\alpha \right)- \Phi_i'\left( T_{0i}^\alpha \right)+ \frac{1}{F_{ij}}\left[ T_{0i}^\alpha, F_{ij}\right], \Phi_j''\left( T_{0i}^\alpha\right) - \Phi_i''\left( T_{0i}^\alpha \right) + \frac{1}{F_{ij}''}\left[T_{0i}^\alpha , F_{ij}'' \right]     \right)=0
\end{align*}}}
This implies that $\left(\left\{ F_{ij}^* \right\}, \left\{ \Phi_i^*\right\} \right)$ satisfies the cocycle conditions and induces $\left(\left\{ F_{ij}'\right\}, \left\{\Phi_i'\right\}\right),\left(\left\{ F_{ij}''\right\}, \left\{ \Phi_i''\right\} \right)$ respectively, so $(\textnormal{H}_1)$ is satisfied. $(\textnormal{H}_3)$ follows from Proposition \ref{mt5}. Since $(\textnormal{H}_4)$ implies $(\textnormal{H}_2)$ (see \cite{Har10} Remark 16.2.1 p.115), it remains to show $\left(\textnormal{H}_4 \right)$. Let $e:0\to (t) \to \tilde{A} \to A \to 0$ be a small extension in $\bold{Art}$. Since $H^0\left( X, \mathcal{O}_X\right)=k$, we have $H^0\left(X\times \textnormal{Spec}\left( \tilde{A} \right), \mathcal{O}_{X\times\textnormal{Spec}\left(\tilde{A}\right)} \right)= \tilde{A}$ and $H^0\left( X\times \textnormal{Spec}(A), \mathcal{O}_{X\times \textnormal{Spec}(A)} \right)= A$. Hence $\mathbb{H}^0\left( X\times \textnormal{Spec}\left(\tilde{A} \right) , \mathcal{O}_{X\times \textnormal{Spec}\left( \tilde{A} \right)}^{*\bullet}\right)= \tilde{A}^* \to \mathbb{H}^0\left( X\times \textnormal{Spec}(A), \mathcal{O}_{X\times \textnormal{Spec}(A)}^{*\bullet} \right)= A^*$ is surjective, so that $(\textnormal{H}_4)$ follows from Proposition \ref{iv3}. This completes the proof of Theorem \ref{iv4}

\end{proof}

As the Picard functor is unobstructed for a nonsingular projective variety in characteristic $0$, we show that the foliated Picard functor is unobstructed.

\begin{definition}
Let $\left( X, T_{\mathcal{F}_0}\right)$ be a foliated nonsingular projective variety with $T_{\mathcal{F}_0}$ locally free. For $A\in \bold{Art}$, we define $\textnormal{Pic}\left(X\times \textnormal{Spec}(A), T_{\mathcal{F}_0} \right)$ to be the group of isomorphism classes of $T_{\mathcal{F}_0}$-invertible sheaves over $A$ on $\left(X\times \textnormal{Spec}(A), T_{\mathcal{F}_0} \right)$. We call the functor $A\to \textnormal{Pic}\left(X\times \textnormal{Spec}(A), T_{\mathcal{F}_0} \right)$ the foliated Picard functor of $\left( X, \Lambda_0 \right)$. We note that we have the identification $\textnormal{Pic}\left( X\times \textnormal{Spec}(A), T_{\mathcal{F}_0} \right)=\mathbb{H}^1\left( X, \mathcal{O}_{X\times \textnormal{Spec}(A)}^{*\bullet} \right)$, where
{\small{\begin{align}\label{mt4}
\mathcal{O}_{X\times \textnormal{Spec}(A)}^{*\bullet} : \mathcal{O}_{X\times \textnormal{Spec}(A)}^{*\bullet} \xrightarrow{\nabla_0^0\circ \log} \mathscr{H}om_{\mathcal{O}_X} \left(T_{\mathcal{F}_0}, \mathcal{O}_X \right)\otimes_k A \xrightarrow{\nabla_0^1} \mathscr{H}om_{\mathcal{O}_X}\left( \bigwedge^2 T_{\mathcal{F}_0}, \mathcal{O}_X \right)\otimes A \xrightarrow{\nabla_0^2} \cdots
\end{align}}}
\end{definition}

\begin{theorem}
Let $\left( X, T_{\mathcal{F}_0} \right)$ be a foliated nonsingular projective variety with $T_{\mathcal{F}_0}$ locally free, and $\left( L, \nabla_L \right)$ be a foliated invertible sheaf on $\left( X, T_{\mathcal{F}_0} \right)$. Then $\textnormal{Def}_{\left( L, \nabla_L \right)}$ is unobstructed.
\end{theorem}

\begin{proof}
It is enough to show that the foliated Picard functor is unobstructed. In fact, let $A_n:=k[t]/(t^{n+1}), S_n:=\textnormal{Spec}\left(A_n \right)$ and $X_n:= X\times S_n$. Then we have the complex $\mathcal{O}_{X_n}^{*\bullet}$ on $\left(X_n, T_{\mathcal{F}_0} \right)$ as in $(\ref{mt4})$, and the restriction map $\mathbb{H}^1\left(X_n, \mathcal{O}_{X_n}^{*\bullet} \right) \to \mathbb{H}^1\left( X_{n-1}, \mathcal{O}_{X_{n-1}}^{*\bullet} \right)$ is surjective, so that $T^1$-lifting property holds for the foliated Picard functor. Hence the foliated Picard functor is unobstructed. (see \cite{Kaw92} and \cite{Kaw97}).
\end{proof}

\section{Deformations of sections of a foliated invertible sheaf $\left(L, \nabla_L \right)$ in the trivial foliated deformation}\

The formalism of deformations of sections of an invertible sheaf presented in \cite{Ser06} (see p.141) can be extended to foliated deformations. Let $\left(X, T_{\mathcal{F}_0}\right)$ be a foliated nonsingular variety with $T_{\mathcal{F}_0}$ locally free, and let $\left(L, \nabla_L\right)$ be a foliated invertible sheaf on $\left(X, T_{\mathcal{F}_0}\right)$. We can define a homomorphism of complex of sheaves in the following way:
{\small{\begin{center}
$\begin{CD}
\mathcal{O}_X @>\nabla_0^0 >>  \mathscr{H}om_{\mathcal{O}_X}\left( T_{\mathcal{F}_0}, \mathcal{O}_X   \right) @>\nabla_0^1>> \mathscr{H}om_{\mathcal{O}_X}\left( \bigwedge^2 T_{\mathcal{F}_0}, \mathcal{O}_X \right) @>\nabla_0^2>> \cdots\\
@V\textnormal{m}_0 VV @V\textnormal{m}_1 VV @V \textnormal{m}_2 VV \\
\mathbb{H}^0(X, L^\bullet)^* \otimes L @>\nabla_L^0>> \mathbb{H}^0(X, L^\bullet)^*\otimes \mathscr{H}om_{\mathcal{O}_X}\left(  T_{\mathcal{F}_0}, L \right) @>\nabla_L^1>> \mathbb{H}^0(X, L^\bullet)^* \otimes \mathscr{H}om_{\mathcal{O}_X}\left( \bigwedge^2 T_{\mathcal{F}_0}, L \right) @>\nabla_L^2>> \cdots
\end{CD}$
\end{center}}}
where for every open set $U\subset X$
{\Small{\begin{align*}
m_i(U):\Gamma\left( U, \mathscr{H}om_{\mathcal{O}_X}\left(\bigwedge^i T_{\mathcal{F}_0} , \mathcal{O}_X \right)\right)&\to \mathbb{H}^0\left( X, L^\bullet \right)^*  \otimes \Gamma\left( U, \mathscr{H}om_{\mathcal{O}_X}\left( \bigwedge^i T_{\mathcal{F}_0}, L \right)   \right) =\textnormal{Hom}\left(\mathbb{H}^0\left( X, L^\bullet \right), \Gamma \left( U, \mathscr{H}om_{\mathcal{O}_X}\left( \bigwedge^i T_{\mathcal{F}_0}, \mathcal{O}_X \right) \right)  \right)\\
a &\mapsto \left[ s\mapsto a\otimes s|_U \right]
\end{align*}}}
for $s\in \mathbb{H}^0\left(X, L^\bullet \right)$. We show that the above diagram commutes. In fact, let $(L, \nabla_L)$ be represented by $\left( \left\{\phi_i \right\}, \left\{f_{ij} \right\}  \right)\in C^0\left( \mathcal{U}, \mathscr{H}om_{\mathcal{O}_X}\left(T_{\mathcal{F}_0}, \mathcal{O}_X\right) \right)\bigoplus C^1\left( \mathcal{U}, \mathcal{O}_X^*\right)$ for an affine open covering $\mathcal{U}=\{U_i\}$ of $X$.  Then for $\varphi\in \mathscr{H}om_{\mathcal{O}_X}\left(\bigwedge^r T_{\mathcal{F}_0},  \mathcal{O}_X \right)$, and $s\in \mathbb{H}^0(X, L^\bullet)$ where $s=\left\{s_i \right\}$ for $s_i \in \Gamma\left(U_i, \mathcal{O}_X \right)$ with $s_i= f_{ij}s_j$ and $\left[ T, s_i \right] = s_i \phi_i(T)$ for $T\in \Gamma\left(U_i, T_{\mathcal{F}_0} \right)$, we have on $U_i$,
{\Small{\begin{align*}
&\left(\nabla_L^r \circ m_r(\varphi)\right)(s)\left(T_1,..., T_{r+1} \right)\\
&=\sum_{\alpha=1}^{r+1}(-1)^{\alpha+1}\left\{ T_\alpha, \varphi\left( T_1,..., \hat{T}_\alpha,..., T_{r+1}\right)\cdot s_i \right\}_L + \sum_{\alpha<\beta} (-1)^{\alpha+ \beta}\varphi \left([T_\alpha, T_\beta], T_1,..., \hat{T}_\alpha,..., \hat{T}_\beta,..., T_{r+1} \right) s_i \\
& = \sum_{\alpha=1}^{r+1} (-1)^{\alpha+1} \left( \left[ T_\alpha , \varphi\left(T_1,..., \hat{T}_\alpha,..., T_{r+1} \right) s_i \right] - \varphi\left( T_1,..., \hat{T}_\alpha,..., T_{r+1} \right) s_i \phi_i (T_\alpha)\right) + \sum_{\alpha<\beta} (-1)^{\alpha+ \beta}\varphi \left([T_\alpha, T_\beta], T_1,..., \hat{T}_\alpha,..., \hat{T}_\beta,..., T_{r+1} \right) s_i \\
&= \left( \sum_{\alpha=1}^{r+1} (-1)^{\alpha+1}\left[ T_\alpha , \varphi\left( T_1,..., \hat{T}_\alpha,..., T_{r+1} \right) \right] + \sum_{\alpha<\beta} (-1)^{\alpha+ \beta}\varphi \left([T_\alpha, T_\beta], T_1,..., \hat{T}_\alpha ,..., \hat{T}_\beta,..., T_{r+1} \right)  \right)s_i \\
&=  \left(m_{r+1} \circ \nabla_0^r (\varphi) \right)(s)\left( T_1,..., T_{r+1} \right)
\end{align*}}}

Then the above diagram induces $m_i:\mathbb{H}^i\left( X, \mathcal{O}_X^\bullet \right)\to \textnormal{Hom}\left( \mathbb{H}^0\left( X, L^\bullet  \right),  \mathbb{H}^i\left( X, L^\bullet \right) \right)$.

\begin{definition}
Given an infinitesimal deformation $\left(\mathcal{L}, \nabla_\mathcal{L} \right)$ of $\left(L, \nabla_L\right )$ on $\left(X, T_{\mathcal{F}_0}\right)$ over $A\in \bold{Art}$, where $\left(X, T_{\mathcal{F}_0}\right)$ is a foliated nonsingular variety with $T_{\mathcal{F}_0}$ locally free, we have an induced restriction map
\begin{align*}
\rho: \mathbb{H}^0\left( X\times \textnormal{Spec}(A), \mathcal{L}^\bullet \right) \to \mathbb{H}^0\left( X, L^\bullet \right)
\end{align*}
We say that a section $\sigma\in \mathbb{H}^0 \left( X, L^\bullet \right)$ extends to $\left( \mathcal{L}, \nabla_\mathcal{L} \right)$ if $\sigma \in \textnormal{Im}(\rho)$.

\end{definition}

\begin{proposition}
Let $\left(\mathcal{L}_a,  \nabla_{\mathcal{L}_a}  \right)$ be a first-order deformation of $(L, \nabla_L)$ corresponding to an element $a\in \mathbb{H}^1\left( X, \mathcal{O}_X^\bullet \right)$. A section $s\in \mathbb{H}^0\left( X , L^\bullet  \right)$ extends to a section $\tilde{s}\in \mathbb{H}^0\left( X\times \textnormal{Spec}(k[\epsilon]), \mathcal{L}_a^\bullet \right)$ if and only if $s\in \textnormal{ker}[m_1(a)]$ where
\begin{align*}
m_1:\mathbb{H}^1\left( X, \mathcal{O}_X^\bullet \right) \to \textnormal{Hom}\left( \mathbb{H}^0\left( X, L^\bullet \right), \mathbb{H}^1\left( X, L^\bullet \right) \right)
\end{align*}
defined as above.
\end{proposition}

\begin{proof}
We keep the notations in the proof of Proposition \ref{mt5}. Let $\mathcal{U}=\{U_i\}$ be an affine open covering of $X$ such that $(L, \nabla_L)$ is represented by $\left( \{\phi_i\}, \{f_{ij}\}\right)$. Let $a\in \mathbb{H}^1\left(X, \mathcal{O}_X^\bullet \right)$ be represented by $\left(\left\{ \psi_i\right\} , \left\{ \frac{g_{ij}}{f_{ij}}\right\} \right)\in C^0\left( \mathcal{U}, \mathscr{H}om_{\mathcal{O}_X}\left( T_{\mathcal{F}_0}, \mathcal{O}_X \right)\right) \bigoplus C^1\left(\mathcal{U}, \mathcal{O}_X \right)$, so that the first-order deformation $\left( \mathcal{L}_a, \nabla_{\mathcal{L}_a} \right)$ of $(L, \nabla_L)$ is represented by $\{\phi_i+ \epsilon \psi_i\}$ and $\{f_{ij}+\epsilon g_{ij}\}$. Let $s=\{s_i\}\in \mathbb{H}^0\left(X, L^\bullet \right)$ with $s_i=f_{ij}s_j$ and $[T, s_i]- s_i\phi(T)=0$ for $T\in T_{\mathcal{F}_0}$. Then $m_1(a)(s)$ is represented by $\left(\left\{ s_i\psi_i   \right\}, \left\{s_j \frac{g_{ij}}{f_{ij}} \right\} \right)\in C^0\left( \mathcal{U}, \mathscr{H}om_{\mathcal{O}_X}\left(T_{\mathcal{F}_0}, L \right) \right)\bigoplus C^1 \left( \mathcal{U}, L\right)$. In order for $s$ to extend to a section $\tilde{s}\in \mathbb{H}^0\left( X\times \textnormal{Spec}(k[\epsilon]), \mathcal{L}_a^\bullet \right)$, it is necessary and sufficient that there exist $\{t_i\}, t_i \in \Gamma\left(U_i ,\mathcal{O}_X\right)$ such that $s_i+\epsilon t_i=\left(f_{ij}+\epsilon g_{ij}\right)\left(s_j+ \epsilon t_j\right)$ on $U_{ij}$ and $\left[T, s_i+ \epsilon t_i\right] - \left(s_i+\epsilon t_i\right)\left(\phi_i+ \epsilon \psi_i \right)(T)=0$ for $T\in T_{\mathcal{F}_0}$, which are equivalent to $t_i= f_{ij}t_j + g_{ij}s_j$ and $\left [T, t_i \right]- t_i\phi_i(T)- s_i\psi_i(T)=0$, so that $\frac{g_{ij}}{f_{ij}}s_j= f_{ji} t_i- t_j$ and $[T, t_i]- t_i\phi_i(T)= s_i\psi_i(T)$. This implies that the $1$-cocycle $\left(\left\{s_i\psi_i \right\},\left\{ \frac{g_{ij}}{f_{ij}}s_j \right\} \right)\in C^0\left(\mathcal{U}, \mathscr{H}om_{\mathcal{O}_X}\left(T_{\mathcal{F}_0}, L \right) \right)\bigoplus C^1\left(\mathcal{U}, L \right)$ is a coboundary in the following \v Cech resolution of $L^\bullet$:
\begin{center}
$\begin{CD}
\cdots\\
@A\nabla_L^0 AA \\
C^0\left( \mathcal{U}, \mathscr{H}om_{\mathcal{O}_X}\left( T_{\mathcal{F}_0}, L \right)\right) @>\delta>> \cdots \\
@A\nabla_L^0 AA @A\nabla_L^0 AA \\
C^0\left(\mathcal{U}, L \right) @>-\delta>> C^1\left(\mathcal{U},L \right) @>\delta>> \cdots
\end{CD}$
\end{center}
Hence $m_1(a)(s)=0$.
\end{proof}

\section{Simultaneous deformations of foliated invertible sheaves and foliated nonsingular variety }

\begin{proposition}\label{mt2}
Let $\left(X, T_{\mathcal{F}_0}\right)$ be a foliated nonsingular projective variety with $\dim_\mathbb{C} X=n$ and $T_{\mathcal{F}_0}$ locally free of rank $p$, and $\left(L, \nabla_L\right)$ be a foliated invertible sheaf on $\left(X, T_{\mathcal{F}_0}\right)$. Then the foliated Chern class $c\left(L, \nabla_L\right)$ gives an element in $\textnormal{Ext}^1\left(T_{\mathcal{F}_0}^\bullet, \mathcal{O}_X^\bullet \right)$ which we call `foliated Atiyah extension' associated with the foliated Chern class $c\left(L,\nabla_L\right)$, which extends `Atiyah extension' associated with the Chern class $c(L)$. The foliated Atiyah extension associated with $c(L, \nabla_L)$ is described by $0\to \mathcal{O}_X^\bullet \to \mathcal{E}_L^\bullet \to T_X^\bullet \to 0$, where
\begin{center}
$\begin{CD}
@. \cdots @. \cdots @. \cdots \\
@. @A\nabla_0^3AA @Ad_L^3 AA @AD_3 AA\\
0@>>> \mathscr{H}om_{\mathcal{O}_X}\left(\bigwedge^3 T_{\mathcal{F}_0}, \mathcal{O}_X \right) @>>> \mathcal{E}_L^3 / \mathcal{G}_L^3 @>>>  \mathscr{H}om_{\mathcal{O}_X}\left( \bigwedge^3 T_{\mathcal{F}_0}, \frac{ T_X}{ T_{\mathcal{F}_0} } \right) @>>> 0 \\
@. @A\nabla_0^2AA @Ad_L^2AA @AD_2AA \\
0@>>> \mathscr{H}om_{\mathcal{O}_X}\left(\bigwedge^2 T_{\mathcal{F}_0} , \mathcal{O}_X \right) @>>> \mathcal{E}_L^2 /\mathcal{G}_L^2@>>> \mathscr{H}om_{\mathcal{O}_X}\left( \bigwedge^2 T_{\mathcal{F}_0}, \frac{T_X}{T_{\mathcal{F}_0}} \right) @>>> 0 \\
@. @A\nabla_0^1AA @Ad_L^1AA @AD_1AA \\
0@>>> \mathscr{H}om_{\mathcal{O}_X}\left( T_{\mathcal{F}_0}, \mathcal{O}_X\right) @>>> \mathcal{E}_L^1/\mathcal{G}_L^1 @>>> \mathscr{H}om_{\mathcal{O}_X}\left( T_{\mathcal{F}_0}, \frac{T_X}{T_{\mathcal{F}_0}} \right) @>>> 0 \\
@. @A\nabla_0^0 AA @Ad_L^0 AA @AD_0AA \\
0 @>>> \mathcal{O}_X @>>> \mathcal{E}_L  @>>> T_X @>>> 0
\end{CD}$
\end{center}
The sheaf $\mathcal{E}_L^i/\mathcal{G}_L^i (i \geq 1)$ is the quotient of locally free sheaf $\mathcal{E}_L^i$ of rank $\binom{p}{i}+\binom{p}{i}\cdot n$ by locally free subsheaf $\mathcal{G}_L^i$ of rank $ \binom{p}{i}\cdot p$. We note that the complex $0\to \mathcal{O}_X \to \mathcal{E}_L\to T_X \to 0$ is the Atiyah extension associated with the Chern class $c(L)$. We denote the $i$-th cohomology group of the complex of sheaves $\mathcal{E}_L^\bullet: \mathcal{E}_L\to  \mathcal{E}_L^1/\mathcal{G}_L^1\to \mathcal{E}_L^2/\mathcal{G}_L^2 \to \mathcal{E}_L^3/ \mathcal{G}_L^3 \to \cdots $ by $\mathbb{H}^i\left(X, \mathcal{E}_L^\bullet\right)$.
\end{proposition}

\begin{remark}
The exact sequence $0\to \mathscr{H}om_{\mathcal{O}_X} \left( \bigwedge^r T_{\mathcal{F}_0},  \mathcal{O}_X \right) \to \mathcal{E}_L^r /\mathcal{G}_L^r \to \mathscr{H}om_{\mathcal{O}_X}\left( \bigwedge^r T_{\mathcal{F}_0}, \frac{T_X}{T_{\mathcal{F}_0} } \right)\to 0$ is not necessarily locally split exact for $r\geq 1$ while the Atiyah extension $0\to \mathcal{O}_X\to \mathcal{E}_L \to T_X\to 0$ is locally split exact.
\end{remark}

\begin{proof}[Proof of \textnormal{Proposition \ref{mt2}}]
Let $\mathcal{U}=\left\{U_i\right\}$ be an affine open covering of $X$ such that $\Gamma\left( U_i, T_{\mathcal{F}_0} \right)$ is generated by $T_{0i}^1,..., T_{0i}^p\in \Gamma\left( U_i, T_{\mathcal{F}_0} \right)$ with $T_{0i}^\alpha= \sum_{\beta=1}^p r_{0ij}^{\alpha\beta} T_{0j}^\beta,\alpha=1,...,p$ and $\left[ T_{0i}^\alpha, T_{0i}^\beta \right]= \sum_{\gamma=1}^p g_{0i\alpha\beta}^\gamma T_{0i}^\gamma=0, \alpha,\beta=1,...,p$, and $\left(L, \nabla_L \right)$ is given by a system of transition functions $\left\{ f_{ij}\right\}\in C^1\left(\mathcal{U}, \mathcal{O}_X^* \right)$ and $\left\{ \phi_i \right\}\in C^0\left( \mathcal{U}, \mathscr{H}om_{\mathcal{O}_X}\left( T_{\mathcal{F}_0}, \mathcal{O}_X \right) \right)$ such that $f_{ij}f_{jk}=f_{ik}, \left[ T_{0i}^\alpha, \phi_i\left( T_{0i}^\beta\right)\right]- \left[ T_{0i}^\beta, \phi_i\left(  T_{0i}^\alpha \right) \right] - \phi_i\left( \left[T_{0i}^\alpha, T_{0i}^\beta \right] \right)=0$, and $\phi_j\left(T_{0i}^\alpha \right)- \phi_i\left( T_{0i}^\alpha \right)+ \left[ T_{0i}^\alpha, \log f_{ij}\right]=0$. First we recall that the Atiyah extension $\mathcal{E}_L$ is defined in the following way: $\mathcal{E}_L|_{U_i}$ is locally isomorphic to $\mathcal{O}_X|_{U_i} \bigoplus T_X|_{U_i}$, and a section $\left(g_i, P_i\right)\in \mathcal{O}_X|_{U_i} \bigoplus T_X|_{U_i}$ and $\left(g_j, P_j \right)\in \mathcal{O}_X|_{U_j}\bigoplus T_X|_{U_j}$ are identified on $U_{ij}$ if an donly if $P_i= P_j=P$ and $g_j-g_i=\left[ P, \log f_{ij}\right]$. For $r \geq 1$, we define the sheaf $\mathcal{E}_L^r$ locally on $U_i$ by
\begin{align*}
\mathcal{E}_L^r|_{U_i}\cong \mathscr{H}om_{\mathcal{O}_X}\left( \bigwedge^r T_{\mathcal{F}_0}, \mathcal{O}_X \right) |_{U_i} \bigoplus \mathscr{H}om_{\mathcal{O}_X}\left( \bigwedge^r T_{\mathcal{F}_0}, T_X \right) |_{U_i}
\end{align*}
such that $\left(\varphi_i, \psi_i \right)$ and $\left(\varphi_j, \psi_j\right)$ are identified on $U_{ij}$ if $\psi_i=\psi_j=\psi$ and for $W\in \bigwedge^r T_{\mathcal{F}_0}$,
\begin{align*}
\varphi_i\left(W\right)=\varphi_j\left(W\right)+  \left[\psi(W), \log f_{ij} \right]
\end{align*}
Then it is well-defined. In fact, if $\left(\varphi_i,\psi\right)= \left(\varphi_j, \psi\right)$ and $\left(\varphi_j, \psi\right)= \left(\varphi_k, \psi\right)$, then for $W\in \bigwedge^r T_{\mathcal{F}_0}$,
\begin{align*}
\varphi_i\left(W\right)& =\varphi_j\left(W\right)+\left[\psi(W), \log f_{ij}\right]\\
\varphi_j\left(W\right)&=\varphi_k\left(W\right)+\left[\psi\left(W\right), \log f_{jk}\right]
\end{align*}
implies that $\varphi_i\left(W\right)=\varphi_k\left(W\right)+\left[\psi\left(W\right), \log f_{ij}+\log f_{jk}\right]=\varphi_k\left(W\right) + \left[\psi\left(W\right), \log f_{ik}\right]$. On the other hand, We define the sheaf $\mathcal{G}_L^r$ locally on $U_i$ as a subsheaf of $\mathscr{H}om_{\mathcal{O}_X}\left( \bigwedge^r T_{\mathcal{F}_0}, \mathcal{O}_X \right)\bigoplus \mathscr{H}om_{\mathcal{O}_X}\left( \bigwedge^r T_{\mathcal{F}_0} , T_{\mathcal{F}_0} \right)$:
{\small{\begin{align*}
\mathcal{G}_L^r|_{U_i}\cong \left\{ \left(\varphi_i, \psi_i\right) | \varphi_i \left(W\right)=\phi_i\left(\psi_i\left(W \right)\right)\,\,\, \textnormal{for} \,\,\, W\in \bigwedge^r T_{\mathcal{F}_0} \right\}\subset \mathscr{H}om_{\mathcal{O}_X}\left( \bigwedge^r T_{\mathcal{F}_0} , \mathcal{O}_X \right) |_{U_i} \bigoplus \mathscr{H}om_{\mathcal{O}_X}\left( \bigwedge^r T_{\mathcal{F}_0}, T_{\mathcal{F}_0} \right) |_{U_i}
\end{align*}}}
In other words, $\varphi_i$ is completely determined by $\psi_i$. This implies that
\begin{align*}
\mathcal{G}_L^r|_{U_i}\cong \mathscr{H}om_{\mathcal{O}_X} \left( \bigwedge^r T_{\mathcal{F}_0}, T_{\mathcal{F}_0}  \right) |_{U_i} 
\end{align*}
We note that $\left(\varphi_i, \psi\right) \in \mathcal{G}_L^r |_{U_i}$ and $\left(\varphi_j, \psi\right)\in \mathcal{G}_L^r|_{U_j}$ satisfies the following equality on $U_{ij}$: 
\begin{align*}
\varphi_i\left(W\right)=\phi_i\left(\psi \left(W\right)\right)=\phi_j\left(\psi\left(W\right)\right)+\left[\psi(W), \log f_{ij}\right]=\varphi_j\left(W\right)+ \left[ \psi\left(W\right), \log f_{ij} \right] \,\,\,\,\,\,\,\text{for $W\in  \bigwedge^r T_{\mathcal{F}_0}$}
\end{align*}
This implies that $\mathcal{G}_L^r$ is a subsheaf of $\mathcal{E}_L^r$.  The exactness 
\begin{align*}
0\to \mathscr{H}om_{\mathcal{O}_X}\left(  \bigwedge^r T_{\mathcal{F}_0} , \mathcal{O}_X \right) \to \mathcal{E}_L^r/\mathcal{G}_L^r \to \mathscr{H}om_{\mathcal{O}_X} \left( \bigwedge^r T_{\mathcal{F}_0}, \frac{T_X}{ T_{\mathcal{F}_0} } \right) \to 0
\end{align*}
follows from the exactness locally on $U_i$
{\small{\begin{align*}
0\to \mathscr{H}om_{\mathcal{O}_X}\left( \bigwedge^r T_{\mathcal{F}_0},  \mathcal{O}_X \right) |_{U_i} \xrightarrow{a} \frac{\mathscr{H}om_{\mathcal{O}_X}\left( \bigwedge^r T_{\mathcal{F}_0}, \mathcal{O}_X \right) |_{U_i} \bigoplus \mathscr{H}om_{\mathcal{O}_X}\left( \bigwedge^r T_{\mathcal{F}_0}, T_X \right) |_{U_i}}{\left\{ \left(\varphi_i, \psi_i \right)|\varphi_i=\phi_i\circ \psi_i ,  \psi_i  \in \mathscr{H}om_{\mathcal{O}_X}\left(  \bigwedge^r T_{\mathcal{F}_0}, T_{\mathcal{F}_0}  \right) |_{U_i} \right\} } \xrightarrow{b}  \mathscr{H}om_{\mathcal{O}_X}\left( \bigwedge^r T_{\mathcal{F}_0}, \frac{T_X}{T_{\mathcal{F}_0} }\right) |_{U_i} \to 0
\end{align*}}}
where $a\left(\varphi_i\right)= \overline{ \left(\varphi_i, 0 \right) }$ and $b\left(\overline{\left(\varphi_i, \psi_i\right) }\right)=\overline{\psi}_i$.

Next we define the differential $d_L^0: \mathcal{E}_L\to \frac{\mathcal{E}_L^1}{\mathcal{G}_L^1}$ locally on $U_i$ in the following way: 
\begin{align*}
d_L^0: \mathcal{O}_X|_{U_i} \bigoplus  T_X|_{U_i} \to &\frac{ \mathscr{H}om_{\mathcal{O}_X}\left( T_{\mathcal{F}_0}, \mathcal{O}_X \right) |_{U_i} \bigoplus \mathscr{H}om_{\mathcal{O}_X}\left(T_{\mathcal{F}_0}, T_X \right)|_{U_i}}{\left\{\left(\varphi_i, \psi_i\right)|\varphi_i=\phi_i\circ \psi_i, \psi_i\in \mathscr{H}om_{\mathcal{O}_X}\left(  T_{\mathcal{F}_0}, T_{\mathcal{F}_0}\right)|_{U_i}\right\}}\\
\left(g_i, P_i\right)\mapsto & \overline{ \left( \nabla_0^0\left(g_i\right)+ Q_i^0\left(P_i\right) , \tilde{\mathcal{L}}_{P_i}\right)}
\end{align*}
where $Q_i^0\left(P_i \right)\in \Gamma\left(U_i, \mathscr{H}om_{\mathcal{O}_X}\left( T_{\mathcal{F}_0}, \mathcal{O}_X \right) \right)$ is defined by $Q_i^0\left( P_i\right) \left( T_{0i}^\alpha\right)=\left[ P_i, \phi_i\left(T_{0i}^\alpha \right)\right]$ and linearly extends to $\Gamma\left( U_i, T_{\mathcal{F}_0} \right)$, and $\tilde{\mathcal{L}}_{P_i}\in \Gamma\left(U_i, \mathscr{H}om_{\mathcal{O}_X}\left( T_{\mathcal{F}_0}, T_X \right) \right)$ is defined by $\tilde{\mathcal{L}}_{P_i}\left( T_{0i}^\alpha \right)=\left[ P_i, T_{0i}^\alpha \right]$ and linearly extends to $\Gamma\left(U_i, T_{\mathcal{F}_0} \right)$. We show that $d_L^0$ is well-defined: in other words, if $\left(g_i, P \right)$ on $U_i$ and $\left(g_j, P\right)$ on $U_j$ equals on $U_{ij}$, then $d_L^0\left(g_i, P \right)= d_L^0\left(g_j, P \right)$. In fact, we note that we have $g_i=g_j -\left[ P, \log f_{ij}\right]$ and
\begin{align*}
\left( \nabla_0^0(g_i)\left(T_{0i}^\alpha\right)+ Q_i^0\left(P \right)\left(T_{0i}^\alpha \right) , \tilde{\mathcal{L}}_P \left(T_{0i}^\alpha \right) \right) &= \left(\left[ T_{0i}^\alpha, g_i \right]+ \left[ P, \phi_i\left( T_{0i}^\alpha \right) \right], \left[ P, T_{0i}^\alpha \right]   \right) \,\,\,\,\,\,\,\textnormal{on $U_i$}\\
\left( \nabla_0^0(g_j)\left(T_{0i}^\alpha\right)+ Q_j^0\left(P \right)\left(T_{0i}^\alpha \right) , \tilde{\mathcal{L}}_P \left(T_{0i}^\alpha \right) \right) &= \left(\left[ T_{0i}^\alpha, g_j\right]+ \sum_{\beta=1}^p r_{0ij}^{\alpha\beta}\left[ P, \phi_j\left( T_{0j}^\beta \right) \right], \sum_{\beta=1}^p r_{0ij}^{\alpha\beta} \left[ P, T_{0j}^\beta \right]   \right) \,\,\,\,\,\,\,\textnormal{on $U_j$}
\end{align*}
We note that $\left(\left[ T_{0i}^\alpha, g_i \right]+ \left[ P, \phi_i\left( T_{0i}^\alpha \right) \right], \left[ P, T_{0i}^\alpha \right]   \right) $ on $U_i$ is transformed into 
\begin{align*}
\left(\left[ T_{0i}^\alpha, g_i \right]+ \left[ P, \phi_i\left( T_{0i}^\alpha \right) \right] -\left[ \left[ P, T_{0i}^\alpha \right], \log f_{ij} \right], \left[ P, T_{0i}^\alpha \right]    \right)\,\,\,\,\,\,\,\,\,\textnormal{on $U_j$}
\end{align*}
Then we see that
\begin{align*}
&\left[ T_{0i}^\alpha, g_i \right]+ \left[ P, \phi_i\left( T_{0i}^\alpha \right) \right] -\left[ \left[ P, T_{0i}^\alpha \right], \log f_{ij} \right] - \left( \left[ T_{0i}^\alpha, g_j\right]+ \sum_{\beta=1}^p r_{0ij}^{\alpha\beta}\left[ P, \phi_j\left( T_{0j}^\beta \right) \right] \right)\\
&= - \left[ T_{0i}^\alpha, \left[ P, \log f_{ij}\right]\right] + \left[ P, \phi_i\left( T_{0i}^\alpha \right) \right] - \left[ \left[ P, T_{0i}^\alpha \right], \log f_{ij} \right] - \left[ P, \phi_j\left( T_{0i}^\alpha\right) \right] +\sum_{\beta=1}^p \left[ P, r_{0ij}^{\alpha\beta} \right] \phi_j\left( T_{0j}^\beta \right) \\
&= -  \left[ P, \left[ T_{0i}^\alpha , \log f_{ij} \right] \right] + \left[ P , \left[ T_{0i}^\alpha, \log f_{ij} \right] \right] + \sum_{\beta=1}^p \left[ P , r_{0ij}^{\alpha\beta}\right] \phi_j\left(T_{0j}^\beta \right) =\phi_j\left(  \left[ P,T_{0i}^\alpha \right]- \sum_{\beta=1}^p r_{0ij}^{\alpha\beta}\left[P, T_{0j}^\beta \right]         \right)
\end{align*}
Hence $d_L^0$ is well-defined. For $r> 0$, we define the differential $d_L^r:\mathcal{E}_L^r/\mathcal{G}_L^r \to \mathcal{E}_L^{r+1} /\mathcal{G}_L^{r+1}$ locally on $U_i$ in the following way:
{\small{\begin{align*}
d_L^r  : \frac{\mathscr{H}om_{\mathcal{O}_X}\left( \bigwedge^r T_{\mathcal{F}_0}, \mathcal{O}_X \right)|_{U_i} \bigoplus \mathscr{H}om_{\mathcal{O}_X}\left( \bigwedge^r T_{\mathcal{F}_0}, T_X \right) |_{U_i}}{\left\{\left(\varphi_i,\psi_i\right)|\varphi_i=\phi_i\circ \psi_i , \psi_i\in \mathscr{H}om_{\mathcal{O}_X}\left( \bigwedge^r T_{\mathcal{F}_0} , T_{\mathcal{F}_0} \right) |_{U_i}\right\}}  & \to  \frac{ \mathscr{H}om_{\mathcal{O}_X}\left( \bigwedge^{r+1} T_{\mathcal{F}_0}, \mathcal{O}_X \right)|_{U_i} \bigoplus \mathscr{H}om_{\mathcal{O}_X}\left( \bigwedge^{r+1} T_{\mathcal{F}_0}, T_X \right)|_{U_i}}{ \left\{ \left(\varphi_i, \psi_i\right)|\varphi_i=\phi_i\circ \psi_i , \psi_i \in \mathscr{H}om_{\mathcal{O}_X}\left( \bigwedge^{r+1} T_{\mathcal{F}_0}, T_{\mathcal{F}_0} \right)|_{U_i} \right\} }
\end{align*}}}
defined by $\overline{\left(\varphi_i,  \psi_i \right) }\mapsto \overline{ \left(\nabla_0^r(\varphi_i ) - Q_r^i(\psi_i),  \tilde{D}_r^i \left(\psi_i\right) \right)}$ where $\tilde{D}_r^i\left(\psi_i \right) \in \Gamma\left(U_i, \mathscr{H}om_{\mathcal{O}_X}\left( \bigwedge^{r+1}T_{\mathcal{F}_0}, T_X \right) \right)$ is defined by
\begin{align}\label{iv12}
&\tilde{D}_r^i\left(\psi_i \right)\left( T_{0i}^{\beta_1}\wedge \cdots \wedge T_{0i}^{\beta_{r+1}}  \right)  \\
& = \sum_{\alpha=1}^{r+1}(-1)^{r+1} \left[ T_{0i}^{\beta_\alpha}, \psi_i\left( T_{0i}^{\beta_1}\wedge \cdots \wedge \widehat{T}_{0i}^{\beta_\alpha} \wedge \cdots \wedge T_{0i}^{\beta_{r+1}} \right) \right] + \sum_{\alpha < \gamma}(-1)^{\alpha+ \gamma}\psi_i\left( \left[ T_{0i}^{\beta_\alpha}, T_{0i}^{\beta_\gamma} \right] , T_{0i}^{\beta_1},..., \widehat{T}_{0i}^{\beta_\alpha},..., \widehat{T}_{0i}^{\beta_\gamma},..., T_{0i}^{\beta_{r+1}}      \right) \notag
\end{align}
and then linearly extends to $\Gamma\left( U_i, \bigwedge^{r+1} T_{\mathcal{F}_0} \right)$. On the other hand, $Q_r^i(\psi_i)$ is defined by
\begin{align*}
Q_r^i\left(\psi_i\right): \Gamma\left(U_i , \bigwedge^{r+1} T_{\mathcal{F}_0} \right) \to & \Gamma\left(U_i, \mathcal{O}_X \right) \\
                     T_{0i}^{\beta_1}\wedge \cdots \wedge T_{0i}^{\beta_{r+1}}  \mapsto  & Q_r^i \left(\psi_i \right)\left(T_{0i}^{\beta_1}\wedge \cdots \wedge T_{0i}^{\beta_{r+1}}\right)
                                  =\sum_{\alpha=1}^{r+1} (-1)^{\alpha+1} \left[ \psi_i \left(T_{0i}^{\beta_1}, ... ,  \hat{T}_{0i}^{\beta_\alpha}, ... , T_{0i}^{\beta_{r+1}}\right), \phi_i\left(T_{0i}^{\beta_\alpha} \right) \right] 
                                 \end{align*}
and then linearly extends to $\Gamma\left( U_i, \bigwedge^{r+1} T_{\mathcal{F}_0} \right)$. We show that $d_L^r\left(\overline{\left(\varphi_i, \psi_i \right)} \right)$ on $U_i$ is independent of a choice of $\left(\varphi_i, \psi_i \right)$. Assume that $\left(\varphi_i, \psi_i \right)\equiv \left(\varphi_i', \psi_i' \right)$, this implies that $\varphi_i-\varphi_i'= \phi_i\circ \left( \psi_i- \psi_i'   \right)$ and $\psi_i-\psi_i'\in \mathscr{H}om_{\mathcal{O}_X}\left( \bigwedge^r T_{\mathcal{F}_0}, T_{\mathcal{F}_0} \right)|_{U_i}$. We claim that $\nabla_0^r\left(\varphi_i- \varphi_i' \right) - Q_r^i\left(\psi_i-\psi_i' \right)= \phi_i\circ \tilde{D}_r^i\left(\psi_i- \psi_i' \right)$. It is sufficient to show that $\nabla_0^r\left( \phi_i\circ \psi_i \right)- Q_r^i\left(\psi_i \right)=\phi_i\circ \tilde{D}_r^i\left(\psi_i \right)$ for $\psi_i\in \mathscr{H}om_{\mathcal{O}_X}\left( \bigwedge^r T_{\mathcal{F}_0}, T_{\mathcal{F}_0 } \right)|_{U_i}$. In fact, we note that
{\small{\begin{align*}
&\nabla_0^r\left( \phi_i\circ \psi_i\right)\left( T_{0i}^{\beta_1}\wedge \cdots \wedge T_{0i}^{\beta_{r+1}} \right)\\
& = \sum_{\alpha=1}^{r+1}\left(-1 \right)^{\alpha+1} \left[ T_{0i}^{\beta_\alpha}, \phi_i\circ \psi_i\left( T_{0i}^{\beta_1}, ... ,  \hat{T}_{0i}^{\beta_\alpha}, ... , T_{0i}^{\beta_{r+1}}     \right)  \right] +\sum_{\alpha<\gamma} (-1)^{\alpha+ \gamma}\phi_i\circ \psi_i \left( \left[ T_{0i}^{\beta_\alpha}, T_{0i}^{\beta_\gamma}\right], T_{0i}^{\beta_1},... \hat{T}_{0i}^{\beta_{\alpha}},..., \hat{T}_{0i}^{\beta_\gamma}, ..., T_{0i}^{\beta_{r+1}} \right)
\end{align*}}}
On the other hand, since $\left[V, \phi_i\left( W \right)\right]-\left[ W, \phi_i\left( V\right)\right]- \phi_i\left(\left[ V, W\right] \right)=0$ for $V, W\in T_{\mathcal{F}_0}$, we see that
{\small{\begin{align*}
 &\phi_i\circ \tilde{D}_r^i\left( \psi_i\right)\left(T_{0i}^{\beta_1} \wedge \cdots \wedge T_{0i}^{\beta_{r+1}} \right)\\
 &=\phi_i\left(  \sum_{\alpha=1}^{r+1}\left(-1 \right)^{\alpha+1} \left[ T_{0i}^{\beta_\alpha}, \psi_i\left( T_{0i}^{\beta_1}, ... ,  \hat{T}_{0i}^{\beta_\alpha}, ... , T_{0i}^{\beta_{r+1}}     \right)  \right] +\sum_{\alpha<\gamma} (-1)^{\alpha+ \gamma} \psi_i \left( \left[ T_{0i}^{\beta_\alpha}, T_{0i}^{\beta_\gamma}\right], T_{0i}^{\beta_1},... \hat{T}_{0i}^{\beta_{\alpha}},..., \hat{T}_{0i}^{\beta_\gamma}, ..., T_{0i}^{\beta_{r+1}} \right)            \right)\\
 &=\sum_{\alpha=1}^{r+1}(-1)^{\alpha+1}\left[ T_{0i}^{\beta_\alpha}, \phi_i\circ \psi_i\left( T_{0i}^{\beta_1}, ... ,  \hat{T}_{0i}^{\beta_\alpha}, ... , T_{0i}^{\beta_{r+1}}     \right) \right] - \sum_{\alpha=1}^{r+1}(-1)^{\alpha+1} \left[   \psi_i\left( T_{0i}^{\beta_1}, ... ,  \hat{T}_{0i}^{\beta_\alpha}, ... , T_{0i}^{\beta_{r+1}}     \right) , \phi_i\left( T_{0i}^{\beta_\alpha} \right)     \right]\\
 &+ \sum_{\alpha<\gamma} (-1)^{\alpha+ \gamma}\phi_i\circ \psi_i \left( \left[ T_{0i}^{\beta_\alpha}, T_{0i}^{\beta_\gamma}\right], T_{0i}^{\beta_1},... \hat{T}_{0i}^{\beta_{\alpha}},..., \hat{T}_{0i}^{\beta_\gamma}, ..., T_{0i}^{\beta_{r+1}} \right)
\end{align*}}}
This proves the claim. We show that $d_L^r(r>0)$ is well-defined: in other words, if $\overline{\left(\varphi_i, \psi_i \right)}$ on $U_i$ and $\overline{\left(\varphi_j, \psi_j \right)}$ on $U_j$ are equal on $U_{ij}$, then $d_L^r \left( \overline{\left(\varphi_i, \psi_i \right) } \right)= d_L^r\left( \overline{ \left( \varphi_j, \psi_j \right) }\right)$. In fact, we note that $\left(\varphi_i, \psi_i \right)$ on $U_i$ is transformed into $\left(\varphi_i^j , \psi_i \right)$ on $U_j$ where
\begin{align}\label{fi1}
\varphi_i^j\left( T_{0i}^{\beta_1},..., T_{0i}^{\beta_r}\right) = \varphi_i\left( T_{0i}^{\beta_1},..., T_{0i}^{\beta_r}\right) - \left[\psi_i\left(T_{0i}^{\beta_1},..., T_{0i}^{\beta_r} \right) , \log f_{ij} \right]
\end{align}
Since $\overline{\left(\varphi_i, \psi_i \right)}=\overline{\left(\varphi_j, \psi_j \right)}$, we have
\begin{align}\label{iv10}
\left( \psi_i- \psi_j\right)\left( T_{0i}^{\beta_1},...., T_{0i}^{\beta_r} \right)=\psi_i\left( T_{0i}^{\beta_1},..., T_{0i}^{\beta_r}\right)- \sum_{\gamma_1,..., \gamma_r=1}^p r_{0ij}^{\beta_1\gamma_1}\cdots r_{0ij}^{\beta_r \gamma_r} \psi_j\left(T_{0j}^{\gamma_1},..., T_{0j}^{\gamma_r} \right)\in T_{\mathcal{F}_0}
\end{align}
and we have from $(\ref{fi1})$,
\begin{align}
&\varphi_i\left( T_{0i}^{\beta_1},..., T_{0i}^{\beta_r}\right) - \left[\psi_i\left(T_{0i}^{\beta_1},..., T_{0i}^{\beta_r} \right) , \log f_{ij} \right]- \varphi_j\left( T_{0i}^{\beta_1},..., T_{0i}^{\beta_r} \right) =   \phi_j\circ \left(\psi_i - \psi_j\right)\left(T_{0i}^{\beta_1},..., T_{0i}^{\beta_r} \right) \notag \\
&\iff \left( \varphi_i-\varphi_j\right)\left( T_{0i}^{\beta_1},..., T_{0i}^{\beta_r} \right) -  \left[\psi_i\left(T_{0i}^{\beta_1},..., T_{0i}^{\beta_r} \right) , \log f_{ij} \right]=  \phi_j\circ \left(\psi_i - \psi_j\right)\left(T_{0i}^{\beta_1},..., T_{0i}^{\beta_r} \right) \label{iv9}
\end{align}

We have to show that
\begin{align}
&\nabla_0^r\left(\varphi_i \right)\left( T_{0i}^{\beta_1},..., T_{0i}^{\beta_{r+1}} \right) - Q_r^i\left( \psi_i \right)\left(T_{0i}^{\beta_1},..., T_{0i}^{\beta_{r+1}} \right) -\left[\tilde{D}_r\left(\psi_i\right)\left( T_{0i}^{\beta_1},..., T_{0i}^{\beta_{r+1}} \right), \log f_{ij} \right] \label{iv7}\\
&-\left(   \nabla_0^r\left(\varphi_j \right)\left(  T_{0i}^{\beta_1},..., T_{0i}^{\beta_{r+1}}\right)   - \sum_{\gamma_1,..., \gamma_{r+1}=1}^p r_{0ij}^{\beta_1 \gamma_1}\cdots r_{0ij}^{\beta_{r+1} \gamma_{r+1}}Q_r^j\left( \psi_j \right)\left( T_{0j}^{\gamma_1},..., T_{0j}^{\gamma_{r+1}} \right)\right) \notag \\
&= \phi_j\left( \tilde{D}_r\left( \psi_i-\psi_j \right) \left( T_{0i}^{\beta_1},..., T_{0i}^{\beta_{r+1}} \right)     \right) \label{iv8}
\end{align}

First we compute $(\ref{iv7})$. Then since $\phi_j\left(\left[ V, W\right] \right)- \left[ V, \phi_j\left( W\right) \right] +  \left[ W, \phi_j\left( V\right) \right]=0$ for $V,W \in T_{\mathcal{F}_0}$ and from $(\ref{iv9})$, we have
{\Small{\begin{align*}
&\nabla_0^r\left(\varphi_i \right)\left( T_{0i}^{\beta_1},..., T_{0i}^{\beta_{r+1}} \right) - Q_r^i\left( \psi_i \right)\left(T_{0i}^{\beta_1},..., T_{0i}^{\beta_{r+1}} \right) -\left[\tilde{D}_r\left(\psi_i\right)\left( T_{0i}^{\beta_1},..., T_{0i}^{\beta_{r+1}} \right), \log f_{ij} \right]\\
&-\left(   \nabla_0^r\left(\varphi_j \right)\left(  T_{0i}^{\beta_1},..., T_{0i}^{\beta_{r+1}}\right)   - \sum_{\gamma_1,..., \gamma_{r+1}=1}^p r_{0ij}^{\beta_1 \gamma_1}\cdots r_{0ij}^{\beta_{r+1} \gamma_{r+1}}Q_r^j\left( \psi_j \right)\left( T_{0j}^{\gamma_1},..., T_{0j}^{\gamma_{r+1}} \right)\right)\\
&=\sum_{\alpha=1}^{r+1}(-1)^{\alpha+1}\left[ T_{0i}^{\beta_\alpha},\left(\varphi_i-\varphi_j \right)\left( T_{0i}^{\beta_1}, ..., \hat{T}_{0i}^{\beta_\alpha},..., T_{0i}^{\beta_{r+1}} \right) \right] + \sum_{\alpha<\gamma}(-1)^{\alpha + \gamma}\left(\varphi_i-\varphi_j \right)\left(\left[ T_{0i}^{\beta_\alpha}, T_{0i}^{\beta_\gamma} \right], T_{0i}^{\beta_1},..., T_{0i}^{\beta_\alpha}, ..., \hat{T}_{0i}^{\beta_\gamma},..., T_{0i}^{\beta_{r+1}} \right)\\
&-\sum_{\alpha=1}^{r+1}(-1)^{\alpha+1} \left[ \psi_i\left( T_{0i}^{\beta_1},... , \hat{T}_{0i}^{\beta_\alpha},..., T_{0i}^{\beta_{r+1}} \right), \phi_i\left( T_{0i}^{\beta_\alpha} \right) \right] - \sum_{\alpha=1}^{r+1}(-1)^{\alpha+1} \left[  \left[ T_{0i}^{\beta_\alpha}, \psi_i \left( T_{0i}^{\beta_1},..., \hat{T}_{0i}^{\beta_\alpha},..., T_{0i}^{\beta_{r+1}} \right)\right]  , \log f_{ij}  \right]\\
&-\sum_{\alpha< \gamma}(-1)^{\alpha+\gamma} \left[ \psi_i\left(\left[ T_{0i}^{\beta_\alpha}, T_{0i}^{\beta_\gamma} \right], T_{0i}^{\beta_1},.., \hat{T}_{0i}^{\beta_\alpha},..., \hat{T}_{0i}^{\beta_\gamma},..., T_{0i}^{\beta_{r+1}} \right), \log f_{ij}     \right] \\
&+ \sum_{\gamma_1,..., \gamma_{r+1}=1}^p r_{0ij}^{\beta_1\gamma_1} \cdots r_{0ij}^{\beta_{r+1}\gamma_{r+1}}\sum_{\alpha=1}^{r+1}(-1)^{\alpha+1}\left[\psi_j\left( T_{0j}^{\gamma_1},..., \hat{T}_{0j}^{\gamma_\alpha},..., T_{0j}^{\gamma_{r+1}} \right)  , \phi_j\left( T_{0j}^{\gamma_\alpha} \right)\right]\\
&=\sum_{\alpha=1}^{r+1}(-1)^{\alpha+1}\left[ T_{0i}^{\beta_\alpha}, \phi_j\circ \left(\psi_i- \psi_j \right)\left( T_{0i}^{\beta_1},..., \hat{T}_{0i}^{\beta_\alpha},..., T_{0i}^{\beta_{r+1}} \right) \right] + \sum_{\alpha=1}^{r+1} (-1)^{\alpha+1}\left[ \psi_i\left( T_{0i}^{\beta_1},..., \hat{T}_{0i}^{\beta_\alpha},..., T_{0i}^{\beta_{r+1}} \right), \left[ T_{0i}^{\beta_\alpha}, \log f_{ij}\right] \right]\\
&-\sum_{\alpha=1}^{r+1}(-1)^{\alpha+1} \left[ \psi_i\left( T_{0i}^{\beta_1},... , \hat{T}_{0i}^{\beta_\alpha},..., T_{0i}^{\beta_{r+1}} \right), \phi_i\left( T_{0i}^{\beta_\alpha} \right) \right] + \sum_{\alpha < \gamma}(-1)^{\alpha+\gamma} \phi_j\circ \left(\psi_i-\psi_j \right)\left( \left[ T_{0i}^{\beta_\alpha}, T_{0i}^{\beta_\gamma} \right], T_{0i}^{\beta_1},..., \hat{T}_{0i}^{\beta_\alpha}, ..., \hat{T}_{0i}^{\beta_\gamma},..., T_{0i}^{\beta_{r+1}}  \right)\\
&+ \sum_{\eta=1}^p r_{0ij}^{\beta_\alpha}  \sum_{\alpha=1}^{r+1}(-1)^{\alpha+1}\left[\psi_j\left( T_{0i}^{\beta_1},..., \hat{T}_{0j}^{\beta_\alpha},..., T_{0j}^{\beta_{r+1}} \right)  , \phi_j\left( T_{0j}^{\gamma_\alpha} \right)\right]\\
&= \phi_j\left(\sum_{\alpha=1}^{r+1}(-1)^{\alpha+1}\left[  T_{0i}^{\beta_\alpha}, \left( \psi_i- \psi_j\right)\left( T_{0i}^{\beta_1},..., \hat{T}_{0i}^{\beta_\alpha},..., T_{0i}^{\beta_{r+1}} \right) \right] \right) + \sum_{\alpha=1}^{r+1}(-1)^{\alpha+1}\left[ \left( \psi_i-\psi_j \right)\left(T_{0i}^{\beta_1},... , \hat{T}_{0i}^{\beta_\alpha},..., T_{0i}^{\beta_{r+1}} \right), \phi_j\left( T_{0i}^{\beta_\alpha} \right) \right] \\
& - \sum_{\alpha=1}^{r+1} (-1)^{\alpha+1} \left[ \psi_i\left( T_{0i}^{\beta_1},..., \hat{T}_{0i}^{\beta_\alpha}, ..., T_{0i}^{\beta_{r+1}} \right), \phi_j\left( T_{0i}^{\beta_\alpha} \right) \right]  + \sum_{\alpha < \gamma}(-1)^{\alpha+\gamma} \phi_j\circ \left(\psi_i-\psi_j \right)\left( \left[ T_{0i}^{\beta_\alpha}, T_{0i}^{\beta_\gamma} \right], T_{0i}^{\beta_1},..., \hat{T}_{0i}^{\beta_\alpha}, ..., \hat{T}_{0i}^{\beta_\gamma},..., T_{0i}^{\beta_{r+1}}  \right)\\
&+ \sum_{\eta=1}^p r_{0ij}^{\beta_\alpha}  \sum_{\alpha=1}^{r+1}(-1)^{\alpha+1}\left[\psi_j\left( T_{0i}^{\beta_1},..., \hat{T}_{0j}^{\beta_\alpha},..., T_{0j}^{\beta_{r+1}} \right)  , \phi_j\left( T_{0j}^{\gamma_\alpha} \right)\right]\\
&= \phi_j\left(\sum_{\alpha=1}^{r+1}(-1)^{\alpha+1}\left[  T_{0i}^{\beta_\alpha}, \left( \psi_i- \psi_j\right)\left( T_{0i}^{\beta_1},..., \hat{T}_{0i}^{\beta_\alpha},..., T_{0i}^{\beta_{r+1}} \right) \right] \right) -\sum_{\alpha=1}^{r+1}(-1)^{\alpha+1}\left[ \psi_j \left(T_{0i}^{\beta_1},... , \hat{T}_{0i}^{\beta_\alpha},..., T_{0i}^{\beta_{r+1}} \right), \phi_j\left( T_{0i}^{\beta_\alpha} \right) \right] \\
&  + \sum_{\alpha < \gamma}(-1)^{\alpha+\gamma} \phi_j\circ \left(\psi_i-\psi_j \right)\left( \left[ T_{0i}^{\beta_\alpha}, T_{0i}^{\beta_\gamma} \right], T_{0i}^{\beta_1},..., \hat{T}_{0i}^{\beta_\alpha}, ..., \hat{T}_{0i}^{\beta_\gamma},..., T_{0i}^{\beta_{r+1}}  \right)+ \sum_{\eta=1}^p r_{0ij}^{\beta_\alpha}  \sum_{\alpha=1}^{r+1}(-1)^{\alpha+1}\left[\psi_j\left( T_{0i}^{\beta_1},..., \hat{T}_{0i}^{\beta_\alpha},..., T_{0i}^{\beta_{r+1}} \right)  , \phi_j\left( T_{0j}^{\gamma_\alpha} \right)\right]\\
&= \phi_j\left(\sum_{\alpha=1}^{r+1}(-1)^{\alpha+1}\left[  T_{0i}^{\beta_\alpha}, \left( \psi_i- \psi_j\right)\left( T_{0i}^{\beta_1},..., \hat{T}_{0i}^{\beta_\alpha},..., T_{0i}^{\beta_{r+1}} \right) \right] \right) -\sum_{\alpha=1}^{r+1}(-1)^{\alpha+1}\sum_{\beta_\alpha=1}^p \left[ \psi_j \left(T_{0i}^{\beta_1},... , \hat{T}_{0i}^{\beta_\alpha},..., T_{0i}^{\beta_{r+1}} \right), r_{0ij}^{\beta_\alpha \gamma_\alpha} \right]\phi_j\left( T_{0j}^{\gamma_\alpha} \right)  \\
&  + \sum_{\alpha < \gamma}(-1)^{\alpha+\gamma} \phi_j\circ \left(\psi_i-\psi_j \right)\left( \left[ T_{0i}^{\beta_\alpha}, T_{0i}^{\beta_\gamma} \right], T_{0i}^{\beta_1},..., \hat{T}_{0i}^{\beta_\alpha}, ..., \hat{T}_{0i}^{\beta_\gamma},..., T_{0i}^{\beta_{r+1}}  \right)
\end{align*}}}

On the other hand, we compute $(\ref{iv8})$. First we compute $\tilde{D}_r\left( \psi_i-\psi_j \right) \left( T_{0i}^{\beta_1},..., T_{0i}^{\beta_{r+1}} \right)$. Then from $(\ref{iv10})$, we have

{\Small{\begin{align} \label{iv17}
&\tilde{D}_r\left( \psi_i-\psi_j \right) \left( T_{0i}^{\beta_1},..., T_{0i}^{\beta_{r+1}} \right)  \\
&= \sum_{\alpha=1}^{r+1}(-1)^{\alpha+1} \left[ T_{0i}^{\beta_\alpha},\psi_i\left( T_{0i}^{\beta_1},...,\hat{T}_{0i}^{\beta_\alpha},..., T_{0i}^{\beta_{r+1}} \right) \right] -  \sum_{\gamma_1,..., \gamma_{r+1}=1}^p r_{0ij}^{\beta_1\gamma_1} \cdots r_{0ij}^{\beta_{r+1} \gamma_{r+1}}\sum_{\alpha=1}^{r+1} (-1)^{\alpha+1} \left[T_{0j}^{\gamma_\alpha}, \psi_j\left( T_{0j}^{\gamma_1},..., \hat{T}_{0j}^{\gamma_\alpha},..., T_{0j}^{\gamma_{r+1}} \right) \right] \notag\\
&+ \sum_{\alpha <\gamma}(-1)^{\alpha+\gamma} \psi_i \left(\left[ T_{0i}^{\beta_\alpha}, T_{0i}^{\beta_\gamma}\right], T_{0i}^{\beta_1},..., \hat{T}_{0i}^{\beta_\alpha},..., \hat{T}_{0i}^{\beta_\gamma},..., T_{0i}^{\beta_{r+1}} \right) \notag \\
&- \sum_{\eta_1,...,\eta_{r+1}=1}^p r_{0ij}^{\beta_1\eta_1}\cdots r_{0ij}^{\beta_{r+1}\eta_{r+1}}\sum_{\alpha <\gamma}(-1)^{\alpha+\gamma} \psi_j\left( \left[ T_{0j}^{\eta_\alpha}, T_{0j}^{\eta_\gamma}   \right] , T_{0j}^{\eta_1},..., \hat{T}_{0j}^{\eta_\alpha} , \cdots, \hat{T}_{0j}^{\eta_\gamma},..., T_{0j}^{\eta_{r+1}}\right) \notag \\
&=  \sum_{\alpha=1}^{r+1}(-1)^{\alpha+1} \left[ T_{0i}^{\beta_\alpha},\psi_i\left( T_{0i}^{\beta_1},...,\hat{T}_{0i}^{\beta_\alpha},..., T_{0i}^{\beta_{r+1}} \right) \right] - \sum_{\alpha=1}^{r+1}(-1)^{\alpha+1}\left[ T_{0i}^{\beta_\alpha} , \psi_j\left( T_{0i}^{\beta_1},..., \hat{T}_{0i}^{\beta_\alpha},..., T_{0i}^{\beta_{r+1}} \right) \right]\notag \\
&+\sum_{\alpha=1}^{r+1}  (-1)^{\alpha+1}\sum_{\gamma_1,...,\widehat{\gamma_\alpha} , ... , \gamma_{r+1}=1}^p \left[ T_{0i}^{\beta_\alpha}, r_{0ij}^{\beta_1 \gamma_1}\cdots \widehat{r_{0ij}^{\beta_\alpha \gamma_\alpha}} \cdots r_{0ij}^{\beta_{r+1} \gamma_{r+1} } \right] \psi_j\left(T_{0j}^{\gamma_1},..., \hat{T}_{0j}^{\gamma_\alpha},..., T_{0j}^{\gamma_{r+1}} \right) \notag \\
& - \sum_{\alpha=1}^{r+1} (-1)^{\alpha+1}\sum_{\eta_\alpha=1}^p \left[ \psi_j\left( T_{0i}^{\beta_1},..., \hat{T}_{0i}^{\beta_\alpha},... , T_{0i}^{\beta_{r+1}} \right), r_{0ij}^{\beta_\alpha \eta_\alpha}\right] T_{0j}^{\eta_\alpha} \notag \\
&+ \sum_{\alpha <\gamma}(-1)^{\alpha+\gamma} \psi_i \left(\left[ T_{0i}^{\beta_\alpha}, T_{0i}^{\beta_\gamma}\right], T_{0i}^{\beta_1},..., \hat{T}_{0i}^{\beta_\alpha},..., \hat{T}_{0i}^{\beta_\gamma},..., T_{0i}^{\beta_{r+1}} \right) - \sum_{\alpha <\gamma}(-1)^{\alpha+\gamma} \psi_j \left(\left[ T_{0i}^{\beta_\alpha}, T_{0i}^{\beta_\gamma}\right], T_{0i}^{\beta_1},..., \hat{T}_{0i}^{\beta_\alpha},..., \hat{T}_{0i}^{\beta_\gamma},..., T_{0i}^{\beta_{r+1}} \right) \notag \\
&+ \sum_{\alpha <\gamma} (-1)^{\alpha+\gamma} \sum_{\eta_\gamma=1}^p \left[ T_{0i}^{\beta_\alpha}, r_{0ij}^{\beta_\gamma \eta_\gamma} \right] \psi_j\left( T_{0j}^{\eta_\gamma}, T_{0i}^{\beta_1},..., \hat{T}_{0i}^{\beta_\alpha},..., \hat{T}_{0i}^{\beta_\gamma},..., T_{0i}^{\beta_{r+1}} \right)\notag \\
&-  \sum_{\alpha <\gamma} (-1)^{\alpha+\gamma} \sum_{\eta_\alpha=1}^p \left[ T_{0i}^{\beta_\gamma}, r_{0ij}^{\beta_\alpha \eta_\alpha} \right] \psi_j\left( T_{0j}^{\eta_\alpha}, T_{0i}^{\beta_1},..., \hat{T}_{0i}^{\beta_\alpha},..., \hat{T}_{0i}^{\beta_\gamma},..., T_{0i}^{\beta_{r+1}} \right) \notag \\
&=  \sum_{\alpha=1}^{r+1}(-1)^{\alpha+1} \left[ T_{0i}^{\beta_\alpha},\psi_i\left( T_{0i}^{\beta_1},...,\hat{T}_{0i}^{\beta_\alpha},..., T_{0i}^{\beta_{r+1}} \right) \right] - \sum_{\alpha=1}^{r+1}(-1)^{\alpha+1}\left[ T_{0i}^{\beta_\alpha} , \psi_j\left( T_{0i}^{\beta_1},..., \hat{T}_{0i}^{\beta_\alpha},..., T_{0i}^{\beta_{r+1}} \right) \right] \notag \\
&+\sum_{\alpha=1}^{r+1}  (-1)^{\alpha+1}\sum_{\gamma_1,...,\widehat{\gamma_\alpha} , ... , \gamma_{r+1}=1}^p \left[ T_{0i}^{\beta_\alpha}, r_{0ij}^{\beta_1 \gamma_1}\cdots \widehat{r_{0ij}^{\beta_\alpha \gamma_\alpha}} \cdots r_{0ij}^{\beta_{r+1} \gamma_{r+1} } \right] \cancel{\psi_j\left(T_{0j}^{\gamma_1},..., \hat{T}_{0j}^{\gamma_\alpha},..., T_{0j}^{\gamma_{r+1}} \right)} \notag \\
& - \sum_{\alpha=1}^{r+1} (-1)^{\alpha+1}\sum_{\eta_\alpha=1}^p \left[ \psi_j\left( T_{0i}^{\beta_1},..., \hat{T}_{0i}^{\beta_\alpha},... , T_{0i}^{\beta_{r+1}} \right), r_{0ij}^{\beta_\alpha \eta_\alpha}\right] T_{0j}^{\eta_\alpha} \notag \\
&+ \sum_{\alpha <\gamma}(-1)^{\alpha+\gamma} \psi_i \left(\left[ T_{0i}^{\beta_\alpha}, T_{0i}^{\beta_\gamma}\right], T_{0i}^{\beta_1},..., \hat{T}_{0i}^{\beta_\alpha},..., \hat{T}_{0i}^{\beta_\gamma},..., T_{0i}^{\beta_{r+1}} \right) - \sum_{\alpha <\gamma}(-1)^{\alpha+\gamma} \psi_j \left(\left[ T_{0i}^{\beta_\alpha}, T_{0i}^{\beta_\gamma}\right], T_{0i}^{\beta_1},..., \hat{T}_{0i}^{\beta_\alpha},..., \hat{T}_{0i}^{\beta_\gamma},..., T_{0i}^{\beta_{r+1}} \right)\notag \\
&+ \sum_{\alpha <\gamma} (-1)^{\alpha+\gamma + \gamma} \sum_{\eta_\gamma=1}^p \left[ T_{0i}^{\beta_\alpha}, r_{0ij}^{\beta_\gamma \eta_\gamma} \right] \cancel{\psi_j\left(  T_{0i}^{\beta_1},..., \hat{T}_{0i}^{\beta_\alpha},..., T_{0j}^{\eta_\gamma},..., T_{0i}^{\beta_{r+1}} \right)} \notag \\
&-  \sum_{\alpha <\gamma} (-1)^{\alpha+\gamma+\alpha-1} \sum_{\eta_\alpha=1}^p \left[ T_{0i}^{\beta_\gamma}, r_{0ij}^{\beta_\alpha \eta_\alpha} \right] \cancel{ \psi_j\left(T_{0i}^{\beta_1},..., T_{0j}^{\eta_\alpha},..., \hat{T}_{0i}^{\beta_\gamma},..., T_{0i}^{\beta_{r+1}} \right)} \notag \\
&=  \sum_{\alpha=1}^{r+1}(-1)^{\alpha+1} \left[ T_{0i}^{\beta_\alpha},\left( \psi_i - \psi_j \right) \left( T_{0i}^{\beta_1},...,\hat{T}_{0i}^{\beta_\alpha},..., T_{0i}^{\beta_{r+1}} \right) \right] - \sum_{\alpha=1}^{r+1} (-1)^{\alpha+1}\sum_{\eta_\alpha=1}^p \left[ \psi_j\left( T_{0i}^{\beta_1},..., \hat{T}_{0i}^{\beta_\alpha},... , T_{0i}^{\beta_{r+1}} \right), r_{0ij}^{\beta_\alpha \eta_\alpha}\right] T_{0j}^{\eta_\alpha} \notag \\
&+ \sum_{\alpha <\gamma}(-1)^{\alpha+\gamma} \left(\psi_i - \psi_j \right) \left(\left[ T_{0i}^{\beta_\alpha}, T_{0i}^{\beta_\gamma}\right], T_{0i}^{\beta_1},..., \hat{T}_{0i}^{\beta_\alpha},..., \hat{T}_{0i}^{\beta_\gamma},..., T_{0i}^{\beta_{r+1}} \right) \notag
\end{align}}}
This implies that $(\ref{iv7})$ is same to $(\ref{iv8})$. Hence $d_L^r (r>0)$ is well-defined.

Next we show that $d_L^r$ is the differential, i.e. $d_L^{r}\circ d_L^{r-1}=0$. First we prove $d_L^1\circ d_L^0=0$. In fact,  for $\left(g_i, P_i \right)\in \mathcal{O}_X|_{U_i} \bigoplus T_X|_{U_i}$, we note that 
\begin{align*}
\tilde{D}_1^i \left( \tilde{\mathcal{L}}_{P_i} \right)\left( T_{0i}^\alpha, T_{0i}^\beta \right)&= \left[ T_{0i}^\alpha, \tilde{\mathcal{L}}_{P_i}\left(T_{0i}^\beta \right) \right] - \left[ T_{0i}^\beta, \tilde{\mathcal{L}}_{P_i}\left( T_{0i}^\alpha \right) \right] - \tilde{\mathcal{L}}_{P_i}\left( \left[ T_{0i}^\alpha, T_{0i}^\beta \right] \right)\\
&=\left[ T_{0i}^\alpha, \left[ P_i, T_{0i}^\beta \right] \right] - \left[ T_{0i}^\beta, \left[ P_i, T_{0i}^\alpha \right] \right] - \sum_{\gamma=1}^p g_{0i\alpha\beta}^\gamma \mathcal{L}_{P_i}\left( T_{0i}^\gamma \right) = \sum_{\gamma=1}^p \left[ P_i, g_{0i\alpha\beta}^\gamma \right] T_{0i}^\gamma
\end{align*}
and we note that
\begin{align*}
\nabla_0^1\left(\nabla_0^0(g_i)+ Q_i^0(P_i) \right)- Q_i^1\left(\tilde{\mathcal{L}}_{P_i}\right) = \nabla_0^1 Q_i^0\left(P_i \right) - Q_i^1\left( \tilde{\mathcal{L}}_{P_i}\right) 
\end{align*}
Then we have
\begin{align*}
&\nabla_0^1 Q_i^0\left(P_i \right)\left( T_{0i}^{\alpha}, T_{0i}^{\beta} \right) - Q_i^1\left( \tilde{\mathcal{L}}_{P_i}\right)\left( T_{0i}^{\alpha}, T_{0i}^{\beta} \right)\\
&= \left[ T_{0i}^{\alpha}, Q_i^0\left(P_i \right)\left( T_{0i}^{\beta}\right)\right]- \left[ T_{0i}^{\beta}, Q_i^0\left(P_i \right)\left( T_{0i}^{\alpha} \right) \right] - Q_i^0\left( P_i \right)\left(\left[ T_{0i}^{\alpha}, T_{0i}^{\beta} \right] \right)  - \left[ \tilde{\mathcal{L}}_{P_i}\left( T_{0i}^\beta \right) , \phi_i\left( T_{0i}^\alpha  \right)\right] + \left[ \tilde{\mathcal{L}}_{P_i}\left( T_{0i}^\alpha \right), \phi_i\left(T_{0i}^\beta \right) \right]\\
&=\left[ T_{0i}^\alpha, \left[ P_i, \phi_i\left( T_{0i}^\beta \right) \right] \right] -\left[ T_{0i}^\beta, \left[ P_i, \phi_i\left( T_{0i}^\alpha \right) \right]\right] -\sum_{\gamma=1}^p g_{0i\alpha\beta}^\gamma \left[ P_i, \phi_i\left( T_{0i}^\gamma \right) \right] - \left[ \left[ P_i, T_{0i}^\beta \right], \phi_i\left(T_{0i}^\alpha \right) \right] + \left[ \left[ P_i, T_{0i}^\alpha \right],  \phi_i \left( T_{0i}^\beta \right) \right]\\
&=\left[ P_i, \left[ T_{0i}^\alpha, \phi_i\left(T_{0i}^\beta \right) \right] \right]  - \left[ P_i,\left[ T_{0i}^\beta,  \phi_i\left( T_{0i}^\alpha \right) \right] \right]  - \left[ P_i, \phi_i\left(\left[ T_{0i}^\alpha, T_{0i}^\beta \right] \right) \right] + \sum_{\gamma=1}^p  \left[ P_i, g_{0i\alpha\beta}^\gamma \right] \phi_i\left( T_{0i}^\gamma \right) = \sum_{\gamma=1}^p \left[ P_i, g_{0i\alpha\beta}^\gamma \right] \phi_i\left( T_{0i}^\gamma \right)
\end{align*}
This prove $d_L^1\circ d_L^0=0$. In general, we prove that $d_L^{r+1}\circ d_L^r=0$ for $r\geq 1$. First we note that from the way of the proof in Appendix \ref{i4}, we see that
{\small{\begin{align}
&\tilde{D}_{r}\left( \tilde{D}_{r-1}\left(\psi_i \right) \right) \left( T_{0i}^{1}\wedge \cdots \wedge T_{0i}^{r+1} \right) \label{iv20} \\
&= \sum_{\alpha=1}^{r+1}(-1)^{\alpha+1}\left[ T_{0i}^{\alpha}, \tilde{D}_r\left(\psi_i \right)\left( T_{0i}^{1},..., \hat{T}_{0i}^{\alpha},..., T_{0i}^{r+1}   \right)   \right] + \sum_{\alpha <\gamma} (-1)^{\alpha + \gamma}\tilde{D}_r\left(\psi_i \right) \left( \left[ T_{0i}^{\alpha}, T_{0i}^{\gamma}    \right], T_{0i}^{1}, ...., \hat{T}_{0i}^{{\alpha}},..., \hat{T}_{0i}^{\gamma}, ..., T_{0i}^{{r+1}} \right) \notag \\
&= \sum_{\alpha=1}^{r+1}(-1)^{\alpha+1}\left[ T_{0i}^{\alpha}, \tilde{D}_r\left(\psi_i \right)\left( T_{0i}^{1},..., \hat{T}_{0i}^{\alpha},..., T_{0i}^{r+1}   \right)   \right] + \sum_{\alpha <\gamma}\sum_{\eta=1}^p (-1)^{\alpha + \gamma} g_{0i\alpha\gamma}^\eta \tilde{D}_r\left(\psi_i \right) \left( T_{0i}^{\eta}, T_{0i}^{1}, ...., \hat{T}_{0i}^{\alpha},..., \hat{T}_{0i}^{\gamma}, ..., T_{0i}^{{r+1}} \right) \notag  \\
&=  \sum_{\alpha=1}^{r+1}(-1)^{\alpha+1}\left[ T_{0i}^{\alpha}, \tilde{D}_r\left(\psi_i \right)\left( T_{0i}^{1},..., \hat{T}_{0i}^{\alpha},..., T_{0i}^{r+1}   \right)   \right] + \sum_{\alpha <\gamma}(-1)^{\alpha+\gamma} \sum_{\eta=1}^p g_{0i\alpha\gamma}^\eta \left[ T_{0i}^\eta, \psi_i\left( T_{0i}^1,..., \hat{T}_{0i}^\alpha,..., \hat{T}_{0i}^\gamma, ..., T_{0i}^{r+1} \right) \right] \notag \\
& + \sum_{\alpha<\gamma}\sum_{\eta=1}^p (-1)^{\alpha+\gamma} \sum_{\delta<\alpha} (-1)^{\delta+2} g_{0i\alpha\gamma}^\eta\left[ T_{0i}^\delta , \psi_i\left(T_{0i}^\eta , T_{0i}^1,..., \hat{T}_{0i}^\delta,...,\hat{T}_{0i}^\alpha,..., \hat{T}_{0i}^{\gamma},..., T_{0i}^{r+1}\right) \right] \notag \\ 
& + \sum_{\alpha<\gamma}\sum_{\eta=1}^p (-1)^{\alpha+\gamma} \sum_{\alpha<\delta<\gamma} (-1)^{\delta+1} g_{0i\alpha\gamma}^\eta\left[ T_{0i}^\delta , \psi_i\left(T_{0i}^\eta , T_{0i}^1,..., \hat{T}_{0i}^\alpha,...,\hat{T}_{0i}^\delta,..., \hat{T}_{0i}^{\gamma},..., T_{0i}^{r+1}\right) \right]  \notag \\ 
& + \sum_{\alpha<\gamma}\sum_{\eta=1}^p (-1)^{\alpha+\gamma} \sum_{\alpha <\gamma<\delta} (-1)^{\delta} g_{0i\alpha\gamma}^\eta\left[ T_{0i}^\delta , \psi_i\left(T_{0i}^\eta , T_{0i}^1,..., \hat{T}_{0i}^\alpha,...,\hat{T}_{0i}^\gamma,..., \hat{T}_{0i}^{\delta},..., T_{0i}^{r+1}\right) \right]  \notag
\\
&+ \sum_{\alpha<\gamma}\sum_{\eta=1}^p(-1)^{\alpha+\gamma} g_{0i\alpha\gamma}^\eta \left(\sum_{\delta<\alpha}  (-1)^{1+\delta+1}\psi_i\left( \left[T_{0i}^\eta, T_{0i}^{\delta} \right], T_{0i}^1,..., \hat{T}_{0i}^\delta, ..., \hat{T}_{0i}^\alpha,..., \hat{T}_{0i}^\gamma,..., T_{0i}^{r+1}  \right)  \right) \notag \\
&+ \sum_{\alpha<\gamma}\sum_{\eta=1}^p(-1)^{\alpha+\gamma} g_{0i\alpha\gamma}^\eta \left(\sum_{\alpha<\delta<\gamma}  (-1)^{1+\delta}\psi_i\left( \left[T_{0i}^\eta, T_{0i}^{\delta} \right], T_{0i}^1,..., \hat{T}_{0i}^\alpha, ..., \hat{T}_{0i}^\delta,..., \hat{T}_{0i}^\gamma,..., T_{0i}^{r+1}  \right)  \right) \notag \\
&+ \sum_{\alpha<\gamma}\sum_{\eta=1}^p(-1)^{\alpha+\gamma} g_{0i\alpha\gamma}^\eta \left(\sum_{\alpha<\gamma<\delta}  (-1)^{\delta}\psi_i\left( \left[T_{0i}^\eta, T_{0i}^{\delta} \right], T_{0i}^1,..., \hat{T}_{0i}^\alpha, ..., \hat{T}_{0i}^\gamma,..., \hat{T}_{0i}^\delta,..., T_{0i}^{r+1}  \right)  \right) + \cdots \notag \\
&= \sum_{\alpha<\gamma}(-1)^{\alpha+\gamma}\sum_{\eta=1}^p \left[ \psi_i\left( T_{0i}^1,..., \hat{T}_{0i}^\alpha, ..., \hat{T}_{0i}^\gamma, ..., T_{0i}^{r+1} \right), g_{0i\alpha\gamma}^\eta \right] T_{0i}^\eta  \notag
\end{align}}}

On the other hand, we have
\begin{align*}
\nabla_0^r\left( \nabla_0^{r-1}\left(\varphi_i \right) - Q_{r-1}^i\left(\psi_i \right) \right)- Q_r^i\left(\tilde{D}_{r-1}\left( \psi_i \right) \right)= -\nabla_0^r Q_{r-1}^i\left( \psi_i \right) - Q_r^i\left( \tilde{D}_{r-1}\left(\psi_i \right) \right)
\end{align*}
Then we have
{\tiny{\begin{align*}
&\nabla_0^r Q_{r-1}^i\left( \psi_i \right)\left( T_{0i}^{\beta_1},..., T_{0i}^{\beta_{r+1}} \right) + Q_r^i\left(\tilde{D}_{r-1}\left( \psi_i \right) \right)\left( T_{0i}^{\beta_1},..., T_{0i}^{\beta_{r+1}} \right)\\
&= \sum_{\alpha=1}^{r+1}(-1)^{\alpha+1}\left[ T_{0i}^{\beta_\alpha}  , Q_{r-1}^i\left( \psi_i\right)\left( T_{0i}^{\beta_1},..., \hat{T}_{0i}^{\beta_\alpha},..., T_{0i}^{\beta_{r+1} } \right)  \right] +\sum_{\alpha <\gamma}(-1)^{\alpha+\gamma} Q_{r-1}^i\left( \psi_i \right)\left(\left[ T_{0i}^{\beta_\alpha}, T_{0i}^{\beta_\gamma}\right], T_{0i}^{\beta_1},..., \hat{T}_{0i}^{\beta_\alpha},..., \hat{T}_{0i}^{\beta_\gamma},..., T_{0i}^{\beta_{r+1}}      \right) \\
&+ \sum_{\alpha=1}^{r+1}(-1)^{\alpha+1}\left[ \tilde{D}_{r-1}\left(\psi_i \right)\left( T_{0i}^{\beta_1},..., \hat{T}_{0i}^{\beta_\alpha},..., T_{0i}^{\beta_{r+1}}\right),  \phi_i\left( T_{0i}^{\beta_\alpha}\right) \right]\\
&=\sum_{\alpha=1}^{r+1}(-1)^{\alpha+1}\left[ T_{0i}^{\beta_\alpha}, \sum_{\gamma<\alpha} (-1)^{\gamma+1} \left[ \psi_i\left( T_{0i}^{\beta_1},..., \hat{T}_{0i}^{\beta_\gamma},..., \hat{T}_{0i}^{\beta_\alpha},..., T_{0i}^{\beta_{r+1}} \right), \phi_i\left( T_{0i}^{\beta_\gamma} \right) \right] \right]\\
&+ \sum_{\alpha=1}^{r+1} (-1)^{\alpha+1}\left[ T_{0i}^{\beta_\alpha}, \sum_{\alpha<\gamma}(-1)^{\gamma} \left[ \psi_i\left( T_{0i}^{\beta_1},...,\hat{T}_{0i}^{\beta_\alpha},..., \hat{T}_{0i}^{\beta_\gamma},..., T_{0i}^{\beta_{r+1}} \right) , \phi_i\left( T_{0i}^{\beta_\gamma} \right) \right] \right] \\
&+\sum_{\alpha<\gamma} (-1)^{\alpha+\gamma}\sum_{\eta=1}^p g_{0i\beta_\alpha \beta_\gamma}^\eta \left[ \psi_i\left(  T_{0i}^{\beta_1},..., \hat{T}_{0i}^{\beta_\alpha},..., \hat{T}_{0i}^{\beta_\gamma},..., T_{0i}^{\beta_{r+1}} \right) , \phi_i\left( T_{0i}^\eta \right) \right]\\
& + \sum_{\eta<\alpha<\gamma} (-1)^{\alpha+\gamma+ \eta} \left[ \psi_i\left(\left[ T_{0i}^{\beta_\alpha}, T_{0i}^{\beta_\gamma}\right], T_{0i}^{\beta_1},..., \hat{T}_{0i}^{\beta_\eta},..., \hat{T}_{0i}^{\beta_\alpha},..., \hat{T}_{0i}^{\beta_\gamma},..., T_{0i}^{\beta_{r+1}} \right) , \cancel{\phi_i\left( T_{0i}^{\beta_\eta} \right)} \right]\\
& + \sum_{\alpha<\eta <\gamma} (-1)^{\alpha+\gamma+ \eta+1} \left[ \psi_i\left(\left[ T_{0i}^{\beta_\alpha}, T_{0i}^{\beta_\gamma}\right], T_{0i}^{\beta_1},..., \hat{T}_{0i}^{\beta_\alpha},..., \hat{T}_{0i}^{\beta_\eta},..., \hat{T}_{0i}^{\beta_\gamma},..., T_{0i}^{\beta_{r+1}} \right) , \cancel{ \phi_i\left( T_{0i}^{\beta_\eta} \right)} \right]\\
& + \sum_{\alpha<\gamma<\eta} (-1)^{\alpha+\gamma+ \eta} \left[ \psi_i\left(\left[ T_{0i}^{\beta_\alpha}, T_{0i}^{\beta_\gamma}\right], T_{0i}^{\beta_1},..., \hat{T}_{0i}^{\beta_\alpha},..., \hat{T}_{0i}^{\beta_\gamma},..., \hat{T}_{0i}^{\beta_\eta},..., T_{0i}^{\beta_{r+1}} \right) , \cancel{\phi_i\left( T_{0i}^{\beta_\eta} \right) } \right]\\
&+\sum_{\alpha=1}^{r+1}(-1)^{\alpha+1}\left[ \sum_{\gamma<\alpha} (-1)^{\gamma+1} \left[ T_{0i}^{\beta_\gamma},\psi_i\left( T_{0i}^{\beta_1},...,\hat{T}_{0i}^{\beta_\gamma},..., \hat{T}_{0i}^{\beta_\alpha},..., T_{0i}^{\beta_{r+1}} \right) \right]       , \phi_i\left( T_{0i}^{\beta_\alpha} \right)   \right]\\
&+\sum_{\alpha=1}^{r+1}(-1)^{\alpha+1}\left[ \sum_{\alpha<\gamma} (-1)^{\gamma} \left[ T_{0i}^{\beta_\gamma},\psi_i\left( T_{0i}^{\beta_1},...,\hat{T}_{0i}^{\beta_\alpha},..., \hat{T}_{0i}^{\beta_\gamma},..., T_{0i}^{\beta_{r+1}} \right) \right]       , \phi_i\left( T_{0i}^{\beta_\alpha} \right)   \right] \\
&+ \sum_{\alpha=1}^{r+1}(-1)^{\alpha+1} \left[  \sum_{\gamma<\eta<\alpha}(-1)^{\gamma+\eta} \psi_i\left(\left[ T_{0i}^{\beta_\gamma}, T_{0i}^{\beta_\eta}\right], T_{0i}^{\beta_1},..., \hat{T}_{0i}^{\beta_\gamma},... \hat{T}_{0i}^{\beta_\eta},..., \hat{T}_{0i}^{\beta_\alpha},..., T_{0i}^{\beta_{r+1}} \right)            , \cancel{ \phi_i\left( T_{0i}^{\beta_\alpha} \right)} \right]\\
&+ \sum_{\alpha=1}^{r+1}(-1)^{\alpha+1} \left[  \sum_{\gamma<\alpha<\eta}(-1)^{\gamma+\eta+1} \psi_i\left(\left[ T_{0i}^{\beta_\gamma}, T_{0i}^{\beta_\eta}\right], T_{0i}^{\beta_1},..., \hat{T}_{0i}^{\beta_\gamma},... \hat{T}_{0i}^{\beta_\alpha},..., \hat{T}_{0i}^{\beta_\eta},..., T_{0i}^{\beta_{r+1}} \right)            , \cancel{\phi_i\left( T_{0i}^{\beta_\alpha} \right)} \right]\\
&+ \sum_{\alpha=1}^{r+1}(-1)^{\alpha+1} \left[  \sum_{\alpha<\gamma<\eta}(-1)^{\gamma+\eta} \psi_i\left(\left[ T_{0i}^{\beta_\gamma}, T_{0i}^{\beta_\eta}\right], T_{0i}^{\beta_1},..., \hat{T}_{0i}^{\beta_\alpha},... \hat{T}_{0i}^{\beta_\gamma},..., \hat{T}_{0i}^{\beta_\eta},..., T_{0i}^{\beta_{r+1}} \right)            ,  \cancel{\phi_i\left( T_{0i}^{\beta_\alpha} \right)} \right]
\end{align*}}}
Then we have
{\tiny{\begin{align*}
&\nabla_0^r Q_{r-1}^i\left( \psi_i \right)\left( T_{0i}^{\beta_1},..., T_{0i}^{\beta_{r+1}} \right) + Q_r^i\left(\tilde{D}_{r-1}\left( \psi_i \right) \right)\left( T_{0i}^{\beta_1},..., T_{0i}^{\beta_{r+1}} \right)\\
&=\sum_{\gamma<\alpha} (-1)^{\alpha+\gamma}\left[ T_{0i}^{\beta_\alpha}, \left[ \psi_i\left( T_{0i}^{\beta_1},..., \hat{T}_{0i}^{\beta_\gamma},..., \hat{T}_{0i}^{\beta_\alpha},..., T_{0i}^{\beta_{r+1}} \right), \phi_i\left( T_{0i}^{\beta_\gamma} \right) \right] \right]+ \sum_{\alpha<\gamma} (-1)^{\alpha+\gamma+1}\left[ T_{0i}^{\beta_\alpha}, \left[ \psi_i\left( T_{0i}^{\beta_1},...,\hat{T}_{0i}^{\beta_\alpha},..., \hat{T}_{0i}^{\beta_\gamma},..., T_{0i}^{\beta_{r+1}} \right) , \phi_i\left( T_{0i}^{\beta_\gamma} \right) \right] \right]\\
&+\sum_{\alpha<\gamma} (-1)^{\alpha+\gamma} \left[ \psi_i\left(  T_{0i}^{\beta_1},..., \hat{T}_{0i}^{\beta_\alpha},..., \hat{T}_{0i}^{\beta_\gamma},..., T_{0i}^{\beta_{r+1}} \right) , \phi_i\left(\left[ T_{0i}^{\beta_\alpha}, T_{0i}^{\beta_\gamma}   \right] \right) \right]  - \sum_{\alpha < \gamma} (-1)^{\alpha+ \gamma} \sum_{\eta=1}^p\left[ \psi_i\left( T_{0i}^{\beta_1},..., \hat{T}_{0i}^{\beta_\alpha}, ..., \hat{T}_{0i}^{\beta_\gamma},..., T_{0i}^{\beta_{r+1}} \right) , g_{0\beta_\alpha \beta_\gamma}^\eta\right] \phi_i \left( T_{0i}^\eta \right) \\
&+\sum_{\gamma<\alpha}(-1)^{\alpha+\gamma}\left[  \left[ T_{0i}^{\beta_\gamma},\psi_i\left( T_{0i}^{\beta_1},...,\hat{T}_{0i}^{\beta_\gamma},..., \hat{T}_{0i}^{\beta_\alpha},..., T_{0i}^{\beta_{r+1}} \right) \right]       , \phi_i\left( T_{0i}^{\beta_\alpha} \right)   \right]+\sum_{\alpha<\gamma } (-1)^{\alpha+\gamma+1}\left[ \left[ T_{0i}^{\beta_\gamma},\psi_i\left( T_{0i}^{\beta_1},...,\hat{T}_{0i}^{\beta_\alpha},..., \hat{T}_{0i}^{\beta_\gamma},..., T_{0i}^{\beta_{r+1}} \right) \right]       , \phi_i\left( T_{0i}^{\beta_\alpha} \right)   \right] \\
&=  \sum_{\alpha<\gamma}(-1)^{\alpha+\gamma} \left[ \psi_i\left( T_{0i}^{\beta_1},..., \hat{T}_{0i}^{\beta_\alpha},..., \hat{T}_{0i}^{\beta_\gamma},..., T_{0i}^{\beta_{r+1}} \right) , \left[  T_{0i}^{\beta_\gamma}, \phi_i\left( T_{0i}^{\beta_\alpha} \right)\right] \right] - \sum_{\alpha <\gamma} (-1)^{\alpha+\gamma} \left[ \psi_i\left(T_{0i}^{\beta_1},..., \hat{T}_{0i}^{\beta_\alpha},..., \hat{T}_{0i}^{\beta_\gamma},..., T_{0i}^{\beta_{r+1}} \right), \left[ T_{0i}^{\beta_\alpha}, \phi_i\left(T_{0i}^{\beta_\gamma} \right)\right] \right]\\
&+\sum_{\alpha<\gamma} (-1)^{\alpha+\gamma} \left[ \psi_i\left(  T_{0i}^{\beta_1},..., \hat{T}_{0i}^{\beta_\alpha},..., \hat{T}_{0i}^{\beta_\gamma},..., T_{0i}^{\beta_{r+1}} \right) , \phi_i\left(\left[ T_{0i}^{\beta_\alpha}, T_{0i}^{\beta_\gamma}   \right] \right) \right]  - \sum_{\alpha < \gamma} (-1)^{\alpha+ \gamma} \sum_{\eta=1}^p\left[ \psi_i\left( T_{0i}^{\beta_1},..., \hat{T}_{0i}^{\beta_\alpha}, ..., \hat{T}_{0i}^{\beta_\gamma},..., T_{0i}^{\beta_{r+1}} \right) , g_{0\beta_\alpha \beta_\gamma}^\eta\right] \phi_i \left( T_{0i}^\eta \right)\\
&=  - \sum_{\alpha < \gamma} (-1)^{\alpha+ \gamma} \sum_{\eta=1}^p\left[ \psi_i\left( T_{0i}^{\beta_1},..., \hat{T}_{0i}^{\beta_\alpha}, ..., \hat{T}_{0i}^{\beta_\gamma},..., T_{0i}^{\beta_{r+1}} \right) , g_{0\beta_\alpha \beta_\gamma}^\eta\right] \phi_i \left( T_{0i}^\eta \right)
\end{align*}}}
This proves $d_L^{r}\circ d_L^{r-1}=0$ for $r>2$.

Let $\left(L, \nabla_L\right)$ and $\left(L', \nabla_{L'} \right)$ be two foliated invertible sheaves represented by $\left( \left\{\phi_i\right\}, \left\{f_{ij}\right\}\right)$ and $\left(\left\{ \phi_i' \right\}, \left\{f_{ij}' \right\}\right)$ respectively. Assume that $c \left(L,\nabla_L \right)=c \left(L', \nabla_{L'}\right)\in \mathbb{H}^1\left(X, \Omega_X^{1\bullet}\right)$. Then there exists $\left\{h_i\right\}\in C^0\left(X, \Omega_X^1\right)$ such that $h_i-h_j=d\log f_{ij}-d\log f_{ij}'$ and $F\left(h_i\right)\left(T\right)= i_{T}\left(h_i\right)=  \phi_i\left(T\right)-\phi_i' \left(T\right)$ for $T\in \Gamma\left(U_i, T_{\mathcal{F}_0}\right),\alpha=1,...,p$. We show that the complex $\left(\mathcal{E}_L^\bullet, d_L \right)$ associated with $\left(\left\{d\log f_{ij}\right\} , \left\{\phi_i\right\}\right)$ is isomorphic to the complex $\left(\mathcal{E}_{L'}^\bullet , d_{L'}\right)$ associated with $\left(\left\{d\log f_{ij}' \right\}, \left\{\phi_i' \right\}\right)$. Since $X$ is a compact K\"ahler manifold and $L\otimes L'^{-1}$ has the trivial Chern class, we may assume that $f_{ij}\cdot f_{ij}'=a_{ij}$ is a constant, so that $h_i- h_j=0$. Hence $\left\{ h_i \right\}$ defines a global $1$-from $H\in H^0\left(X, \Omega_X^1 \right)$ such that $d H=0$. So we may assume that there exist $\left\{ c_i \right\} \in C^0\left( \mathcal{U}, \mathcal{O}_X \right)$ such that $dc_i= h_i$. Now we define $\Phi:\left( \mathcal{E}_L^\bullet , d_L \right) \cong \left( \mathcal{E}_{L'}^\bullet, d_{L'} \right)$. We $\Phi=\left\{ \Phi_r \right\}$ locally in the following way: for $r=0$ we define
\begin{align*}
\Phi_0: \mathcal{E}_L|_{U_i} \cong \mathcal{O}_X |_{U_i} \bigoplus T_X|_{U_i} &\to \mathcal{E}_{L'}|_{U_i}\cong \mathcal{O}_X|_{U_i} \bigoplus T_X|_{U_i} \\
 \left(a, b \right) &\mapsto \left( a+ i_{b}(h_i) , b\right)
\end{align*}
and for $r>0$ we define
{\Small{\begin{align*}
\Phi_r: \frac{\mathcal{E}_L^r}{\mathcal{G}_L^r}|_{U_i} \cong \frac{\mathscr{H}om_{\mathcal{O}_X}\left( \bigwedge^r T_{\mathcal{F}_0}, \mathcal{O}_X \right)|_{U_i} \bigoplus \mathscr{H}om_{\mathcal{O}_X}\left( \bigwedge^r T_{\mathcal{F}_0}, T_X \right) |_{U_i}}{\left\{\left(\varphi_i,\psi_i\right)|\varphi_i=\phi_i\circ \psi_i , \psi_i\in \mathscr{H}om_{\mathcal{O}_X}\left( \bigwedge^r T_{\mathcal{F}_0} , T_{\mathcal{F}_0} \right) |_{U_i}\right\}}         & \to \frac{\mathcal{E}_{L'}^r}{\mathcal{G}_{L'}^r}|_{U_i} \cong \frac{\mathscr{H}om_{\mathcal{O}_X}\left( \bigwedge^r T_{\mathcal{F}_0}, \mathcal{O}_X \right)|_{U_i} \bigoplus \mathscr{H}om_{\mathcal{O}_X}\left( \bigwedge^r T_{\mathcal{F}_0}, T_X \right) |_{U_i}}{\left\{\left(\varphi_i,\psi_i\right)|\varphi_i=\phi_i\circ \psi_i , \psi_i\in \mathscr{H}om_{\mathcal{O}_X}\left( \bigwedge^r T_{\mathcal{F}_0} , T_{\mathcal{F}_0} \right) |_{U_i}\right\}} \\
\overline{\left(a, b \right) }& \mapsto \overline{ \left( \tilde{a} , b \right) }
\end{align*}}}
where $\tilde{a}\left( W \right)= a\left(W\right)- i_{b\left(W\right)} (h_i)$ for $W\in \bigwedge^r T_{\mathcal{F}_0}$. This is independent of choice of $\left(a,b \right)$. In fact, if $\left(a,b \right)=\left(a',b' \right)$, i.e. $a-a'= \phi_i\circ \left(b- b' \right)$. Then
\begin{align*}
\left(\tilde{a}- \tilde{a}' \right)\left( W\right)= \left(a- a' \right) \left(W\right) - i_{\left( b-b'\right) \left( W \right)}(h_i)= \phi_i\left( \left( b- b'\right)\left( W\right)     \right) - i_{ \left( b- b'  \right)\left( W \right)} \left( h_i \right)=\phi_i' \left(\left(b- b'\right)\left( W \right) \right)
\end{align*}
We claim that $\Phi=\left\{ \Phi_r\right\}$ is well-defined. First we show that $\Phi=\left\{ \Phi_r \right\}$ is compatible with $\left\{ U_i\right\}$: for $r=0$, we show that the following diagram commutes:
\begin{center}
$\begin{CD}
\mathcal{E}_L|_{U_j}\cong \mathcal{O}_X|_{U_j}\bigoplus T_X|_{U_j} @>\phi_0>> \mathcal{E}_{L'}|_{U_j}\cong \mathcal{O}_X|_{U_j} \bigoplus T_X|_{U_j} \\
@A\cong A\textnormal{on}\,\,\, U_{ij}A @A\cong A\textnormal{on}\,\,\, U_{ij} A \\
\mathcal{E}_L|_{U_i} \cong \mathcal{O}_X|_{U_i} \bigoplus T_X|_{U_i} @>\phi_0>> \mathcal{E}_{L'}|_{U_i}\cong \mathcal{O}_X|_{U_i} \bigoplus T_X|_{U_i}
\end{CD}$
\end{center}
In fact, $\left( a, b \right)\in \mathcal{E}_L|_{U_i}\to \left( a+ \left[ b , \log f_{ij} \right], b\right) \in \mathcal{L}_L|_{U_j}\xrightarrow{\Phi_0} \left(a+ \left[ b, \log f_{ij} \right] + i_b \left( h_j\right) , b \right)$ and $\left(a, b \right)\in \mathcal{E}_L|_{U_i} \xrightarrow{\phi_0} \left( a + i_{b} (h_i) , b \right)\in \mathcal{E}_{L'}|_{U_i} \to \left( a+ i_b(h_i)+ \left[ b, \log f_{ij}'\right], b \right)\in \mathcal{E}_{L'}|_{U_j}$ which are equal since $i_{b}\left(h_i- h_j \right)=\left[ b, \log f_{ij} - \log f_{ij}'\right]$. On the other hand, for $r>0$, we show that the following diagram commutes:
\begin{center}
$\begin{CD}
\frac{\mathcal{E}_L^r}{\mathcal{G}_L^r}|_{U_j} \cong \frac{\mathscr{H}om_{\mathcal{O}_X}\left( \bigwedge^r T_{\mathcal{F}_0}, \mathcal{O}_X \right)|_{U_j} \bigoplus \mathscr{H}om_{\mathcal{O}_X}\left( \bigwedge^r T_{\mathcal{F}_0}, T_X \right) |_{U_j}}{\left\{\left(\varphi_j,\psi_j\right)|\varphi_i=\phi_j\circ \psi_j , \psi_j\in \mathscr{H}om_{\mathcal{O}_X}\left( \bigwedge^r T_{\mathcal{F}_0} , T_{\mathcal{F}_0} \right) |_{U_j}\right\}}         @> \Phi_r >> \frac{\mathcal{E}_{L'}^r}{\mathcal{G}_{L'}^r}|_{U_j} \cong \frac{\mathscr{H}om_{\mathcal{O}_X}\left( \bigwedge^r T_{\mathcal{F}_0}, \mathcal{O}_X \right)|_{U_i} \bigoplus \mathscr{H}om_{\mathcal{O}_X}\left( \bigwedge^r T_{\mathcal{F}_0}, T_X \right) |_{U_j}}{\left\{\left(\varphi_j,\psi_j\right)|\varphi_j=\phi_j'\circ \psi_j , \psi_j\in \mathscr{H}om_{\mathcal{O}_X}\left( \bigwedge^r T_{\mathcal{F}_0} , T_{\mathcal{F}_0} \right) |_{U_j}\right\}} \\
@A\cong A\textnormal{on}\,\,\, U_{ij}A @A\cong A\textnormal{on}\,\,\, U_{ij}A  \\
\frac{\mathcal{E}_L^r}{\mathcal{G}_L^r}|_{U_i} \cong \frac{\mathscr{H}om_{\mathcal{O}_X}\left( \bigwedge^r T_{\mathcal{F}_0}, \mathcal{O}_X \right)|_{U_i} \bigoplus \mathscr{H}om_{\mathcal{O}_X}\left( \bigwedge^r T_{\mathcal{F}_0}, T_X \right) |_{U_i}}{\left\{\left(\varphi_i,\psi_i\right)|\varphi_i=\phi_i\circ \psi_i , \psi_i\in \mathscr{H}om_{\mathcal{O}_X}\left( \bigwedge^r T_{\mathcal{F}_0} , T_{\mathcal{F}_0} \right) |_{U_i}\right\}}         @> \Phi_r >> \frac{\mathcal{E}_{L'}^r}{\mathcal{G}_{L'}^r}|_{U_i} \cong \frac{\mathscr{H}om_{\mathcal{O}_X}\left( \bigwedge^r T_{\mathcal{F}_0}, \mathcal{O}_X \right)|_{U_i} \bigoplus \mathscr{H}om_{\mathcal{O}_X}\left( \bigwedge^r T_{\mathcal{F}_0}, T_X \right) |_{U_i}}{\left\{\left(\varphi_i,\psi_i\right)|\varphi_i=\phi_i' \circ \psi_i , \psi_i\in \mathscr{H}om_{\mathcal{O}_X}\left( \bigwedge^r T_{\mathcal{F}_0} , T_{\mathcal{F}_0} \right) |_{U_i}\right\}}
\end{CD}$
\end{center}
In fact, $\overline{\left( a, b\right)}\in \frac{\mathcal{E}_L^r}{\mathcal{G}_L^r}|_{U_i}\to \overline{\left(a', b \right)} \in \frac{\mathcal{E}_L^r}{\mathcal{G}_L^r}|_{U_j} \xrightarrow{\Phi_r}\left(\tilde{a}', b \right)\in \frac{\mathcal{E}_{L'}^r}{\mathcal{G}_{L'}^r}$, where $a\left( W \right)=a'\left(W\right) + \left[ b\left( W\right), \log f_{ij}\right]$ and $\tilde{a}'\left( W \right)= a'\left( W \right) - i_{b\left( W \right)}\left( h_j \right)$ for $W\in \bigwedge^r T_{\mathcal{F}_0}$, and $\overline{\left( a, b\right)}\in \frac{\mathcal{E}_L^r}{\mathcal{G}_L^r}|_{U_i} \xrightarrow{\Phi_r} \left( \tilde{a}, b \right)\in \frac{\mathcal{E}_{L'}^r}{\mathcal{G}_{L'}^r}|_{U_i} \to \left( \tilde{a}'' , b\right)\in \frac{\mathcal{E}_{L'}^r}{\mathcal{G}_{L'}^r}|_{U_j}$, where $\tilde{a}(W)= a(W)- i_{b(W)}( h_i) $ and $\tilde{a}(W)= \tilde{a}''(W)+\left[ b(W), \log f_{ij}' \right]$ for $W\in \bigwedge^r T_{\mathcal{F}_0}$ which are equal since
\begin{align*}
\tilde{a}'(W)&= a'(W)- i_{b\left( W \right)}\left( h_j \right) = a\left( W \right)- \left[ b\left( W \right), \log f_{ij} \right] - i_{b(W)}\left(h_j\right)= \tilde{a}(W) + i_{b(W)}(h_i) - \left[ b(W), \log f_{ij} \right] - i_{b(W)}\left( h_j \right) \\
&=\tilde{a}''(W) + \left[ b(W), \log f_{ij}' \right] + i_{b(W)}(h_i)- \left[ b(W), \log f_{ij} \right] - i_{b(W)}\left( h_j \right) = \tilde{a}''(W)
\end{align*}
Next we show that $\Phi \circ d_L= d_L' \circ \Phi$: for $r=0$, the following diagram commutes:
\begin{center}
$\begin{CD}
\frac{\mathcal{E}_L^1}{\mathcal{G}_L^1}|_{U_j} \cong \frac{\mathscr{H}om_{\mathcal{O}_X}\left( T_{\mathcal{F}_0}, \mathcal{O}_X \right)|_{U_i} \bigoplus \mathscr{H}om_{\mathcal{O}_X}\left( T_{\mathcal{F}_0}, T_X \right) |_{U_i}}{\left\{\left(\varphi_i,\psi_i\right)|\varphi_i=\phi_j\circ \psi_i, \psi_i\in \mathscr{H}om_{\mathcal{O}_X}\left(T_{\mathcal{F}_0} , T_{\mathcal{F}_0} \right) |_{U_i}\right\}}         @> \Phi_1 >> \frac{\mathcal{E}_{L'}^1}{\mathcal{G}_{L'}^1}|_{U_i} \cong \frac{\mathscr{H}om_{\mathcal{O}_X}\left( T_{\mathcal{F}_0}, \mathcal{O}_X \right)|_{U_i} \bigoplus \mathscr{H}om_{\mathcal{O}_X}\left( T_{\mathcal{F}_0}, T_X \right) |_{U_i}}{\left\{\left(\varphi_i,\psi_i\right)|\varphi_i=\phi_i'\circ \psi_j , \psi_j\in \mathscr{H}om_{\mathcal{O}_X}\left(  T_{\mathcal{F}_0} , T_{\mathcal{F}_0} \right) |_{U_i}\right\}}\\
@Ad_L^0AA @Ad_{L'}^0AA \\
\mathcal{E}_L|_{U_i} \cong  \mathcal{O}_X|_{U_i} \bigoplus T_X|_{U_i} @>\Phi_0 >> \mathcal{E}_{L'}|_{U_i} \cong \mathcal{O}_X|_{U_i} \bigoplus T_X|_{U_i}
\end{CD}$
\end{center}
In fact, $(a,b)\in \mathcal{E}_L|_{U_i}\xrightarrow{d_L^0} \overline{\left( \nabla_0^0(a) + Q_i^0(a),\tilde{\mathcal{L}}_b \right)}\xrightarrow{\Phi_1} \overline{ \left( A, \tilde{\mathcal{L}}_b  \right) }$, where $A\left(W \right)=\nabla_0^0(a)(T_{0i}^\alpha)+ Q_i^0(b)(T_{0i}^\alpha)- i_{\left[ b, T_{0i}^\alpha \right]}\left(h_i \right)$ for $T_{0i}^\alpha \in T_{\mathcal{F}_0},\alpha=1 ,...,p$, and $(a,b)\in \mathcal{E}_L|_{U_i} \xrightarrow{\phi_0} \left(\tilde{a}, b \right)\in \mathcal{E}_{L'}|_{U_i} \xrightarrow{d_L'^0} \overline{ \left(\tilde{A}= \nabla_0^0\left(\tilde{a} \right) + Q_i'^0\left( b \right), \tilde{\mathcal{L}}_b \right) } $, where $\tilde{a}= a + i_{b}(h_i)$ which are equal since $A(T_{0i}^\alpha)= \tilde{A}(T_{0i}^\alpha)$ as follows:
\begin{align*}
A(T_{0i}^\alpha)&=\nabla_0^0(a)(T_{0i}^\alpha)+ Q_i^0(b) (T_{0i}^\alpha)- i_{\left[ b, T_{0i}^\alpha \right]}(h_i)= \left[ T_{0i}^\alpha, a \right] + \left[ b , \phi_i\left( T_{0i}^\alpha \right)\right] - i_{\left[ b, T_{0i}^\alpha \right]}\left(h_i \right)\\
\tilde{A}\left( T_{0i}^\alpha \right)&= \nabla_0^0\left(\tilde{a} \right)\left( T_{0i}^\alpha \right) + Q_i'^0( b )(T_{0i}^\alpha ) = \left[ T_{0i}^\alpha, \tilde{a} \right] + \left[ b , \phi_i'\left( T_{0i}^\alpha \right) \right] = \left[ T_{0i}^\alpha, a\right] + \left[ T_{0i}^\alpha, i_b(h_i)\right] + \left[ b , \phi_i\left(T_{0i}^\alpha  \right) - i_{T_{0i}^\alpha}( h_i)\right]  \\
\Longrightarrow & A\left(T_{0i}^\alpha \right)- \tilde{A}\left( T_{0i}^\alpha \right) = - i_b i_{T_{0i}^\alpha}\left(d h_i \right)= - i_b i_{T_{0i}^\alpha}\left( d d c_i \right)=0
\end{align*}

and for $r>0$, we show that the following diagram commutes:
{\small{\begin{center}
$\begin{CD}
\frac{\mathcal{E}_L^{r+1}}{\mathcal{G}_L^r}|_{U_i} \cong \frac{\mathscr{H}om_{\mathcal{O}_X}\left( \bigwedge^{r+1} T_{\mathcal{F}_0}, \mathcal{O}_X \right)|_{U_i} \bigoplus \mathscr{H}om_{\mathcal{O}_X}\left( \bigwedge^{r+1} T_{\mathcal{F}_0}, T_X \right) |_{U_i}}{\left\{\left(\varphi_i,\psi_i\right)|\varphi_i=\phi_i\circ \psi_i, \psi_i\in \mathscr{H}om_{\mathcal{O}_X}\left( \bigwedge^{r+1} T_{\mathcal{F}_0} , T_{\mathcal{F}_0} \right) |_{U_i}\right\}}         @> \Phi_r >> \frac{\mathcal{E}_{L'}^{r+1}}{\mathcal{G}_{L'}^{r+1}}|_{U_i} \cong \frac{\mathscr{H}om_{\mathcal{O}_X}\left( \bigwedge^{r+1} T_{\mathcal{F}_0}, \mathcal{O}_X \right)|_{U_i} \bigoplus \mathscr{H}om_{\mathcal{O}_X}\left( \bigwedge^{r+1} T_{\mathcal{F}_0}, T_X \right) |_{U_i}}{\left\{\left(\varphi_i,\psi_i\right)|\varphi_i=\phi_i'\circ \psi_i , \psi_i \in \mathscr{H}om_{\mathcal{O}_X}\left( \bigwedge^r T_{\mathcal{F}_0} , T_{\mathcal{F}_0} \right) |_{U_i}\right\}} \\
@Ad_L^{r}AA @Ad_{L'}^{r}AA\\
\frac{\mathcal{E}_L^{r}}{\mathcal{G}_L^{r}}|_{U_i} \cong \frac{\mathscr{H}om_{\mathcal{O}_X}\left( \bigwedge^{r} T_{\mathcal{F}_0}, \mathcal{O}_X \right)|_{U_i} \bigoplus \mathscr{H}om_{\mathcal{O}_X}\left( \bigwedge^{r} T_{\mathcal{F}_0}, T_X \right) |_{U_i}}{\left\{\left(\varphi_i,\psi_i\right)|\varphi_i=\phi_j\circ \psi_i, \psi_i\in \mathscr{H}om_{\mathcal{O}_X}\left( \bigwedge^{r} T_{\mathcal{F}_0} , T_{\mathcal{F}_0} \right) |_{U_i}\right\}}         @> \Phi_{r} >> \frac{\mathcal{E}_{L'}^r}{\mathcal{G}_{L'}^r}|_{U_i} \cong \frac{\mathscr{H}om_{\mathcal{O}_X}\left( \bigwedge^{r} T_{\mathcal{F}_0}, \mathcal{O}_X \right)|_{U_i} \bigoplus \mathscr{H}om_{\mathcal{O}_X}\left( \bigwedge^{r} T_{\mathcal{F}_0}, T_X \right) |_{U_i}}{\left\{\left(\varphi_i,\psi_i\right)|\varphi_i=\phi_i'\circ \psi_i , \psi_i\in \mathscr{H}om_{\mathcal{O}_X}\left( \bigwedge^{r}  T_{\mathcal{F}_0} , T_{\mathcal{F}_0} \right) |_{U_i}\right\}}
\end{CD}$
\end{center}}}
In fact, $\overline{\left(a,b \right) }\in \frac{\mathcal{E}_L^{r}}{\mathcal{E}_G^{r}}|_{U_i}\xrightarrow{ d_L^{r}} \overline{\left(\nabla_0^{r}(a)- Q_{r}^i(b), \tilde{D}_r\left( b \right)    \right)} \xrightarrow{\Phi_r} \overline{\left( A, \tilde{D}_r(b) \right)}$, where
\begin{align*}
A\left(T_{0i}^{\beta_1}\wedge \cdots \wedge T_{0i}^{\beta_{r+1}} \right)= \nabla_0^{r}(a)\left(T_{0i}^{\beta_1}\wedge \cdots \wedge T_{0i}^{\beta_{r+1}} \right) - Q_{r}^i\left( b\right)\left(T_{0i}^{\beta_1}\wedge \cdots \wedge T_{0i}^{\beta_{r+1}} \right) - i_{\tilde{D}_r(b)\left(T_{0i}^{\beta_1}\wedge \cdots \wedge T_{0i}^{\beta_r} \right)} (h_i)
\end{align*}
and $\overline{\left( a, b \right)}\in \frac{\mathcal{E}_L^{r}}{\mathcal{G}_L^r} |_{U_i} \xrightarrow{\Phi_{r}} \overline{ \left( \tilde{a}, b \right)} \in \frac{\mathcal{E}_{L'}^r}{\mathcal{G}_{L'}^r}|_{U_i} \xrightarrow{d_{L'}^{r}} \overline{ \left( \tilde{A}= \nabla_0^r\left( \tilde{a}\right)- Q_r'^i(b)  , \tilde{D}_{r}(b)\right) }$ where $\tilde{a}\left(W\right)= a(W)- i_{b(W)}(h_i)$ for $W\in \bigwedge^r T_{\mathcal{F}_0}$, which are equal since $A\left( T_{0i}^{\beta_1}\wedge \cdots \wedge T_{0i}^{\beta_{r+1}} \right)= \tilde{A}\left( T_{0i}^{\beta_1}\wedge \cdots \wedge T_{0i}^{\beta_{r+1}} \right)$ as follows:
{\Small{\begin{align*}
&A\left(T_{0i}^{\beta_1}\wedge \cdots \wedge T_{0i}^{\beta_{r+1}} \right)= \nabla_0^{r}(a)\left(T_{0i}^{\beta_1}\wedge \cdots \wedge T_{0i}^{\beta_{r+1}} \right) - Q_{r}^i\left( b\right)\left(T_{0i}^{\beta_1}\wedge \cdots \wedge T_{0i}^{\beta_{r+1}} \right)\\
&- \sum_{\alpha=1}^{r+1} (-1)^{\alpha+1}i_{\left[ T_{0i}^{\beta_\alpha} , b\left(T_{0i}^{\beta_1},..., \hat{T}_{0i}^{\beta_\alpha}, ..., T_{0i}^{\beta_{r+1}} \right) \right]}\left( h_i \right) - \sum_{\alpha < \gamma} (-1)^{\alpha+\gamma} i_{b\left( \left[ T_{0i}^{\beta_\alpha}, T_{0i}^{\beta_\gamma}\right], T_{0i}^{\beta_1},..., \hat{T}_{0i}^{\beta_\alpha}, ..., \hat{T}_{0i}^{\beta_\gamma}, ...,  T_{0i}^{\beta_{r+1}} \right)}\left( h_i \right)
\end{align*}}}
and on the other hand, we have
{\Small{\begin{align*}
&\tilde{A}\left(T_{0i}^{\beta_1}\wedge \cdots \wedge T_{0i}^{\beta_{r+1}} \right) = \nabla_0^r\left(\tilde{a} \right)\left(T_{0i}^{\beta_1}\wedge \cdots \wedge T_{0i}^{\beta_{r+1}} \right) - Q_r'^i(b)\left( T_{0i}^{\beta_1}\wedge \cdots \wedge T_{0i}^{\beta_{r+1}} \right) \\
&= \sum_{\alpha=1}^{r+1}(-1)^{\alpha+1}\left[T_{0i}^{\beta_\alpha}, \tilde{a}\left( T_{0i}^{\beta_1},..., \hat{T}_{0i}^{\beta_\alpha} , ..., T_{0i}^{\beta_{r+1}} \right)      \right] + \sum_{\alpha < \gamma}(-1)^{\alpha+\gamma}\tilde{a}\left( \left[ T_{0i}^{\beta_\alpha}, T_{0i}^{\beta_\gamma}\right], T_{0i}^{\beta_1} ...,\hat{T}_{0i}^{\beta_\alpha},..., \hat{T}_{0i}^{\beta_\gamma},..., T_{0i}^{\beta_{r+1}} \right) \\
&-\sum_{\alpha=1}^{r+1} (-1)^{\alpha+1} \left[  b\left( T_{0i}^{\beta_1},..., \hat{T}_{0i}^{\beta_\alpha},..., T_{0i}^{\beta_{r+1}} \right), \phi_i'\left( T_{0i}^{\beta_\alpha}\right)   \right] \\
&= \nabla_0^r(a)\left( T_{0i}^{\beta_1}\wedge \cdots \wedge T_{0i}^{\beta_{r+1}} \right) -  \sum_{\alpha=1}^{r+1}(-1)^{\alpha+1}\left[T_{0i}^{\beta_\alpha}, i_{b\left( T_{0i}^{\beta_1},..., \hat{T}_{0i}^{\beta_\alpha} , ..., T_{0i}^{\beta_{r+1}} \right)}\left(h_i \right)      \right] - \sum_{\alpha < \gamma}(-1)^{\alpha+\gamma} i_{b\left( \left[ T_{0i}^{\beta_\alpha}, T_{0i}^{\beta_\gamma}\right], T_{0i}^{\beta_1} ...,\hat{T}_{0i}^{\beta_\alpha},..., \hat{T}_{0i}^{\beta_\gamma},..., T_{0i}^{\beta_{r+1}} \right)}\left(h_i \right)\\
&- Q_r^i(b)\left( T_{0i}^{\beta_1}\wedge \cdots \wedge T_{0i}^{\beta_1} \right) + \sum_{\alpha=}^{r+1} (-1)^{\alpha+1} \left[ b\left( T_{0i}^{\beta_1},..., \hat{T}_{0i}^{\beta_\alpha},..., T_{0i}^{\beta_{r+1}}  \right), i_{T_{0i}^{\beta_\alpha}}\left( h_i  \right) \right]
\end{align*}}}
Then we see that
\begin{align*}
A\left( T_{0i}^{\beta_1}\wedge \cdots \wedge T_{0i}^{\beta_{r+1}} \right)- \tilde{A}\left( T_{0i}^{\beta_1}\wedge \cdots \wedge T_{0i}^{\beta_{r+1}} \right) = \sum_{\alpha=1}^{n+1} (-1)^{\alpha+1} i_{b\left( T_{0i}^{\beta_1},..., \hat{T}_{0i}^{\beta_\alpha}, ..., T_{0i}^{\beta_{r+1}}\right)} i_{T_{0i}^{\beta_\alpha}}\left(d h_i \right) =0 
\end{align*}
This proves the claim. This completes the proof of Proposition \ref{mt2}.

\end{proof}

\begin{remark}
In particular, when $c\left(L, \nabla_L\right)=0$, $\mathcal{E}_L^\bullet$ is isomorphic to $\mathcal{O}_X^\bullet \bigoplus T_{\mathcal{F}_0}^\bullet$, so that we see that $\mathbb{H}^i \left(X, \mathcal{E}_L^\bullet \right)\cong \mathbb{H}^i\left(X, \mathcal{O}_X^\bullet\right)\bigoplus \mathbb{H}^i\left(X, T_{\mathcal{F}_0}^\bullet\right)$.
\end{remark}

\begin{definition}
Let $\left( X, T_{\mathcal{F}_0}, L, \nabla_L \right)$ be a pair of a foliated nonsingular variety $\left( X, T_{\mathcal{F}_0}\right)$ with $T_{\mathcal{F}_0}$ locally free and a foliated invertible sheaf $\left( L, \nabla_L \right)$ on $\left( X, T_{\mathcal{F}_0} \right)$. An infinitesimal $($simultaneous$)$ deformation of $\left( X, T_{\mathcal{F}_0}, L,\nabla_L \right)$ over $A\in \bold{Art}$ consists of a pair $\left( \mathcal{X}, T_\mathcal{F}, \mathcal{L}, \nabla_\mathcal{L} \right)$, where
\begin{center}
$\xi:\begin{CD}
\left( X, T_{\mathcal{F}_0}\right) @>>> \left(\mathcal{X}, T_\mathcal{F} \right)\\
@VVV @VV\pi V\\
\textnormal{Spec}\left(k[\epsilon]\right) @>>> \textnormal{Spec}(A)
\end{CD}$
\end{center}
is an infinitesimal $($flat$)$ foliated deformation of $\left( X, T_{\mathcal{F}_0}\right)$ over $A$ in the sense of \textnormal{Part II}, and $\left(\mathcal{L}, \nabla_\mathcal{L} \right)$ is a $T_{\mathcal{F}}$-invertible sheaf on $\left(\mathcal{X}, T_\mathcal{F} \right)$ such that $\left( L, \nabla_L \right)=\left( \mathcal{L}, \nabla_\mathcal{L} \right)|_{\left(X, T_{\mathcal{F}_0} \right)}$. In the case $A=k[\epsilon]$ we speak of a first-order simultaneous deformation of $\left( X, T_{\mathcal{F}_0}, L, \nabla_L\right)$. We say that $\left(\mathcal{L}, \nabla_\mathcal{L} \right)$ is a deformation of $\left(L, \nabla_L \right)$ along $\xi$. Two infinitesimal deformations $\left( \mathcal{X}, T_\mathcal{F}, \mathcal{L}, \nabla_\mathcal{L} \right)$ and $\left(\mathcal{X}', T_{\mathcal{F}'}, \mathcal{L}', \nabla_{\mathcal{L}'} \right)$ of $\left( X, T_{\mathcal{F}_0}, L, \nabla_L \right)$ over $A$ are isomorphic if there is an isomorphism of foliated deformations $f:\left(\mathcal{X}, T_\mathcal{F} \right)\to \left(\mathcal{X}', T_{\mathcal{F}'} \right)$ over $A$ inducing the identity on $\left(X, T_{\mathcal{F}_0} \right)$ and an isomorphism $\left(\mathcal{L}, \nabla_\mathcal{L} \right)\cong \left(f^*\mathcal{L}', f^*\nabla_{\mathcal{L}'} \right)$ inducing the identity on $\left( L, \nabla_L \right)$. Then we can define a functor of Artin rings
\begin{align*}
\textnormal{FDef}_{\left( X, T_{\mathcal{F}_0}, L, \nabla_L \right)}: \bold{Art} &\to \textnormal{(Sets)} \\
 A &\mapsto \left\{ \textnormal{infinitesimal deformations of $\left(X, T_{\mathcal{F}_0}, L, \nabla_L \right)$ over $A$} \right\}/ \textnormal{isomorphisms}
\end{align*}
\end{definition}

\begin{theorem}\label{mt3}
Let $\left(X, T_{\mathcal{F}_0}, L, \nabla_L\right)$ be a pair of a foliated projective nonsingular variety $\left(X, T_{\mathcal{F}_0}\right)$ with $T_{\mathcal{F}_0}$ locally free and a foliated invertible sheaf $\left(L, \nabla_L\right)$ on $\left(X, T_{\mathcal{F}_0}\right)$. Then
\begin{enumerate}
\item There is a canonical isomorphism
\begin{align*}
\textnormal{FDef}_{\left( X, T_{\mathcal{F}_0}, L, \nabla_L \right)} \cong \mathbb{H}^1\left( X, \mathcal{E}_L^\bullet \right)
\end{align*}
\item Let $A\in \bold{Art}$ and $\eta=\left( \mathcal{X}, T_\mathcal{F}, \mathcal{L}, \nabla_\mathcal{L} \right)$ be an infinitesimal deformation of $\left(X, T_{\mathcal{F}_0} , L, \nabla_L \right)$ over $A$. Then, to every small extension $0\to (t) \to \tilde{A} \to A \to 0$, we can associate an element $o_\eta(e)\in \mathbb{H}^2\left( X, \mathcal{E}_L^\bullet \right)$ called the obstruction lifting of $\eta$ to $\tilde{A}$, which is $0$ if and only if a lifting of $\eta$ exists.
\item The foliated Chern class $c\left(L,\nabla_L\right)\in \mathbb{H}^1\left(X, \Omega_X^{1\bullet}\right)$ defines a map $\mathbb{H}^1\left(X, T_{\mathcal{F}_0}^\bullet\right)\xrightarrow{c\left(L,\nabla_L\right)} \mathbb{H}^2 \left(X, \mathcal{O}_X^\bullet \right)$ such that given a first-order foliated deformation $\xi$ of $\left(X, T_{\mathcal{F}_0}\right)$, there is a first-order deformation of $\left(L,\nabla_L\right)$ along $\xi$ if and only if $c\left(L,\nabla_L\right)\left(\kappa(\xi)\right)=0$ where $\kappa(\xi)$ is the element of $\mathbb{H}^1\left(X, T_{\mathcal{F}_0}^\bullet \right)$ corresponding to $\xi$ $(\textnormal{see Part II})$.
\end{enumerate}
\end{theorem}

\begin{proof}
Given a first-order deformation $\left( \mathcal{X}, T_\mathcal{F}, \mathcal{L}, \nabla_\mathcal{L} \right)$ of $\left( X, T_{\mathcal{F}_0}, L, \nabla_L \right)$ over $k[\epsilon]$, we choose an affine open covering $\mathcal{U}=\{U_i\}$ of $X$ such that $\Gamma\left( U_i, T_{\mathcal{F}_0}\right)$ is generated by $T_{0i}^1,..., T_{0i}^p \in \Gamma\left( U_i, T_X \right)$ with $T_{0i}^\alpha =\sum_{\beta=1}^p r_{0ij}^{\alpha\beta}T_{0j}^\beta$ for some $r_{0ij}^{\alpha\beta}\in \Gamma\left( U_{ij}, \mathcal{O}_X\right),\alpha=1,...,p$ and $\left[ T_{0i}^\alpha, T_{0i}^\beta \right] = \sum_{\gamma=1}^p g_{0i\alpha\beta}^\gamma T_{0i}^\gamma$ for some $g_{0i\alpha\beta}^\gamma \in \Gamma\left(U_i, \mathcal{O}_X \right), \alpha,\beta=1,...,p$, and $\left( L, \nabla_L \right)$ is given by a system of transition functions $\left\{ h_{ij}\right\}\in C^1\left(\mathcal{U}, \mathcal{O}_X^* \right)$ and $\left\{ \phi_i \right\}\in C^0\left( \mathcal{U}, \mathscr{H}om_{\mathcal{O}_X}\left( T_{\mathcal{F}_0}, \mathcal{O}_X \right) \right)$ such that $h_{ij}h_{jk}= h_{ik}$ and $\left[ T_{0i}^\alpha, \phi_i\left( T_{0i}^\beta \right)\right]- \left[ T_{0i}^\beta, \phi_i\left( T_{0i}^\alpha \right) \right] - \phi_i \left( \left[ T_{0i}^\alpha, T_{0i}^\beta \right]   \right) = 0$ and $\phi_j\left(T_{0i}^\alpha \right)- \phi_i\left( T_{0i}^\alpha\right) + \left[ T_{0i}^\alpha, \log h_{ij}\right]=0$. We have $\mathcal{X}|_{U_i}\cong U_i\times \textnormal{Spec}(k[\epsilon])$ is trivial for all $i$ with the induced foliated structure $T_{\mathcal{F}_i}$ on $U_i\times \textnormal{Spec}(k[\epsilon])$, and $\Gamma(U_i, T_{\mathcal{F}_i})$ is generated by $T_i^\alpha : =T_{0i}^\alpha+\epsilon T_i'^\alpha,\alpha=1,...,p$, where $T_i'^\alpha\in \Gamma(U_i, T_X)$, and $\left[ T_{0i}^\alpha + \epsilon T_{i}'^\alpha, T_{0i}^\beta + \epsilon  T_{i}'^\beta \right] = \sum_{\gamma=1}^p \left( g_{0i\alpha\beta}^\gamma + \epsilon c_{i\alpha\beta}^\gamma \right)\left(T_{0i}^\gamma + \epsilon T_i'^\gamma \right)$ for some $c_{i\alpha\beta}^\gamma \in \Gamma\left( U_i, \mathcal{O}_X \right)$. For all $i$, we have a foliated isomorphism
\begin{align*}
\theta_i: \left(U_i\times \textnormal{Spec}\left(k[\epsilon]\right), T_{\mathcal{F}_i}\right)\to \left(\mathcal{X}|_{U_i}, T_\mathcal{F}|_{U_i} \right)
\end{align*}
Then for each $i,j,\theta_{ij}:=\theta_j^{-1}\theta_i:\left(U_{ij}\times \textnormal{Spec}(k[\epsilon]), T_{\mathcal{F}_i}\right)\to \left(U_{ij}\times \textnormal{Spec}\left(k[\epsilon]\right), T_{\mathcal{F}_j}\right)$ is a foliated isomorphism inducing the identity on $\left(U_{ij}, T_{\mathcal{F}_0}\right)$ by modulo $\epsilon$. Then $\theta_{ij}$ correspondes to $\textnormal{Id}+\epsilon p_{ij}:\left(\Gamma\left(U_{ij}, \mathcal{O}_X \right)\otimes k[\epsilon], T_{\mathcal{F}_j} \right)\to \left(\Gamma\left( U_{ij}, \mathcal{O}_X \right)\otimes k[\epsilon], T_{\mathcal{F}_i} \right)$ for some $p_{ij}\in \Gamma\left( U_{ij}, T_X\right)$ such that
\begin{align}\label{at18}
\theta_{ji}^*\left( T_{0i}^\alpha + \epsilon T_i'^\alpha  \right)=T_{0i}^\alpha + \epsilon T_{i}'^\alpha - \epsilon \left[ p_{ij},  T_{0i}^\alpha \right] = \sum_{\beta=1}^p \left( r_{0ij}^{\alpha\beta} + \epsilon b_{ij}^{\alpha\beta}  \right)\left( T_{0j}^\beta + \epsilon T_j'^\beta \right)
\end{align}
for some $b_{ij}^{\alpha\beta}\in \Gamma\left( U_{ij}, \mathcal{O}_X \right)$. Then $(\ref{at18})$ implies that 
\begin{align}\label{iv6}
T_i'^\alpha -\left[ p_{ij}, T_{0i}^\alpha \right]=\sum_{\beta=1}^p r_{0ij}^{\alpha\beta} T_j'^\beta + \sum_{\beta=1}^p b_{ij}^{\alpha\beta} T_{0j}^\beta
\end{align}
We define an element $T_i' \in \Gamma\left( U_i, \mathscr{H}om_{\mathcal{O}_X}\left( T_{\mathcal{F}_0}, T_X \right) \right)$ by
\begin{align*}
T_i' : \Gamma\left( U_i, T_{\mathcal{F}_0} \right) &\to \Gamma\left( U_i, T_X \right)\\
 T_{0i}^\alpha &\mapsto T_i'^\alpha
\end{align*}
and linearly extends to $\Gamma\left( U_i, T_{\mathcal{F}_0} \right)$.
On the other hand, $\left(\mathcal{L}, \nabla_\mathcal{L}\right)$ is given by the transition functions $\left\{F_{ij}=h_{ij}+\epsilon g_{ij}\right\}$ and $\left\{ \Phi_i  \right\}$, where $\Phi_i\in \Gamma\left( U_i, \mathscr{H}om_{\mathcal{O}_X|_{U_i}\otimes k[\epsilon]}\left( T_{\mathcal{F}_i}, \mathcal{O}_X\otimes k[\epsilon]  \right)  \right), T_{\mathcal{F}_i}\subset T_X|_{U_i}\otimes k[\epsilon]$ such that
\begin{align}
&F_{ij}\cdot \left(1+ \epsilon p_{ij}\right)(F_{jk})=F_{ik} \label{s1} \\
&\left[ T_i^\alpha, \Phi_i\left(T_i^\beta\right)\right]-\left[ T_i^\beta, \Phi_i\left(T_i^\alpha\right)\right] - \Phi_i\left(\left[ T_i^\alpha, T_i^\beta \right] \right)=0 \label{s2}\\
&(1+\epsilon p_{ij})\left(\Phi_j\left(\theta_{ji}^*\left(T_i^\alpha\right) \right)\right) -\Phi_i\left( T_i^\alpha \right)  +\left[ T_i^\alpha, \log F_{ij}\right]=0 \label{s3}
\end{align}
We note that since $\Phi_i$ induces $\phi_i$, $\Phi_i\left(T_i^\alpha \right) = \Phi_i\left(T_{0i}^\alpha + \epsilon T_i'^\alpha \right)= \phi_i\left( T_{0i}^\alpha \right) + \epsilon \psi_i^\alpha$ for some $\psi_i^\alpha \in \Gamma\left( U_i, \mathcal{O}_X \right)$. We define an element $\psi_i \in \Gamma\left( U_i, \mathscr{H}om_{\mathcal{O}_X}\left( T_{\mathcal{F}_0}, \mathcal{O}_X \right) \right)$ by
\begin{align*}
\psi_i : \Gamma\left( U_i, T_{\mathcal{F}_0} \right) &\to \Gamma\left( U_i, \mathcal{O}_X \right)\\
 T_{0i}^\alpha &\mapsto \psi_i^\alpha
\end{align*}
and linearly extends to $\Gamma\left( U_i, T_{\mathcal{F}_0} \right)$. We consider $\left( \frac{g_{ij}}{h_{ij}} ,  p_{ij}   \right) \in \left(\mathcal{O}_X|_{U_j} \bigoplus T_X|_{U_j} \right)|_{U_{ij}}$. Then we have $\left\{ \left(\frac{g_{ij}}{h_{ij}} ,p_{ij} \right) \right\} \in C^1\left(\mathcal{U}, \mathcal{E}_L \right)$. On the other hand, $\left( \psi_i, T_i'\right)\in \Gamma\left( U_i, \mathcal{E}_L^1 \right)$ and let $\overline{\left( \psi_i, T_i'\right) }$ be the image of $\left( \psi_i, T_i' \right)$ in $\Gamma\left( U_i, \frac{\mathcal{E}_L^1}{\mathcal{G}_L^1} \right)$. Then we claim that $\left( \left\{ \overline{\left( \psi_i, T_i' \right)} \right\}, \left\{ \left( \frac{g_{ij}}{h_{ij}}, p_{ij} \right) \right\}\right) \in C^0\left(\mathcal{U}, \frac{\mathcal{E}_L^1}{\mathcal{G}_L^1} \right) \bigoplus C^1\left(\mathcal{U}, \mathcal{E}_L \right)$ defines a $1$-cocycle in the following \v Cech resolution of $\mathcal{E}_L^\bullet$:
\begin{center}
$\begin{CD}
\cdots \\
@Ad_L^2 AA \\
C^0\left(\mathcal{U}, \frac{\mathcal{E}_L^2}{\mathcal{G}_L^2} \right) @>-\delta>> \cdots\\
@Ad_L^1AA @Ad_L^1AA \\
C^0\left( \mathcal{U}, \frac{\mathcal{E}_L^1}{\mathcal{G}_L^1} \right) @>\delta>> C^1\left( \mathcal{U}, \frac{\mathcal{E}_L^1}{\mathcal{E}_L^1} \right) @>-\delta>> \cdots\\
@Ad_L^0AA @Ad_L^0 AA @Ad_L^0AA \\
C^0(\mathcal{U}, \mathcal{E}_L) @>-\delta>> C^1(\mathcal{U}, \mathcal{E}_L) @>\delta>> C^2(\mathcal{U}, \mathcal{E}_L) @>-\delta>> \cdots
\end{CD}$
\end{center}
In fact, $(\ref{s1})$ implies that $\delta\left(\left\{\left( \frac{g_{ij}}{h_{ij}}, p_{ij} \right) \right\} \right)=0$. We show that $\delta\left( \overline{\left(\psi_i, T_i' \right)} \right) + d_L^0\left( \left\{  \left( \frac{g_{ij}}{h_{ij}}, p_{ij} \right)  \right\} \right)=0$. We will compute in terms of $U_{ij} \subset U_i$. Then $\left( \frac{g_{ij}}{h_{ij}}, p_{ij}\right)$ on $U_j$ is transformed into $\left(  \frac{g_{ij}}{h_{ij}}- \left[ p_{ij}, \log h_{ij}\right]   , p_{ij} \right)$ on $U_i$, and $\left( \psi_j, T_j'\right)\in \Gamma\left( U_{ij}, \mathcal{E}_L^1\right)$ on $U_j$ is transformed into $\left(  \psi_j^i , T_j' \right)\in \Gamma\left( U_{ij}, \mathcal{E}_L^1\right)$ on $U_i$, where $\psi_j^i\left(T_{0i}^\alpha \right)=\psi_j\left(T_{0i}^\alpha \right) + \left[ T_j'\left( T_{0i}^\alpha \right), \log h_{ij}\right]$. First we recall that from $(\ref{iv6})$
\begin{align*}
T_j'\left( T_{0i}^\alpha\right)- T_i'\left( T_{0i}^\alpha \right) + \left[ p_{ij}, T_{0i}^\alpha \right] = - \sum_{\beta=1}^p b_{ij}^{\alpha\beta} T_{0j}^\beta
\end{align*}
Then we define $b_{ij}\in \Gamma\left( U_{ij}, \mathscr{H}om_{\mathcal{O}_X}\left( T_{\mathcal{F}_0}, T_{\mathcal{F}_0} \right)  \right)$ by
\begin{align}
b_{ij}: \Gamma\left( U_{ij}, T_{\mathcal{F}_0} \right) &\to \Gamma\left( U_{ij}, T_{\mathcal{F}_0} \right) \label{cm2} \\
 T_{0i}^\alpha &\mapsto \sum_{\beta=1}^p b_{ij}^{\alpha\beta} T_{0j}^\beta \notag
\end{align}
 Then we have to show that
 \begin{align*}
 &\sum_{\beta=1}^p r_{0ij}^{\alpha\beta} \left(\psi_j^\beta + \left[ T_j'^\beta, \log h_{ij} \right]\right) - \psi_i^\alpha + \left[ T_{0i}^\alpha, \frac{g_{ij}}{h_{ij}}- \left[ p_{ij}, \log h_{ij}\right] \right] + \left[ p_{ij}, \phi_i\left( T_{0i}^\alpha \right) \right]\\
 & = - \sum_{\beta=1}^p  b_{ij}^{\alpha\beta} \phi_i\left(T_{0j}^\beta \right) = - \sum_{\beta=1}^p b_{ij}^{\alpha\beta}\left( \phi_j\left( T_{0j}^\beta \right) + \left[ T_{0j}^\beta, \log h_{ij}\right]   \right)
 \end{align*}
In fact, from $(\ref{s3})$ we have
\begin{align*}
&\left(1 + \epsilon p_{ij} \right)\left( \Phi_j\left( \sum_{\beta=1}^p \left(r_{0ij}^{\alpha\beta}+ \epsilon b_{ij}^{\alpha\beta} \right)\left(T_{0j}^\beta + \epsilon T_j'^\beta \right)\right)    \right) - \phi_i\left(T_{0i}^\alpha \right)- \epsilon \psi_i^\alpha + \left[ T_{0i}^\alpha + \epsilon T_i'^\alpha, \log \left( h_{ij} + \epsilon g_{ij} \right) \right]=0\\
&\Longrightarrow \sum_{\beta=1}^p\left( 1+ \epsilon p_{ij}\right)\left( \left( r_{0ij}^{\alpha\beta} + \epsilon b_{ij}^{\alpha\beta} \right)\left( \phi_j\left(T_{0j}^\beta\right) + \epsilon \psi_j^\beta \right) \right) - \phi_i\left(T_{0i}^\alpha \right) - \epsilon \psi_i^\alpha + \frac{1}{h_{ij} + \epsilon g_{ij}} \left[ T_{0i}^\alpha + \epsilon T_i'^\alpha, h_{ij} + \epsilon g_{ij}\right] =0\\
&\Longrightarrow \sum_{\beta=1}^p b_{ij}^{\alpha\beta} \phi_j\left(T_{0j}^\beta \right) + \sum_{\beta=1}^p r_{0ij}^{\alpha\beta} \psi_j^\beta + \left[ p_{ij}, \phi_j\left(T_{0i}^\alpha \right)\right] - \psi_i^\alpha + \frac{1}{h_{ij}}\left[ T_{0i}^\alpha,  g_{ij}\right] + \left[ T_i'^\alpha, \log h_{ij}\right] - \frac{g_{ij}}{h_{ij}^2}\left[T_{0i}^\alpha, h_{ij} \right] = 0 \\
&\Longrightarrow \sum_{\beta=1}^p b_{ij}^{\alpha\beta} \phi_j\left(T_{0j}^\beta \right) + \sum_{\beta=1}^p r_{0ij}^{\alpha\beta} \psi_j^\beta + \left[ p_{ij}, \phi_i\left( T_{0i}^\alpha \right)\right]- \left[ p_{ij}, \left[ T_{0i}^\alpha, \log h_{ij}\right]\right] - \psi_i^\alpha + \left[ T_{0i}^\alpha, \frac{g_{ij}}{ h_{ij}}\right] \\
&\,\,\,\,\,\,\,\,\,\,\,\,+ \sum_{\beta=1}^p r_{0ij}^{\alpha\beta} \left[ T_j'^\beta , \log h_{ij}\right] + \left[ \left[ p_{ij}, T_{0i}^\alpha\right] , \log h_{ij} \right] + \sum_{\beta=1}^p b_{ij}^{\alpha\beta} \left[ T_{0j}^\beta, \log h_{ij} \right] = 0
\end{align*}

We show that $d_L^1\left(\overline{\left( \psi_i, T_i' \right)} \right)=0$. First we note that 
\begin{align*}
\left[ T_{0i}^\alpha, T_i'^\beta \right] - \left[ T_{0i}^\beta, T_i'^\alpha \right] - \sum_{\gamma=1}^p g_{0i\alpha\beta}^\gamma T_i'^\gamma= \sum_{\gamma=1}^p c_{i\alpha\beta}^\gamma T_{0i}^\gamma
\end{align*}
We define $c_i\in \Gamma\left( U_i, \mathscr{H}om_{\mathcal{O}_X}\left( \bigwedge^2 T_{\mathcal{F}_0}, T_{\mathcal{F}_0} \right)\right)$ by
\begin{align} \label{cm1}
c_i : \Gamma\left( U_i , \bigwedge^2 T_{\mathcal{F}_0} \right) &\to \Gamma\left( U_i, T_{\mathcal{F}_0} \right) \\
T_{0i}^\alpha \wedge T_{0i}^\beta &\mapsto \sum_{\gamma=1}^p c_{i\alpha\beta}^\gamma T_{0i}^\gamma \notag
\end{align}
and linearly extends to $\Gamma\left( U_i, \bigwedge^2 T_{\mathcal{F}_0} \right)$. Then we have to show that
\begin{align*}
\left[ T_{0i}^\alpha, \psi_i^\beta \right] - \left[ T_{0i}^\beta, \psi_i^\alpha \right] - \sum_{\gamma=1}^p g_{0i\alpha\beta}^\gamma \psi_i^\gamma - \left[  T_i'^\beta   , \phi_i\left( T_{0i}^\alpha\right) \right] + \left[ T_i'^\alpha, \phi_i\left( T_{0i}^\beta \right) \right] = \sum_{\gamma=1}^r c_{i\alpha\beta}^\gamma \phi_i\left(T_{0i}^\gamma \right)
\end{align*}
In fact, $(\ref{s2})$ implies that
\begin{align*}
&\left[ T_{0i}^\alpha + \epsilon T_{i}'^\alpha , \phi_i\left(T_{0i}^\beta\right)+ \epsilon \psi_i^\beta  \right] -\left[ T_{0i}^\beta+ \epsilon T_{0i}'^\beta, \phi_i\left( T_{0i}^\alpha \right) + \epsilon \psi_i^\alpha \right] - \sum_{\gamma=1}^p \left( g_{0i\alpha\beta}^\gamma + \epsilon c_{i\alpha\beta}^\gamma \right) \left( \phi_i \left(T_{0i}^\gamma \right)+\epsilon \psi_i^\gamma \right)=0\\
&\Longrightarrow \left[ T_{0i}^\alpha, \psi_i^\beta \right] + \left[T_{i}'^\alpha, \phi_i \left(T_{0i}^\beta \right) \right]  -\left[ T_{0i}^\beta, \psi_i^\alpha \right] -\left[ T_i'^\beta, \phi_i \left(T_{0i}^\alpha \right) \right] - \sum_{\gamma=1}^p g_{0i\alpha\beta}^\gamma \psi_i^\gamma - \phi_i\left( \sum_{\gamma=1}^p c_{i\alpha\beta}^\gamma T_{0i}^\gamma\right)=0
\end{align*}

We show that for two equivalent first-order deformations of $\left( X, T_{\mathcal{F}_0}, L, \nabla_L \right)$, the associated $1$-cocycles are equivalent. Let $\left(\mathcal{X}', T_{\mathcal{F}'}, \mathcal{L}', \nabla_{\mathcal{L}'} \right)$ be another deformation of $\left( X, T_{\mathcal{F}_0}, L, \nabla_L \right)$ over $k[\epsilon]$ which induces $\left(\left\{ \overline{\left(\psi_i', T_i'' \right)} \right\}, \left\{ \left( \frac{g_{ij}'}{h_{ij}} , p_{ij}' \right) \right\} \right)$ and $\Psi: \left(\mathcal{X}, T_\mathcal{F} \right)\to \left( \mathcal{X}', T_{\mathcal{F}'} \right)$ is a foliated isomorphism inducing the identity on $\left(X, T_{\mathcal{F}_0} \right)$ and an isomorphism $\left(\mathcal{L}, \nabla_{\mathcal{L}} \right) \cong \left(\Psi^*\mathcal{L}', \Psi^* \nabla_{\mathcal{L}'} \right)$ inducing the identity on $\left( L, \nabla_L \right)$. We recall from Part II that there is a foliated isomorphism $\alpha_i:\left(U_i \times \textnormal{Spec}\left(k[\epsilon]\right), T_{\mathcal{F}_i} \right)\to \left(U_i\times \textnormal{Spec}\left( k[\epsilon] \right), T_{\mathcal{F}_i'} \right)$ which corresponds to $\textnormal{Id} +\epsilon a_i: \left(\Gamma\left(U_i, \mathcal{O}_X \right)\otimes k[\epsilon], T_{\mathcal{F}_i'} \right)\to \left( \Gamma\left( U_i, \mathcal{O}_X \right)\otimes k[\epsilon], T_{\mathcal{F}_i}  \right) $, so that we have $\left[ a_i, T_{0i}^\alpha\right]= T_i'^\alpha - T_i''^\alpha - \sum_{\beta=1}^p b_i^{\alpha\beta} T_{0i}^\beta$ for some $b_i^{\alpha\beta}\in \Gamma\left(U_i, \mathcal{O}_X \right)$, and $\theta_i'\alpha_i= \Psi |_{U_i} \theta_i$, so that we have $a_i- a_j= p_{ij}- p_{ij}'$. On the other hand, since $\mathcal{L}\cong \Psi^*\mathcal{L}'$ is an isomorphism inducing the identity on $L$, there exists $b_i \in \Gamma\left(U_i, \mathcal{O}_X \right)$ such that $\mathcal{L}\cong \Psi^*\mathcal{L}'$ is defined locally by $\cdot \left(1+\epsilon b_i \right)$ on $U_i$ and the following diagram commutes
\begin{center}
$\begin{CD}
\Gamma\left( U_j, \mathcal{O}_X \right)\otimes k[\epsilon] @>\cdot\left( 1+ \epsilon b_j \right) >>\Gamma\left( U_j, \mathcal{O}_X \right)\otimes k[\epsilon] \\
@V\cdot \left(1+ \epsilon a_i\right) F_{ij}' VV @VV \cdot F_{ij}V \\
\Gamma\left( U_i, \mathcal{O}_X \right) \otimes k[\epsilon] @>\cdot\left(1+ \epsilon b_i \right)>> \Gamma\left( U_i, \mathcal{O}_X \right) \otimes k[\epsilon]
\end{CD}$
\end{center}
This implies that 
\begin{align*}
&\left( 1+ \epsilon b_i \right)\left( \textnormal{Id}+ \epsilon a_i \right)\left( h_{ij} + \epsilon  g_{ij}'\right) = \left( h_{ij} + \epsilon g_{ij}\right)\left( 1+ \epsilon b_j \right)\\
&\Longrightarrow g_{ij}' + \left[ a_i,  h_{ij}\right] + b_i h_{ij} = h_{ij}b_j + g_{ij} \Longrightarrow b_i + \left[ a_i, \log h_{ij}\right] - b_j =\frac{g_{ij}}{h_{ij}} - \frac{g_{ij}'}{h_{ij}}
\end{align*}
On the other hand, since $\cdot\left(1+ \epsilon b_i \right)$ is a foliated $\mathcal{O}_{\mathcal{X}}$-homomorphism between $\left( \mathcal{L}, \nabla_\mathcal{L} \right)$ and $\left(\Psi^*\mathcal{L}', \Psi^* \nabla_{\mathcal{L}'} \right)$, we have
\begin{align*}
& \left(\textnormal{Id}+\epsilon a_i \right)\left(\Phi_i'\left( \left(\alpha_i^{-1}\right)^*\left( T_i^\alpha \right) \right)\right) - \Phi_i\left( T_i^\alpha \right) + \left[ T_i^\alpha, \log \left(1+ \epsilon b_i \right)\right] = 0 \\
&\Longrightarrow \left(\textnormal{Id} + \epsilon a_i \right)\left( \Phi_i'\left( \sum_{\beta=1}^p \left( \delta_\alpha^\beta + \epsilon b_i^{\alpha\beta} \right)\left(T_{0i}^\beta + \epsilon T_i''^\beta \right)   \right)    \right) - \phi_i\left(T_{0i}^\alpha \right)- \epsilon \psi_i^\alpha + \frac{1}{1+\epsilon b_i }\left[ T_{0i}^\alpha + \epsilon T_i'^\alpha, 1+ \epsilon b_i \right] =0 \\
&\Longrightarrow \left(\textnormal{Id} + \epsilon a_i \right)\left(\sum_{\beta=1}^p \left( \delta_\alpha^\beta + \epsilon b_i^{\alpha\beta}\right)\left( \phi_i\left( T_{0i}^\beta \right) + \epsilon \psi_i'^\beta \right)   \right) - \phi_i\left( T_{0i}^\alpha \right)- \epsilon \psi_i^\alpha + \epsilon \left[ T_{0i}^\alpha, b_i \right]=0 \\
&\Longrightarrow \left(\textnormal{Id} + \epsilon a_i \right)\left( \phi_i\left( T_{0i}^\alpha\right) + \epsilon \psi_i'^\alpha + \epsilon \sum_{\beta=1}^p b_i^{\alpha\beta} \phi_i \left( T_{0i}^\beta  \right)   \right) - \phi_i\left( T_{0i}^\alpha \right)- \epsilon \psi_i^\alpha + \epsilon \left[ T_{0i}^\alpha, b_i \right]=0 \\
&\Longrightarrow  \psi_i'^\alpha  + \sum_{\beta=1}^p b_i^{\alpha\beta}\phi_i\left( T_{0i}^\beta \right) + \left[ a_i, \phi_i\left( T_{0i}^\alpha \right) \right] - \psi_i^\alpha + \left[ T_{0i}^\alpha, b_i \right]=0 \Longrightarrow \left[ T_{0i}^\alpha, b_i \right] + \left[ a_i, \phi_i\left( T_{0i}^\alpha \right)\right] = \psi_i^\alpha - \psi_i'^\alpha - \phi_i\left(\sum_{\beta=1}^p b_i^{\alpha\beta}  T_{0i}^\beta \right)
\end{align*}
We consider $\left\{ \left(b_i, a_i \right) \right\}\in C^0\left(\mathcal{U}, \mathcal{E}_L \right)$ such that  $\left(b_i, a_i\right)\in \Gamma\left( U_i, \mathcal{O}_X\right)\bigoplus \Gamma\left( U_i, T_X\right)$. Then $\left(b_i, a_i \right)$ is transformed into $\left( b_i+\left[ a_i, \log h_{ij}\right] , a_i \right) $ on $U_j$. This implies that $-\delta\left(\left\{ \left( b_i, a_i \right) \right\} \right)=\left\{ \frac{g_{ij}}{h_{ij}}- \frac{g_{ij}'}{h_{ij}}  , p_{ij}- p_{ij}' \right\}$. On the other hand, we have 
\begin{align*}
&d_L^0\left( b_i, a_i \right) - \overline{\left( \psi_i-\psi_i', T_i'- T_i''  \right)}\\
&= \overline{\left( \left\{T_{0i}^\alpha \mapsto \left[ T_{0i}^\alpha, b_i \right] + \left[ a_i, \phi_i\left(T_{0i}^\alpha \right) \right] -\left(\psi_i^\alpha - \psi_i'^\alpha \right)\right\}  , \left\{ T_{0i}^\alpha \mapsto \left[ a_i, T_{0i}^\alpha \right] -\left(T_i'^\alpha - T_i''^\alpha \right) \right\} \right)}\\
&= \overline{\left( \left\{ T_{0i}^\alpha \mapsto - \phi_i\left(\sum_{\beta=1}^p b_i^{\alpha\beta} T_{0i}^\beta \right) \right\} ,  \left\{ T_{0i}^\alpha \mapsto - \sum_{\beta=1}^p b_i^{\alpha\beta} T_{0i}^\beta \right\} \right)} = 0 \in \Gamma\left( U_i, \frac{\mathcal{E}_L^1}{\mathcal{G}_L^1}\right)
\end{align*}

We define an inverse map. Given an element in $\mathbb{H}^1\left( X, \mathcal{E}_L^\bullet \right)$, we represent it by a \v  Cech $1$-cocycle $\left( \left\{ \overline{\left(\psi_i, T_i' \right) }  \right\} , \right. $ $\left. \left\{\left( \frac{g_{ij}}{h_{ij}}, p_{ij} \right) \right\} \right)$ for an affine open covering $\mathcal{U}=\left\{ U_i \right\}$ of $X$. By reversing the above precess, we obtain a first-order simultaneous deformation of $\left( X, T_{\mathcal{F}_0}, L, \nabla_L \right)$ over $k[\epsilon]$.

Next we identify obstructions. Let $e: 0 \to (t) \to \tilde{A} \to A \to 0$ be a small extension in $\bold{Art}$ and $\eta=\left(\mathcal{X}, T_\mathcal{F}, \mathcal{L}, \nabla_\mathcal{L} \right)$ be a simultaneous deformation of $\left( X, T_{\mathcal{F}_0} , L, \nabla_L \right)$ over $A$. Let $\mathcal{U}=\left\{ U_i \right\}$ be an affine open covering of $X$ such that we have foliated isomorphism $\theta_i:\left( U_i \times \textnormal{Spec}(A), T_{\mathcal{F}_i} \right)\to \left(\mathcal{X}|_{U_i}, T_{\mathcal{F}} |_{U_i} \right)$ where $T_{\mathcal{F}_i}\subset T_X|_{U_i}\otimes A$ is the induced foliation on $U_i\times \textnormal{Spec}(A)$ from $T_\mathcal{F}$ via $\theta_i$. Let $\Gamma\left(U_i, T_{\mathcal{F}_i} \right)\subset \Gamma\left( U_i, T_X\right)\otimes A$ be generated by $T_i^\alpha,\alpha=1,...,p$ which induces $T_{0i}^\alpha$ modulo $\mathfrak{m}_A$ with $\left[T_i^\alpha, T_i^\beta\right]=\sum_{\gamma=1}^p g_{i\alpha\beta}^\gamma T_i^\gamma$ for some $g_{i\alpha\beta}^\gamma \in\Gamma\left( U_i, \mathcal{O}_X \right)\otimes A$ which induces $\left[ T_{0i}^\alpha, T_{0i}^\beta \right]= \sum_{\gamma=1}^p g_{0i\alpha\beta}^\gamma T_{0i}^\gamma$ modulo $\mathfrak{m}_A$, and $\theta_{ij}:=\theta_j^{-1}\theta_i: \left(U_{ij}\times \textnormal{Spec}(A), T_{\mathcal{F}_i}\right)\to \left(U_{ij}\times \textnormal{Spec}(A), T_{\mathcal{F}_j}\right)$ is a foliated isomorphism with $\theta_{jk}\theta_{ij}=\theta_{ik}$ on $U_{ijk}\times \textnormal{Spec}(A)$ and $\theta_{ij}^*\left(T_{\mathcal{F}_j}\right)=T_{\mathcal{F}_i}$ and $\theta_{ji}^* \left(T_i^\alpha \right)=\sum_{\beta=1}^p r_{ij}^{\alpha\beta} T_j^\beta$ for some $r_{ij}^{\alpha\beta}\in \Gamma\left(U_{ij},\mathcal{O}_X\right)\otimes A$, which induces $T_{0i}^\alpha= \sum_{\beta=1}^p r_{0ij}^{\alpha\beta} T_{0j}^\beta$ modulo $\mathfrak{m}_A$. We let $f_{ij}:\left(\Gamma\left( U_{ij}, \mathcal{O}_X \right)\otimes A, T_{\mathcal{F}_j} \right) \to \left( \Gamma\left( U_{ij}, \mathcal{O}_X \right)\otimes A,  T_{\mathcal{F}_i} \right)$ be the ring homomorphism corresponding to $\theta_{ij}$. Then we have $f_{ij}f_{jk}=f_{ik}$. On the other hand, $\left(\mathcal{L}, \nabla_\mathcal{L} \right)$ is given by the transition functions $\left\{ F_{ij}\right\}$ where $F_{ij}\in \Gamma\left( U_{ij}, \mathcal{O}_{U_i \times \textnormal{Spec}(A)}^* \right)$ which induces $h_{ij}$ and $\left\{ \Phi_i \right\}$ where $\Phi_i\in  \textnormal{Hom}_{\Gamma(U_i, \mathcal{O}_X)\otimes A}\left(\Gamma(U_i, T_{\mathcal{F}_i}), \Gamma(U_i, \mathcal{O}_X)\otimes A \right)\cong \Gamma\left(  U_i, \mathscr{H}om_{\mathcal{O}_X}\left( T_{\mathcal{F}_0}, \mathcal{O}_X  \right)\right)\otimes A$ which induces $\phi_i$, such that
\begin{align}
&F_{ij}f_{ij}\left(F_{jk}\right)= F_{ik}\\
&\left[ T_i^\alpha, \Phi_i\left(T_i^\beta\right)\right]- \left[ T_i^\beta, \Phi_i \left(T_i^\alpha\right)\right]- \Phi_i\left( \left[ T_i^\alpha, T_i^\beta \right] \right)=0\\
&f_{ij}\left( \Phi_j\left(\theta_{ji}^* \left(T_i^\alpha\right)\right) \right) - \Phi_i \left(T_i^\alpha \right)+ \left[ T_i^\alpha, \log F_{ij}\right]=0
\end{align}
In order to see if a lifting $\left(\mathcal{X}, T_{\mathcal{F}},\tilde{\mathcal{L}}, \nabla_{\tilde{\mathcal{L}}} \right)$ of $\left(X, T_{\mathcal{F}_0}, \mathcal{L}, \nabla_{\mathcal{L}}\right)$ to $\textnormal{Spec}\left(\tilde{A}\right)$ exists, we choose arbitrary collections $\left\{ \tilde{\theta}_{ij}\right\}, \left\{ T_{\tilde{\mathcal{F}}_i} \right\}, \left\{ \tilde{r}_{ij}^{\alpha\beta} \right\}, \left\{ \tilde{g}_{i\alpha\beta}^\gamma\right\}, \left\{\tilde{F}_{ij} \right\}, $and $\left\{ \tilde{\Phi}_i   \right\}$ such that
\begin{enumerate}
\item $\tilde{\theta}_{ij}$ is an automorphism of $U_{ij}\times \textnormal{Spec}\left(\tilde{A}\right)$ which restricts to $\theta_{ij}$ on $U_{ij}\times \textnormal{Spec}\left(A\right)$, and corresponds to $\tilde{f}_{ij}:\Gamma\left(U_{ij}, \mathcal{O}_X \right)\otimes \tilde{A} \to \Gamma\left(U_{ij}, \mathcal{O}_X\right)\otimes \tilde{A}$ as in Part II.
\item $T_{\mathcal{F}_i}\subset T_X|_{U_i}\otimes \tilde{A}$ is generated by $\tilde{T}_i^\alpha \in \Gamma\left(U_i, T_X\right)\otimes \tilde{A}$ which restricts to $T_i^\alpha \in \Gamma\left(U_i, T_X\right)\otimes A$ as in Part II. 
\item $\tilde{r}_{ij}^{\alpha\beta}\in \Gamma\left( U_{ij}, \mathcal{O}_X\right)\otimes \tilde{A}$ is a lifting of $r_{ij}^{\alpha\beta}$ with $\sum_{\beta=1}^p \tilde{f}_{ij}\left( \tilde{r}_{ij}^{\alpha\beta} \right) \tilde{r}_{ji}^{\beta \gamma}  =\delta_\alpha^\gamma$ as in Part II.
\item $\tilde{g}_{i\alpha\beta}^\gamma\in \Gamma\left( U_i, \mathcal{O}_X\right)\otimes \tilde{A}$ is a lifting of $g_{i\alpha\beta}^\gamma$ as in Part II.
\item $\tilde{F}_{ij}$ is a nowhere zero function on $U_{ij}\times \textnormal{Spec}\left(\tilde{A}\right)\subset U_i\times \textnormal{Spec}\left(\tilde{A}\right)$ which restricts to $F_{ij}$ on $U_{ij}\times \textnormal{Spec}\left(A\right)\subset U_i\times \textnormal{Spec}\left(A\right)$.
\item $\tilde{\Phi}_i\in  \textnormal{Hom}_{\Gamma\left(U_i, \mathcal{O}_X\right)\otimes \tilde{A}}\left(\Gamma\left(U_i, T_{\tilde{\mathcal{F}}_i}\right), \Gamma\left(U_i, \mathcal{O}_X\right)\otimes \tilde{A} \right)\cong \Gamma\left( U_i, \mathscr{H}om_{\mathcal{O}_X}\left( T_{\mathcal{F}_0}, \mathcal{O}_X \right) \right)\otimes \tilde{A}$ which restricts to $\Phi_i$ on $U_i\times \textnormal{Spec}(A)$.
\end{enumerate}
$(1)$ implies that $\tilde{f}_{ij}\tilde{f}_{jk}\tilde{f}_{ik}^{-1}= \textnormal{Id}+ t\tilde{d}_{ijk}$ for some $\tilde{d}_{ijk}\in \Gamma\left( U_{ij}, T_X \right)$, and $(2),(3)$ and $(4)$ implies that we have
\begin{align*}
\tilde{\theta}_{ji}^* \left(\tilde{T}_i^\alpha \right) -\sum_{\beta=1}^p \tilde{r}_{ij}^{\alpha\beta} \tilde{T}_j^\beta= t W_{ij}^{\alpha}\,\,\,\,\,\,\,\,\,\,&\text{for some}\,\,\,  W_{ij}^{\alpha}\in \Gamma(U_{ij}, T_X) \\
\left[\tilde{T}_i^\alpha, \tilde{T}_i^\beta\right]-\sum_{\eta=1}^p \tilde{g}_{i\alpha\beta}^{\eta} \tilde{T}_i^\eta = t P_i^{\alpha\beta}\,\,\,\,\,\,\,\,&\textnormal{for some}\,\,\,\,\,P_i^{\alpha\beta}\in \Gamma(U_i, T_X) 
\end{align*}
We define $\tilde{W}_{ij}\in \Gamma\left( U_{ij}, \mathscr{H}om_{\mathcal{O}_X}\left(  T_{\mathcal{F}_0}, T_X \right) \right)$ by
\begin{align} \label{sv5}
\tilde{W}_{ij} : \Gamma\left( U_{ij}, T_{\mathcal{F}_0} \right)&\to \Gamma\left( U_i, T_X \right) \\
                                         T_{0i}^\alpha &\mapsto  W_{ij}^\alpha \notag
\end{align}
and then linearly extends to $\Gamma\left(U_{ij}, T_{\mathcal{F}_0} \right)$, and we define $\tilde{P}_i\in \Gamma\left( U_i, \mathscr{H}om_{\mathcal{O}_X}\left( \bigwedge^2 T_{\mathcal{F}_0}, T_X \right) \right)$ by
\begin{align} \label{sv6}
\tilde{P}_i: \Gamma\left( U_i, \bigwedge^2 T_{\mathcal{F}_0} \right) &\to \Gamma\left( U_i, T_X \right) \\
                        T_{0i}^\alpha \wedge T_{0i}^\beta &\mapsto P_i^{\alpha\beta} \notag
\end{align}
and then linearly extends to $\Gamma\left(U_i, \bigwedge^2 T_{\mathcal{F}_0} \right)$. On the other hand, $(5)$  and $(6)$ imply that
\begin{align*}
&\,\,\,\,\,\,\,\,\,\,\,\,\,\,\,\,\,\,\,\,\,\,\,\,\,\,\tilde{F}_{ij} \tilde{f}_{ij}\left(\tilde{F}_{jk} \right)\tilde{F}_{ik}^{-1}= 1 + t g_{ijk}\,\,\,\,\,\,\textnormal{for some}\,\,\, g_{ijk}\in \Gamma\left( U_{ijk}, \mathcal{O}_X \right)\\
&\left[ \tilde{T}_i^\alpha, \tilde{\Phi}_i \left(\tilde{T}_i^\beta\right)\right]- \left[ \tilde{T}_i^\beta, \tilde{\Phi}_i\left(\tilde{T}_i^\alpha\right)\right]- \sum_{\xi=1}^p \tilde{g}_{i\alpha\beta}^\xi \tilde{\Phi}_i\left( \tilde{T}_i^\xi   \right)=t S_i^{\alpha\beta}\,\,\,\,\,\,\,\,\text{for some $S_i^{\alpha\beta}\in \Gamma(U_i, \mathcal{O}_X)$}\\
&\tilde{f}_{ij}\left( \sum_{\beta=1}^p \tilde{r}_{ij}^{\alpha\beta} \tilde{\Phi}_j\left(\tilde{T}_j^\alpha\right) \right) - \tilde{\Phi}_i\left(\tilde{T}_i^\alpha\right)+ \left[ \tilde{T}_i^\alpha, \log \tilde{F}_{ij}\right]=t Q_{ij}^\alpha,\,\,\,\,\,\,\,\,\text{for some $Q_{ij}^\alpha \in \Gamma(U_i, \mathcal{O}_X)$}.
\end{align*}
We define $S_i\in \Gamma\left(U_i, \mathscr{H}om_{\mathcal{O}_X}\left(\bigwedge^2 T_{\mathcal{F}_0}, \mathcal{O}_X \right)     \right)$ by
\begin{align*}
S_i:\Gamma\left( U_i, \bigwedge^2 T_{\mathcal{F}_0} \right) &\to  \Gamma\left(U_i, \mathcal{O}_X\right)\\
                    T_{0i}^\alpha \wedge T_{0i}^\beta &\mapsto S_i^{\alpha\beta}
\end{align*}
and then linearly extends to $\Gamma\left( U_i, \bigwedge^2 T_{\mathcal{F}_0} \right)$, and we define $Q_{ij} \in \Gamma\left( U_{ij}, \mathscr{H}om_{\mathcal{O}_X}\left( T_{\mathcal{F}_0}, \mathcal{O}_X \right) \right)$ by
\begin{align*}
Q_{ij}:\Gamma(U_{ij}, T_{\mathcal{F}_0}) &\to \Gamma \left(U_{ij}, \mathcal{O}_X \right) \\
                    T_{0i}^\alpha &\mapsto Q_{ij}^\alpha
\end{align*}
and then linearly extends to $\Gamma\left( U_{ij}, T_{\mathcal{F}_0} \right)$. We set 
\begin{align*}
\overline{\left(S_i, \tilde{P}_i\right)}&\in \frac{ \Gamma\left( U_i, \mathscr{H}om_{\mathcal{O}_X}\left( \bigwedge^2 T_{\mathcal{F}_0} , \mathcal{O}_X \right) \right) \bigoplus \Gamma\left( U_i, \mathscr{H}om_{\mathcal{O}_X}\left( \bigwedge^2 T_{\mathcal{F}_0}, T_X \right) \right)}{\left\{\left(\varphi_i, \psi_i \right) | \varphi_i= \phi_i\circ \psi_i\,\,\,\text{where $\psi_i \in \Gamma\left(U_i, \mathscr{H}om_{\mathcal{O}_X}\left( \bigwedge^2 T_{\mathcal{F}_0}, T_{\mathcal{F}_0} \right) \right)$}\right\}}=\frac{\Gamma\left(U_i, \mathcal{E}_L^2\right)}{\Gamma\left(U_i, \mathcal{G}_L^2\right)}\\
\overline{\left(Q_{ij}, - \tilde{W}_{ij}\right)} &\in \frac{ \Gamma\left( U_{ij}, \mathscr{H}om_{\mathcal{O}_X}\left( T_{\mathcal{F}_0} , \mathcal{O}_X \right) \right) \bigoplus \Gamma\left( U_{ij}, \mathscr{H}om_{\mathcal{O}_X}\left(T_{\mathcal{F}_0}, T_X \right) \right)}{\left\{ \left(\varphi_j, \psi_j \right) | \varphi_j= \phi_j\circ \psi_j\,\,\,\text{where $\psi_j \in \Gamma\left(U_{ij} , \mathscr{H}om_{\mathcal{O}_X}\left(T_{\mathcal{F}_0}, T_{\mathcal{F}_0} \right) \right)$}\right\}}=\frac{\Gamma\left(U_{ij}, \mathcal{E}_L^1\right)}{\Gamma\left(U_{ij}, \mathcal{G}_L^1\right)}\\
\left(g_{ijk}, \tilde{d}_{ijk}\right)&\in  \Gamma\left(U_{ijk}, \mathcal{O}_X\right)\bigoplus \Gamma\left(U_{ijk}, T_X\right) =\Gamma\left(U_{ijk}, \mathcal{E}_L\right)
\end{align*}
where we consider $\left( Q_{ij}, - \tilde{W}_{ij} \right)$ on $U_{ij}\subset U_j$, and consider $\left( g_{ijk}, \tilde{d}_{ijk} \right)$ on $U_{ijk}\subset U_k$.

We claim that $\left(\left\{ \overline{\left(S_i, \tilde{P}_i\right)} \right\}, \left\{ \overline{\left(Q_{ij}, - \tilde{W}_{ij}\right)} \right\}, \left\{ \left(g_{ijk}, \tilde{d}_{ijk} \right) \right\} \right)\in C^0\left(\mathcal{U}, \frac{\mathcal{E}_L^2}{\mathcal{G}_L^2} \right) \bigoplus C^1\left( \mathcal{U}, \frac{\mathcal{E}_L^1}{\mathcal{G}_L^1} \right) \bigoplus  C^2\left(\mathcal{U}, \mathcal{E}_L\right)$ defines a $2$-cocycle in the above \v Cech resolution of $\mathcal{E}_L^\bullet$. First we show that $d_L^2\left( \overline{\left( S_i, \tilde{P}_i \right)} \right)=0 \in \Gamma\left( U_i, \frac{\mathcal{E}_L^3}{\mathcal{G}_L^3}\right)$. In fact, we note that
{\small{\begin{align*}
&t\nabla_0^2(S_i)\left(T_{0i}^\alpha \wedge T_{0i}^\beta \wedge T_{0i}^\gamma \right)\\
&= \left[ \tilde{T}_{i}^\alpha, \left[\tilde{T}_{i}^\beta,  \tilde{\Phi}_i \left(\tilde{T}_{i}^\gamma\right)\right]-\left[ \tilde{T}_{i}^\gamma, \tilde{\Phi}_i \left(\tilde{T}_{i}^\beta\right) \right]-  \sum_{\xi=1}^p \tilde{g}_{i\beta \gamma}^\xi \tilde{\Phi}_i\left( \tilde{T}_i^\xi \right) \right] -\left[ \tilde{T}_{i}^\beta, \left[ \tilde{T}_{i}^\alpha,  \tilde{\Phi}_i \left(\tilde{T}_{i}^\gamma\right)\right]-\left[ \tilde{T}_{i}^\gamma, \tilde{\Phi}_i\left(\tilde{T}_{i}^\alpha\right) \right]-  \sum_{\xi=1}^p \tilde{g}_{i\alpha \gamma}^\xi  \tilde{\Phi}_i\left( \tilde{T}_i^\xi \right) \right]\\
&+ \left[ \tilde{T}_{i}^\gamma, \left[ \tilde{T}_{i}^\alpha,  \tilde{\Phi}_i \left(\tilde{T}_{i}^\beta\right)\right]-\left[ \tilde{T}_{i}^\beta, \tilde{\Phi}_i \left(\tilde{T}_{i}^\alpha\right) \right]- \sum_{\xi=1}^p \tilde{g}_{i\alpha\beta}^\xi \tilde{\Phi}_i\left( \tilde{T}_i^\xi \right)\right] - \sum_{\xi=1}^p \tilde{g}_{i\alpha\beta}^\xi \left(\left[\tilde{T}_{i}^\xi,  \tilde{\Phi}_i \left(\tilde{T}_{i}^\gamma\right)\right]-\left[ \tilde{T}_{i}^\gamma, \tilde{\Phi}_i \left(\tilde{T}_{i}^\xi\right) \right]- \sum_{\delta=1}^p \tilde{g}_{i\xi \gamma}^\delta \tilde{\Phi}_i\left( \tilde{T}_i^\delta\right) \right)\\
&+ \sum_{\xi=1}^p \tilde{g}_{i\alpha \gamma}^\xi \left(\left[\tilde{T}_{i}^\xi,  \tilde{\Phi}_i\left(\tilde{T}_{i}^\beta\right)\right]-\left[ \tilde{T}_{i}^\beta, \tilde{\Phi}_i \left( \tilde{T}_{i}^\xi \right) \right]-  \sum_{\delta=1}^p \tilde{g}_{i\xi \beta}^\delta \tilde{\Phi}_i\left( \tilde{T}_i^\delta \right) \right) - \sum_{\xi=1}^p \tilde{g}_{i\beta\gamma}^\xi\left(\left[\tilde{T}_{i}^\xi,  \tilde{\Phi}_i\left(\tilde{T}_{i}^\alpha\right)\right]-\left[ \tilde{T}_{i}^\alpha, \tilde{\Phi}_i \left( \tilde{T}_{i}^\xi\right) \right]- \sum_{\delta=1}^p \tilde{g}_{i\xi\alpha}^\delta  \tilde{\Phi}_i\left(\tilde{T}_i^\delta \right) \right)\\
&= \left[ \sum_{\xi=1}^p \tilde{g}_{i\alpha\beta}^\xi \tilde{T}_i^\xi + t P_i^{\alpha\beta}, \tilde{\Phi}_i \left(\tilde{T}_i^\gamma\right)   \right] -\left[ \sum_{\xi=1}^p \tilde{g}_{i\alpha \gamma}^\xi \tilde{T}_i^\xi +t P_i^{\alpha \gamma}, \tilde{\Phi}_i \left(\tilde{T}_i^\beta\right)      \right] - \sum_{\xi=1}^p \tilde{T}_i^\alpha\left(\tilde{g}_{i\beta\gamma}^\xi  \right) \tilde{\Phi}_i \left(\tilde{T}_i^\xi\right) +\left[ \sum_{\xi=1}^p \tilde{g}_{i\beta \gamma}^\xi \tilde{T}_i^\xi + tP_i^{\beta \gamma}, \tilde{\Phi}_i\left(\tilde{T}_i^\alpha\right)     \right] \\
&+\sum_{\xi=1}^p \tilde{T}_i^\beta \left( \tilde{g}_{i\alpha \gamma}^\xi \right) \tilde{\Phi}_i\left(\tilde{T}_i^\xi\right) - \sum_{\xi=1}^p \tilde{T}_i^\gamma \left( \tilde{g}_{i\alpha\beta}^\xi  \right) \tilde{\Phi}_i\left(  \tilde{T}_i^\xi \right) - \sum_{\xi=1}^p \tilde{g}_{i\alpha\beta}^\xi\left[\tilde{T}_i^\xi, \tilde{\Phi}_i\left(\tilde{T}_i^\gamma\right) \right] + \sum_{\xi, \delta=1}^p \tilde{g}_{i\alpha\beta}^\delta \tilde{g}_{i\delta \gamma}^\xi \tilde{\Phi}_i\left( \tilde{T}_i^\xi \right) \\
&+ \sum_{\xi=1}^p \tilde{g}_{i\alpha \gamma}^\xi \left[ \tilde{T}_i^\xi, \tilde{\Phi}_i\left(\tilde{T}_i^\beta \right)   \right] - \sum_{\xi, \delta=1}^p \tilde{g}_{i\alpha \gamma}^\delta \tilde{g}_{i\delta \beta}^{\xi}\tilde{\Phi}_i\left(\tilde{T}_i^\xi \right) - \sum_{\xi=1}^p \tilde{g}_{i\beta\gamma}^\xi \left[ \tilde{T}_i^\xi, \tilde{\Phi}_i\left( \tilde{T}_i^\alpha \right) \right] + \sum_{\xi, \delta=1}^p \tilde{g}_{i\beta\gamma}^\delta \tilde{g}_{i\delta \alpha}^\xi \tilde{\Phi}_i\left( \tilde{T}_i^\xi \right) \\
&=t\left[ P_i^{\alpha\beta}, \phi_i \left(T_{0i}^\gamma\right)\right] - t\left[ P_i^{\alpha \gamma}, \phi_i \left(T_{0i}^\beta \right)  \right] + t\left[ P_i^{\beta \gamma}, \phi_i\left(T_{0i}^\alpha\right) \right] \\
&  + \sum_{\xi=1}^p \left( -\tilde{T}_i^\alpha\left(\tilde{g}_{i\beta\gamma}^\xi \right) + \tilde{T}_i^\beta\left( \tilde{g}_{i\alpha\gamma}^\xi \right) - \tilde{T}_i^\gamma\left( \tilde{g}_{i\alpha\gamma}^\xi \right)   + \sum_{\delta=1}^p \tilde{g}_{i\alpha\beta}^\delta \tilde{g}_{i\delta \gamma}^\xi -\sum_{\delta=1}^p \tilde{g}_{i\alpha \gamma}^\delta \tilde{g}_{i\delta \beta}^\xi + \sum_{\delta=1}^p \tilde{g}_{i\beta\gamma}^\delta \tilde{g}_{i\delta \alpha}^\xi  \right) \tilde{\Phi}_i\left( \tilde{T}_i^\xi \right)\\
&=t\left[ P_i^{\alpha\beta}, \phi_i\left(T_{0i}^\gamma\right)\right] - t\left[ P_i^{\alpha \gamma}, \phi_i \left(T_{0i}^\beta\right)  \right] + t\left[ P_i^{\beta \gamma}, \phi_i \left(T_{0i}^\alpha\right) \right] + t\sum_{\xi=1}^p A_{i\alpha\beta\gamma}^\xi \phi_i\left(T_{0i}^\xi\right)
\end{align*}}}

Here we recall from Part II that
\begin{align}\label{sv10}
-\tilde{T}_i^\alpha\left(\tilde{g}_{i\beta\gamma}^\xi \right) + \tilde{T}_i^\beta\left( \tilde{g}_{i\alpha\gamma}^\xi \right) - \tilde{T}_i^\gamma\left( \tilde{g}_{i\alpha\gamma}^\xi \right)   + \sum_{\delta=1}^p \tilde{g}_{i\alpha\beta}^\delta \tilde{g}_{i\delta \gamma}^\xi -\sum_{\delta=1}^p \tilde{g}_{i\alpha \gamma}^\delta \tilde{g}_{i\delta \beta}^\xi + \sum_{\delta=1}^p \tilde{g}_{i\beta\gamma}^\delta \tilde{g}_{i\delta \alpha}^\xi = t A_{i\alpha\beta\gamma}^\xi\,\,\,\,\,\,\textnormal{for some}\,\,\, A_{i\alpha\beta \gamma}^\xi\in \Gamma\left( U_i, \mathcal{O}_X \right)
\end{align}

We define $\sigma_i\in \Gamma\left( U_i, \mathscr{H}om_{\mathcal{O}_X}\left(\bigwedge^3 T_{\mathcal{F}_0}, T_{\mathcal{F}_0} \right) \right)$ by
\begin{align}
\sigma_i:\Gamma\left( U_i, \bigwedge^3 T_{\mathcal{F}_0} \right) &\to \Gamma\left( U_i, T_{\mathcal{F}_0} \right) \label{sv11}\\
           T_{0i}^\alpha \wedge T_{0i}^\beta \wedge T_{0i}^\gamma &\mapsto \sum_{\xi=1}^p  A_{i\alpha\beta\gamma}^\xi T_{0i}^\xi \notag
\end{align}

Then we have
\begin{align*}
\nabla_0^2\left(S_i\right)\left(T_{0i}^\alpha \wedge T_{0i}^\beta \wedge T_{0i}^\gamma \right) - Q_2^i \left(\tilde{P}_i\right)\left(T_{0i}^\alpha \wedge T_{0i}^\beta \wedge T_{0i}^\gamma\right) = \phi_i\left(\sigma_i\left(T_{0i}^\alpha \wedge T_{0i}^\beta \wedge T_{0i}^\gamma \right) \right) 
\end{align*}

We recall from Part II that
\begin{align} \label{sv12}
\tilde{D}_2 \left(\tilde{P}_i\right)\left(T_{0i}^\alpha\wedge T_{0i}^\beta \wedge T_{0i}^\gamma\right) = \sum_{\xi=1}^p A_{i\alpha\beta \gamma}^\xi T_{0i}^\xi =\sigma_i\left(T_{0i}^\alpha \wedge T_{0i}^\beta \wedge T_{0i}^\gamma  \right)
\end{align}
Hence we have $d_L^2\left(\overline{\left(S_i, \tilde{P}_i \right)} \right) =0 \in \Gamma\left(U_i, \frac{\mathcal{E}_L^3}{\mathcal{G}_L^3}\right)$. We show that $-\delta\left( \left\{ \overline{\left( S_i, \tilde{P}_i \right)} \right\} \right) + d_L^1\left( \left\{\overline{\left( Q_{ij} , - \tilde{W}_{ij} \right)} \right\} \right)=0 \in \Gamma\left( U_{ij}, \frac{\mathcal{E}_L^2}{\mathcal{G}_L^2} \right)$. In fact, first we note that
\begin{align*}
0&=\theta_{ji}^*\left(\left[ T_i^\alpha, T_i^\beta \right]- \sum_{\eta=1}^p g_{i\alpha\beta}^\eta T_i^\eta\right)= \left[ \theta_{ji}^* T_i^\alpha, \theta_{ji}^* T_i^\beta\right] - \sum_{\eta=1}^p f_{ji}\left( g_{i\alpha\beta}^\eta \right)\theta_{ji}^* T_i^\eta\\
&=\sum_{\gamma,\eta=1}^p \left[ r_{ij}^{\alpha\gamma} T_j^\gamma, r_{ij}^{\beta\eta} T_j^\eta \right]-\sum_{\eta,\gamma=1}^p f_{ji}\left(g_{i\alpha\beta}^\eta\right) r_{ij}^{\eta\gamma} T_j^\gamma\\
&= \sum_{\gamma,\eta=1}^p r_{ij}^{\alpha\gamma} r_{ij}^{\beta\eta}\left[T_j^\gamma, T_j^\eta \right] +\sum_{\gamma,\eta=1}^p r_{ij}^{\alpha\gamma} T_j^\gamma \left(r_{ij}^{\beta\eta}\right) T_j^\eta -\sum_{\gamma,\eta=1}^p r_{ij}^{\beta\eta} T_j^\eta \left(r_{ij}^{\alpha\gamma}\right) T_j^\gamma-\sum_{\eta,\gamma=1}^p f_{ji}\left(g_{i\alpha\beta}^\eta\right) r_{ij}^{\eta\gamma} T_j^\gamma\\
&=\sum_{\xi=1}^p\left(\sum_{\gamma,\eta=1}^p r_{ij}^{\alpha\gamma}r_{ij}^{\beta\eta} g_{j\gamma\eta}^\xi+\sum_{\gamma=1}^p r_{ij}^{\alpha\gamma} T_j^\gamma\left(r_{ij}^{\beta\xi}\right)-\sum_{\eta=1}^p r_{ij}^{\beta\eta} T_j^\eta\left(r_{ij}^{\alpha\xi}\right)-\sum_{\eta=1}^p f_{ji}\left(g_{i\alpha\beta}^\eta\right) r_{ij}^{\eta\xi} \right) T_j^\xi
\end{align*}
so that we have
\begin{align}
&\sum_{\gamma,\eta=1}^p r_{ij}^{\alpha\gamma}r_{ij}^{\beta\eta} g_{j\gamma\eta}^\xi+\sum_{\gamma=1}^p r_{ij}^{\alpha\gamma} T_j^\gamma\left(r_{ij}^{\beta\xi}\right)-\sum_{\eta=1}^p r_{ij}^{\beta\eta} T_j^\eta\left(r_{ij}^{\alpha\xi}\right)-\sum_{\eta=1}^p f_{ji}\left(g_{i\alpha\beta}^\eta\right) r_{ij}^{\eta\xi}=0 \notag \\
& \iff \sum_{\gamma,\eta=1}^p r_{ij}^{\alpha\gamma}r_{ij}^{\beta\eta} g_{j\gamma\eta}^\xi+ \left(\theta_{ji}^* T_i^\alpha\right) \left(r_{ij}^{\beta\xi}\right)- \theta_{ji}^* T_i^\beta\left(r_{ij}^{\alpha\xi}\right)-\sum_{\eta=1}^p f_{ji}\left( g_{i\alpha\beta}^\eta\right) r_{ij}^{\eta\xi}=0 \label{si1}
\end{align}
Then we have
\begin{align}
&\sum_{\gamma,\eta=1}^p \tilde{r}_{ij}^{\alpha\gamma}r_{ij}^{\beta\eta} \tilde{g}_{j\gamma\eta}^\xi+\sum_{\gamma=1}^p \tilde{r}_{ij}^{\alpha\gamma} \tilde{T}_j^\gamma\left(\tilde{r}_{ij}^{\beta\xi}\right)-\sum_{\eta=1}^p \tilde{r}_{ij}^{\beta\eta} \tilde{T}_j^\eta\left(\tilde{r}_{ij}^{\alpha\xi}\right)-\sum_{\eta=1}^p \tilde{f}_{ji}\left(\tilde{g}_{i\alpha\beta}^\eta\right) \tilde{r}_{ij}^{\eta\xi} = t B_{ij}^{\alpha \beta \xi} \,\,\,\,\, \,\textnormal{for some}\,\,\, B_{ij}^{\alpha \beta\xi}\in \Gamma\left(U_{ij}, \mathcal{O}_X \right) \label{si2} \\
&\sum_{\gamma,\eta=1}^p \tilde{r}_{ij}^{\alpha\gamma}\tilde{r}_{ij}^{\beta\eta} \tilde{g}_{j\gamma\eta}^\xi+ \left(\tilde{\theta}_{ji}^* \tilde{T}_i^\alpha\right) \left(\tilde{r}_{ij}^{\beta\xi}\right)- \tilde{\theta}_{ji}^* \tilde{T}_i^\beta\left(\tilde{r}_{ij}^{\alpha\xi}\right)-\sum_{\eta=1}^p \tilde{f}_{ji}\left( \tilde{g}_{i\alpha\beta}^\eta\right) \tilde{r}_{ij}^{\eta\xi} = t B_{ij}'^{\alpha\beta \xi}\,\,\,\,\,\,\textnormal{for some}\,\,\, B_{ij}'^{\alpha\beta \xi} \in \Gamma\left( U_{ij}, \mathcal{O}_X \right) \label{si3}
\end{align}
We note that
\begin{align}\label{siv3}
t B_{ij}^{\alpha \beta \xi} &= \sum_{\gamma,\eta=1}^p \tilde{r}_{ij}^{\alpha\gamma}r_{ij}^{\beta\eta} \tilde{g}_{j\gamma\eta}^\xi+\sum_{\gamma=1}^p \tilde{r}_{ij}^{\alpha\gamma} \tilde{T}_j^\gamma\left(\tilde{r}_{ij}^{\beta\xi}\right)-\sum_{\eta=1}^p \tilde{r}_{ij}^{\beta\eta} \tilde{T}_j^\eta\left(\tilde{r}_{ij}^{\alpha\xi}\right)-\sum_{\eta=1}^p \tilde{f}_{ji}\left(\tilde{g}_{i\alpha\beta}^\eta\right) \tilde{r}_{ij}^{\eta\xi} \\
&=  \sum_{\gamma,\eta=1}^p \tilde{r}_{ij}^{\alpha\gamma}r_{ij}^{\beta\eta} \tilde{g}_{j\gamma\eta}^\xi+ \tilde{\theta}_{ji}^* \tilde{T}_i^\alpha \left(\tilde{r}_{ij}^{\beta\xi}\right) -t \left[ W_{ij}^\alpha , \tilde{r}_{ij}^{\beta \xi}\right]- \tilde{\theta}_{ji}^* \tilde{T}_i^\beta \left(\tilde{r}_{ij}^{\alpha\xi}\right)+ t\left[ W_{ij}^\beta, \tilde{r}_{ij}^{\alpha \xi}\right] -\sum_{\eta=1}^p \tilde{f}_{ji}\left(\tilde{g}_{i\alpha\beta}^\eta\right) \tilde{r}_{ij}^{\eta\xi} \notag \\
&= t B_{ij}'^{\alpha \beta \xi} - t\left[ W_{ij}^\alpha, r_{0ij}^{\beta \xi}\right] + t \left[ W_{ij}^\beta, r_{0ij}^{\alpha \xi}\right] \notag
\end{align}
We also note that by applying $\tilde{f}_{ij}$ to $(\ref{si3})$, we have
\begin{align} \label{siv4}
\sum_{\gamma,\eta=1}^p \tilde{f}_{ij}\left( \tilde{r}_{ij}^{\alpha\gamma}\right)\tilde{f}_{ij}\left(\tilde{r}_{ij}^{\beta\eta}\right) \tilde{f}_{ij}\left( \tilde{g}_{j\gamma\eta}^\xi\right)+ \tilde{T}_i^\alpha\left( \tilde{f}_{ij}\left( \tilde{r}_{ij}^{\beta \xi} \right) \right)- \tilde{T}_i^\beta\left( \tilde{f}_{ij}\left( \tilde{r}_{ij}^{\alpha\xi}\right) \right)-\sum_{\eta=1}^p \tilde{g}_{i\alpha\beta}^\eta \tilde{f}_{ij}\left( \tilde{r}_{ij}^{\eta\xi}\right) = tB_{ij}'^{\alpha\beta\xi}
\end{align}

We define $B_{ij}\in \Gamma\left( U_{ij}, \mathscr{H}om_{\mathcal{O}_X}\left(  \bigwedge^2 T_{\mathcal{F}_0}, T_{\mathcal{F}_0}  \right) \right)$ by
\begin{align} \label{sv15}
B_{ij}:\Gamma\left( U_{ij}, \bigwedge^2 T_{\mathcal{F}_0} \right) &\to \Gamma\left( U_{ij}, T_{\mathcal{F}_0} \right)\\
              T_{0i}^\alpha \wedge T_{0i}^\beta &\mapsto \sum_{\xi=1}^p  B_{ij}^{\alpha \beta \xi} T_{0j}^\xi \notag
\end{align}
and then linearly extend to $\Gamma\left( U_{ij}, \bigwedge^2 T_{\mathcal{F}_0} \right)$, and we define $B_{ij}'\in \Gamma\left( U_{ij}, \mathscr{H}om_{\mathcal{O}_X}\left( \bigwedge^2 T_{\mathcal{F}_0}, T_{\mathcal{F}_0}   \right)    \right)$ by
\begin{align*}
B_{ij}':\Gamma\left( U_{ij}, \bigwedge^2 T_{\mathcal{F}_0} \right) &\to \Gamma\left( U_i, T_{\mathcal{F}_0} \right)\\
            T_{0i}^\alpha \wedge T_{0i}^\beta &\mapsto \sum_{\gamma=1}^p B_{ij}'^{\alpha \beta \gamma} T_{0j}^\gamma
\end{align*}
and linearly extend to $\Gamma\left(  U_i, \bigwedge^2 T_{\mathcal{F}_0} \right)$. Next we note that $\left(S_i, \tilde{P}_i \right)$ on $U_i$ is translated into $\left(S_i -\left[ \tilde{P}_i(-), \log f_{ij}\right] , \tilde{P}_i\right)$ on $U_j$. Then
\begin{align}\label{siv1}
&tS_i\left(T_{0i}^\alpha \wedge T_{0i}^\beta\right) - t\left[ \tilde{P}_i\left(T_{0i}^\alpha \wedge T_{0i}^\beta\right) , \log f_{ij}    \right] - \sum_{\delta, \eta=1}^pr_{0ij}^{\alpha\delta} r_{0ij}^{\beta \eta} t \tilde{S}_j\left(T_{0i}^\delta \wedge T_{0i}^\eta\right)\\
&=t S_i^{\alpha\beta}- t\left[P_i^{\alpha\beta}, \log \tilde{F}_{ij} \right] - \tilde{f}_{ij}\left( \sum_{\delta, \eta=1}^p r_{0ij}^{\alpha \delta} r_{0ij}^{\beta \eta} t S_j^{\delta \eta}\right) \notag \\
&=\left[ \tilde{T}_i^\alpha, \tilde{\Phi}_i\left(\tilde{T}_i^\beta\right)\right]- \left[ \tilde{T}_i^\beta, \tilde{\Phi}_i\left(\tilde{T}_i^\alpha\right) \right] - \sum_{\xi=1}^p \tilde{g}_{i\alpha\beta}^\xi \tilde{\Phi}_i \left(\tilde{T}_i^\xi\right)- \left[ \left[ \tilde{T}_i^\alpha, \tilde{T}_i^\beta\right] - \sum_{\xi=1}^p \tilde{g}_{i\alpha\beta}^\xi \tilde{T}_i^\xi , \log \tilde{F}_{ij}        \right] \notag \\
&- \tilde{f}_{ij}\left(\sum_{\delta, \eta=1}^p \tilde{r}_{ij}^{\alpha \delta} \tilde{r}_{ij}^{\beta \eta}\left(  \left[ \tilde{T}_j^\delta, \tilde{\Phi}_j \left(\tilde{T}_j^\eta \right)\right]- \left[ \tilde{T}_j^\eta, \tilde{\Phi}_j \left(\tilde{T}_j^\delta \right) \right] - \sum_{\xi=1}^p \tilde{g}_{j\delta\eta}^\xi \tilde{\Phi}_j \left(\tilde{T}_j^\xi \right)      \right) \right)  \notag
\end{align}
and we have
\begin{align}\label{siv2}
&t\nabla_0^1\left(Q_{ij}\right) \left(T_{0i}^\alpha\wedge T_{0i}^\beta \right) = t\left[ T_{0i}^\alpha, Q_{ij}^\beta\right]- t\left[ T_{0i}^\beta, Q_{ij}^\alpha \right]- \sum_{\xi=1}^p g_{0i\alpha\beta}^\xi tQ_{ij}^\xi\\
&=\left[ \tilde{T}_i^\alpha, \tilde{f}_{ij}\left( \sum_{\gamma=1}^p \tilde{r}_{ij}^{\beta\gamma} \tilde{\Phi}_j\left(\tilde{T}_j^\gamma\right) \right) - \tilde{\Phi}_i\left(\tilde{T}_i^\beta\right)+ \left[ \tilde{T}_i^\beta, \log \tilde{F}_{ij}\right]\right] - \left[ \tilde{T}_i^\beta, \tilde{f}_{ij}\left( \sum_{\gamma=1}^p \tilde{r}_{ij}^{\alpha\gamma} \tilde{\Phi}_j\left(\tilde{T}_j^\gamma\right) \right) - \tilde{\Phi}_i\left(\tilde{T}_i^\alpha\right)+ \left[ \tilde{T}_i^\alpha, \log \tilde{F}_{ij}\right] \right] \notag \\
&- \sum_{\xi=1}^p \tilde{g}_{i\alpha\beta}^\xi \left( \tilde{f}_{ij}\left( \sum_{\gamma=1}^p \tilde{r}_{ij}^{\xi\gamma} \tilde{\Phi}_j\left(\tilde{T}_j^\gamma\right) \right) - \tilde{\Phi}_i\left(\tilde{T}_i^\xi \right)+ \left[ \tilde{T}_i^\xi, \log \tilde{F}_{ij}\right]     \right) \notag 
\end{align}
Then from $(\ref{siv1})$ and $(\ref{siv2})$ and $(\ref{siv4})$, we have
{\small{\begin{align*}
&tS_i\left(T_{0i}^\alpha \wedge T_{0i}^\beta\right) - t\left[ \tilde{P}_i\left(T_{0i}^\alpha \wedge T_{0i}^\beta\right) , \log f_{ij}    \right] - \sum_{\delta, \eta=1}^pr_{0ij}^{\alpha\delta} r_{0ij}^{\beta \eta} t S_j\left(T_{0i}^\delta \wedge T_{0i}^\eta\right) + t\nabla_0^1\left(Q_{ij}\right) \left(T_{0i}^\alpha\wedge T_{0i}^\beta \right)\\
&= - \tilde{f}_{ij}\left(  \sum_{\eta=1}^p \tilde{r}_{ij}^{\beta \eta}\left[\theta_{ji}^* \tilde{T}_i^\alpha - t W_{ij}^\alpha, \tilde{\Phi}_j \left(\tilde{T}_j^\eta \right)       \right]               \right) + \tilde{f}_{ij}\left( \sum_{\delta=1}^p \tilde{r}_{ij}^{\beta \delta} \left[ \tilde{\theta}_{ji}^* \tilde{T}_i^\beta - t W_{ij}^\beta, \tilde{\Phi}_j \left(\tilde{T}_j^\delta\right)   \right]  \right) + \tilde{f}_{ij}\left( \sum_{\delta,\eta , \xi=1}^p \tilde{r}_{ij}^{\alpha \delta} \tilde{r}_{ij}^{\beta \eta}\tilde{g}_{j\delta\eta}^\xi \tilde{\Phi}_j \left(\tilde{T}_j^\xi \right)    \right)\\
&+\sum_{\gamma=1}^p \left[ \tilde{T}_i^\alpha, \tilde{f}_{ij}\left( \tilde{r}_{ij}^{\beta \gamma} \tilde{\Phi}_j \left(\tilde{T}_j^\gamma\right) \right)\right] - \sum_{\gamma=1}^p \left[ \tilde{T}_i^\beta, \tilde{f}_{ij}\left( \tilde{r}_{ij}^{\alpha \gamma} \tilde{\Phi}_j \left(\tilde{T}_j^\gamma\right) \right)\right] - \sum_{\xi, \gamma=1}^p \tilde{g}_{i\alpha\beta}^\xi \tilde{f}_{ij}\left( \tilde{r}_{ij}^{\xi \gamma}\tilde{\Phi}_j \left(\tilde{T}_j^\gamma\right)    \right)\\
&= - \sum_{\eta=1}^p \tilde{f}_{ij}\left(\tilde{r}_{ij}^{\beta \eta} \right) \left[\tilde{T}_i^\alpha, \tilde{f}_{ij}\left(\tilde{\Phi}_j\left(\tilde{T}_j^\eta \right) \right)\right] + t\sum_{\eta=1}^p r_{0ij}^{\beta \eta} \left[ W_{ij}^\alpha,  \phi_j\left(T_{0j}^\eta \right)\right] +  \sum_{\delta=1}^p \tilde{f}_{ij}\left( \tilde{r}_{ij}^{\beta \delta} \right)\left[ \tilde{T}_i^\beta, \tilde{f}_{ij}\left(\tilde{\Phi}_j\left(\tilde{T}_j^\delta \right) \right)\right]\\
&- t\sum_{\delta=1}^p r_{0ij}^{\beta \delta}\left[ W_{ij}^\beta,  \phi_j\left(T_{0j}^\delta\right)\right] + \sum_{\delta, \eta, \xi=1}^p \tilde{f}_{ij}\left(\tilde{r}_{ij}^{\alpha \delta} \right) \tilde{f}_{ij}\left( \tilde{r}_{ij}^{\beta \eta} \right) \tilde{f}_{ij}\left(\tilde{g}_{j\delta \eta}^\xi \right) \tilde{f}_{ij}\left( \tilde{\Phi}_j \left(\tilde{T}_j^\xi\right)     \right)\\
&+\sum_{\gamma=1}^p \left[ \tilde{T}_i^\alpha, \tilde{f}_{ij}\left( \tilde{r}_{ij}^{\beta \gamma} \tilde{\Phi}_j \left(\tilde{T}_j^\gamma\right) \right)\right] - \sum_{\gamma=1}^p \left[ \tilde{T}_i^\beta, \tilde{f}_{ij}\left( \tilde{r}_{ij}^{\alpha \gamma} \tilde{\Phi}_j \left(\tilde{T}_j^\gamma\right) \right)\right] - \sum_{\xi, \gamma=1}^p \tilde{g}_{i\alpha\beta}^\xi \tilde{f}_{ij}\left( \tilde{r}_{ij}^{\xi \gamma} \right) \tilde{f}_{ij}\left(\tilde{\Phi}_j \left(\tilde{T}_j^\gamma \right)    \right)\\
&= t\sum_{\eta=1}^p r_{0ij}^{\beta \eta} \left[ W_{ij}^\alpha,  \phi_j \left( T_{0j}^\eta \right)\right] - t\sum_{\delta=1}^p r_{0ij}^{\beta \delta}\left[ W_{ij}^\beta,  \phi_j\left(T_{0j}^\delta\right)\right]\\
& + \sum_{\gamma=1}^p \left(  \left[\tilde{T}_i^\alpha , \tilde{f}_{ij}\left( \tilde{r}_{ij}^{\beta \gamma} \right) \right] - \left[ \tilde{T}_i^\beta, \tilde{f}_{ij}\left( \tilde{r}_{ij}^{\alpha \gamma} \right) \right]  + \sum_{\delta, \eta =1}^p \tilde{f}_{ij}\left(\tilde{r}_{ij}^{\alpha \delta} \right) \tilde{f}_{ij}\left( \tilde{r}_{ij}^{\beta \eta} \right) \tilde{f}_{ij}\left(\tilde{g}_{j\delta \eta}^\gamma \right) - \sum_{\xi=1}^p \tilde{g}_{i\alpha\beta}^\gamma \tilde{f}_{ij}\left( \tilde{r}_{ij}^{\xi \gamma} \right) \right) \tilde{f}_{ij}\left(\tilde{\Phi}_j\left( \tilde{T}_j^\gamma \right) \right)\\
&=  t\sum_{\eta=1}^p r_{0ij}^{\beta \eta} \left[ W_{ij}^\alpha,  \phi_j\left(T_{0j}^\eta\right)\right] - t\sum_{\delta=1}^p r_{0ij}^{\beta \delta}\left[ W_{ij}^\beta,  \phi_j\left(T_{0j}^\delta\right)\right] + t\sum_{\gamma=1}^p B_{ij}'^{\alpha\beta\gamma} \phi_j\left(T_{0j}^\gamma \right)
\end{align*}}}

Hence we have 
{\small{\begin{align} \label{siv6}
&S_i\left(T_{0i}^\alpha \wedge T_{0i}^\beta\right)- \left[ \tilde{P}_i\left(T_{0i}^\alpha\wedge T_{0i}^\beta\right), \log f_{ij}    \right] - S_j\left(T_{0i}^\alpha \wedge T_{0i}^\beta\right) + \nabla_0^1\left(Q_{ij}\right)\left(T_{0i}^\alpha\wedge T_{0i}^\beta\right)+ \sum_{\eta=1}^p r_{0ij}^{\beta \eta}   \left[ -W_{ij}^\alpha,  \phi_j\left(T_{0j}^\eta \right)\right]\\
& - \sum_{\delta=1}^p r_{0ij}^{\alpha \delta} \left[ -W_{ij}^\beta,  \phi_j\left(T_{0j}^\delta \right) \right]=  \phi_j\left( B_{ij}'\left( T_{0i}^\alpha \wedge T_{0i}^\beta \right)   \right) \notag
\end{align}}}
On the other hand, we note that we are working on $U_{ij}\subset U_j$ (i.e. restriction to $U_{ij}$ from $U_j$) and we recall that $\sum_{\gamma,\eta=1}^p r_{0ij}^{\alpha\gamma}r_{0ij}^{\beta\eta} g_{0j\gamma\eta}^\xi+\sum_{\gamma=1}^p r_{0ij}^{\alpha\gamma} T_{0j}^\gamma\left(r_{0ij}^{\beta\xi}\right)-\sum_{\eta=1}^p r_{0ij}^{\beta\eta} T_{0j}^\eta\left(r_{0ij}^{\alpha\xi}\right)-\sum_{\eta=1}^p g_{0i\alpha\beta}^\eta r_{0ij}^{\eta\xi}=0$ from Part II. Then we have from $(\ref{siv3})$ 
{\small{\begin{align*}
&t\tilde{P}_i\left(T_{0i}^\alpha \wedge T_{0i}^\beta\right) - t \tilde{P}_j\left(T_{0i}^\alpha \wedge T_{0i}^\beta\right)= \tilde{\theta}_{ji}^*\left( t R_i^{\alpha\beta} \right) - \sum_{\delta, \eta=1}^p \tilde{r}_{ij}^{\alpha \delta} \tilde{r}_{ij}^{\beta \eta} tR_j^{\delta \eta}\\
&=\tilde{\theta}_{ji}^*\left( \left[ \tilde{T}_i^\alpha, \tilde{T}_i^\beta\right] - \sum_{\gamma=1}^p \tilde{g}_{i\alpha \beta}^\gamma \tilde{T}_i^\gamma            \right) - \sum_{\delta, \eta=1}^p \tilde{r}_{ij}^{\alpha \delta} \tilde{r}_{ij}^{\beta \eta} \left(\left[ \tilde{T}_j^\delta, \tilde{T}_j^\eta\right] -\sum_{\gamma=1}^p \tilde{g}_{j\delta \eta}^\gamma \tilde{T}_j^\gamma     \right)\\
&= \left[    \sum_{\gamma=1}^p \tilde{r}_{ij}^{\alpha \gamma} \tilde{T}_j^\gamma + t W_{ij}^\alpha , \sum_{\eta=1}^p \tilde{r}_{ij}^{\beta \eta} \tilde{T}_j^\eta + t W_{ij}^\beta             \right] - \sum_{\gamma=1}^p \tilde{f}_{ji}\left(\tilde{g}_{i\alpha\beta}^\gamma \right)\left(\sum_{\xi=1}^p \tilde{r}_{ij}^{\gamma \xi} \tilde{T}_j^\xi + t W_{ij}^\gamma       \right)- \sum_{\delta, \eta=1}^p \tilde{r}_{ij}^{\alpha \delta}\tilde{r}_{ij}^{\beta \eta} \left[ \tilde{T}_j^\delta, \tilde{T}_j^\eta  \right] + \sum_{\delta, \eta, \gamma=1}^p \tilde{r}_{ij}^{\alpha \delta} \tilde{r}_{ij}^{\beta \eta} \tilde{g}_{j\delta \eta}^\gamma \tilde{T}_j^\gamma\\
&= t\left[ W_{ij}^\alpha,  \sum_{\eta=1}^p r_{0ij}^{\beta \eta} T_{0j}^\eta \right] + t\left[ \sum_{\gamma=1}^p r_{0ij}^{\alpha\gamma} T_{0j}^\gamma, W_{ij}^\beta  \right] - t\sum_{\gamma=1}^p g_{0i\alpha\beta}^\gamma W_{ij}\left(T_{0i}^\gamma \right) \\
& + \sum_{\gamma, \eta=1}^p \left[ \tilde{r}_{ij}^{\alpha \gamma} \tilde{T}_j^\gamma, \tilde{r}_{ij}^{\gamma \xi} \tilde{T}_j^\xi \right] - \sum_{\delta, \eta=1}^p \tilde{r}_{ij}^{\alpha \delta} \tilde{r}_{ij}^{\beta \eta} \left[  \tilde{T}_j^\delta, \tilde{T}_j^\eta   \right] - \sum_{\gamma, \xi=1}^p \tilde{f}_{ji}\left( \tilde{g}_{i\alpha\beta}^\gamma \right) \tilde{r}_{ij}^{\gamma \xi} \tilde{T}_j^\xi + \sum_{\delta, \eta, \gamma=1}^p \tilde{r}_{ij}^{\alpha \delta} \tilde{r}_{ij}^{\beta \eta} \tilde{g}_{j\delta \eta}^\gamma \tilde{T}_j^\gamma\\
&= t\sum_{\eta=1}^p r_{0ij}^{\beta \eta} \left[ W_{ij}\left(T_{0i}^\alpha \right),  T_{0j}^\eta \right] + t \sum_{\eta=1}^p \left[ W_{ij}^{\alpha} ,r_{0ij}^{\beta \eta}\right] T_{0j}^\eta  - t \sum_{\gamma=1}^p r_{0ij}^{\alpha \gamma}\left[ W_{ij}\left(T_{0i}^\beta \right), T_{0j}^\gamma \right] - t \sum_{\gamma=1}^p \left[ W_{ij}^\beta, r_{0ij}^{\alpha \gamma}\right] T_{0j}^\gamma - t \sum_{\gamma=1}^p g_{0i\alpha\beta}^\gamma r_{0ij}^{\gamma \xi}  W_{ij}\left( T_{0j}^\xi \right)\\
&+\sum_{\xi=1}^p\left(\sum_{\gamma,\eta=1}^p \tilde{r}_{ij}^{\alpha\gamma}\tilde{r}_{ij}^{\beta\eta} \tilde{g}_{j\gamma\eta}^\xi+\sum_{\gamma=1}^p \tilde{r}_{ij}^{\alpha\gamma} \tilde{T}_j^\gamma\left(r_{ij}^{\beta\xi}\right)-\sum_{\eta=1}^p \tilde{r}_{ij}^{\beta\eta} \tilde{T}_j^\eta\left(\tilde{r}_{ij}^{\alpha\xi}\right)-\sum_{\eta=1}^p \tilde{f}_{ji}\left(\tilde{g}_{i\alpha\beta}^\eta\right) \tilde{r}_{ij}^{\eta\xi} \right) \tilde{T}_j^\xi\\
&= t \sum_{\eta,\delta=1}^p r_{0ij}^{\beta \eta} \left[ r_{0ij}^{\alpha\delta} W_{ij}\left(T_{0j}^\delta \right) , T_{0j}^\eta \right] + t \sum_{\eta=1}^p \left[ W_{ij}, r_{0ij}^{\beta \eta} \right] T_{0j}^\eta - t \sum_{\gamma,\delta=1}^p r_{0ij}^{\alpha \gamma}\left[ r_{0ij}^{\beta \delta}W_{ij}\left(T_{0j}^\delta \right) , T_{0j}^\gamma \right] -t \sum_{\gamma=1}^p \left[ W_{ij}^\beta, r_{0ij}^{\alpha \gamma}\right] T_{0j}^\gamma \\
&- t \sum_{\gamma=1}^p g_{0i\alpha\beta}^\gamma r_{0ij}^{\gamma \xi} W_{ij}\left( T_{0j}^\xi \right) + \sum_{\xi=1}^p t B_{ij}^{\alpha \beta \xi} T_{0j}^\xi\\
&=t \tilde{D}_1\left( \tilde{W}_{ij}\right)\left(T_{0i}^\alpha \wedge T_{0i}^\beta\right) + t \sum_{\eta=1}^p \left[ W_{ij}^\alpha, r_{0ij}^{\beta \eta } \right] T_{0j}^\eta - t \sum_{\gamma=1}^p \left[ W_{ij}^\beta, r_{0ij}^{\alpha \gamma} \right] T_{0j}^\gamma + \sum_{\xi=1}^p t B_{ij}^{\alpha \beta \xi} T_{0j}^\xi = t \tilde{D}_1\left( \tilde{W}_{ij}\right)\left( T_{0i}^\alpha \wedge T_{0i}^\beta \right) + t B_{ij}'\left(T_{0i}^\alpha \wedge T_{0i}^\beta \right)
\end{align*}}}
Hence we have
\begin{align} \label{siv5}
\tilde{P}_i\left( T_{0i}^\alpha \wedge T_{0i}^\beta \right)- \tilde{P}_j\left( T_{0i}^\alpha \wedge T_{0i}^\beta  \right) + \tilde{D}_1\left( - \tilde{W}_{ij} \right)\left(T_{0i}^\alpha \wedge T_{0i}^\beta \right)= B_{ij}'\left( T_{0i}^\alpha \wedge T_{0i}^\beta \right)
\end{align}
Then from $(\ref{siv6})$ and $(\ref{siv5})$ we see that $-\delta\left( \left\{ \overline{\left( S_i, \tilde{P}_i \right)} \right\} \right) + d_L^1\left( \left\{\overline{\left( Q_{ij} , - \tilde{W}_{ij} \right)} \right\} \right)=0 \in \Gamma\left( U_{ij}, \frac{\mathcal{E}_L^2}{\mathcal{G}_L^2} \right)$. Next we show that $-\delta\left( \left\{\left(Q_{ij},- \tilde{W}_{ij}\right)\right\} \right) +d_L^0\left( \left\{\left( g_{ijk}, \tilde{d}_{ijk}\right) \right\} \right)=0 \in  \Gamma\left( U_{ij}, \frac{\mathcal{E}_L^1}{\mathcal{G}_L^1} \right)$. In fact, first we recall from Part II
\begin{align}
&\sum_{\beta, \gamma =1}^p \tilde{f}_{ij}\tilde{f}_{jk}\left(\tilde{r}_{ik}^{\alpha\beta} \right) \tilde{f}_{ij}\left( \tilde{r}_{kj}^{\beta \gamma} \right) \tilde{r}_{ji}^{\gamma \eta}  =  \delta_\alpha^\eta + t E_{ijk}^{\alpha \eta}\,\,\,\,\,\,\textnormal{for some}\,\,\, E_{ijk}^{\alpha \eta} \in \Gamma\left( U_{ijk}, \mathcal{O}_X \right) \label{sv19} \\
&\iff \sum_{\beta =1}^p \tilde{f}_{ij}\tilde{f}_{jk}\left(\tilde{r}_{ik}^{\alpha\beta} \right) \tilde{f}_{ij}\left( \tilde{r}_{kj}^{\beta \xi} \right)  =  \tilde{f}_{ij}\left( \tilde{r}_{ij}^{\alpha \xi} \right) + t \sum_{\eta=1}^p E_{ijk}^{\alpha \eta} r_{0ij}^{\eta \xi} \notag \\
&\iff  \tilde{f}_{ij}\tilde{f}_{jk}\left(\tilde{r}_{ik}^{\alpha\gamma} \right)  =  \sum_{\xi=1}^p\tilde{f}_{ij}\left( \tilde{r}_{ij}^{\alpha \xi} \right)\left(\tilde{f}_{ij}\tilde{f}_{jk} \right)\left(\tilde{r}_{jk}^{\xi \gamma} \right) + t \sum_{\eta,\xi=1}^p E_{ijk}^{\alpha \eta} r_{0ij}^{\eta \xi} r_{0jk}^{\xi \gamma} \notag
\end{align}
and we define $\xi_{ijk}\in \Gamma\left( U_{ijk}, \mathscr{H}om_{\mathcal{O}_X}\left( T_{\mathcal{F}_0}, T_{\mathcal{F}_0} \right) \right)$ by
\begin{align}\label{sv16}
\xi_{ijk}:\Gamma\left( U_{ijk}, T_{\mathcal{F}_0} \right) &\to \Gamma\left( U_{ijk}, T_{\mathcal{F}_0} \right) \\
                                                    T_{0i}^\alpha &\mapsto \sum_{\eta=1}^p E_{ijk}^{\alpha \eta} T_{0i}^\eta \notag
\end{align}
and linearly extends to $\Gamma\left( U_{ijk}, T_{\mathcal{F}_0} \right)$. Then since we are working on $U_{ijk}\subset U_k$, we have
\begin{align} \label{siv8}
-\delta\left( - \tilde{W}_{ij}\left( T_{0i}^\alpha \right) \right)+ \tilde{D}_0 \left(\tilde{d}_{ijk}\right)\left( T_{0i}^\alpha \right) +\sum_{\gamma=1}^p \tilde{d}_{ijk}\left( r_{0ik}^{\alpha \gamma}\right) T_{0k}^\gamma = \xi_{ijk}\left( T_{0i}^\alpha \right)
\end{align}
On the other hand, we note that $\tilde{f}_{ij}\tilde{f}_{jk}=\tilde{f}_{ik}+ t\tilde{d}_{ijk}$. Since we consider $\left( Q_{ij} , - W_{ij} \right) $ on $U_j$, it is translated into $\left( Q_{ij}^k, - W_{ij}\right):=\left( Q_{ij}+\left[ W_{ij}(-), \log h_{jk}\right]  , - W_{ij}   \right) $ on $U_k$. Then we have
{\Small{\begin{align*}
&t\left( Q_{ij}^k - Q_{ik}+ Q_{jk}\right)\left(T_{0i}^\alpha\right)= tQ_{ij}(T_{0i}^\alpha)+ t\left[ W_{ij}^\alpha, \log h_{jk}\right] - t Q_{ik}(T_{0i}^\alpha) + \tilde{f}_{ij}\left( \sum_{\beta=1}^{p} r_{0ij}^{\alpha\beta} tQ_{jk}\left(T_{0j}^\beta\right) \right)\\
&=\tilde{f}_{ij}\left(\sum_{\beta=1}^p \tilde{r}_{ij}^{\alpha\beta}\tilde{\Phi}_j \left(\tilde{T}_{j}^\beta\right) \right) - \tilde{\Phi}_i \left(\tilde{T}_{i}^\alpha\right) + \left[ \tilde{T}_{i}^\alpha, \log \tilde{F}_{ij} \right] + t\left[ W_{ij}^\alpha, \log f_{jk}\right] -\tilde{f}_{ik}\left( \sum_{\beta=1}^p \tilde{r}_{ik}^{\alpha\beta}\tilde{\Phi}_k\left(\tilde{T}_{k}^\beta\right) \right)+ \tilde{\Phi}_i \left(\tilde{T}_{i}^\alpha\right) - \left[ \tilde{T}_{i}^\alpha, \log \tilde{F}_{ik} \right]\\
& +\tilde{f}_{ij} \left( \sum_{\beta=1}^p \tilde{r}_{ij}^{\alpha\beta}\left( \tilde{f}_{jk}\left( \sum_{\gamma=1}^p \tilde{r}_{jk}^{\beta \gamma} \tilde{\Phi}_k \left(\tilde{T}_{k}^\gamma\right)\right)- \tilde{\Phi}_j\left(\tilde{T}_{j}^\beta\right) + \left[ \tilde{T}_{j}^\beta, \log \tilde{F}_{jk} \right]  \right)  \right)\\
&= \sum_{\beta=1}^p \tilde{f}_{ij}\left(\tilde{r}_{ij}^{\alpha\beta}  \right) \tilde{f}_{ij}\left( \tilde{\Phi}_j\left(\tilde{T}_j^\beta \right)\right) +\left[ \tilde{T}_i^\alpha, \log \tilde{F}_{ij}\right] + t \left[ W_{ij}^\alpha, \log h_{jk} \right]- \sum_{\gamma=1}^p \tilde{f}_{ik}\left(\tilde{r}_{ik}^{\alpha\gamma} \right) \tilde{f}_{ik}\left(\tilde{\Phi}_k\left(\tilde{T}_k^\gamma \right) \right) -\left[ \tilde{T}_i^\alpha, \log \tilde{F}_{ik}\right]\\
& + \sum_{\beta, \gamma=1}^p \tilde{f}_{ij}\left(\tilde{r}_{ij}^{\alpha\beta} \right)\cdot \left(\tilde{f}_{ij}\tilde{f}_{jk} \right)\left( \tilde{r}_{jk}^{\beta \gamma} \right)\cdot \left( \tilde{f}_{ij}\tilde{f}_{jk}\right)\left( \tilde{\Phi}_k\left( \tilde{T}_k^\gamma \right) \right) -  \sum_{\beta=1}^p \tilde{f}_{ij}\left(\tilde{r}_{ij}^{\alpha\beta}  \right) \tilde{f}_{ij}\left( \tilde{\Phi}_j\left(\tilde{T}_j^\beta \right)\right) + \tilde{f}_{ij}\left(  \left[ \tilde{\theta}_{ji}^*\left( \tilde{T}_i^\alpha\right) - tW_{ij}^\alpha, \log \tilde{F}_{jk}       \right]      \right) \\
&= \left[\tilde{T}_i^\alpha, \log \tilde{F}_{ij} \right] -\left[ \tilde{T}_i^\alpha, \log \tilde{F}_{ik}\right] + \left[ \tilde{T}_i^\alpha, \log \tilde{f}_{ij}\left( \tilde{F}_{jk} \right) \right] \\
&- \sum_{\gamma=1}^p \left( \tilde{f}_{ik}\left(\tilde{r}_{ik}^{\alpha \gamma} \right) -  \sum_{\beta=1}^p \tilde{f}_{ij}\left(\tilde{r}_{ij}^{\alpha\beta} \right)\cdot \left( \tilde{f}_{ij}\tilde{f}_{jk} \right)\left(\tilde{r}_{jk}^{\beta \gamma} \right)     \right) \tilde{f}_{ik}\left( \tilde{\Phi}_k\left( \tilde{T}_k^\gamma \right) \right) + t\sum_{\gamma=1}^p r_{0ik}^{\alpha \gamma} \tilde{d}_{ijk}\left( \phi_k\left(T_{0k}^\gamma \right) \right)\\
&=t\left[ T_{0i}^\alpha, g_{ijk} \right] - \sum_{\gamma=1}^p \left( \left(\tilde{f}_{ij}\tilde{f}_{jk}\right)\left(\tilde{r}_{ik}^{\alpha \gamma} \right) -  \sum_{\beta=1}^p \tilde{f}_{ij}\left(\tilde{r}_{ij}^{\alpha\beta} \right)\cdot \left( \tilde{f}_{ij}\tilde{f}_{jk} \right)\left(\tilde{r}_{jk}^{\beta \gamma} \right)     \right) \tilde{f}_{ik}\left( \tilde{\Phi}_k\left( \tilde{T}_k^\gamma \right) \right)  +t \sum_{\gamma=1}^p \tilde{d}_{ijk}\left( r_{0ik}^{\alpha \gamma} \right) \phi_k\left(T_{0k}^\gamma \right)  + t\sum_{\gamma=1}^p r_{0ik}^{\alpha \gamma} \tilde{d}_{ijk}\left( \phi_k\left(T_{0k}^\gamma \right) \right)\\
&=t \left[ T_{0i}^\alpha, g_{ijk}\right] - t \sum_{\eta=1}^p E_{ijk}^{\alpha \eta}\phi_k\left( T_{0i}^\eta \right) +t \sum_{\gamma=1}^p \tilde{d}_{ijk}\left( r_{0ik}^{\alpha \gamma} \right) \phi_k\left(T_{0k}^\gamma \right)  + t\sum_{\gamma=1}^p r_{0ik}^{\alpha \gamma} \tilde{d}_{ijk}\left( \phi_k\left(T_{0k}^\gamma \right) \right)\\
&= t \left[ T_{0i}^\alpha, g_{ijk}\right] - \phi_k\left( \xi_{ijk}(T_{0i}^\alpha) \right)  +t \sum_{\gamma=1}^p \tilde{d}_{ijk}\left( r_{0ik}^{\alpha \gamma} \right) \phi_k\left(T_{0k}^\gamma \right)  + t\sum_{\gamma=1}^p r_{0ik}^{\alpha \gamma} \tilde{d}_{ijk}\left( \phi_k\left(T_{0k}^\gamma \right) \right),
\end{align*}}}
so that we have
\begin{align}\label{siv7}
- \left(Q_{ij}^k - Q_{ik} + Q_{jk} \right)\left( T_{0i}^\alpha \right) + \left[ T_{0i}^\alpha, g_{ijk}\right] + \sum_{\gamma=1}^p r_{0ik}^{\alpha \gamma} \tilde{d}_{ijk}\left( \phi_k\left( T_{0k}^\gamma \right) \right) = \phi_k\left( \xi_{ijk}\left(T_{0i}^\alpha \right) \right) - \sum_{\gamma=1}^p \tilde{d}_{ijk}\left( r_{0ik}^{\alpha \gamma}\right)\phi_k\left( T_{0k}^\gamma \right)
\end{align}
Hence from $(\ref{siv8})$ and $(\ref{siv7})$, we have $-\delta\left( \left\{\left(Q_{ij},- \tilde{W}_{ij}\right)\right\} \right) +d_L^0\left( \left\{\left( g_{ijk}, \tilde{d}_{ijk}\right) \right\} \right)=0 \in  \Gamma\left( U_{ij}, \frac{\mathcal{E}_L^1}{\mathcal{G}_L^1} \right)$. We also note that $-\delta\left( \left\{ \left( g_{ijk}, \tilde{d}_{ijk} \right) \right\} \right)=0$ (see \cite{Ser06}). This proves the claim.

Let $\left\{ \tilde{\theta}_{ij}'\right\}, \left\{ \tilde{T}_i^\alpha \right\},\left\{ \tilde{r}_{ij}'^{\alpha\beta} \right\}, \left\{ \tilde{g}_{i\alpha\beta}'^\gamma \right\},\left\{ \tilde{F}_{ij}'\right\}, \left\{ \tilde{\Phi}_i' \right\}$ be another arbitrary collection inducing $\left\{ \theta_{ij}\right\}, \left\{ T_i^\alpha\right\}$, $\left\{ r_{ij}^{\alpha\beta} \right\}, \left\{g_{i\alpha\beta}^\gamma \right\},\left\{ F_{ij}\right\}, \left\{ \Phi_i \right\}$. Then we claim that the $2$-cocycle $\beta:=\left(\left\{ \overline{\left( S_i',  \tilde{P}_i' \right)} \right\}, \left\{ \overline{\left(Q_{ij}'  , - W_{ij}'  \right)} \right\} \left\{ \left(g_{ijk}' , \tilde{d}_{ijk}' \right) \right\} \right)$ associated with $\left\{ \tilde{\theta}_{ij}'\right\}, \left\{ \tilde{T}_i'^\alpha \right\},\left\{ \tilde{r}_{ij}'^{\alpha\beta} \right\}, \left\{ \tilde{g}_{i\alpha\beta}'^\gamma \right\}, \left\{ \tilde{F}_{ij}'\right\}, \left\{ \tilde{\Phi}_i' \right\}$ is cohomologous to the $2$-cocycle given by $\alpha:=\left(\left\{ \overline{\left( S_i',  \tilde{P}_i' \right)} \right\}, \left\{ \overline{\left(Q_{ij}'  , - W_{ij}' \right)} \right\} \left\{ \left(g_{ijk}' , \tilde{d}_{ijk}' \right) \right\} \right)$ associated with $\left\{ \tilde{\theta}_{ij}\right\}, \left\{ \tilde{T}_i^\alpha \right\},\left\{ \tilde{r}_{ij}^{\alpha\beta} \right\}, \left\{ \tilde{g}_{i\alpha\beta}^\gamma \right\}, \left\{ \tilde{F}_{ij}\right\}, \left\{ \tilde{\Phi}_i \right\} $. In fact, $\tilde{f}_{ij}'= \tilde{f}_{ij} + t p_{ij}$ for some $p_{ij}\in \Gamma\left( U_{ij}, T_X \right)$ and $\tilde{T}_i'^\alpha = \tilde{T}_i^\alpha + t Y_i^\alpha$ for some $Y_i^\alpha  \in \Gamma\left( U_i, T_X \right)$ and $\tilde{r}_{ij}'^{\alpha\beta}= \tilde{r}_{ij}^{\alpha\beta} +t s_{ij}^{\alpha\beta}$ for some $s_{ij}^{\alpha\beta}\in \Gamma\left( U_{ij}, \mathcal{O}_X \right)$ and $\tilde{g}_{i\alpha\beta}'^\gamma = \tilde{g}_{i\alpha\beta}^\gamma + t e_{i\alpha\beta}^\gamma$ for some $e_{i\alpha\beta}^\gamma \in \Gamma\left( U_i, \mathcal{O}_X \right)$. On the other hand, we have $\tilde{F}_{ij}'= \tilde{F}_{ij} + t F_{ij}'$ for some $F_{ij}'\in \Gamma\left( U_{ij}, \mathcal{O}_X \right)$ and $\tilde{\Phi}_i'\left(T_{0i}^\alpha \right)= \tilde{\Phi}_i\left( T_{0i}^\alpha \right) +t \Phi_i'^\alpha$ for some $U_i'^\alpha \in \Gamma\left(U_i, \mathcal{O}_X \right)$. We define $\tilde{Y}_i \in \Gamma\left( U_i, \mathscr{H}om_{\mathcal{O}_X}\left( T_{\mathcal{F}_0}, T_X \right) \right), T_{0i}^\alpha \mapsto Y_i^\alpha$ and define $\Phi_i'\in \Gamma\left( U_i, \mathscr{H}om_{\mathcal{O}_X}\left( T_{\mathcal{F}_0}, \mathcal{O}_X \right) \right), T_{0i}^\alpha \mapsto \Phi_i'^\alpha$. Then we note that as in Part II, we have $\left(\tilde{P}_i'- \tilde{P}_i\right)\left( T_{0i}^\alpha \wedge T_{0i}^\beta \right)=\tilde{D}_1\left( Y_i \right)\left(T_{0i}^\alpha \wedge T_{0i}^\beta \right) -\sum_{\eta=1}^p e_{i\alpha\beta}^\gamma T_{0i}^\eta$ and
\begin{align*}
t S_i'^{\alpha\beta}&= \left[ \tilde{T}_i'^\alpha, \tilde{\Phi}_i'^\beta \right] - \left[ \tilde{T}_i'^\beta ,  \tilde{\Phi}_i'^\alpha \right] - \sum_{\gamma=1}^p \tilde{g}_{i\alpha\beta}'^\gamma \tilde{\Phi}_i^\gamma\\
&= \left[ \tilde{T}_i^\alpha + t Y_i^\alpha, \tilde{\Phi}_i^\beta + t \Phi_i'^\beta \right] - \left[ \tilde{T}_i^\beta + t Y_i^\beta, \tilde{\Phi}_i^\alpha + t \Phi_i'^\alpha \right] - \sum_{\gamma=1}^p \left(  \tilde{g}_{i\alpha\beta}^\gamma + t e_{i\alpha\beta}^\gamma \right)\left( \tilde{\Phi}_i^\gamma + t \Phi_i'^\gamma \right) \\
&= t S_i^{\alpha\beta} + t\left[ Y_i^\alpha, \phi_i\left(T_{0i}^\beta  \right)\right]  + t\left[ T_{0i}^\alpha, \Phi_i'^\beta \right] - t\left[ Y_i^\beta, \phi_i \left(T_{0i}^\alpha \right) \right] - t \left[ T_{0i}^\beta, \Phi_i'^\alpha \right] - t\sum_{\gamma=1}^p e_{i\alpha\beta}^\gamma\phi_i\left(T_{0i}^\gamma \right) - t \sum_{\gamma=1}^p g_{0i\alpha\beta}^\gamma \Phi_i'^\gamma\\
&= t \left( S_i^{\alpha\beta} + \nabla_0^1\left( \Phi_i' \right)\left(T_{0i}^\alpha \wedge T_{0i}^\beta \right) +  \left[ Y_i^\alpha, \phi_i\left( T_{0i}^\beta \right) \right] - \left[ Y_i^\beta, \phi_i\left( T_{0i}^\alpha \right) \right] - \phi_i\left( \sum_{\gamma=1}^p e_{i\alpha\beta}^\gamma T_{0i}^\gamma \right) \right)
\end{align*}
This implies that $d_L^1\left( \overline{\left( \Phi_i', Y_i \right)}\right)=\overline{\left( S_i' - S_i , \tilde{P}_i' - \tilde{P}_i \right)}$. On the other hand, as in Part II, $- W_{ij}'^\alpha + W_{ij}^\alpha=\left[ p_{ij}, T_{0i}^\alpha \right] + \sum_{\beta=1}^p r_{0ij}^{\alpha\beta} Y_j^\beta - Y_i^\alpha + \sum_{\beta=1}^p s_{ij}^{\alpha\eta} T_{0j}^\eta$ and since we are working on $U_{ij}\subset U_j$, we see that $\tilde{D}_0\left( p_{ij} \right)\left(T_{0i}^\alpha \right) = \sum_{\beta=1}^p r_{0ij}^{\alpha\beta}\left[ p_{ij}, T_{0j}^\beta \right] =\left[ p_{ij}, T_{0i}^\alpha \right]- \sum_{\beta=1}^p \left[p_{ij}, r_{0ij}^{\alpha\beta} \right] T_{0j}^\beta $, so that we have
\begin{align*}
- W_{ij}'^\alpha + W_{ij}^\alpha= \tilde{D}_0\left( p_{ij}\right)\left( T_{0i}^\alpha \right) + \sum_{\beta=1}^p  r_{0ij}^{\alpha\beta} Y_j^\beta - Y_i^\alpha  + \sum_{\beta=1}^p \left[ p_{ij}, r_{0ij}^{\alpha\beta} \right] T_{0j}^\beta +  \sum_{\beta=1}^p s_{ij}^{\alpha\beta} T_{0j}^\beta
\end{align*}

We note that $\left( \Phi_i' , Y_i \right)$ on $U_i$ is translated into $\left(  \Phi_i'- \left[ Y_i\left( - \right), \log h_{ij}\right] , Y_i \right)$ on $U_j$, and 
{\small{\begin{align*}
t Q_{ij}'^\alpha &= \tilde{f}_{ij}'\left( \sum_{\beta=1}^p \tilde{r}_{ij}'^{\alpha\beta} \tilde{\Phi}_j'^\alpha \right) - \tilde{\Phi}_i'^\alpha + \left[ \tilde{T}_i'^\alpha , \log \tilde{F}_{ij}'\right] \\
&= \left( \tilde{f}_{ij} + t p_{ij} \right)\left( \sum_{\beta=1}^p \left( \tilde{r}_{ij}^{\alpha\beta} + t s_{ij}^{\alpha\beta} \right)\left( \tilde{\Phi}_j^\beta + t \Phi_j'^\beta \right) \right) - \left( \tilde{\Phi}_i^\alpha + t\Phi_i'^\alpha \right) +\left[ \tilde{T}_i^\alpha + t Y_i^\alpha, \log \left( \tilde{F}_{ij} + t F_{ij}' \right) \right]\\
&=\left( \tilde{f}_{ij} + t p_{ij} \right)\left( \sum_{\beta=1}^p \tilde{r}_{ij}^{\alpha\beta} \tilde{\Phi}_j^\beta + t\sum_{\beta=1}^p r_{0ij}^{\alpha\beta} \Phi_j'^\beta  + t \sum_{\beta=1}^p s_{ij}^{\alpha\beta} \phi_j \left( T_{0j}^\beta \right) \right) - \tilde{\Phi}_i^\alpha- t \Phi_i'^\alpha +\frac{\tilde{F}_{ij} - t F_{ij}'}{\tilde{F}_{ij}^2}\left[ \tilde{T}_i^\alpha + t Y_i^\alpha, \tilde{F}_{ij} + t F_{ij}' \right] \\
&= t Q_{ij}^\alpha + t \sum_{\beta=1}^p r_{0ij}^{\alpha\beta} \Phi_j'^\beta + t \sum_{\beta=1}^p s_{ij}^{\alpha\beta} \phi_j\left( T_{0j}^\beta\right) + t \sum_{\beta=1}^p \left[ p_{ij}, r_{0ij}^{\alpha\beta}  \phi_j\left( T_{0j}^\beta \right) \right] - t \Phi_i'^\alpha +t \left[ Y_i^\alpha, \log h_{ij} \right] + t \left[ T_{0i}^\alpha, \frac{F_{ij}'}{h_{ij}}\right] \\
&= t \left( Q_{ij}^\alpha + \Phi_j'\left( T_{0i}^\alpha \right) - \left( \Phi_i
\left( T_{0i}^\alpha \right)- \left[ Y_i\left( T_{0i}^\alpha \right), \log h_{ij} \right] \right) + \left[ T_{0i}^\alpha, \frac{F_{ij}'}{ h_{ij}}\right] + \sum_{\beta=1}^p r_{0ij}^{\alpha\beta} \left[ p_{ij}, \phi_j\left( T_{0j}^\beta \right) \right]  + \phi_j\left( \sum_{\beta=1}^p s_{ij}^{\alpha\beta} T_{0j}^\beta + \sum_{\beta=1}^p \left[ p_{ij}, r_{0ij}^{\alpha\beta} \right] T_{0j}^\beta    \right) \right)
\end{align*}}}
Hence we have $\delta\left( \left\{ \overline{\left( \Phi_i', Y_i \right)}\right\}\right) + d_L^0\left( \left\{ \left(\frac{F_{ij}'}{h_{ij}} , p_{ij} \right) \right\} \right)= \left\{\overline{\left( Q_{ij}- Q_{ij}'  , - W_{ij}+ W_{ij}\right)} \right\}$ where we consider $\left( \frac{F_{ij}'}{h_{ij}}, p_{ij} \right)$ on $U_{ij} \subset U_j$ and $\delta\left( \left\{\left( \frac{F_{ij}'}{h_{ij}} , p_{ij} \right) \right\} \right)=\left( g_{ijk}' - g_{ijk}, \tilde{d}_{ijk}' - \tilde{d}_{ijk} \right)$. This implies that $\alpha$ is cohomologous to $\beta$. So  given a small extension $e:0 \to (t) \to \tilde{A} \to A\to 0$ and an infinitesimal simultaneous deformation $\eta$ of $\left( X, T_{\mathcal{F}_0}, L, \nabla_L \right)$ over $A$, we can associate an element $o_\eta(e):=$ the cohomology class of $\alpha \in \mathbb{H}^2\left( X, \mathcal{E}_L^\bullet \right)$. We note that $o_\eta(e)=0$ if and only if there exists $\left( \left\{ \overline{\left(\Psi_i,  X_i\right)} \right\}, \left\{\left( G_{ij} , d_{ij} \right) \right\} \right) \in C^0\left(\mathcal{U}, \frac{\mathcal{E}_L^1}{ \mathcal{G}_L^1} \right) \bigoplus C^1\left( \mathcal{U}, \mathcal{E}_L \right)$ where $X_i:\Gamma\left(U_i, T_{\mathcal{F}_0} \right)\to \Gamma\left(U_i, T_X \right), T_{0i}^\alpha \mapsto X_i^\alpha$ and we consider $\left(G_{ij}, d_{ij} \right)$ on $U_{ij}\subset U_j$ such that $d_L^1\left( \left\{\overline{\left( \Psi_i , X_i\right)} \right\} \right)= \left\{ \overline{\left( S_i,  \tilde{P}_i \right)} \right\}$ and $\delta\left( \overline{\left( S_i, \tilde{P}_i \right)} \right) + d_L^0\left( \left\{ \left( G_{ij} ,d_{ij}\right)\right\}\right)=\left\{\overline{\left( Q_{ij}, - \tilde{W}_{ij} \right)} \right\}$ and $\delta\left( \left\{ \left( G_{ij}, d_{ij}\right) \right\} \right)= \left\{\left( g_{ijk},   \tilde{d}_{ijk} \right) \right\}$, so that we have
\begin{align*}
tP_i^{\alpha\beta}&= \left[ T_{0i}^\alpha, tX_i^\beta\right]- \left[ T_{0i}^\beta, tX_i^\alpha \right]- \sum_{\gamma=1}^p g_{0i\alpha\beta}^\gamma tX_i^\gamma  +t \sum_{\eta=1}^p l_{i\alpha\beta}^\gamma T_{0i}^\gamma\,\,\,\,\,\,\,\,\textnormal{for some}\,\,\,l_{i\alpha\beta}^\gamma \in \Gamma\left( U_i, \mathcal{O}_X \right)\\
\Longrightarrow &\left[ \tilde{T}_i^\alpha - t X_i^\alpha, \tilde{T}_i^\beta - t X_i^\beta \right]  = \sum_{\gamma=1}^p \left(\tilde{g}_{i\alpha\beta}^\gamma + tl_{i\alpha\beta}^\gamma \right)\left(\tilde{T}_i^\gamma - t X_i^\gamma \right)  \\
tS_i^{\alpha\beta}&= \left[ T_{0i}^\alpha, t\Psi_i^\beta \right] - \left[ T_{0i}^\beta, t\Psi_i^\alpha \right] - \sum_{\gamma=1}^p g_{0i\alpha\beta}^\gamma t\Psi_i^\gamma +\left[ tX_i^\alpha, \phi_i\left( T_{0i}^\beta  \right)\right] - \left[ tX_i^\beta, \phi_i\left(  T_{0i}^\alpha \right) \right] + \sum_{\eta=1}^p tl_{i\alpha\beta}^\gamma \phi_i\left(T_{0i}^\gamma \right)\\
\Longrightarrow& \left[ \tilde{T}_i^\alpha, \tilde{\Phi}_i^\beta \right] - \left[ \tilde{T}_i^\beta, \tilde{\Phi}_i^\alpha \right] - \sum_{\xi=1}^p \tilde{g}_{i\alpha\beta}^\xi \tilde{\Phi}_i^\xi\\
&= \left[ T_{0i}^\alpha, t\Psi_i^\beta \right] - \left[ T_{0i}^\beta, t\Psi_i^\alpha \right] - \sum_{\gamma=1}^p g_{0i\alpha\beta}^\gamma t\Psi_i^\gamma +\left[ tX_i^\alpha, \phi_i\left( T_{0i}^\beta  \right)\right] - \left[ tX_i^\beta, \phi_i\left(  T_{0i}^\alpha \right) \right] + \sum_{\gamma=1}^p tl_{i\alpha\beta}^\gamma \phi_i\left(T_{0i}^\gamma \right) \\
\Longrightarrow & \left[ \tilde{T}_i^\alpha -t X_i^\alpha, \tilde{\Phi}_i^\beta - t \Psi_i^\beta \right] - \left[ \tilde{T}_i^\beta - t X_i^\beta , \tilde{\Phi}_i^\alpha - t \Psi_i^\alpha \right] - \sum_{\gamma=1}^p \left( \tilde{g}_{i\alpha\beta}^\xi + t l_{i\alpha\beta}^\gamma \right)\left( \tilde{\Phi}_i^\xi - t \Psi_i^\xi \right)=0
\end{align*}
and since $\left( G_{ij}, d_{ij} \right)$ on $U_j$ is translated into $\left( G_{ij} + \left[ d_{ij}, \log h_{jk}\right] , d_{ij} \right)$ on $U_k$, we have
\begin{align*}
&t\left( d_{ij}- d_{ik} + d_{jk} \right)= t\tilde{d}_{ijk}=\tilde{f}_{ij}\tilde{f}_{jk}- \tilde{f}_{ik} \Longrightarrow \left( \tilde{f}_{ij} - t d_{ij} \right)\left( \tilde{f}_{jk} -  t d_{jk} \right) = \tilde{f}_{ik} - t d_{ik}\\
&t \left( G_{ij}+ \left[ d_{ij}, \log h_{jk}\right]- G_{ik} + G_{jk} \right) = t g_{ijk}= \tilde{F}_{ij} \tilde{f}_{ij}\left( \tilde{F}_{jk} \right) \tilde{F}_{ik}^{-1} - 1\\
&\Longrightarrow \left( \tilde{F}_{ij} - t h_{ij} G_{ij} \right)\cdot \left(\tilde{f}_{ij} - t d_{ij} \right)\left(\tilde{F}_{jk}- t h_{jk} G_{jk} \right)\cdot \left(\tilde{F}_{ik}- th_{ik} G_{ik}\right)^{-1} \\
&\,\,\,\,\,\,\,\,\,\,= \left( \tilde{F}_{ij} - t h_{ij} G_{ij}\right)\cdot \left( \tilde{f}_{ij} \left( \tilde{F}_{jk}\right) - t\left[ d_{ij}, h_{jk}\right] - t h_{jk} G_{jk}     \right)\cdot \left( \tilde{F}_{ik}^{-1} + t \frac{G_{ik}}{h_{ik}  } \right)\\
&\,\,\,\,\,\,\,\,\,\,= \tilde{F}_{ij} \tilde{f}_{ij}\left( \tilde{F}_{jk} \right)\tilde{F}_{ik}^{-1} - t h_{ij} G_{ij} h_{jk} h_{ki} - th_{ij}\left[ d_{ij}, h_{jk}\right] h_{ki} - t h_{ij} h_{jk} G_{jk} h_{ki} + th_{ij} h_{jk} G_{ik} h_{ki}\\
&\,\,\,\,\,\,\,\,\,\,=1
\end{align*}
Let $\Phi_{ij}: U_{ij}\times \textnormal{Spec}\left( \tilde{A} \right) \to U_{ij}\times \textnormal{Spec}\left( \tilde{A} \right)$ be the isomorphism corresponding to $\tilde{f}_{ij} - t d_{ij}$. Then $\Phi_{jk}\Phi_{ij}= \Phi_{ik}$. We note that since $\left(\Psi_i, X_i \right)$ on $U_i$ is translated into $\left( \Psi_i - \left[X_i(-) , \log h_{ij}\right] , X_i\right)$ on $U_j$, we have
{\small{\begin{align*}
&-t W_{ij}^\alpha= \sum_{\beta=1}^p r_{0ij}^{\alpha\beta} tX_j - tX_i^\alpha +  \sum_{\beta=1}^p r_{0ij}^{\alpha\beta} \left[ td_{ij}, T_{0j}^\beta \right] + t\sum_{\beta=1}^p v_{ij}'^{\alpha\beta} T_{0j}^\beta\,\,\,\,\,\,\,\textnormal{for some}\,\,\, v_{ij}'^{\alpha\beta}\in \Gamma\left( U_{ij}, \mathcal{O}_X \right) \\
&\Longrightarrow \Phi_{ji}^*\left( \tilde{T}_i^\alpha - t X_i \right) = \sum_{\beta=1}^p \left( \tilde{r}_{ij}^{\alpha\beta} - t\left( v_{ij}'^{\alpha\beta}- \left[ d_{ij}, r_{0ij}^{\alpha \beta}\right] \right) \right) \left( \tilde{T}_j^\beta - t X_j^\beta \right)\\
& tQ_{ij}= \sum_{\beta=1}^p r_{0ij}^{\alpha\beta} t \Psi_j^\beta - \Psi_i^\alpha + \left[ t X_i^\alpha, \log h_{ij}\right] + \left[ T_{0i}^\alpha, t G_{ij} \right] + \sum_{\beta=1}^p r_{0ij}^{\alpha\beta}\left[ t d_{ij}, \phi\left(T_{0j}^\beta\right) \right]  + t \sum_{\beta=1}^p v_{ij}'^{\alpha\beta} \phi_j\left( T_{0j}^\beta \right) \\
& \Longrightarrow \left(\tilde{f}_{ij}- t d_{ij}\right)\left( \sum_{\beta=1}^p \left(\tilde{r}_{ij}^{\alpha\beta}  - t \left( v_{ij}'^{\alpha\beta} - \left[ d_{ij}, r_{0ij}^{\alpha\beta}\right] \right) \right)\left(\tilde{\Phi}_j^\beta - t \Psi_j^\beta\right) \right)- \left(\tilde{\Phi}_i^\alpha - t \Psi_i^\alpha \right) + \left[ \tilde{T}_i^\alpha- t X_i^\alpha, \log \left(\tilde{F}_{ij}- t h_{ij} G_{ij}\right)\right]\\
&= \left( \tilde{f}_{ij} - t d_{ij} \right)\left( \sum_{\beta=1}^p \tilde{r}_{ij}^{\alpha\beta} \tilde{\Phi}_j^\beta - t \sum_{\beta=1}^p r_{0ij}^{\alpha\beta} \Psi_j^\beta - t \sum_{\beta=1}^p v_{ij}'^{\alpha\beta} \phi_j\left( T_{0j}^\beta \right) + t \sum_{\beta=1}^p \left[ d_{ij}, r_{0ij}^{\alpha\beta}\right] \phi_j\left( T_{0j}^\beta \right)            \right) - \tilde{\Phi}_i^\alpha + t \Psi_i^\alpha \\
&\,\,\,\,\,\,\,+ \frac{\tilde{F}_{ij} + t h_{ij} G_{ij}}{\tilde{F}_{ij}^2}\left[ \tilde{T}_i^\alpha - tX_i^\alpha, \tilde{F}_{ij} - t h_{ij} G_{ij}\right] \left( = \left[ \tilde{T}_i^\alpha, \log \tilde{F}_{ij}\right] + t \frac{G_{ij}}{h_{ij}}\left[ T_{0i}^\alpha, h_{ij}\right] - t \frac{1}{h_{ij}}\left[ T_{0i}^\alpha , h_{ij} G_{ij}\right] - t \frac{1}{h_{ij}}\left[ X_i^\alpha, h_{ij}\right]          \right) \\
&= t Q_{ij}^\alpha - t \left[ d_{ij} , \sum_{\beta=1}^p r_{0ij}^{\alpha\beta} \phi_j\left( T_{0j}^\beta \right) \right] - t \sum_{\beta=1}^p r_{0ij}^{\alpha\beta} \Psi_j^\beta - t \sum_{\beta=1}^p v_{ij}'^{\alpha\beta} \phi_j\left( T_{0j}^\beta \right) + t \sum_{\beta=1}^p \left[ d_{ij}, r_{0ij}^{\alpha\beta}\right] \phi_j\left( T_{0j}^\beta \right)   + t \Psi_i^\alpha - t \left[ T_{0i}^\alpha, G_{ij}\right] - t \left[ X_i^\alpha, \log h_{ij} \right] \\
&= 0
\end{align*}}}
Hence $\left\{ \tilde{T}_i^\alpha - t X_i^\alpha \right\},\left\{ \tilde{f}_{ij} - t d_{ij} \right\}, \left\{ \tilde{F}_{ij} - t h_{ij} G_{ij} \right\}$ and $\left\{\tilde{\Phi}_i^\alpha - t \Psi_i^\alpha \right\}$ defines a lifting of $\eta$. 

It remains to prove $(3)$ in Proposition \ref{mt3}. For given $c\left( L, \nabla_L \right)=\left( \left\{ \phi_i \right\}, \left\{  d \log h_{ij}\right\} \right)\in \mathbb{H}^1\left(X, \Omega_X^{1\bullet}  \right)$, we define the map in terms of \v Cech resolution of $T_{\mathcal{F}_0}^\bullet$ and $\mathcal{O}_X^\bullet$ as follows:
\begin{align}\label{cm3}
c\left( L, \nabla_L \right) : \mathbb{H}^1\left(X, T_{\mathcal{F}_0}^\bullet \right)&\to \mathbb{H}^2\left( X, \mathcal{O}_X^\bullet \right) \\
\left( \left\{ \overline{T_i'}\right\}, \left\{ p_{ij} \right\} \right)&\mapsto \left( \left\{ \varphi_i \right\}, \left\{ \sigma_{ij}\right\}, \left\{ - \left[ p_{ij}, \log h_{jk}\right] \right\} \right) \notag
\end{align}
where $\varphi_i\in \Gamma\left(U_i ,\mathscr{H}om_{\mathcal{O}_X}\left( \bigwedge^2 T_{\mathcal{F}_0}, \mathcal{O}_X \right)\right)$ is defined by 
\begin{align*}
\varphi_i: \Gamma\left( U_i , \bigwedge^2 T_{\mathcal{F}_0}  \right) &\to \Gamma\left( U_i, \mathcal{O}_X \right)\\
T_{0i}^\alpha \wedge T_{0i}^\beta  &\mapsto - \left[ T_i'^\alpha, \phi_i\left(T_{0i}^\beta \right) \right]+ \left[ T_i'^\beta\left( T_{0i}^\alpha \right) \right]+ \phi_i\left(c_i\left( T_{0i}^\alpha \wedge T_{0i}^\beta\right) \right)
\end{align*}
where $c_i\in \Gamma\left( U_i, \mathscr{H}om_{\mathcal{O}_X}\left( \bigwedge^2 T_{\mathcal{F}_0}, T_{\mathcal{F}_0} \right)\right)$ is defined by $(\ref{cm1})$, and $\sigma_{ij}\in \Gamma\left(U_{ij}, \mathscr{H}om_{\mathcal{O}_X}\left( T_{\mathcal{F}_0}, \mathcal{O}_X \right) \right)$ is defined by
\begin{align*}
\sigma_{ij}: \Gamma\left( U_{ij}, T_{\mathcal{F}_0} \right) &\to \Gamma\left( U_{ij} \mathcal{O}_X \right)\\
T_{0i}^\alpha &\mapsto - \left[ p_{ij}, \phi_j\left( T_{0i}^\alpha \right) \right] - \left[ T_i'^\alpha, \log h_{ij}\right] - \phi_j\left(b_{ij}\left( T_{0i}^\alpha \right) \right)
\end{align*}
where $b_{ij}\in \Gamma\left( U_{ij}, \mathscr{H}om_{\mathcal{O}_X}\left( T_{\mathcal{F}_0}, T_{\mathcal{F}_0} \right) \right)$ is defined by $(\ref{cm2})$. Then for $\xi=\left(  \left\{ \overline{T_i'} \right\}, \left\{ p_{ij}\right\} \right)$, $c\left( L, \nabla_L \right)\left( \xi \right)=0$ means that there exists $\left( \left\{ \psi_i \right\}, \left\{ \frac{g_{ij}}{h_{ij}} \right\} \right)\in C^0\left( \mathcal{U}, \mathscr{H}om_{\mathcal{O}_X}\left(  T_{\mathcal{F}_0}, \mathcal{O}_X \right) \right) \bigoplus C^1\left( \mathcal{U}, \mathcal{O}_X \right)$ such that $\nabla_0^1\left( \psi_i \right)= \varphi_i$ and $\sum_{\beta=1}^p r_{0ij}^{\alpha\beta} \psi_j^\beta- \psi_i^\alpha+ \left[ T_{0i}^\alpha, \frac{g_{ij}}{h_{ij}}\right]= - \left[ p_{ij}, \phi_j\left(T_{0i}^\alpha \right)\right]- \left[ T_i'^\alpha ,\log h_{ij} \right] - \sum_{\beta=1}^q b_{ij}^{\alpha\beta}\phi_j\left(T_{0j}^\beta \right)$ and $\delta\left(\left\{\frac{g_{ij}}{h_{ij}} \right\} \right)= -\left[ p_{ij}, \log h_{jk}\right]$. Hence $\left( L, \nabla_L \right)$ deforms along a first-order deformation $\xi$ over $k[\epsilon]$. This completes the proof of Proposition \ref{mt3}.

\end{proof}

\begin{proposition}
Let $\left( X, T_{\mathcal{F}_0} \right)$ be a foliated nonsingular projective variety with $T_{\mathcal{F}_0}$ locally free, and $\left( L, \nabla_L \right)$ be a foliated invertible sheaf on $\left( X, T_{\mathcal{F}_0} \right)$. Then $\textnormal{FDef}_{\left( X, T_{\mathcal{F}_0}, L, \nabla_L \right) }$ has a semi-universal formal element in the sense of \cite{Ser06} or a miniversal family in the sense of \cite{Har10}.
\end{proposition}

\begin{proof}
We check Schlessinger's criterion (see \cite{Har10} Theorem 16.2 p.113). Since $\textnormal{FDef}_{\left(X, T_{\mathcal{F}_0}, L, \nabla_L \right)} = \left( X, T_{\mathcal{F}_0}, L, \nabla_L \right)$, so $(\textnormal{H}_0)$ is satisfied. Let $\mathcal{U}=\left\{ U_i \right\}$ be an affine open covering such that $\Gamma\left( U_i, T_{\mathcal{F}_0} \right)$ is generated by $T_{0i}^1,..., T_{0i}^p\in \Gamma\left(U_i, T_X \right)$ such that $T_{0i}^\alpha= \sum_{\beta=1}^p r_{0ij}^{\alpha\beta} T_{0j}^\beta$ and $\left[ T_{0i}^\alpha, T_{0i}^\beta \right]= \sum_{\gamma=1}^p g_{0i\alpha\beta}^\gamma T_{0i}^\gamma$, and $\left( L, \nabla_L \right)$ is given by a system of transition functions $\left\{ h_{ij} \right\}\in C^1\left(\mathcal{U}, \mathcal{O}_X^* \right)$ and $\left\{ \phi_i \right\} \in C^0\left( \mathcal{U}, \mathscr{H}om_{\mathcal{O}_X}\left( T_{\mathcal{F}_0}, \mathcal{O}_X \right) \right)$ which satisfy the cocycle conditions $h_{ij}h_{jk}=h_{ik}$, $\left[T_{0i}^\alpha, \phi_i\left(T_{0i}^\beta\right)   \right]  -\left[ T_{0i}^\beta, \phi_i\left(T_{0i}^\alpha\right) \right] - \phi_i\left(\left[ T_{0i}^\alpha, T_{0i}^\beta\right]\right)=0$ and $\phi_j\left(T_{0i}^\alpha\right)- \phi_i\left(T_{0i}^\alpha\right)+\left[T_{0i}^\alpha, \log h_{ij} \right]=0$.

Let $A'\to A $ in $\bold{Art}$ and $A''\to A$ be a small extension in $\bold{Art}$. Let $\left( \mathcal{X}, T_\mathcal{F}, \mathcal{L}, \nabla_{\mathcal{L}} \right)$ be a deformation of $\left(X, T_{\mathcal{F}_0}, L, \nabla_L \right)$ over $A$, and $\left( \mathcal{X}', T_{\mathcal{F}'},\mathcal{L}', \nabla_{\mathcal{L}'} \right)$ be a deformation of $\left(X, T_{\mathcal{F}_0}, L, \nabla_L \right)$ over $A'$ which induces $\left(\mathcal{X}, T_\mathcal{F}, \mathcal{L}, \nabla_{\mathcal{L}} \right)$, and $\left( \mathcal{X}'', T_{\mathcal{F}''},  \mathcal{L}'',  \nabla_{\mathcal{L}''}  \right)$ be a deformation of $\left(X, T_{\mathcal{F}_0}, L, \nabla_L \right)$ over $A''$ which induces $\left( \mathcal{X}, T_\mathcal{F}, \mathcal{L}, \nabla_{\mathcal{L}}\right)$. We may assume that we have $\theta_i: \left(X\times \textnormal{Spec}(A), T_{\mathcal{F}_i} \right)\to \left( \mathcal{X}|_{U_i}, T_\mathcal{F}|_{U_i}\right)$ such that $\Gamma\left( U_i, T_{\mathcal{F}_i} \right)$ is generated by $T_i^\alpha\in \Gamma\left(U_i, T_X \right)\otimes A$ which induces $T_{0i}^\alpha,\alpha=1,...,p$ and by letting $f_{ij}:\left(\Gamma\left(U_{ij}, \mathcal{O}_X \right)\otimes A, T_{\mathcal{F}_j}\right) \to \left(\Gamma\left( U_{ij}, \mathcal{O}_X \right)\otimes A, T_{\mathcal{F}_i}\right) $ be the ring homomorphism corresponding to $\theta_{ij}:=\theta_j^{-1}\theta_i$, we have $\theta_{ji}^* \left( T_i^\alpha \right)=\sum_{\beta=1}^p r_{ij}^{\alpha\beta} T_j^\beta$ with $r_{ij}^{\alpha\beta}\in \Gamma\left( U_{ij}, \mathcal{O}_X \right)\otimes A$ which induces $r_{0ij}^{\alpha\beta}$, and $\left(\mathcal{L} , \nabla_\mathcal{L}\right)$ is given by a system of transition functions $\{F_{ij}\}$, where $F_{ij}$ is a nowhere zero function on $U_{ij}\times \textnormal{Spec}(A)\subset U_i\times \textnormal{Spec}(A)$, and $\{\Phi_i\}$, where $\Phi_i\in  \textnormal{Hom}_{\Gamma(U_i, \mathcal{O}_X)\otimes A}\left(\Gamma(U_i, T_{\mathcal{F}_i}), \Gamma(U_i, \mathcal{O}_X)\otimes A \right)$ satisfying the cocycle conditions. On the other hand we may assume that we have $\theta_i':\left(X\times \textnormal{Spec}(A'), T_{\mathcal{F}_i'} \right)\to \left(\mathcal{X}'|_{U_i}, T_{\mathcal{F}'}|_{U_i} \right)$ such that $\Gamma\left( U_i, T_{\mathcal{F}_i'} \right)$ is generated by $T_i'^\alpha\in \Gamma\left( U_i, T_X \right)\otimes A'$ which induces $T_i^\alpha,\alpha=1,...,p$, and $f_{ij}': \left(\Gamma\left( U_{ij}, \mathcal{O}_X \right)\otimes A'  , T_{\mathcal{F}_i'} \right)\to \left( \Gamma\left( U_{ij}, \mathcal{O}_X \right)\otimes A' , T_{\mathcal{F}_i'}\right)$ corresponding $\theta_j'^{-1} \theta_i'$ induces $f_{ij}$, and $\theta_{ji}'^*\left( T_i'^\alpha \right)= \sum_{\beta=1}^p r_{ij}'^{\alpha\beta} T_j'^\beta$ such that $r_{ij}'^{\alpha\beta}\in \Gamma\left( U_{ij}, \mathcal{O}_X\right)\otimes A'$ induces $r_{ij}^{\alpha\beta}$, and $\left( \mathcal{L}', \nabla_{\mathcal{L}'}\right)$ is given by a system of transition functions $\left\{ F_{ij}'\right\}$ where $F_{ij}'$ is a nowhere zero function on $U_{ij}\times \textnormal{Spec}(A')\subset U_i\times \textnormal{Spec} (A')$ which induces $F_{ij}$, and $\left\{ \Phi_i'\right\}$ where $\Phi_i'\in  \textnormal{Hom}_{\Gamma\left(U_i, \mathcal{O}_X \right)\otimes A'}\left(\Gamma(U_i, T_{\mathcal{F}_i'}), \Gamma\left(U_i, \mathcal{O}_X\right)\otimes A \right)$ which induces $\Phi_i$, and we may assume similarly for $\left(\mathcal{X}'', T_{\mathcal{F}''}, \mathcal{L}'', \nabla_{\mathcal{L}''} \right)$ (i.e. $\tilde{T}_i''^\alpha$ induces $T_i^\alpha$, $f_{ij}''$ induces $f_{ij}$, $r_{ij}''^{\alpha\beta}$ induces $r_{ij}^{\alpha\beta}$, and $F_{ij}''$ induces $F_{ij}$, and $\Phi_i''$ induces $\Phi_i$). Let $A^*= A'\times_A A''$.  We define $\mathcal{X}^*$ to be the fibered product of sheaves of rings $\mathcal{O}_{\mathcal{X}^*}= \mathcal{O}_{\mathcal{X}'}\times_{\mathcal{O}_{\mathcal{X}}}\mathcal{O}_{\mathcal{X}''}$ which can be described in terms of the covering $\left\{ U_i \right\}$ as follows: $\Gamma\left( U_i, \mathcal{O}_{\mathcal{X}^*}\right)=\Gamma\left(U_i, \mathcal{O}_{\mathcal{X}'}\right)\times_{\Gamma\left(U_i, \mathcal{O}_{\mathcal{X}} \right)} \Gamma\left( U_i, \mathcal{O}_{\mathcal{X}''}\right)\cong \left(\Gamma\left(U_i, \mathcal{O}_X \right)\times A'\right) \times_{\Gamma\left( U_i, \mathcal{O}_X \right)\otimes A} \left(\Gamma\left( U_i, \mathcal{O}_X \right)\otimes A'' \right) =\Gamma\left( U_i, \mathcal{O}_X \right)\otimes_k A^*$ and  $T_{\mathcal{F}_i^*}:=T_{\mathcal{F}_i'}\times_{T_{\mathcal{F}_i}} T_{\mathcal{F}_i''}$ is generated by $T_i^{*\alpha}=\left(T_i'^\alpha, T_i''^\alpha \right)\in \left(\Gamma\left(U_i, T_X\right)\otimes A'\right) \times_{\Gamma\left( U_i, T_X \right)\otimes A}\left(\Gamma\left( U_i, T_X \right)\otimes A'' \right)= \Gamma\left( U_i, T_X \right)\otimes A^*$ and $f_{ij}^*= \left(f_{ij}', f_{ij}'' \right): \left(\Gamma\left( U_{ij}, \mathcal{O}_X \right)\otimes A'\right)\times_{\Gamma\left( U_{ij}, \mathcal{O}_X \right)\otimes A} \Gamma\left(U_{ij}, \mathcal{O}_X \right)\otimes A'' \to \left(\Gamma\left( U_{ij}, \mathcal{O}_X \right)\otimes A'\right)\times_{\Gamma\left( U_{ij}, \mathcal{O}_X \right)\otimes A} \Gamma\left(U_{ij}, \mathcal{O}_X \right)\otimes A'' $ which define $\theta_{ij}^*: U_{ij}\times \textnormal{Spec}(A^*) \to U_{ij}\times \textnormal{Spec}(A^*) $ and $\left(\theta_{ji}^*\right)^*\left(T_i^{*\alpha} \right)= \left(\theta_{ji}', \theta_{ji}'' \right)^*\left( T_i'^\alpha, T_i''^\alpha \right) = \left( \sum_{\beta=1}^p r_{ij}'^{\alpha\beta} T_j^\beta, \sum_{\beta=1}^p r_{ij}''^{\alpha\beta} T_j^\beta  \right)= \sum_{\beta=1}^p \left( r_{ij}'^{\alpha\beta}, r_{ij}''^{\alpha\beta} \right)\left( T_j'^\beta, T_j''^\beta \right)= \sum_{\beta=1}^p \left(r_{ij}'^{\alpha\beta}, r_{ij}''^{\alpha\beta} \right) T_j^{*\beta}$. This data defines a flat foliated deformation $\left(\mathcal{X}^*, T_{\mathcal{F}^*} \right)$ which induces $\left(\mathcal{X}', T_{\mathcal{F}'} \right)$ and $\left(\mathcal{X}'' , T_{\mathcal{F}''} \right)$. On the other hand, we define a $T_{\mathcal{F}^*}$-inverible sheaf $\left(\mathcal{L}^*, \nabla_{\mathcal{L}^*} \right)$ on $\left(\mathcal{X}^*, T_{\mathcal{F}^*} \right)$ which is represented by $\left\{ F_{ij}^*:=\left(F_{ij}', F_{ij}'' \right)\right\}$ where $\left( F_{ij}', F_{ij}''\right)\in \Gamma\left(U_{ij}, \mathcal{O}_X \right)\otimes_k \left(A'\times_A A'' \right)$, and $\left\{ \Phi_i^*:=\left( \Phi_i', \Phi_i'' \right)\right\}$ where 
{\Small{\begin{align*}
&\Phi_i^*:=\left(\Phi_i', \Phi_i'' \right)\\
& \in \left(\textnormal{Hom}_{\Gamma(U_i, \mathcal{O}_X)\otimes A'}\left(\Gamma(U_i, T_{\mathcal{F}_i'}), \Gamma(U_i, \mathcal{O}_X)\otimes A' \right) \right) \times_{\textnormal{Hom}_{\Gamma(U_i, \mathcal{O}_X)\otimes A}\left(\Gamma(U_i, T_{\mathcal{F}_i}), \Gamma(U_i, \mathcal{O}_X)\otimes A \right)} \left(\textnormal{Hom}_{\Gamma(U_i, \mathcal{O}_X)\otimes A''}\left(\Gamma(U_i, T_{\mathcal{F}_i}), \Gamma(U_i, \mathcal{O}_X)\otimes A'' \right) \right)\\
 &= \textnormal{Hom}_{\Gamma\left(U_i, \mathcal{O}_X \right)\otimes \left(A'\times_A A'' \right)}\left( \Gamma\left( U_i, T_{\mathcal{F}_i'}\right)\times_{\Gamma\left( U_i, T_{\mathcal{F}_i}\right)} \Gamma\left(U_i, T_{\mathcal{F}_i''} \right) , \Gamma\left(U_i, \mathcal{O}_X \right)\otimes \left( A' \times_A A'' \right) \right)\\
 & = \textnormal{Hom}_{\Gamma\left( U_i, \mathcal{O}_X \right)\otimes A^*}\left(\Gamma\left( U_i, T_{\mathcal{F}_i'}\times_{T_{\mathcal{F}_i}} T_{\mathcal{F}_i''} \right) , \Gamma\left( U_i, \mathcal{O}_X \right)\otimes A^* \right)
\end{align*}}}
Then since $\left( \left\{ F_{ij}' \right\}, \left\{ \Phi_i' \right\} \right)$ and $\left( \left\{ F_{ij}''\right\}, \left\{ \Phi_i''\right\} \right)$ satisfy the cocycle conditions, we have
{\Small{\begin{align*}
&F_{ij}^* f_{ij}^*\left( F_{jk}^* \right)= \left(F_{ij}', F_{ij}'' \right)\cdot \left( f_{ij}', f_{ij}''\right)\left(F_{jk}', F_{jk}'' \right)= \left(F_{ij}', F_{ij}'' \right)\cdot \left(f_{ij}'\left(F_{jk}' \right), f_{ij}''\left(F_{jk}'' \right) \right)=\left(F_{ik}', F_{ik}'' \right)= F_{ik}^* \\
&\left[T_i^{*\alpha}, \Phi_i^*\left(T_i^{*\beta} \right)   \right] -\left[ T_i^{*\beta}, \Phi_i^* \left( T_i^{*\alpha} \right) \right] - \Phi_i^*\left( \left[ T_i^{*\alpha}, T_i^{* \beta} \right] \right)\\
&=\left[ \left(T_i'^{*\alpha}, T_i''^{ * \alpha} \right), \left( \Phi_i'\left( T_i'^\beta\right), \Phi_i''\left( T_i''^\beta \right) \right)     \right] - \left[ \left(T_i'^{*\beta}, T_i''^{ * \beta} \right), \left( \Phi_i'\left( T_i'^\alpha\right), \Phi_i''\left( T_i''^\alpha \right) \right)     \right]  - \left(\Phi_i'^*, \Phi_i''^*\right)\left(\left[\left(T_i'^{\alpha}, T_i''^{\alpha} \right), \left(T_i'^\beta, T_i''^{\beta} \right)   \right] \right)=0\\
&f_{ij}^*\left(\Phi_j^*\left(\theta_{ji}^*\left(T_i^{*\alpha}\right) \right)\right)- \Phi_i^*\left( T_i^{*\alpha} \right) + \left[ T_i^{*\alpha}, \log F_{ij}^*\right]\\
&=\left( f_{ij}', f_{ij}'' \right)\left( \left(\Phi_j', \Phi_j'' \right) \left(\theta_{ji}', \theta_{ji}'' \right)^*\left(T_i'^\alpha, T_i''^\alpha \right) \right) - \left( \Phi_i', \Phi_i'' \right)\left(T_i'^\alpha, T_i''^\alpha \right) - \frac{1}{\left( F_{ij}', F_{ij}''\right)}\left[ \left( T_i'^\alpha, T_i''^\alpha \right), \left(F_{ij}'  , F_{ij}'' \right)   \right]=0
\end{align*}}}
This implies that $\left( \left\{ F_{ij}^* \right\}, \left\{ \Phi_i^* \right\} \right)$ satisfies the cocycle conditions and induces $\left(\left\{ F_{ij}' \right\}, \left\{ \Phi_i\right\} \right)$ and $\left( \left\{ F_{ij}''\right\},  \left\{ \Phi_i'' \right\} \right)$, so $(\textnormal{H}_1)$ is satisfied. $(\textnormal{H}_3)$ follows from Proposition \ref{mt3}. It remains to show that $(\textnormal{H}_2)$. Let $A=k$ and $A''= k[\epsilon]$. Let $\left(\mathcal{X}^*, T_{\mathcal{F}^*}, \mathcal{L}^*, \nabla_{\mathcal{L}^*} \right)$ as above. Let $\left( \mathcal{W} , T_\mathcal{G}, \mathcal{M}, \nabla_{\mathcal{M}} \right)$ be another deformation of $\left( X , T_{\mathcal{F}_0} , L, \nabla_L \right)$ over $A^*$ which induces $\left(\mathcal{X}', T_{\mathcal{F}'} \right)$ and $\left( \mathcal{X}'', T_{\mathcal{F}''} \right)$. We may assume that the underlying scheme and the invertible sheaf $\left(\mathcal{W}, \mathcal{M}\right)= \left(\mathcal{X}^*, \mathcal{L}^*\right)$ (see \cite{Ser06} p.66-67, p.148). So in terms of the open covering $\left\{ U_i \right\}$, $\mathcal{W}=\mathcal{X}^*$ can be described as $\theta_i^*: U_i\times \textnormal{Spec}(A^*) \to \mathcal{W}|_{U_i}$ which induces $\theta_i'$ and $\theta_i''$, and so $\theta_i^*$ corresponds to $\Gamma\left(U_i, \mathcal{O}_\mathcal{W}\right)\cong \Gamma\left( U_i, \mathcal{O}_X\right)\otimes A^* =  \left(\Gamma\left( U_i, \mathcal{O}_X\right)\otimes A' \right)\times_{\Gamma\left( U_i, \mathcal{O}_X \right)\otimes A  }\left( \Gamma\left(U_i, \mathcal{O}_X \right)\otimes A''\right)$ with $\left( f_{ij}', f_{ij}'' \right):\Gamma\left(U_{ij}, \mathcal{O}_X \right)\otimes A^*\to \Gamma\left( U_{ij}, \mathcal{O}_X \right)\otimes A^*$ satisfying cocycle condition. Let $T_{\mathcal{G}_i}= \theta_i^* \left(T_{\mathcal{G}}|_{U_i}\right)$ be the induced foliation from $T_{\mathcal{G}}$. Then $\Gamma\left( U_i, T_{\mathcal{G}_i} \right)$ induces $\Gamma\left(U_i, T_{\mathcal{F}_i'}\right)$ and $\Gamma\left( U_i, T_{\mathcal{F}_i''}\right)$, i.e. there is a commutative diagram
\begin{center}
$\begin{CD}
\Gamma\left( U_i , T_{\mathcal{G}_i} \right)\subset \Gamma\left( U_i, T_X\right)\otimes A^* @>>> \Gamma\left( U_i, T_{\mathcal{F}_i''}\right)\subset \Gamma\left( U_i, T_X\right)\otimes k[\epsilon]\\
@VVV @VVV\\
\Gamma\left( U_i, T_{\mathcal{F}_i'}\right)\otimes A \subset \Gamma\left( U_i, T_X\right)\otimes A' @>>> \Gamma\left( U_i, T_{\mathcal{F}_0}\right)
\end{CD}$
\end{center}
This induces $\Gamma\left( U_i, T_{\mathcal{G}_i} \right)\to \Gamma\left( U_i, T_{\mathcal{F}_i'} \right)\times_{\Gamma\left( U_i, T_{\mathcal{F}_0}\right)}\left( U_i, T_{\mathcal{F}_i''} \right)$ which is an isomorphism since they are free, so that flat over $A^*$ and induces the identity $\Gamma\left( U_i, T_{\mathcal{F}_0} \right)$. Hence we may assume that $T_\mathcal{G}= T_{\mathcal{F}^*}$. On the other hand, let $\left(\mathcal{M}, \nabla_\mathcal{M}\right)$ be represented by $\left( \left\{F_{ij}^*\right\}, \left\{ \Psi_i \right\} \right)$ with $F_{ij}^*=\left( F_{ij}', F_{ij}''\right) \in \Gamma\left( U_{ij}, \mathcal{O}_X \right)\otimes A^*$ and $\Psi_i \in  \textnormal{Hom}_{\Gamma(U_i, \mathcal{O}_X)\otimes A^*}\left(\Gamma(U_i, T_{\mathcal{F}_i^*}), \Gamma(U_i, \mathcal{O}_X)\otimes A^* \right)$ satisfying the cocycle condition. Since $\Psi_i$ induces $\Phi_i'$ and $\Phi_i''$, we see that $\Psi_i= \Phi_i^*$. This shows $(\textnormal{H}_2)$.

\end{proof}

We have a natural forgetful morphism of functors of Artin rings
\begin{align*}
\Phi: \textnormal{FDef}_{\left(X, T_{\mathcal{F}_0},L, \nabla_L \right)}\to \textnormal{FDef}_{\left( X, T_{\mathcal{F}_0}\right)}
\end{align*}
where $\textnormal{FDef}_{\left( X, T_{\mathcal{F}_0} \right)}$ is the functor of Artin rings of flat foliated deformations of $\left(X, T_{\mathcal{F}_0} \right)$ in terms of tangent sheaves (see Part II). The differential and the obstruction map of this morphism are described as follows. We note that we have the long exact sequence associated to the foliated Atiyah extension $0\to \mathcal{O}_X^\bullet \to \mathcal{E}_L^\bullet \to T_{\mathcal{F}_0}^\bullet \to 0$ of $\left(L, \nabla_L\right)$ on $(X, T_{\mathcal{F}_0})$:
\begin{align}\label{es1}
\cdots \to \mathbb{H}^1\left(X, \mathcal{O}_X^\bullet \right) \to \mathbb{H}^1\left( X,  \mathcal{E}_L^\bullet \right) \to \mathbb{H}^1\left( X, T_{\mathcal{F}_0}^\bullet \right)  \to \mathbb{H}^2\left( X, \mathcal{O}_X^\bullet \right) \to H^2\left( X, \mathcal{E}_L^\bullet \right) \to H^2\left( X, T_{\mathcal{F}_0}^\bullet \right) \to \cdots
\end{align}
\begin{proposition}
In the situation of \textnormal{Theorem \ref{mt3}}
\begin{enumerate}
\item The map $\mathbb{H}^1\left( X, \mathcal{E}_L^\bullet \right)\to \mathbb{H}^1\left( X, T_{\mathcal{F}_0}^\bullet \right)$ in $(\ref{es1})$  induces a morphism of first-order deformations
\begin{align*}
\textnormal{FDef}_{\left(X, T_{\mathcal{F}_0}, L, \nabla_L \right)}\left( k[\epsilon] \right) \cong \mathbb{H}^1\left( X, \mathcal{E}_L^\bullet \right) \to \textnormal{FDef}_{\left( X, T_{\mathcal{F}_0}\right)}\left( k[\epsilon] \right) \cong \mathbb{H}^1\left( X, T_{\mathcal{F}_0}^\bullet \right)
\end{align*}
\item The map $\mathbb{H}^2\left( X, \mathcal{E}_L^\bullet \right) \to \mathbb{H}^2\left(X, T_{\mathcal{F}_0}^\bullet  \right)$ in $(\ref{es1})$ defines an obstruction map for the functor $\Phi$
\item If $\mathbb{H}^2\left(X, \mathcal{O}_X^\bullet \right)=0$, then the morphism $\Phi$ is smooth.
\end{enumerate}

\end{proposition}

\begin{remark}
The map $c(L, \nabla_L):\mathbb{H}^1\left(X,  T_{\mathcal{F}_0}^{\bullet} \right)\to \mathbb{H}^2\left( X, \mathcal{O}_X^\bullet \right)$ in \textnormal{Proposition \ref{mt3}} is actually induced from $(\ref{es1})$. Hence $c(L, \nabla_L)(\kappa(\xi))=0$ where $\kappa(\xi)\in \mathbb{H}^1\left(X, T_{\mathcal{F}_0}^\bullet \right)$ if and only if $\kappa(\xi)$ is in the image of $\mathbb{H}^1\left(X, \mathcal{E}_L^\bullet \right)$ if and only if there is a first-order deformation of $(L, \nabla_L)$ along $\xi$.
\end{remark}

\begin{example}
Let us consider the Jouanolou foliation $T_{\mathcal{F}_0}\cong \mathcal{O}_{\mathbb{P}_\mathbb{C}^2}(-1)$ of degree $2$ on $\mathbb{P}_\mathbb{C}^2$ defined by $\xi_1^2\frac{\partial}{\partial \xi_0}+ \xi_2^2\frac{\partial}{\partial \xi_1}+ \xi_0^2\frac{\partial}{\partial \xi_2}$ as in \textnormal{Example \ref{es2}}. We keep the notations in \textnormal{Example \ref{es2}}. Let us consider the foliated invertible sheaf $\left( \mathcal{O}_{\mathbb{P}_\mathbb{C}^2}(1), \nabla_{\mathcal{O}_{\mathbb{P}_\mathbb{C}^2}(1)} \right)$ on $\left( \mathbb{P}_\mathbb{C}^2, T_{\mathcal{F}_0} \right)$ defined by $\left\{ \phi_0, \phi_1, \phi_2\right\} \in C^0\left( \mathcal{U}, \mathscr{H}om_{\mathcal{O}_{\mathbb{P}_\mathbb{C}^2}}\left( T_{\mathcal{F}_0}, \mathcal{O}_{\mathbb{P}_\mathbb{C}^2} \right) \right)$ with $\phi_0(T_0)= - X_1^2$ on $U_0$, $\phi_1(T_1)= - Y_2^2$ on $U_1$, and $\phi_2(T_2)= - Z_0^2$ on $U_2$, and $\left\{ f_{01}= X_1, f_{02}= X_2, f_{12}= Y_2\right\}\in C^1\left( \mathcal{U}, \mathcal{O}_{\mathbb{P}_\mathbb{C}^2}^* \right)$ as in \textnormal{Example \ref{es2}}. Let us consider simultaneous deformations of $\left( \mathbb{P}_{\mathbb{C}}^2 , T_{\mathcal{F}_0}, \mathcal{O}_{\mathbb{P}_\mathbb{C}^2}(1), \nabla_{\mathcal{O}_{\mathbb{P}_\mathbb{C}^2}(1)} \right)$. From the foliated Atiyah extension $0\to \mathcal{O}_{\mathbb{P}_\mathbb{C}^2}^\bullet \to \mathcal{E}_{\mathcal{O}_{\mathbb{P}_\mathbb{C}^2}(1)}^\bullet \to T_{\mathcal{F}_0}^\bullet\to 0 $, we have the long exact sequence 
{\small{\begin{align*}
0\to \mathbb{H}^0\left( \mathbb{P}_\mathbb{C}^2, \mathcal{O}_{\mathbb{P}_\mathbb{C}^2}^\bullet \right)\to \mathbb{H}^0\left( \mathbb{P}_\mathbb{C}^2, \mathcal{E}_{\mathcal{O}_{\mathbb{P}_\mathbb{C}^2}(1)}^\bullet \right) \to \mathbb{H}^0\left( \mathbb{P}_\mathbb{C}^2, T_{\mathcal{F}_0}^\bullet \right)\to \mathbb{H}^1\left( \mathbb{P}_\mathbb{C}^2, \mathcal{O}_{\mathbb{P}_\mathbb{C}^2}^\bullet \right)\to \mathbb{H}^1\left( \mathbb{P}_\mathbb{C}^2, \mathcal{E}_{\mathcal{O}_{\mathbb{P}_\mathbb{C}^2}(1)}^\bullet \right)\to \mathbb{H}^1\left( \mathbb{P}_\mathbb{C}^2, T_{\mathcal{F}_0}^\bullet \right)\to \mathbb{H}^2\left( \mathbb{P}_\mathbb{C}^2, \mathcal{O}_{\mathbb{P}_\mathbb{C}^2}^\bullet \right)\to \cdots
\end{align*}}}
We note that from $\mathcal{O}_{\mathbb{P}_\mathbb{C}^2}^\bullet : \mathcal{O}_{\mathbb{P}_\mathbb{C}^2}\xrightarrow{\nabla_0^0} \mathscr{H}om_{\mathcal{O}_{\mathbb{P}_\mathbb{C}^2}}\left( T_{\mathcal{F}_0}, \mathcal{O}_{\mathbb{P}_\mathbb{C}^2} \right) \cong \mathcal{O}_{\mathbb{P}_\mathbb{C}^2}(1)\to 0$, we see that $\mathbb{H}^0\left(\mathbb{P}_\mathbb{C}^2, \mathcal{O}_{\mathbb{P}_\mathbb{C}^2}^\bullet \right)= H^0\left( \mathbb{P}_\mathbb{C}^2, \mathcal{O}_{\mathbb{P}_\mathbb{C}^2} \right)\cong \mathbb{C}$ and $\mathbb{H}^1\left( \mathbb{P}_\mathbb{C}^2, \mathcal{O}_{\mathbb{P}_\mathbb{C}^2}^\bullet \right)= H^0\left( \mathbb{P}_\mathbb{C}^2, \mathcal{O}_{\mathbb{P}_\mathbb{C}^2}(1) \right)\cong \mathbb{C}^3$ and $\mathbb{H}^i\left( \mathbb{P}_\mathbb{C}^2, \mathcal{O}_{\mathbb{P}_\mathbb{C}^2}^\bullet \right)=0$ for $i\geq 2$. On the other hand, from \textnormal{Part IV-2}, we have $\mathbb{H}^0\left( \mathbb{P}_\mathbb{C}^2, T_{\mathcal{F}_0}^\bullet \right)=0$ and $\mathbb{H}^1\left( \mathbb{P}_\mathbb{C}^2, T_{\mathcal{F}_0}^\bullet \right)\cong \mathbb{C}^6$ and $\mathbb{H}^i\left( \mathbb{P}_\mathbb{C}^2, T_{\mathcal{F}_0}^\bullet \right)=0$ for $i\geq 2$. Then the above exact sequence implies that $\mathbb{H}^0\left( \mathbb{P}_\mathbb{C}^2, \mathcal{E}_{\mathcal{O}_{\mathbb{P}_\mathbb{C}^2}(1)}^\bullet \right)\cong \mathbb{C}$ and $\mathbb{H}^1\left( \mathbb{P}_\mathbb{C}^2, \mathcal{E}_{\mathcal{O}_{\mathbb{P}_\mathbb{C}^2}(1)}^\bullet \right)\cong \mathbb{C}^9$ and $\mathbb{H}^i\left( \mathbb{P}_\mathbb{C}^2, \mathcal{E}_{\mathcal{O}_{\mathbb{P}_\mathbb{C}^2}(1)}^\bullet \right)=0$ for $i\geq 2$. In particular $\textnormal{FDef}_{\left( X, T_{\mathcal{F}_0}, \mathcal{O}_{\mathbb{P}_\mathbb{C}^2}(1), \nabla_{\mathcal{O}_{\mathbb{P}_\mathbb{C}^2}(1)} \right)}$ is unobstructed, and $\mathbb{H}^1\left( \mathbb{P}_\mathbb{C}^2, \mathcal{E}_{\mathcal{O}_{\mathbb{P}_\mathbb{C}^2}(1)}^\bullet \right)\to \mathbb{H}^1\left( \mathbb{P}_\mathbb{C}^2, T_{\mathcal{F}_0} \right)$ is surjective, so that $\left( \mathcal{O}_{\mathbb{P}_\mathbb{C}^2}(1), \nabla_{\mathcal{O}_{\mathbb{P}_\mathbb{C}^2}(1)} \right)$ deforms along the whole $\mathbb{H}^1\left( \mathbb{P}_\mathbb{C}^2, T_{\mathcal{F}_0}^\bullet \right)$. However we will directly describe $\mathbb{H}^i\left( \mathbb{P}_\mathbb{C}^2, \mathcal{E}_{\mathcal{O}_{\mathbb{P}_\mathbb{C}^2}(1)}^\bullet \right)$ by using the definition of $\mathcal{E}_{\mathcal{O}_{\mathbb{P}_\mathbb{C}^2}(1)}^\bullet$ without assuming the computations of $\mathbb{H}^i\left( \mathbb{P}_\mathbb{C}^2, T_{\mathcal{F}_0}^\bullet \right)$ given in \textnormal{Part VI}. We will compute the cohomology groups of $\mathcal{E}_{\mathcal{O}_{\mathbb{P}_\mathbb{C}^2}(1)}^\bullet: \mathcal{E}_{\mathcal{O}_{\mathbb{P}_\mathbb{C}^2}(1)}\to \frac{\mathcal{E}_{\mathcal{O}_{\mathbb{P}_\mathbb{C}^2}(1)}^1 }{ \mathcal{G}_{\mathcal{O}_{\mathbb{P}_\mathbb{C}^2}(1)}^1 }\to 0$. From the exact sequence $0\to \mathcal{O}_{\mathbb{P}_\mathbb{C}^2}\to \mathcal{E}_{\mathcal{O}_{\mathbb{P}_\mathbb{C}^2}(1)}\to T_{\mathbb{P}_\mathbb{C}^2}\to 0$, we see that $\mathbb{H}^i\left( \mathbb{P}_\mathbb{C}^2, \mathcal{E}_{\mathcal{O}_{\mathbb{P}_\mathbb{C}^2}(1)} \right)=0$ for $i\geq 1$, and from the exact sequence $0\to \mathscr{H}om_{\mathcal{O}_{\mathbb{P}_\mathbb{C}^2}} \left(T_{\mathcal{F}_0}, \mathcal{O}_{\mathbb{P}_\mathbb{C}^2} \right) \cong \mathcal{O}_{\mathbb{P}_\mathbb{C}^2}(1)\to  \frac{\mathcal{E}_{\mathcal{O}_{\mathbb{P}_\mathbb{C}^2}(1)}^1 }{ \mathcal{G}_{\mathcal{O}_{\mathbb{P}_\mathbb{C}^2}(1)}^1 } \to \mathscr{H}om_{\mathcal{O}_{\mathbb{P}_\mathbb{C}^2}} \left( T_{\mathcal{F}_0}, \frac{ T_{\mathbb{P}_\mathbb{C}^2}}{T_{\mathcal{F}_0}} \right)\cong \frac{T_{\mathbb{P}_\mathbb{C}^2}}{T_{\mathcal{F}_0}}(1)\to 0 $, we see that $\mathbb{H}^i\left( \mathbb{P}_\mathbb{C}^2, \frac{\mathcal{E}_{\mathcal{O}_{\mathbb{P}_\mathbb{C}^2}(1)}^1 }{ \mathcal{G}_{\mathcal{O}_{\mathbb{P}_\mathbb{C}^2}(1)}^1 } \right)= 0 $ for $i \geq 1$ since $H^i\left( \mathbb{P}_\mathbb{C}^2, \frac{T_{\mathbb{P}_\mathbb{C}^2} }{ T_{\mathcal{F}_0}}(1) \right)=0$ for $i\geq 1$ by using the exact sequence $0\to T_{\mathcal{F}_0}\cong \mathcal{O}_{\mathbb{P}_\mathbb{C}^2}(-1) \to T_{\mathbb{P}_\mathbb{C}^2}\to \frac{T_{\mathbb{P}_\mathbb{C}^2}}{T_{\mathcal{F}_0}}\to 0$. Hence we can compute $\mathbb{H}^i\left( \mathbb{P}_\mathbb{C}^2,  \mathcal{E}_{\mathcal{O}_{\mathbb{P}_\mathbb{C}^2}(1)}^\bullet  \right)$ by the following complex
\begin{align*}
H^0\left( \mathbb{P}_\mathbb{C}^2 , \mathcal{E}_{\mathcal{O}_{\mathbb{P}_\mathbb{C}^2}(1)} \right) \xrightarrow{d_{\mathcal{O}_{\mathbb{P}_\mathbb{C}^2}(1)}^0} H^0\left( \mathbb{P}_\mathbb{C}^2, \frac{\mathcal{E}_{\mathcal{O}_{\mathbb{P}_\mathbb{C}^2}(1)}^1 }{ \mathcal{G}_{\mathcal{O}_{\mathbb{P}_\mathbb{C}^2}(1)}^1 } \right) \to 0 
\end{align*}
In particular, $\mathbb{H}^i\left( \mathbb{P}_\mathbb{C}^2, \mathcal{E}_{\mathcal{O}_{\mathbb{P}_\mathbb{C}^2}(1)}^\bullet  \right)=0$ for $i\geq 2$. From \textnormal{Part IV-2}, $H^0\left( \mathbb{P}_\mathbb{C}^2, \mathcal{E}_{\mathcal{O}_{\mathbb{P}_\mathbb{C}^2}(1)} \right)$ on $U_0$ is given by
\begin{align}\label{es7}
&H^0\left( \mathbb{P}_\mathbb{C}^2, \mathcal{E}_{\mathcal{O}_{\mathbb{P}_\mathbb{C}^2}(1)} \right)\\
&=\left\{ a- b_7X_1- b_8 X_2, \left( b_1 + b_2 X_1 + b_3 X_2 + b_7 X_1^2 + b_8 X_1X_2 \right) \frac{\partial}{\partial X_1} + \left( b_4 + b_5 X_1 + b_6 X_2 + b_7 X_1X_2 + b_8 X_2^2 \right)\frac{\partial}{\partial X_2}   \right\} \notag
\end{align}
where $a,b_1,...,b_8\in \mathbb{C}$.

Next we will explicitly describe $H^0\left( \mathbb{P}_\mathbb{C}^2, \frac{\mathcal{E}_{\mathcal{O}_{\mathbb{P}_\mathbb{C}^2}(1)}^1}{\mathcal{G}_{\mathcal{O}_{\mathbb{P}_\mathbb{C}^2}(1)}^1} \right)$ on $U_0$. Since $\mathcal{G}_{\mathcal{O}_{\mathbb{P}_\mathbb{C}^2}(1)}^1\cong \mathscr{H}om_{\mathcal{O}_{\mathbb{P}_\mathbb{C}^2}}\left( T_{\mathcal{F}_0}, T_{\mathcal{F}_0} \right)\cong  \mathcal{O}_{\mathbb{P}_\mathbb{C}^2}$, we have the exact sequence
\begin{align}\label{es6}
0\to H^0\left( \mathbb{P}_\mathbb{C}^2, \mathcal{G}_{\mathcal{O}_{\mathbb{P}_\mathbb{C}^2}(1)}^1 \right)\cong \mathbb{C} \to H^0\left( \mathbb{P}_\mathbb{C}^2, \mathcal{E}_{\mathcal{O}_{\mathbb{P}_\mathbb{C}^2}(1)}^1  \right)\to H^0\left( \mathbb{P}_\mathbb{C}^2, \frac{\mathcal{E}_{\mathcal{O}_{\mathbb{P}_\mathbb{C}^2}(1)}^1 }{ \mathcal{G}_{\mathcal{O}_{\mathbb{P}_\mathbb{C}^2}(1)}^1 }\right) \to 0
\end{align}
We note that $H^0\left( \mathbb{P}_\mathbb{C}^2, \mathcal{G}_{\mathcal{O}_{\mathbb{P}_\mathbb{C}^2}(1)}^1 \right)\cong H^0\left(\mathbb{P}_\mathbb{C}^2 , \mathcal{O}_{\mathbb{P}_\mathbb{C}^2} \right)\cong \mathbb{C}$ is generated by $\left( \varphi_0, \psi \right)\in \Gamma\left( U_0, \mathscr{H}om_{\mathcal{O}_{\mathbb{P}_\mathbb{C}^2}}\left(T_{\mathcal{F}_0}, \mathcal{O}_{\mathbb{P}_\mathbb{C}^2} \right)  \right) \bigoplus $ $\Gamma\left( U_0, \mathscr{H}om_{\mathcal{O}_{\mathbb{P}_\mathbb{C}^2}}\left( T_{\mathcal{F}_0}, T_{\mathcal{F}_0} \right) \right)$ on $U_0$ where 
\begin{align}\label{es3}
\varphi_0(T_0)= - X_1^2,\,\,\,\,\,\,\,\,\psi\left( T_0 \right)= T_0= \left(X_2^2 - X_1^3 \right)\frac{\partial}{\partial X_1} + \left(1- X_1^2 X_2 \right) \frac{\partial}{\partial X_2}
\end{align}
 On the other hand, let us explicitly describe $H^0\left( \mathbb{P}_\mathbb{C}^2, \mathcal{E}_{\mathcal{O}_{\mathbb{P}_\mathbb{C}^2}(1)}^1  \right)$ on $U_0$. First we note that from \textnormal{Part IV-2}, $H^0\left( \mathbb{P}_\mathbb{C}^2, T_{\mathbb{P}_\mathbb{C}^2}(1) \right)$ on $U_0$ is given by
\begin{align} 
&\left( t_1+ t_2 X_2+ t_3 X_1+ t_4 X_2^2+ t_5 X_1X_2+ t_6 X_1^2+ t_7 X_1X_2^2+ t_8 X_1^2 X_2+ t_9 X_1^3 \right)\frac{\partial}{\partial X_1}\\
&+ \left( t_{10} + t_{11}X_2+ t_{12}X_1+ t_{13} X_2^2 + t_{14}X_1X_2+ t_{15}X_1^2+ t_7 X_2^3+ t_8 X_1X_2^2+ t_9 X_1^2 X_2 \right) \frac{\partial}{\partial X_2} \notag
\end{align}
where $t_1,..., t_{15}\in \mathbb{C}$. Let $\left( \varphi_0, \psi \right)\in H^0\left( \mathbb{P}_\mathbb{C}^2,  \mathcal{E}_{\mathcal{O}_{\mathbb{P}_\mathbb{C}^2}(1)}^1 \right)$ on $U_0$, where $\varphi_0\in \Gamma\left(U_0, \mathscr{H}om_{\mathcal{O}_{\mathbb{P}_\mathbb{C}^2}}\left( T_{\mathcal{F}_0}, \mathcal{O}_{\mathbb{P}_\mathbb{C}^2} \right) \right)$ and $\psi\in \Gamma\left(U_0, \mathscr{H}om_{\mathcal{O}_{\mathbb{P}_\mathbb{C}^2}}\left(T_{\mathcal{F}_0}, T_X \right) \right)$ are given by
\begin{align*}
\varphi_0(T_0)&=\sum_{i,j\geq 0} c_{ij} X_1^i X_2^j\\
\psi(T_0)&=\left( t_1+ t_2 X_2+ t_3 X_1+ t_4 X_2^2+ t_5 X_1X_2+ t_6 X_1^2+ t_7 X_1X_2^2+ t_8 X_1^2 X_2+ t_9 X_1^3 \right)\frac{\partial}{\partial X_1}\\
&+ \left( t_{10} + t_{11}X_2+ t_{12}X_1+ t_{13} X_2^2 + t_{14}X_1X_2+ t_{15}X_1^2+ t_7 X_2^3+ t_8 X_1X_2^2+ t_9 X_1^2 X_2 \right) \frac{\partial}{\partial X_2}
\end{align*}
We note that $(\varphi_0,\psi)$ on $U_0$ is transformed into $\left(\varphi_1, \psi \right)$ such that since $T_1= Y_0 T_0$, we have
{\small{\begin{align*}
\varphi_1\left( T_1\right)&= \varphi_0\left( T_1\right) -\left[ \psi \left(T_1\right), \log X_1\right] \\
&= \sum_{i,j\geq 0} c_{ij} Y_0^{-i-j+1} Y_2^j - Y_0^2 \left( t_1+ t_2 \frac{Y_2}{Y_0}+ t_{12}\frac{1}{Y_0}+ t_4 \frac{Y_2^2}{Y_0^2}+ t_5 \frac{Y_2}{Y_0^2} + t_6 \frac{1}{Y_0^2} + t_7 \frac{Y_2^2}{Y_0^3}+ t_8 \frac{Y_2}{Y_0^3}+ t_9 \frac{1}{Y_0^3} \right)\\
&=\sum_{i,j\geq 0} c_{ij} \frac{Y_0Y_2^j}{Y_0^{i+j}} - t_7 \frac{Y_2^2}{Y_0} - t_8 \frac{Y_2}{Y_0} - t_9 \frac{1}{Y_0} + \cdots = c_{00} Y_0+ c_{01} Y_2 + c_{10} + (c_{20}- t_9) \frac{1}{Y_0} + (c_{11} - t_8) \frac{Y_2}{Y_0} + ( c_{02} - t_7)\frac{Y_2^2}{Y_0}+ \cdots
\end{align*}}}
which should be holomorphic, so that $c_{20}= t_9, c_{11}= t_8, c_{02}= t_7$ and $c_{ij}=0$ for $i+j\geq 3$. This implies that any element $(\varphi_0, \psi) \in H^0\left( \mathbb{P}_\mathbb{C}^2, \mathcal{E}_{\mathcal{O}_{\mathbb{P}_\mathbb{C}^2}(1)}^1 \right)$ on $U_0$ is given by 
\begin{align}
\varphi_0(T_0)&=c_{00} + c_{01} X_2 + c_{10} X_1+ t_9 X_1^2 + t_8 X_1X_2 + t_7 X_2^2 \\
\psi(T_0)&= \left( t_1+ t_2 X_2+ t_3 X_1+ t_4 X_2^2+ t_5 X_1X_2+ t_6 X_1^2+ t_7 X_1X_2^2+ t_8 X_1^2 X_2+ t_9 X_1^3 \right)\frac{\partial}{\partial X_1}\label{es5} \\
&+ \left( t_{10} + t_{11}X_2+ t_{12}X_1+ t_{13} X_2^2 + t_{14}X_1X_2+ t_{15}X_1^2+ t_7 X_2^3+ t_8 X_1X_2^2+ t_9 X_1^2 X_2 \right) \frac{\partial}{\partial X_2} \notag
\end{align} 
where $c_{00}, c_{01}, c_{10}, t_1,..., t_{15}\in \mathbb{C}$. Then we see from $(\ref{es6}), (\ref{es3})$ and $(\ref{es5})$ that $H^0\left( \mathbb{P}_\mathbb{C}^2, \frac{\mathcal{E}_{\mathcal{O}_{\mathbb{P}_\mathbb{C}^2}(1)}^1}{\mathcal{G}_{\mathcal{O}_{\mathbb{P}_\mathbb{C}^2}(1)}^1} \right)$ on $U_0$ is given by
\begin{align} \label{es8}
\varphi_0\left( T_0\right)=& c_{00}+ c_{01} X_2 +  c_{10} X_1 + t_8 X_1 X_2 + t_7 X_2^2\\
\psi\left( T_0 \right)=&\left( t_1+ t_2 X_2+ t_3 X_1+ t_4 X_2^2+ t_5 X_1X_2+ t_6 X_1^2+ t_7 X_1X_2^2+ t_8 X_1^2 X_2 \right)\frac{\partial}{\partial X_1} \notag \\
&+ \left( t_{10} + t_{11}X_2+ t_{12}X_1+ t_{13} X_2^2 + t_{14}X_1X_2+ t_{15}X_1^2+ t_7 X_2^3+ t_8 X_1X_2^2 \right) \frac{\partial}{\partial X_2} \notag
\end{align} 
where $c_{00}, c_{01}, c_{10}, t_1,..., t_8, t_{10},..., t_{15}\in \mathbb{C}$. Now we compute $H^0\left( \mathbb{P}_\mathbb{C}^2 , \mathcal{E}_{\mathcal{O}_{\mathbb{P}_\mathbb{C}^2}(1)} \right) \xrightarrow{d_{\mathcal{O}_{\mathbb{P}_\mathbb{C}^2}(1)}^0} H^0\left( \mathbb{P}_\mathbb{C}^2, \frac{\mathcal{E}_{\mathcal{O}_{\mathbb{P}_\mathbb{C}^2}(1)}^1 }{ \mathcal{G}_{\mathcal{O}_{\mathbb{P}_\mathbb{C}^2}(1)}^1} \right)$ on $U_0$. The image of an element in $H^0\left( \mathbb{P}_\mathbb{C}^2, \mathcal{E}_{\mathcal{O}_{\mathbb{P}_\mathbb{C}^2}(1)} \right)$ given by $(\ref{es7})$ under $d_{\mathcal{O}_{\mathbb{P}_\mathbb{C}^2}(1)}^0$ is the class of $(\varphi_0, \psi)$, where
{\small{\begin{align*}
\varphi_0(T_0)= &\left[ \left(X_2^2 - X_1^3 \right)\frac{\partial}{\partial X_1} + \left(1- X_1^2 X_2 \right) \frac{\partial}{\partial X_2}, a- b_7 X_1 - b_8 X_2\right] \\
&+ \left[ \left( b_1 + b_2 X_1 + b_3 X_2 + b_7 X_1^2 + b_8 X_1X_2 \right) \frac{\partial}{\partial X_1} + \left( b_4 + b_5 X_1 + b_6 X_2 + b_7 X_1X_2 + b_8 X_2^2 \right)\frac{\partial}{\partial X_2} , - X_1^2 \right]\\
&=  - b_7 X_2^2 -b_7 X_1^3- b_8 - b_8 X_1^2 X_2 - 2X_1 b_1 - 2b_2 X_1^2 - 2b_3 X_1X_2
\end{align*}}}
{\Small{\begin{align*}
\psi\left( T_0 \right)&= \left[  \left( b_1 + b_2 X_1 + b_3 X_2 + b_7 X_1^2 + b_8 X_1X_2 \right) \frac{\partial}{\partial X_1} + \left( b_4 + b_5 X_1 + b_6 X_2 + b_7 X_1X_2 + b_8 X_2^2 \right)\frac{\partial}{\partial X_2},  \left(X_2^2 - X_1^3 \right)\frac{\partial}{\partial X_1} + \left(1- X_1^2 X_2 \right) \frac{\partial}{\partial X_2} \right] \\
&=  \left(- b_3  - b_8 X_1 + 2 b_4 X_2 -3b_1X_1^2 +  2b_5 X_1X_2 + (2 b_6 - b_2) X_2^2 -2 b_2 X_1^3   -2 b_3 X_1^2 X_2  +  b_8 X_2^3  - b_7 X_1^4 - b_8 X_1^3X_2 \right)\frac{\partial}{\partial X_1}\\
& + \left(-b_6 - b_7 X_1 - 2 b_8 X_2 -b_4 X_1^2  -2b_1X_1X_2 - b_5 X_2^2 -2 b_2 X_1^2 X_2 -2 b_3 X_1X_2^2 - b_7 X_2^3  - b_7 X_1^3X_2  - b_8 X_1^2X_2^2\right)\frac{\partial}{\partial X_2}
\end{align*}}}
We note that
{\Small{\begin{align*}
&\left(-2b_2- b_7 X_1 - b_8 X_2\right)T_0= \left(-2b_2 - b_7 X_1 - b_8 X_2\right) \left(   \left(X_2^2 - X_1^3 \right)\frac{\partial}{\partial X_1} + \left(1- X_1^2 X_2 \right) \frac{\partial}{\partial X_2} \right)\\
&= \left( -2b_2 X_2^2 - b_7 X_1X_2^2 - b_8 X_2^3 + 2b_2 X_1^3 + b_7 X_1^4 + b_8 X_1^3 X_2 \right) \frac{\partial}{\partial X_1} + ( -2b_2 - b_7 X_1 - b_8 X_2  +  2b_2 X_1^2 X_2 + b_7 X_1^3 X_2 + b_8 X_1^2X_2^2) \frac{\partial}{\partial X_2}\\
&\phi_0\left(  \left(-2b_2- b_7 X_1 - b_8 X_2 \right) T_0  \right)= \left(-2b_2- b_7 X_1 - b_8 X_2\right) \left(- X_1^2\right)= 2b_2 X_1^2 + b_7 X_1^3  + b_8 X_1^2 X_2
\end{align*}}}
This implies that $\left(\varphi_0, \psi \right)$ is equivalent to $\left(\varphi_0', \psi' \right)$, where
\begin{align}\label{es9}
\varphi_0' \left(T_0\right) &=  - b_8 - 2X_1 b_1 - 2b_3 X_1X_2 - b_7 X_2^2   \\
\psi ' \left(T_0\right) &= \left(- b_3  - b_8 X_1 + 2 b_4 X_2 -3b_1X_1^2 +  2b_5 X_1X_2 + \left(2 b_6 - 3b_2\right) X_2^2    -2 b_3 X_1^2 X_2  - b_7 X_1 X_2^2   \right)\frac{\partial}{\partial X_1} \notag \\
& + \left(- 2b_2-b_6 - 2 b_7 X_1 - 3 b_8 X_2 -b_4 X_1^2  -2b_1X_1X_2 - b_5 X_2^2-2 b_3 X_1X_2^2 - b_7 X_2^3 \right)\frac{\partial}{\partial X_2} \notag
\end{align}
Then from $(\ref{es8})$, we see that $\dim_\mathbb{C} \mathbb{H}^0\left( \mathbb{P}_\mathbb{C}^2, \mathcal{E}_{\mathcal{O}_{\mathbb{P}_\mathbb{C}^2}(1)}^\bullet \right)=1$ and $\dim_\mathbb{C} \mathbb{H}^1\left( \mathbb{P}_\mathbb{C}^2, \mathcal{E}_{\mathcal{O}_{\mathbb{P}_\mathbb{C}^2}(1)}^\bullet \right)= 17 - (9- 1) =9$. By comparing $(\ref{es8})$ and $(\ref{es9})$, we see that
\begin{align*}
\mathbb{H}^1\left( \mathbb{P}_\mathbb{C}^2, \mathcal{E}_{\mathcal{O}_{\mathbb{P}_\mathbb{C}^2}(1)}^\bullet \right) &\cong \textnormal{coker}\left( H^0\left( \mathbb{P}_\mathbb{C}^2 , \mathcal{E}_{\mathcal{O}_{\mathbb{P}_\mathbb{C}^2}(1)} \right) \xrightarrow{d_{\mathcal{O}_{\mathbb{P}_\mathbb{C}^2}(1)}^0} H^0\left( \mathbb{P}_\mathbb{C}^2, \frac{\mathcal{E}_{\mathcal{O}_{\mathbb{P}_\mathbb{C}^2}(1)}^1 }{ \mathcal{G}_{\mathcal{O}_{\mathbb{P}_\mathbb{C}^2}(1)}^1} \right) \right) \\
 &\cong  \textnormal{Span}_\mathbb{C} \left\langle 1, X_1, X_2,\frac{\partial}{\partial X_1} , X_1\frac{\partial}{\partial X_1} ,  X_2 \frac{\partial}{\partial X_1}, X_1 X_2 \frac{\partial}{\partial X_1}, X_1^2 \frac{\partial}{\partial X_1},  X_1 \frac{\partial}{\partial X_2} \right\rangle
\end{align*}

\end{example}

\begin{remark}
Let $\left(X, T_{\mathcal{F}_0}\right)$ be a compact foliated K\"ahler complex manifold with $T_{\mathcal{F}_0}$ locally free and $(L, \nabla_L)$ be a foliated invertible sheaf on $\left(X, T_{\mathcal{F}_0}\right)$. We will describe the map $\mathbb{H}^1\left(X, T_{\mathcal{F}_0}^\bullet \right) \xrightarrow{c(L, \nabla_L)} \mathbb{H}^2\left( X, \mathcal{O}_X^\bullet \right)$ in terms of Dolbeault resolutions. Let the foliated Chern class of $\left(L, \nabla_L\right)$ be represented by $\left( \left\{\phi_i \right\}, \left\{d \log f_{ij} \right\} \right)$ for a Stein open covering $\mathcal{U}=\{U_i\}$ of $X$. Given a $1$-cocycle $\left\{ \left\{ \overline{T_i'}\right\}, \left\{ p_{ij}\right\} \right\} \in C^0\left(\mathcal{U}, \mathscr{H}om_{\mathcal{O}_X}\left(T_{\mathcal{F}_0}, \frac{T_X}{T_{\mathcal{F}_0}} \right) \right)$ $ \bigoplus C^1\left(\mathcal{U}, T_X \right)$ such that $\delta\left( \left\{ p_{ij} \right\} \right)=0$, $\overline{T_j'}- \overline{T_i'} + D_0\left( p_{ij} \right)=0$, and $D_1\left(\overline{T_i'} \right)=0$, we define an element $\eta_{ij}\in \Gamma\left(U_{ij}, \mathscr{H}om_{\mathcal{O}_X}\left( T_{\mathcal{F}_0}, T_{\mathcal{F}_0} \right) \right)$ by 
\begin{align*}
\eta_{ij}:\Gamma\left( U_{ij}, T_{\mathcal{F}_0} \right) &\to \Gamma\left( U_{ij}, T_{\mathcal{F}_0} \right)\\
 T_{0i}^\alpha &\mapsto \sum_{\beta=1}^p r_{0ij}^{\alpha\beta}T_j'\left(T_{0j}^\beta \right) - T_i'\left(T_{0i}^\alpha \right)+ \left[p_{ij}, T_{0i}^\alpha \right]
\end{align*}
and linearly extends to $\Gamma\left( U_{ij}, T_{\mathcal{F}_0} \right)$, and define an element $\eta_i \in \Gamma\left(U_i, \mathscr{H}om_{\mathcal{O}_X}\left( \bigwedge^2 T_{\mathcal{F}_0} , T_{\mathcal{F}_0}\right) \right)$by
\begin{align*}
\eta_i:\Gamma\left( U_i, \bigwedge^2 T_{\mathcal{F}_0} \right) &\to \Gamma\left( U_i, T_{\mathcal{F}_0} \right)\\
T_{0i}^\alpha \wedge T_{0i}^\beta &\mapsto \left[ T_{0i}^\alpha, T_i'^\beta\right]- \left[ T_{0i}^\beta, T_i'^\alpha \right]- \sum_{\gamma=1}^p g_{0i\alpha\beta}^\gamma T_i'^\gamma
\end{align*}
and linearly extends to $\Gamma\left( U_i, \bigwedge^2 T_{\mathcal{F}_0} \right)$. Then $\left(\left\{ p_{ij}, \eta_{ij}\right\} \right)\in C^0\left( \mathcal{U}, \mathcal{E}_{T_{\mathcal{F}_0}}\right)$ $($see \textnormal{Part II}$)$ and we have $T_j' - T_i' + D_0'\left(\left(p_{ij}, \eta_{ij}\right) \right)=0$. On the other hand, there exists $\left\{ (e_i, u_i) \right\}\in C^0\left(\mathcal{U}, \mathcal{A}^{0,0}\left( \mathcal{E}_{T_{\mathcal{F}_0}} \right) \right)$ such that $-\delta\left(\left\{ \left(e_i, u_i \right) \right\} \right)=\left\{ \left( p_{ij}, \eta_{ij}\right) \right\}$. Then $\left(\left\{ \overline{T_i'} \right\}, \left\{ p_{ij} \right\} \right)$ corresponds to $\left(  \overline{X}:= \left\{\overline{ D_0'\left(e_i, u_i \right) - T_i' }\right\} , \theta:=\left\{ \bar{\partial}e_i \right\} \right)\in \frac{A^{0,0}\left(X, \mathscr{H}om_{\mathcal{O}_X}\left( T_{\mathcal{F}_0}, T_X \right) \right)}{A^{0,0}\left( X, \mathscr{H}om_{\mathcal{O}_X}\left(T_{\mathcal{F}_0}, T_{\mathcal{F}_0} \right) \right)}$ $\bigoplus A^{0,1}\left( X, T_X \right)$ $($see \textnormal{Part IV-1}$)$. We recall $(\ref{iv22})$ that $\left( \left\{ \phi_i \right\}, \left\{ d \log f_{ij} \right\} \right)$ corresponds to $\left( P:=\left\{ F\left( \partial \log a_i \right) + \phi_i \right\},\right.$ $\left. \omega:=\left\{ - \bar{\partial}\partial \log a_i \right\} \right)\in A^{0,0}\left( X, \mathscr{H}om_{\mathcal{O}_X}\left( T_{\mathcal{F}_0}, \mathcal{O}_X \right) \right) $ $ \bigoplus  A^{0,1}\left(X, \Omega_X^1 \right) $. We recall from $(\ref{cm3})$ that
\begin{align*}
c\left(L, \nabla_L \right): \mathbb{H}^1\left( X, T_{\mathcal{F}_0}^\bullet \right) &\to \mathbb{H}^2\left(X, \mathcal{O}_X^\bullet \right) \\
\left(\left\{\overline{T_i'}\right\}, \left\{ p_{ij} \right\} \right) &\mapsto \left( \left\{ \varphi_i \right\}, \left\{ \sigma_{ij}\right\}, \left\{ -\left[ p_{ij}, \log f_{jk}\right] \right\}    \right)
\end{align*}
where
\begin{align*}
\varphi_i\left( T_{0i}^\alpha \wedge T_{0i}^\beta \right)&= - \left[ T_i'^\alpha, \phi_i\left(T_{0i}^\beta \right)\right] + \left[ T_i'^\beta, \phi_i\left( T_{0i}^\alpha \right) \right] + \phi_i\left(\eta_i\left(T_{0i}^\alpha \wedge T_{0i}^\beta \right) \right)\\
\sigma_{ij}\left( T_{0i}^\alpha \right)&= - \left[ p_{ij}, \phi_j\left( T_{0i}^\alpha \right) \right]- \left[ T_i'^\alpha, \log f_{ij}\right] + \phi_j\left( \eta_{ij}\left(T_{0i}^\alpha \right)\right)
\end{align*}
We note that from $X=\left\{ D_0'\left( e_i, u_i\right)- T_i'\right\}\in A^{0,0}\left(X, \mathscr{H}om_{\mathcal{O}_X}\left( T_{\mathcal{F}_0}, T_X \right) \right)$, if we let $X\left(T_{0i}^\alpha \right)= X_i^\alpha \in \Gamma\left( U_i, \mathcal{A}^{0,0}\left(T_X \right) \right)$, then we have
{\small{\begin{align*}
&\left[ T_{0i}^\alpha, X_i^\beta \right] - \left[ T_{0i}^\beta, X_i^\alpha \right] - \sum_{\gamma=1}^p g_{0i\alpha\beta}^\gamma X_i^\gamma \\
&=\left[ T_{0i}^\alpha, \left[ e_i, T_{0i}^\beta \right]- u_i\left(T_{0i}^\beta \right) - T_i'^\beta\right] - \left[ T_{0i}^\beta, \left[ e_i, T_{0i}^\alpha \right]- u_i\left(T_{0i}^\alpha \right) - T_i'^\alpha \right] - \sum_{\gamma=1}^p g_{0i\alpha\beta}^\gamma\left(\left[ e_i, T_{0i}^\gamma \right] - u_i\left(T_{0i}^\gamma \right)  - T_i'^\gamma   \right)\in \Gamma\left( U_i, \mathcal{A}^{0,0}\left( T_{\mathcal{F}_0}\right) \right)
\end{align*}}}

We recall \textnormal{Appendix $\textnormal{\ref{iv21}}$}. Then we have $\delta\left( \left\{\left[ e_i, \log f_{ij}\right] \right\} \right)=\left\{\left[e_i, \log f_{ij}\right] - \left[ e_i, \log f_{ik}\right]+ \left[ e_j, \log f_{jk}\right]   \right\}=\left\{-\left[ e_i- e_j,\log f_{jk}\right]  \right\}=\left\{ -\left[ p_{ij}, \log f_{jk}\right]\right\}$, and $\bar{\partial}\left( \left[ e_i, \log f_{ij}\right] \right)=\theta\left(\partial \log f_{ij} \right)= \theta\left(\partial \log a_j \right)- \theta\left(\partial \log a_i  \right)=-\delta\left( \left\{ \theta\left( -  \partial \log a_i \right) \right\} \right)$. Hence $\left\{ - \left[ p_{ij}, \log f_{jk}\right] \right\}\in C^2\left(\mathcal{U}, \mathcal{O}_X \right)$ corresponds to $\theta(\omega)\in A^{0,2}\left(X, \mathcal{O}_X \right)$. We recall \textnormal{Appendix $\textnormal{\ref{iv21}}$}. Then we have
\begin{align*}
&\nabla_0^0\left(\left[ e_i, \log f_{ij}\right] \right)\left( T_{0i}^\alpha\right) - \sigma_{ij}\left( T_{0i}^\alpha \right)= \left[ T_{0i}^\alpha, \left[ e_i, \log f_{ij}\right] \right] + \left[ p_{ij}, \phi_j\left(T_{0i}^\alpha\right) \right) + \left[ T_i'^\alpha, \log f_{ij}\right] - \phi_j\left(\eta_{ij}\left(T_{0i}^\alpha \right) \right)\\
&= \left[ \left[ T_{0i}^\alpha , e_i \right], \log f_{ij}\right] + \left[ e_i, \left[ T_{0i}^\alpha, \log f_{ij}\right]\right] + \left[e_i- e_j, \phi_j\left(T_{0i}^\alpha \right)\right] + \left[ T_i'^\alpha, \log f_{ij}\right]- \phi_j\left( u_i\left(T_{0i}^\alpha \right) - u_j\left( T_{0i}^\alpha \right) - \sum_{\beta=1}^p \left[ e_j,r_{0ij}^{\alpha\beta}\right] T_{0j}^\beta \right)\\
&= \left[ \left[ T_{0i}^\alpha, e_i \right] + T_i'^\alpha, \log f_{ij}\right] + \left[ e_i, \phi_i\left(T_{0i}^\alpha \right) - \phi_j\left( T_{0i}^\alpha \right) \right]+ \left[ e_i, \phi_j\left(T_{0i}^\alpha \right)\right] - \left[ e_j, \phi_j\left( T_{0i}^\alpha \right)\right] - \phi_i\left(u_i\left(T_{0i}^\alpha \right) \right) +\left[ u_i\left(T_{0i}^\alpha \right), \log f_{ij}\right] \\
&+ \phi_j\left( u_j\left(T_{0i}^\alpha \right) \right) + \sum_{\beta=1}^p \left[ e_j, r_{0ij}^{\alpha\beta}\right] \phi_j \left( T_{0j}^\beta \right) \\
&= - \left[ \left[ e_i, T_{0i}^\alpha \right]-u_i\left( T_{0i}^\alpha \right)- T_i'^\alpha, \log a_j - \log a_i \right] + \left[ e_i, \phi_i\left( T_{0i}^\alpha \right) \right]  - \sum_{\beta=1}^p r_{0ij}^{\alpha\beta}\left[ e_j, \phi_j \left(T_{0j}^\beta \right) \right] - \phi_i\left( u_i\left(T_{0i}^\alpha \right) \right) + \phi_j\left( u_j\left(T_{0i}^\alpha \right) \right)
\end{align*}

Then we define an element $f_i\in \Gamma\left( U_i, \mathcal{A}^{0,0}\left( \mathscr{H}om_{\mathcal{O}_X}\left( T_{\mathcal{F}_0}, \mathcal{O}_X \right) \right) \right)$ by
\begin{align*}
f_i: \Gamma\left( U_i, T_{\mathcal{F}_0} \right)&\to \Gamma\left( U_i, \mathcal{A}^{0,0}  \right) \\
          T_{0i}^\alpha &\mapsto  - \left[ X_i^\alpha,  \log a_i \right] - \left[ e_i, \phi_i\left(T_{0i}^\alpha \right)\right] + \phi_i \left( u_i \left( T_{0i}^\alpha \right) \right)
\end{align*}
Then we have $\bar{\partial} f_i \in \Gamma\left( U_i, \mathcal{A}^{0,1}\left( \mathscr{H}om_{\mathcal{O}_X}\left( T_{\mathcal{F}_0}, \mathcal{O}_X \right) \right) \right)$ defined by
\begin{align*}
\bar{\partial} f_i: \Gamma\left( U_i, T_{\mathcal{F}_0} \right) &\to \Gamma\left( U_i, \mathcal{A}^{0,1} \right) \\
 T_{0i}^\alpha &\mapsto  - \left[ \bar{\partial} X_i^\alpha, \log a_i \right] - \left[ X_i^\alpha , \bar{\partial} \log a_i \right] - \left[ \bar{\partial} e_i, \phi_i\left( T_{0i}^\alpha\right)\right] + \phi_i\left(\bar{\partial} u_i\left(T_{0i}^\alpha \right) \right) \\
  &\,\,\,\,\,\,\,= - \left[ \bar{\partial} X_i^\alpha, \log a_i \right] + i_{X_i^\alpha}\left(\bar{\partial} \partial \log a_i \right) - \left[ \theta, \phi_i\left( T_{0i}^\alpha \right) \right] + \phi_i\left( \bar{\partial} u_i\left(T_{0i}^\alpha \right) \right)
\end{align*}
Then we have
\begin{align*}
&\nabla_0^0\left(-\left[ \theta, \log a_i \right] \right)\left( T_{0i}^\alpha\right) + \bar{\partial}f_i\left( T_{0i}^\alpha \right) \\
& = - \left[ T_{0i}^\alpha , \left[ \theta, \log a_i \right] \right] - \left[ \bar{\partial} X_i^\alpha, \log a_i \right] + i_{X_i^\alpha}\left(\bar{\partial} \partial \log a_i \right) - \left[ \theta, \phi_i\left( T_{0i}^\alpha \right) \right] + \phi_i\left( \bar{\partial} u_i\left(T_{0i}^\alpha \right) \right)\\
&= - \left[ \left[ T_{0i}^\alpha, \theta\right] + \bar{\partial} X_i^\alpha, \log a_i \right] - \left[ \theta, \left[ T_{0i}^\alpha, \log a_i \right] + \phi_i\left( T_{0i}^\alpha \right) \right]  - i_{X_i^\alpha}\left(\omega \right) + \phi_i\left( \bar{\partial} u_i\left( T_{0i}^\alpha \right) \right)\\
&= \left[ \bar{\partial}u_i\left(T_{0i}^\alpha \right), \log a_i \right] - \left[ \theta, P\left(T_{0i}^\alpha  \right) \right] - i_{X_i^\alpha}(\omega) + \phi_i\left(\bar{\partial} u_i \left( T_{0i}^\alpha \right) \right)\\
&= - i_{X_i^\alpha}(\omega) - \left[ \theta, P\left(T_{0i}^\alpha  \right)\right]+ P\left( \bar{\partial}  u_i\left( T_{0i}^\alpha \right) \right)
\end{align*}
Hence $\left\{ \sigma_{ij} \right\}\in C^1\left( \mathcal{U}, \mathscr{H}om_{\mathcal{O}_X}\left( T_{\mathcal{F}_0}, \mathcal{O}_X \right) \right)$ corresponds to $\beta\in A^{0,1}\left( X, \mathscr{H}om_{\mathcal{O}_X}\left( T_{\mathcal{F}_0}, \mathcal{O}_X \right) \right)$, where $\beta\left( T_{0i}^\alpha \right)= - i_{X_i^\alpha}\left( \omega\right)-\left[ \theta, P\left( T_{0i}^\alpha \right) \right] + P\left( \bar{\partial} u_i\left(T_{0i}^\alpha \right) \right)$. We recall \textnormal{Appendix $\textnormal{\ref{iv21}}$}. Then we have
{\Small{\begin{align*}
&\nabla_0^1\left( f_i \right)\left(T_{0i}^\alpha \wedge T_{0i}^\beta \right) +  \varphi_i\left(T_{0i}^\alpha \wedge T_{0i}^\beta \right)\\
&= \left[T_{0i}^\alpha, f_i\left(T_{0i}^\beta \right) \right] -\left[ T_{0i}^\beta, f_i\left( T_{0i}^\alpha \right)\right]- \sum_{\gamma=1}^p  g_{0i\alpha\beta}^\gamma f_i\left(T_{0i}^\gamma \right) - \left[ T_i'^\alpha, \phi_i\left(T_{0i}^\beta \right)\right] + \left[ T_i'^\beta, \phi_i\left( T_{0i}^\alpha \right) \right] + \phi_i\left(\left[ T_{0i}^\alpha, T_i'^\alpha \right]-\left[ T_{0i}^\beta, T_i'^\beta\right]- \sum_{\gamma=1}^p g_{0i\alpha\beta}^\gamma T_i'^\gamma \right)\\
&=-\left[ T_{0i}^\alpha, \left[ X_i^\beta, \log a_i \right]+ \left[ e_i,\phi_i\left( T_{0i}^\beta \right) \right] - \phi_i \left( u_i \left( T_{0i}^\beta \right) \right) \right] +\left[ T_{0i}^\beta, \left[ X_i^\alpha, \log a_i \right]+\left[ e_i,  \phi_i \left( T_{0i}^\alpha \right) \right] - \phi_i \left( u_i \left( T_{0i}^\alpha \right) \right) \right] \\
& + \sum_{\gamma=1}^p g_{0i\alpha\beta}^\gamma \left( \left[ X_i^\gamma, \log a_i \right]+ \left[ e_i, \phi_i\left(T_{0i}^\gamma \right) \right] - \phi_i\left( u_i \left( T_{0i}^\gamma \right) \right) \right) \\
& - \left[ T_i'^\alpha, \phi_i\left(T_{0i}^\beta \right)\right] + \left[ T_i'^\beta, \phi_i\left( T_{0i}^\alpha \right) \right] + \phi_i\left(\left[ T_{0i}^\alpha, T_i'^\alpha \right]-\left[ T_{0i}^\beta, T_i'^\beta\right]- \sum_{\gamma=1}^p g_{0i\alpha\beta}^\gamma T_i'^\gamma \right) \\
&= - \left[ X_i^\beta, \left[ T_{0i}^\alpha , \log a_i \right] \right] + \left[ \left[ X_i^\beta, T_{0i}^\alpha \right], \log a_i \right] - \left[  \left[ T_{0i}^\alpha, e_i \right] + T_i'^\alpha, \phi_i\left( T_{0i}^\beta \right)   \right] - \cancel{\left[ e_i, \left[ T_{0i}^\alpha, \phi_i\left( T_{0i}^\beta \right) \right] \right]} \\
&+\left[ X_i^\alpha, \left[ T_{0i}^\beta , \log a_i \right] \right] - \left[ \left[ X_i^\alpha, T_{0i}^\beta \right], \log a_i \right] +\left[  \left[ T_{0i}^\beta, e_i \right] + T_i'^\beta, \phi_i\left( T_{0i}^\alpha \right)   \right] + \cancel{ \left[ e_i, \left[ T_{0i}^\beta, \phi_i\left( T_{0i}^\alpha \right) \right] \right] } \\
&+ \left[ T_{0i}^\alpha, \phi_i\left( u_i\left(  T_{0i}^\beta  \right) \right) \right] -  \left[ T_{0i}^\beta, \phi_i\left( u_i\left( T_{0i}^\alpha \right) \right) \right] - \phi_i\left( u_i\left( \left[ T_{0i}^\alpha, T_{0i}^\beta \right]  \right)    \right) \\
&+ \sum_{\gamma=1}^p \left[ g_{0i\alpha\beta}^\gamma X_i^\gamma , \log a_i \right] +  \cancel{\left[e_i, \phi_i\left( \left[ T_{0i}^\alpha, T_{0i}^\beta \right] \right)\right] } - \sum_{\gamma=1}^p \left[ e_i, g_{0i\alpha\beta}^\gamma \right] \phi_i\left( T_{0i}^\gamma \right) + \phi_i\left(\left[ T_{0i}^\alpha, T_i'^\beta \right]-\left[ T_{0i}^\beta, T_i'^\alpha\right]- \sum_{\gamma=1}^p g_{0i\alpha\beta}^\gamma T_i'^\gamma \right)\\
&= - \left[ X_i^\beta, \left[ T_{0i}^\alpha , \log a_i \right] \right] + \left[ \left[ X_i^\beta, T_{0i}^\alpha \right], \log a_i \right] - \left[  \left[ T_{0i}^\alpha, e_i \right] + T_i'^\alpha, \phi_i\left( T_{0i}^\beta \right)   \right]+\left[ X_i^\alpha, \left[ T_{0i}^\beta , \log a_i \right] \right] - \left[ \left[ X_i^\alpha, T_{0i}^\beta \right], \log a_i \right] +\left[  \left[ T_{0i}^\beta, e_i \right] + T_i'^\beta, \phi_i\left( T_{0i}^\alpha \right)   \right] \\
&+\left[ u_i \left(  T_{0i}^\beta \right) , \phi_i\left( T_{0i}^\alpha \right) \right] + \phi_i\left(\left[ T_{0i}^\alpha, u_i\left( T_{0i}^\beta \right) \right) \right] - \left[ u_i\left( T_{0i}^\alpha\right), \phi_i\left(T_{0i}^\beta \right)\right] - \phi_i \left( \left[ T_{0i}^\beta, u_i\left( T_{0i}^\alpha \right) \right] \right)  - \phi_i\left( u_i\left( \left[ T_{0i}^\alpha, T_{0i}^\beta \right]  \right)    \right)\\
&+ \sum_{\gamma=1}^p  g_{0i\alpha\beta}^\gamma \left[ X_i^\gamma , \log a_i \right] - \phi_i\left(  \left[ e_i,\left[ T_{0i}^\alpha, T_{0i}^\beta \right]  \right] - \sum_{\gamma=1}^p g_{0i\alpha\beta}^\gamma \left[ e_i, T_{0i}^\gamma \right]          \right) + \phi_i\left(\left[ T_{0i}^\alpha, T_i'^\beta \right]-\left[ T_{0i}^\beta, T_i'^\alpha\right]- \sum_{\gamma=1}^p g_{0i\alpha\beta}^\gamma T_i'^\gamma \right) \\
&= - \left[ X_i^\beta , \left[  T_{0i}^\alpha, \log a_i \right]  + \phi_i\left( T_{0i}^\alpha \right)\right] + \left[ X_i^\alpha, \left[ T_{0i}^\beta, \log a_i \right] + \phi_i\left( T_{0i}^\beta \right) \right]- \left[ \left[ T_{0i}^\alpha,  X_i^\beta \right]- \left[ T_{0i}^\beta, X_i^\alpha \right]- \sum_{\gamma=1}^p g_{0i\alpha\beta}^\gamma X_i^\gamma   , \log a_i  \right] \\
&- \phi_i\left(\left[ T_{0i}^\alpha, - T_i'^\beta - u_i \left(T_{0i}^\beta \right) + \left[ e_i, T_{0i}^\beta \right] \right]  - \left[ T_{0i}^\beta, - T_i'^\alpha  - u_i\left(T_{0i}^\alpha \right) + \left[ e_i, T_{0i}^\alpha \right] \right] - \sum_{\gamma=1}^p g_{0i\alpha\beta}^\gamma\left( - T_i'^\gamma - u_i\left( T_{0i}^\gamma \right) + \left[ e_i , T_{0i}^\gamma \right] \right)   \right) \\
&= -\left[ X_i^\beta, P \left(T_{0i}^\alpha \right)\right] + \left[ X_i^\alpha, P \left( T_{0i}^\beta\right) \right] - P\left( \left[ T_{0i}^\alpha,  X_{i}^\beta\right] - \left[ T_{0i}^\beta, X_{i}^\beta\right] - \sum_{\gamma=1}^p g_{0i\alpha\beta}^\gamma X_i^\gamma   \right)
\end{align*}}}
by the following
{\Small{\begin{align*}
0 & = \nabla(\phi_i)\left(T_{0i}^\alpha, u_i\left( T_{0i}^\beta \right) \right) = \left[ T_{0i}^\alpha, \phi_i\left( u_i\left(T_{0i}^\beta \right) \right) \right] - \left[ u_i\left( T_{0i}^\beta\right), \phi_i\left( T_{0i}^\alpha \right) \right] - \phi_i\left( \left[ T_{0i}^\alpha, u_i\left( T_{0i}^\beta \right) \right] \right)\\
0 & = \nabla(\phi_i)\left(T_{0i}^\beta, u_i\left( T_{0i}^\alpha \right) \right) = \left[ T_{0i}^\beta, \phi_i\left( u_i\left(T_{0i}^\alpha \right) \right) \right] - \left[ u_i\left( T_{0i}^\alpha\right), \phi_i\left( T_{0i}^\beta \right) \right] - \phi_i\left( \left[ T_{0i}^\beta, u_i\left( T_{0i}^\alpha \right) \right] \right) \\
\Longrightarrow &\left[ T_{0i}^\alpha, \phi_i\left( u_i\left(T_{0i}^\beta \right)\right) \right] - \left[ T_{0i}^\beta, \phi_i\left( u_i\left( T_{0i}^\alpha \right) \right) \right] = \left[ u_i \left(  T_{0i}^\beta \right) , \phi_i\left( T_{0i}^\alpha \right) \right] + \phi_i\left(\left[ T_{0i}^\alpha, u_i\left( T_{0i}^\beta \right) \right) \right] - \left[ u_i\left( T_{0i}^\alpha\right), \phi_i\left(T_{0i}^\beta \right)\right] - \phi_i \left( \left[ T_{0i}^\beta, u_i\left( T_{0i}^\alpha \right) \right] \right)
\end{align*}}}
Hence $\left\{ \varphi_i \right\}\in C^0\left( \mathcal{U}, \mathscr{H}om_{\mathcal{O}_X}\left( \bigwedge^2 T_{\mathcal{F}_0}, \mathcal{O}_X \right) \right)$ corresponds to $\gamma\in A^{0,0}\left( X, \mathscr{H}om_{\mathcal{O}_X}\left(  \bigwedge^2 T_{\mathcal{F}_0}, \mathcal{O}_X \right) \right)$, where $\gamma\left( T_{0i}^\alpha \wedge T_{0i}^\beta \right)= -\left[ X_i^\beta, P \left(T_{0i}^\alpha \right)\right] + \left[ X_i^\alpha, P \left( T_{0i}^\beta\right) \right] - P\left( \left[ T_{0i}^\alpha,  X_{i}^\beta\right] - \left[ T_{0i}^\beta, X_{i}^\beta\right] - \sum_{\gamma=1}^p g_{0i\alpha\beta}^\gamma X_i^\gamma   \right)$. We recall that we have the following Dolbeault resolution of $\mathcal{O}_X^\bullet$
{\Small{\begin{center}
$\begin{CD}
\cdots \\
@A\nabla_0^2AA\\
A^{0,0}\left(X, \mathscr{H}om_{\mathcal{O}_X}\left( \bigwedge^2 T_{\mathcal{F}_0} , \mathcal{O}_X \right) \right)@>\bar{\partial}>> \cdots\\
@A\nabla_0^1 AA@A\nabla_0^1AA \\
A^{0,0}\left( X, \mathscr{H}om_{\mathcal{O}_X}\left(T_{\mathcal{F}_0}, \mathcal{O}_X \right)\right) @>-\bar{\partial}>> A^{0,1}\left(X, \mathscr{H}om_{\mathcal{O}_X}\left( T_{\mathcal{F}_0}, \mathcal{O}_X \right) \right) @>\bar{\partial}>> \cdots \\
@A\nabla_0^0 AA @A\nabla_0^0 AA @A\nabla_0^0 AA \\
A^{0,0}\left( X, \mathcal{O}_X  \right) @>\bar{\partial}>> A^{0,1}\left( X, \mathcal{O}_X \right) @>-\bar{\partial}>> A^{0,2}\left(X, \mathcal{O}_X \right) @>\bar{\partial}>> \cdots
\end{CD}$
\end{center}}}

Hence for $c\left(L, \nabla_L\right)=\left(\omega, \Psi \right) \in A^{0,1}\left( X, \Omega_X^1 \right) \bigoplus A^{0,0}\left( X, \mathscr{H}om_{\mathcal{O}_X}\left( T_{\mathcal{F}_0} , \mathcal{O}_X \right) \right)$, we have the following map in terms of Dolbeault resolutions
\begin{align*}
c\left( L, \nabla_L \right): \mathbb{H}^1\left( X, T_{\mathcal{F}_0}^\bullet \right) &\to \mathbb{H}^2\left( X, \mathcal{O}_X^\bullet \right)\\
(\overline{\Phi}, \theta)&\mapsto \left( \gamma, \beta , \theta(\omega) \right)
\end{align*}
where $\gamma\in A^{0,0}\left(X, \mathscr{H}om_{\mathcal{O}_X}\left( \bigwedge^2 T_{\mathcal{F}_0}, \mathcal{O}_X \right)  \right)$ and $\beta\in A^{0,0}\left( X, \mathscr{H}om_{\mathcal{O}_X}\left( T_{\mathcal{F}_0}, \mathcal{O}_X \right) \right)$ such that
\begin{align*}
\gamma\left(T_{0i}^\alpha \wedge T_{0i}^\beta\right)&= \left[ \Phi\left( T_{0i}^\alpha \right) , \Psi \left(T_{0i}^\beta\right) \right] - \left[ \Phi\left( T_{0i}^\beta \right) , \Psi\left( T_{0i}^\alpha \right) \right] - \Psi\left( \left[ T_{0i}^\alpha, \Phi \left( T_{0i}^\beta \right) \right] - \left[ T_{0i}^\beta, \Phi \left( T_{0i}^\alpha\right) \right] - \sum_{\gamma=1}^p g_{0i\alpha\beta}^\gamma \Phi\left( T_{0i}^\gamma \right) \right)\\
\beta\left(T_{0i}^\alpha\right) &= - i_{\Phi\left(T_{0i}^\alpha\right)}\left( \omega  \right) - \left[ \theta, \Psi\left(T_{0i}^\alpha \right)\right] + \Psi\left( u_i^\alpha\right)
\end{align*}
where $u_i^\alpha$ is defined in the following way$:$ since $-\bar{\partial} \overline{\Phi}+ \hat{D}_0\left( \theta \right)=0$, we have $u_i^\alpha= -\bar{\partial}\Phi_i\left( T_{0i}^\alpha \right) + \left[ \theta, T_{0i}^\alpha \right] \in \Gamma\left(U_i, \mathcal{A}^{0,1}\left(T_{\mathcal{F}_0} \right) \right)$.
\end{remark}

\section{Deformations of sections of a foliated invertible sheaf under flat foliated deformations}\

The formalism of deformations of sections of an invertible sheaf in flat deformations presented in \cite{Ser06} (see p.152-153) can be extended to foliated deformations. Let $(X, T_{\mathcal{F}_0})$ be a foliated nonsingular variety with $T_{\mathcal{F}_0}$ locally free and $(L, \nabla_L)$ be a foliated invertible sheaf on $(X, T_{\mathcal{F}_0})$. Let $(L, \nabla_L)$ be represented by $\left(\{\phi_i\}, \{f_{ij}\} \right) \in C^0\left( \mathcal{U}, \mathscr{H}om_{\mathcal{O}_X}\left( T_{\mathcal{F}_0}, \mathcal{O}_X \right) \right) \bigoplus C^1\left( \mathcal{U}, \mathcal{O}_X^* \right)$ for an affine open covering $\mathcal{U}=\{U_i\}$ of $X$. We define a homomorphism of complexes of sheaves in the following way:

{\small{\begin{center}
$\begin{CD}
\mathcal{E}_L^0 @>>> \mathcal{E}_L^1/\mathcal{G}_L^1 @ >>>  \mathcal{E}_L^2/\mathcal{G}_L^2 @>>> \cdots\\
@VM_0VV @VM_1VV @VM_2VV\\
\mathbb{H}^0(X, L^\bullet ) \otimes L @>>>  \mathbb{H}^0(X, L^\bullet) \otimes \mathscr{H}om_{\mathcal{O}_X}\left( T_{\mathcal{F}_0}, L \right) @>>> \mathbb{H}^0(X, L^\bullet) \otimes \mathscr{H}om_{\mathcal{O}_X}\left( \bigwedge^2 T_{\mathcal{F}_0}, L \right) @>>> \cdots
\end{CD}$
\end{center}}}

For $\eta\in \Gamma\left(U, \mathcal{E}_L\right)$ where $U\subset X$ is an open set. It is given by a system $\left\{(a_i, b_i) \right\}$ for $a_i \in \Gamma\left(U\cap U_i, \mathcal{O}_X\right), b_i\in \Gamma\left( U\cap U_i, T_X \right)$ such that $a_j- a_i= \frac{1}{f_{ij}}\left[b_i, f_{ij} \right]$. Then for every $s=\{s_i\}\in \mathbb{H}^0\left( X, L^\bullet \right)$, we define
\begin{align*}
M_0(\eta)(s_i)= s_i a_i +\left[ b_i, s_i \right]
\end{align*}
Then it is well-defined. On the other hand, consider a section $\eta\in \Gamma\left(U, \mathcal{E}_L^r /\mathcal{G}_L^r \right)(r\geq 1)$ where $U\subset X$ is an open set. It is given by a system $\left\{ \overline{\left( \varphi_i, \psi_i \right) } \right\} $ where $(\varphi_i, \psi_i)\in \Gamma \left( U\cap U_i, \mathcal{E}_L^r \right)$, i.e. $\varphi_i\in \Gamma\left(U\cap U_i, \mathscr{H}om_{\mathcal{O}_X}\left( \bigwedge^r T_{\mathcal{F}_0}, \mathcal{O}_X \right) \right)$ and $\psi_i\in \Gamma\left( U\cap U_i , \mathscr{H}om_{\mathcal{O}_X}\left( \bigwedge^r T_{\mathcal{F}_0}, T_X \right) \right)$ such that  $\left(\varphi_j- \varphi_i^j , \psi_j- \psi_i\right)\in \Gamma \left(U \cap U_{ij} , \mathcal{G}_\mathcal{L}^r \right)$, i.e. $\psi_j- \psi_i \in \Gamma \left(U\cap U_{ij}, \mathscr{H}om_{\mathcal{O}_X}\left( \bigwedge^r T_{\mathcal{F}_0}, T_{\mathcal{F}_0} \right) \right)$ and $\left(\varphi_j- \varphi_i^j \right)(W)= \phi_j\left(\psi_j(W)- \psi_i(W) \right)$ for $W\in \bigwedge^r T_{\mathcal{F}_0}$, where $(\varphi_i, \psi_i) \in \Gamma\left(U\cap U_i, \mathcal{E}_L^r \right)$ is transformed on $U\cap U_{ij}\subset U\cap U_j$ into $(\varphi_i^j, \psi_i)$ with $\varphi_i^j(W)=\varphi_i(W)- \left[\psi_i(W), \log f_{ij} \right]$. Then for every $s=\{s_i\}\in \mathbb{H}^0\left( X, L^\bullet \right)$, so that $s_i= f_{ij} s_j$ and $[ T, s_i]= s_i\phi_i(T)$ for $T\in T_{\mathcal{F}_0}$, we let
\begin{align*}
M_r(\eta)(s_i)(W) := s_i \varphi_i(W) - \left[ \psi_i(W), s_i\right]
\end{align*}
We show that this is well-defined, in other words, $M_r(\eta)(s_i)$ and $M_r(\eta)(s_j)$ define the same element. In fact, 
\begin{align*}
&f_{ij} \cdot M_r(\eta)(s_j)(W)= f_{ij}\left(s_j \varphi_j(W)- \left[ \psi_j(W), s_j \right]   \right)= s_i \varphi_j(W) - \left[ \psi_j(W), s_i \right] + \left[ \psi_j(W), \log f_{ij}\right] s_i\\
&= s_i\varphi_i^j(W) + s_i \phi_j\left(\psi_j(W)- \psi_i(W) \right) - \left[ \psi_j(W), s_i \right] + \left[ \psi_j(W), \log f_{ij}\right] s_i\\
&= s_i \varphi_i(W)- s_i \left[ \psi_i(W), \log f_{ij}\right] + s_i \phi_i\left(\psi_j(W)- \psi_i(W) \right) - s_i \left[ \psi_j(W)- \psi_i(W)  , \log f_{ij}\right] - \left[ \psi_j(W), s_i \right] + \left[ \psi_j(W), \log f_{ij}\right] s_i\\
&= s_i \varphi_i(W) + s_i \phi_i\left( \psi_j (W)- \psi_i(W) \right) - \left[ \psi_j(W), s_i \right] = s_i \varphi_i(W)+ \left[\psi_i (W)- \psi_i(W), s_i \right] - \left[ \psi_j (W), s_i \right]\\
&= s_i\varphi_i(W) - \left[\psi_i (W), s_i \right] = M_r(\eta)(s_i)(W)
\end{align*}

Next we show that the above diagram commutes. In fact, for $\eta \in \Gamma(U, \mathcal{E}_L)$, and $s\in \mathbb{H}^0\left(X, L^\bullet \right)$ as above, we have on $U\cap U_i$
\begin{align*}
\left(\nabla_L^0\circ M_0(\eta)\right)(s)(T)&=\left( \nabla_L^0\circ M_0(a_i, b_i)\right)(s)(T) =\left\{ T, a_is_i + \left[ b_i , s_i \right] \right\}_L = \left[ T, a_is_i + [b_i, s_i ] \right]- (a_is_i+[b_i,s_i])\phi_i(T)\\
&=[T, a_i ] s_i + [T, [b_i,s_i] ]- [b_i,s_i \phi(T)] + [b_i, \phi(T)]s_i = [T_i,a_i]s_i+ [b_i,\phi(T)]s_i+ [T, [b_i,s_i]] -[b_i,[T,s_i]]\\
&=   \left( [T_i,a_i] + [b_i,\phi(T)] \right) s_i - [ [b_i, T], s_i] = \left( M_1(\eta)\circ d_L^0 \right)(s) (T)
\end{align*}

On the other hand, for $\eta\in \Gamma\left(U,\mathcal{E}_L^r/\mathcal{G}_L^r \right)(r\geq 1)$, and $s\in \mathbb{H}^0\left(X, L^\bullet \right)$ as above, we have on $U\cap U_i$
{\small{\begin{align*}
&\left(\nabla_L^r\circ M_r(\eta ) \right)(s)(T_1,..., T_{r+1})=\left( \nabla_L^r\circ M_r(\varphi_i, \psi_i) \right)(s)(T_1,..., T_{r+1})\\\
&=  \sum_{\alpha=1}^{r+1}(-1)^{\alpha+1} \left\{T_\alpha, \varphi_i\left( T_1,..., \hat{T}_\alpha,..., T_{r+1} \right) s_i - \left[\psi_i\left( T_1,..., \hat{T}_\alpha, ... , T_{r+1} \right), s_i \right]\right\}_L  + \sum_{\alpha < \beta} (-1)^{\alpha+\beta} \varphi_i\left(\left[ T_\alpha, T_\beta\right], T_1,..., \hat{T}_\alpha, ..., \hat{T}_\beta,..., T_{r+1} \right)s_i\\
&- \sum_{\alpha <\beta} (-1)^{\alpha+ \beta}\left[ \psi_i\left(\left[ T_\alpha, T_\beta \right], T_1,..., \hat{T}_\alpha, ..., T_\beta ,..., T_{r+1} \right)    , s_i \right]  \\
&= \sum_{\alpha=1}^{r+1}(-1)^{\alpha+1}\left[ T_\alpha, \varphi_i \left( T_1,..., \hat{T}_\alpha,..., T_{r+1}\right) \right]s_i  - \sum_{\alpha=1}^{r+1}(-1)^{\alpha+1} \left[ T_\alpha, \left[\psi_i\left( T_1,..., \hat{T}_\alpha,..., T_{r+1} \right), s_i \right]      \right] \\
& + \sum_{\alpha=1}^{r+1} (-1)^{\alpha+1} \left[\psi_i\left( T_1,..., \hat{T}_\alpha, ..., T_{r+1} \right), s_i\right]\phi_i\left(  T_\alpha  \right) + \sum_{\alpha < \beta} (-1)^{\alpha+\beta} \varphi_i\left(\left[ T_\alpha, T_\beta\right], T_1,..., \hat{T}_\alpha, ..., \hat{T}_\beta,..., T_{r+1} \right)s_i\\
&- \sum_{\alpha <\beta} (-1)^{\alpha+ \beta}\left[ \psi_i\left(\left[ T_\alpha, T_\beta \right], T_1,..., \hat{T}_\alpha, ..., T_\beta ,..., T_{r+1} \right)    , s_i \right] \\
&= \sum_{\alpha=1}^{r+1}(-1)^{\alpha+1}\left[ T_\alpha, \varphi_i \left( T_1,..., \hat{T}_\alpha,..., T_{r+1}\right) \right]s_i  - \sum_{\alpha=1}^{r+1}(-1)^{\alpha+1} \left[ \left[ T_\alpha, \psi_i\left( T_1,..., \hat{T}_\alpha,..., T_{r+1} \right) \right] , s_i       \right] \\
& - \sum_{\alpha=1}^{r+1} (-1)^{\alpha+1} \left[\psi_i\left( T_1,..., \hat{T}_\alpha, ..., T_{r+1} \right), \phi_i\left(  T_\alpha  \right) \right] s_i + \sum_{\alpha < \beta} (-1)^{\alpha+\beta} \varphi_i\left(\left[ T_\alpha, T_\beta\right], T_1,..., \hat{T}_\alpha, ..., \hat{T}_\beta,..., T_{r+1} \right)s_i\\
&- \sum_{\alpha <\beta} (-1)^{\alpha+ \beta}\left[ \psi_i\left(\left[ T_\alpha, T_\beta \right], T_1,..., \hat{T}_\alpha, ..., T_\beta ,..., T_{r+1} \right)    , s_i \right] 
\end{align*}}}

On the other hand,
\begin{align*}
&M_{r+1}\circ d_L^r(\eta)(T_1,..., T_{r+1}) = M_{r+1}\circ d_L^r(\varphi_i, \psi_i)(T_1,..., T_{r+1})\\
&= \sum_{\alpha=1}^{r+1} (-1)^{\alpha+1} \left[ T_\alpha, \varphi\left( T_1,..., \hat{T}_\alpha,..., T_{r+1} \right) \right] s_i + \sum_{\alpha <\beta} (-1)^{\alpha+\beta} \varphi_i\left( \left[ T_\alpha, T_\beta \right], T_1,... \hat{T}_\alpha,..., \hat{T}_\beta,..., T_{r+1} \right) s_i  \\
&- \sum_{\alpha=1}^{r+1}(-1)^{\alpha+1}\left[ \psi_i\left( T_i^1,..., \hat{T}_\alpha, ..., T_{r+1} \right), \phi_i(T_\alpha)\right] s_i,           \\
&-\left[    \sum_{\alpha=1}^{r+1}(-1)^\alpha \left[ T_\alpha, \psi_i\left(T_i,..., \hat{T}_\alpha, ..., T_{r+1} \right) \right] + \sum_{\alpha<\beta}(-1)^{\alpha+\beta}  \psi_i \left(\left[ T_\alpha, T_\beta\right], T_1,..., \hat{T}_\alpha,..., \hat{T}_\beta,..., T_{r+1}   \right)   , s_i    \right]
\end{align*}

Therefore the diagram induces the linear map
\begin{align*}
M_1:\mathbb{H}^1\left( X, \mathcal{E}_L^\bullet \right) \to \textnormal{Hom}\left( \mathbb{H}^0\left( X, L^\bullet \right) , \mathbb{H}^1\left( X, L^\bullet \right) \right)
\end{align*}
Let $\eta\in \mathbb{H}^1\left( X, \mathcal{E}_L^\bullet \right)$ be represented by the \v Cech cocycle $\left\{ \overline{\left(\varphi_i, \psi_i\right)} \right\} \bigoplus \left\{ \left(a_{ij}, d_{ij}\right) \right\} \in C^0\left(\mathcal{U}, \mathcal{E}_L^1/\mathcal{E}_G^1 \right)\bigoplus C^0\left( \mathcal{U}, \mathcal{E}_L \right)$. Here we consider $(a_{ij}, d_{ij})$ in $\mathcal{O}_X|_{U_{ij}}\bigoplus T_X|_{U_{ij}}\subset \mathcal{O}_X|_{U_j}\bigoplus T_X|_{U_j}$. Then 
\begin{align*}
M_1(\eta):\mathbb{H}^0\left( X, L^\bullet \right) &\to \mathbb{H}^1\left( X, L^\bullet \right) \\
 \{s_i\} &\mapsto \left\{\left(s_i \varphi_i(-) -\left[\psi_i(-), s_i \right] \right)    \right\}\bigoplus \left\{ \left(s_j a_{ij} + \left[ d_{ij}, s_j \right]\right) \right\}
\end{align*}

\begin{definition}
Let $A\in \bold{Art}$ and $\left( \mathcal{X}, T_{\mathcal{F}}, \mathcal{L}, \nabla_\mathcal{L} \right)$ be an infinitesimal deformation of $(X, T_{\mathcal{F}_0}, L, \nabla_L)$ over $\textnormal{Spec}(A)$. Then we say that a section $s\in \mathbb{H}^0\left( X, L^\bullet \right)$ extends to $(\mathcal{L}, \nabla_\mathcal{L})$ if
\begin{align*}
s \in \textnormal{Im}\left[ \mathbb{H}^0\left( \mathcal{X}, \mathcal{L}^\bullet \right) \to \mathbb{H}^0\left( X, L^\bullet\right)   \right]
\end{align*}

\end{definition}

\begin{proposition}
Let $(X, T_{\mathcal{F}_0})$ be a foliated nonsingular variety with $T_{\mathcal{F}_0}$ locally free, and $(L, \nabla_L)$ a foliated invertible sheaf on $(X, T_{\mathcal{F}_0})$, and $\left( \mathcal{X}, T_\mathcal{F}, \mathcal{L}, \nabla_\mathcal{L} \right)$ be a first-order simultaneous deformation of $(X, T_{\mathcal{F}_0} , L, \nabla_L)$ over $\textnormal{Spec}(k[\epsilon])$ defined by a cohomology class $\eta\in \mathbb{H}^1\left( X, \mathcal{E}_L^\bullet \right)$. Then a section $s\in \mathbb{H}^0\left( X, L^\bullet  \right)$ extends to a section $\tilde{s} \in \mathbb{H}^0\left( \mathcal{X}, \mathcal{L}^\bullet \right)$ of $(\mathcal{L}, \nabla_\mathcal{L})$ if and only if $s\in \textnormal{ker}(M_1(\eta))$.
\end{proposition}

\begin{proof}
Let $(L, \nabla_L)$ be represented by $\left( \{\phi_i\}, \{f_{ij}\} \right)\in C^0\left( \mathcal{U}, \mathscr{H}om_{\mathcal{O}_X}\left( T_{\mathcal{F}_0}, \mathcal{O}_X \right)\right) \bigoplus C^1\left(\mathcal{U}, \mathcal{O}_X^* \right)$, and let $\eta=\left(\mathcal{X}, T_\mathcal{F}, \mathcal{L}, \nabla_\mathcal{L} \right)$ by $\left\{\varphi_i, \psi_i \right\} \bigoplus \left\{a_{ij}, d_{ij} \right\} \in C^0\left(\mathcal{U}, \mathcal{E}_L^1/\mathcal{G}_L^1 \right)\bigoplus C^1\left( \mathcal{U}, \mathcal{E}_L \right)$ for an affine open covering $\mathcal{U}=\{U_i\}$ of $X$. Then $(\mathcal{X}, T_{\mathcal{F}}, \mathcal{L}, \nabla_\mathcal{L})$ is described by the following data: foliated isomorphisms $\textnormal{Id}+\epsilon d_{ij}: \left( \Gamma\left( U_{ij}, \mathcal{O}_X \right) , T_{\mathcal{F}_j} \right) \to \left( \Gamma(U_{ij},  \mathcal{O}_X), T_{\mathcal{F}_i}\right)$ where $T_{\mathcal{F}_i}$ is generated by $T_{0i}^\alpha + \epsilon \psi_i(T_{0i}^\alpha)$ for $\alpha=1,...,p$, and $(\mathcal{L}, \nabla_{\mathcal{L}})$ is represented by $F_{ij}= f_{ij}+ \epsilon a_{ij}f_{ij}$ and $\Phi_i$ such that $\Phi_i(T_{0i}^\alpha+\epsilon \psi_i(T_{0i}^\alpha))=\phi_i(T_{0i}^\alpha)+ \epsilon \varphi_i(T_{0i}^\alpha)$ (as in the proof of Proposition \ref{mt3}). Let $s=\{s_i\}\in \mathbb{H}^0\left( X, L^\bullet \right)$ with $s_i= f_{ij}s_j$ and $[T_{0i}^\alpha, s_i]- s_i\phi_i(T_{0i}^\alpha)=0,\alpha=1,..., p$. Then $M_1(\eta)(s)$ is represented by $ \left\{\left( T_{0i}^\alpha \mapsto s_i \varphi_i (T_{0i}^\alpha )-\left[\psi_i(T_{0i}^\alpha), s_i \right] \right)    \right\}\bigoplus \left\{ \left(s_j a_{ij} + \left[ d_{ij}, s_j \right]\right) \right\} \in C^0\left( \mathcal{U}, \mathscr{H}om_{\mathcal{O}_X}\left( T_{\mathcal{F}_0}, L \right) \right) \bigoplus C^1\left( \mathcal{U}, L  \right)$. In order for $s$ to extend to a section $\tilde{s}\in \mathbb{H}^0\left( \mathcal{X}, \mathcal{L}^\bullet \right)$, it is necessary and sufficient that there exist $\{t_i\}\in C^0\left(\mathcal{U}, \mathcal{O}_X \right)$ such that $\left(\textnormal{Id}-\epsilon d_{ij} \right)(F_{ij})\cdot \left( s_j + \epsilon t_j \right)= \left( \textnormal{Id} - \epsilon d_{ij} \right)(s_i+\epsilon t_i)$ on $U_{ij}\subset U_j$ and $[T_{0i}^\alpha + \epsilon \psi_i(T_{0i}^\alpha), s_i+ \epsilon t_i]- (s_i+ \epsilon t_i) \cdot \Phi_i\left( T_{0i}^\alpha + \epsilon \psi_i(T_{0i}^\alpha) \right)=0$ on $U_i$. Then we have $\left(\textnormal{Id}- \epsilon d_{ij}\right)\left( f_{ij}+\epsilon a_{ij}f_{ij} \right)\cdot \left(s_j + \epsilon t_j \right)= s_i+ \epsilon t_i- \epsilon \left[ d_{ij}, s_i \right]$, so that $-\left[ d_{ij}, f_{ij}\right]s_j + a_{ij}f_{ij} s_j+ f_{ij}t_j= t_i- \left[ d_{ij}, s_i \right]$. This implies that $\left[ d_{ij}, s_j \right] + a_{ij}s_j = f_{ji}t_i - t_j$. On the other hand, $\left[ T_{0i}^\alpha + \epsilon \psi_i(T_{0i}^\alpha), s_i +\epsilon t_i \right] -  (s_i+ \epsilon t_i)\left(\phi_i(T_{0i}^\alpha)+ \epsilon \varphi_i(T_{0i}^\alpha) \right)=0$ implies $ [T_{0i}^\alpha, t_i]-t_i \phi_i(T_{0i}^\alpha)= s_i\varphi_i(T_{0i}^\alpha)- \left[ \psi_i(T_{0i}^\alpha),s_i\right]$, so that the $1$-cocycle $\left(\left\{s_i\varphi_i(-)-\left[ \psi_i(-), s_i\right] \right\},\left\{ \left[ d_{ij}, s_j \right] + a_{ij}s_j \right\} \right)\in C^0\left(\mathcal{U}, \mathscr{H}om_{\mathcal{O}_X}\left(T_{\mathcal{F}_0}, L \right) \right)\bigoplus C^1\left(\mathcal{U}, L \right)$ is a coboundary in the following \v Cech resolution of $L^\bullet$:
\begin{center}
$\begin{CD}
\cdots\\
@A\nabla_L^0 AA \\
C^0\left( \mathcal{U}, \mathscr{H}om_{\mathcal{O}_X}\left( T_{\mathcal{F}_0}, L \right)\right) @>\delta>> \cdots \\
@A\nabla_L^0 AA @A\nabla_L^0 AA \\
C^0\left(\mathcal{U}, L \right) @>-\delta>> C^1\left(\mathcal{U},L \right) @>\delta>> \cdots
\end{CD}$
\end{center}
Hence we have $M_1(\eta)(s)=0$.
\end{proof}

\section{Deformations of foliated vector bundles associated to $(X, T_{\mathcal{F}_0})$ under the trivial deformation of $X$ }

\begin{definition}
Let $\left(X, T_{\mathcal{F}_0}\right)$ be a foliated nonsingular variety with $T_{\mathcal{F}_0}$ locally free. Let $(G,\nabla_G)$ be a foliated $\mathcal{O}_X$-module with the bracket $\left\{-,- \right\}_G$ which is locally free of finite rank. Then we say that $\left(G, \nabla_G \right)$ is a foliated vector bundle on $\left( X, T_{\mathcal{F}_0} \right)$.
\end{definition}

\begin{remark}\label{v1}
 Let $\mathcal{U}=\{U_i\}$ be an affine open cover of $X$ such that $G$ is trivialized on $U_i$, i.e. $G|_{U_i}\cong \bigoplus^n \mathcal{O}_X|_{U_i}$. Let $G|_{U_i}$ be trivialized by $e_i^1,...,e_i^n\in \Gamma\left(U_i, G\right)$ for each $i$, in other words, $e_i^\alpha$ corresponds to $\left(0,..., \overbrace{1}^{\alpha-\textnormal{th}},...,0\right)\in \bigoplus^n\Gamma\left(U_i, \mathcal{O}_X \right)$, and  on $U_i\cap U_j$, $e_i^\alpha=\sum_{\beta=1}^n G_{ij}^{\alpha\beta} e_j^\beta$ for $G_{ij}^{\alpha\beta}\in \Gamma\left(U_{ij}, \mathcal{O}_X\right),\alpha=1,...,n$. We will describe $\left\{-,- \right\}_G$ in terms of the basis $\left\{e_i^1,...,e_i^n\right\}$ on $U_i$. Let $\Gamma\left(U_i, T_{\mathcal{F}_0}\right)$ be generated by $T_{0i}^1,...,T_{0i}^p\in \Gamma\left(U_i, T_X\right)$ and $T_{0i}^\alpha=\sum_{\beta=1}^p r_{0ij}^{\alpha\beta} T_{0j}^\beta$ where $r_{0i}^{\alpha \beta}\in \Gamma\left(U_{ij}, \mathcal{O}_X\right), \alpha=1,...,p$. Then we have
\begin{enumerate}
\item $\sum_{\beta=1}^n G_{ij}^{\alpha\beta} G_{jk}^{\beta\gamma}=G_{ik}^{\alpha\gamma}, \alpha,\gamma=1,...,n$ on $U_{ijk}$.
\item $\nabla_G^1\nabla_G^0\left(e_i^\alpha\right)=0$, i.e. $\left\{T_1,\left\{T_2, e_i^\alpha \right\}_G\right\}_G=\left\{T_2,\left\{T_1, e_i^\alpha \right\}_G\right\}_G+ \left\{\left[T_1,T_2 \right],e_i^\alpha \right\}_G$ for $T_1,T_2\in T_{\mathcal{F}_0}$.
\item $\left\{T, e_i^\alpha \right\}_G=\left\{T, \sum_{\beta=1}^n G_{ij}^{\alpha\beta} e_j^\beta \right\}_G =\sum_{\beta=1}^n \left[T, G_{ij}^{\alpha\beta} \right]e_j^\beta +\sum_{\beta=1}^n G_{ij}^{\alpha\beta}\left\{T, e_j^\beta \right\}_G$ for $T\in T_{\mathcal{F}_0}$. In other words,
\begin{align*}
\nabla_G^0 \left(e_i^\alpha \right)\left(T\right)=\sum_{\beta=1}^n \left[T, G_{ij}^{\alpha\beta}\right] e_j^\beta +\sum_{\beta=1}^n G_{ij}^{\alpha\beta}\nabla_G^0\left(e_j^\beta\right)\left(T\right)
\end{align*}
\end{enumerate}
  We recall that $\left(\mathscr{H}om_{\mathcal{O}_X}\left( G, G \right), \left\{-,- \right\}_{\mathscr{H}om}\right)$ is a foliated $\mathcal{O}_X$-module via $\left\{T, \phi \right\}_{\mathscr{H}om}(a)= \left\{T,\phi(a)\right\}_{G}-\phi \left(\left\{T, a\right\}_G \right) $ for $T\in T_X, a\in G, \phi\in \mathscr{H}om_{\mathcal{O}_X}\left(G, G\right)$, so that we have a complex of sheaves
{\Small{\begin{align*}
\mathscr{H}om_{\mathcal{O}_X}\left( G, G\right)^\bullet:\mathscr{H}om_{\mathcal{O}_X}\left( G, G \right) \xrightarrow{ \nabla_{\mathscr{H}om}^0}\ \mathscr{H}om_{\mathcal{O}_X}\left(  T_{\mathcal{F}_0}, \mathscr{H}om_{\mathcal{O}_X}\left(G, G \right) \right) \xrightarrow{\nabla_{\mathscr{H}om}^1} \mathscr{H}om_{\mathcal{O}_X}\left( \bigwedge^2 T_{\mathcal{F}_0}, \mathscr{H}om_{\mathcal{O}_X}\left(G, G \right) \right)  \xrightarrow{\nabla_{\mathscr{H}om}^2} \cdots
\end{align*}}}
Let $\mathcal{U}=\left\{U_i \right\}$ be an affine open cover of $X$ such that $G$ is trivialized as above. Let $\varphi_i\in \mathscr{H}om_{\mathcal{O}_X}\left(G, G \right)|_{U_i}$. Then we have
\begin{align*}
\nabla_{\mathscr{H}om}\left(\varphi_i\right)\left(T\right)\left(e_i^\alpha \right)= \left\{T, \varphi_i \right\}_{\mathscr{H}om} \left(e_i^\alpha \right) = \left\{T, \varphi_i\left(e_i^\alpha\right)\right\}_G-\varphi_i\left(\left\{T, e_i^\alpha\right\}_G\right)
\end{align*}
\end{remark}

\begin{definition}
Let $\left(X, T_{\mathcal{F}_0}\right)$ be a foliated nonsingular variety with $T_{\mathcal{F}_0}$ locally free and $\left(G, \nabla_G\right)$ be a foliated vector bundle on $\left(X, T_{\mathcal{F}_0}\right)$. An infinitesimal deformation of $\left(G, \nabla_G\right)$ over $A\in \bold{Art}$ is a $T_{\mathcal{F}_0}$-vector bundle $\left(\mathscr{G}, \nabla_{\mathscr{G}}\right)$ over $A$ on $\left(X\times_{\textnormal{Spec}(k)} \textnormal{Spec}(A), T_{\mathcal{F}_0} \right)$ such that $\left(G, \nabla_G \right)=\left(\mathscr{G}, \nabla_{\mathscr{G}} \right)|_{\left(X, T_{\mathcal{F}_0}\right)}$ $($recall \textnormal{Definition \ref{i15}}$)$. Two infinitesimal deformations $\left(\mathscr{G}, \nabla_\mathscr{G}\right)$ and $\left(\mathscr{G}', \nabla_{\mathscr{G}'}\right)$ of $\left( G, \nabla_G \right)$ over $A$ are isomorphic if there is an isomorphism $\left(\mathscr{G}, \nabla_{\mathscr{G}} \right)\cong \left(\mathscr{G}', \nabla_{\mathscr{G}'} \right)$ of foliated $\mathcal{O}_{X\times_{\textnormal{Spec}(k)} \textnormal{Spec}(A)}$-modules inducing the identity on $\left(G, \nabla_G\right)$. Then we can define a functor of Artin rings
\begin{align*}
\textnormal{Def}_{\left(G, \nabla_G\right)}:\bold{Art}&\to \left(\textnormal{Sets} \right)\\
                                                           A&\mapsto \left\{\text{infinitesimal deformations of $\left(G, \nabla_G\right)$ over $A$}    \right\}/\textnormal{isomorphisms}
\end{align*}
\end{definition}

We show that deformations of a foliated vector bundle $\left( G, \nabla_G \right)$ associated to a foliated nonsingular variety $\left(X, T_{\mathcal{F}_0}\right)$ with $T_{\mathcal{F}_0}$ locally free is controlled by the above complex of sheaves $\mathscr{H}om_{\mathcal{O}_X}\left( G, G \right)^\bullet$.

\begin{proposition}\label{dv20}
Let  $\left(X, T_{\mathcal{F}_0}\right)$ be a foliated nonsingular variety with $T_{\mathcal{F}_0}$ locally free and $\left(G, \nabla_G\right)$ be a foliated vector bundle of rank $n$ on $\left(X, T_{\mathcal{F}_0}\right)$. Then
\begin{enumerate}
\item There is $1-1$ correspondence 
\begin{align*}
\textnormal{Def}_{\left(G, \nabla_G\right)} \left(k[\epsilon]\right)\cong  \mathbb{H}^1\left(X, \mathscr{H}om_{\mathcal{O}_X}\left(G, G\right)^\bullet \right)
\end{align*}
\item Let $A\in \bold{Art}$ and $\eta=\left( \mathscr{G}, \nabla_\mathscr{G} \right)$ be an infinitesimal deformation of $\left(G, \nabla_G\right)$ over $A$. Then, to every small extension $e:0\to (t) \to \tilde{A} \to A \to 0$, we can associate an element $o_\eta(e)\in \mathbb{H}^2\left(X, \mathscr{H}om_{\mathcal{O}_X}\left( G, G\right)^\bullet \right)$, called the obstruction lifting of $\eta$ to $\tilde{A}$, which is $0$ if and only if a lifting of $\eta$ exists.
\end{enumerate}
\end{proposition}

\begin{proof}
Let $\mathcal{U}=\left\{U_i \right\}$ be an affine open covering of $X$ such that $G|_{U_i}\cong \bigoplus^n \mathcal{O}_X|_{U_i}$ as in Remark \ref{v1}. We keep the notations in Remark \ref{v1}.  Let $\left(\mathscr{G}, \nabla_{\mathscr{G}}\right)$ be a first-order deformation of $\left(G, \nabla_G\right)$ over $k\left[\epsilon\right]$ with the bracket $\left\{- , - \right\}_\mathscr{G}$. We may assume that for each $i$, $\mathscr{G}|_{U_i} \cong \bigoplus^n \mathcal{O}_{X\times_{\textnormal{Spec}(k)} \textnormal{Spec}\left(k[\epsilon]\right)}|_{U_i} \cong \bigoplus^n \mathcal{O}_X|_{U_i}\otimes k[\epsilon]$ which induces $G|_{U_i} \cong \bigoplus^n \mathcal{O}_X|_{U_i}$ as in Remark \ref{v1}, so that we have $\Gamma\left(U_i, \mathscr{G} \right) \cong \Gamma\left( U_i, G \right)\otimes k[\epsilon]$ for each $i$. Let $c_{ji}:\Gamma \left(U_{ij}, G\right)\otimes k[\epsilon]\subset \Gamma\left(U_i, G\right)\otimes k[\epsilon]\to \Gamma(U_{ij}, G)\otimes k[\epsilon] \subset \Gamma\left(U_j, G\right)\otimes k[\epsilon]$ be the transition map of $\mathscr{G}$ on $U_{ij}$, so that we have $c_{ji}\left(e_i^\alpha\right)=\sum_{\beta=1}^n \left(G_{ij}^{\alpha\beta}+\epsilon G_{ij}'^{\alpha\beta}\right)e_j^\beta,\alpha=1,...,n$ for some $G_{ij}'^{\alpha\beta}\in \Gamma(U_{ij}, \mathcal{O}_X)$.  We define $G_{ij}\in \Gamma \left(U_{ij}, \mathscr{H}om_{\mathcal{O}_X}\left(G, G\right)\right)$ by
\begin{align*}
G_{ij}':\Gamma\left(U_{ij}, G\right) &\mapsto \Gamma\left( U_{ij}, G\right)\\
              e_i^\alpha &\mapsto \sum_{\beta=1}^n G_{ij}'^{\alpha\beta} e_j^\beta
\end{align*}
and then linearly extends to $\Gamma\left(  U_{ij}, G \right)$. We note that
\begin{align} \label{b1}
e_i^\alpha&=c_{ik}c_{kj}c_{ji}(e_i^\alpha)= c_{ik}c_{kj}\left(\sum_{\beta=1}^n\left(G_{ij}^{\alpha\beta}+\epsilon G_{ij}'^{\alpha\beta}\right)e_j^\beta \right)=c_{ik}\left(\sum_{\beta,\gamma=1}^n \left(G_{ij}^{\alpha\beta}+\epsilon G_{ij}^{\beta\gamma} \right)\left(G_{jk}^{\beta\gamma}+\epsilon G_{jk}^{\beta\gamma} \right)e_k^\beta \right)\\
               &=\sum_{\beta,\gamma,\eta=1}^n \left(G_{ij}^{\alpha\beta}+\epsilon G_{ij}'^{\alpha\beta} \right)\left(G_{jk}^{\beta\gamma}+\epsilon G_{jk}'^{\beta\gamma} \right) \left(G_{ki}^{\gamma\eta} + \epsilon G_{ki}'^{\gamma\eta} \right) e_i^\eta \notag 
\end{align}
By considering the coefficient of $\epsilon$ in (\ref{b1}), we have
\begin{align}
&\sum_{\eta=1}^n\left(\sum_{\beta=1}^n G_{ij}'^{\alpha\beta} G_{ji}^{\beta\eta}  +\sum_{\beta,\gamma=1}^n G_{ij}^{\alpha\beta} G_{jk}'^{\beta\gamma} G_{ki}^{\gamma\eta} + \sum_{\gamma=1}^n G_{ik}^{\alpha\gamma}  G_{ki}'^{\gamma\eta} \right)e_i^\eta=\sum_{\beta=1}^n G_{ij}'^{\alpha\beta} e_j^\beta +\sum_{\beta,\gamma=1}^n G_{ij}^{\alpha\beta} G_{jk}'^{\beta\gamma} e_k^\gamma +\sum_{\gamma=1}^n G_{ik}^{\alpha\gamma} G_{ki}'^{\gamma\eta} e_i^\eta \notag \\
&=G_{ij}'(e_i^\alpha)+ G_{jk}'(e_i^\alpha)+ G_{ki}'(e_i^\alpha)=0 \label{b9}
\end{align}
On the other hand, we recall that $\Gamma\left(U_i, T_{\mathcal{F}_0}\right)$ is generated by $T_{0i}^1,...,T_{0i}^p$ with $T_{0i}^\alpha= \sum_{\beta=1}^p r_{0ij}^{\alpha\beta} T_{0j}^\beta$ for $r_{0ij}^{\alpha\beta}\in \Gamma\left(U_{ij}, \mathcal{O}_X\right)$ and $\left[ T_{0i}^\alpha, T_{0i}^\beta \right] = \sum_{\gamma=1}^p g_{0i\alpha\beta}^\gamma T_{0i}^\gamma$ for some $g_{0i\alpha\beta}^\gamma \in \Gamma\left( U_i, \mathcal{O}_X \right)$, and let $\left\{T_{0i}^\alpha, e_i^\gamma\right\}_G=\sum_{\beta=1}^n R_{\alpha\gamma}^\beta e_i^\beta$ for some $R_{i\alpha\gamma}^\beta\in \Gamma\left(U_i, \mathcal{O}_X\right)$. Then $\left\{T_{0i}^\alpha, e_i^\gamma\right\}_\mathscr{G}= \sum_{\beta=1}^n\left(R_{i\alpha\gamma}^\beta+ \epsilon W_{i\alpha\gamma}^\beta  \right)e_i^\beta$ for some $W_{i\alpha\gamma}^\beta \in \Gamma\left(U_i, \mathcal{O}_X\right)$.  We define an element $W_i\in \Gamma\left( U_i, \mathscr{H}om_{\mathcal{O}_X}\left( T_{\mathcal{F}_0} , \mathscr{H}om_{\mathcal{O}_X}\left( G ,  G \right) \right) \right)$ by
\begin{align*}
 W_i:\Gamma\left(U_i, T_{\mathcal{F}_0}\right) &\to \Gamma\left(U_i, \mathscr{H}om_{\mathcal{O}_X}\left(G, G\right)\right)\\
                                     T_{0i}^\alpha & \mapsto \left(  e_i^\gamma \mapsto \sum_{\beta=1}^n W_{i\alpha\gamma}^\beta e_i^\beta \right)
\end{align*}
and then linearly extends to $\Gamma\left( U_i, T_{\mathcal{F}_0}\otimes G^* \right)$. We note that
\begin{align} \label{b2}
& \left\{ T_{0i}^\alpha, e_i^\gamma \right\}_\mathscr{G} =\sum_{\beta=1}^n \left( R_{i\alpha\gamma}^\beta+ \epsilon W_{i\alpha\gamma}^\beta \right) e_i^\beta \Longrightarrow c_{ji}\left(\left\{ T_{0i}^\alpha, e_i^\gamma\right\}_\mathscr{G}\right)= \sum_{\beta,\eta =1}^n \left( R_{i\alpha\gamma}^\beta+ \epsilon W_{i\alpha\gamma}^\beta  \right)\left( G_{ij}^{\beta\eta}+\epsilon G_{ij}'^{\beta\eta} \right) e_j^\eta 
\end{align}
and on the other hand, we note that
\begin{align} \label{b3}
&\left\{ T_{0i}^\alpha, c_{ji}(e_i^\gamma) \right\}_{\mathscr{G}}=\left\{ T_{0i}^\alpha, \sum_{\eta=1}^n \left(G_{ij}^{\gamma\eta}+\epsilon G_{ij}'^{\gamma\eta} \right) e_j^\eta \right\}_\mathscr{G} = \sum_{\eta=1}^n \left[T_{0i}^\alpha, G_{ij}^{\gamma\eta}+\epsilon G_{ij}'^{\gamma\eta}\right] e_j^\eta+ \sum_{\eta=1}^n \left(G_{ij}^{\gamma\eta}+\epsilon G_{ij}'^{\gamma\eta} \right)\left\{ T_{0i}^\alpha, e_j^\eta \right\}_{\mathscr{G}}\\
 &=\sum_{\eta=1}^n \left[ T_{0i}^\alpha, G_{ij}^{\gamma\eta}\right] e_j^\eta  + \epsilon \sum_{\eta=1}^n \left[ T_{0i}^\alpha, G_{ij}'^{\gamma\eta} \right] e_j^\eta + \sum_{\eta=1}^n \sum_{\beta=1}^p \left(G_{ij}^{\gamma\eta}+\epsilon G_{ij}'^{\gamma\eta} \right) r_{0ij}^{\alpha\beta}\{T_{0j}^\beta, e_j^\eta\}_{\mathscr{G}} \notag \\
 &= \sum_{\eta=1}^n \left[ T_{0i}^\alpha, G_{ij}^{\gamma\eta}\right] e_j^\eta  + \epsilon \sum_{\eta=1}^n \left[ T_{0i}^\alpha, G_{ij}'^{\gamma\eta} \right] e_j^\eta + \sum_{\eta=1}^n \sum_{\beta=1}^p \sum_{\delta=1}^n \left(G_{ij}^{\gamma\eta}+\epsilon G_{ij}'^{\gamma\eta}\right) r_{0ij}^{\alpha\beta}\left( R_{j\beta\eta}^\delta+ \epsilon W_{j\beta\eta}^\delta \right) e_j^\delta \notag
\end{align}
By considering the coefficient of $\epsilon$ of $\left(\ref{b2} \right)$ and $(\ref{b3})$, we have
\begin{align} \label{b4}
\sum_{\beta, \eta=1}^n R_{i\alpha \gamma}^\beta G_{ij}'^{\beta \eta} e_j^\eta + \sum_{\beta, \eta=1}^n W_{i\alpha \gamma}^\beta G_{ij}^{\beta \eta} e_j^\eta= \sum_{\eta=1}^n \left[ T_{0i}^\alpha, G_{ij}'^{\gamma \eta} \right] e_j^\eta + \sum_{\eta, \delta=1}^n \sum_{\beta=1}^p G_{ij}'^{\gamma \eta} r_{0ij}^{\alpha\beta} R_{j\beta \eta}^\delta e_j^\delta + \sum_{\eta, \delta=1}^n  \sum_{\beta=1}^p G_{ij}^{\gamma \eta} r_{0ij}^{\alpha\beta} W_{j\beta \eta}^\delta e_j^\delta
\end{align}
Then we have from $(\ref{b4})$
\begin{align}\label{b8}
&W_j\left(T_{0i}^\alpha \right)\left(e_i^\gamma\right)- W_i\left(T_{0i}^\alpha\right)\left(e_i^\gamma\right)+ \nabla_{\mathscr{H}om}^0 \left(G_{ij}' \right)\left(T_{0i}^\alpha\right)\left(e_i^\gamma\right)\\
&=W_j\left(\sum_{\beta=1}^p r_{0ij}^{\alpha\beta} T_{0j}^\beta \right)\left(\sum_{\eta=1}^n G_{ij}^{\gamma\eta} e_j^\eta \right) - \sum_{\beta=1}^n W_{i\alpha\gamma}^\beta e_i^\beta  + \left\{T_{0i}^\alpha, G_{ij}' \right\}_{\mathscr{H}om} \left(e_i^\gamma\right) \notag \\
&=\sum_{\beta=1}^p \sum_{\eta=1}^n r_{0ij}^{\alpha\beta} G_{ij}^{\gamma\eta} W_j\left(T_{0j}^\beta\right)(e_j^\eta) -\sum_{\beta=1}^n W_{i\alpha\gamma}^\beta e_i^\beta+ \left\{T_{0i}^\alpha, G_{ij}'(e_i^\gamma)\right\}_G- G_{ij}' \left( \left\{T_{0i}^\alpha, e_i^\gamma \right\}_G \right) \notag \\
&= \sum_{\beta=1}^p \sum_{\eta,\delta=1}^n r_{0ij}^{\alpha\beta} G_{ij}^{\gamma\eta} W_{j\beta\eta}^\delta e_j^\delta - \sum_{\beta=1}^n W_{i\alpha\gamma}^\beta e_i^\beta +\left\{ T_{0i}^\alpha , \sum_{\eta=1}^n G_{ij}'^{\gamma\eta} e_j^\eta \right\}_G - G_{ij}'\left( \sum_{\beta=1}^n R_{i\alpha\gamma}^\beta e_i^\beta \right) = 0 \notag
\end{align}

Since we have
\begin{align}
&\left\{T_{0i}^\alpha, \left\{T_{0i}^\beta, e_i^\gamma \right\}_\mathscr{G} \right\}_\mathscr{G} =\left\{T_{0i}^\beta, \left\{ T_{0i}^\alpha, e_i^\gamma \right\}_\mathscr{G} \right\}_\mathscr{G}  + \left\{ \left[T_{0i}^\alpha, T_{0i}^\beta \right], e_i^\gamma \right\}_{\mathscr{G}} \notag \\
&\Longrightarrow \left\{ T_{0i}^\alpha,  \sum_{\eta=1}^n \left( R_{i\beta \gamma}^\eta + \epsilon W_{i\beta \gamma}^\eta \right) e_i^\eta \right\}_{\mathscr{G}} = \left\{ T_{0i}^\beta, \sum_{\eta=1}^n \left( R_{i\alpha \gamma}^\eta + \epsilon W_{i\alpha \gamma}^\eta \right) e_i^\eta \right\}_{\mathscr{G}} + \sum_{\eta=1}^p \sum_{\xi=1}^n g_{0i\alpha\beta}^\eta\left( R_{i\eta \gamma}^\xi + \epsilon W_{i\eta \gamma}^\xi \right) e_i^\xi  \notag \\
&\Longrightarrow \sum_{\eta=1}^n \left[ T_{0i}^\alpha , R_{i\beta \gamma}^\eta + \epsilon W_{i\beta \gamma}^\eta \right] e_i^\eta  + \sum_{\eta, \xi=1}^n \left( R_{i\beta \gamma}^\eta + \epsilon W_{i\beta \gamma}^\eta \right) \left( R_{i\alpha \eta}^\xi + \epsilon W_{i\alpha \eta}^\xi \right) e_i^\xi \notag \\
&\,\,\,\,\,\,\,\,\,= \sum_{\eta=1}^n \left[ T_{0i}^\beta, R_{i\alpha \gamma}^\eta + \epsilon W_{i\alpha\gamma}^\eta \right] e_i^\eta + \sum_{\eta, \xi=1}^n \left( R_{i\alpha \gamma}^\eta + \epsilon W_{i\alpha \gamma}^\eta \right) \left( R_{i\beta \eta}^\xi + \epsilon W_{i\beta \eta}^\xi \right) e_i^\xi + \sum_{\eta=1}^p \sum_{\xi=1}^n g_{0i\alpha\beta}^\eta \left( R_{i\eta \gamma}^\xi + \epsilon W_{i\eta \gamma}^\xi \right) e_i^\xi \notag \\
& \Longrightarrow  \left[ T_{0i}^\alpha , W_{i\beta \gamma}^\xi \right] + \sum_{\eta=1}^n R_{i\beta \gamma}^\eta W_{i\alpha \eta}^\xi + \sum_{\eta =1}^n W_{i\beta\gamma}^\eta R_{i\alpha \eta}^\xi + \sum_{\eta=1}^n R_{i\beta \gamma}^\eta W_{i\alpha \eta}^\xi \label{b7}\\
&\,\,\,\,\,\,\,\,\,\,\,= \left[ T_{0i}^\beta ,  W_{i\alpha \eta}^\xi \right] + \sum_{\eta=1}^n W_{i\alpha \gamma}^\eta R_{i\beta \eta}^\xi + \sum_{\eta=1}^n R_{i\alpha \gamma}^\eta W_{i\beta \eta}^\xi + \sum_{\eta=1}^p  g_{0i\alpha\beta}^\eta W_{i\eta \gamma}^\xi, \notag
\end{align}
we see that from $(\ref{b7})$
{\small{\begin{align} \label{b6}
&\nabla_{\mathscr{H}om}^1\left(W_i\right)\left(T_{0i}^\alpha, T_{01}^\beta\right)\left(e_i^\gamma\right)= \left\{T_{0i}^\alpha, W_i\left(T_{0i}^\beta\right)\right\}_{\mathscr{H}om} \left(e_i^\gamma\right)- \left\{T_{0i}^\beta, W_i\left(T_{0i}^\alpha\right)\right\}_{\mathscr{H}om}  \left(e_i^\gamma\right) -W_i\left( \left[T_{0i}^\alpha, T_{0i}^\beta \right]\right) \left(e_i^\gamma\right)  \\
&= \left\{T_{0i}^\alpha, W_i\left(T_{0i}^\beta\right)\left(e_i^\gamma\right) \right\}_G - W_i\left(T_{0i}^\beta\right)\left( \left\{T_{0i}^\alpha, e_i^\gamma \right\}_G \right) - \left\{T_{0i}^\beta, W_i\left(T_{0i}^\alpha\right)\left(e_i^\gamma \right) \right\}_G + W_i \left(T_{0i}^\alpha\right)\left( \left\{T_{0i}^\beta,e_i^\gamma \right\}_G \right)- \sum_{\eta=1}^p g_{0i\alpha\beta}^\eta W_i\left(T_{0i}^\eta \right)\left(e_i^\gamma \right) \notag \\
&= \left\{ T_{0i}^\alpha,  \sum_{\eta=1}^n W_{i\beta\gamma}^\eta e_i^\eta \right\}_G - \sum_{\eta=1}^n R_{i\alpha\gamma}^\eta W_i \left(T_{0i}^\beta\right)\left(e_i^\eta \right) - \left\{ T_{0i}^\beta,  \sum_{\eta=1}^n W_{i\alpha\gamma}^\eta e_i^\eta   \right\}_G + \sum_{\eta=1}^n R_{i\beta\gamma}^\eta W_i \left(T_{0i}^\alpha \right)\left(e_i^\eta \right) - \sum_{\eta, \xi=1}^n g_{0i\alpha\beta}^\eta W_{i\eta \gamma}^\xi e_i^\xi \notag \\
&=\sum_{\xi=1}^n \left[ T_{0i}^\alpha, W_{i\beta\gamma}^\xi \right] e_i^\xi + \sum_{\eta, \xi=1}^n W_{i\beta\gamma}^\eta R_{i\alpha\eta}^\xi e_i^\xi - \sum_{\eta, \xi=1}^n R_{i\alpha\gamma}^\eta W_{i\beta\eta}^\xi e_i^\xi - \sum_{\xi=1}^n \left[T_{0i}^\beta, W_{i\alpha\gamma}^\xi \right] e_i^\xi - \sum_{\eta, \xi=1}^n W_{i\alpha\gamma}^\eta R_{i\beta\eta}^\xi e_i^\xi  + \sum_{\eta, \xi=1}^n R_{i\beta\gamma}^\eta W_{i\alpha\eta}^\xi e_i^\xi  \notag \\
&- \sum_{\eta, \xi=1}^n g_{0i\alpha\beta}^\eta W_{i\eta \gamma}^\xi e_i^\xi = 0 \notag
\end{align}}}
Then $(\ref{b9}),(\ref{b8})$, and $(\ref{b6})$ implies that $\left( \left\{ W_i \right\}, \left\{ G_{ij}'\right\} \right) \in C^0 \left( \mathcal{U}, \mathscr{H}om_{\mathcal{O}_X}\left( T_{\mathcal{F}_0}, \mathscr{H}om_{\mathcal{O}_X}\left( G, G \right) \right) \right) $ $\bigoplus C^1\left( \mathcal{U}, \mathscr{H}om_{\mathcal{O}_X}\left( G, G \right) \right)$ defines a $1$-cocycle in the following \v Cech resolution of $\mathscr{H}om_{\mathcal{O}_X}\left( G, G \right)^\bullet$:
{\Small{\begin{center}
$\begin{CD}
\cdots \\
@A\nabla_{\mathscr{H}om}^2 AA \\
C^0\left(\mathcal{U}, \mathscr{H}om_{\mathcal{O}_X}\left(\bigwedge^2 T_{\mathcal{F}_0}, \mathscr{H}om_{\mathcal{O}_X}\left(G, G \right) \right) \right) @>-\delta>> \cdots \\
@A\nabla_{\mathscr{H}om}^1 AA @A\nabla_{\mathscr{H}om}^1AA \\
C^0\left( \mathcal{U}, \mathscr{H}om_{\mathcal{O}_X}\left(T_{\mathcal{F}_0}, \mathscr{H}om_{\mathcal{O}_X}\left(G, G \right) \right) \right) @>\delta>> C^1\left( \mathcal{U}, \mathscr{H}om_{\mathcal{O}_X}\left(T_{\mathcal{F}_0}, \mathscr{H}om_{\mathcal{O}_X}\left(G, G \right) \right)\right) @>-\delta>> \cdots \\
@A\nabla_{\mathscr{H}om}^0AA @A\nabla_{\mathscr{H}om}^0 AA @A \nabla_{\mathscr{H}om}^0 AA \\
C^0\left( \mathcal{U}, \mathscr{H}om_{\mathcal{O}_X}(G, G) \right) @>-\delta>> C^1\left( \mathcal{U}, \mathscr{H}om_{\mathcal{O}_X}\left( G, G \right)\right) @>\delta>> C^2\left( \mathcal{U}, \mathscr{H}om_{\mathcal{O}_X}\left( G, G \right) \right) @>-\delta>> \cdots
\end{CD}$
\end{center}}}
We show that for two equivalent first-order deformations of $\left( G,\nabla_G\right)$ over $k[\epsilon]$, the associated $1$-cocycles are equivalent. Let $\left( \mathscr{G}', \nabla_{\mathscr{G}'} \right)$ be another deformation of $\left(  G, \nabla_G \right)$ over $k[\epsilon]$ which induces $\left( \left\{ W_i \right\}, \left\{ G_{ij} \right\} \right)\in \mathbb{H}^1\left( X, \mathscr{H}om_{\mathcal{O}_X}\left( G, G \right) \right)$. We have a foliated $\mathcal{O}_{X\times \textnormal{Spec}(k[\epsilon])}$-isomorphism $\left( \mathscr{G}, \nabla_{\mathscr{G}} \right) \cong \left( \mathscr{G}', \nabla_{\mathscr{G}'} \right)$ inducing the identity on $\left( G, \nabla_G \right)$. Then there exist $\Gamma\left(U_i, \mathcal{O}_X \right)\otimes k[\epsilon]$-linear $B_i:\Gamma\left( U_i, G \right)\otimes k[\epsilon] \to \Gamma\left( U_i, G \right) \otimes k[\epsilon]$ such that $B_i\left( e_i^\alpha\right)= \sum_{\beta=1}^n \left(\delta_\alpha^\beta + \epsilon B_i'^{\alpha\beta} \right) e_i^\beta$ for some $B_i'^{\alpha\beta} \in \Gamma\left( U_i, \mathcal{O}_X\right)$ and the following diagram commutes on $U_{ij}$
\begin{center}
$\begin{CD}
\Gamma\left( U_i, G \right)\otimes k[\epsilon] @>B_i>> \Gamma\left(U_i, G \right)\otimes k[\epsilon]\\
@Vc_{ji}'VV @VVc_{ji}V\\
\Gamma\left(U_j, G \right) \otimes k[\epsilon] @>B_j>> \Gamma\left( U_i, G \right)\otimes k[\epsilon]
\end{CD}$
\end{center}
so that we have
\begin{align}
&B_j \circ c_{ji}'\left( e_i^\alpha\right)= c_{ji}\circ B_i\left( e_i^\alpha \right) \Longrightarrow B_j\left(\sum_{\beta=1}^n \left( G_{ij}^{\alpha\beta} + \epsilon G_{ij}''^{\alpha\beta} \right)e_j^\beta \right)= c_{ji}\left( \sum_{\beta=1}^n \left(\delta_\alpha^\beta + \epsilon B_i'^{\alpha\beta} \right) e_i^\beta\right) \notag \\
&\Longrightarrow \sum_{\beta, \gamma=1}^n \left( G_{ij}^{\alpha\beta} + \epsilon G_{ij}''^{\alpha\beta} \right) \left(\delta_\beta^\gamma + \epsilon B_j'^{\beta \gamma} \right)e_j^\gamma = \sum_{\beta, \gamma=1}^n \left( \delta_\alpha^\beta + \epsilon B_i'^{\alpha\beta} \right)\left( G_{ij}^{\beta \gamma} + \epsilon G_{ij}'^{\beta \gamma} \right) e_j^\gamma \notag \\
&\Longrightarrow  G_{ij}''^{\alpha\gamma} + \sum_{\beta=1}^n G_{ij}^{\alpha\beta} B_j'^{\beta \gamma} = \sum_{\beta=1}^n B_i'^{\alpha\beta} G_{ij}^{\beta \gamma} + G_{ij}'^{\alpha \gamma} \label{b10}
\end{align} 
On the other hand, since $B_i$ is a foliated $\mathcal{O}_X\otimes k[\epsilon]$-homomorphism between $\left( \mathscr{G}' , \nabla_{\mathscr{G}'} \right)$ and $\left( \mathscr{G}, \nabla_\mathscr{G} \right)$ on $U_i$, we have
{\small{\begin{align}
&B_i\left( \left\{ T_{0i}^\alpha, e_i^\gamma \right\}_{\mathscr{G}'} \right) = \left\{ T_{0i}^\alpha, B_i\left( e_i^\gamma \right)\right\}_{\mathscr{G}} \Longrightarrow B_i\left( \sum_{ \eta=1}^n \left( R_{i\alpha \gamma}^\eta + \epsilon W_{i\alpha \gamma}'^\eta \right) e_i^\eta \right) =\left\{ T_{0i}^\alpha, e_i^\gamma + \epsilon \sum_{\eta=1}^n B_i'^{\gamma \eta} e_i^\eta \right\}_{\mathscr{G}} \notag \\
&\Longrightarrow \sum_{\eta=1}^n \left( R_{i\alpha \gamma}^\eta + \epsilon W_{i\alpha \gamma}'^\eta \right)\left( e_i^\eta + \epsilon \sum_{\delta=1}^n B_i'^{\eta \delta} e_i^\delta \right) = \sum_{\eta=1}^n \left( R_{i\alpha \gamma}^\eta + \epsilon W_{i\alpha \gamma}^\eta \right) e_i^\eta + \epsilon \sum_{\eta=1}^n \left[ T_{0i}^\alpha, B_i'^{\gamma \eta} \right] e_i^\eta + \epsilon\sum_{\eta, \delta=1}^n  B_i'^{\gamma \eta}\left( R_{i\alpha \eta}^\delta + \epsilon W_{i\alpha \eta}^\delta \right)e_i^\delta \notag \\
&\Longrightarrow  W_{i\alpha \gamma}'^\eta + \sum_{\delta=1}^n R_{i\alpha \gamma}^\delta B_i'^{\delta \eta}  = W_{i\alpha \gamma}^\eta + \left[ T_{0i}^\alpha, B_i'^{\gamma \eta} \right] + \sum_{\delta=1}^n B_i'^{\gamma \delta} R_{i\alpha \delta}^\eta  \label{b11}
\end{align}}}
We define $B_i'\in \Gamma\left(U_i, \mathscr{H}om_{\mathcal{O}_X}\left( G, G \right) \right)$ by
\begin{align*}
B_i': \Gamma\left( U_i, G \right) &\to \Gamma\left(  U_i, G\right) \\
                                 e_i^\alpha &\mapsto \sum_{\beta=1}^n B_i'^{\alpha\beta} e_i^\beta
\end{align*}
and then linearly extends to $\Gamma\left( U_i, G \right)$. Then from $(\ref{b10})$
\begin{align*}
\left(B_i'- B_j'\right)\left( e_i^\alpha \right)= \sum_{\beta=1}^n B_i'^{\alpha\beta} e_i^\beta - \sum_{\beta , \gamma =1}^n G_{ij}^{\alpha\beta} B_j'^{\beta \gamma} e_j^\gamma =\left( G_{ij}'' - G_{ij}' \right)\left( e_i^\alpha \right) \Longrightarrow -\delta\left( \left\{ B_i'\right\} \right) = \left\{ G_{ij}''- G_{ij}'  \right\}
\end{align*}
On the other hand, from $(\ref{b11})$ we have
\begin{align*}
&\nabla_{\mathscr{H}om}^0 \left(B_i' \right)\left(T_{0i}^\alpha \right)\left( e_i^\gamma \right) = \left\{ T_{0i}^\alpha, B_i'\right\}_{\mathscr{H}om}\left( e_i^\gamma \right) =  \left\{ T_{0i}^\alpha, B_i'\left( e_i^\gamma \right) \right\}_G - B_i'\left( \left\{ T_{0i}^\alpha, e_i^\gamma \right\}_G \right)\\
&=\left\{ T_{0i}^\alpha, e_i^\gamma + \sum_{\eta=1}^n B_i'^{\gamma \eta} e_i^\eta \right\}_G -  \sum_{\eta=1}^n  R_{i\alpha \gamma}^\eta B_i'\left( e_i^\eta  \right)  = \sum_{\eta=1}^n \left[ T_{0i}^\alpha,  B_i'^{\gamma \eta} \right] e_i^\eta + \sum_{\delta, \eta=1}^n B_i'^{\gamma \delta} R_{i\alpha \delta}^\eta e_i^\eta - \sum_{\eta, \delta=1}^n R_{i\alpha \gamma}^\delta B_i'^{\delta \eta} e_i^\eta \\
&= \left( W_i'- W_i \right)\left( T_{0i}^\alpha \right)\left( e_i^\gamma \right)
\end{align*}

We define an inverse map. Given an element in $\mathbb{H}^1\left( X, \mathscr{H}om_{\mathcal{O}_X} \left( G, G \right)^\bullet \right)$, we represent it by a \v Cech $1$-cocycle $\left( \left\{ W_i\right\}, \left\{ G_{ij}'\right\} \right)$ for an open covering $\mathcal{U}=\left\{ U_i \right\}$. By reversing the above process, we obtain a first-order deformation of $\left(  G , \nabla_G \right)$.

Next we identity obstructions. Let $e:0\to (t) \to \tilde{A} \to A\to 0$ be a small extension in $\bold{Art}$ and $\eta=\left(\mathscr{G}, \nabla_\mathscr{G}\right)$ be an infinitesimal deformation of $\left(G, \nabla_G\right)$ over $\textnormal{Spec}(A)$ with the foliated bracket $\left\{-,- \right\}_{\mathscr{G}}$. Let $\mathcal{U}=\left\{U_i\right\}$ be an affine open covering of $X$ such that $\Gamma\left(U_i, \mathscr{G}\right) \cong \Gamma\left(U_i, G\right)\otimes A$, and let $c_{ji}:\Gamma\left(U_{ij}, G\right)\otimes A \subset \Gamma\left(U_i, G\right)\otimes A\to \Gamma\left(U_{ij}, G\right)\subset \Gamma\left(U_i, G\right)\otimes A$ be the transition map of $\mathscr{G}$ on $U_{ij}$ with $c_{ji}\left(e_i^\alpha\right)=\sum_{\beta=1}^n H_{ij}^{\alpha\beta} e_j^\beta,\alpha=1,...,n$ for $H_{ij}^{\alpha\beta}\in \Gamma(U_{ij}, \mathcal{O}_X)\otimes A$ which restricts to $G_{ij}^{\alpha\beta}$ by modulo $\mathfrak{m}_A$, and let $\left\{T_{0i}^\alpha, e_i^\gamma\right\}_\mathscr{G} =\sum_{\beta=1}^n Y_{i\alpha \gamma}^\beta e_i^\beta $ for $Y_{i\alpha \gamma}^\beta\in \Gamma\left(U_i, \mathcal{O}_X\right)\otimes A$ which restricts to $R_{i\alpha\gamma}^\beta \in \Gamma\left(U_i, \mathcal{O}_X\right)$. Then we have on $U_{ijk}$
\begin{align}\label{dv3}
\sum_{\beta=1}^n H_{ij}^{\alpha\beta} H_{jk}^{\beta \gamma}= H_{ik}^{\alpha \gamma},\alpha,\gamma=1,...,n 
\end{align}
and since $c_{ji}$ is a foliated $\mathcal{O}_{X\times \textnormal{Spec}(A)}$-homomorphism, we have
\begin{align*}
c_{ji}\left(\left\{T_{0i}^\alpha,  e_i^\gamma  \right\}_\mathscr{G}\right) &= c_{ji}\left(\sum_{\eta=1}^n Y_{i\alpha \gamma}^\eta e_i^\eta \right)=\sum_{\eta,\delta=1}^n Y_{i\alpha \gamma}^\eta H_{ij}^{\eta \delta} e_j^\delta \\
\left\{ T_{0i}^\alpha, c_{ji}\left(e_i^\gamma\right)\right\}_\mathscr{G}&= \sum_{\beta=1}^p r_{0ij}^{\alpha\beta} \left\{ T_{0j}^\beta,  \sum_{\delta=1}^n H_{ij}^{\gamma \delta} e_j^\delta   \right\}_\mathscr{G} = \sum_{\delta=1}^n T_{0i}^\alpha\left( H_{ij}^{\gamma \delta} \right)e_j^\delta + \sum_{\beta=1}^p \sum_{\delta, \eta=1}^n r_{0ij}^{\alpha\beta} H_{ij}^{\gamma \delta} Y_{j\beta \delta}^\eta e_j^\eta,
\end{align*}
 we have
\begin{align}\label{dv2}
\sum_{\beta=1}^n Y_{i\alpha \gamma}^\beta H_{ij}^{\beta \delta} = T_{0i}^\alpha\left( H_{ij}^{\gamma \delta} \right)+ \sum_{\beta=1}^p \sum_{\eta=1}^n r_{0ij}^{\alpha\beta} H_{ij}^{\gamma \eta} Y_{j\beta \eta}^\delta
\end{align}
On the other hand, the Jocobi identity (flatness) of $\nabla_\mathscr{G}$ implies that
\begin{align}
&\left\{ T_{0i}^\alpha, \left\{ T_{0i}^\beta, e_i^\gamma\right\}_\mathscr{G}\right\}_\mathscr{G}= \left\{ T_{0i}^\beta, \left\{ T_{0i}^\alpha, e_i^\gamma\right\}_\mathscr{G}\right\}_\mathscr{G} + \left\{ \left[ T_{0i}^\alpha, T_{0i}^\beta \right], e_i^\gamma\right\}_\mathscr{G} \label{sv1}\\
&\iff \left\{ T_{0i}^\alpha, \sum_{\delta=1}^n Y_{i\beta \gamma}^\delta e_i^\delta\right\}_\mathscr{G} = \left\{ T_{0i}^\beta, \sum_{\delta=1}^n Y_{i\alpha \gamma}^\delta e_i^\delta\right\}_\mathscr{G} + \sum_{\xi=1}^p \sum_{\delta=1}^n g_{0i\alpha\beta}^\xi Y_{i\xi \gamma}^\delta e_i^\delta \notag  \\
&\iff \sum_{\delta=1}^n T_{0i}^\alpha\left( Y_{i\beta\gamma}^\delta \right) e_i^\delta + \sum_{\delta, \eta=1}^n Y_{i\beta\gamma}^\delta Y_{i\alpha \delta}^\eta e_i^\eta = \sum_{\delta=1}^n T_{0i}^\beta\left( Y_{i\alpha \gamma}^\delta \right) e_i^\delta + \sum_{\delta, \eta=1}^n Y_{i\alpha \gamma}^\delta Y_{i\beta \delta}^\eta e_i^\eta + \sum_{\xi=1}^p g_{0i\alpha\beta}^\xi Y_{i\xi \gamma}^\delta e_i^\delta \notag
\end{align}
Then we have
\begin{align} \label{dv1}
T_{0i}^\alpha\left( Y_{i\beta\gamma}^\delta \right)+\sum_{\eta=1}^n Y_{i\beta \gamma}^\eta Y_{i\alpha \eta}^\delta = T_{0i}^\beta\left( Y_{i\alpha \gamma}^\delta \right) + \sum_{\eta=1}^n Y_{i\alpha \gamma}^\eta Y_{i\beta \eta}^\delta  + \sum_{\xi=1}^p g_{0i\alpha\beta}^\xi Y_{i\xi\gamma}^\delta
\end{align}

In order to see if a lifting $\tilde{\eta}$ of $\eta$ to $\tilde{A}$ exists, we choose an arbitrary collection $\left\{\tilde{H}_{ij}^{\alpha\beta}\right\}$, where $\tilde{H}_{ij}^{\alpha\beta}\in \Gamma\left(U_{ij}, \mathcal{O}_X\right)\otimes \tilde{A}$ which restricts to $H_{ij}^{\alpha\beta}$, and $\left\{\tilde{Y}_{i\alpha \gamma}^\beta \right\}$, where $\tilde{Y}_{i\alpha \gamma}^\beta \in \Gamma\left(U_i, \mathcal{O}_X\right)\otimes \tilde{A}$ which restricts to $Y_{i\alpha \gamma}^\beta$. Then we have from $(\ref{dv3})$
\begin{align*}
\tilde{H}_{ik}^{\alpha \gamma}- \sum_{\beta=1}^n \tilde{H}_{ij}^{\alpha\beta} \tilde{H}_{jk}^{\beta \gamma}= t g_{ijk}^{\alpha \gamma},\,\,\,\,\,\,\,\,\,\text{for some $g_{ijk}^{\alpha \gamma}\in \Gamma(U_{ijk}, \mathcal{O}_X)$}.
\end{align*}
Then we define $h_{ijk}\in \Gamma\left( U_{ijk}, \mathscr{H}om_{\mathcal{O}_X}\left(G, G\right) \right)$ by
\begin{align*}
h_{ijk}:\Gamma\left(U_{ijk}, G\right)\to \Gamma\left(U_{ijk}, G\right)\\
                        e_i^\alpha \mapsto \sum_{\gamma=1}^n h_{ijk}^{\alpha \gamma} e_k^\gamma
\end{align*}
and we have from $(\ref{dv2})$
\begin{align*}
\sum_{\beta=1}^n \tilde{Y}_{i\alpha \gamma}^\beta \tilde{H}_{ij}^{\beta \delta}- T_{0i}^\alpha\left( H_{ij}^{\gamma \delta} \right) - \sum_{\beta=1}^p \sum_{\eta=1}^n r_{0ij}^{\alpha\beta} \tilde{H}_{ij}^{\gamma \eta} \tilde{Y}_{j\beta \eta}^\delta = t Q_{ij}^{\alpha \gamma \delta}\,\,\,\,\,\,\,\,\,\textnormal{for some}\,\,\, Q_{ij}^{\alpha \gamma \delta}\in \Gamma\left( U_{ij}, \mathcal{O}_X \right)
\end{align*}
Then we define $Q_{ij}\in \Gamma\left( U_{ij}, \mathscr{H}om_{\mathcal{O}_X}\left( T_{\mathcal{F}_0}, \mathscr{H}om_{\mathcal{O}_X}\left(G, G\right)   \right) \right)$ by
\begin{align*}
Q_{ij}: \Gamma\left(U_i, T_{\mathcal{F}_0}\right)&\to \Gamma\left( U_i, \mathscr{H}om_{\mathcal{O}_X}\left(G, G\right) \right)\\
                                     T_{0i}^\alpha &\mapsto \left( e_i^\gamma \mapsto \sum_{\delta=1}^n Q_{ij}^{\alpha \gamma\delta} e_j^\gamma   \right)
\end{align*}
and we have from $(\ref{dv1})$
\begin{align*}
T_{0i}^\alpha \left( \tilde{Y}_{i\beta \gamma}^\delta \right) + \sum_{\eta=1}^n \tilde{Y}_{i\beta\gamma}^\eta \tilde{Y}_{i\alpha \eta}^\delta - T_{0i}^\beta \left( \tilde{Y}_{i\alpha \gamma}^\delta \right)   -    \sum_{\eta=1}^n \tilde{Y}_{i\alpha \gamma}^\eta \tilde{Y}_{i\beta \eta}^\delta - \sum_{\xi=1}^p g_{0i\alpha\beta}^\xi \tilde{Y}_{i\xi \gamma}^\delta = t S_{i\alpha \beta}^{\gamma \delta} \,\,\,\,\,\,\,\,\textnormal{for some}\,\,\, S_{i\alpha\beta}^{\gamma \delta}\in \Gamma\left( U_i, \mathcal{O}_X \right)
\end{align*}
Then we define $S_i\in \Gamma\left(U_i, \mathscr{H}om_{\mathcal{O}_X}\left( \bigwedge^2 T_{\mathcal{F}_0}, \mathscr{H}om_{\mathcal{O}_X}\left(G, G\right) \right) \right)$ by 
\begin{align*}
S_i:\Gamma\left( U_i, \bigwedge^2 T_{\mathcal{F}_0} \right) &\to \Gamma\left( U_i, \mathscr{H}om_{\mathcal{O}_X}\left(G, G\right) \right)\\
                                 T_{0i}^\alpha \wedge T_{0i}^\beta &\mapsto \left(  e_i^\gamma \mapsto \sum_{\delta=1}^n S_{i\alpha \beta}^{\gamma \delta} e_i^\delta   \right) 
\end{align*}

Then we claim that 
{\small{\begin{align*}
&\left( \left\{-S_i \right\}, \left\{Q_{ij} \right\}, \left\{h_{ijk} \right\} \right) \\
&\in C^0\left( \mathcal{U}, \mathscr{H}om_{\mathcal{O}_X}\left( \bigwedge^2 T_{\mathcal{F}_0}, \mathscr{H}om_{\mathcal{O}_X}\left(G, G \right) \right) \right) \bigoplus C^1\left( \mathcal{U}, \mathscr{H}om_{\mathcal{O}_X}\left( T_{\mathcal{F}_0}, \mathscr{H}om_{\mathcal{O}_X}\left(G, G \right) \right)\right) \bigoplus C^2\left(\mathcal{U}, \mathscr{H}om_{\mathcal{O}_X}\left( G, G \right) \right)
\end{align*}}}
defines a $2$-cocycle in the above \v Cech resolution of $\mathscr{H}om_{\mathcal{O}_X}\left(G, G\right)^\bullet$.  First we show that $\nabla_{\mathscr{H}om}^2\left( \left\{S_i \right\} \right)=0$. In fact, we note that
{\Small{\begin{align*}
&t\nabla_{\mathscr{H}om}^2\left(S_i\right)\left(T_{0i}^\alpha \wedge T_{0i}^\beta \wedge T_{0i}^\gamma \right)\left(e_i^\lambda\right)\\
&=\left\{ T_{0i}^\alpha, tS_i\left(T_{0i}^\beta \wedge T_{0i}^\gamma \right)\right\}_{\mathscr{H}om}\left(e_i^\lambda\right) - \left\{ T_{0i}^\beta, tS_i\left(T_{0i}^\alpha \wedge T_{0i}^\gamma \right)   \right\}_{\mathscr{H}om}\left(e_i^\lambda\right) + \left\{ T_{0i}^\gamma, t S_i\left(T_{0i}^\alpha \wedge T_{0i}^\beta\right)   \right\}_{\mathscr{H}om}\left(e_i^\lambda\right)\\
&- tS_i\left(\left[ T_{0i}^\alpha, T_{0i}^\beta\right], T_{0i}^\gamma \right)\left(e_i^\lambda\right) + tS_i\left(\left[ T_{0i}^\alpha, T_{0i}^\gamma \right], T_{0i}^\beta \right)(e_i^\lambda) - tS_i\left( \left[ T_{0i}^\beta, T_{0i}^\gamma \right], T_{0i}^\alpha \right) \left(e_i^\lambda\right)\\
&= \left\{ T_{0i}^\alpha, tS_i\left(T_{0i}^\beta \wedge T_{0i}^\gamma \right)\left(e_i^\lambda\right)  \right\}_G- tS_i\left(T_{0i}^\beta\wedge T_{0i}^\gamma \right)\left(\left\{ T_{0i}^\alpha, e_i^\lambda\right\}_G \right)-\left\{ T_{0i}^\beta, tS_i\left(T_{0i}^\alpha \wedge T_{0i}^\gamma \right)\left(e_i^\lambda\right)  \right\}_G+tS_i\left(T_{0i}^\alpha\wedge T_{0i}^\gamma \right)\left(\left\{ T_{0i}^\beta, e_i^\lambda\right\}_G \right)\\
&+\left\{ T_{0i}^\gamma, tS_i\left(T_{0i}^\alpha \wedge T_{0i}^\beta \right)(e_i^\lambda)  \right\}_G- tS_i\left(T_{0i}^\alpha\wedge T_{0i}^\beta \right)\left(\left\{ T_{0i}^\gamma, e_i^\lambda\right\}_G \right)\\
&-\sum_{\xi=1}^p g_{0i\alpha \beta}^\xi tS_i\left(T_{0i}^\xi \wedge T_{0i}^\gamma \right)\left(e_i^\lambda\right) + \sum_{\xi=1}^p g_{0i\alpha \gamma}^\xi tS_i\left(T_{0i}^\xi \wedge T_{0i}^\beta \right)\left(e_i^\lambda\right) -  \sum_{\xi=1}^p g_{0i\beta \gamma}^\xi tS_i\left(T_{0i}^\xi \wedge T_{0i}^\alpha \right)\left(e_i^\lambda\right)\\
&= \left\{ T_{0i}^\alpha, \sum_{\delta=1}^n \left( T_{0i}^\beta \left( \tilde{Y}_{i\gamma \lambda}^\delta \right) + \sum_{\eta=1}^n \tilde{Y}_{i\gamma\lambda}^\eta \tilde{Y}_{i\beta \eta}^\delta - T_{0i}^\gamma \left( \tilde{Y}_{i\beta \lambda}^\delta \right)   -    \sum_{\eta=1}^n \tilde{Y}_{i\beta \lambda}^\eta \tilde{Y}_{i\gamma \eta}^\delta - \sum_{\xi=1}^p g_{0i\beta\gamma}^\xi \tilde{Y}_{i\xi \lambda}^\delta\right)e_i^\delta\right\}_G \\
&-\left\{ T_{0i}^\beta, \sum_{\delta=1}^n \left(T_{0i}^\alpha \left( \tilde{Y}_{i\gamma \lambda}^\delta \right) + \sum_{\eta=1}^n \tilde{Y}_{i\gamma\lambda}^\eta \tilde{Y}_{i\alpha \eta}^\delta - T_{0i}^\gamma \left( \tilde{Y}_{i\alpha \lambda}^\delta \right)   -    \sum_{\eta=1}^n \tilde{Y}_{i\alpha \lambda}^\eta \tilde{Y}_{i\gamma \eta}^\delta - \sum_{\xi=1}^p g_{0i\alpha\gamma}^\xi \tilde{Y}_{i\xi \lambda}^\delta\right) e_i^\delta \right\}_G\\
&+\left\{ T_{0i}^\gamma,  \sum_{\delta=1}^n \left(T_{0i}^\alpha \left( \tilde{Y}_{i\beta \lambda}^\delta \right) + \sum_{\eta=1}^n \tilde{Y}_{i\beta\lambda}^\eta \tilde{Y}_{i\alpha \eta}^\delta - T_{0i}^\beta \left( \tilde{Y}_{i\alpha \lambda}^\delta \right)   -    \sum_{\eta=1}^n \tilde{Y}_{i\alpha \lambda}^\eta \tilde{Y}_{i\beta \eta}^\delta - \sum_{\xi=1}^p g_{0i\alpha\beta}^\xi \tilde{Y}_{i\xi \lambda}^\delta \right)e_i^\delta \right\}_G\\
&- \sum_{\xi=1}^p \sum_{\delta=1}^ng_{0i\alpha\beta}^\xi \left( T_{0i}^\xi \left( \tilde{Y}_{i\gamma \lambda}^\delta \right) + \sum_{\eta=1}^n \tilde{Y}_{i\gamma\lambda}^\eta \tilde{Y}_{i\xi \eta}^\delta - T_{0i}^\gamma \left( \tilde{Y}_{i\xi \lambda}^\delta \right)   -    \sum_{\eta=1}^n \tilde{Y}_{i\xi \lambda}^\eta \tilde{Y}_{i\gamma \eta}^\delta - \sum_{\sigma=1}^p g_{0i\xi\gamma}^\sigma \tilde{Y}_{i\sigma \lambda}^\delta \right) e_i^\delta \\
&+ \sum_{\xi=1}^p \sum_{\delta=1}^n g_{0i\alpha \gamma}^\xi \left( T_{0i}^\xi \left( \tilde{Y}_{i\beta \lambda}^\delta \right) + \sum_{\eta=1}^n \tilde{Y}_{i\beta\lambda}^\eta \tilde{Y}_{i\xi \eta}^\delta - T_{0i}^\beta \left( \tilde{Y}_{i\xi \lambda}^\delta \right)   -    \sum_{\eta=1}^n \tilde{Y}_{i\xi \lambda}^\eta \tilde{Y}_{i\beta \eta}^\delta - \sum_{\sigma=1}^p g_{0i\xi\beta}^\sigma \tilde{Y}_{i\sigma \lambda}^\delta   \right) e_i^\delta\\
&- \sum_{\xi=1}^p \sum_{\delta=1}^n g_{0i\beta \gamma}^\xi \left( T_{0i}^\xi \left( \tilde{Y}_{i\alpha \lambda}^\delta \right) + \sum_{\eta=1}^n \tilde{Y}_{i\alpha\lambda}^\eta \tilde{Y}_{i\xi \eta}^\delta - T_{0i}^\alpha \left( \tilde{Y}_{i\xi \lambda}^\delta \right)   -    \sum_{\eta=1}^n \tilde{Y}_{i\xi \lambda}^\eta \tilde{Y}_{i\alpha \eta}^\delta - \sum_{\sigma=1}^p g_{0i\xi\alpha}^\sigma \tilde{Y}_{i\sigma \lambda}^\delta \right) e_i^\delta\\
&- \sum_{\sigma=1}^n \tilde{Y}_{i\alpha \lambda}^\sigma tS_i\left(T_{0i}^\beta \wedge T_{0i}^\gamma \right)\left(e_i^\sigma \right) + \sum_{\sigma=1}^n \tilde{Y}_{i\beta \lambda}^\sigma t S_i\left( T_{0i}^\alpha \wedge T_{0i}^\gamma \right)\left(e_i^\sigma\right) - \sum_{\sigma=1}^n \tilde{Y}_{i\gamma \lambda}^\sigma tS_i\left( T_{0i}^\alpha \wedge T_{0i}^\beta \right) e_i^\sigma
\end{align*}}}
We continue the computation. Since we have from Part II
\begin{align*}
\sum_{\eta=1}^p g_{0i\gamma\alpha}^\eta g_{i\eta\beta}^\xi- T_{0i}^\beta\left(g_{0i\gamma\alpha}^\xi \right)-\sum_{\eta=1}^p g_{0i\gamma\beta}^\eta g_{0i\eta\alpha}^\xi+ T_{0i}^\alpha\left(g_{0i\gamma\beta}^\xi \right) - T_{0i}^\gamma\left(g_{0i\alpha\beta}^\xi\right)-\sum_{\eta=1}^p g_{0i\alpha\beta}^\eta g_{0i\gamma\eta}^\xi =0 ,
\end{align*}
 we have
{\Small{\begin{align*}
&=\sum_{\delta=1}^n \left[ T_{0i}^\alpha,  \left[ T_{0i}^\beta,\tilde{Y}_{i\gamma \lambda}^\delta \right] + \sum_{\eta=1}^n \tilde{Y}_{i\gamma\lambda}^\eta \tilde{Y}_{i\beta \eta}^\delta -  \left[ T_{0i}^\gamma , \tilde{Y}_{i\beta \lambda}^\delta \right]   -    \sum_{\eta=1}^n \tilde{Y}_{i\beta \lambda}^\eta \tilde{Y}_{i\gamma \eta}^\delta - \sum_{\xi=1}^p g_{0i\beta\gamma}^\xi \tilde{Y}_{i\xi \lambda}^\delta \right]e_i^\delta \\
&+ \sum_{\delta=1}^n \sum_{\sigma=1}^n \left( T_{0i}^\beta \left( \tilde{Y}_{i\gamma \lambda}^\delta \right) + \sum_{\eta=1}^n \tilde{Y}_{i\gamma\lambda}^\eta \tilde{Y}_{i\beta \eta}^\delta - T_{0i}^\gamma \left( \tilde{Y}_{i\beta \lambda}^\delta \right)   -    \sum_{\eta=1}^n \tilde{Y}_{i\beta \lambda}^\eta \tilde{Y}_{i\gamma \eta}^\delta - \sum_{\xi=1}^p g_{0i\beta\gamma}^\xi \tilde{Y}_{i\xi \lambda}^\delta \right) \tilde{Y}_{i\alpha \delta}^\sigma e_i^\sigma\\
&- \sum_{\delta=1}^n \left[ T_{0i}^\beta, \left[ T_{0i}^\alpha , \tilde{Y}_{i\gamma \lambda}^\delta \right] + \sum_{\eta=1}^n \tilde{Y}_{i\gamma\lambda}^\eta \tilde{Y}_{i\alpha \eta}^\delta - \left[ T_{0i}^\gamma , \tilde{Y}_{i\alpha \lambda}^\delta \right]   -    \sum_{\eta=1}^n \tilde{Y}_{i\alpha \lambda}^\eta \tilde{Y}_{i\gamma \eta}^\delta - \sum_{\xi=1}^p g_{0i\alpha\gamma}^\xi \tilde{Y}_{i\xi \lambda}^\delta \right] e_i^\delta\\
&- \sum_{\delta=1}^n \sum_{\sigma=1}^n \left(T_{0i}^\alpha \left( \tilde{Y}_{i\gamma \lambda}^\delta \right) + \sum_{\eta=1}^n \tilde{Y}_{i\gamma\lambda}^\eta \tilde{Y}_{i\alpha \eta}^\delta - T_{0i}^\gamma \left( \tilde{Y}_{i\alpha \lambda}^\delta \right)   -    \sum_{\eta=1}^n \tilde{Y}_{i\alpha \lambda}^\eta \tilde{Y}_{i\gamma \eta}^\delta - \sum_{\xi=1}^p g_{0i\alpha\gamma}^\xi \tilde{Y}_{i\xi \lambda}^\delta \right)\tilde{Y}_{i\beta \delta}^\sigma e_i^\sigma\\
&+ \sum_{\delta=1}^n \left[ T_{0i}^\gamma, \left[T_{0i}^\alpha ,\tilde{Y}_{i\beta \lambda}^\delta \right] + \sum_{\eta=1}^n \tilde{Y}_{i\beta\lambda}^\eta \tilde{Y}_{i\alpha \eta}^\delta -  \left[T_{0i}^\beta , \tilde{Y}_{i\alpha \lambda}^\delta \right]  -    \sum_{\eta=1}^n \tilde{Y}_{i\alpha \lambda}^\eta \tilde{Y}_{i\beta \eta}^\delta - \sum_{\xi=1}^p g_{0i\alpha\beta}^\xi \tilde{Y}_{i\xi \lambda}^\delta  \right] e_i^\delta\\
&+ \sum_{\delta=1}^n \sum_{\sigma=1}^n \left( T_{0i}^\alpha \left( \tilde{Y}_{i\beta \lambda}^\delta \right) + \sum_{\eta=1}^n \tilde{Y}_{i\beta\lambda}^\eta \tilde{Y}_{i\alpha \eta}^\delta - T_{0i}^\beta \left( \tilde{Y}_{i\alpha \lambda}^\delta \right)   -    \sum_{\eta=1}^n \tilde{Y}_{i\alpha \lambda}^\eta \tilde{Y}_{i\beta \eta}^\delta - \sum_{\xi=1}^p g_{0i\alpha\beta}^\xi \tilde{Y}_{i\xi \lambda}^\delta \right) \tilde{Y}_{i\gamma \delta}^\sigma e_i^\sigma \\
&- \sum_{\xi=1}^p \sum_{\delta=1}^ng_{0i\alpha\beta}^\xi \left( T_{0i}^\xi \left( \tilde{Y}_{i\gamma \lambda}^\delta \right) + \sum_{\eta=1}^n \tilde{Y}_{i\gamma\lambda}^\eta \tilde{Y}_{i\xi \eta}^\delta - T_{0i}^\gamma \left( \tilde{Y}_{i\xi \lambda}^\delta \right)   -    \sum_{\eta=1}^n \tilde{Y}_{i\xi \lambda}^\eta \tilde{Y}_{i\gamma \eta}^\delta - \sum_{\sigma=1}^p g_{0i\xi\gamma}^\sigma \tilde{Y}_{i\sigma \lambda}^\delta \right) e_i^\delta \\
&+ \sum_{\xi=1}^p \sum_{\delta=1}^n g_{0i\alpha \gamma}^\xi \left( T_{0i}^\xi \left( \tilde{Y}_{i\beta \lambda}^\delta \right) + \sum_{\eta=1}^n \tilde{Y}_{i\beta\lambda}^\eta \tilde{Y}_{i\xi \eta}^\delta - T_{0i}^\beta \left( \tilde{Y}_{i\xi \lambda}^\delta \right)   -    \sum_{\eta=1}^n \tilde{Y}_{i\xi \lambda}^\eta \tilde{Y}_{i\beta \eta}^\delta - \sum_{\sigma=1}^p g_{0i\xi\beta}^\sigma \tilde{Y}_{i\sigma \lambda}^\delta   \right) e_i^\delta\\
&- \sum_{\xi=1}^p \sum_{\delta=1}^n g_{0i\beta \gamma}^\xi \left( T_{0i}^\xi \left( \tilde{Y}_{i\alpha \lambda}^\delta \right) + \sum_{\eta=1}^n \tilde{Y}_{i\alpha\lambda}^\eta \tilde{Y}_{i\xi \eta}^\delta - T_{0i}^\alpha \left( \tilde{Y}_{i\xi \lambda}^\delta \right)   -    \sum_{\eta=1}^n \tilde{Y}_{i\xi \lambda}^\eta \tilde{Y}_{i\alpha \eta}^\delta - \sum_{\sigma=1}^p g_{0i\xi\alpha}^\sigma \tilde{Y}_{i\sigma \lambda}^\delta \right) e_i^\delta\\
&-\sum_{\sigma=1}^n \sum_{\delta=1}^n \tilde{Y}_{i\alpha \lambda}^\sigma \left( T_{0i}^\beta \left( \tilde{Y}_{i\gamma \sigma}^\delta \right) + \sum_{\eta=1}^n \tilde{Y}_{i\gamma\sigma}^\eta \tilde{Y}_{i\beta \eta}^\delta - T_{0i}^\gamma \left( \tilde{Y}_{i\beta \sigma}^\delta \right)   -    \sum_{\eta=1}^n \tilde{Y}_{i\beta \sigma}^\eta \tilde{Y}_{i\gamma \eta}^\delta - \sum_{\xi=1}^p g_{0i\beta\gamma}^\xi \tilde{Y}_{i\xi \sigma}^\delta \right) e_i^\delta\\
&+ \sum_{\sigma=1}^n \sum_{\delta=1}^n \tilde{Y}_{i\beta \lambda}^\sigma \left( T_{0i}^\alpha \left( \tilde{Y}_{i\gamma \sigma}^\delta \right) + \sum_{\eta=1}^n \tilde{Y}_{i\gamma\sigma}^\eta \tilde{Y}_{i\alpha \eta}^\delta - T_{0i}^\gamma \left( \tilde{Y}_{i\alpha \sigma}^\delta \right)   -    \sum_{\eta=1}^n \tilde{Y}_{i\alpha \sigma}^\eta \tilde{Y}_{i\gamma \eta}^\delta - \sum_{\xi=1}^p g_{0i\alpha\gamma}^\xi \tilde{Y}_{i\xi \sigma}^\delta  \right) e_i^\delta \\
&- \sum_{\sigma=1}^n \sum_{\delta=1}^n \tilde{Y}_{i\gamma \lambda}^{\sigma}\left( T_{0i}^\alpha \left( \tilde{Y}_{i\beta \sigma}^\delta \right) + \sum_{\eta=1}^n \tilde{Y}_{i\beta\sigma}^\eta \tilde{Y}_{i\alpha \eta}^\delta - T_{0i}^\beta \left( \tilde{Y}_{i\alpha \sigma}^\delta \right)   -    \sum_{\eta=1}^n \tilde{Y}_{i\alpha \sigma}^\eta \tilde{Y}_{i\beta \eta}^\delta - \sum_{\xi=1}^p g_{0i\alpha\beta}^\xi \tilde{Y}_{i\xi \sigma}^\delta \right) e_i^\delta\\
&= 0
\end{align*}}}
We show that $-\delta\left( \left\{ -S_i \right\} \right) + \nabla_{\mathscr{H}om}^1\left( \left\{ Q_{ij}  \right\} \right)=0$.  In fact, first we note that
{\Small{\begin{align}
&t\left(S_j - S_i\right)\left(T_{0i}^\alpha \wedge T_{0i}^\beta \right)\left(e_i^\gamma\right)= \sum_{\sigma, \eta=1}^p \sum_{\xi=1}^n r_{0ij}^{\alpha \sigma} r_{0ij}^{\beta \eta} \tilde{H}_{ij}^{\gamma \xi} t S_j\left(T_{0j}^{\sigma}\wedge T_{0j}^\eta \right)\left(e_j^\xi \right) - tS_i\left(T_{0i}^\alpha \wedge T_{0i}^\beta\right) \left(e_i^\gamma\right) \label{dv7} \\
&=  \sum_{\sigma, \eta=1}^p \sum_{\xi=1}^n r_{0ij}^{\alpha \sigma} r_{0ij}^{\beta \eta} \tilde{H}_{ij}^{\gamma \xi} t S_{j\sigma\eta}^{\xi \delta} e_j^\delta - \sum_{\delta=1}^n tS_{i\alpha\beta}^{\gamma \delta} e_i^\delta=   \sum_{\sigma, \eta=1}^p \sum_{\xi=1}^n r_{0ij}^{\alpha \sigma} r_{0ij}^{\beta \eta} \tilde{H}_{ij}^{\gamma \xi} t S_{j\sigma\eta}^{\xi \delta} e_j^\delta - \sum_{\delta=1}^n tS_{i\alpha\beta}^{\gamma \delta} \tilde{c}_{ji}\left(e_i^\delta\right) \notag \\
&= \sum_{\sigma,\eta=1}^p \sum_{\xi=1}^n r_{0ij}^{\alpha \sigma} r_{0ij}^{\beta \eta} \tilde{H}_{ij}^{\gamma \xi}\left(T_{0j}^\sigma \left( \tilde{Y}_{j\eta \xi}^\delta \right) + \sum_{\lambda=1}^n \tilde{Y}_{j\eta\xi}^\lambda \tilde{Y}_{j\sigma \lambda}^\delta - T_{0j}^\eta \left( \tilde{Y}_{j\sigma \xi}^\delta \right)   -    \sum_{\lambda=1}^n \tilde{Y}_{j\sigma \xi}^\lambda \tilde{Y}_{j\eta \lambda}^\delta - \sum_{\lambda=1}^p g_{0j\sigma\eta}^\lambda \tilde{Y}_{j\lambda \xi }^\delta \right) e_j^\delta \notag \\
&- \sum_{\delta,\sigma =1}^n \left(T_{0i}^\alpha \left( \tilde{Y}_{i\beta \gamma}^\delta \right) + \sum_{\eta=1}^n \tilde{Y}_{i\beta\gamma}^\eta \tilde{Y}_{i\alpha \eta}^\delta - T_{0i}^\beta \left( \tilde{Y}_{i\alpha \gamma}^\delta \right)   -    \sum_{\eta=1}^n \tilde{Y}_{i\alpha \gamma}^\eta \tilde{Y}_{i\beta \eta}^\delta - \sum_{\xi=1}^p g_{0i\alpha\beta}^\xi \tilde{Y}_{i\xi \gamma}^\delta \right) \tilde{H}_{ij}^{\delta \sigma} e_j^\sigma \notag \\
&=\sum_{\eta=1}^p\sum_{\xi=1}^n r_{0ij}^{\beta \eta} H_{ij}^{\gamma \xi} T_{0i}^\alpha\left(  \tilde{Y}_{j\eta\xi}^\delta \right)e_j^\delta + \sum_{\sigma, \eta=1}^p \sum_{\xi=1}^n r_{0ij}^{\alpha \sigma} r_{0ij}^{\beta \eta} \tilde{H}_{ij}^{\gamma \xi} \tilde{Y}_{j\eta \xi}^\lambda \tilde{Y}_{j\sigma \lambda}^\delta e_j^\delta - \sum_{\sigma=1}^p \sum_{\xi=1}^n r_{0ij}^{\alpha \sigma} \tilde{H}_{ij}^{\gamma \xi} T_{0i}^\beta\left(\tilde{Y}_{j\sigma \xi}^\delta \right) - \sum_{\sigma, \eta=1}^p \sum_{\xi, \lambda=1}^n  r_{0ij}^{\alpha \sigma} r_{0ij}^{\beta \eta} \tilde{H}_{ij}^{\gamma \xi} \tilde{Y}_{j\sigma \xi}^\lambda \tilde{Y}_{j\eta \lambda}^{\delta} e_j^\delta \notag \\
&- \sum_{\sigma , \eta, \lambda=1}^p r_{0ij}^{\alpha \sigma} r_{0ij}^{\beta \eta} \tilde{H}_{ij}^{\gamma \xi} g_{0j\sigma \eta}^\lambda \tilde{Y}_{j\lambda \xi}^\delta e_j^\delta - \sum_{\delta, \sigma=1}^n T_{0i}^\alpha \left( \tilde{Y}_{i\beta \gamma}^\delta \right) \tilde{H}_{ij}^{\delta \sigma} e_j^\sigma - \sum_{\delta,\sigma,\eta=1}^n \tilde{Y}_{i\beta \gamma}^\eta \tilde{Y}_{i\alpha \eta}^\delta \tilde{H}_{ij}^{\delta \sigma} e_j^\sigma + \sum_{\delta, \sigma=1}^n T_{0i}^\beta \left( \tilde{Y}_{i\alpha \gamma}^\delta \right) \tilde{H}_{ij}^{\delta \sigma} e_j^\sigma + \sum_{\delta, \sigma, \eta=1}^n \tilde{Y}_{i\alpha \gamma}^\eta \tilde{Y}_{i\beta \eta}^\delta \tilde{H}_{ij}^{\delta \sigma} e_j^\sigma \notag \\
&+ \sum_{\delta, \sigma=1}^n \sum_{\xi=1}^p g_{0i\alpha\beta}^\xi \tilde{Y}_{i\xi \gamma}^\delta \tilde{H}_{ij}^{\delta \sigma} e_j^\sigma \notag
\end{align}}}

On the other hand, we note that 
{\tiny{\begin{align}
&t\nabla_{\mathscr{H}om}(Q_{ij})\left(T_{0i}^\alpha \wedge T_{0i}^\beta \right) \left(e_i^\gamma\right)=t \left\{ T_{0i}^\alpha, Q_{ij}\left(T_{0i}^\beta \right)\right\}_{\mathscr{H}om}(e_i^\gamma) -  \left\{ T_{0i}^\beta, Q_{ij}(T_{0i}^\alpha)\right\}_{\mathscr{H}om}(e_i^\gamma) - t \sum_{\xi=1}^p g_{0i\alpha\beta}^\xi Q_{ij}\left( T_{0i}^\xi    \right)(e_i^\gamma)\label{dv8} \\
&=\left\{ T_{0i}^\alpha, t Q_{ij}\left(T_{0i}^\beta\right)\left(e_i^\gamma \right)\right\}_G - \sum_{\delta=1}^n \tilde{Y}_{i\alpha \gamma}^\delta tQ_{ij}\left(T_{0i}^\beta\right)\left(e_i^\delta\right) - \left\{ T_{0i}^\beta, t Q_{ij}\left(T_{0i}^\alpha\right)\left(e_i^\gamma\right)\right\}_G +\sum_{\delta=1}^n \tilde{Y}_{i\beta \gamma}^\delta t Q_{ij}\left(T_{0i}^\alpha\right)\left(e_i^\delta\right) - t \sum_{\xi=1}^p g_{0i\alpha\beta}^\xi Q_{ij}\left( T_{0i}^\xi    \right)\left(e_i^\gamma\right) \notag \\
&= \sum_{\delta=1}^n \left\{ T_{0i}^\alpha,  \left(\sum_{\eta=1}^n \tilde{Y}_{i\beta \gamma}^\eta \tilde{H}_{ij}^{\eta \delta}- T_{0i}^\beta\left( \tilde{H}_{ij}^{\gamma \delta} \right) - \sum_{\sigma=1}^p \sum_{\eta=1}^n r_{0ij}^{\beta\sigma} \tilde{H}_{ij}^{\gamma \eta} \tilde{Y}_{j\sigma \eta}^\delta \right) e_j^\delta   \right\}_G  - \sum_{\delta, \xi=1}^n \tilde{Y}_{i\alpha\gamma}^\delta\left(  \sum_{\eta=1}^n \tilde{Y}_{i\beta \delta}^\eta \tilde{H}_{ij}^{\eta \delta}- T_{0i}^\beta\left( \tilde{H}_{ij}^{\delta \xi} \right) - \sum_{\sigma=1}^p \sum_{\eta=1}^n r_{0ij}^{\beta\sigma} \tilde{H}_{ij}^{\delta \eta} \tilde{Y}_{j\sigma \eta}^\xi    \right)e_j^\xi \notag \\
&- \sum_{\delta=1}^n \left\{ T_{0i}^\beta,  \left(\sum_{\eta=1}^n \tilde{Y}_{i\alpha \gamma}^\eta \tilde{H}_{ij}^{\eta \delta}- T_{0i}^\alpha\left( \tilde{H}_{ij}^{\gamma \delta} \right) - \sum_{\sigma=1}^p \sum_{\eta=1}^n r_{0ij}^{\alpha\sigma} \tilde{H}_{ij}^{\gamma \eta} \tilde{Y}_{j\sigma \eta}^\delta \right) e_j^\delta   \right\}_G  + \sum_{\delta, \xi=1}^n \tilde{Y}_{i\beta\gamma}^\delta\left(  \sum_{\eta=1}^n \tilde{Y}_{i\alpha \delta}^\eta \tilde{H}_{ij}^{\eta \delta}- T_{0i}^\alpha\left( \tilde{H}_{ij}^{\delta \xi} \right) - \sum_{\sigma=1}^p \sum_{\eta=1}^n r_{0ij}^{\alpha\sigma} \tilde{H}_{ij}^{\delta \eta} \tilde{Y}_{j\sigma \eta}^\xi    \right)e_j^\xi \notag \\
&- \sum_{\xi=1}^p\sum_{\delta=1}^n g_{0i\alpha\beta}^\xi \left( \sum_{\eta=1}^n \tilde{Y}_{i\xi \gamma}^\eta \tilde{H}_{ij}^{\eta \delta}- T_{0i}^\xi\left( \tilde{H}_{ij}^{\gamma \delta} \right) - \sum_{\sigma=1}^p \sum_{\eta=1}^n r_{0ij}^{\xi\sigma} \tilde{H}_{ij}^{\gamma \eta} \tilde{Y}_{j\sigma \eta}^\delta  \right) e_j^\delta\notag \\
&=\sum_{\delta=1}^n\left( \sum_{\eta=1}^n T_{0i}^\alpha\left( \tilde{Y}_{i\beta\gamma}^\eta \right)\tilde{H}_{ij}^{\eta \delta} + \sum_{\eta=1}^n \tilde{Y}_{i\beta \gamma}^\eta \cancel{T_{0i}^\alpha \left( \tilde{H}_{ij}^{\eta \delta} \right)}^1   - \sum_{\sigma=1}^p \sum_{\eta=1}^n T_{0i}^\alpha\left(r_{0ij}^{\beta \sigma} \right) \tilde{H}_{ij}^{\gamma \eta} \tilde{Y}_{j\sigma \eta}^\delta  - \sum_{\sigma=1}^p \sum_{\eta=1}^n r_{0ij}^{\beta \sigma} \cancel{T_{0i}^\alpha \left( \tilde{H}_{ij}^{\gamma \eta} \right) }^2\tilde{Y}_{j\sigma \eta}^\delta - \sum_{\sigma=1}^p \sum_{\eta=1}^n r_{0ij}^{\beta \sigma} \tilde{H}_{ij}^{\gamma \eta} T_{0i}^\alpha \left( \tilde{Y}_{j\sigma \eta}^\delta \right) \right) e_j^\delta\notag \\
&+\sum_{\xi=1}^p\sum_{\delta=1}^n r_{0ij}^{\alpha \xi}\left( \sum_{\eta=1}^n \tilde{Y}_{i\beta \gamma}^\eta \cancel{ \tilde{H}_{ij}^{\eta \delta}}^6 - \cancel{T_{0i}^\beta\left( \tilde{H}_{ij}^{\gamma \delta} \right)}^3 - \sum_{\sigma=1}^p \sum_{\eta=1}^n r_{0ij}^{\beta\sigma} \tilde{H}_{ij}^{\gamma \eta} \tilde{Y}_{j\sigma \eta}^\delta  \right) \tilde{Y}_{j\xi \delta}^\sigma e_j^\sigma  - \sum_{\delta, \xi=1}^n \tilde{Y}_{i\alpha\gamma}^\delta\left(  \sum_{\eta=1}^n \tilde{Y}_{i\beta \delta}^\eta \tilde{H}_{ij}^{\eta \delta}- \cancel{T_{0i}^\beta\left( \tilde{H}_{ij}^{\delta \xi} \right)}^4 - \sum_{\sigma=1}^p \sum_{\eta=1}^n r_{0ij}^{\beta\sigma} \cancel{\tilde{H}_{ij}^{\delta \eta}}^5 \tilde{Y}_{j\sigma \eta}^\xi    \right)e_j^\xi \notag \\
&-\sum_{\delta=1}^n\left( \sum_{\eta=1}^n T_{0i}^\beta \left( \tilde{Y}_{i\alpha\gamma}^\eta \right)\tilde{H}_{ij}^{\eta \delta} + \sum_{\eta=1}^n \tilde{Y}_{i\alpha \gamma}^\eta \cancel{T_{0i}^\beta \left( \tilde{H}_{ij}^{\eta \delta} \right)}^4   - \sum_{\sigma=1}^p \sum_{\eta=1}^n T_{0i}^\beta\left(r_{0ij}^{\alpha \sigma} \right) \tilde{H}_{ij}^{\gamma \eta} \tilde{Y}_{j\sigma \eta}^\delta  - \sum_{\sigma=1}^p \sum_{\eta=1}^n r_{0ij}^{\alpha \sigma} \cancel{T_{0i}^\beta \left( \tilde{H}_{ij}^{\gamma \eta} \right)}^3 \tilde{Y}_{j\sigma \eta}^\delta - \sum_{\sigma=1}^p \sum_{\eta=1}^n r_{0ij}^{\alpha \sigma} \tilde{H}_{ij}^{\gamma \eta} T_{0i}^\beta \left( \tilde{Y}_{j\sigma \eta}^\delta \right) \right) e_j^\delta \notag \\
&-\sum_{\xi=1}^p\sum_{\delta =1}^n r_{0ij}^{\beta \xi}\left( \sum_{\eta=1}^n \tilde{Y}_{i\alpha \gamma}^\eta \cancel{\tilde{H}_{ij}^{\eta \delta}}^5 - \cancel{T_{0i}^\alpha \left( \tilde{H}_{ij}^{\gamma \delta} \right)}^2  - \sum_{\sigma=1}^p \sum_{\eta=1}^n r_{0ij}^{\alpha\sigma} \tilde{H}_{ij}^{\gamma \eta} \tilde{Y}_{j\sigma \eta}^\delta  \right) \tilde{Y}_{j\xi \delta}^\sigma e_j^\sigma + \sum_{\delta, \xi=1}^n \tilde{Y}_{i\beta\gamma}^\delta\left(  \sum_{\eta=1}^n \tilde{Y}_{i\alpha \delta}^\eta \tilde{H}_{ij}^{\eta \delta}- \cancel{T_{0i}^\alpha\left( \tilde{H}_{ij}^{\delta \xi} \right) }^1 - \sum_{\sigma=1}^p \sum_{\eta=1}^n r_{0ij}^{\alpha\sigma} \cancel{ \tilde{H}_{ij}^{\delta \eta}}^6 \tilde{Y}_{j\sigma \eta}^\xi    \right)e_j^\xi \notag \\
&- \sum_{\xi=1}^p\sum_{\delta=1}^n g_{0i\alpha\beta}^\xi \left( \sum_{\eta=1}^n \tilde{Y}_{i\xi \gamma}^\eta \tilde{H}_{ij}^{\eta \delta} - \sum_{\sigma=1}^p \sum_{\eta=1}^n r_{0ij}^{\xi\sigma} \tilde{H}_{ij}^{\gamma \eta} \tilde{Y}_{j\sigma \eta}^\delta  \right) e_j^\delta \notag \\
&=\sum_{\delta,\eta=1}^n T_{0i}^\alpha \left( \tilde{Y}_{i\beta \gamma}^\eta \right) \tilde{H}_{ij}^{\eta \delta} e_j^\delta - \sum_{\delta, \eta=1}^n \sum_{\sigma=1}^p T_{0i}^\alpha \left( r_{0ij}^{\beta \sigma} \right) \tilde{H}_{ij}^{\gamma \eta} \tilde{Y}_{j\sigma \eta}^\delta e_j^\delta - \sum_{\delta, \eta=1}^n \sum_{\sigma=1}^p r_{0ij}^{\beta \sigma} \tilde{H}_{ij}^{\gamma \eta} T_{0i}^\alpha \left( \tilde{Y}_{j\sigma \eta}^\delta \right) e_j^\delta - \sum_{\xi, \sigma=1}^p \sum_{\delta, \eta=1}^n r_{0ij}^{\alpha \xi} r_{0ij}^{\beta \sigma} \tilde{H}_{ij}^{\gamma \eta} \tilde{Y}_{j\sigma \eta}^\delta \tilde{Y}_{j\xi \delta}^\sigma e_j^\sigma - \sum_{\delta, \xi, \eta=1}^n \tilde{Y}_{i\alpha \gamma}^\delta \tilde{Y}_{i\beta \delta}^\eta \tilde{H}_{ij}^{\eta \delta} e_j^\delta \notag \\
&-\sum_{\delta,\eta=1}^n T_{0i}^\beta \left( \tilde{Y}_{i\alpha \gamma}^\eta \right) \tilde{H}_{ij}^{\eta \delta} e_j^\delta + \sum_{\delta, \eta=1}^n \sum_{\sigma=1}^p T_{0i}^\beta \left( r_{0ij}^{\alpha \sigma} \right) \tilde{H}_{ij}^{\gamma \eta} \tilde{Y}_{j\sigma \eta}^\delta e_j^\delta + \sum_{\delta, \eta=1}^n \sum_{\sigma=1}^p r_{0ij}^{\alpha \sigma} \tilde{H}_{ij}^{\gamma \eta} T_{0i}^\beta \left( \tilde{Y}_{j\sigma \eta}^\delta \right) e_j^\delta + \sum_{\xi, \sigma=1}^p \sum_{\delta, \eta=1}^n r_{0ij}^{\beta \xi} r_{0ij}^{\alpha \sigma} \tilde{H}_{ij}^{\gamma \eta} \tilde{Y}_{j\sigma \eta}^\delta \tilde{Y}_{j\xi \delta}^\sigma e_j^\sigma + \sum_{\delta, \xi, \eta=1}^n \tilde{Y}_{i\beta \gamma}^\delta \tilde{Y}_{i\alpha \delta}^\eta \tilde{H}_{ij}^{\eta \delta} e_j^\delta \notag \\
&- \sum_{\xi=1}^p\sum_{\delta, \eta=1}^n g_{0i\alpha\beta}^\xi \tilde{Y}_{i\xi \gamma}^\eta \tilde{H}_{ij}^{\eta \delta} e_j^\delta  + \sum_{\xi, \sigma=1}^p \sum_{\delta, \eta=1}^n g_{0i\alpha\beta}^\xi r_{0ij}^{\xi \sigma} \tilde{H}_{ij}^{\gamma \eta} \tilde{Y}_{j\sigma \eta}^\delta e_j^\delta \notag 
\end{align}}}
Since $\sum_{\gamma,\eta=1}^p r_{0ij}^{\alpha\gamma}r_{0ij}^{\beta\eta} g_{0j\gamma\eta}^\xi+T_{0i}^\alpha \left(r_{0ij}^{\beta\xi}\right)- T_{0i}^\beta \left(r_{0ij}^{\alpha\xi}\right)-\sum_{\eta=1}^p g_{0i\alpha\beta}^\eta r_{0ij}^{\eta\xi}=0$ from Part II, we have from $(\ref{dv7})$ and $(\ref{dv8})$
{\tiny{\begin{align*}
&t\left( S_j- S_i \right)\left(T_{0i}^\alpha \wedge T_{0i}^\beta \right)\left( e_i^\gamma \right) + t \nabla_{\mathscr{H}om}\left(Q_{ij} \right)\left( T_{0i}^\alpha \wedge T_{0i}^\beta \right) \left( e_i^\gamma \right)\\
&=\sum_{\eta=1}^p\sum_{\xi=1}^n r_{0ij}^{\beta \eta} H_{ij}^{\gamma \xi} T_{0i}^\alpha\left(  \tilde{Y}_{j\eta\xi}^\delta \right)e_j^\delta + \sum_{\sigma, \eta=1}^p \sum_{\xi=1}^n r_{0ij}^{\alpha \sigma} r_{0ij}^{\beta \eta} \tilde{H}_{ij}^{\gamma \xi} \tilde{Y}_{j\eta \xi}^\lambda \tilde{Y}_{j\sigma \lambda}^\delta e_j^\delta - \sum_{\sigma=1}^p \sum_{\xi=1}^n r_{0ij}^{\alpha \sigma} \tilde{H}_{ij}^{\gamma \xi} T_{0i}^\beta\left(\tilde{Y}_{j\sigma \xi}^\delta \right) - \sum_{\sigma, \eta=1}^p \sum_{\xi, \lambda=1}^n  r_{0ij}^{\alpha \sigma} r_{0ij}^{\beta \eta} \tilde{H}_{ij}^{\gamma \xi} \tilde{Y}_{j\sigma \xi}^\lambda \tilde{Y}_{j\eta \lambda}^{\delta} e_j^\delta  \\
&- \sum_{\sigma , \eta, \lambda=1}^p r_{0ij}^{\alpha \sigma} r_{0ij}^{\beta \eta} \tilde{H}_{ij}^{\gamma \xi} g_{0j\sigma \eta}^\lambda \tilde{Y}_{j\lambda \xi}^\delta e_j^\delta - \sum_{\delta, \sigma=1}^n T_{0i}^\alpha \left( \tilde{Y}_{i\beta \gamma}^\delta \right) \tilde{H}_{ij}^{\delta \sigma} e_j^\sigma - \sum_{\delta,\sigma,\eta=1}^n \tilde{Y}_{i\beta \gamma}^\eta \tilde{Y}_{i\alpha \eta}^\delta \tilde{H}_{ij}^{\delta \sigma} e_j^\sigma + \sum_{\delta, \sigma=1}^n T_{0i}^\beta \left( \tilde{Y}_{i\alpha \gamma}^\delta \right) \tilde{H}_{ij}^{\delta \sigma} e_j^\sigma + \sum_{\delta, \sigma, \eta=1}^n \tilde{Y}_{i\alpha \gamma}^\eta \tilde{Y}_{i\beta \eta}^\delta \tilde{H}_{ij}^{\delta \sigma} e_j^\sigma  \\
&+ \sum_{\delta, \sigma=1}^n \sum_{\xi=1}^p g_{0i\alpha\beta}^\xi \tilde{Y}_{i\xi \gamma}^\delta \tilde{H}_{ij}^{\delta \sigma} e_j^\sigma \\
&+\sum_{\delta,\eta=1}^n T_{0i}^\alpha \left( \tilde{Y}_{i\beta \gamma}^\eta \right) \tilde{H}_{ij}^{\eta \delta} e_j^\delta - \sum_{\delta, \eta=1}^n \sum_{\sigma=1}^p T_{0i}^\alpha \left( r_{0ij}^{\beta \sigma} \right) \tilde{H}_{ij}^{\gamma \eta} \tilde{Y}_{j\sigma \eta}^\delta e_j^\delta - \sum_{\delta, \eta=1}^n \sum_{\sigma=1}^p r_{0ij}^{\beta \sigma} \tilde{H}_{ij}^{\gamma \eta} T_{0i}^\alpha \left( \tilde{Y}_{j\sigma \eta}^\delta \right) e_j^\delta - \sum_{\xi, \sigma=1}^p \sum_{\delta, \eta=1}^n r_{0ij}^{\alpha \xi} r_{0ij}^{\beta \sigma} \tilde{H}_{ij}^{\gamma \eta} \tilde{Y}_{j\sigma \eta}^\delta \tilde{Y}_{j\xi \delta}^\sigma e_j^\sigma - \sum_{\delta, \xi, \eta=1}^n \tilde{Y}_{i\alpha \gamma}^\delta \tilde{Y}_{i\beta \delta}^\eta \tilde{H}_{ij}^{\eta \delta} e_j^\delta \notag \\
&-\sum_{\delta,\eta=1}^n T_{0i}^\beta \left( \tilde{Y}_{i\alpha \gamma}^\eta \right) \tilde{H}_{ij}^{\eta \delta} e_j^\delta + \sum_{\delta, \eta=1}^n \sum_{\sigma=1}^p T_{0i}^\beta \left( r_{0ij}^{\alpha \sigma} \right) \tilde{H}_{ij}^{\gamma \eta} \tilde{Y}_{j\sigma \eta}^\delta e_j^\delta + \sum_{\delta, \eta=1}^n \sum_{\sigma=1}^p r_{0ij}^{\alpha \sigma} \tilde{H}_{ij}^{\gamma \eta} T_{0i}^\beta \left( \tilde{Y}_{j\sigma \eta}^\delta \right) e_j^\delta + \sum_{\xi, \sigma=1}^p \sum_{\delta, \eta=1}^n r_{0ij}^{\beta \xi} r_{0ij}^{\alpha \sigma} \tilde{H}_{ij}^{\gamma \eta} \tilde{Y}_{j\sigma \eta}^\delta \tilde{Y}_{j\xi \delta}^\sigma e_j^\sigma + \sum_{\delta, \xi, \eta=1}^n \tilde{Y}_{i\beta \gamma}^\delta \tilde{Y}_{i\alpha \delta}^\eta \tilde{H}_{ij}^{\eta \delta} e_j^\delta \notag \\
&- \sum_{\xi=1}^p\sum_{\delta, \eta=1}^n g_{0i\alpha\beta}^\xi \tilde{Y}_{i\xi \gamma}^\eta \tilde{H}_{ij}^{\eta \delta} e_j^\delta  + \sum_{\xi, \sigma=1}^p \sum_{\delta, \eta=1}^n g_{0i\alpha\beta}^\xi r_{0ij}^{\xi \sigma} \tilde{H}_{ij}^{\gamma \eta} \tilde{Y}_{j\sigma \eta}^\delta e_j^\delta \\
&=0
\end{align*}}}

We show that $-\delta\left( \left\{ Q_{ij}\right\} \right) + \nabla_{\mathscr{H}om}^0\left( \left\{ h_{ijk}\right\} \right)=0$. In fact, first we note that
{\small{\begin{align}\label{dv5}
&t\left(Q_{ij}- Q_{ik}+ Q_{jk}\right)\left(T_{0i}^\alpha\right)\left(e_i^\gamma\right)= tQ_{ij}(T_{0i}^\alpha)(e_i^\gamma)- tQ_{ik}\left(T_{0i}^\alpha\right)\left(e_i^\gamma\right) + \sum_{\beta=1}^p\sum_{\eta=1}^n r_{0ij}^{\alpha\beta} \tilde{H}_{ij}^{\gamma \eta} t Q_{jk}\left(T_{0j}^\beta\right)\left(e_j^\eta\right) \\
&=\sum_{\eta=1}^n tQ_{ij}^{\alpha \gamma\eta} e_j^\eta - \sum_{\delta=1}^n tQ_{ik}^{\alpha \gamma\delta}e_k^\delta + \sum_{\beta=1}^p\sum_{\delta,\eta=1}^n r_{0ij}^{\alpha\beta} \tilde{H}_{ij}^{\gamma \eta} t Q_{jk}^{\beta \eta \delta} e_k^\delta=\sum_{\delta=1}^n\sum_{\eta=1}^n tQ_{ij}^{\alpha \gamma\eta}\tilde{H}_{jk}^{\eta \delta}e_k^\delta  - \sum_{\delta=1}^n tQ_{ik}^{\alpha \gamma\delta}e_k^\delta + \sum_{\beta=1}^p\sum_{\delta, \eta=1}^n r_{0ij}^{\alpha\beta} \tilde{H}_{ij}^{\gamma \eta} t Q_{jk}^{\beta \eta \delta} e_k^\delta  \notag \\
&=\sum_{\delta, \eta=1}^n \left( \sum_{\beta=1}^n \tilde{Y}_{i\alpha \gamma}^\beta \tilde{H}_{ij}^{\beta \eta}- T_{0i}^\alpha\left( \tilde{H}_{ij}^{\gamma \eta} \right) - \sum_{\beta=1}^p \sum_{\sigma=1}^n r_{0ij}^{\alpha\beta} \tilde{H}_{ij}^{\gamma \sigma} \tilde{Y}_{j\beta \sigma}^\eta\right)\tilde{H}_{jk}^{\eta \delta} e_k^\delta - \sum_{\delta=1}^n \left(\sum_{\beta=1}^n \tilde{Y}_{i\alpha \gamma}^\beta \tilde{H}_{ik}^{\beta \delta}- T_{0i}^\alpha\left( \tilde{H}_{ik}^{\gamma \delta} \right) - \sum_{\beta=1}^p \sum_{\eta=1}^n r_{0ik}^{\alpha\beta} \tilde{H}_{ik}^{\gamma \eta} \tilde{Y}_{k\beta \eta}^\delta \right) e_k^\delta \notag \\
&+ \sum_{\beta=1}^p \sum_{\delta, \eta = 1 }^n r_{0ij}^{\alpha\beta} \tilde{H}_{ij}^{\gamma \eta} \left( \sum_{\xi=1}^n \tilde{Y}_{j\beta \eta}^\xi \tilde{H}_{jk}^{\xi \delta}- T_{0j}^\beta\left( \tilde{H}_{jk}^{\eta \delta} \right) - \sum_{\xi=1}^p \sum_{\sigma=1}^n r_{0jk}^{\beta\xi} \tilde{H}_{jk}^{\eta \sigma} \tilde{Y}_{k\xi \sigma}^\delta    \right)  e_k^\delta \notag \\
&= -  \sum_{\delta, \beta=1}^n \tilde{Y}_{i\alpha \gamma}^\beta   \left( \tilde{H}_{ik}^{\beta \delta}- \sum_{\eta=1}^n \tilde{H}_{ij}^{\beta \eta} \tilde{H}_{jk}^{\eta \delta}         \right) e_k^\delta + \sum_{\beta=1}^p\sum_{\eta, \delta =1}^n r_{0ik}^{\alpha\beta}\left(\tilde{H}_{ik}^{\gamma \eta}- \sum_{\sigma=1}^n \tilde{H}_{ij}^{\gamma \sigma} \tilde{H}_{jk}^{\sigma \eta}   \right) \tilde{Y}_{k\beta \eta}^\delta e_k^\delta + \sum_{\delta=1}^n \left[ T_{0i}^\alpha, \tilde{H}_{ik}^{\gamma\delta} - \sum_{\eta=1}^n \tilde{H}_{ij}^{\gamma \eta} \tilde{H}_{jk}^{\eta \delta}     \right] e_k^\delta \notag
\end{align}}}
On the other hand, we note that
{\small{\begin{align}
&t\nabla_G^0\left(h_{ijk}\right)\left(T_{0i}^\alpha\right)\left(e_i^\gamma\right)=t \left\{ T_{0i}^\alpha, h_{ijk}\right\}_{\mathscr{H}om}\left(e_i^\gamma\right)=t\left\{ T_{0i}^\alpha, h_{ijk}\left(e_i^\gamma\right)\right\}_G -t h_{ijk}\left(\sum_{\eta=1}^n \tilde{Y}_{i\alpha \gamma}^\eta e_i^\eta   \right)=\left\{ T_{0i}^\alpha, \sum_{\delta=1}^n th_{ijk}^{\gamma \delta} e_k^\delta \right\}_G - \sum_{\eta,\delta=1}^n \tilde{Y}_{i\alpha \gamma}^\eta t h_{ijk}^{\eta \delta} e_k^\delta \label{dv6}\\
&= \sum_{\delta=1}^n \left\{ T_{0i}^\alpha , \left( \tilde{H}_{ik}^{\gamma \delta} - \sum_{\beta=1}^n \tilde{H}_{ij}^{\gamma \beta}\tilde{H}_{jk}^{\beta \delta}            \right)        e_k^\delta     \right\}_G - \sum_{\eta, \delta=1}^n \tilde{Y}_{i\alpha \gamma}^\eta \left(  \tilde{H}_{ik}^{\eta \delta} - \sum_{\beta=1}^n \tilde{H}_{ij}^{\eta \beta} \tilde{H}_{jk}^{\beta \delta}     \right) e_k^\delta \notag \\
&=\sum_{\delta=1}^n \left[ T_{0i}^\alpha, \tilde{H}_{ik}^{\gamma \delta}- \sum_{\beta=1}^n \tilde{H}_{ij}^{\gamma \beta} \tilde{H}_{jk}^{\beta \delta}\right] e_k^\delta + \sum_{\delta,\eta=1}^n\sum_{\xi=1}^p r_{0ik}^{\alpha \xi}\left( \tilde{H}_{ik}^{\gamma \delta}  - \sum_{\beta=1}^n \tilde{H}_{ij}^{\gamma \beta} \tilde{H}_{jk}^{\beta \delta}\right)\tilde{Y}_{k\xi \delta}^\eta e_k^\eta  - \sum_{\eta, \delta=1}^n \tilde{Y}_{i\alpha \gamma}^\eta \left(  \tilde{H}_{ik}^{\eta \delta} - \sum_{\beta=1}^n \tilde{H}_{ij}^{\eta \beta} \tilde{H}_{jk}^{\beta \delta}     \right) e_k^\delta  \notag
\end{align}}}
Hence from $(\ref{dv5})$ and $(\ref{dv6})$ we have $-\delta\left( \left\{Q_{ij} \right\}\right)+ \nabla_G^0\left(\{h_{ijk}\}\right)=0$.

We show that $-\delta\left( \left\{ h_{ijk} \right\} \right)=0$. In fact, we note that
{\tiny{\begin{align*}
&t\left(h_{jkl} - h_{ikl} + h_{ijl} - h_{ijk} \right)\left(e_i^\alpha\right) = \sum_{\beta=1}^n \sum_{\delta=1}^n \tilde{H}_{ij}^{\alpha \beta} t h_{jkl}^{\beta \delta} e_l^\delta - \sum_{\delta=1}^n th_{ikl}^{\alpha \delta} e_l^\delta + \sum_{\delta=1}^n t h_{ijl}^{\alpha \delta} e_l^\delta - \sum_{\eta, \delta=1}^n t h_{ijk}^{\alpha \eta} \tilde{H}_{kl}^{\eta \delta} e_l^\delta\\
&= \sum_{\beta, \delta=1}^n \tilde{H}_{ij}^{\alpha\beta}\left(  \tilde{H}_{jl}^{\beta \delta} - \sum_{\sigma=1}^n \tilde{H}_{jk}^{\beta \sigma} \tilde{H}_{kl}^{\sigma \delta}   \right) e_l^\delta - \sum_{\delta=1}^n \left( \tilde{H}_{il}^{\alpha \delta} - \sum_{\sigma=1}^n \tilde{H}_{ik}^{\alpha \sigma} \tilde{H}_{kl}^{\sigma \delta} \right) e_l^\delta + \sum_{\delta=1}^n \left( \tilde{H}_{il}^{\alpha \delta} - \sum_{\sigma=1}^n \tilde{H}_{ij}^{\alpha \sigma} \tilde{H}_{jl}^{\sigma \delta} \right) e_l^\delta - \sum_{\eta, \delta=1}^n \left( \tilde{H}_{ik}^{\alpha \eta} - \sum_{\sigma=1}^n \tilde{H}_{ij}^{\alpha \sigma} \tilde{H}_{jk}^{\sigma \eta} \right) \tilde{H}_{kl}^{\eta \delta} e_l^\delta \\
& = 0
\end{align*}}}
This proves the claim. 

Let $\left\{\tilde{H}_{ij}'^{\alpha\beta} \right\}, \left\{ \tilde{Y}_{i\alpha \gamma}'^\beta \right\}$ be another arbitrary collection inducing $\left\{ H_{ij}^{\alpha\beta} \right\}, \left\{ Y_{i\alpha\gamma}^\beta \right\}$. Then we claim that the $2$-cocycle $\beta:=\left( \left\{-S_i' \right\}, \left\{Q_{ij}' \right\}, \left\{h_{ijk}' \right\} \right)$ associated with $\left(\left\{ H_{ij}'^{\alpha\beta}\right\}, \left\{ \tilde{Y}_{i\alpha\gamma}'^\beta \right\} \right)$ is cohomologous to the $2$-cocycle $\alpha=\left(\left\{-S_i \right\}, \left\{Q_{ij} \right\}, \left\{h_{ijk} \right\} \right)$ associated with $\left(\left\{ H_{ij}^{\alpha\beta}\right\}, \left\{ \tilde{Y}_{i\alpha\gamma}^\beta \right\} \right)$. Note that $\tilde{H}_{ij}'^{\alpha\beta}= \tilde{H}_{ij}^{\alpha\beta}+ t H_{ij}'^{\alpha\beta}$ for some $H_{ij}'^{\alpha\beta}\in \Gamma\left(U_{ij}, \mathcal{O}_X\right)$ and $\tilde{Y}_{i\alpha\gamma}'^\beta = \tilde{Y}_{i\alpha\gamma}^\beta + t Y_{i\alpha \gamma}'^\beta $ for some $Y_{i\alpha\gamma}'^\beta \in \Gamma\left(U_i, \mathcal{O}_X\right)$. We define $\Phi_i'\in \Gamma\left( U_i, \mathscr{H}om_{\mathcal{O}_X}\left(T_{\mathcal{F}_0}, \mathscr{H}om_{\mathcal{O}_X} \left(G, G \right)  \right)\right)$ by
\begin{align*}
\Phi_i':\Gamma\left(U_i, T_{\mathcal{F}_0}\right) &\to  \Gamma\left(U_i, \mathscr{H}om_{\mathcal{O}_X}\left( G, G \right) \right) \\
                                   T_{0i}^\alpha &\mapsto \left( e_i^\gamma\mapsto \sum_{\beta=1}^n Y_{i\alpha \gamma}'^\beta e_i^\beta    \right)
\end{align*} 
and we define $H_{ij}' \in \Gamma\left( U_{ij}, \mathscr{H}om_{\mathcal{O}_X}\left(G, G\right) \right)$ by
\begin{align*}
H_{ij}':\Gamma\left(U_{ij}, G\right) &\to \Gamma\left(U_{ij}, G\right)\\
                       e_i^\alpha &\mapsto \sum_{\beta=1}^n H_{ij}'^{\alpha\beta} e_j^\beta
\end{align*}
Then we note that
{\tiny{\begin{align}
&tS_i'\left(T_{0i}^\alpha\wedge T_{0i}^\beta\right) \left(e_i^\gamma\right) \label{dv9}\\
&= \sum_{\delta=1}^n \left( T_{0i}^\alpha \left( \tilde{Y}_{i\beta \gamma}'^\delta \right) + \sum_{\eta=1}^n \tilde{Y}_{i\beta\gamma}'^\eta \tilde{Y}_{i\alpha \eta}'^\delta - T_{0i}^\beta \left( \tilde{Y}_{i\alpha \gamma}'^\delta \right)   -    \sum_{\eta=1}^n \tilde{Y}_{i\alpha \gamma}'^\eta \tilde{Y}_{i\beta \eta}'^\delta - \sum_{\xi=1}^p g_{0i\alpha\beta}^\xi \tilde{Y}_{i\xi \gamma}'^\delta   \right) e_i^\delta \notag \\
&= \sum_{\delta=1}^n \left( T_{0i}^\alpha \left( \tilde{Y}_{i\beta \gamma}^\delta + t Y_{i\beta\gamma}'^\delta \right) + \sum_{\eta=1}^n  \left(\tilde{Y}_{i\beta\gamma}^\eta + t Y_{i\beta \gamma}'^\eta \right) \left(\tilde{Y}_{i\alpha \eta}^\delta  + t Y_{i\alpha \eta}'^\delta \right)- T_{0i}^\beta \left( \tilde{Y}_{i\alpha \gamma}^\delta + t Y_{i\alpha\gamma}'^\delta \right)   -    \sum_{\eta=1}^n \left(\tilde{Y}_{i\alpha \gamma}^\eta+ t Y_{i\alpha \gamma}'^\eta \right)\left( \tilde{Y}_{i\beta \eta}^\delta + t Y_{i\beta \eta}'^\delta\right) - \sum_{\xi=1}^p g_{0i\alpha\beta}^\xi \left(\tilde{Y}_{i\xi \gamma}^\delta + t  Y_{i\xi \gamma}'^{\delta} \right) \right) e_i^\delta \notag \\
&= t S_i\left(T_{0i}^\alpha \wedge T_{0i}^\beta\right)\left(e_i^\gamma\right) + t\sum_{\delta=1}^n \left( \left[ T_{0i}^\alpha,  Y_{i\beta \gamma}'^\delta\right] + \sum_{\eta=1}^n R_{i\beta \gamma}^\eta Y_{i\alpha \eta}'^\delta + \sum_{\eta=1}^n Y_{i\beta\gamma}'^\eta R_{i\alpha \eta}^\delta - \left[ T_{0i}^\beta, Y_{i\alpha \gamma}'^\delta \right]  - \sum_{\eta=1}^n R_{i\alpha \gamma}^\eta Y_{i\beta \eta}'^\delta  - \sum_{\eta=1}^n Y_{i\alpha \gamma}^\eta R_{i\beta \eta}^\delta - \sum_{\xi=1}^p g_{0i\alpha \beta}^\xi Y_{i\xi \gamma}'^\delta\right)e_i^\delta \notag
\end{align}}}
and
{\small{\begin{align}
&\nabla_{\mathscr{H}om}^1\left(\Phi_i' \right)\left(T_{0i}^\alpha \wedge T_{0i}^\beta\right)\left(e_i^\gamma \right)= \left\{ T_{0i}^\alpha, \Phi_i' \left(T_{0i}^\beta\right)\right\}_{\mathscr{H}om}\left(e_i^\gamma \right) - \left\{T_{0i}^\beta, \Phi_i' \left(T_{0i}^\alpha \right) \right\}_{\mathscr{H}om}\left(e_i^\gamma \right) - \sum_{\xi=1}^p g_{0i\alpha\beta}^\xi  \Phi_i' \left(T_{0i}^\xi \right)\left(e_i^\gamma \right) \label{dv10}\\
&=\sum_{\delta=1}^n \left\{ T_{0i}^\alpha, Y_{i\beta \gamma}'^\delta e_i^\delta \right\}_G - \sum_{\delta, \eta=1}^n R_{i\alpha \gamma}^\eta Y_{i\beta \eta}'^\delta e_i^\delta - \sum_{\delta=1}^n \left\{ T_{0i}^\beta, Y_{i\alpha \gamma}'^\delta e_i^\delta \right\}_G + \sum_{\delta, \eta=1}^n R_{i\beta \gamma}^\eta Y_{i\alpha \eta}'^\delta e_i^\delta - \sum_{\xi=1}^p g_{0i\alpha\beta}^\xi Y_{i\xi \gamma}'^\delta e_i^\delta \notag \\
&=\sum_{\delta=1}^n \left[ T_{0i}^\alpha Y_{i\beta\gamma}'^\delta \right] e_i^\delta + \sum_{\delta,\eta=1}^n Y_{i\beta\gamma}'^\eta R_{i\alpha \eta}^\delta e_i^\delta - \sum_{\delta, \eta=1}^n R_{i\alpha \gamma}^\eta Y_{i\beta \eta}'^\delta e_i^\delta - \sum_{\delta=1}^n \left[ T_{0i}^\beta Y_{i\alpha\gamma}'^\delta \right] e_i^\delta - \sum_{\delta,\eta=1}^n Y_{i\alpha\gamma}'^\eta R_{i\beta \eta}^\delta e_i^\delta +  \sum_{\delta, \eta=1}^n R_{i\beta \gamma}^\eta Y_{i\alpha \eta}'^\delta e_i^\delta - \sum_{\xi=1}^p g_{0i\alpha\beta}^\xi Y_{i\xi \gamma}'^\delta e_i^\delta \notag
\end{align}}}

Then from $(\ref{dv9})$ and $(\ref{dv10})$ we have
\begin{align}\label{dv14}
S_i'= S_i+ \nabla_{\mathscr{H}om}^1\left(\Phi_i \right) \iff - S_i- \left(-S_i' \right)= \nabla_{\mathscr{H}om}^1\left(\Phi_i \right) 
\end{align}
On the other hand, we note that
\begin{align}
&t Q_{ij}' \left(T_{0i}^\alpha\right)\left(e_i^\gamma\right)= \sum_{\delta=1}^n \left(\sum_{\beta=1}^n \tilde{Y}_{i\alpha \gamma}'^\beta \tilde{H}_{ij}'^{\beta \delta}- T_{0i}^\alpha\left( \tilde{H}_{ij}'^{\gamma \delta} \right) - \sum_{\beta=1}^p \sum_{\eta=1}^n r_{0ij}^{\alpha\beta} \tilde{H}_{ij}'^{\gamma \eta} \tilde{Y}_{j\beta \eta}'^\delta \right) e_j^\delta \label{dv11}\\
&=\sum_{\delta=1}^n \left(\sum_{\beta=1}^n \left( \tilde{Y}_{i\alpha \gamma}^\beta +t Y_{i\alpha\gamma}'^\beta\right) \left(\tilde{H}_{ij}^{\beta \delta}+ t H_{ij}'^{\beta \delta}\right)- T_{0i}^\alpha\left( \tilde{H}_{ij}^{\gamma \delta} + t H_{ij}'^{\gamma \delta} \right) - \sum_{\beta=1}^p \sum_{\eta=1}^n r_{0ij}^{\alpha\beta} \left(\tilde{H}_{ij}^{\gamma \eta} + t H_{ij}'^{\gamma \eta}\right)\left( \tilde{Y}_{j\beta \eta}^\delta+t Y_{j\beta \eta}'^\delta\right)  \right)  e_j^\delta \notag\\
&=t Q_{ij}\left(T_{0i}^\alpha\right)\left(e_i^\gamma\right) + t \sum_{\delta=1}^n \left( \sum_{\beta=1}^n R_{i\alpha \gamma}^\beta H_{ij}'^{\beta \delta} + \sum_{\beta=1}^n Y_{i\alpha \gamma}'^\beta G_{ij}^{\beta \delta}- \left[T_{0i}^\alpha , H_{ij}'^{\gamma \delta}\right] -\sum_{\beta=1}^p\sum_{\eta=1}^n r_{0ij}^{\alpha\beta} G_{ij}^{\gamma \eta} Y_{j\beta \eta}'^\delta - \sum_{\beta=1}^p \sum_{\eta=1}^n r_{0ij}^{\alpha\beta} H_{ij}'^{\gamma \eta} R_{j\beta \eta}^\delta \right) e_j^\delta \notag 
\end{align}
and
\begin{align}
&\nabla_{\mathscr{H}om}^0 \left(H_{ij}' \right)\left(T_{0i}^\alpha\right)\left(e_i^\gamma\right)=  \left\{ T_{0i}^\alpha, H_{ij}'\right\}_{\mathscr{H}om}\left(e_i^\gamma\right) =\left\{ T_{0i}^\alpha, H_{ij}' \left(e_i^\gamma\right)\right\}_G- H_{ij}' \left( \left\{ T_{0i}^\alpha, e_i^\gamma \right\}_G \right) \label{dv12}\\
&= \left\{ T_{0i}^\alpha, \sum_{\delta=1}^n H_{ij}'^{\gamma \delta}e_j^\delta\right\}_G - \sum_{\eta, \delta=1}^n R_{i\alpha \gamma}^\eta H_{ij}'^{\eta \delta} e_j^\delta =\sum_{\delta=1}^n \left[ T_{0i}^\alpha,  H_{ij}'^{\gamma \delta}   \right] e_j^\delta +\sum_{\beta=1}^p \sum_{\eta, \delta=1}^n r_{0ij}^{\alpha\beta} H_{ij}'^{\gamma \eta} R_{j\beta \eta}^\delta e_j^\delta \notag 
\end{align}
and
\begin{align}
\left(\Phi_j- \Phi_i\right)\left(T_{0i}^\alpha\right)\left(e_i^\gamma\right)&=\sum_{\beta=1}^p\sum_{\eta=1}^n r_{0ij}^{\alpha\beta} G_{ij}^{\gamma \eta} \Phi_j\left(T_{0j}^\beta\right)\left(e_j^\eta\right) - \Phi_i \left(T_{0i}^\alpha\right)\left(e_i^\gamma\right)= \sum_{\beta=1}^p\sum_{\eta, \delta=1}^n r_{0ij}^{\alpha\beta} G_{ij}^{\gamma \eta} Y_{j\beta \eta}'^\delta e_j^\delta - \sum_{\beta=1}^n Y_{i\alpha \gamma}'^\beta e_i^\beta \label{dv13}
\end{align}

Then from $(\ref{dv11}),(\ref{dv12})$ and $(\ref{dv13})$ we have
\begin{align} \label{dv15}
Q_{ij}'= Q_{ij}- \nabla_{\mathscr{H}om}^0 \left(H_{ij}' \right) + \Phi_i- \Phi_j \iff Q_{ij}-Q_{ij}'= \Phi_j- \Phi_i + \nabla_{\mathscr{H}om}^0\left(H_{ij}' \right)
\end{align}

We note that
\begin{align*}
&th_{ijk}' \left(e_i^\alpha\right) =\sum_{\delta=1}^n th_{ijk}'^{\alpha \delta}e_k^\delta = \sum_{\delta=1}^n \left( \tilde{H}_{ik}'^{\alpha \delta} - \sum_{\eta=1}^n \tilde{H}_{ij}'^{\alpha \eta} \tilde{H}_{jk}'^{\eta \delta}    \right) e_k^\delta = \sum_{\delta=1}^n \left( \tilde{H}_{ik}^{\alpha \delta} +t H_{ik}'^{\alpha\delta} - \sum_{\eta=1}^n \left( \tilde{H}_{ij}^{\alpha \eta}+ t H_{ij}'^{\alpha \eta}\right) \left(\tilde{H}_{jk}^{\eta \delta}  + t H_{jk}'^{\eta \delta}\right)   \right) e_k^\delta\\
&= t h_{ijk} \left(e_i^\alpha\right) +t \sum_{\delta=1}^n \left( H_{ik}'^{\alpha \delta} - \sum_{\eta=1}^n G_{ij}^{\alpha \eta} H_{jk}'^{\eta \delta} - \sum_{\eta=1}^n  H_{ij}'^{\alpha \eta} G_{jk}^{\eta \delta} \right) e_k^\delta
\end{align*}
Then we have
\begin{align}\label{dv16}
\left\{h_{ijk}- h_{ijk}' \right\}= \delta\left( \left\{H_{ij}' \right\} \right)
\end{align}
Then $(\ref{dv14}),(\ref{dv15})$ and $(\ref{dv16})$ imply that $\left( \left\{ \Phi_i' \right\}, \left\{ H_{ij}'\right\} \right)$ is mapped to $\alpha- \beta$, so that $\alpha$ is cohomologous to $\beta$. So given a small extension $e: 0 \to (t) \to \tilde{A} \to A \to 0$ and an infinitesimal deformation $\eta$ of $\left(G, \nabla_G\right)$ over $A$,  we can associate an element $o_\eta(e):=$ the cohomology class of $\alpha\in \mathbb{H}^2\left(X, \mathscr{H}om_{\mathcal{O}_X}\left(G, G\right)^\bullet \right)$. We note that $o_\eta(e)=0$ if and only if there exists a collection $\left\{\tilde{H}_{ij}^{\alpha\beta}\right\}$ and $\left\{\tilde{Y}_{i\alpha \gamma}^\beta \right\}$ such that the associated cohomology class $\left( \left\{-S_i \right\}, \left\{Q_{ij} \right\}, \left\{h_{ijk} \right\} \right)$ is $0$. This implies that there exists $\left\{\Psi_i \right\}\in C^0\left( \mathcal{U}, \mathscr{H}om_{\mathcal{O}_X}\left( T_{\mathcal{F}_0}, \mathscr{H}om_{\mathcal{O}_X}\left(G, G\right) \right)\right)$ and $\left\{L_{ij} \right\}\in C^1\left(\mathcal{U}, \mathscr{H}om_{\mathcal{O}_X}\left(G, G\right) \right)$ such that $\nabla_{\mathscr{H}om}^1\left(\Psi_i \right)=-S_i, \delta \left( \left\{\Psi_i\right\} \right)+ \nabla_{\mathscr{H}om}^0\left( \left\{L_{ij}\right\}\right)= \left\{Q_{ij} \right\}$, and $\delta\left(\left\{L_{ij} \right\}\right)= \left\{h_{ijk} \right\}$, where $\Psi_i\in \Gamma\left(U_i, \mathscr{H}om_{\mathcal{O}_X}\left( T_{\mathcal{F}_0}, \mathscr{H}om_{\mathcal{O}_X}\left( G, G \right) \right) \right)$ is defined in the following way:
\begin{align*}
\Psi_i : \Gamma\left( U_i, T_{\mathcal{F}_0}  \right) &\to \Gamma\left( U_i, \mathscr{H}om_{\mathcal{O}_X}\left( G, G \right) \right) \\
T_{0i}^\alpha &\mapsto \left( e_i^\gamma \mapsto \sum_{\eta=1}^n \Psi_{i\alpha\gamma}^\eta e_i^\eta \right)\,\,\,\,\,\,\,\,\textnormal{for some $\Psi_{i\alpha\gamma}^\eta \in \Gamma\left( U_i, \mathcal{O}_X \right)$}
\end{align*}
and $L_{ij}\in \Gamma\left( U_{ij}, \mathscr{H}om_{\mathcal{O}_X}\left( G, G \right) \right)$ is defined in the following way:
\begin{align*}
L_{ij}: \Gamma\left( U_{ij}, G \right) &\to \Gamma\left( U_{ij}, G \right) \\
                                  e_i^\alpha &\mapsto \sum_{\eta=1}^n L_{ij}^{\alpha \eta } e_j^\eta \,\,\,\,\,\,\,\,\,\textnormal{for some}\,\,\, L_{ij}^{\alpha \eta} \in \Gamma\left( U_{ij}, \mathcal{O}_X \right)
\end{align*}

Then we have
\begin{align*}
&\left(t L_{ij}- t L_{ik}+ t L_{jk}\right)\left(e_i^\alpha \right)= t h_{ijk}\left(e_i^\alpha \right)\\
&\iff  t\sum_{\eta, \delta=1}^n L_{ij}^{\alpha \eta} \tilde{H}_{jk}^{\eta \delta} e_k^\delta - t\sum_{\delta=1}^n L_{ik}^{\alpha \delta} e_k^\delta + t\sum_{\eta,\delta=1}^n \tilde{H}_{ij}^{\alpha \eta} L_{jk}^{\eta \delta} e_k^\delta= \sum_{\delta=1}^n \left(\tilde{H}_{ik}^{\alpha \delta} - \sum_{\eta=1}^n \tilde{H}_{ij}^{\alpha \eta} \tilde{H}_{jk}^{\eta \delta}     \right) e_k^\delta\\
&\iff \sum_{\delta=1}^n \left( \tilde{H}_{ik}^{\alpha \delta}+ tL_{ik}^{\alpha \delta}- \sum_{\eta=1}^n \left( \tilde{H}_{ij}^{\alpha \eta}+ t L_{ij}^{\alpha \eta}\right) \left( \tilde{H}_{jk}^{\eta \delta} + tL_{jk}^{\eta \delta} \right) \right) e_k^\delta =0
\end{align*}
Hence we have
\begin{align} \label{dv17}
 \tilde{H}_{ik}^{\alpha \delta}+ tL_{ik}^{\alpha \delta}- \sum_{\eta=1}^n \left( \tilde{H}_{ij}^{\alpha \eta}+ t L_{ij}^{\alpha \eta}\right) \left( \tilde{H}_{jk}^{\eta \delta} + tL_{jk}^{\eta \delta} \right)=0
\end{align}
and
\begin{align*}
&t\Psi_j\left(T_{0i}^\alpha\right)\left(e_i^\gamma\right)- t\Psi_i \left(T_{0i}^\alpha\right)\left(e_i^\gamma\right)+ t\nabla_{\mathscr{H}om}^0\left(L_{ij}\right)\left(T_{0i}^\alpha\right)\left(e_i^\gamma\right)= t Q_{ij} \left(T_{0i}^\alpha\right)\left(e_i^\gamma\right)\\
\iff & \sum_{\beta=1}^p\sum_{\eta, \delta=1}^n r_{0ij}^{\alpha\beta} \tilde{H}_{ij}^{\gamma \eta} t\Psi_{j\beta \eta}^\delta e_j^\delta - \sum_{\delta, \eta=1}^n t\Psi_{i\alpha \gamma}^\eta \tilde{H}_{ij}^{\eta \delta} e_j^\delta + t \left\{ T_{0i}^\alpha, L_{ij}\right\}_{\mathscr{H}om}\left(e_i^\gamma\right)\\
& = \sum_{\delta=1}^n \left(\sum_{\eta=1}^n \tilde{Y}_{i\alpha \gamma}^\eta \tilde{H}_{ij}^{\eta \delta}- T_{0i}^\alpha\left( \tilde{H}_{ij}^{\gamma \delta} \right) - \sum_{\beta=1}^p \sum_{\eta=1}^n r_{0ij}^{\alpha\beta} \tilde{H}_{ij}^{\gamma \eta} \tilde{Y}_{j\beta \eta}^\delta  \right) e_j^\delta\\
\iff & \sum_{\beta=1}^p\sum_{\eta, \delta=1}^n r_{0ij}^{\alpha\beta} \tilde{H}_{ij}^{\gamma \eta} t\Psi_{j\beta \eta}^\delta e_j^\delta - \sum_{\delta, \eta=1}^n t\Psi_{i\alpha \gamma}^\eta \tilde{H}_{ij}^{\eta \delta} e_j^\delta +t \sum_{\delta=1}^n \left\{ T_{0i}^\alpha, L_{ij}^{\gamma \delta} e_j^\delta   \right\}_G -  \sum_{\eta, \delta=1}^n \tilde{Y}_{i\alpha \gamma}^\eta t L_{ij}^{\eta \delta} e_j^\delta\\
& = \sum_{\delta=1}^n \left(\sum_{\eta=1}^n \tilde{Y}_{i\alpha \gamma}^\eta \tilde{H}_{ij}^{\eta \delta}- T_{0i}^\alpha\left( \tilde{H}_{ij}^{\gamma \delta} \right) - \sum_{\beta=1}^p \sum_{\eta=1}^n r_{0ij}^{\alpha\beta} \tilde{H}_{ij}^{\gamma \eta} \tilde{Y}_{j\beta \eta}^\delta  \right) e_j^\delta
\end{align*}

Then we have
\begin{align} \label{dv18}
\sum_{\eta=1}^n \left( \tilde{Y}_{i\alpha \gamma}^\eta + t \Psi_{i\alpha\gamma}^\eta\right)\left( \tilde{H}_{ij}^{\eta \delta}+ t L_{ij}^{\eta \delta}\right)- T_{0i}^\alpha\left( \tilde{H}_{ij}^{\gamma \delta} +t L_{ij}^{\gamma \delta}\right) - \sum_{\beta=1}^p \sum_{\eta=1}^n r_{0ij}^{\alpha\beta} \left( \tilde{H}_{ij}^{\gamma \eta}+ tL_{ij}^{\gamma \eta}\right)\left( \tilde{Y}_{j\beta \eta}^\delta + t \Psi_{j\beta\eta}^\delta\right)=0
\end{align}

We note that
\begin{align*}
&t \nabla_{\mathscr{H}om}^1\left(\Psi_i \right)\left(T_{0i}^\alpha\wedge T_{0i}^\beta \right)\left(e_i^\gamma\right)= - tS_i \left(T_{0i}^\alpha\wedge T_{0i}^\beta \right) \left(e_i^\gamma\right)\\
\iff & t \left\{ T_{0i}^\alpha, \Psi_i\left(T_{0i}^\beta\right)\right\}_{\mathscr{H}om} \left(e_i^\gamma\right) - t\left\{ T_{0i}^\beta, \Psi_i\left(T_{0i}^\alpha\right)\right\}_{\mathscr{H}om}(e_i^\gamma)- \sum_{\xi=1}^p g_{0\alpha\beta}^\xi  \Psi_i \left(T_{0i}^\xi \right)\left(e_i^\gamma\right)\\
&= - \sum_{\delta=1}^n \left( T_{0i}^\alpha \left( \tilde{Y}_{i\beta \gamma}^\delta \right) + \sum_{\eta=1}^n \tilde{Y}_{i\beta\gamma}^\eta \tilde{Y}_{i\alpha \eta}^\delta - T_{0i}^\beta \left( \tilde{Y}_{i\alpha \gamma}^\delta \right)   -    \sum_{\eta=1}^n \tilde{Y}_{i\alpha \gamma}^\eta \tilde{Y}_{i\beta \eta}^\delta - \sum_{\xi=1}^p g_{0i\alpha\beta}^\xi \tilde{Y}_{i\xi \gamma}^\delta  \right) e_i^\delta \\
\iff & \sum_{\delta=1}^n \left\{ T_{0i}^\alpha, t \Psi_{i\beta \gamma}^\delta e_i^\delta\right\}_G - \sum_{\delta, \eta=1}^n \tilde{Y}_{i\alpha \gamma}^\eta t \Psi_{i\beta \eta}^\delta e_i^\delta -  \sum_{\delta=1}^n \left\{ T_{0i}^\beta, t \Psi_{i\alpha \gamma}^\delta e_i^\delta\right\}_G + \sum_{\delta, \eta=1}^n \tilde{Y}_{i\beta \gamma}^\eta t \Psi_{i\alpha \eta}^\delta e_i^\delta - \sum_{\xi=1}^p \sum_{\delta=1}^n t \Psi_{i\xi \gamma}^\delta e_i^\delta\\
&=\sum_{\delta=1}^n T_{0i}^\alpha\left( t\Psi_{i\beta \gamma}^\delta \right)e_i^\delta + \sum_{\eta, \delta=1}^n t \Psi_{i\beta \gamma}^\eta \tilde{Y}_{i\alpha \eta}^\delta e_i^\delta - \sum_{\delta, \eta=1}^n \tilde{Y}_{i\alpha \gamma}^\eta t \Psi_{i\beta \eta}^\delta e_i^\delta - \sum_{\delta=1}^n T_{0i}^\beta\left( t\Psi_{i\alpha \gamma}^\delta \right)e_i^\delta - \sum_{\eta, \delta=1}^n t \Psi_{i\alpha \gamma}^\eta \tilde{Y}_{i\beta \eta}^\delta e_i^\delta\\
&+ \sum_{\delta, \eta=1}^n \tilde{Y}_{i\beta \gamma}^\eta t \Psi_{i\alpha \eta}^\delta e_i^\delta - \sum_{\xi=1}^p \sum_{\delta=1}^n t \Psi_{i\xi \gamma}^\delta e_i^\delta
\end{align*}

Then we have
{\tiny{\begin{align} \label{dv19}
T_{0i}^\alpha \left( \tilde{Y}_{i\beta \gamma}^\delta + t\Psi_{i\beta \gamma}^\delta \right) + \sum_{\eta=1}^n \left(\tilde{Y}_{i\beta\gamma}^\eta +t \Psi_{i\beta \gamma}^\eta  \right)\left(\tilde{Y}_{i\alpha \eta}^\delta + t \Psi_{i\alpha\eta}^\delta\right) - T_{0i}^\beta \left( \tilde{Y}_{i\alpha \gamma}^\delta+ t\Psi_{i\alpha \gamma}^\delta \right)   -    \sum_{\eta=1}^n \left( \tilde{Y}_{i\alpha \gamma}^\eta + t \Psi_{i\alpha \gamma}^\eta \right)\left( \tilde{Y}_{i\beta \eta}^\delta +t \Psi_{i\beta \eta}^\delta\right) - \sum_{\xi=1}^p g_{0i\alpha\beta}^\xi \left( \tilde{Y}_{i\xi \gamma}^\delta  + t \Psi_{i\xi \gamma}^\delta \right)=0
\end{align}}}

Then $(\ref{dv17}),(\ref{dv18})$ and $(\ref{dv19})$ imply that $\left\{ \tilde{H}_{ij}^{\alpha\beta} + t L_{ij}^{\alpha \beta} \right\}, \left\{ \tilde{Y}_{i\alpha \gamma}^\beta + t \Psi_{i\alpha\gamma}^\beta \right\}$ defines a lifting of $\eta$ to $\tilde{A}$. This completes the proof of Proposition \ref{dv20}.

\end{proof}

\section{Simultaneous deformations of foliated vector bundles and foliated nonsingular  varieties}

In this section we generalize `foliated Atiyah extension' associated to a foliated invertible sheaf on a foliated nonsingular variety on $\left(X, T_{\mathcal{F}_0}\right)$ with $T_{\mathcal{F}_0}$ locally free to a foliated vector bundle. Then we will study simultaneous deformations of a foliated vector bundle $\left(G, \nabla_G\right)$ and a foliated nonsingular variety $\left(X, T_{\mathcal{F}_0}\right)$. We keep the notations in Remark \ref{v1}. 

We recall that we define the Atiyah extension $\mathcal{E}_G$ associated to the vector bundle $G$ on $X$ locally by
\begin{align*}
\mathcal{E}_G|_{U_i}:=\mathscr{H}om_{\mathcal{O}_X}\left( G, G \right) |_{U_i} \bigoplus  T_X |_{U_i}
\end{align*}
such that $\left(\phi_i, X_i \right)\in \mathscr{H}om_{\mathcal{O}_X}\left( G, G\right)|_{U_i}\bigoplus T_X|_{U_i}$ and $\left(\phi_j, X_j\right)\in \mathscr{H}om_{\mathcal{O}_X}\left( G, G  \right) |_{U_j}\bigoplus T_X |_{U_j}$ are identified on $U_i\cap U_j$ if and only if $X_i=X_j=X$ and 
\begin{align*}
\phi_i\left(e_i^\alpha\right)= \phi_j \left(e_i^\alpha \right) +\sum_{\beta=1}^p \left[X, G_{ij}^{\alpha\beta} \right] e_j^\beta\,\,\,\,\,\,\,\,\,\,\textnormal{for}\,\,\,\alpha=1,...,p
\end{align*}
Then we have the exact sequence
\begin{align*}
0\to \mathscr{H}om_{\mathcal{O}_X}\left( G, G \right)\to \mathcal{E}_G \to T_X \to 0
\end{align*}

We note that the Atiyah extension $\mathcal{E}_G$ controls simultaneous deformations of a pair of the nonsingular variety $X$ and the vector bundle $G$. We will construct a complex of sheaves which extends the Atiyah extension $\mathcal{E}_G$:
\begin{align*}
\mathcal{E}_G^\bullet : \mathcal{E}_G \xrightarrow{d_G^0} \frac{\mathcal{E}_G^1}{\mathcal{G}_G^1} \xrightarrow{d_G^1} \frac{\mathcal{E}_G^2}{\mathcal{G}_G^2} \xrightarrow{d_G^2} \frac{\mathcal{E}_G^3}{\mathcal{G}_G^3} \xrightarrow{d_G^3} \cdots
\end{align*}
such that we have the following exact sequence of complexes of sheaves:
\begin{center}
$\begin{CD}
@. \cdots @. \cdots @. \cdots \\
@. @A\nabla_{\mathscr{H}om}^3AA @Ad_G^3 AA @AD_3AA\\
0@>>> \mathscr{H}om_{\mathcal{O}_X}\left( \bigwedge^3 T_{\mathcal{F}_0}, \mathscr{H}om_{\mathcal{O}_X}\left(G, G \right)\right) @>>> \mathcal{E}_G^3/\mathcal{G}_G^3  @>>> \mathscr{H}om_{\mathcal{O}_X}\left( \bigwedge^3 T_{\mathcal{F}_0}, \frac{ T_X }{ T_{\mathcal{F}_0} } \right) @>>> 0  \\
@. @A \nabla_{\mathscr{H}om}^2AA @Ad_G^2AA @AD_2AA \\
0@>>> \mathscr{H}om_{\mathcal{O}_X}\left(\bigwedge^2 T_{\mathcal{F}_0}, \mathscr{H}om_{\mathcal{O}_X}\left( G, G \right)  \right) @>>> \mathcal{E}_G^2 /\mathcal{G}_G^2 @>>> \mathscr{H}om_{\mathcal{O}_X}\left( \bigwedge^2 T_{\mathcal{F}_0}, \frac{ T_X}{T_{\mathcal{F}_0} }\right) @>>> 0\\
@. @A \nabla_{\mathscr{H}om}^1 AA @Ad_G^1AA @AD_1AA \\
0@>>> \mathscr{H}om_{\mathcal{O}_X}\left(T_{\mathcal{F}_0}, \mathscr{H}om_{\mathcal{O}_X}\left(G, G \right) \right) @>>> \mathcal{E}_G^1 /\mathcal{G}_G^1 @>>>  \mathscr{H}om_{\mathcal{O}_X}\left(  T_{\mathcal{F}_0}, \frac{ T_X }{ T_{\mathcal{F}_0} } \right) @>>> 0 \\
@. @A\nabla_{\mathscr{H}om}^0AA @Ad_G^0 AA @AD_0 AA \\
0 @>>> \mathscr{H}om_{\mathcal{O}_X}\left(G, G \right) @>>>  \mathcal{E}_G @>>>  T_X @>>> 0
\end{CD}$
\end{center}
We will denote the $i$-th cohomology group of $\mathcal{E}_G^\bullet : \mathcal{E}_G\to \mathcal{E}_G^1/\mathcal{G}_G^1 \to \mathcal{E}_G^2/\mathcal{G}_G^2 \to \mathcal{E}_G^3 / \mathcal{G}_G^3\to \cdots$ by $\mathbb{H}^i(X, \mathcal{E}_G^\bullet)$. We will show that $\mathcal{E}_G^\bullet$ controls simultaneous deformations of a pair of a foliated nonsingular variety $\left( X, T_{\mathcal{F}_0}\right)$ with $T_{\mathcal{F}_0}$ locally free and a foliated vector bundle $\left( G, \nabla_G \right)$ on $\left( X , T_{\mathcal{F}_0} \right)$.

Now we define the complex of sheaves $\mathcal{E}_G^\bullet$ which extends $\mathcal{E}_G$. For $r\geq 1$, we define the sheaf $\mathcal{E}_G^r$ locally on $U_i$ by
\begin{align*}
\mathcal{E}_G^r|_{U_i}:= \mathscr{H}om_{\mathcal{O}_X}\left( \bigwedge^r T_{\mathcal{F}_0}, \mathscr{H}om_{\mathcal{O}_X}\left( G, G \right) \right) |_{U_i} \bigoplus \mathscr{H}om_{\mathcal{O}_X}\left( \bigwedge^r T_{\mathcal{F}_0}, T_X \right)|_{U_i}
\end{align*}
such that $\left(\varphi_i, \psi_i\right)\in \mathscr{H}om_{\mathcal{O}_X}\left(\bigwedge^r T_{\mathcal{F}_0}, \mathscr{H}om_{\mathcal{O}_X}\left(G, G\right)   \right)|_{U_i}\bigoplus \mathscr{H}om_{\mathcal{O}_X}\left(\bigwedge^r T_{\mathcal{F}_0}, T_X\right)|_{U_i}$ is identified with $\left(\varphi_j, \psi_j\right)\in \mathscr{H}om_{\mathcal{O}_X}\left( \bigwedge^r T_{\mathcal{F}_0}, \mathscr{H}om_{\mathcal{O}_X}\left(G,G\right) \right)|_{U_j} \bigoplus \mathscr{H}om_{\mathcal{O}_X}\left( \bigwedge^r T_{\mathcal{F}_0}, T_X \right)|_{U_j}$ on $U_{ij}$ if and only if $\psi_i=\psi_j=\psi$ and
\begin{align*}
\varphi_i\left(W\right)\left(e_i^\alpha\right)= \varphi_j\left(W\right)\left(e_i^\alpha\right) -\sum_{\beta=1}^p \left[ \psi(W), G_{ij}^{\alpha\beta}\right] e_j^\beta,\,\,\,\,\,\,\,\,\,\,\,\textnormal{for}\,\,\,W\in \bigwedge^r T_{\mathcal{F}_0}
\end{align*}
Then it is well-defined. In fact, if $\left(\varphi_i, \psi\right)=\left(\varphi_j,\psi\right)$ on $U_{ij}$ and $\left(\varphi_j, \psi \right)= \left(\varphi_k, \psi \right)$ on $U_{jk}$, then for $W\in \bigwedge^r T_{\mathcal{F}_0}$
\begin{align*}
\varphi_i\left(W\right)\left(e_i^\alpha\right)&=\varphi_j\left(W\right)\left(e_i^\alpha\right)- \sum_{\beta=1}^p \left[\Psi\left(W\right), G_{ij}^{\alpha\beta}\right]e_j^\beta\\
\varphi_j\left(W\right)\left(e_j^\beta\right) &= \varphi_k\left(W\right)\left(e_j^\beta\right) -\sum_{\gamma=1}^p \left[ \Psi(W),   G_{jk}^\gamma \right] e_k^\gamma
\end{align*}
Then we have
\begin{align*}
\varphi_i\left(W\right)\left(e_i^\alpha\right)&=\sum_{\beta=1}^n G_{ij}^{\alpha\beta} \varphi_j(W)\left(e_j^\beta\right) - \sum_{\beta=1}^n \left[\Psi(W), G_{ij}^{\alpha\beta} \right] e_j^\beta\\
                                       &=\sum_{\beta=1}^n G_{ij}^{\alpha\beta}\varphi_k(W)\left( e_j^\beta\right) -\sum_{\beta,\gamma=1}^pG_{ij}^{\alpha\beta} \left[ \Psi(W), G_{jk}^{\beta \gamma } \right]e_k^\gamma - \sum_{\beta=1}^n \left[\Psi(W), G_{ij}^{\alpha\beta} \right] e_j^\beta \\
                                       &=\varphi_k(W)(e_i^\alpha) -\sum_{\gamma=1}^p \left[\Psi(W), G_{ik}^{\beta\gamma} \right] e_k^\gamma
\end{align*}

We define $\mathcal{G}_G^r$ locally on $U_i$ as a subsheaf of $\mathcal{E}_G^r:= \mathscr{H}om_{\mathcal{O}_X}\left( \bigwedge^r T_{\mathcal{F}_0}, \mathscr{H}om_{\mathcal{O}_X}\left( G, G \right) \right) |_{U_i} \bigoplus \mathscr{H}om_{\mathcal{O}_X}\left( \bigwedge^r T_{\mathcal{F}_0}, T_{\mathcal{F}_0} \right)|_{U_i}:$
\begin{align*}
\mathcal{G}_G^r|_{U_i}\cong &\left\{ (\varphi_i,\psi_i)| \varphi_i(W)(e_i^\alpha) =  - \{\psi_i(W), e_i^\alpha\}_G  \,\,\, \text{for}\,\,\,W\in \bigwedge^r T_{\mathcal{F}_0}   \right\} \\
        & \subset \mathscr{H}om_{\mathcal{O}_X}\left( \bigwedge^r T_{\mathcal{F}_0}, \mathscr{H}om_{\mathcal{O}_X}(G, G) \right)|_{U_i} \bigoplus \mathscr{H}om_{\mathcal{O}_X}\left(\bigwedge^r T_{\mathcal{F}_0},  T_{\mathcal{F}_0} \right) |_{U_i}
\end{align*}
Here $\varphi_i(W)$ linearly extends on $G|_{U_i}\cong \bigoplus^q \mathcal{O}_X|_{U_i}$. We note that $\varphi_i$ is completely determined by $\psi_i$. This implies that
\begin{align*}
\mathcal{G}_G^r|_{U_i}\cong \mathscr{H}om_{\mathcal{O}_X}\left( \bigwedge^r T_{\mathcal{F}_0}, T_{\mathcal{F}_0} \right) |_{U_i}
\end{align*}
We note that $\left(\varphi_i,\psi\right)\in \mathcal{G}_G^r|_{U_i}$ and $\left(\varphi_j, \psi\right)\in \mathcal{G}_G^r|_{U_j}$ satisfies the following equality on $U_{ij}$:
\begin{align*}
\varphi_i(W)\left(e_i^\alpha\right)&=- \left\{\psi\left(W\right), e_i^\alpha \right\}_G =-\left\{\psi \left(W\right),  \sum_{\beta=1}^p G_{ij}^{\alpha\beta} e_j^\beta \right\}_G = - \sum_{\beta=1}^p \left[\psi(W), G_{ij}^{\alpha\beta} \right] e_j^\beta - \sum_{\beta=1}^p G_{ij}^{\alpha\beta} \left\{ \psi\left(W\right), e_j^\beta\right\}_G\\
                                     &=\sum_{\beta=1}^p G_{ij}^{\alpha\beta} \varphi_j(W)\left(e_j^\beta \right)  - \sum_{\beta=1}^p\left[\psi \left(W\right), G_{ij}^{\alpha\beta} \right] e_j^\beta =\varphi_j \left(W\right)\left(e_i^\alpha\right)-\sum_{\beta=1}^p \left[ \psi \left(W\right), G_{ij}^{\alpha\beta} \right] e_j^\beta \,\,\,\,\,\,\,\textnormal{for}\,\,\,W\in \bigwedge^r T_{\mathcal{F}_0}
\end{align*}
This implies that $\mathcal{G}_G^r$ is a subsheaf of $\mathcal{E}_G^r$ and moreover $\mathcal{G}_G^r\cong \mathscr{H}om_{\mathcal{O}_X}\left( \bigwedge^r T_{\mathcal{F}_0}, T_{\mathcal{F}_0} \right)$. The exactness 
\begin{align*}
0 \to \mathscr{H}om_{\mathcal{O}_X}\left( \bigwedge^r  T_{\mathcal{F}_0}, \mathscr{H}om_{\mathcal{O}_X}\left( G, G \right)   \right) \to \mathcal{E}_G^r/\mathcal{G}_G^r \to \mathscr{H}om_{\mathcal{O}_X}\left( \bigwedge^r T_{\mathcal{F}_0}, \frac{T_X}{T_{\mathcal{F}_0}} \right) \to 0
\end{align*}
follows from the exactness locally on $U_i$.

Next  we define the differential $d_G^0:\mathcal{E}_{G} \to \frac{\mathcal{E}_G^1}{\mathcal{G}_G^1}$ locally on $U_i$ in the following way:
\begin{align*}
d_G^0: \mathscr{H}om_{\mathcal{O}_X}\left( G, G \right)|_{U_i} \bigoplus T_X|_{U_i} \to &\frac{\mathscr{H}om_{\mathcal{O}_X}\left( T_{\mathcal{F}_0}, \mathscr{H}om_{\mathcal{O}_X}(G, G)\right)|_{U_i} \bigoplus \mathscr{H}om_{\mathcal{O}_X}\left( T_{\mathcal{F}_0}, T_X \right) |_{U_i} }{ \{(\varphi_i,\psi_i) |\varphi_i=- \nabla_G(-)\circ \psi_i,\psi_i\in \mathscr{H}om_{\mathcal{O}_X}\left( T_{\mathcal{F}_0}, T_{\mathcal{F}_0} \right)   \} } \\
 ( \phi_i, P_i) \mapsto  &\overline{\left( \nabla_{\mathscr{H}om}^0(\phi_i) - Q_{i}^0\left(P_i\right) , \tilde{\mathcal{L}}_{P_i}\right) }\\
                                    & T_{0i}^\alpha\mapsto \left( e_i^\delta \mapsto \{T_{0i}^\alpha, \phi_i\}_{\mathscr{H}om} \left(e_i^\delta\right) -  \sum_{\beta=1}^n \left[ P_i, a_{i\alpha}^{\delta\beta}\right] e_i^\beta , \left[P_i,T \right]   \right)
\end{align*}
where $Q_i^0\left( P_i \right)\in \Gamma\left( U_i , \mathscr{H}om_{\mathcal{O}_X}\left( T_{\mathcal{F}_0}, \mathscr{H}om_{\mathcal{O}_X}\left( G, G\right) \right) \right)$ is defined by $Q_i^0\left(P\right)\left(T_{0i}^\alpha \right)\left(e_i^\delta \right)=  \left[ P_i, a_{i\alpha\delta}^{\delta \beta}\right] e_i^\beta$ (here $\left\{T_{0i}^\alpha, e_i^\delta \right\}_G:=\sum_{\beta=1}^n a_{i\alpha}^{\delta \beta} e_i^\beta$ for $a_{i\alpha}^{\delta \beta}\in \Gamma\left(  U_i, \mathcal{O}_X \right)$) and linearly extends to $\Gamma\left(U_i, T_{\mathcal{F}_0}\otimes G^* \right)$, and $\tilde{\mathcal{L}}_{P_i}\in \Gamma\left(U_i, \mathscr{H}om_{\mathcal{O}_X}\left( T_{\mathcal{F}_0}, T_X \right) \right)$ is defined by $\tilde{\mathcal{L}}_{P_i}\left( T_{0i}^\alpha \right)= \left[ P_i, T_{0i}^\alpha \right]$ and linearly extends to $\Gamma\left( U_i, T_{\mathcal{F}_0} \right)$. We show that $d_G^0$ is well-defined: in other words, if $\left(\phi_i, P \right)$ on $U_i$ and $\left( \phi_j, P \right)$ on $U_j$ equal on $U_{ij}$, then $d_G^0\left(\phi_i, P \right)= d_G^0\left( \phi_j, P \right)$. In fact, we note that $\phi_i\left(e_i^\alpha \right)= \phi_j\left( e_i^\alpha \right)+\sum_{\beta=1}^p \left[ P, G_{0ij}^{\alpha\beta} \right] e_{0j}^\beta$ and we note that
{\small{\begin{align}
&\left\{ T_{0i}^\alpha, e_{0i}^\delta \right\}_G = \sum_{\beta=1}^n a_{i\alpha}^{\delta \beta} e_{0i}^\beta = \sum_{\beta, \gamma=1}^n a_{i\alpha}^{\delta \beta} G_{0ij}^{\beta \gamma} e_j^\gamma \notag \\
&\left\{ T_{0i}^\alpha, e_{0i}^\delta \right\}_G =\sum_{\eta=1}^p \sum_{\sigma=1}^n r_{0ij}^{\alpha\eta}\left\{ T_{0j}^\eta, G_{0ij}^{\delta \sigma}e_{0j}^\sigma\right\}_G =\sum_{\sigma=1}^n \left[ T_{0i}^\alpha, G_{0ij}^{\delta \sigma} \right] e_{0j}^\sigma + \sum_{\eta=1}^p \sum_{\sigma=,\gamma=1}^n r_{0ij}^{\alpha \eta} G_{0ij}^{\delta \sigma} a_{j\eta}^{\sigma \gamma} e_j^\gamma \notag \\
& \Longrightarrow \sum_{\beta=1}^n a_{i\alpha}^{\delta \beta} G_{0ij}^{\beta \gamma} =\left[ T_{0i}^\alpha, G_{0ij}^{\delta \gamma}\right] +\sum_{\eta=1}^p \sum_{\sigma=1}^n r_{0ij}^{\alpha \eta} G_{0ij}^{\delta \sigma} a_{j\eta}^{\sigma \gamma} \label{iv16} \\
&\Longrightarrow \sum_{\beta=1}^n\left[ P, a_{i\alpha}^{\delta \beta}\right] G_{0ij}^{\beta \gamma} +\sum_{\beta=1}^n a_{i\alpha}^{\delta \beta}\left[ P, G_{0ij}^{\beta \gamma}\right] \label{iv11}\\
& \,\,\,\,\,\,\,\,\,\,\,= \left[ P, \left[ T_{0i}^\alpha, G_{ij}^{\delta \gamma}\right] \right] + \sum_{\eta=1}^p \sum_{\sigma=1}^n \left[ P ,r_{0ij}^{\alpha \eta}\right] G_{0ij}^{\delta \sigma} a_{j\eta}^{\sigma \gamma}+ \sum_{\eta=1}^p \sum_{\sigma=1}^n r_{0ij}^{\alpha \eta}\left[P,  G_{0ij}^{\delta \sigma} \right]a_{j\eta}^{\sigma \gamma} + \sum_{\eta=1}^p \sum_{\sigma=1}^n r_{0ij}^{\alpha \eta} G_{0ij}^{\delta \sigma} \left[ P, a_{j\eta}^{\sigma \gamma}\right] \notag
\end{align}}}
Then from $(\ref{iv11})$ we have

{\small{\begin{align*}
&\nabla_{\mathscr{H}om}^0\left(\phi_i \right)\left(T_{0i}^\alpha \right)\left(e_{0i}^\delta \right) - \sum_{\beta=1}^n \left[ P, a_{i\alpha}^{\delta \beta}\right] e_{0i}^\beta + \sum_{\beta=1}^n \left[ \left[P, T_{0i}^\alpha \right] , G_{0ij}^{\alpha\beta}\right] e_{0j}^\beta -\left( \nabla_{\mathscr{H}om}^0\left(\phi_j \right)\left(T_{0i}^\alpha \right)\left( e_{0i}^\delta\right) - \sum_{\eta=1}^p\sum_{\gamma, \sigma=1}^n r_{0ij}^{\alpha\eta}G_{0ij}^{\delta\sigma}\left[ P, a_{j\eta}^{\sigma \gamma}\right] e_{0j}^{\gamma} \right)\\
&= \left\{ T_{0i}^\alpha, \phi_i\left( e_{0i}^\delta \right)\right\}_G -\phi_i\left(\sum_{\eta=1}^n a_{i\alpha}^{\delta \eta} e_i^\eta \right) - \sum_{\beta=1}^n \left[ P, a_{i\alpha}^{\delta \beta} \right] e_i^\beta + \sum_{\beta=1}^n \left[ P,\left[ T_{0i}^\alpha, G_{0ij}^{\alpha\beta}\right] \right] e_j^\beta - \sum_{\beta=1}^n \left[ T_{0i}^\alpha, \left[ P, G_{0ij}^{\alpha\beta} \right]\right] e_j^\beta\\
&- \left\{ T_{0i}^\alpha, \phi_j\left( e_i^\delta \right)\right\}_G + \phi_j\left( \sum_{\eta=1}^n a_{i\alpha}^{\delta \eta} e_i^\eta\right) + \sum_{\eta=1}^p\sum_{\gamma, \sigma=1}^n r_{0ij}^{\alpha\eta}G_{0ij}^{\delta\sigma}\left[ P, a_{j\eta}^{\sigma \gamma}\right] e_{0j}^{\gamma}\\
&=\sum_{\beta=1}^n\left\{ T_{0i}^\alpha, \left[ P, G_{0ij}^{\delta \beta} \right] e_j^\beta \right\}_G - \sum_{\eta,\gamma=1}^n a_{i\alpha}^{\delta \eta} \left[ P, G_{0ij}^{\eta\gamma}\right] e_j^\gamma - \sum_{\beta=1}^n \left[ P, a_{i\alpha}^{\delta \beta} \right] e_i^\beta + \sum_{\beta=1}^n \left[ P,\left[ T_{0i}^\alpha, G_{0ij}^{\alpha\beta}\right] \right] e_j^\beta - \sum_{\beta=1}^n \left[ T_{0i}^\alpha, \left[ P, G_{0ij}^{\alpha\beta} \right]\right] e_j^\beta \\
&+ \sum_{\eta=1}^p\sum_{\gamma, \sigma=1}^n r_{0ij}^{\alpha\eta}G_{0ij}^{\delta\sigma}\left[ P, a_{j\eta}^{\sigma \gamma}\right] e_{0j}^{\gamma}\\
&= \sum_{\beta=1}^n \left[ P, G_{0ij}^{ \delta \beta}\right] r_{0ij}^{\alpha \eta} a_{j\eta}^{\beta \gamma} e_j^\gamma   - \sum_{\eta,\gamma=1}^n a_{i\alpha}^{\delta \eta} \left[ P, G_{0ij}^{\eta\gamma}\right] e_j^\gamma - \sum_{\beta=1}^n \left[ P, a_{i\alpha}^{\delta \beta} \right] e_i^\beta + \sum_{\beta=1}^n \left[ P,\left[ T_{0i}^\alpha, G_{0ij}^{\alpha\beta}\right] \right] e_j^\beta + \sum_{\eta=1}^p\sum_{\gamma, \sigma=1}^n r_{0ij}^{\alpha\eta}G_{0ij}^{\delta\sigma}\left[ P, a_{j\eta}^{\sigma \gamma}\right] e_{0j}^{\gamma} \\
& =  - \sum_{\eta=1}^p\sum_{\sigma=1}^n G_{0ij}^{\delta \sigma}\left[ P, r_{0ij}^{\alpha \eta}\right]\left\{ T_{0j}^\eta,  e_j^\sigma \right\}_G = - \sum_{\sigma=1}^n G_{0ij}^{\delta \sigma} \left\{ \left[ P, T_{0i}^\alpha \right]- \sum_{\eta=1}^p r_{0ij}^{\alpha \eta}\left[ P, T_{0j}^\beta \right] , e_j^\sigma\right \}_G 
\end{align*} }}
Here we note that we are working on $U_{ij}\subset U_j$. Hence $d_G^0$ is well-defined. For $r>0$, we define the differential $d_G^r:\mathcal{E}_G^r/\mathcal{G}_G^r \to \mathcal{E}_G^{r+1}/\mathcal{G}_G^{r+1}$ locally on $U_i$ in the following way:
{\Small{\begin{align*}
d_G^r:\frac{\mathscr{H}om_{\mathcal{O}_X}\left( \bigwedge^r T_{\mathcal{F}_0}, \mathscr{H}om_{\mathcal{O}_X}\left( G, G \right) \right) \bigoplus \mathscr{H}om_{\mathcal{O}_X}\left( \bigwedge^r T_{\mathcal{F}_0}, T_X \right) }{\left\{\left(\varphi_i, \psi_i\right)|\varphi_i=  - \nabla_G\left(-\right)\circ \psi_i ,\psi_i \in \mathscr{H}om_{\mathcal{O}_X}\left( \bigwedge^r T_{\mathcal{F}_0}, T_{\mathcal{F}_0} \right)  \right\}  } \to \frac{\mathscr{H}om_{\mathcal{O}_X}\left( \bigwedge^{r+1} T_{\mathcal{F}_0} , \mathscr{H}om_{\mathcal{O}_X}\left( G, G \right) \right) \bigoplus \mathscr{H}om_{\mathcal{O}_X}\left( \bigwedge^{r+1} T_{\mathcal{F}_0}, T_X \right)}{\left\{\left(\varphi_i, \psi_i\right)|\varphi_i= -\nabla_G \left(-\right)\circ \psi_i ,\psi_i\in \mathscr{H}om_{\mathcal{O}_X}\left( \bigwedge^{r+1} T_{\mathcal{F}_0}, T_{\mathcal{F}_0} \right) \right\} }
\end{align*}}}
defined by $\overline{\left(\varphi_i,  \psi_i \right)}\mapsto \overline{\left(\nabla_{\mathscr{H}om}^r\left(\varphi_i \right)+ Q_r^i\left(\psi_i\right), \tilde{D}_{r}^i\left(\psi_i\right)      \right)}$, where $\tilde{D}_r^i\left( \psi \right)$ from $(\ref{iv12})$ and $Q_r^i\left(\psi_i\right)$ is defined by
\begin{align*}
Q_r(\psi_i):\Gamma\left( U_i \bigwedge^{r+1} T_{\mathcal{F}_0} \right) \to & \Gamma\left(U_i, \mathscr{H}om_{\mathcal{O}_X}\left( G, G\right) \right)\\
                    T_{0i}^{\beta_1}\wedge \cdots \wedge T_{0i}^{\beta_{r+1}} \mapsto &Q_r^i\left(\psi_i\right)\left(T_{0i}^{\beta_1}\wedge \cdots \wedge T_{0i}^{\beta_{r+1}} \right)\left(e_i^\delta \right)
                                                                                        =\sum_{\alpha=1}^{r+1} \sum_{\eta=1}^n  (-1)^{\alpha+1} \left[  \psi_i\left(T_{0i}^{\beta_1},..., \hat{T}_{0i}^{\beta_\alpha}, ..., T_{0i}^{\beta_{r+1} }\right), a_{i\beta_\alpha}^{\delta\eta}\right] e_i^\eta
\end{align*}
and then linearly extends to $\Gamma\left( U_i, \bigwedge^{r+1} T_{\mathcal{F}_0} \right)$. Here $\left\{T_{0i}^\gamma, e_i^\delta \right\}_G= \sum_{\eta=1}^n a_{i\gamma}^{\delta\eta} e_i^\eta $ for $a_{i\gamma}^{\alpha\eta}\in \Gamma\left( U_i, \mathcal{O}_X\right)$. We show that $d_G^r\left(\overline{\left(\varphi_i, \psi_i \right)} \right)$ on $U_i$ is independent of a choice of $\left(\varphi_i, \psi_i \right)$. Assume that $\left(\varphi_i, \psi_i \right)\equiv \left(\varphi_i', \psi_i' \right)$, this implies that $\psi_i-\psi_i'\in \mathscr{H}om_{\mathcal{O}_X}\left( \bigwedge^r T_{\mathcal{F}_0}, T_{\mathcal{F}_0} \right)|_{U_i}$ and $\left(\varphi_i-\varphi_i'\right)(W)\left( e_i^\delta\right)= -\left\{ \left( \psi_i -\psi_i' \right)(W), e_i^\delta \right\}_G$ for $W\in \bigwedge^{r} T_{\mathcal{F}_0}$. We claim that $\nabla_{\mathscr{H}om}^r\left(\varphi_i-\varphi_i' \right)(W)(e_i^\alpha) + Q_r^i\left( \psi_i-\psi_i'\right)\left(W\right)\left(e_i^\delta\right)= - \left\{\tilde{D}_r^i \left(\psi-\psi_i'\right)\left(W\right), e_i^\delta \right\}_G $ for $W \in \bigwedge^{r+1} T_{\mathcal{F}_0}$. It is sufficient to show that $\nabla_{\mathscr{H}om}^r\left(\varphi_i \right)(W)(e_i^\delta) + Q_r^i\left(\psi_i \right)(W)(e_i^\delta)=-\left\{\tilde{D}_r^i\left(\psi\right)(W), e_i^\delta \right\}_G$ where $W=T_{0i}^{\beta_1}\wedge \cdots \wedge T_{0i}^{\beta_{r+1}}\in \bigwedge^{r+1} T_{\mathcal{F}_0}$ and $\psi\in \Gamma\left( U_i, \mathscr{H}om_{\mathcal{O}_X}\left( \bigwedge^r T_{\mathcal{F}_0}, T_{\mathcal{F}_0} \right) \right)|_{U_i}$ and $\varphi_i\left(V \right)\left(e_i^\delta \right)=-\left\{ \psi(V), e_i^\delta \right\}_G$ for $V= T_{0i}^{\beta_1}\wedge \cdots \wedge T_{0i}^{\beta_r}\in \bigwedge^r T_{\mathcal{F}_0}$. In fact, we note that
{\small{\begin{align*}
&\nabla_{\mathscr{H}om}^r\left( \varphi_i\right)\left( T_{0i}^{\beta_1},..., T_{0i}^{\beta_{r+1}} \right)\left(e_i^\delta\right)\\
&=\sum_{\alpha=1}^{r+1} (-1)^{\alpha+1} \left\{ T_{0i}^{\beta_\alpha}, \varphi_i\left(T_{0i}^{\beta_1},..., \hat{T}_{0i}^{\beta_\alpha},..., T_{0i}^{\beta_{r+1}} \right)     \right\}_{\mathscr{H}om}\left(e_i^\delta\right) + \sum_{\alpha <\gamma}(-1)^{\alpha+\gamma}\varphi_i\left(\left[ T_{0i}^{\beta_\alpha}, T_{0i}^{\beta_\gamma} \right] , T_{0i}^{\beta_1},..., \hat{T}_{0i}^{\beta_\alpha},..., \hat{T}_{0i}^{\beta_\gamma},..., T_{0i}^{\beta_{r+1}}\right)\left(e_i^\delta\right)\\
&=\sum_{\alpha=1}^{r+1} (-1)^{\alpha+1}\left\{ T_{0i}^{\beta_\alpha}, \varphi_i\left( T_{0i}^{\beta_1},..., \hat{T}_{0i}^{\beta_\alpha},..., T_{0i}^{\beta_{r+1}} \right)\left( e_i^\delta \right) \right\}_G - \sum_{\alpha=1}^{r+1} (-1)^{\alpha+1} \varphi_i\left( T_{0i}^{\beta_1},..., \hat{T}_{0i}^{\beta_\alpha},..., T_{0i}^{\beta_{r+1}} \right)\left(\left\{ T_{0i}^{\beta_\alpha}, e_i^\delta \right\}_G \right) \\
&+ \sum_{\alpha <\gamma}(-1)^{\alpha+\gamma}\varphi_i\left(\left[ T_{0i}^{\beta_\alpha}, T_{0i}^{\beta_\gamma} \right] , T_{0i}^{\beta_1},..., \hat{T}_{0i}^{\beta_\alpha},..., \hat{T}_{0i}^{\beta_\gamma},..., T_{0i}^{\beta_{r+1}}\right)\left(e_i^\delta\right)\\
&=\sum_{\alpha=1}^{r+1} (-1)^{\alpha+1}\left\{ T_{0i}^{\beta_\alpha}, \varphi_i\left( T_{0i}^{\beta_1},..., \hat{T}_{0i}^{\beta_\alpha},..., T_{0i}^{\beta_{r+1}} \right)\left( e_i^\delta \right) \right\}_G - \sum_{\alpha=1}^{r+1} \sum_{\eta=1}^n (-1)^{\alpha+1} a_{i\beta_\alpha}^{\delta \eta} \varphi_i\left( T_{0i}^{\beta_1},..., \hat{T}_{0i}^{\beta_\alpha},..., T_{0i}^{\beta_{r+1}} \right)\left( e_i^\eta \right) \\
&+ \sum_{\alpha <\gamma}(-1)^{\alpha+\gamma}\varphi_i\left(\left[ T_{0i}^{\beta_\alpha}, T_{0i}^{\beta_\gamma} \right] , T_{0i}^{\beta_1},..., \hat{T}_{0i}^{\beta_\alpha},..., \hat{T}_{0i}^{\beta_\gamma},..., T_{0i}^{\beta_{r+1}}\right)\left(e_i^\delta\right) 
\end{align*}}}
On the other hand, we have
{\small{\begin{align*}
&-\left\{\tilde{D}_r^i\left(\psi\right)\left( T_{0i}^{\beta_1},..., T_{0i}^{\beta_{r+1}} \right), e_i^\delta \right\}_G\\
&=-\left\{\sum_{\alpha=1}^{r+1}(-1)^{\alpha+1}\left[ T_{0i}^{\beta_\alpha}, \psi_i\left( T_{0i}^{\beta_1},..., \hat{T}_{0i}^{\beta_\alpha},..., T_{0i}^{\beta_{r+1}}\right)\right] +\sum_{\alpha< \gamma}(-1)^{\alpha+\gamma} \psi_i\left(\left[ T_{0i}^{\beta_\alpha}, T_{0i}^{\beta_\gamma}\right], T_{0i}^{\beta_1},..., \hat{T}_{0i}^{\beta_\alpha}, ..., \hat{T}_{0i}^{\beta_\gamma},..., T_{0i}^{\beta_{r+1}} \right) , e_i^\delta \right\}_G \\
&=- \sum_{\alpha=1}^{r+1}(-1)^{\alpha+1} \left\{ T_{0i}^{\beta_\alpha}, \left\{ \psi_i\left(T_{0i}^{\beta_1},..., \hat{T}_{0i}^{\beta_\alpha},..., T_{0i}^{\beta_{r+1}} \right), e_i^\delta \right\}_G \right\}_G + \sum_{\alpha=1}^{r+1}(-1)^{\alpha+1}\left\{ \psi_i\left( T_{0i}^{\beta_1},..., \hat{T}_{0i}^{\beta_\alpha},..., T_{0i}^{\beta_{r+1}} \right) ,\left\{ T_{0i}^{\beta_\alpha}, e_{0i}^\delta \right\}_G \right\}_G\\
&+\sum_{\alpha < \gamma}(-1)^{\alpha + \gamma} \varphi_i\left( \left[ T_{0i}^{\beta_\alpha}, T_{0i}^{\beta_\gamma} \right], T_{0i}^{\beta_1},..., \hat{T}_{0i}^{\beta_\alpha},..., \hat{T}_{0i}^{\beta_\gamma},..., T_{0i}^{\beta_{r+1}} \right)\left(e_i^\delta \right) \\
&= \sum_{\alpha=1}^{r+1} (-1)^{\alpha+1} \left\{ T_{0i}^{\beta_\alpha}, \varphi_i\left( T_{0i}^{\beta_1},..., \hat{T}_{0i}^{\beta_\alpha}, ..., T_{0i}^{\beta_{r+1}} \right)\left( e_i^\delta \right) \right\}_G + \sum_{\alpha=1}^{r+1}\sum_{\eta=1}^n (-1)^{\alpha+1}\left\{ \psi_i\left( T_{0i}^{\beta_1},..., \hat{T}_{0i}^{\beta_\alpha} , ..., T_{0i}^{\beta_{r+1}}\right), a_{i\beta_\alpha}^{\delta \eta} e_i^\eta \right\}_G \\
&+\sum_{\alpha < \gamma}(-1)^{\alpha + \gamma} \varphi_i\left( \left[ T_{0i}^{\beta_\alpha}, T_{0i}^{\beta_\gamma} \right], T_{0i}^{\beta_1},..., \hat{T}_{0i}^{\beta_\alpha},..., \hat{T}_{0i}^{\beta_\gamma},..., T_{0i}^{\beta_{r+1}} \right)\left(e_i^\delta \right) \\
&= \sum_{\alpha=1}^{r+1} (-1)^{\alpha+1} \left\{ T_{0i}^{\beta_\alpha}, \varphi_i\left( T_{0i}^{\beta_1},..., \hat{T}_{0i}^{\beta_\alpha}, ..., T_{0i}^{\beta_{r+1}} \right)\left( e_i^\delta \right) \right\}_G + \sum_{\alpha=1}^{r+1}\sum_{\eta=1}^n (-1)^{\alpha+1} \left[ \psi_i\left( T_{0i}^{\beta_1},..., \hat{T}_{0i}^{\beta_\alpha} , ..., T_{0i}^{\beta_{r+1}}\right), a_{i\beta_\alpha}^{\delta \eta} \right] e_i^\eta  \\
& - \sum_{\alpha=1}^{r+1} \sum_{\eta=1}^n (-1)^{\alpha+1} a_{i\beta_\alpha}^{\delta \eta} \varphi_i\left( T_{0i}^{\beta_1},..., \hat{T}_{0i}^{\beta_\alpha},..., T_{0i}^{\beta_{r+1}} \right)\left( e_i^\eta \right)+\sum_{\alpha < \gamma}(-1)^{\alpha + \gamma} \varphi_i\left( \left[ T_{0i}^{\beta_\alpha}, T_{0i}^{\beta_\gamma} \right], T_{0i}^{\beta_1},..., \hat{T}_{0i}^{\beta_\alpha},..., \hat{T}_{0i}^{\beta_\gamma},..., T_{0i}^{\beta_{r+1}} \right)\left(e_i^\delta \right) \\
\end{align*}}}
This proves the claim. We show that $d_G^r (r>0)$ is well-defined: in other words, if $\overline{\left(\varphi_i, \psi_i \right)}$ on $U_i$ and $\overline{\left( \varphi_j, \psi_j \right)}$ are equal on $U_{ij}$, then $d_G^r\left( \overline{\left( \varphi_i, \psi_i \right)} \right)=d_G^r\left(\overline{\left( \varphi_j, \psi_j\right)} \right)$. In fact, we note that $\left(\varphi_i, \psi_i \right)$ on $U_i$ is transformed into $\left(\varphi_i^j, \psi_i \right)$ on $U_j$ where
\begin{align}\label{nb8}
\varphi_i^j\left( T_{0i}^{\beta_1},..., T_{0i}^{\beta_r}\right)\left(  e_i^\delta \right) = \varphi_i\left(T_{0i}^{\beta_1},..., T_{0i}^{\beta_r} \right)\left(e_i^\delta \right) + \sum_{\beta=1}^p \left[ \psi_i\left(T_{0i}^{\beta_1} , ..., T_{0i}^{\beta_r} \right), G_{0ij}^{\alpha\beta} \right] e_j^\beta
\end{align}
Since $\overline{\left(\varphi_i , \psi_i \right)}=\overline{\left(\varphi_j, \psi_j \right)}$, we have
\begin{align} \label{iv18}
\left( \psi_i- \psi_j \right)\left( T_{0i}^{\beta_1},..., T_{0i}^{\beta_r} \right)  = \psi_i\left( T_{0i}^{\beta_1} ,..., T_{0i}^{\beta_r} \right)- \sum_{\gamma_1,..., \gamma_r=1}^p r_{0ij}^{\beta_1 \gamma_1}\cdots r_{0ij}^{\beta_r \gamma_r} \psi_j\left( T_{0j}^{\gamma_1} , ..., T_{0j}^{\gamma_r}\right) \in T_{\mathcal{F}_0}
\end{align}
and we have from $(\ref{nb8})$ (here we note that we are working on $U_{ij}\subset U_j$)
{\Small{\begin{align}
&\varphi_i\left(T_{0i}^{\beta_1},..., T_{0i}^{\beta_r} \right)\left(e_i^\delta \right) + \sum_{\beta=1}^p \left[ \psi_i\left(T_{0i}^{\beta_1} , ..., T_{0i}^{\beta_r} \right), G_{0ij}^{\alpha\beta} \right] e_j^\beta - \varphi_j\left( T_{0i}^{\beta_1},..., T_{0i}^{\beta_r} \right)\left( e_i^\delta \right) = -\sum_{\eta=1}^n G_{0ij}^{\delta \eta} \left\{ \left( \psi_i- \psi_j \right)\left( T_{0i}^{\beta_1},..., T_{0i}^{\beta_r} \right), e_j^\eta \right\}_G \notag \\
&\iff \left(\varphi_i-\varphi_j \right) \left(T_{0i}^{\beta_1},..., T_{0i}^{\beta_r} \right)\left(e_i^\delta \right) + \sum_{\eta=1}^p \left[ \psi_i\left(T_{0i}^{\beta_1} , ..., T_{0i}^{\beta_r} \right), G_{0ij}^{\delta\eta} \right] e_j^\eta = - \sum_{\eta=1}^n G_{0ij}^{\delta \eta} \left\{ \left( \psi_i- \psi_j \right)\left( T_{0i}^{\beta_1},..., T_{0i}^{\beta_r} \right), e_j^\eta \right\}_G  \label{iv13}
\end{align}}}

We have to show that (we are working on $U_{ij}\subset U_j$)
{\Small{\begin{align}
&\nabla_{\mathscr{H}om}^r\left(\varphi_i \right)\left( T_{0i}^{\beta_1},..., T_{0i}^{\beta_{r+1}} \right)\left(e_i^\delta \right) + Q_r^i\left( \psi_i \right)\left( T_{0i}^{\beta_1},..., T_{0i}^{\beta_{r+1}} \right)\left(e_i^\delta \right)  + \sum_{\eta=1}^n \left[ \tilde{D}_r^i\left( T_{0i}^{\beta_1},..., T_{0i}^{\beta_{r+1}}\right), G_{0ij}^{\alpha\eta} \right] e_j^\eta \label{iv14}\\
&- \left( \nabla_{\mathscr{H}om}^r \left( \varphi_j \right) \left( T_{0i}^{\beta_1},..., T_{0i}^{\beta_{r+1}} \right)\left(e_i^\delta \right) + \sum_{\gamma_1,..., \gamma_{r+1}=1}^p\sum_{\sigma=1}^n G_{0ij}^{\delta \eta} r_{0ij}^{\beta_1\gamma_1}\cdots r_{0ij}^{\beta_{r+1}\gamma_{r+1}}Q_r^j\left(\psi_j \right)\left( T_{0j}^{\gamma_1},..., T_{0j}^{\gamma_{r+1}} \right)\left( e_j^\sigma \right)\right) \notag\\
&= -  \sum_{\eta=1}^n G_{ij}^{\delta \eta}\left\{ \tilde{D}_r\left(\psi_i- \psi_j \right)\left( T_{0i}^{\beta_1},..., T_{0i}^{\beta_{r+1}}\right), e_j^\eta \right\}_G  \label{iv15}
\end{align}}}
Here $\tilde{D}_r\left( \psi_i-\psi_j \right)= \tilde{D}_r^i\left(\psi_i \right)- \tilde{D}_r^j\left( \psi_j \right)$. First we compute $(\ref{iv14})$. Then from $(\ref{iv13})$, we have
{\tiny{\begin{align*}
&\nabla_{\mathscr{H}om}^r\left(\varphi_i \right)\left( T_{0i}^{\beta_1},..., T_{0i}^{\beta_{r+1}} \right)\left(e_i^\delta \right) + Q_r^i\left( \psi_i \right)\left( T_{0i}^{\beta_1},..., T_{0i}^{\beta_{r+1}} \right)\left(e_i^\delta \right)  + \sum_{\eta=1}^p \left[ \tilde{D}_r^i\left( T_{0i}^{\beta_1},..., T_{0i}^{\beta_{r+1}}\right), G_{0ij}^{\alpha\eta} \right] e_j^\eta \\
&- \left( \nabla_{\mathscr{H}om}^r \left( \varphi_j \right) \left( T_{0i}^{\beta_1},..., T_{0i}^{\beta_{r+1}} \right)\left(e_i^\delta \right) + \sum_{\gamma_1,..., \gamma_{r+1}=1}^p\sum_{\sigma=1}^n G_{0ij}^{\delta \eta} r_{0ij}^{\beta_1\gamma_1}\cdots r_{0ij}^{\beta_{r+1}\gamma_{r+1}}Q_r^j\left(\psi_j \right)\left( T_{0j}^{\gamma_1},..., T_{0j}^{\gamma_{r+1}} \right)\left( e_j^\sigma \right)\right)\\
&=\sum_{\alpha=1}^{r+1}(-1)^{\alpha+1}\left\{ T_{0i}^{\beta_\alpha},\left(\varphi_i-\varphi_j \right)\left( T_{0i}^{\beta_1}, ..., \hat{T}_{0i}^{\beta_\alpha},..., T_{0i}^{\beta_{r+1}} \right) \right\}_{\mathscr{H}om}\left(e_i^\delta \right) + \sum_{\alpha<\gamma}(-1)^{\alpha + \gamma}\left(\varphi_i-\varphi_j \right)\left(\left[ T_{0i}^{\beta_\alpha}, T_{0i}^{\beta_\gamma} \right], T_{0i}^{\beta_1},..., T_{0i}^{\beta_\alpha}, ..., \hat{T}_{0i}^{\beta_\gamma},..., T_{0i}^{\beta_{r+1}} \right) \left( e_i^\delta \right) \\
&+\sum_{\sigma=1}^n \sum_{\alpha=1}^{r+1}(-1)^{\alpha+1}\left[ \psi_i \left( T_{0i}^{\beta_1},..., \hat{T}_{0i}^{\beta_\alpha},..., T_{0i}^{\beta_{r+1}} \right), a_{i\beta_\alpha}^{\delta \sigma} \right] e_i^\sigma + \sum_{\eta=1}^n\sum_{\alpha=1}^{r+1}(-1)^{\alpha+1} \left[  \left[ T_{0i}^{\beta_\alpha}, \psi_i \left( T_{0i}^{\beta_1},..., \hat{T}_{0i}^{\beta_\alpha},..., T_{0i}^{\beta_{r+1}} \right)\right]  ,  G_{0ij}^{\delta \eta} \right]e_j^\eta \\
&+ \sum_{\eta=1}^n \sum_{\alpha< \gamma}(-1)^{\alpha+\gamma} \left[ \psi_i\left(\left[ T_{0i}^{\beta_\alpha}, T_{0i}^{\beta_\gamma} \right], T_{0i}^{\beta_1},.., \hat{T}_{0i}^{\beta_\alpha},..., \hat{T}_{0i}^{\beta_\gamma},..., T_{0i}^{\beta_{r+1}} \right), G_{0ij}^{\delta \eta}     \right]e_j^\sigma \\
&-  \sum_{\gamma_1,..., \gamma_{r+1}=1}^p\sum_{\sigma, \eta=1}^n G_{0ij}^{\delta \sigma} r_{0ij}^{\beta_1\gamma_1}\cdots r_{0ij}^{\beta_{r+1}\gamma_{r+1}} \sum_{\alpha=1}^{r+1}(-1)^{\alpha+1} \left[ \psi_j \left( T_{0j}^{\gamma_1},..., \hat{T}_{0j}^{\gamma_\alpha},..., T_{0j}^{\gamma_{r+1}} \right), a_{j\gamma_\alpha}^{\sigma \eta} \right]e_j^\eta\\
&= - \sum_{\alpha=1}^{r+1}(-1)^{\alpha+1} \sum_{\eta=1}^n \left\{ T_{0i}^{\beta_\alpha}, \left[ \psi_i \left(T_{0i}^{\beta_1},..., \hat{T}_{0i}^{\beta_\alpha}, ..., T_{0i}^{\beta_{r+1}} \right), G_{0ij}^{\delta \eta} \right] e_j^\eta \right\}_G - \sum_{\alpha=1}^{r+1}(-1)^{\alpha+1} \sum_{\eta=1}^n \left\{T_{0i}^{\beta_\alpha} , G_{0ij}^{\delta \eta}\left\{ \left( \psi_i-\psi_j \right)\left( T_{0i}^{\beta_1},..., \hat{T}_{0i}^{\beta_\alpha},..., T_{0i}^{\beta_{r+1}}\right), e_j^\eta \right\}_G\right\}_G \\
&- \sum_{\alpha=1}^{r+1}(-1)^{\alpha+1} \sum_{\eta=1}^n a_{i\beta_\alpha}^{\delta \eta}\left( \varphi_i - \varphi_j \right)\left( T_{0i}^{\beta_1},..., \hat{T}_{0i}^{\beta_\alpha},..., T_{0i}^{\beta_{r+1}} \right) \left( e_i^\eta \right)- \sum_{\alpha<\gamma}(-1)^{\alpha+\gamma} \sum_{\eta=1}^n G_{0ij}^{\delta \eta} \left\{\left(\psi_i-\psi_j \right)\left( \left[ T_{0i}^{\beta_\alpha}, T_{0i}^{\beta_\gamma} \right], T_{0i}^{\beta_1},..., \hat{T}_{0i}^{\beta_\alpha},  ..., \hat{T}_{0i}^{\beta_\gamma},..., T_{0i}^{\beta_{r+1}} \right), e_j^\eta \right\}_G \\
&+\sum_{\sigma=1}^n \sum_{\alpha=1}^{r+1}(-1)^{\alpha+1}\left[ \psi_i \left( T_{0i}^{\beta_1},..., \hat{T}_{0i}^{\beta_\alpha},..., T_{0i}^{\beta_{r+1}} \right), a_{i\beta_\alpha}^{\delta \sigma} \right] e_i^\sigma + \sum_{\eta=1}^n\sum_{\alpha=1}^{r+1}(-1)^{\alpha+1} \left[  \left[ T_{0i}^{\beta_\alpha}, \psi_i \left( T_{0i}^{\beta_1},..., \hat{T}_{0i}^{\beta_\alpha},..., T_{0i}^{\beta_{r+1}} \right)\right]  ,  G_{0ij}^{\delta \eta} \right]e_j^\eta \\
&- \sum_{\alpha=1}^{r+1} (-1)^{\alpha+1} \sum_{\sigma ,\eta=1}^n \sum_{\gamma_\alpha=1}^p G_{0ij}^{\delta \sigma} r_{0ij}^{\beta_1 \gamma_1}\cdots  r_{0ij}^{\beta_\alpha \gamma_\alpha}\left[ \psi_j\left( T_{0j}^{\gamma_1},..., \hat{T}_{0j}^{\gamma_\alpha},..., T_{0j}^{\gamma_{r+1}} \right), a_{j\gamma_\alpha}^{\sigma \eta} \right] e_j^\eta \\
&= - \sum_{\alpha=1}^{r+1}(-1)^{\alpha+1} \sum_{\eta=1}^n \left[ \psi_i \left(T_{0i}^{\beta_1},..., \hat{T}_{0i}^{\beta_\alpha}, ..., T_{0i}^{\beta_{r+1}} \right), G_{0ij}^{\delta \eta} \right]  \left\{ T_{0i}^{\beta_\alpha}, e_j^\eta \right\}_G - \sum_{\alpha=1}^{r+1}(-1)^{\alpha+1} \sum_{\eta=1}^n G_{0ij}^{\delta \eta} \left\{T_{0i}^{\beta_\alpha} , \left\{ \left( \psi_i-\psi_j \right)\left( T_{0i}^{\beta_1},..., \hat{T}_{0i}^{\beta_\alpha},..., T_{0i}^{\beta_{r+1}}\right), e_j^\eta \right\}_G\right\}_G \\
&-\sum_{\alpha=1}^{r+1}(-1)^{\alpha+1}\sum_{\sigma=1}^n \left[ T_{0i}^{\beta_\alpha} , G_{0ij}^{\delta \sigma} \right] \left\{ \left( \psi_i -\psi_j\right)\left( T_{0i}^{\beta_1},..., \hat{T}_{0i}^{\beta_\alpha}, ..., T_{0i}^{\beta_{r+1}}\right), e_j^\sigma \right\}_G  \\
&+ \sum_{\alpha=1}^{r+1}(-1)^{\alpha+1} \sum_{\eta, \sigma=1}^n a_{i\beta_\alpha}^{\delta \eta}\left[ \psi_i\left(T_{0i}^{\beta_1},..., \hat{T}_{0i}^{\beta_\alpha},..., T_{0i}^{\beta_{r+1}} \right), G_{0ij}^{\eta \sigma} \right] e_j^\sigma + \sum_{\alpha=1}^{r+1}(-1)^{\alpha+1} \sum_{\eta, \sigma=1}^n a_{i\beta_\alpha}^{\delta \eta} G_{0ij}^{\eta \sigma}\left\{ \left(\psi_i- \psi_j \right)\left(T_{0i}^{\beta_1},..., \hat{T}_{0i}^{\beta_\alpha},..., T_{0i}^{\beta_{r+1}} \right) , e_j^\sigma\right\}_G \\
&- \sum_{\alpha<\gamma}(-1)^{\alpha+\gamma} \sum_{\eta=1}^n G_{0ij}^{\delta \eta} \left\{\left(\psi_i-\psi_j \right)\left( \left[ T_{0i}^{\beta_\alpha}, T_{0i}^{\beta_\gamma} \right], T_{0i}^{\beta_1},..., \hat{T}_{0i}^{\beta_\alpha},  ..., \hat{T}_{0i}^{\beta_\gamma},..., T_{0i}^{\beta_{r+1}} \right), e_j^\eta \right\}_G \\
&+\sum_{\sigma=1}^n \sum_{\alpha=1}^{r+1}(-1)^{\alpha+1}\left[ \psi_i \left( T_{0i}^{\beta_1},..., \hat{T}_{0i}^{\beta_\alpha},..., T_{0i}^{\beta_{r+1}} \right), a_{i\beta_\alpha}^{\delta \sigma} \right] e_i^\sigma -  \sum_{\eta=1}^n\sum_{\alpha=1}^{r+1}(-1)^{\alpha+1} \left[  \psi_i \left( T_{0i}^{\beta_1},..., \hat{T}_{0i}^{\beta_\alpha},..., T_{0i}^{\beta_{r+1}} \right) , \left[ T_{0i}^{\beta_\alpha}  ,  G_{0ij}^{\delta \eta} \right] \right]e_j^\eta \\
&- \sum_{\alpha=1}^{r+1} (-1)^{\alpha+1} \sum_{\sigma ,\eta=1}^n \sum_{\gamma_\alpha=1}^p G_{0ij}^{\delta \sigma} r_{0ij}^{ \beta_1 \gamma_1} \cdots  r_{0ij}^{\beta_\alpha \gamma_\alpha}\left[ \psi_j\left( T_{0j}^{\gamma_1},..., \hat{T}_{0j}^{\gamma_\alpha},..., T_{0j}^{\gamma_{r+1}} \right), a_{j\gamma_\alpha}^{\sigma \eta} \right] e_j^\eta 
\end{align*}}}
We continue the computation. Then we have from $(\ref{iv16})$
{\tiny{\begin{align*}
&= - \sum_{\alpha=1}^{r+1}(-1)^{\alpha+1} \sum_{\eta,\sigma=1}^n \sum_{\gamma_\alpha=1}^n \left[ \psi_i \left(T_{0i}^{\beta_1},..., \hat{T}_{0i}^{\beta_\alpha}, ..., T_{0i}^{\beta_{r+1}} \right), G_{0ij}^{\delta \eta} \right] r_{0ij}^{\beta_\alpha \gamma_\alpha} a_{j\gamma_\alpha}^{\eta \sigma} e_j^\sigma- \sum_{\alpha=1}^{r+1}(-1)^{\alpha+1} \sum_{\eta=1}^n G_{0ij}^{\delta \eta} \left\{ \left[ T_{0i}^{\beta_\alpha} ,  \left( \psi_i-\psi_j \right)\left( T_{0i}^{\beta_1},..., \hat{T}_{0i}^{\beta_\alpha},..., T_{0i}^{\beta_{r+1}}\right)\right], e_j^\eta \right\}_G \\
&-\sum_{\alpha=1}^{r+1}(-1)^{\alpha+1}\sum_{\sigma=1}^n G_{0ij}^{\delta \sigma}\left\{\left( \psi_i - \psi_j \right)\left( T_{0i}^{\beta_1},..., \hat{T}_{0i}^{\beta_\alpha},..., T_{0i}^{\beta_{r+1}} \right), \left\{ T_{0i}^{\beta_\alpha}, e_j^\sigma \right\}_G \right\}_G \\
&+\sum_{\alpha=1}^{r+1}(-1)^{\alpha+1}\sum_{\eta, \sigma=1}^n \sum_{\gamma_\alpha=1}^p  r_{0ij}^{\beta_\alpha \gamma_\alpha} G_{0ij}^{\delta \sigma} a_{j\gamma_\alpha}^{\sigma \eta} \left\{ \left( \psi_i -\psi_j\right)\left( T_{0i}^{\beta_1},..., \hat{T}_{0i}^{\beta_\alpha}, ..., T_{0i}^{\beta_{r+1}}\right), e_j^\eta \right\}_G  \\
&+ \sum_{\alpha=1}^{r+1}(-1)^{\alpha+1} \sum_{\eta, \sigma=1}^n a_{i\beta_\alpha}^{\delta \eta}\left[ \psi_i\left(T_{0i}^{\beta_1},..., \hat{T}_{0i}^{\beta_\alpha},..., T_{0i}^{\beta_{r+1}} \right), G_{0ij}^{\eta \sigma} \right] e_j^\sigma \\
&- \sum_{\alpha<\gamma}(-1)^{\alpha+\gamma} \sum_{\eta=1}^n G_{0ij}^{\delta \eta} \left\{\left(\psi_i-\psi_j \right)\left( \left[ T_{0i}^{\beta_\alpha}, T_{0i}^{\beta_\gamma} \right], T_{0i}^{\beta_1},..., \hat{T}_{0i}^{\beta_\alpha},  ..., \hat{T}_{0i}^{\beta_\gamma},..., T_{0i}^{\beta_{r+1}} \right), e_j^\eta \right\}_G \\
&+\sum_{\sigma=1}^n \sum_{\alpha=1}^{r+1}(-1)^{\alpha+1}\left[ \psi_i \left( T_{0i}^{\beta_1},..., \hat{T}_{0i}^{\beta_\alpha},..., T_{0i}^{\beta_{r+1}} \right), a_{i\beta_\alpha}^{\delta \sigma} \right] e_i^\sigma -  \sum_{\eta=1}^n\sum_{\alpha=1}^{r+1}(-1)^{\alpha+1} \left[  \psi_i \left( T_{0i}^{\beta_1},..., \hat{T}_{0i}^{\beta_\alpha},..., T_{0i}^{\beta_{r+1}} \right) , \left[ T_{0i}^{\beta_\alpha}  ,  G_{0ij}^{\delta \eta} \right] \right]e_j^\eta \\
&- \sum_{\alpha=1}^{r+1} (-1)^{\alpha+1} \sum_{\sigma ,\eta=1}^n \sum_{\gamma_\alpha=1}^p G_{0ij}^{\delta \sigma} r_{0ij}^{\beta_1 \gamma_1} \cdots  r_{0ij}^{\beta_\alpha \gamma_\alpha}\left[ \psi_j\left( T_{0j}^{\gamma_1},..., \hat{T}_{0j}^{\gamma_\alpha},..., T_{0j}^{\gamma_{r+1}} \right), a_{j\gamma_\alpha}^{\sigma \eta} \right] e_j^\eta\\
&= - \sum_{\alpha=1}^{r+1}(-1)^{\alpha+1} \sum_{\eta,\sigma=1}^n \sum_{\gamma_\alpha=1}^n \left[ \psi_i \left(T_{0i}^{\beta_1},..., \hat{T}_{0i}^{\beta_\alpha}, ..., T_{0i}^{\beta_{r+1}} \right), G_{0ij}^{\delta \eta} \right] r_{0ij}^{\beta_\alpha \gamma_\alpha} a_{j\gamma_\alpha}^{\eta \sigma} e_j^\sigma- \sum_{\alpha=1}^{r+1}(-1)^{\alpha+1} \sum_{\eta=1}^n G_{0ij}^{\delta \eta} \left\{ \left[ T_{0i}^{\beta_\alpha} ,  \left( \psi_i-\psi_j \right)\left( T_{0i}^{\beta_1},..., \hat{T}_{0i}^{\beta_\alpha},..., T_{0i}^{\beta_{r+1}}\right)\right], e_j^\eta \right\}_G \\
& - \sum_{\alpha=1}^{r+1}(-1)^{\alpha+1}\sum_{\eta, \sigma=1}^n \sum_{\gamma_\alpha=1}^p   G_{0ij}^{\delta \sigma}  \left[ \left( \psi_i -\psi_j\right)\left( T_{0i}^{\beta_1},..., \hat{T}_{0i}^{\beta_\alpha}, ..., T_{0i}^{\beta_{r+1}}\right) , r_{0ij}^{\beta_\alpha \gamma_\alpha} a_{j\gamma_\alpha}^{\sigma \eta}\right] e_j^\eta  \\
&+ \sum_{\alpha=1}^{r+1}(-1)^{\alpha+1} \sum_{\eta, \sigma=1}^n a_{i\beta_\alpha}^{\delta \eta}\left[ \psi_i\left(T_{0i}^{\beta_1},..., \hat{T}_{0i}^{\beta_\alpha},..., T_{0i}^{\beta_{r+1}} \right), G_{0ij}^{\eta \sigma} \right] e_j^\sigma \\
&- \sum_{\alpha<\gamma}(-1)^{\alpha+\gamma} \sum_{\eta=1}^n G_{0ij}^{\delta \eta} \left\{\left(\psi_i-\psi_j \right)\left( \left[ T_{0i}^{\beta_\alpha}, T_{0i}^{\beta_\gamma} \right], T_{0i}^{\beta_1},..., \hat{T}_{0i}^{\beta_\alpha},  ..., \hat{T}_{0i}^{\beta_\gamma},..., T_{0i}^{\beta_{r+1}} \right), e_j^\eta \right\}_G \\
&+\sum_{\sigma=1}^n \sum_{\alpha=1}^{r+1}(-1)^{\alpha+1}\left[ \psi_i \left( T_{0i}^{\beta_1},..., \hat{T}_{0i}^{\beta_\alpha},..., T_{0i}^{\beta_{r+1}} \right), a_{i\beta_\alpha}^{\delta \sigma} \right] e_i^\sigma -  \sum_{\eta=1}^n\sum_{\alpha=1}^{r+1}(-1)^{\alpha+1} \left[  \psi_i \left( T_{0i}^{\beta_1},..., \hat{T}_{0i}^{\beta_\alpha},..., T_{0i}^{\beta_{r+1}} \right) , \left[ T_{0i}^{\beta_\alpha}  ,  G_{0ij}^{\delta \eta} \right] \right]e_j^\eta \\
&- \sum_{\alpha=1}^{r+1} (-1)^{\alpha+1} \sum_{\sigma ,\eta=1}^n \sum_{\gamma_\alpha=1}^p G_{0ij}^{\delta \sigma} r_{0ij}^{\beta_1 \gamma_1} \cdots  r_{0ij}^{\beta_\alpha \gamma_\alpha}\left[ \psi_j\left( T_{0j}^{\gamma_1},..., \hat{T}_{0j}^{\gamma_\alpha},..., T_{0j}^{\gamma_{r+1}} \right), a_{j\gamma_\alpha}^{\sigma \eta} \right] e_j^\eta
\end{align*}}}

We continue the computation. Then we have from $(\ref{iv16})$
{\tiny{\begin{align*}
&= - \sum_{\alpha=1}^{r+1}(-1)^{\alpha+1} \sum_{\eta=1}^n G_{0ij}^{\delta \eta} \left\{ \left[ T_{0i}^{\beta_\alpha} ,  \left( \psi_i-\psi_j \right)\left( T_{0i}^{\beta_1},..., \hat{T}_{0i}^{\beta_\alpha},..., T_{0i}^{\beta_{r+1}}\right)\right], e_j^\eta \right\}_G \\
&- \sum_{\alpha<\gamma}(-1)^{\alpha+\gamma} \sum_{\eta=1}^n G_{0ij}^{\delta \eta} \left\{\left(\psi_i-\psi_j \right)\left( \left[ T_{0i}^{\beta_\alpha}, T_{0i}^{\beta_\gamma} \right], T_{0i}^{\beta_1},..., \hat{T}_{0i}^{\beta_\alpha},  ..., \hat{T}_{0i}^{\beta_\gamma},..., T_{0i}^{\beta_{r+1}} \right), e_j^\eta \right\}_G \\
& + \sum_{\alpha=1}^{r+1}(-1)^{\alpha+1}\sum_{\eta, \sigma=1}^n \sum_{\gamma_\alpha=1}^p   G_{0ij}^{\delta \sigma}  \left[ \psi_j\left( T_{0i}^{\beta_1},..., \hat{T}_{0i}^{\beta_\alpha}, ..., T_{0i}^{\beta_{r+1}}\right) , r_{0ij}^{\beta_\alpha \gamma_\alpha} a_{j\gamma_\alpha}^{\sigma \eta}\right] e_j^\eta  \\
&- \sum_{\alpha=1}^{r+1} (-1)^{\alpha+1} \sum_{\sigma ,\eta=1}^n \sum_{\gamma_\alpha=1}^p G_{0ij}^{\delta \sigma} r_{0ij}^{\beta_1 \gamma_1} \cdots  r_{0ij}^{\beta_\alpha \gamma_\alpha}\left[ \psi_j\left( T_{0j}^{\gamma_1},..., \hat{T}_{0j}^{\gamma_\alpha},..., T_{0j}^{\gamma_{r+1}} \right), a_{j\gamma_\alpha}^{\sigma \eta} \right] e_j^\eta\\
& = - \sum_{\alpha=1}^{r+1}(-1)^{\alpha+1} \sum_{\eta=1}^n G_{0ij}^{\delta \eta} \left\{ \left[ T_{0i}^{\beta_\alpha} ,  \left( \psi_i-\psi_j \right)\left( T_{0i}^{\beta_1},..., \hat{T}_{0i}^{\beta_\alpha},..., T_{0i}^{\beta_{r+1}}\right)\right], e_j^\eta \right\}_G \\
&- \sum_{\alpha<\gamma}(-1)^{\alpha+\gamma} \sum_{\eta=1}^n G_{0ij}^{\delta \eta} \left\{\left(\psi_i-\psi_j \right)\left( \left[ T_{0i}^{\beta_\alpha}, T_{0i}^{\beta_\gamma} \right], T_{0i}^{\beta_1},..., \hat{T}_{0i}^{\beta_\alpha},  ..., \hat{T}_{0i}^{\beta_\gamma},..., T_{0i}^{\beta_{r+1}} \right), e_j^\eta \right\}_G \\
& + \sum_{\alpha=1}^{r+1}(-1)^{\alpha+1}\sum_{\eta, \sigma=1}^n \sum_{\gamma_\alpha=1}^p   G_{0ij}^{\delta \sigma}  \left[ \psi_j\left( T_{0i}^{\beta_1},..., \hat{T}_{0i}^{\beta_\alpha}, ..., T_{0i}^{\beta_{r+1}}\right) , r_{0ij}^{\beta_\alpha \gamma_\alpha} \right] a_{j\gamma_\alpha}^{\sigma \eta} e_j^\eta  \\
& = - \sum_{\alpha=1}^{r+1}(-1)^{\alpha+1} \sum_{\eta=1}^n G_{0ij}^{\delta \eta} \left\{ \left[ T_{0i}^{\beta_\alpha} ,  \left( \psi_i-\psi_j \right)\left( T_{0i}^{\beta_1},..., \hat{T}_{0i}^{\beta_\alpha},..., T_{0i}^{\beta_{r+1}}\right)\right], e_j^\eta \right\}_G \\
&- \sum_{\alpha<\gamma}(-1)^{\alpha+\gamma} \sum_{\eta=1}^n G_{0ij}^{\delta \eta} \left\{\left(\psi_i-\psi_j \right)\left( \left[ T_{0i}^{\beta_\alpha}, T_{0i}^{\beta_\gamma} \right], T_{0i}^{\beta_1},..., \hat{T}_{0i}^{\beta_\alpha},  ..., \hat{T}_{0i}^{\beta_\gamma},..., T_{0i}^{\beta_{r+1}} \right), e_j^\eta \right\}_G \\
& + \sum_{\alpha=1}^{r+1}(-1)^{\alpha+1}\sum_{\eta=1}^n \sum_{\gamma_\alpha=1}^p   G_{0ij}^{\delta \eta}  \left[ \psi_j\left( T_{0i}^{\beta_1},..., \hat{T}_{0i}^{\beta_\alpha}, ..., T_{0i}^{\beta_{r+1}}\right) , r_{0ij}^{\beta_\alpha \gamma_\alpha} \right]  \left\{ T_{0j}^{\gamma_\alpha}, e_j^\eta\right\}_G 
\end{align*}}}

On the other hand, we compute $(\ref{iv15})$. We recall that from $(\ref{iv18})$ and $(\ref{iv17})$, we have
\begin{align*}
&\tilde{D}_r\left( \psi_i-\psi_j \right) \left( T_{0i}^{\beta_1},..., T_{0i}^{\beta_{r+1}} \right) \\
&=  \sum_{\alpha=1}^{r+1}(-1)^{\alpha+1} \left[ T_{0i}^{\beta_\alpha},\left( \psi_i - \psi_j \right) \left( T_{0i}^{\beta_1},...,\hat{T}_{0i}^{\beta_\alpha},..., T_{0i}^{\beta_{r+1}} \right) \right] - \sum_{\alpha=1}^{r+1} (-1)^{\alpha+1}\sum_{\eta_\alpha=1}^p \left[ \psi_j\left( T_{0i}^{\beta_1},..., \hat{T}_{0i}^{\beta_\alpha},... , T_{0i}^{\beta_{r+1}} \right), r_{0ij}^{\beta_\alpha \eta_\alpha}\right] T_{0j}^{\eta_\alpha} \\
&+ \sum_{\alpha <\gamma}(-1)^{\alpha+\gamma} \left(\psi_i - \psi_j \right) \left(\left[ T_{0i}^{\beta_\alpha}, T_{0i}^{\beta_\gamma}\right], T_{0i}^{\beta_1},..., \hat{T}_{0i}^{\beta_\alpha},..., \hat{T}_{0i}^{\beta_\gamma},..., T_{0i}^{\beta_{r+1}} \right)
\end{align*}
Hence we have
{\small{\begin{align*}
& - \sum_{\eta=1}^n G_{ij}^{\delta \eta} \left\{ \tilde{D}_r\left( \psi_i-\psi_j \right) \left( T_{0i}^{\beta_1},..., T_{0i}^{\beta_{r+1}} \right) , e_j^\eta \right\}_G \\
&= - \sum_{\eta=1}^n \sum_{\alpha=1}^{r+1}(-1)^{\alpha+1} G_{ij}^{\delta \eta}\left\{ \left[ T_{0i}^{\beta_\alpha},\left( \psi_i - \psi_j \right) \left( T_{0i}^{\beta_1},...,\hat{T}_{0i}^{\beta_\alpha},..., T_{0i}^{\beta_{r+1}} \right) \right] , e_j^\eta \right\}_G \\
&  +\sum_{\eta=1}^n \sum_{\alpha=1}^{r+1} (-1)^{\alpha+1}\sum_{\eta_\alpha=1}^p G_{ij}^{\delta \eta}  \left\{ \left[ \psi_j\left( T_{0i}^{\beta_1},..., \hat{T}_{0i}^{\beta_\alpha},... , T_{0i}^{\beta_{r+1}} \right), r_{0ij}^{\beta_\alpha \eta_\alpha}\right] T_{0j}^{\eta_\alpha} , e_j^\eta \right\}_G \\
& - \sum_{\eta=1}^n \sum_{\alpha <\gamma}(-1)^{\alpha+\gamma} G_{ij}^{\delta \eta} \left\{  \left(\psi_i - \psi_j \right) \left(\left[ T_{0i}^{\beta_\alpha}, T_{0i}^{\beta_\gamma}\right], T_{0i}^{\beta_1},..., \hat{T}_{0i}^{\beta_\alpha},..., \hat{T}_{0i}^{\beta_\gamma},..., T_{0i}^{\beta_{r+1}} \right) , e_j^\eta \right\}_G
\end{align*}}}
Hence $(\ref{iv14})$ is same to $(\ref{iv15})$. Hence $d_G^r (r > 0)$ is well-defined.

Next we show that $d_G^r$ is the differential, i.e. $d_G^r\circ d_G^{r-1}=0$. First we show that $d_G^1\circ d_G^0=0$. In fact, for $\left(\phi_i, P_i \right)\in \mathscr{H}om_{\mathcal{O}_X}\left( G, G \right) \bigoplus T_X |_{U_i}$, we note that $\left[ T_{0i}^\alpha, T_{0i}^\beta \right]= \sum_{\gamma=1}^p g_{0i\alpha\beta}^\gamma T_{0i}^\gamma$, and we note that 
\begin{align}
&\left\{ \left[ T_{0i}^\alpha, T_{0i}^\beta \right], e_i^\delta \right\}_G =\left\{ T_{0i}^\alpha, \left\{ T_{0i}^\beta, e_i^\delta\right\}_G \right\}_G -\left\{ T_{0i}^\beta, \left\{ T_{0i}^\alpha, e_i^\delta \right\}_G \right\}_G \notag \\
&\iff \sum_{\gamma=1}^p g_{0i\alpha\beta}^\gamma\left\{ T_{0i}^\gamma, e_i^\delta\right\}_G =\sum_{\eta=1}^n\left\{ T_{0i}^\alpha, a_{i\beta}^{\delta \eta} e_i^\eta\right\}_G - \sum_{\eta=1}^n \left\{ T_{0i}^\beta, a_{i\alpha}^{\delta \eta} e_i^\eta\right\}_G \notag \\
&\iff \sum_{\gamma=1}^p \sum_{\eta=1}^n g_{0i\alpha\beta}^\gamma a_{i\gamma}^{\delta \eta} e_i^\eta = \sum_{\eta=1}^n \left[ T_{0i}^\alpha, a_{i\beta}^{\delta \eta}\right] e_i^\eta + \sum_{\eta, \gamma=1}^n a_{i\beta}^{\delta \eta} a_{i\alpha}^{\eta \gamma} e_i^\gamma -  \sum_{\eta=1}^n \left[ T_{0i}^\beta, a_{i\alpha}^{\delta \eta}\right] e_i^\eta - \sum_{\eta, \gamma=1}^n a_{i\alpha}^{\delta \eta} a_{i\beta}^{\eta \gamma} e_i^\gamma \label{iv19}
\end{align}  
Since we have
\begin{align*}
\tilde{D}_1^i\left( \tilde{\mathcal{L}}_{P_i}\right)\left( T_{0i}^\alpha, T_{0i}^\beta \right) =\left[ T_{0i}^\alpha, \left[ P_i, T_{0i}^\beta\right] \right] -\left[ T_{0i}^\beta, \left[ P_i, T_{0i}^\alpha \right]  \right]- \sum_{\gamma=1}^p g_{0i\alpha\beta}^\gamma \left[ P_i, T_{0i}^\gamma\right]  = \sum_{\gamma=1}^p\left[ P, g_{0i\alpha\beta}^\gamma \right] T_{0i}^\gamma
\end{align*}
and $\nabla_{\mathscr{H}om}^1\left(\nabla_{\mathscr{H}om}^0 \left( \phi_i \right)- Q_i^0\left( P_i \right) \right) + Q_i^1 \left(\tilde{\mathcal{L}}_{P_i} \right)=- \nabla_{\mathscr{H}om} \circ Q_i^0\left(P_i \right)+ Q_i^1\left( \tilde{\mathcal{L}}_{P_i} \right)$, we see that from $(\ref{iv19})$
\begin{align*}
&- \nabla_{\mathscr{H}om} \circ Q_i^0\left(P_i \right)\left( T_{0i}^\alpha, T_{0i}^\beta \right)\left(e_i^\delta \right)+ Q_i^1\left( \tilde{\mathcal{L}}_{P_i} \right)\left(  T_{0i}^\alpha, T_{0i}^\beta \right)\left( e_i^\delta \right)\\
&= -\left\{ T_{0i}^\alpha, Q_i^0\left(P_i \right)\left( T_{0i}^\beta \right)\right\}_{\mathscr{H}om}\left(e_i^\delta \right) +  \left\{ T_{0i}^\beta, Q_i^0\left(P_i \right)\left( T_{0i}^\alpha \right)\right\}_{\mathscr{H}om}\left(e_i^\delta \right) + Q_i^0\left(P_i \right)\left(\left[ T_{0i}^\alpha, T_{0i}^\beta \right] \right)\left( e_i^\delta \right)\\
&+\sum_{\eta=1}^n \left[ \tilde{\mathcal{L}}_{P_i}\left( T_{0i}^\beta \right), a_{i\alpha}^{\delta \eta} \right] e_i^\eta - \sum_{\eta=1}^n \left[ \tilde{\mathcal{L}}_{P_i}\left( T_{0i}^\alpha, \right), a_{i\beta}^{\delta \eta} \right] e_i^\eta \\
&= - \left\{ T_{0i}^\alpha, Q_i^0\left( P_i \right)\left( T_{0i}^\beta \right)\left( e_i^\delta \right)\right\}_G + Q_i^0\left(P_i \right)\left( T_{0i}^\beta \right)\left( \sum_{\eta=1}^n a_{i\alpha}^{\delta \eta} e_i^\eta \right)  +\left\{ T_{0i}^\beta, Q_i^0\left( P_i \right)\left( T_{0i}^\alpha \right)\left( e_i^\delta \right)\right\}_G - Q_i^0\left( P_i \right)\left( T_{0i}^\alpha \right)\left( \sum_{\eta=1}^n a_{i\beta}^{\delta \eta} e_i^\eta \right)\\
& +\sum_{\gamma=1}^p g_{0i\alpha\beta}^\gamma Q_i^0\left(P_i \right)\left( T_{0i}^\gamma \right)\left( e_i^\delta \right)+\sum_{\eta=1}^n \left[\left[P_i, T_{0i}^\beta \right], a_{i\alpha}^{\delta \eta} \right] e_i^\eta - \sum_{\eta=1}^n \left[ \left[ P_i, T_{0i}^\alpha \right] , a_{i\beta}^{\delta \eta} \right] e_i^\eta\\
&= -\sum_{\eta=1}^n \left\{ T_{0i}^\alpha,  \left[ P_i,  a_{i\beta}^{\delta \eta}\right] e_i^\eta \right\}_G + \sum_{\eta,\gamma=1}^n a_{i\alpha}^{\delta \eta}\left[ P, a_{i\beta}^{\eta \gamma}\right] e_i^\gamma + \sum_{\eta=1}^n \left\{ T_{0i}^\beta,  \left[ P,  a_{i\alpha}^{\delta \eta}\right] e_i^\eta \right\}_G - \sum_{\eta,\gamma=1}^n a_{i\beta}^{\delta \eta}\left[ P, a_{i\alpha}^{\eta \gamma}\right] e_i^\gamma\\
& +\sum_{\gamma=1}^p \sum_{\eta=1}^n g_{0i\alpha\beta}^\gamma \left[ P_i, a_{i\gamma}^{\delta \eta} \right] e_i^\eta+\sum_{\eta=1}^n \left[\left[P_i, T_{0i}^\beta \right], a_{i\alpha}^{\delta \eta} \right] e_i^\eta - \sum_{\eta=1}^n \left[ \left[ P_i, T_{0i}^\alpha \right] , a_{i\beta}^{\delta \eta} \right] e_i^\eta\\
&= - \sum_{\eta=1}^p \left[ P_i, \left[ T_{0i}^\alpha, a_{i\beta}^{\delta\eta}\right] \right] e_i^\eta - \sum_{\eta, \gamma=1}^n \left[ P_i, a_{i\beta}^{\delta \eta}\right] a_{i\alpha}^{\eta \gamma} e_i^\gamma + \sum_{\eta,\gamma=1}^n a_{i\alpha}^{\delta \eta}\left[ P, a_{i\beta}^{\eta \gamma}\right] e_i^\gamma  + \sum_{\eta=1}^n \left[ P_i, \left[ T_{0i}^\beta, a_{i\alpha}^{\delta \eta}\right] \right] e_i^\eta + \sum_{\eta, \gamma=1}^n \left[ P , a_{i\alpha}^{\delta \eta} \right] a_{i\beta}^{\eta \gamma} e_i^\gamma \\
&- \sum_{\eta,\gamma=1}^n a_{i\beta}^{\delta \eta}\left[ P, a_{i\alpha}^{\eta \gamma}\right] e_i^\gamma  + \sum_{\gamma=1}^p \sum_{\eta=1}^n g_{0i\alpha\beta}^\gamma \left[ P_i, a_{i\gamma}^{\delta \eta} \right] e_i^\eta  = - \sum_{\gamma=1}^p \left[ P_i, g_{0i\alpha\beta}^\gamma\right]\left\{ T_{0i}^\gamma, e_i^\delta \right\} 
\end{align*}
This implies that $d_G^1\circ d_G^0=0$. In general, we prove that $d_G^r \circ d_G^{r-1}=0$ for $r>1$. In fact, first we recall from $(\ref{iv20})$ that
\begin{align*}
\tilde{D}_{r}\left( \tilde{D}_{r-1}\left(\psi_i \right) \right) \left( T_{0i}^{\beta_1}\wedge \cdots \wedge T_{0i}^{\beta_{r+1}} \right)= \sum_{\alpha<\gamma}(-1)^{\alpha+\gamma}\sum_{\eta=1}^p \left[ \psi_i\left( T_{0i}^{\beta_1},..., \hat{T}_{0i}^{\beta_\alpha} , ..., \hat{T}_{0i}^{\beta_\gamma} , ..., T_{0i}^{\beta_{r+1}} \right), g_{0i\beta_\alpha \beta_\gamma}^\eta \right] T_{0i}^\eta
\end{align*}
On the other hand, we have
\begin{align*}
\nabla_{\mathscr{H}om}^r\left( \nabla_{\mathscr{H}om}^{r-1}\left(\varphi_i \right) + Q_{r-1}^i\left( \psi_i\right) \right)+ Q_r^i\left( \tilde{D}_{r-1}(\psi_i) \right)= \nabla_{\mathscr{H}om}^r Q_{r-1}^i(\psi_i) + Q_r^i\left(\tilde{D}_{r-1}^i(\psi_i) \right)
\end{align*}
Then we have
{\tiny{\begin{align*}
&\nabla_{\mathscr{H}om}^r \left( Q_{r-1}^i\right)(\psi_i)\left( T_{0i}^{\beta_1},..., T_{0i}^{\beta_{r+1}}   \right)\left(e_i^\delta \right) + Q_r^i\left( \tilde{D}_{r-1}^i(\psi_i) \right)\left(  T_{0i}^{\beta_1},..., T_{0i}^{\beta_{r+1}} \right)\left( e_i^\delta \right)\\
&= \sum_{\alpha=1}^{r+1}(-1)^{\alpha+1}\left\{ T_{0i}^{\beta_\alpha}  , Q_{r-1}^i\left( \psi_i\right)\left( T_{0i}^{\beta_1},..., \hat{T}_{0i}^{\beta_\alpha},..., T_{0i}^{\beta_{r+1} } \right)  \right\}_{\mathscr{H}om}\left(e_i^\delta \right) +\sum_{\alpha <\gamma}(-1)^{\alpha+\gamma} Q_{r-1}^i\left( \psi_i \right)\left(\left[ T_{0i}^{\beta_\alpha}, T_{0i}^{\beta_\gamma}\right], T_{0i}^{\beta_1},..., \hat{T}_{0i}^{\beta_\alpha},..., \hat{T}_{0i}^{\beta_\gamma},..., T_{0i}^{\beta_{r+1}}      \right)\left( e_i^\delta \right) \\
&+ \sum_{\alpha=1}^{r+1}\sum_{\eta=1}^n(-1)^{\alpha+1}\left[ \tilde{D}_{r-1}^i \left(\psi_i \right)\left( T_{0i}^{\beta_1},..., \hat{T}_{0i}^{\beta_\alpha},..., T_{0i}^{\beta_{r+1}}\right), a_{i\beta_\alpha}^{\delta \eta} \right] e_i^\eta\\
&=\sum_{\alpha=1}^{r+1}(-1)^{\alpha+1}\left\{ T_{0i}^{\beta_\alpha},  Q_{r-1}^i(\psi_i)\left( T_{0i}^{\beta_1},..., \hat{T}_{0i}^{\beta_\alpha},... , T_{0i}^{\beta_{r+1}} \right)\left(e_i^\delta\right) \right\}_G - \sum_{\alpha=1}^{r+1} \sum_{\eta=1}^n (-1)^{\alpha+1} Q_{r-1}^i(\psi_i)\left( T_{0i}^{\beta_1},..., \hat{T}_{0i}^{\beta_\alpha},..., T_{0i}^{\beta_{r+1}} \right) \left( a_{i\beta_{\alpha}}^{\delta \eta} e_i^\eta\right) \\
&+ \sum_{\alpha < \gamma}\sum_{\eta=1}^p (-1)^{\alpha+\gamma} g_{i\beta_\alpha\beta_\gamma}^\eta Q_{r-1}^i(\psi_i)\left( T_{0i}^\eta, T_{0i}^{\beta_1},..., \hat{T}_{0i}^{\beta_\alpha},..., \hat{T}_{0i}^{\beta_\gamma},..., T_{0i}^{\beta_{r+1}} \right) \left( e_i^\delta \right) \\
&+\sum_{\eta=1}^n\sum_{\alpha=1}^{r+1}(-1)^{\alpha+1}\left[ \sum_{\gamma<\alpha} (-1)^{\gamma+1} \left[ T_{0i}^{\beta_\gamma},\psi_i\left( T_{0i}^{\beta_1},...,\hat{T}_{0i}^{\beta_\gamma},..., \hat{T}_{0i}^{\beta_\alpha},..., T_{0i}^{\beta_{r+1}} \right) \right]       , a_{i\beta_\alpha}^{\delta \eta}  \right] e_i^\eta\\
&+\sum_{\eta=1}^n\sum_{\alpha=1}^{r+1}(-1)^{\alpha+1}\left[ \sum_{\alpha<\gamma} (-1)^{\gamma} \left[ T_{0i}^{\beta_\gamma},\psi_i\left( T_{0i}^{\beta_1},...,\hat{T}_{0i}^{\beta_\alpha},..., \hat{T}_{0i}^{\beta_\gamma},..., T_{0i}^{\beta_{r+1}} \right) \right]       , a_{i\beta_\alpha}^{\delta \eta}  \right] e_i^\eta \\
&+\sum_{\eta=1}^n \sum_{\alpha=1}^{r+1}(-1)^{\alpha+1} \left[  \sum_{\gamma<\eta<\alpha}(-1)^{\gamma+\eta} \psi_i\left(\left[ T_{0i}^{\beta_\gamma}, T_{0i}^{\beta_\eta}\right], T_{0i}^{\beta_1},..., \hat{T}_{0i}^{\beta_\gamma},... \hat{T}_{0i}^{\beta_\eta},..., \hat{T}_{0i}^{\beta_\alpha},..., T_{0i}^{\beta_{r+1}} \right)            , a_{i\beta_\alpha}^{\delta \eta}  \right] e_i^\eta \\
&+ \sum_{\eta=1}^n \sum_{\alpha=1}^{r+1}(-1)^{\alpha+1} \left[  \sum_{\gamma<\alpha<\eta}(-1)^{\gamma+\eta+1} \psi_i\left(\left[ T_{0i}^{\beta_\gamma}, T_{0i}^{\beta_\eta}\right], T_{0i}^{\beta_1},..., \hat{T}_{0i}^{\beta_\gamma},... \hat{T}_{0i}^{\beta_\alpha},..., \hat{T}_{0i}^{\beta_\eta},..., T_{0i}^{\beta_{r+1}} \right)            , a_{i\beta_\alpha}^{\delta \eta}  \right] e_i^\eta\\
&+ \sum_{\eta=1}^n\sum_{\alpha=1}^{r+1}(-1)^{\alpha+1} \left[  \sum_{\alpha<\gamma<\eta}(-1)^{\gamma+\eta} \psi_i\left(\left[ T_{0i}^{\beta_\gamma}, T_{0i}^{\beta_\eta}\right], T_{0i}^{\beta_1},..., \hat{T}_{0i}^{\beta_\alpha},... \hat{T}_{0i}^{\beta_\gamma},..., \hat{T}_{0i}^{\beta_\eta},..., T_{0i}^{\beta_{r+1}} \right)            ,a_{i\beta_\alpha}^{\delta \eta} \right] e_i^\eta
\end{align*}}}
We continue the computation. Then we have
{\tiny{\begin{align*}
&=\sum_{\xi=1}^n\sum_{\alpha=1}^{r+1}\sum_{\gamma <\alpha}(-1)^{\alpha+1+\gamma+1} \left\{ T_{0i}^{\beta_\alpha}, \left[\psi_i\left(T_{0i}^{\beta_1},..., \hat{T}_{0i}^{\beta_\gamma},..., \hat{T}_{0i}^{\beta_\alpha},..., T_{0i}^{r+1} \right), a_{i\beta_\gamma}^{\delta \xi} \right] e_i^\xi\right\}_G \\
&+ \sum_{\xi=1}^n\sum_{\alpha=1}^{r+1} \sum_{\alpha <\gamma}(-1)^{\alpha+1 + \gamma}  \left\{ T_{0i}^{\beta_\alpha}, \left[\psi_i\left(T_{0i}^{\beta_1},..., \hat{T}_{0i}^{\beta_\alpha},..., \hat{T}_{0i}^{\beta_\gamma},..., T_{0i}^{r+1} \right), a_{i\beta_\gamma}^{\delta \xi} \right] e_i^\xi\right\}_G \\
&- \sum_{\alpha=1}^{r+1}\sum_{\eta, \xi=1}^n \sum_{\gamma<\alpha} (-1)^{\alpha+1+\gamma+1} a_{i\beta_\alpha}^{\delta \eta}\left[ \psi_i\left( T_{0i}^{\beta_1},..., \hat{T}_{0i}^{\beta_\gamma}, ..., \hat{T}_{0i}^{\beta_\alpha},..., T_{0i}^{\beta_{r+1}}\right), a_{i\beta_\gamma}^{\eta \xi} \right] e_i^\xi\\
&- \sum_{\alpha=1}^{r+1}\sum_{\eta, \xi=1}^n \sum_{\alpha <\gamma} (-1)^{\alpha+1+\gamma} a_{i\beta_\alpha}^{\delta \eta}\left[ \psi_i\left( T_{0i}^{\beta_1},..., \hat{T}_{0i}^{\beta_\alpha}, ..., \hat{T}_{0i}^{\beta_\gamma},..., T_{0i}^{\beta_{r+1}}\right), a_{i\beta_\gamma}^{\eta \xi} \right] e_i^\xi \\
&+ \sum_{\alpha <\gamma} \sum_{\eta, \xi=1}^p (-1)^{\alpha+\gamma}g_{0i\beta_\alpha \beta_\gamma}^\eta \left[  \psi_i\left( T_{0i}^1,..., \hat{T}_{0i}^{\beta_\alpha},..., \hat{T}_{0i}^{\beta_\gamma},..., T_{0i}^{\beta_{r+1}}\right), a_{i\eta}^{\delta \xi} \right] e_i^\xi\\
&+\sum_{\alpha <\gamma}\sum_{\eta=1}^p \sum_{\sigma < \alpha} (-1)^{\alpha+\gamma+ \sigma} g_{0i\beta_\alpha\beta_\gamma}^\eta\left[\psi_i\left( T_{0i}^{\eta}, T_{0i}^{\beta_1},... , \hat{T}_{0i}^{\beta_\sigma},..., \hat{T}_{0i}^{\beta_\alpha},..., \hat{T}_{0i}^{\beta_\gamma},..., T_{0i}^{\beta_{r+1}} \right), a_{i\beta_\sigma}^{\delta \xi} \right] \cancel{ e_i^\xi } \\
&+\sum_{\alpha <\gamma}\sum_{\eta=1}^p \sum_{ \alpha<\sigma <\gamma} (-1)^{\alpha+\gamma+ \sigma+1} g_{0i\beta_\alpha\beta_\gamma}^\eta\left[\psi_i\left( T_{0i}^{\eta}, T_{0i}^{\beta_1},... , \hat{T}_{0i}^{\beta_\alpha},..., \hat{T}_{0i}^{\beta_\sigma},..., \hat{T}_{0i}^{\beta_\gamma},..., T_{0i}^{\beta_{r+1}} \right), a_{i\beta_\sigma}^{\delta \xi} \right] \cancel{ e_i^\xi } \\
&+\sum_{\alpha <\gamma}\sum_{\eta=1}^p \sum_{ \alpha<\gamma<\sigma} (-1)^{\alpha+\gamma+ \sigma} g_{0i\beta_\alpha\beta_\gamma}^\eta\left[\psi_i\left( T_{0i}^{\eta}, T_{0i}^{\beta_1},... , \hat{T}_{0i}^{\beta_\alpha},..., \hat{T}_{0i}^{\beta_\gamma},..., \hat{T}_{0i}^{\beta_\sigma},..., T_{0i}^{\beta_{r+1}} \right), a_{i\beta_\sigma}^{\delta \xi} \right] \cancel{ e_i^\xi }\\
&+\sum_{\xi=1}^n\sum_{\alpha=1}^{r+1}(-1)^{\alpha+1}\left[ \sum_{\gamma<\alpha} (-1)^{\gamma+1} \left[ T_{0i}^{\beta_\gamma},\psi_i\left( T_{0i}^{\beta_1},...,\hat{T}_{0i}^{\beta_\gamma},..., \hat{T}_{0i}^{\beta_\alpha},..., T_{0i}^{\beta_{r+1}} \right) \right]       , a_{i\beta_\alpha}^{\delta \xi}  \right] e_i^\xi\\
&+\sum_{\xi=1}^n\sum_{\alpha=1}^{r+1}(-1)^{\alpha+1}\left[ \sum_{\alpha<\gamma} (-1)^{\gamma} \left[ T_{0i}^{\beta_\gamma},\psi_i\left( T_{0i}^{\beta_1},...,\hat{T}_{0i}^{\beta_\alpha},..., \hat{T}_{0i}^{\beta_\gamma},..., T_{0i}^{\beta_{r+1}} \right) \right]       , a_{i\beta_\alpha}^{\delta \xi}  \right] e_i^\xi \\
&+\sum_{\xi=1}^n \sum_{\alpha=1}^{r+1}(-1)^{\alpha+1} \left[  \sum_{\gamma<\eta<\alpha}(-1)^{\gamma+\eta} \psi_i\left(\left[ T_{0i}^{\beta_\gamma}, T_{0i}^{\beta_\eta}\right], T_{0i}^{\beta_1},..., \hat{T}_{0i}^{\beta_\gamma},... \hat{T}_{0i}^{\beta_\eta},..., \hat{T}_{0i}^{\beta_\alpha},..., T_{0i}^{\beta_{r+1}} \right)            , a_{i\beta_\alpha}^{\delta \xi}  \right] \cancel{ e_i^\xi } \\
&+ \sum_{\xi=1}^n \sum_{\alpha=1}^{r+1}(-1)^{\alpha+1} \left[  \sum_{\gamma<\alpha<\eta}(-1)^{\gamma+\eta+1} \psi_i\left(\left[ T_{0i}^{\beta_\gamma}, T_{0i}^{\beta_\eta}\right], T_{0i}^{\beta_1},..., \hat{T}_{0i}^{\beta_\gamma},... \hat{T}_{0i}^{\beta_\alpha},..., \hat{T}_{0i}^{\beta_\eta},..., T_{0i}^{\beta_{r+1}} \right)            , a_{i\beta_\alpha}^{\delta \xi}  \right]  \cancel{ e_i^\xi } \\
&+ \sum_{\xi=1}^n\sum_{\alpha=1}^{r+1}(-1)^{\alpha+1} \left[  \sum_{\alpha<\gamma<\eta}(-1)^{\gamma+\eta} \psi_i\left(\left[ T_{0i}^{\beta_\gamma}, T_{0i}^{\beta_\eta}\right], T_{0i}^{\beta_1},..., \hat{T}_{0i}^{\beta_\alpha},... \hat{T}_{0i}^{\beta_\gamma},..., \hat{T}_{0i}^{\beta_\eta},..., T_{0i}^{\beta_{r+1}} \right)            ,a_{i\beta_\alpha}^{\delta \xi} \right]  \cancel{ e_i^\xi }
\end{align*}}}
We continue the computation. Then we have from $(\ref{iv19})$
{\tiny{\begin{align*}
&=\sum_{\xi=1}^n\sum_{\alpha=1}^{r+1}\sum_{\alpha <\gamma}(-1)^{\alpha+1+\gamma+1} \left\{ T_{0i}^{\beta_\gamma}, \left[\psi_i\left(T_{0i}^{\beta_1},..., \hat{T}_{0i}^{\beta_\alpha},..., \hat{T}_{0i}^{\beta_\gamma},..., T_{0i}^{r+1} \right), a_{i\beta_\alpha}^{\delta \xi} \right] e_i^\xi\right\}_G \\
&+ \sum_{\xi=1}^n\sum_{\alpha=1}^{r+1} \sum_{\gamma <\alpha}(-1)^{\alpha+1 + \gamma}  \left\{ T_{0i}^{\beta_\gamma}, \left[\psi_i\left(T_{0i}^{\beta_1},..., \hat{T}_{0i}^{\beta_\gamma},..., \hat{T}_{0i}^{\beta_\alpha},..., T_{0i}^{r+1} \right), a_{i\beta_\alpha}^{\delta \xi} \right] e_i^\xi\right\}_G \\
&- \sum_{\alpha=1}^{r+1}\sum_{\eta, \xi=1}^n \sum_{\gamma<\alpha} (-1)^{\alpha+1+\gamma+1} a_{i\beta_\alpha}^{\delta \eta}\left[ \psi_i\left( T_{0i}^{\beta_1},..., \hat{T}_{0i}^{\beta_\gamma}, ..., \hat{T}_{0i}^{\beta_\alpha},..., T_{0i}^{\beta_{r+1}}\right), a_{i\beta_\gamma}^{\eta \xi} \right] e_i^\xi\\
&- \sum_{\alpha=1}^{r+1}\sum_{\eta, \xi=1}^n \sum_{\alpha <\gamma} (-1)^{\alpha+1+\gamma} a_{i\beta_\alpha}^{\delta \eta}\left[ \psi_i\left( T_{0i}^{\beta_1},..., \hat{T}_{0i}^{\beta_\alpha}, ..., \hat{T}_{0i}^{\beta_\gamma},..., T_{0i}^{\beta_{r+1}}\right), a_{i\beta_\gamma}^{\eta \xi} \right] e_i^\xi \\
&+ \sum_{\alpha <\gamma} \sum_{\eta, \xi=1}^p (-1)^{\alpha+\gamma}g_{0i\beta_\alpha \beta_\gamma}^\eta \left[  \psi_i\left( T_{0i}^1,..., \hat{T}_{0i}^{\beta_\alpha},..., \hat{T}_{0i}^{\beta_\gamma},..., T_{0i}^{\beta_{r+1}}\right), a_{i\eta}^{\delta \xi} \right] e_i^\xi\\
&+\sum_{\xi=1}^n\sum_{\alpha=1}^{r+1}(-1)^{\alpha+1}\left[ \sum_{\gamma<\alpha} (-1)^{\gamma+1} \left[ T_{0i}^{\beta_\gamma},\psi_i\left( T_{0i}^{\beta_1},...,\hat{T}_{0i}^{\beta_\gamma},..., \hat{T}_{0i}^{\beta_\alpha},..., T_{0i}^{\beta_{r+1}} \right) \right]       , a_{i\beta_\alpha}^{\delta \xi}  \right] e_i^\xi\\
&+\sum_{\xi=1}^n\sum_{\alpha=1}^{r+1}(-1)^{\alpha+1}\left[ \sum_{\alpha<\gamma} (-1)^{\gamma} \left[ T_{0i}^{\beta_\gamma},\psi_i\left( T_{0i}^{\beta_1},...,\hat{T}_{0i}^{\beta_\alpha},..., \hat{T}_{0i}^{\beta_\gamma},..., T_{0i}^{\beta_{r+1}} \right) \right]       , a_{i\beta_\alpha}^{\delta \xi}  \right] e_i^\xi\\
&= - \sum_{\xi=1}^n \sum_{\alpha<\gamma} (-1)^{\alpha+\gamma+1}\left[  \psi_i\left( T_{0i}^{\beta_1},..., \hat{T}_{0i}^{\beta_\alpha},..., \hat{T}_{0i}^{\beta_\gamma}, ..., T_{0i}^{\beta_{r+1}} \right), \left[ T_{0i}^{\beta_\gamma}, a_{i\beta_\alpha}^{\delta \xi}\right] \right] e_i^\xi\\
&- \sum_{\xi=1}^n \sum_{\gamma<\alpha} (-1)^{\alpha+\gamma+2}\left[  \psi_i\left( T_{0i}^{\beta_1},..., \hat{T}_{0i}^{\beta_\gamma},..., \hat{T}_{0i}^{\beta_\alpha}, ..., T_{0i}^{\beta_{r+1}} \right), \left[ T_{0i}^{\beta_\gamma}, a_{i\beta_\alpha}^{\delta \xi}\right] \right] e_i^\xi \\
&+\sum_{\xi,\sigma=1}^n\sum_{\alpha=1}^{r+1}\sum_{\alpha <\gamma}(-1)^{\alpha+1+\gamma+1}  \left[\psi_i\left(T_{0i}^{\beta_1},..., \hat{T}_{0i}^{\beta_\alpha},..., \hat{T}_{0i}^{\beta_\gamma},..., T_{0i}^{r+1} \right), a_{i\beta_\alpha}^{\delta \xi} \right] a_{i\beta_\gamma}^{\xi \sigma} e_i^\sigma \\
&+ \sum_{\xi,\sigma=1}^n\sum_{\alpha=1}^{r+1} \sum_{\gamma <\alpha}(-1)^{\alpha+1 + \gamma}   \left[\psi_i\left(T_{0i}^{\beta_1},..., \hat{T}_{0i}^{\beta_\gamma},..., \hat{T}_{0i}^{\beta_\alpha},..., T_{0i}^{r+1} \right), a_{i\beta_\alpha}^{\delta \xi} \right] a_{i\beta_\gamma}^{\xi \sigma} e_i^\xi\\
&- \sum_{\alpha=1}^{r+1}\sum_{\eta, \xi=1}^n \sum_{\gamma<\alpha} (-1)^{\alpha+1+\gamma+1} a_{i\beta_\alpha}^{\delta \eta}\left[ \psi_i\left( T_{0i}^{\beta_1},..., \hat{T}_{0i}^{\beta_\gamma}, ..., \hat{T}_{0i}^{\beta_\alpha},..., T_{0i}^{\beta_{r+1}}\right), a_{i\beta_\gamma}^{\eta \xi} \right] e_i^\xi\\
&- \sum_{\alpha=1}^{r+1}\sum_{\eta, \xi=1}^n \sum_{\alpha <\gamma} (-1)^{\alpha+1+\gamma} a_{i\beta_\alpha}^{\delta \eta}\left[ \psi_i\left( T_{0i}^{\beta_1},..., \hat{T}_{0i}^{\beta_\alpha}, ..., \hat{T}_{0i}^{\beta_\gamma},..., T_{0i}^{\beta_{r+1}}\right), a_{i\beta_\gamma}^{\eta \xi} \right] e_i^\xi \\
&+ \sum_{\xi=1}^n \sum_{\alpha <\gamma} \sum_{\eta=1}^p (-1)^{\alpha+\gamma} \left[  \psi_i\left( T_{0i}^1,..., \hat{T}_{0i}^{\beta_\alpha},..., \hat{T}_{0i}^{\beta_\gamma},..., T_{0i}^{\beta_{r+1}}\right), g_{0i\beta_\alpha \beta_\gamma}^\eta a_{i\eta}^{\delta \xi} \right] e_i^\xi\\
&- \sum_{\xi=1}^n \sum_{\alpha <\gamma} \sum_{\eta=1}^p (-1)^{\alpha+\gamma} \left[  \psi_i\left( T_{0i}^1,..., \hat{T}_{0i}^{\beta_\alpha},..., \hat{T}_{0i}^{\beta_\gamma},..., T_{0i}^{\beta_{r+1}}\right), g_{0i\beta_\alpha \beta_\gamma}^\eta  \right] \left\{ T_{0i}^\eta, e_i^\delta\right\}_G \\
& = - \sum_{\xi=1}^n \sum_{\alpha <\gamma} \sum_{\eta=1}^p (-1)^{\alpha+\gamma} \left[  \psi_i\left( T_{0i}^1,..., \hat{T}_{0i}^{\beta_\alpha},..., \hat{T}_{0i}^{\beta_\gamma},..., T_{0i}^{\beta_{r+1}}\right), g_{0i\beta_\alpha \beta_\gamma}^\eta  \right] \left\{ T_{0i}^\eta, e_i^\delta\right\}_G
\end{align*}}}
This proves $d_G^r \circ d_G^{r-1}=0$ for $r >1$. By using the complex of sheaves $\mathcal{E}_G^\bullet$, we study simultaneous deformations of a foliated nonsingular variety $\left( X, T_{\mathcal{F}_0} \right)$ with $T_{\mathcal{F}_0}$ locally free and a foliated vector bundle $\left( G, \nabla_G \right)$ on $\left( X, T_{\mathcal{F}_0} \right)$.

\begin{definition}
Let $\left( X, T_{\mathcal{F}_0}, G, \nabla_G \right)$ be a pair of a foliated nonsingular variety $\left( X, T_{\mathcal{F}_0} \right)$ with $T_{\mathcal{F}_0}$ locally free and a foliated vector bundle $\left( G, \nabla_G \right)$ on $\left(X, T_{\mathcal{F}_0} \right)$. An infinitesimal $($simultaneous$)$ deformation of $\left( X, T_{\mathcal{F}_0}, G, \nabla_G \right)$ over $A\in \bold{Art}$ consists of a pair $\left( \mathcal{X}, T_\mathcal{F}, \mathscr{G}, \nabla_\mathscr{G} \right)$, where
\begin{center}
$\xi:\begin{CD}
\left( X, T_{\mathcal{F}_0} \right) @>>> \left( \mathcal{X}, T_\mathcal{F} \right) \\
@VVV @VV\pi V\\
\textnormal{Spec}(k) @>>> \textnormal{Spec}(A)
\end{CD}$
\end{center}
is an infinitesimal $($flat$)$ foliated deformation of $\left( X, T_{\mathcal{F}_0} \right)$ over $A$ in the sense of \textnormal{Part II}, and $\left(\mathscr{G}, \nabla_\mathscr{G} \right)$ is a $T_\mathcal{F}$-vector bundle on $\left(\mathcal{X}, T_\mathcal{F} \right)$ such that $\left(G, \nabla_G \right)= \left( \mathscr{G}, \nabla_\mathscr{G} \right)|_{\left( X, T_{\mathcal{F}_0} \right)}$. In the case $A=k[\epsilon]$, we speak of a first-order simultaneous deformation of $\left( X, T_{\mathcal{F}_0}, G, \nabla_G \right)$. Two infinitesimal deformations $\left( \mathcal{X}, T_\mathcal{F}, \mathscr{G}, \nabla_\mathscr{G} \right)$ and $\left( \mathcal{X}' , T_{\mathcal{F}'}, \mathscr{G}' , \nabla_{\mathscr{G}'} \right)$ of $\left( X, T_{\mathcal{F}_0}, G, \nabla_G \right)$ over $A$ are isomorphic if there is an isomorphism of foliated deformations $f:\left( \mathcal{X}, T_\mathcal{F} \right)\to \left( \mathcal{X}' , T_{\mathcal{F}'} \right)$ over $A$ inducing the identity on $\left( X, T_{\mathcal{F}_0} \right)$ and an isomorphism $\left( \mathscr{G}, \nabla_\mathscr{G} \right)\cong \left( f^* \mathscr{G}' , f^*\nabla_{\mathscr{G}'} \right)$ inducing the identity on $\left( G, \nabla_G \right)$. Then we can define a functor of Artin rings
\begin{align*}
\textnormal{FDef}_{\left( X, T_{\mathcal{F}_0}, G, \nabla_G \right)} : \bold{Art} &\to \textnormal{(Sets)} \\
A &\mapsto \left\{ \textnormal{infinitesimal deformations of $\left( X, T_{\mathcal{F}_0}, G, \nabla_G \right)$ } \right\}/\textnormal{isomorphisms}
\end{align*}
\end{definition}

\begin{theorem} \label{ts1}
Let $\left( X, T_{\mathcal{F}_0}, G, \nabla_G \right)$ be a pair of a foliated nonsingular variety $\left( X, T_{\mathcal{F}_0} \right)$ with $T_{\mathcal{F}_0}$ locally free and a foliated vector bundle $\left( G, \nabla_G \right)$ on $\left(X, T_{\mathcal{F}_0} \right)$. Then
\begin{enumerate}
\item There is a canonical isomorphism
\begin{align*}
\textnormal{FDef}_{\left( X, T_{\mathcal{F}_0}, G, \nabla_G \right)} \cong \mathbb{H}^1\left( X, \mathcal{E}_G^\bullet \right)
\end{align*}
\item Let $A\in \bold{Art}$ and $\eta=\left( \mathcal{X}, T_\mathcal{F}, \mathscr{G}, \nabla_{\mathscr{G}} \right)$ be an infinitesimal deformation of $\left( X, T_{\mathcal{F}_0}, G, \nabla_G \right)$ over $A$. Then, to every small extension $0 \to (t) \to \tilde{A} \to A \to 0$, we can associate an element $o_\eta(e) \in \mathbb{H}^2\left( X, \mathcal{E}_G^\bullet \right)$ called the obstruction lifting of $\eta$ to $\tilde{A}$, which is $0$ if and only if a lifting of $\eta$ exists.
\end{enumerate}

\end{theorem}

\begin{proof}
Given a first-order simultaneous deformation $\left( \mathcal{X}, T_\mathcal{F}, \mathscr{G}, \nabla_{\mathscr{G}} \right)$ of $\left( X, T_{\mathcal{F}_0}, G, \nabla_G \right)$ over $k[\epsilon]$, we choose an affine open covering $\mathcal{U}=\left\{ U_i \right\}$ of $X$ such that $\Gamma\left( U_i, T_{\mathcal{F}_0}\right)$ is generated by $T_{0i}^1,..., T_{0i}^p\in \Gamma\left(U_i, T_X \right)$ with $T_{0i}^\alpha= \sum_{\beta=1}^p r_{0ij}^{\alpha\beta} T_{0j}^\beta$ for some $r_{0ij}^{\alpha\beta}\in \Gamma\left( U_{ij}, \mathcal{O}_X \right),\alpha=1,...,p$ and $\left[ T_{0i}^\alpha , T_{0i}^\beta \right]=\sum_{\gamma=1}^p g_{0i\alpha\beta}^\gamma T_{0i}^\gamma$ for some $g_{0i\alpha\beta}^\gamma \in \Gamma\left( U_i, \mathcal{O}_X \right), \alpha,\beta=1,...,p$, and $\left(G, \nabla_G \right)$ is given as in Remark \ref{v1} with respect to $\mathcal{U}= \left\{ U_i \right\}$ and we set $\left\{ T_{0i}^\alpha, e_i^\gamma \right\}_G=\sum_{\eta=1}^n R_{i\alpha \gamma}^\eta e_i^\eta$ for $R_{i\alpha \gamma}^\eta\in \Gamma\left(U_i, \mathcal{O}_X \right)$. We have $\mathcal{X}|_{U_i}\cong U_i \times \textnormal{Spec}\left( k[\epsilon] \right)$ is trivial for all $i$ with the induced foliation $T_{\mathcal{F}_i}$ on $U_i\times \textnormal{Spec}\left( k[\epsilon] \right)$, and $\Gamma\left( U_i, T_{\mathcal{F}_i} \right)$ is generated by $T_i^\alpha=T_{0i}^\alpha+ \epsilon T_i'^\alpha,\alpha=1,...,p$, where $T_i'^\alpha\in \Gamma\left( U_i, T_X \right)$, and $\left[ T_{0i}^\alpha + \epsilon T_i'^\alpha, T_{0i}^\beta + \epsilon T_i'^\beta \right]= \sum_{\gamma=1}^p \left( g_{0i\alpha\beta}^\gamma + \epsilon c_{i\alpha\beta}^\gamma \right)\left( T_{0i}^\gamma + \epsilon T_i'^\gamma \right)$ for some $c_{i\alpha\beta}^\gamma \in \Gamma\left( U_i, \mathcal{O}_X \right)$. For all $i$, we have a foliated isomorphism
\begin{align*}
\theta_i: \left(U_i\times \textnormal{Spec}\left(k[\epsilon]\right), T_{\mathcal{F}_i}\right)\to \left(\mathcal{X}|_{U_i}, T_\mathcal{F}|_{U_i} \right)
\end{align*}
Then for each $i,j,\theta_{ij}:=\theta_j^{-1}\theta_i:\left(U_{ij}\times \textnormal{Spec}(k[\epsilon]), T_{\mathcal{F}_i}\right)\to \left(U_{ij}\times \textnormal{Spec}\left(k[\epsilon]\right), T_{\mathcal{F}_j}\right)$ is a foliated isomorphism inducing the identity on $\left(U_{ij}, T_{\mathcal{F}_0}\right)$ by modulo $\epsilon$. Then $\theta_{ij}$ correspondes to $\textnormal{Id}+\epsilon p_{ij}:\left(\Gamma\left(U_{ij}, \mathcal{O}_X \right)\otimes k[\epsilon], T_{\mathcal{F}_j} \right)\to \left(\Gamma\left( U_{ij}, \mathcal{O}_X \right)\otimes k[\epsilon], T_{\mathcal{F}_i} \right)$ for some $p_{ij}\in \Gamma\left( U_{ij}, T_X\right)$ such that
\begin{align}\label{a1}
\theta_{ji}^*\left( T_{0i}^\alpha + \epsilon T_i'^\alpha  \right)=T_{0i}^\alpha + \epsilon T_{i}'^\alpha - \epsilon \left[ p_{ij},  T_{0i}^\alpha \right] = \sum_{\beta=1}^p \left( r_{0ij}^{\alpha\beta} + \epsilon b_{ij}^{\alpha\beta}  \right)\left( T_{0j}^\beta + \epsilon T_j'^\beta \right)
\end{align}
for some $b_{ij}^{\alpha\beta}\in \Gamma\left( U_{ij}, \mathcal{O}_X \right)$. Then $(\ref{at18})$ implies that 
\begin{align}
T_i'^\alpha -\left[ p_{ij}, T_{0i}^\alpha \right]=\sum_{\beta=1}^p r_{0ij}^{\alpha\beta} T_j'^\beta + \sum_{\beta=1}^p b_{ij}^{\alpha\beta} T_{0j}^\beta
\end{align}
We define an element $T_i' \in \Gamma\left( U_i, \mathscr{H}om_{\mathcal{O}_X}\left( T_{\mathcal{F}_0}, T_X \right) \right)$ by
\begin{align*}
T_i' : \Gamma\left( U_i, T_{\mathcal{F}_0} \right) &\to \Gamma\left( U_i, T_X \right)\\
 T_{0i}^\alpha &\mapsto T_i'^\alpha
\end{align*}
and linearly extends to $\Gamma\left( U_i, T_{\mathcal{F}_0} \right)$. On the other hand,$\Gamma\left(U_i, \mathscr{G}\right)\cong \Gamma\left(U_i, G\right)\otimes k[\epsilon]$ for each $i$ and let $c_{ji}:\Gamma\left(U_{ij}, G\right)\otimes k[\epsilon]\subset \Gamma\left(U_i, G\right)\otimes k[\epsilon] \to \Gamma\left(U_{ij}, G\right)\otimes k[\epsilon] \subset \Gamma\left(U_j,G\right)\otimes k[\epsilon]$ be the transition maps on $U_{ij}$. Then we have $c_{ji}\left(e_i^\alpha\right)=\sum_{\beta=1}^n \left(G_{ij}^{\alpha\beta}+\epsilon G_{ij}'^{\alpha\beta} \right)e_j^\beta$ for some $G_{ij}'^{\alpha\beta}\in \Gamma\left(  U_{ij}, \mathcal{O}_X \right),\alpha=1,...,q$. We define
\begin{align*}
G_{ij}':\Gamma\left(U_{ij}, G \right) &\to  \Gamma\left(U_{ij}, G \right)\\
                                        e_i^\alpha & \mapsto  \sum_{\beta=1}^n G_{ij}'^{\alpha\beta} e_j^\beta
\end{align*}
and we have $\left\{T_i^\alpha+\epsilon T_i'^\alpha, e_i^\gamma \right\}_\mathscr{G}= \sum_{\eta=1}^n \left(R_{i\alpha\gamma}^{\eta }+\epsilon W_{i\alpha\gamma}^\eta\right) e_i^\eta$ for some $W_{i\alpha\gamma}^\eta\in \Gamma\left( U_i, \mathcal{O}_X \right),\alpha=1,...,p,\gamma=1,...,q$. We define an element $W_i\in \Gamma\left( U_i, \mathscr{H}om_{\mathcal{O}_X}\left( T_{\mathcal{F}_0}, \mathscr{H}om_{\mathcal{O}_X}\left(G, G \right) \right) \right)$ by
\begin{align*}
W_i:\Gamma\left(U_i, T_{\mathcal{F}_0}\right)&\to \Gamma\left(U_i, \mathscr{H}om_{\mathcal{O}_X}(G, G)\right)\\
                     T_{0i}^{\alpha} &\mapsto \left(e_i^\gamma \mapsto \sum_{\beta=1}^n W_{i\alpha\gamma}^\beta e_i^\beta  \right)
\end{align*}
and linearly extends to $\Gamma\left( U_i, T_{\mathcal{F}_0}  \right)$. We consider $\left( G_{ij}', -p_{ij}\right)\in \left( \mathscr{H}om_{\mathcal{O}_X}\left(G, G \right)|_{U_i} \bigoplus T_X|_{U_i} \right)|_{U_{ij}}$. We claim that $\left\{\left(G_{ij}', - p_{ij} \right) \right\} \in C^1\left( \mathcal{U}, \mathcal{E}_G \right)$. First we note that
\begin{align*}
e_i^\alpha&= c_{ij}c_{ji}\left( e_i^\alpha \right) = c_{ij}\left(\sum_{\beta=1}^n \left( G_{ij}^{\alpha\beta} +  G_{ij}'^{\alpha\beta}\right) e_j^\beta \right) = \sum_{\beta,\gamma=1}^n \left(\textnormal{Id}+ \epsilon p_{ij} \right)\left( G_{ij}^{\alpha\beta} + \epsilon G_{ij}'^{\alpha\beta} \right)\cdot \left( G_{ji}^{\beta \gamma} + \epsilon G_{ji}'^{\beta \gamma} \right) e_i^\gamma \\
&=\sum_{\beta, \gamma=1}^n \left( G_{ij}^{\alpha\beta} + \epsilon G_{ij}'^{\alpha\beta} + \epsilon \left[ p_{ij}, G_{ij}^{\alpha\beta} \right] \right)\left( G_{ji}^{\beta \gamma} + \epsilon G_{ji}'^{\beta \gamma}  \right) e_i^\gamma = e_i^\alpha + \epsilon \sum_{\gamma=1}^n \left( \sum_{\beta =1}^n G_{ij}^{\alpha\beta} G_{ji}'^{\beta \gamma} +G_{ij}'^{\alpha\beta} G_{ji}^{\beta \gamma}+ \left[ p_{ij}, G_{ij}^{\alpha\beta} \right] G_{ji}^{\beta \gamma}   \right) e_i^\gamma \\
&\Longrightarrow  \sum_{\beta =1}^n G_{ij}^{\alpha\beta} G_{ji}'^{\beta \gamma} +G_{ij}'^{\alpha\beta} G_{ji}^{\beta \gamma}+ \left[ p_{ij}, G_{ij}^{\alpha\beta} \right] G_{ji}^{\beta \gamma} = 0 
\end{align*}
On the other hand, we note that $\left(G_{ij}', -p_{ij}\right)$ on $U_i$ is transformed on $U_j$ into $\left( G_{ij}'', -p_{ij} \right)$ such that
\begin{align*}
G_{ij}''\left( e_i^\alpha \right) = G_{ij}'\left(e_i^\alpha \right) + \sum_{\beta=1}^n \left[ p_{ij}, G_{ij}^{\alpha\beta} \right] e_j^\beta= \sum_{\beta=1}^n \left(G_{ij}'^{\alpha\beta} + \left[ p_{ij}, G_{ij}^{\alpha\beta} \right] \right) e_j^\beta = - \sum_{\beta, \gamma=1}^n G_{ij}^{\alpha\beta} G_{ji}'^{\beta \gamma} e_i^\gamma = - G_{ji}'\left( e_i^\alpha \right)
\end{align*}
Hence we have $\left\{\left(G_{ij}', -p_{ij} \right) \right\}\in C^1\left(\mathcal{U}, \mathcal{E}_G \right)$. On the other hand, $\left( W_i ,- T_i'\right)\in \Gamma\left( U_i, \mathcal{E}_G^1 \right)$ and let $\overline{\left( -W_i, T_i' \right)}$ be the image of $\left(-W_i, T_i' \right)$ in $\Gamma\left( U_i, \frac{\mathcal{E}_G^1}{\mathcal{G}_G^1 } \right)$. Then we claim that $\left( \left\{ \overline{\left( - W_i,  T_i' \right) } \right\}, \left\{ \left( -G_{ij}',  p_{ij} \right) \right\} \right)\in C^0\left( \mathcal{U}, \frac{\mathcal{E}_G^1}{\mathcal{G}_G^1} \right)\bigoplus C^1\left(\mathcal{U}, \mathcal{E}_G \right)$ defines a $1$-cocycle in the following \v Cech resolution of $\mathcal{E}_G^\bullet$:
\begin{center}
$\begin{CD}
\cdots \\
@Ad_G^2 AA \\
C^0\left(\mathcal{U}, \frac{\mathcal{E}_G^2}{\mathcal{G}_G^2} \right) @>-\delta>> \cdots\\
@Ad_G^1AA @Ad_G^1AA \\
C^0\left( \mathcal{U}, \frac{\mathcal{E}_G^1}{\mathcal{G}_G^1} \right) @>\delta>> C^1\left( \mathcal{U}, \frac{\mathcal{E}_G^1}{\mathcal{E}_G^1} \right) @>-\delta>> \cdots\\
@Ad_G^0AA @Ad_G^0 AA @Ad_G^0AA \\
C^0\left(\mathcal{U}, \mathcal{E}_G\right) @>-\delta>> C^1\left(\mathcal{U}, \mathcal{E}_G \right) @>\delta>> C^2\left(\mathcal{U}, \mathcal{E}_G \right) @>-\delta>> \cdots
\end{CD}$
\end{center}
First we show that $\delta\left( \left\{ -G_{ij}',  p_{ij} \right\} \right)=0$. In fact, 
{\small{\begin{align*}
e_i^\alpha&=c_{ik}c_{kj}c_{ji}\left(e_i^\alpha\right)=c_{ik}c_{kj}\left(\sum_{\beta=1}^n \left(G_{ij}^{\alpha\beta}+\epsilon G_{ij}'^{\alpha\beta} \right)e_j^\beta \right) = c_{ik}\left(\sum_{\beta,\gamma=1}^n \left(\left(\textnormal{Id}+\epsilon p_{kj}\right)\left(G_{ij}^{\alpha\beta}+\epsilon G_{ij}'^{\alpha\beta}\right)\right) \left(G_{jk}^{\beta\gamma}+\epsilon G_{jk}'^{\beta\gamma} \right)e_k^\gamma \right)\\
               &= \sum_{\beta, \gamma=1}^n c_{ik}\left( \left(  G_{ij}^{\alpha\beta}+ \epsilon G_{ij}'^{\alpha\beta} +\epsilon \left[ p_{kj} , G_{ij}^{\alpha\beta} \right] \right)\left( G_{jk}^{\beta\gamma}+\epsilon G_{jk}'^{\beta\gamma} \right) e_k^\gamma\right)\\
               &=\sum_{\beta,\gamma=1}^n c_{ik}\left( \left(G_{ij}^{\alpha\beta} G_{jk}^{\beta\gamma} + \epsilon G_{ij}^{\alpha\beta} G_{jk}'^{\beta\gamma } +\epsilon G_{ij}'^{\alpha\beta} G_{jk}^{\beta\gamma}  +\epsilon \left[ p_{kj}, G_{ij}^{\alpha\beta} \right] G_{jk}^{\beta\gamma}    \right) e_k^\gamma \right) \\
               &=\sum_{\beta,\gamma, \eta=1}^n \left(\left(\textnormal{Id}+\epsilon p_{ik} \right) \left(  G_{ij}^{\alpha\beta} G_{jk}^{\beta\gamma} + \epsilon G_{ij}^{\alpha\beta} G_{jk}'^{\beta\gamma } +\epsilon G_{ij}'^{\alpha\beta} G_{jk}^{\beta\gamma}  +\epsilon \left[ p_{kj}, G_{ij}^{\alpha\beta} \right] G_{jk}^{\beta\gamma}  \right) \right)\left( G_{ki}^{\gamma\eta}+ \epsilon G_{ki}'^{\gamma\eta} \right) e_i^\eta\\
               &=\sum_{\beta,\gamma, \eta=1}^n \left(  G_{ij}^{\alpha\beta} G_{jk}^{\beta\gamma} + \epsilon G_{ij}^{\alpha\beta} G_{jk}'^{\beta\gamma } +\epsilon G_{ij}'^{\alpha\beta} G_{jk}^{\beta\gamma}  +\epsilon \left[ p_{kj}, G_{ij}^{\alpha\beta} \right] G_{jk}^{\beta\gamma}  +\left[ p_{ik}, G_{ij}^{\alpha\beta} G_{jk}^{\beta\gamma} \right]          \right)\left(G_{ki}^{\gamma\eta}+ \epsilon G_{ki}'^{\gamma\eta} \right) e_i^\eta\\
               &=\sum_{\beta,\gamma, \eta=1}^n \left( G_{ij}^{\alpha\beta} G_{jk}^{\beta\gamma} G_{ki}^{\gamma\eta}+\epsilon G_{ij}^{\alpha\beta} G_{jk}^{\beta\gamma} G_{ki}'^{\gamma\eta}  + \epsilon G_{ij}^{\alpha\beta} G_{jk}'^{\beta\gamma } G_{ki}^{\gamma\eta} +\epsilon G_{ij}'^{\alpha\beta} G_{jk}^{\beta\gamma} G_{ki}^{\gamma\eta} +\epsilon \left[ p_{kj}, G_{ij}^{\alpha\beta} \right] G_{jk}^{\beta\gamma}G_{ki}^{\gamma\eta}  +\left[ p_{ik}, G_{ij}^{\alpha\beta} G_{jk}^{\beta\gamma}  \right]   G_{ki}^{\gamma\eta}     \right) e_i^\eta
\end{align*}}}

Then we have
\begin{align}\label{a4}
\sum_{\gamma=1}^n G_{ik}^{\alpha\gamma} G_{ki}'^{\gamma\eta} +\sum_{\beta,\gamma=1}^n G_{ij}^{\alpha\beta} G_{jk}'^{\beta\gamma} G_{ki}^{\gamma\eta} +\sum_{\beta=1}^n G_{ij}'^{\alpha\beta} G_{ji}^{\beta\eta} + \sum_{\beta=1}^n \left[p_{kj}, G_{ij}^{\alpha\beta}  \right] G_{ji}^{\beta\eta} + \sum_{\gamma=1}^n \left[  p_{ik}, G_{ik}^{\alpha\gamma} \right] G_{ki}^{\gamma\eta}  = 0
\end{align}

We note that $\left(G_{jk}', -p_{jk}\right)$ on $U_{ijk}\subset U_j$ is translated into $\left(G_{jk}'', -p_{jk}\right) $ on $U_{ijk}\subset U_i$ such that
{\small{\begin{align} \label{a2}
G_{jk}'' \left(e_i^\alpha \right)&=G_{jk}' \left(e_i^\alpha \right)+\sum_{\beta=1}^n \left[- p_{jk}, G_{ij}^{\alpha \beta } \right] e_j^\beta = \sum_{\beta=1}^n G_{ij}^{\alpha\beta} G_{jk}'(e_j^\beta) +\sum_{\beta=1}^n \left[- p_{jk}, G_{ij}^{\alpha\beta} \right] e_j^\beta  = \sum_{\beta,\gamma=1}^n G_{ij}^{\alpha\beta} G_{jk}'^{\beta\gamma} e_k^\gamma +\sum_{\beta,\eta=1}^n \left[-p_{jk}, G_{ij}^{\alpha\beta} \right] G_{ji}^{\beta\eta} e_i^\eta \\
                              &= \sum_{\beta,\gamma  ,\eta=1}^n G_{ij}^{\alpha\beta} G_{jk}'^{\beta\gamma} G_{ki}^{\gamma\eta} e_i^\eta + \sum_{\beta,\eta=1}^n \left[ p_{kj}, G_{ij}^{\alpha\beta}   \right] G_{ji}^{\beta\eta } e_i^\eta \notag
\end{align}}}

We note that $(G_{ki}', -p_{ki})$ on $U_{ijk}\subset U_k$ is translated into $( G_{ki}'', -p_{ki})$ on $U_{ijk}\subset U_i$ such that
\begin{align} \label{a3}
G_{ki}''(e_i^\alpha)= G_{ki}'(e_i^\alpha) +\sum_{\beta=1}^n \left[-  p_{ki}, G_{ik}^{\alpha\beta}  \right] e_k^\beta = \sum_{\beta , \eta =1}^n G_{ik}^{\alpha\beta} G_{ki}'^{\beta \eta} e_i^\eta + \sum_{\beta, \eta=1}^n \left[ p_{ik}, G_{ik}^{\alpha\beta} \right] G_{ki}^{\beta\eta} e_i^\eta
\end{align}

Then from $(\ref{a4}),(\ref{a2})$ and $(\ref{a3})$ we have
{\small{\begin{align*}
&\left(G_{ij}'+G_{jk}''+G_{ki}'' \right)\left(e_i^\alpha\right)\\
&= \sum_{\beta, \eta =1}^n G_{ij}'^{\alpha\beta} G_{ji}^{\beta \eta} e_i^\eta +  \sum_{\beta,\gamma  ,\eta=1}^n G_{ij}^{\alpha\beta} G_{jk}'^{\beta\gamma} G_{ki}^{\gamma\eta} e_i^\eta + \sum_{\beta,\eta=1}^n \left[ p_{kj}, G_{ij}^{\alpha\beta}   \right] G_{ji}^{\beta\eta } e_i^\eta + \sum_{\beta , \eta =1}^n G_{ik}^{\alpha\beta} G_{ki}'^{\beta \eta} e_i^\eta + \sum_{\beta, \eta=1}^n \left[ p_{ik}, G_{ik}^{\alpha\beta} \right] G_{ki}^{\beta\eta} e_i^\eta=0
\end{align*}}}
We show that $\delta\left( \left\{ \overline{\left( - W_i, T_i' \right) }\right\} \right) + d_G^0\left( \left\{ \left(- G_{ij}', p_{ij} \right) \right\} \right)=0$. In fact, we note that since $c_{ji}:\Gamma\left( U_i, G \right)\otimes k[\epsilon]\to \Gamma\left( U_j, G \right)\otimes k[\epsilon]$ on $U_{ij}$ is a foliated $\mathcal{O}_\mathcal{X}$-module homomorphism, we have
{\Small{\begin{align}
&c_{ji}\left(\left\{ T_{0i}^\alpha + \epsilon T_i'^\alpha, e_i^\gamma \right\}_\mathscr{G} \right)=\left\{\theta_{ji}^* \left(T_{0i}^\alpha + \epsilon T_i'^\alpha\right), c_{ji}\left( e_i^\gamma  \right)  \right\}_{\mathscr{G}} \notag \\
&\Longrightarrow c_{ji}\left( \sum_{\eta=1}^n \left(R_{i\alpha\gamma}^\eta +\epsilon W_{i\alpha \gamma}^\eta \right) e_i^\eta     \right) = \sum_{\beta=1}^p\sum_{\eta=1}^n \left( r_{0ij}^{\alpha\beta} + \epsilon b_{ij}^{\alpha\beta} \right)\left\{ T_{0j}^\beta + \epsilon T_j'^\beta, \left(G_{ij}^{\gamma \eta} + \epsilon G_{ij}'^{\gamma \eta} \right) e_j^\eta \right\}_\mathscr{G} \notag \\
&\Longrightarrow \sum_{\eta, \delta=1}^n \left(\textnormal{Id} - \epsilon p_{ij} \right)\left( R_{i\alpha \gamma}^\eta + \epsilon W_{i\alpha \gamma}^\eta \right)\cdot \left(G_{ij}^{\eta \delta} + \epsilon G_{ij}'^{\eta \delta} \right)e_j^\delta \notag \\
&\,\,\,\,\,\,\,\,\,\,\,= \sum_{\beta=1}^p\sum_{\delta=1}^n \left( r_{0ij}^{\alpha\beta} + \epsilon b_{ij}^{\alpha\beta} \right)\left[T_{0j}^\beta + \epsilon T_j'^\beta, G_{ij}^{\gamma \delta} + \epsilon G_{ij}'^{\gamma \delta} \right] e_j^\delta + \sum_{\beta=1}^p \sum_{\eta, \delta=1}^n \left(r_{0ij}^{\alpha\beta} + \epsilon b_{ij}^{\alpha\beta} \right)\left( G_{ij}^{\gamma \eta} + \epsilon G_{ij}'^{\gamma \eta} \right)\left(R_{j\beta \eta}^\delta + \epsilon W_{j\beta \eta}^\delta \right) e_j^\delta \notag \\
&\Longrightarrow - \sum_{\eta=1}^n \left[ p_{ij}, R_{i\alpha \gamma}^\eta \right] G_{ij}^{ \eta \delta} + \sum_{\eta=1}^n W_{i\alpha \gamma}^\eta G_{ij}^{\eta \delta} + \sum_{\eta=1}^n R_{i\alpha \gamma}^\eta G_{ij}'^{\eta \delta} \label{a9} \\
&\,\,\,\,\,\,\,\,\,\,\,\,=  \left[ T_{0i}^\alpha ,  G_{ij}'^{\gamma \delta} \right] + \sum_{\beta=1}^p r_{0ij}^{\alpha \beta}\left[ T_j'^\beta, G_{ij}^{\gamma \delta} \right] + \sum_{\beta=1}^p b_{ij}^{\alpha\beta}\left[ T_{0j}^\beta, G_{ij}^{\gamma \delta} \right] + \sum_{\beta=1}^p \sum_{\eta=1}^n r_{0ij}^{\alpha \beta} G_{ij}^{\gamma \eta} W_{j\beta \eta}^\delta + \sum_{\beta=1}^p \sum_{\eta=1}^n r_{0ij}^{\alpha\beta} G_{ij}'^{\gamma \eta} R_{j\beta \eta}^\delta + \sum_{\beta=1}^p \sum_{\eta=1}^n b_{ij}^{\alpha\beta}G_{ij}^{\gamma \eta} R_{j\beta\eta}^\delta \notag
\end{align}}}

We note that $\left( - W_j, T_j'\right)$ on $U_{ij}\subset U_j$ is translated into $\left( -W_j' , T_j'\right)$ on $U_{ij}\subset U_i$ such that
\begin{align*}
-W_j'\left( T_{0i}^\alpha \right)\left (e_i^\gamma \right)= - W_j\left(T_{0i}^\alpha \right)\left( e_i^\gamma \right) - \sum_{\eta=1}^n \left[ T_j'\left(T_{0i}^\alpha \right), G_{ij}^{\gamma \eta} \right] e_j^\eta = - \sum_{\beta=1}^p\sum_{\eta, \delta=1}^n r_{0ij}^{\alpha \beta} W_{j\beta \eta}^\delta G_{ij}^{\gamma \eta} e_j^\delta - \sum_{\beta=1}^p \sum_{\delta=1}^n r_{0ij}^{\alpha\beta}\left[ T_j'^\beta , G_{ij}^{\gamma \delta} \right] e_j^\delta
\end{align*}
Then we have
\begin{align}\label{a11}
\left(- W_j' + W_i \right)\left( T_{0i}^\alpha \right) \left( e_i^\gamma \right)= - \sum_{\beta=1}^p\sum_{\eta, \delta=1}^n r_{0ij}^{\alpha \beta} W_{j\beta \eta}^\delta G_{ij}^{\gamma \eta} e_j^\delta - \sum_{\beta=1}^p \sum_{\delta=1}^n r_{0ij}^{\alpha\beta}\left[ T_j'^\beta , G_{ij}^{\gamma \delta} \right] e_j^\delta + \sum_{\eta, \delta =1}^n W_{i\alpha \gamma}^\eta G_{ij}^{\eta \delta} e_j^\delta
\end{align}
On the other hand, we have
{\small{\begin{align} \label{a10}
&\nabla_{\mathscr{H}om}\left( G_{ij}'\right)\left( T_{0i}^\alpha \right)\left( e_i^\gamma \right)= \left\{T_{0i}^\alpha, G_{ij}' \right\}_{\mathscr{H}om} \left(e_i^\gamma\right) =\left\{ T_{0i}^\alpha, \sum_{\eta=1}^n G_{ij}'^{\gamma \eta} e_j^\eta  \right\}_G - G_{ij}'\left( \left\{ T_{0i}^\alpha, e_i^\gamma \right\}_G  \right)\\
&= \sum_{\eta=1}^q \left[T_{0i}^\alpha , G_{ij}'^{\gamma\eta}\right] e_j^\eta +\sum_{\beta=1}^p \sum_{\delta=1}^n G_{ij}'^{\gamma\eta} r_{0ij}^{\alpha\beta} R_{j\beta \eta}^\delta e_j^\delta - \sum_{\eta=1}^n R_{i\alpha\gamma}^\eta G_{ij}' \left( e_i^\eta\right)=\sum_{\delta=1}^n \left[T_{0i}^\alpha , G_{ij}'^{\gamma\delta }\right] e_j^\delta +\sum_{\beta=1}^p \sum_{\eta, \delta=1}^n G_{ij}'^{\gamma\eta} r_{0ij}^{\alpha\beta} R_{j\beta \eta}^\delta e_j^\delta - \sum_{\eta, \delta =1}^n R_{i\alpha\gamma}^\eta G_{ij}'^{\eta\delta} e_j^\delta \notag
\end{align}}}

Then we have from $(\ref{a9}), (\ref{a11})$ and $(\ref{a10})$
\begin{align*}
&\left(- W_j' , T_j'\right)- \left( - W_i, T_i'\right) +d_G^0\left(- G_{ij}', p_{ij} \right)\\
&=\overline{\left( \left\{ T_{0i}^\alpha \mapsto \left( e_i^\gamma \mapsto \sum_{\delta=1}^n \left(\sum_{\beta=1}^p b_{ij}^{\alpha\beta}\left[ T_{0j}^\beta , G_{ij}^{\gamma \delta} \right]  + \sum_{\beta=1}^p \sum_{\delta=1}^n b_{ij}^{\alpha\beta} G_{ij}^{\gamma \eta} R_{j\beta \eta}^\delta\right) e_j^\delta \right) \right)\right\}, \left\{ T_{0i}^\alpha \mapsto - \sum_{\beta=1}^p b_{ij}^{\alpha\beta} T_{0j}^\beta \right\}} \\
&=\overline{\left( \left\{ T_{0i}^\alpha\mapsto \left(e_i^\gamma \mapsto \sum_{\beta=1}^p b_{ij}^{\alpha\beta} \left\{ T_{0j}^\beta, e_i^\gamma \right\}_G \right) \right\}, \left\{ T_{0i}^\alpha \mapsto - \sum_{\beta=1}^p b_{ij}^{\alpha\beta} T_{0j}^\beta \right\} \right)} = 0 \in \Gamma\left( U_{ij}, \frac{\mathcal{E}_G^1}{\mathcal{G}_G^1 } \right)
\end{align*}
We show that $d_G^1\left(\overline{\left( - W_i, T_i' \right)} \right)=0$. In fact, we note that we have 
{\small{\begin{align}
&\left\{T_{0i}^\alpha+ \epsilon T_i'^\alpha, \left\{T_{0i}^\beta+ \epsilon T_i'^\beta, e_i^\gamma\right\}_\mathscr{G} \right\}_\mathscr{G} =\left\{T_{0i}^\beta+ \epsilon T_{i}'^\beta , \left\{ T_{0i}^\alpha +\epsilon T_{i}'^\alpha, e_i^\gamma \right\}_\mathscr{G} \right\}_\mathscr{G} + \left\{ \left[T_{0i}^\alpha+\epsilon T_i'^\alpha, T_{0i}^\beta+ \epsilon T_i'^\beta \right], e_i^\gamma \right\}_\mathscr{G} \notag \\
&\Longrightarrow \left\{T_{0i}^\alpha + \epsilon T_{i}'^\alpha , \sum_{\eta=1}^n \left(R_{i\beta\gamma}^\eta+\epsilon W_{i\beta\gamma}^\eta  \right) e_i^\eta \right\}_\mathscr{G} =\left\{ T_{0i}^\beta+ \epsilon T_{i}'^\beta , \sum_{\eta=1}^n \left( R_{i\alpha\gamma}^\eta +\epsilon W_{i\alpha\gamma}^\eta \right)e_i^\eta \right\}_\mathscr{G} + \left\{ \left[T_{0i}^\alpha+\epsilon T_{i}'^\alpha , T_{0i}^\beta+\epsilon T_{i}'^\beta  \right], e_i^\gamma   \right\}_\mathscr{G} \notag\\
&\Longrightarrow \sum_{\eta=1}^n \left[T_{0i}^\alpha+\epsilon T_{i}'^\alpha, R_{i\beta\gamma}^\eta+ \epsilon W_{i\beta\gamma}^\eta \right]e_i^\eta +\sum_{\eta, \xi=1}^n \left(R_{i\beta\gamma}^\eta+ \epsilon W_{i\beta\gamma}^\eta \right)\left( R_{i\alpha\eta}^\xi+ \epsilon W_{i\alpha\eta}^\xi \right)e_i^\xi \notag \\
&\,\,\,\,\,\,\,\,\,= \sum_{\eta=1}^n \left[ T_{0i}^\beta+ \epsilon T_{i}'^\beta,  R_{i\alpha\gamma}^\eta+ \epsilon W_{i\alpha\gamma}^\eta  \right] e_i^\eta +\sum_{\eta , \xi =1}^n \left(R_{i\alpha\gamma}^\eta+ \epsilon W_{i\alpha\gamma}^\eta \right)\left( R_{i\beta\eta}^\xi +\epsilon W_{i\beta\eta}^\xi \right)e_i^\xi + \sum_{\eta, \xi=1}^n \left( g_{0i\alpha\beta}^\eta + \epsilon c_{i\alpha\beta}^\eta \right) \left( R_{i\eta \gamma}^\xi+ \epsilon W_{i\eta \gamma}^\xi   \right) e_i^\xi \notag\\
& \Longrightarrow \left[T_{0i}^\alpha, W_{i\beta\gamma}^\xi \right]+ \left[T_{i}'^\alpha , R_{i\beta\gamma}^\xi \right] + \sum_{\eta=1}^n R_{i\beta\gamma}^\eta W_{i\alpha\eta}^\xi +\sum_{\eta=1}^n W_{i\beta\gamma}^\eta R_{i\alpha\eta}^\xi \label{a12}\\
&\,\,\,\,\,\,\,\,\,\,=\left[T_{0i}^\beta, W_{i\alpha\gamma}^\xi \right] + \left[T_{i}'^\beta, R_{i\alpha\gamma}^\xi \right] + \sum_{\eta=1}^n R_{i\alpha\gamma}^\eta W_{i\beta\eta}^\xi +\sum_{\eta=1}^n W_{i\alpha\gamma}^\eta R_{i\beta\eta}^\xi +\sum_{\eta=1}^n g_{0i\alpha\beta}^\eta W_{i\eta\gamma}^\xi + \sum_{\eta=1}^n c_{i\alpha\beta}^\eta R_{i\eta\gamma}^\xi \notag
\end{align}}}
On the other hand, we recall that from $(\ref{b6})$
{\small{\begin{align} \label{a15}
\nabla_{\mathscr{H}om}\left(W_i\right)\left(T_{0i}^\alpha, T_{0i}^\beta\right)\left(e_i^\gamma\right)&=\sum_{\xi=1}^n \left[ T_{0i}^\alpha, W_{i\beta\gamma}^\xi \right] e_i^\xi + \sum_{\eta, \xi=1}^n W_{i\beta\gamma}^\eta R_{i\alpha\eta}^\xi e_i^\xi - \sum_{\eta, \xi=1}^n R_{i\alpha\gamma}^\eta W_{i\beta\eta}^\xi e_i^\xi - \sum_{\xi=1}^n \left[T_{0i}^\beta, W_{i\alpha\gamma}^\xi \right] e_i^\xi \\
& - \sum_{\eta, \xi=1}^n W_{i\alpha\gamma}^\eta R_{i\beta\eta}^\xi e_i^\xi  + \sum_{\eta, \xi=1}^n R_{i\beta\gamma}^\eta W_{i\alpha\eta}^\xi e_i^\xi  - \sum_{\eta, \xi=1}^n g_{0i\alpha\beta}^\eta W_{i\eta \gamma}^\xi e_i^\xi \notag
\end{align}}}
and we have
\begin{align}
Q_{1}^i\left(T_i' \right)\left(T_{0i}^\alpha, T_{0i}^\beta\right)\left(e_i^\gamma \right) & = \sum_{\eta=1}^n  \left[T_i\left(T_{0i}^\beta\right),  R_{i\alpha\gamma}^\eta\right] e_i^\eta - \sum_{\eta=1}^n \left[T_i\left(T_{0i}^\alpha\right), R_{i\beta\gamma}^\eta \right] e_i^\eta =\sum_{\xi=1}^n \left[ T_{i}'^\beta, R_{i\alpha\gamma}^\xi \right]e_i^\xi- \sum_{\xi=1}^n \left[T_i'^\alpha, R_{i\beta\gamma}^\xi \right] e_i^\xi \label{a13}\\
\tilde{D}_1\left( T_i'\right)\left( T_{0i}^\alpha, T_{0i}^\beta \right)&= \left[ T_{0i}^\alpha, T_i'^\beta \right] - \left[ T_{0i}^\beta, T_i'^\alpha \right] - \sum_{\gamma=1}^p g_{0i\alpha\beta}^\gamma T_i'^\gamma = \sum_{\gamma=1}^p c_{i\alpha\beta}^\gamma T_{0i}^\gamma \label{a14}
\end{align}

Then we have from $(\ref{a12}), (\ref{a15}, (\ref{a13})$ and $(\ref{a14})$
\begin{align*}
&d_G^1\left( \overline{\left( - W_i, T_i' \right) } \right)= \overline{ \left( -\nabla_{\mathscr{H}om}\left( W_i \right) + Q_1^i\left(T_i' \right)  , \tilde{D}_1\left(T_i' \right)\right)}\\
&=\overline{\left( \left\{ T_{0i}^\alpha \wedge T_{0i}^\beta \mapsto \left( e_i^\gamma \mapsto   - \sum_{\eta, \xi =1}^n c_{i\alpha\beta}^\eta R_{i\eta \gamma}^\xi e_i^\xi\right) \right\}   , \left\{ T_{0i}^\alpha \wedge T_{0i}^\beta \mapsto \sum_{\eta=1}^p c_{i\alpha \beta}^\eta T_{0i}^\eta \right\}\right)} \\
&= \overline{\left( \left\{ T_{0i}^\alpha \wedge T_{0i}^\beta \mapsto \left( e_i^\gamma \mapsto   - \sum_{\eta =1}^n c_{i\alpha\beta}^\eta \left\{ T_{0i}^\eta, e_i^\gamma \right\}_G \right) \right\}   , \left\{ T_{0i}^\alpha \wedge T_{0i}^\beta \mapsto \sum_{\eta=1}^p c_{i\alpha \beta}^\eta T_{0i}^\eta \right\}\right)} = 0 \in \Gamma\left( U_i, \frac{\mathcal{E}_G^2}{\mathcal{G}_G^2} \right)
\end{align*}
This proves the claim. We show that for two equivalent first-order simultaneous deformations of $\left( X, T_{\mathcal{F}_0}, G, \nabla_G \right)$, the associated $1$-cocycles are equivalent. Let $\left( \mathcal{X}', T_{\mathcal{F}'}, \mathscr{G}', \nabla_{\mathscr{G}'} \right)$ be another deformation of $\left( X, T_{\mathcal{F}_0}, G, \nabla_G \right)$ over $k[\epsilon]$ which induces $\left( \left\{ \overline{\left( - W_i'  , T_i''\right)} \right\}, \left\{ \left( - G_{ij}'', p_{ij}' \right) \right\} \right)\in \mathbb{H}^1\left( X, \mathcal{E}_G^\bullet \right)$ and $\Psi_i:\left( \mathcal{X}, T_\mathcal{F} \right)\to \left( \mathcal{X}, T_{\mathcal{F}'} \right)$ is a foliated isomorphism inducing the identity on $\left(X, T_{\mathcal{F}_0} \right)$ and an isomorphism $\left( \mathscr{G}, \nabla_{\mathscr{G}}\right)\cong \left( \Psi^*\mathscr{G}', \Psi^*\nabla_{\mathscr{G}'}\right)$ inducing the identity on $\left(G, \nabla_G \right)$. We recall from Part II that there is a foliated isomorphism $\alpha_i : \left( U_i\times \textnormal{Spec}\left( k[\epsilon] \right), T_{\mathcal{F}_i} \right)\to \left( U_i \times \textnormal{Spec}\left( k[\epsilon] \right), T_{\mathcal{F}_i'}\right)$ which corresponds to $\textnormal{Id}+\epsilon a_i:\left( \Gamma\left( U_i, \mathcal{O}_X \right)\otimes k[\epsilon], T_{\mathcal{F}_i'}\right)\to \left( \Gamma\left( U_i, \mathcal{O}_X\right)\otimes k[\epsilon], T_{\mathcal{F}_i}\right)$, so that we have $\left[ a_i, T_{0i}^\alpha \right]= T_i'^\alpha - T_i''^\alpha- \sum_{\beta=1}^p b_i^{\alpha\beta} T_{0i}^\beta$ for some $b_i^{\alpha\beta}\in \Gamma\left( U_i, \mathcal{O}_X \right)$, and $\theta_i' \alpha_i= \Psi|_{U_i}\theta_i$, so that $a_i- a_j= p_{ij}- p_{ij}'$. On the other hand, since $\mathscr{G} \cong \Psi^* \mathscr{G}'$ is an isomorphism inducing the identity on $G$, there exists a $\Gamma\left( U_i, \mathcal{O}_X\right)\otimes k[\epsilon]$- linear $B_i: \Gamma\left( U_i, G \right)\otimes k[\epsilon] \to \Gamma\left( U_i, G \right)\otimes k[\epsilon]$ such that $B_i\left(\Psi^* e_i^\alpha \right) = \sum_{\beta=1}^n \left(\delta_\alpha^\beta + \epsilon B_i'^{\alpha\beta}  \right) e_i^\beta$ for some $B_i'^{\alpha\beta}\in \Gamma\left(U_i, \mathcal{O}_X \right)$ and the following diagram commutes
\begin{center}
$\begin{CD}
\Gamma\left( U_i, G\right)\otimes k[\epsilon] @> B_i >> \Gamma\left( U_i, G\right)\otimes k[\epsilon]\\
@V\Psi^*c_{ji}' \left(\Psi^{-1}\right)^*VV @VVc_{ji}V\\
\Gamma\left( U_j, G\right) \otimes k[\epsilon] @>B_j>> \Gamma\left( U_i, G \right) \otimes k[\epsilon]
\end{CD}$
\end{center}
where $\Psi^* c_{ji}'(e_i)= \sum_{\beta=1}^n \left( \textnormal{Id}+\epsilon a_j \right)\left( G_{ij}^{\alpha\beta} + \epsilon G_{ij}''^{\alpha\beta}\right)\Psi^* e_j^\beta=\sum_{\beta=1}^n \left( G_{ij}^{\alpha\beta}+ \epsilon \left[ a_j, G_{ij}^{\alpha\beta}\right]+ \epsilon G_{ij}''^{\alpha\beta} \right) \Psi^* e_j^\beta$. This implies that
\begin{align}
&B_j\circ \Psi^*c_{ji}'\left(e_i^\alpha \right)= c_{ji}\circ B_i\left(\Psi^* e_i^\alpha \right) \notag \\
&\Longrightarrow B_j\left( \sum_{\beta=1}^n \left( G_{ij}^{\alpha\beta}+ \epsilon \left[ a_j, G_{ij}^{\alpha\beta}\right] + \epsilon G_{ij}''^{\alpha\beta}\right) \Psi^* e_j^\beta\right)= c_{ji}\left( \sum_{\beta=1}^n \left(  \delta_\alpha^\beta + \epsilon B_i'^{\alpha\beta} \right) e_i^\beta  \right) \notag \\
&\Longrightarrow \sum_{\beta,\gamma=1}^n \left( G_{ij}^{\alpha\beta} + \epsilon \left[ a_j, G_{ij}^{\alpha\beta} \right] + \epsilon G_{ij}''^{\alpha\beta} \right)\left(\delta_\beta^\gamma + \epsilon B_j'^{\beta \gamma} \right)e_j^\gamma=\sum_{\beta, \gamma=1}^n \left(\textnormal{Id}- \epsilon p_{ij} \right)\left(\delta_\alpha^\beta+ \epsilon B_i'^{\alpha\beta} \right)\cdot \left( G_{ij}^{\beta \gamma} + \epsilon G_{ij}'^{\beta\gamma} \right) e_j^\gamma \notag \\
&\Longrightarrow \left[ a_j, G_{ij}^{\alpha \gamma}\right] + G_{ij}''^{\alpha\gamma} + \sum_{\beta=1}^n G_{ij}^{\alpha\beta} B_j'^{\beta \gamma}= \sum_{\beta=1}^n B_i'^{\alpha\beta} G_{ij}^{\beta \gamma} + G_{ij}'^{\alpha \gamma} \label{a6}
\end{align}
On the other hand, $B_i$ is a foliated $\mathcal{O}_{\mathcal{X}}$-homomorphism between $\left( \Psi^* \mathscr{G}', \Psi^* \nabla_{\mathscr{G}'} \right)$ and $\left( \mathscr{G}, \nabla_{\mathscr{G}} \right)$ on $\left( \mathcal{X}, T_\mathcal{F} \right)$, we have (here we set $\left(\alpha_i^{-1}\right)^* e_i^\gamma= e_i^\gamma + \epsilon \sum_{\delta=1}^n s_{i\gamma}^\delta e_i^\delta$ for some $s_{i\gamma}^\delta\in \Gamma\left( U_i, \mathcal{O}_X \right)$)
{\Small{\begin{align}
&B_i\left( \left\{T_i^\alpha,  \Psi^* e_i^\gamma   \right\}_{\Psi^* \mathscr{G}'}    \right)= \left\{ T_i^\alpha, B_i\left(\Psi^* e_i^\gamma \right) \right\}_{\mathscr{G}} \notag \\
&\Longrightarrow B_i\left( \alpha_i^* \left\{ \left( \alpha_i^{-1}\right)^*\left(T_i^\alpha \right)    ,  e_i^\gamma \right\}_{\mathscr{G}'}  \right) = \left\{ T_{0i}^\alpha + \epsilon T_{0i}'^\alpha , e_i^\gamma + \epsilon \sum_{\eta=1}^n B_i'^{\gamma\eta} e_i^\eta \right\}_{\mathscr{G}} \notag \\
&\Longrightarrow B_i\left( \alpha_i^*\left\{\sum_{\beta=1}^p \left(\delta_\alpha^\beta + \epsilon b_i^{\alpha\beta} \right)\left( T_{0i}^\beta + \epsilon T_i''^\beta \right), e_i^\gamma   \right\}_{\mathscr{G}'}   \right) = \sum_{\eta=1}^n \left( R_{i\alpha \gamma}^\eta + \epsilon W_{i\alpha \gamma}^\eta \right) e_i^\eta + \epsilon \sum_{\eta=1}^n \left[ T_{0i}^\alpha, B_i'^{\gamma \eta }\right] e_i^\eta + \epsilon \sum_{\eta, \delta=1}^n B_i'^{\gamma \delta} R_{i\alpha \delta}^\eta e_i^\eta \notag \\
&\Longrightarrow B_i\left(\alpha_i^*\left(\sum_{\beta=1}^p \sum_{\eta=1}^n \left(\delta_\alpha^\beta + \epsilon b_i^{\alpha\beta} \right) \left( R_{i\beta \gamma}^\eta + \epsilon W_{i\beta \gamma}'^\eta \right) e_i^\eta   \right) \right)= \sum_{\eta=1}^n \left(R_{i\alpha \gamma}^\eta+ \epsilon W_{i\alpha\gamma}^\eta+ \epsilon \left[ T_{0i}^\alpha, B_i'^{\gamma \eta} \right] + \sum_{\delta=1}^n B_i'^{\gamma \delta} R_{i\alpha \delta}^\eta \right) e_i^\eta \notag \\
&\Longrightarrow B_i \left( \sum_{\eta=1}^n \left(1 + \epsilon a_i \right) \left(R_{i\alpha \gamma}^\eta +  \epsilon \sum_{\beta=1}^p b_i^{\alpha\beta} R_{i\beta \gamma}^\eta  + \epsilon W_{i\alpha \gamma}'^\eta \right) e_i^\eta   \right) = \sum_{\eta=1}^n  \left(R_{i\alpha \gamma}^\eta+ \epsilon W_{i\alpha\gamma}^\eta+ \epsilon \left[ T_{0i}^\alpha, B_i'^{\gamma \eta} \right] + \sum_{\delta=1}^n B_i'^{\gamma \delta} R_{i\alpha \delta}^\eta \right) e_i^\eta \notag \\
&\Longrightarrow \sum_{\eta=1}^n \left( R_{i\alpha \gamma}^\eta +  \epsilon \sum_{\beta=1}^p b_i^{\alpha\beta} R_{i\beta \gamma}^\eta  + \epsilon W_{i\alpha \gamma}'^\eta + \epsilon \left[a_i, R_{i\beta \gamma}^\eta \right] \right) \left(e_i^\eta + \epsilon \sum_{\delta=1}^n B_i'^{\eta \delta} e_i^\delta \right) = \sum_{\eta=1}^n \left(R_{i\alpha \gamma}^\eta+ \epsilon W_{i\alpha\gamma}^\eta+ \epsilon \left[ T_{0i}^\alpha, B_i'^{\gamma \eta} \right] + \sum_{\delta=1}^n B_i'^{\gamma \delta} R_{i\alpha \delta}^\eta \right) e_i^\eta \notag \\
&\Longrightarrow  \sum_{\beta=1}^p b_i^{\alpha\beta} R_{i\beta\gamma}^\eta+ W_{i\alpha \gamma}'^\eta  +  \left[ a_i, R_{i\alpha \gamma}^\eta \right] + \sum_{\delta=1}^n R_{i\alpha \gamma}^\delta B_i'^{\delta \eta} = W_{i\alpha \gamma}^\eta + \left[ T_{0i}^\alpha, B_i'^{\gamma \eta} \right] + \sum_{\delta=1}^n B_i'^{\gamma \delta} R_{i\alpha \delta}^\eta \label{a5}
\end{align}}}

We define $B_i'\in \Gamma\left( U_i, \mathscr{H}om_{\mathcal{O}_X}\left(G, G \right) \right)$ by 
\begin{align*}
B_i' :\Gamma\left( U_i, G \right)&\to \Gamma\left( U_i, G\right)\\
                                e_i^\alpha &\mapsto \sum_{\beta=1}^n \sum_{\eta=1}^n B_i'^{\alpha\beta} e_i^\beta
\end{align*}
We consider $\left\{\left( B_i'  , a_i \right) \right\}\in C^0\left(\mathcal{U}, \mathcal{E}_G \right)$ such that $\left(B_i', a_i \right) \in \Gamma\left(U_i, \mathscr{H}om_{\mathcal{O}_X}\left( G, G \right) \right) \bigoplus \Gamma\left( U_i, T_X \right)$. We note that $\left( B_j', a_j\right)$ on $U_j$ is transformed into $\left( B_j'', a_j\right)$ on $U_i$ such that
\begin{align*}
B_j''\left( e_i^\alpha \right)= B_j'\left(e_i^\alpha \right) + \sum_{\beta=1}^n \left[ a_j, G_{ij}^{\alpha\beta}  \right] e_j^\beta = \sum_{\beta, \gamma=1}^n G_{ij}^{\alpha\beta} B_j'^{\beta \gamma} e_j^\gamma + \sum_{ \gamma=1}^n \left[ a_j, G_{ij}^{\alpha \gamma} \right] e_j^\gamma
\end{align*}
Then we have from $(\ref{a6})$
\begin{align*}
\left(B_i'- B_j''\right)\left( e_i^\alpha \right)=  \sum_{\beta=1}^n B_i'^{\alpha\beta} e_i^\beta -  \sum_{\beta, \gamma=1}^n G_{ij}^{\alpha\beta} B_j'^{\beta \gamma} e_j^\gamma - \sum_{ \gamma=1}^n \left[ a_j, G_{ij}^{\alpha \gamma} \right] e_j^\gamma = - \sum_{\gamma=1}^n G_{ij}'^{\alpha \gamma} e_j^\gamma + \sum_{\gamma=1}^n G_{ij}''^{\alpha \gamma} e_j^\gamma= \left( - G_{ij} '+ G_{ij}''\right)\left( e_i^\alpha \right)
\end{align*}
This proves $-\delta\left( \left\{ B_i, a_i \right\}\right)=\left\{ \left(  - Q_{ij}' + Q_{ij}'' , p_{ij}- p_{ij}' \right) \right\}$. On the other hand, we have from $(\ref{a5})$
{\tiny{\begin{align*}
&d_G^0\left(B_i', a_i \right)- \overline{\left( -W_i+ W_i', T_i' - T_i'' \right)} = \overline{ \left(\nabla_{\mathscr{H}om}^0\left( B_i' \right)- Q_i^0\left(a_i \right), \tilde{\mathcal{L}}_{a_i} \right)} - \overline{\left( -W_i+ W_i', T_i' - T_i'' \right)} \\
&=\overline{\left(\left\{ T_{0i}^\alpha \mapsto \left( e_i^\gamma \mapsto\left(   \left\{ T_{0i}^\alpha, B_i'\left(e_i^\gamma \right) \right\}_G - B_i' \left(  \sum_{\eta=1}^n R_{i\alpha \gamma}^\eta e_i^\eta \right) \right) - \sum_{\eta=1}^n \left[ a_i, R_{i\alpha \gamma}^\eta  \right] e_i^\eta + \sum_{\eta=1}^n \left(W_{i\alpha \gamma}^\eta- W_{i\alpha \gamma}'^\eta \right) e_i^\eta\right) \right\}, \left\{ T_{0i}^\alpha \mapsto \left[ a_i, T_{0i}^\alpha \right] - \left(T_i'^\alpha - T_i''^\alpha \right) \right\} \right)}\\
&= \overline{\left(\left\{ T_{0i}^\alpha \mapsto \left( e_i^\gamma \mapsto \left( \sum_{\eta=1}^n \left( \left[ T_{0i}^\alpha, B_i'^{\gamma \eta} \right] + \sum_{\delta=1}^n B_i'^{\gamma \delta}  R_{i\alpha \delta}^\eta- \sum_{\delta=1}^n R_{i\alpha \gamma}^\delta B_i'^{\delta \eta}   - \left[ a_i, R_{i\alpha\gamma}^\eta \right] + W_{i\alpha \gamma}^\eta - W_{i\alpha \gamma}'^\eta  \right)e_i^\eta  \right) \right) \right\}, \left\{ T_{0i}^\alpha \mapsto - \sum_{\beta=1}^p b_i^{\alpha \beta} T_{0i}^\beta \right\} \right) } \\
&= \overline{\left( \left\{ T_{0i}^\alpha \mapsto \left( e_i^\gamma \mapsto \sum_{\beta=1}^p b_i^{\alpha\beta} R_{i\beta \gamma}^\eta e_i^\eta \right) \right\}, \left\{ T_{0i}^\alpha \mapsto  - \sum_{\beta=1}^p b_i^{\alpha \beta} T_{0i}^\beta \right\} \right)} = \overline{\left( \left\{  T_{0i}^\alpha \mapsto \left( e_i^\gamma \mapsto  \sum_{\beta=1}^p \left\{ b_i^{\alpha \beta} T_{0i}^\beta  , e_i^\gamma\right\}_G \right)\right\}, \left\{ T_{0i}^\alpha \mapsto - \sum_{\beta=1}^p b_i^{\alpha \beta} T_{0i}^\beta \right\} \right)} = 0 \in \Gamma\left( U_i, \frac{\mathcal{E}_G^1}{\mathcal{G}_G^1} \right)
\end{align*}}}
We define an inverse map. Given an element in $\mathbb{H}^1\left( X , \mathcal{E}_G^\bullet \right)$, we represent it by a \v Cech $1$-cycle $\left( \overline{\left\{\left( - W_i, T_i' \right) \right\}} , \left\{ \left( - G_{ij}' , p_{ij} \right) \right\} \right)$ for an open covering $\mathcal{U}=\left\{ U_i \right\}$ of $X$. By reversing the above process, we obtain a first-order simultaneous deformation of $\left( X , T_{\mathcal{F}_0} , G, \nabla_G \right)$.

Next we identify obstructions. Let $e: 0 \to (t) \to \tilde{A} \to A \to 0$ be a small extension in $\bold{Art}$ and $\eta=\left(\mathcal{X}, T_{\mathcal{F}} , \mathscr{G}, \nabla_{\mathscr{G}} \right)$ be an infinitesimal deformation of $\left(X, T_{\mathcal{F}_0}, G, \nabla_G\right)$ over $A\in \bold{Art}$. Let $\mathcal{U}=\{U_i\}$ be an affine covering of $X$ such that we have foliated isomorphisms $\theta_i: (U_i\times \textnormal{Spec}(A), T_{\mathcal{F}_i})\to (\mathcal{X}|_{U_i}, T_\mathcal{F}|_{U_i} )$, where $T_{\mathcal{F}_i}\subset T_X|_{U_i}\otimes A$ is the induced foliation on $U_i\times \textnormal{Spec}(A)$ from $T_\mathcal{F}$ via $\theta_i$. Let $\Gamma(U_i, T_{\mathcal{F}_i})\subset \Gamma(U_i, T_X)\otimes A$ be generated by $T_i^\alpha,\alpha=1,...,p$ which induces $T_{0i}^\alpha$ modulo $\mathfrak{m}_A$ with $\left[T_i^\alpha, T_i^\beta\right]=\sum_{\gamma=1}^p g_{i\alpha\beta}^\gamma T_i^\gamma$ for some $g_{i\alpha\beta}^\gamma \in\Gamma\left( U_i, \mathcal{O}_X \right)\otimes A$ which induces $\left[ T_{0i}^\alpha, T_{0i}^\beta \right]= \sum_{\gamma=1}^p g_{0i\alpha\beta}^\gamma T_{0i}^\gamma$ modulo $\mathfrak{m}_A$, and $\theta_{ij}:=\theta_j^{-1}\theta_i: \left(U_{ij}\times \textnormal{Spec}(A), T_{\mathcal{F}_i}\right)\to \left(U_{ij}\times \textnormal{Spec}(A), T_{\mathcal{F}_j}\right)$ is a foliated isomorphism with $\theta_{jk}\theta_{ij}=\theta_{ik}$ on $U_{ijk}\times \textnormal{Spec}(A)$ and $\theta_{ij}^*\left(T_{\mathcal{F}_j}\right)=T_{\mathcal{F}_i}$ and $\theta_{ji}^* \left(T_i^\alpha \right)=\sum_{\beta=1}^p r_{ij}^{\alpha\beta} T_j^\beta$ for some $r_{ij}^{\alpha\beta}\in \Gamma\left(U_{ij},\mathcal{O}_X\right)\otimes A$, which induces $T_{0i}^\alpha= \sum_{\beta=1}^p r_{0ij}^{\alpha\beta} T_{0j}^\beta$ modulo $\mathfrak{m}_A$. We let $f_{ij}:\left(\Gamma\left( U_{ij}, \mathcal{O}_X \right)\otimes A, T_{\mathcal{F}_j} \right) \to \left( \Gamma\left( U_{ij}, \mathcal{O}_X \right)\otimes A,  T_{\mathcal{F}_i} \right)$ be the ring homomorphism corresponding to $\theta_{ij}$. Then we have $f_{ij}f_{jk}=f_{ik}$. On the other hand, we have $\Gamma\left( U_i, \mathscr{G}\right)\cong \Gamma\left( U_i, G\right)\otimes A$ and let $c_{ji}:\Gamma\left( U_{ij}, G \right)\otimes A \subset \Gamma\left( U_i, G \right)\otimes A \to \Gamma\left( U_{ij}, G \right) \subset \Gamma\left( U_j, G \right)$ be the transition map of $\mathscr{G}$ on $U_{ij}$ with $c_{ji}\left(e_i^\alpha \right) = \sum_{\beta=1}^n H_{ij}^{\alpha\beta} e_j^\beta,\alpha=1,...,n$ for $H_{ij}^{\alpha\beta}\in \Gamma\left( U_{ij}, \mathcal{O}_X \right)\otimes A$ which induces $G_{ij}^{\alpha\beta}$ by modulo $\mathfrak{m}_A$, and let $\left\{ T_i^\alpha, e_i^\gamma \right\}_\mathscr{G}= \sum_{\beta=1}^n Y_{i\alpha \gamma}^\beta e_i^\beta$ for $Y_{i\alpha \gamma}^\beta \in \Gamma\left( U_i, \mathcal{O}_X\right)\otimes A$ which induces $R_{i\alpha \gamma}^\beta$. We note that we have
\begin{align*}
c_{kj}c_{ji} \left(e_i^\alpha\right)&=c_{kj} \left( \sum_{\gamma=1}^n H_{ij}^{\alpha\beta} e_j^\beta \right) = \sum_{\beta=1}^n f_{kj}\left( H_{ij}^{\alpha\beta}  \right) c_{kj}\left(e_j^\beta\right) = \sum_{\beta,\gamma=1}^n f_{kj}\left(H_{ij}^{\alpha\beta}\right) H_{jk}^{\beta \gamma} e_k^\gamma \\
c_{ki}\left(e_i^\alpha\right)&=\sum_{\gamma=1}^n H_{ik}^{\alpha \gamma}e_k^\gamma,
\end{align*}
so that we have
\begin{align} \label{sv2}
 \sum_{\beta=1}^n f_{kj}\left(H_{ij}^{\alpha\beta}\right)  H_{jk}^{\beta \gamma}= H_{ik}^{\alpha \gamma},\alpha,\gamma=1,...,n \,\,\,\,\,\text{on $U_{ijk}.$}
\end{align}
and since $c_{ji}$ is a foliated $\mathcal{O}_\mathcal{X}$-homomorphism, we have
\begin{align*}
c_{ji}\left(\left\{ T_i^\alpha, e_i^\gamma\right\}_{\mathscr{G}}    \right) &= c_{ji}\left(\sum_{\beta=1}^n Y_{i\alpha \gamma}^\beta e_i^\beta  \right) = \sum_{\eta=1}^n f_{ji}\left( Y_{i\alpha \gamma}^\eta \right) c_{ji}(e_i^\eta)= \sum_{\eta,\delta=1}^n f_{ji}\left(Y_{i\alpha \gamma}^\eta \right) H_{ij}^{\eta \delta} e_j^\delta\\
\left\{ \theta_{ji}^* T_i^\alpha, c_{ji}\left(e_i^\gamma\right) \right) &= \sum_{\beta=1}^p r_{ij}^{\alpha\beta}\left\{ T_j^\beta, \sum_{\delta=1}^n H_{ij}^{\gamma \delta} e_j^\delta \right\}_{\mathscr{G}} = \sum_{\beta=1}^p \sum_{\delta=1}^n r_{ij}^{\alpha\beta} T_j^\beta \left(H_{ij}^{\gamma \delta} \right) e_j^\delta + \sum_{\beta=1}^p \sum_{\delta, \eta=1}^n r_{ij}^{\alpha\beta} H_{ij}^{\gamma \delta} Y_{j\beta \delta}^\eta e_j^\eta
\end{align*}
we have
\begin{align}\label{sv3}
\sum_{\beta=1}^n f_{ji}\left(Y_{i\alpha \gamma}^\beta \right) H_{ij}^{\beta \delta}  = \sum_{\beta=1}^p r_{ij}^{\alpha\beta} T_j^\beta\left( H_{ij}^{\gamma \delta} \right) + \sum_{\beta=1}^p \sum_{\eta=1}^n r_{ij}^{\alpha \beta} H_{ij}^{\gamma \eta} Y_{j\beta\eta}^\delta
\end{align}
On the other hand, we recall $(\ref{sv1})$ that the Jacobi identity (flatness) of $\nabla_\mathscr{G}$ is equivalent to
\begin{align}\label{sv4}
T_{i}^\alpha\left( Y_{i\beta\gamma}^\delta \right)+\sum_{\eta=1}^n Y_{i\beta \gamma}^\eta Y_{i\alpha \eta}^\delta = T_{i}^\beta\left( Y_{i\alpha \gamma}^\delta \right) + \sum_{\eta=1}^n Y_{i\alpha \gamma}^\eta Y_{i\beta \eta}^\delta  + \sum_{\xi=1}^p g_{i\alpha\beta}^\xi Y_{i\xi\gamma}^\delta
\end{align}
In order to see if there exists a lifting of $\left(\mathcal{X}, T_\mathcal{F}, \mathscr{G}, \nabla_\mathscr{G} \right)$ to $\tilde{A}$, we choose arbitrary automorphism $\left\{\tilde{\theta}_{ij}\right\}$ which restricts to $\theta_{ij}$ on $U_{ij}\times \textnormal{Spec}\left(A\right)$ and arbitrary lifting $\tilde{T}_i^\alpha\in \Gamma\left(U_i, T_X\right)\otimes \tilde{A}$ which restricts to $T_i^\alpha$ and arbitrary lifting $\tilde{r}_{ij}^{\alpha\beta} \in \Gamma\left( U_{ij}, \mathcal{O}_X \right)\otimes \tilde{A}$ of $r_{ij}^{\alpha\beta}$ with $\sum_{\beta=1}^p \tilde{f}_{ij}\left( \tilde{r}_{ij}^{\alpha\beta} \right)\tilde{r}_{ji}^{\beta \gamma}= \delta_\alpha^\gamma$ as in Part II, and arbitrary lifting $\tilde{g}_{i\alpha\beta}^\gamma \in \Gamma\left( U_i, \mathcal{O}_X \right) \otimes \tilde{A}$ of $g_{i\alpha\beta}^\gamma$ for $\alpha,\beta=1,...,p$. Since $\tilde{\theta}_{ijk}=\tilde{\theta}_{ki}\tilde{\theta}_{jk}\tilde{\theta}_{ij}$ (equivalently $\tilde{f}_{ijk}=\tilde{f}_{ij}\tilde{f}_{jk}\tilde{f}_{ki}$) is an automorphism on $U_{ijk}\times \textnormal{Spec}\left(\tilde{A}\right)$ inducing the identity on $U_{ijk}\times \textnormal{Spec}(A)$, $\tilde{\theta}_{ijk}$ corresponds to $\tilde{d}_{ijk}\in \Gamma\left(U_{ijk}, T_X\right)$ and we have
\begin{align*}
\tilde{\theta}_{ji}^* \left(\tilde{T}_i^\alpha \right) -\sum_{\beta=1}^p \tilde{r}_{ij}^{\alpha\beta} \tilde{T}_j^\beta= t W_{ij}^{\alpha}\,\,\,\,\,\,\,\,\,\,&\text{for some}\,\,\,  W_{ij}^{\alpha}\in \Gamma(U_{ij}, T_X) \\
\left[\tilde{T}_i^\alpha, \tilde{T}_i^\beta\right]-\sum_{\eta=1}^p \tilde{g}_{i\alpha\beta}^{\eta} \tilde{T}_i^\eta = t P_i^{\alpha\beta}\,\,\,\,\,\,\,\,&\textnormal{for some}\,\,\,\,\,P_i^{\alpha\beta}\in \Gamma(U_i, T_X) 
\end{align*}
We define $\tilde{W}_{ij}\in \Gamma\left( U_{ij}, \mathscr{H}om_{\mathcal{O}_X}\left(  T_{\mathcal{F}_0}, T_X \right) \right)$ as in $(\ref{sv5})$ and $\tilde{P}_i\in \Gamma\left( U_i, \mathscr{H}om_{\mathcal{O}_X}\left( \bigwedge^2 T_{\mathcal{F}_0}, T_X \right) \right)$ as in $(\ref{sv6})$. On the other hand, we choose an arbitrary collection $\left\{\tilde{H}_{ij}^{\alpha\beta}\right\}$, where $\tilde{H}_{ij}^{\alpha\beta}\in \Gamma\left( U_{ij} , \mathcal{O}_X\right)\otimes \tilde{A}$ which restricts to $H_{ij}^{\alpha\beta}$, and $\left\{\tilde{Y}_{i\alpha \gamma}^\beta \right\}$, where $\tilde{Y}_{i\alpha \gamma}^\beta \in \Gamma\left(U_i, \mathcal{O}_X\right)\otimes \tilde{A}$ which restricts to $Y_{i\alpha \gamma}^\beta$. Then we have from $(\ref{sv2})$
\begin{align*}
\tilde{H}_{ik}^{\alpha \gamma}- \sum_{\beta=1}^n \tilde{f}_{kj}\left( \tilde{H}_{ij}^{\alpha\beta} \right) \tilde{H}_{jk}^{\beta \gamma } = t h_{ijk}^{\alpha \gamma},\,\,\,\,\,\,\,\text{for some $h_{ijk}^{\alpha \gamma} \in \Gamma \left(U_{ijk}, \mathcal{O}_X \right)$.}
\end{align*}
Then we define $h_{ijk}\in \Gamma\left( U_{ijk}, \mathscr{H}om_{\mathcal{O}_X}\left(  G, G \right)     \right)$ by
\begin{align*}
h_{ijk}:\Gamma\left(U_{ijk}, G \right) &\to \Gamma\left( U_{ijk}, G \right)\\
            e_i^\alpha &\mapsto \sum_{\gamma=1}^p h_{ijk}^{\alpha \gamma } e_k^\gamma
\end{align*}
and we have from $(\ref{sv3})$
\begin{align*}
\sum_{\beta=1}^n \tilde{f}_{ji}\left(\tilde{Y}_{i\alpha \gamma}^\beta \right) \tilde{H}_{ij}^{\beta \delta}  - \sum_{\beta=1}^p \tilde{r}_{ij}^{\alpha\beta} \tilde{T}_j^\beta \left(\tilde{H}_{ij}^{\gamma \delta} \right)  - \sum_{\beta=1}^p \sum_{\eta=1}^n \tilde{r}_{ij}^{\alpha \beta} \tilde{H}_{ij}^{\gamma \eta} \tilde{Y}_{j\beta\eta}^\delta=t Q_{ij}^{\alpha \gamma \delta}
\end{align*}
and we define $Q_{ij}\in \Gamma\left( U_{ij},  \mathscr{H}om_{\mathcal{O}_X} \left( T_{\mathcal{F}_0},  \mathscr{H}om_{\mathcal{O}_X}\left(  G, G\right) \right) \right)$ by
\begin{align*}
Q_{ij}: \Gamma\left( U_{ij}, T_{\mathcal{F}_0} \right)&\to \Gamma\left( U_{ij}, \mathscr{H}om_{\mathcal{O}_X}\left( G, G \right) \right) \\
 T_{0i}^\alpha & \mapsto \left( e_i^\gamma \mapsto \sum_{\delta=1}^n Q_{ij}^{\alpha \gamma \delta} e_j^\delta \right)
\end{align*}
On the other hand, we have from $(\ref{sv4})$
\begin{align*}
\tilde{T}_{i}^\alpha\left( \tilde{Y}_{i\beta\gamma}^\delta \right)+\sum_{\eta=1}^n \tilde{Y}_{i\beta \gamma}^\eta \tilde{Y}_{i\alpha \eta}^\delta - \tilde{T}_{i}^\beta\left( \tilde{Y}_{i\alpha \gamma}^\delta \right) - \sum_{\eta=1}^n \tilde{Y}_{i\alpha \gamma}^\eta \tilde{Y}_{i\beta \eta}^\delta  -  \sum_{\xi=1}^p \tilde{g}_{i\alpha\beta}^\xi \tilde{Y}_{i\xi\gamma}^\delta = t S_{i\alpha\beta}^{\gamma\delta} \,\,\,\,\,\,\,\textnormal{for some}\,\,\, S_{i\alpha\beta}^{\gamma \delta} \in \Gamma\left( U_i, \mathcal{O}_X \right)
\end{align*}
and we define $S_i\in \Gamma\left( U_i, \mathscr{H}om_{\mathcal{O}_X}\left( \bigwedge^3 T_{\mathcal{F}_0}, \mathscr{H}om_{\mathcal{O}_X}\left( G, G \right) \right) \right)$ by
\begin{align*}
S_i: \Gamma\left(U_i, \bigwedge^2 T_{\mathcal{F}_0} \right)&\to \Gamma\left( U_i, \mathscr{H}om_{\mathcal{O}_X}\left( G, G \right) \right) \\
 T_{0i}^\alpha \wedge T_{0i}^\beta &\mapsto \left( e_i^\gamma \mapsto \sum_{\delta=1}^n S_{i\alpha\beta}^{\gamma \delta} e_i^\delta \right)
\end{align*}
We set
\begin{align*}
\overline{\left( -S_i, \tilde{P}_i \right)} &\in \frac{\Gamma\left(U_i, \mathscr{H}om_{\mathcal{O}_X}\left(\bigwedge^2 T_{\mathcal{F}_0}, \mathscr{H}om_{\mathcal{O}_X}\left(G, G \right) \right) \right)\bigoplus \Gamma\left( U_i, \mathscr{H}om_{\mathcal{O}_X}\left( \bigwedge^2 T_{\mathcal{F}_0}, T_X \right) \right)}{\left\{\left( \varphi_i, \psi_i \right)| \varphi_i= - \nabla_G(-)\circ \psi_i, \psi_i\in \Gamma\left( U_i, \mathscr{H}om_{\mathcal{O}_X}\left( \bigwedge^2 T_{\mathcal{F}_0}, T_{\mathcal{F}_0} \right) \right) \right\}} = \frac{\Gamma\left( U_i, \mathcal{E}_G^2 \right)}{\Gamma\left( U_i, \mathcal{G}_G^2\right)}\\
\overline{\left( Q_{ij}, - \tilde{W}_{ij} \right)} &\in  \frac{\Gamma\left( U_{ij}, \mathscr{H}om_{\mathcal{O}_X}\left( T_{\mathcal{F}_0}, \mathscr{H}om_{\mathcal{O}_X}\left( G, G \right) \right) \right) \bigoplus \Gamma\left(U_{ij}, \mathscr{H}om_{\mathcal{O}_X}\left( T_{\mathcal{F}_0}, T_X \right) \right)}{\left\{\left( \varphi_i, \psi_i\right) | \varphi_i= - \nabla_G(-)\circ \psi_i,     \psi_i \in \Gamma\left( U_i, \mathscr{H}om_{\mathcal{O}_X}\left( T_{\mathcal{F}_0}, T_X \right) \right) \right\}}= \frac{\Gamma\left( U_{ij}, \mathcal{E}_G^1 \right)}{\Gamma\left( U_{ij}, \mathcal{G}_G^1 \right)}    \\
\left( h_{ijk}, \tilde{d}_{ijk} \right) &\in  \Gamma\left( U_{ijk}, \mathscr{H}om_{\mathcal{O}_X}\left( G, G \right) \right) \bigoplus \Gamma\left( U_{ijk}, T_X \right)= \Gamma\left(U_{ijk}, \mathcal{E}_G \right)
\end{align*}
where we consider $\left( Q_{ij}, - \tilde{W}_{ij} \right)$ on $U_{ij}\subset U_i$ and consider $\left( h_{ijk}, \tilde{d}_{ijk}\right)$ on $U_{ijk}\subset U_i$.

We claim that $\left( \left\{\left( -S_i, \tilde{P}_i \right) \right\}, \left\{ \left( Q_{ij}, - \tilde{W}_{ij} \right) \right\}, \left\{\left( h_{ijk}, \tilde{d}_{ijk} \right) \right\} \right)\in C^0\left( \mathcal{U}, \frac{\mathcal{E}_G^2}{\mathcal{G}_G^2} \right)\bigoplus C^1\left(\mathcal{U}, \frac{\mathcal{E}_G^1}{\mathcal{G}_G^1} \right) \bigoplus C^2\left( \mathcal{U}, \mathcal{E}_G \right)$ defines a $2$-cocycle in the above \v Cech resolution of $\mathcal{E}_G^\bullet$. First we show that $d_G^2\left( \overline{\left( - S_i, \tilde{P}_i \right) }\right)=0 \in \Gamma\left( U_i, \frac{\mathcal{E}_G^2}{\mathcal{G}_G^2} \right)$. In fact, we note that
{\Small{\begin{align*}
&t\nabla_{\mathscr{H}om}^2(S_i)\left( T_{0i}^\alpha \wedge T_{0i}^\beta \wedge T_{0i}^\gamma  \right) \left(e_i^\lambda\right)\\
&=\sum_{\delta=1}^n \left[ \tilde{T}_{i}^\alpha,  \left[ \tilde{T}_{0i}^\beta,\tilde{Y}_{i\gamma \lambda}^\delta \right] + \sum_{\eta=1}^n \tilde{Y}_{i\gamma\lambda}^\eta \tilde{Y}_{i\beta \eta}^\delta -  \left[ \tilde{T}_{i}^\gamma , \tilde{Y}_{i\beta \lambda}^\delta \right]   -    \sum_{\eta=1}^n \tilde{Y}_{i\beta \lambda}^\eta \tilde{Y}_{i\gamma \eta}^\delta - \sum_{\xi=1}^p \tilde{g}_{i\beta\gamma}^\xi \tilde{Y}_{i\xi \lambda}^\delta \right]e_i^\delta \\
&+ \sum_{\delta=1}^n \sum_{\sigma=1}^n \left( \tilde{T}_{i}^\beta \left( \tilde{Y}_{i\gamma \lambda}^\delta \right) + \sum_{\eta=1}^n \tilde{Y}_{i\gamma\lambda}^\eta \tilde{Y}_{i\beta \eta}^\delta - \tilde{T}_{i}^\gamma \left( \tilde{Y}_{i\beta \lambda}^\delta \right)   -    \sum_{\eta=1}^n \tilde{Y}_{i\beta \lambda}^\eta \tilde{Y}_{i\gamma \eta}^\delta - \sum_{\xi=1}^p \tilde{g}_{i\beta\gamma}^\xi \tilde{Y}_{i\xi \lambda}^\delta \right) \tilde{Y}_{i\alpha \delta}^\sigma e_i^\sigma\\
&- \sum_{\delta=1}^n \left[ \tilde{T}_{i}^\beta, \left[ \tilde{T}_{i}^\alpha , \tilde{Y}_{i\gamma \lambda}^\delta \right] + \sum_{\eta=1}^n \tilde{Y}_{i\gamma\lambda}^\eta \tilde{Y}_{i\alpha \eta}^\delta - \left[ \tilde{T}_{i}^\gamma , \tilde{Y}_{i\alpha \lambda}^\delta \right]   -    \sum_{\eta=1}^n \tilde{Y}_{i\alpha \lambda}^\eta \tilde{Y}_{i\gamma \eta}^\delta - \sum_{\xi=1}^p \tilde{g}_{i\alpha\gamma}^\xi \tilde{Y}_{i\xi \lambda}^\delta \right] e_i^\delta\\
&- \sum_{\delta=1}^n \sum_{\sigma=1}^n \left( \tilde{T}_{i}^\alpha \left( \tilde{Y}_{i\gamma \lambda}^\delta \right) + \sum_{\eta=1}^n \tilde{Y}_{i\gamma\lambda}^\eta \tilde{Y}_{i\alpha \eta}^\delta - \tilde{T}_{i}^\gamma \left( \tilde{Y}_{i\alpha \lambda}^\delta \right)   -    \sum_{\eta=1}^n \tilde{Y}_{i\alpha \lambda}^\eta \tilde{Y}_{i\gamma \eta}^\delta - \sum_{\xi=1}^p \tilde{g}_{i\alpha\gamma}^\xi \tilde{Y}_{i\xi \lambda}^\delta \right)\tilde{Y}_{i\beta \delta}^\sigma e_i^\sigma\\
&+ \sum_{\delta=1}^n \left[ \tilde{T}_{i}^\gamma, \left[ \tilde{T}_{i}^\alpha ,\tilde{Y}_{i\beta \lambda}^\delta \right] + \sum_{\eta=1}^n \tilde{Y}_{i\beta\lambda}^\eta \tilde{Y}_{i\alpha \eta}^\delta -  \left[\tilde{T}_{i}^\beta , \tilde{Y}_{i\alpha \lambda}^\delta \right]  -    \sum_{\eta=1}^n \tilde{Y}_{i\alpha \lambda}^\eta \tilde{Y}_{i\beta \eta}^\delta - \sum_{\xi=1}^p \tilde{g}_{i\alpha\beta}^\xi \tilde{Y}_{i\xi \lambda}^\delta  \right] e_i^\delta\\
&+ \sum_{\delta=1}^n \sum_{\sigma=1}^n \left( \tilde{T}_{i}^\alpha \left( \tilde{Y}_{i\beta \lambda}^\delta \right) + \sum_{\eta=1}^n \tilde{Y}_{i\beta\lambda}^\eta \tilde{Y}_{i\alpha \eta}^\delta - \tilde{T}_{i}^\beta \left( \tilde{Y}_{i\alpha \lambda}^\delta \right)   -    \sum_{\eta=1}^n \tilde{Y}_{i\alpha \lambda}^\eta \tilde{Y}_{i\beta \eta}^\delta - \sum_{\xi=1}^p g_{0i\alpha\beta}^\xi \tilde{Y}_{i\xi \lambda}^\delta \right) \tilde{Y}_{i\gamma \delta}^\sigma e_i^\sigma \\
&- \sum_{\xi=1}^p \sum_{\delta=1}^n \tilde{g}_{i\alpha\beta}^\xi \left( \tilde{T}_{i}^\xi \left( \tilde{Y}_{i\gamma \lambda}^\delta \right) + \sum_{\eta=1}^n \tilde{Y}_{i\gamma\lambda}^\eta \tilde{Y}_{i\xi \eta}^\delta - \tilde{T}_{i}^\gamma \left( \tilde{Y}_{i\xi \lambda}^\delta \right)   -    \sum_{\eta=1}^n \tilde{Y}_{i\xi \lambda}^\eta \tilde{Y}_{i\gamma \eta}^\delta - \sum_{\sigma=1}^p \tilde{g}_{i\xi\gamma}^\sigma \tilde{Y}_{i\sigma \lambda}^\delta \right) e_i^\delta \\
&+ \sum_{\xi=1}^p \sum_{\delta=1}^n \tilde{g}_{i\alpha \gamma}^\xi \left( \tilde{T}_{i}^\xi \left( \tilde{Y}_{i\beta \lambda}^\delta \right) + \sum_{\eta=1}^n \tilde{Y}_{i\beta\lambda}^\eta \tilde{Y}_{i\xi \eta}^\delta - \tilde{T}_{i}^\beta \left( \tilde{Y}_{i\xi \lambda}^\delta \right)   -    \sum_{\eta=1}^n \tilde{Y}_{i\xi \lambda}^\eta \tilde{Y}_{i\beta \eta}^\delta - \sum_{\sigma=1}^p \tilde{g}_{i\xi\beta}^\sigma \tilde{Y}_{i\sigma \lambda}^\delta   \right) e_i^\delta\\
&- \sum_{\xi=1}^p \sum_{\delta=1}^n \tilde{g}_{i\beta \gamma}^\xi \left( \tilde{T}_{i}^\xi \left( \tilde{Y}_{i\alpha \lambda}^\delta \right) + \sum_{\eta=1}^n \tilde{Y}_{i\alpha\lambda}^\eta \tilde{Y}_{i\xi \eta}^\delta - \tilde{T}_{i}^\alpha \left( \tilde{Y}_{i\xi \lambda}^\delta \right)   -    \sum_{\eta=1}^n \tilde{Y}_{i\xi \lambda}^\eta \tilde{Y}_{i\alpha \eta}^\delta - \sum_{\sigma=1}^p \tilde{g}_{i\xi\alpha}^\sigma \tilde{Y}_{i\sigma \lambda}^\delta \right) e_i^\delta\\
&-\sum_{\sigma=1}^n \sum_{\delta=1}^n \tilde{Y}_{i\alpha \lambda}^\sigma \left( \tilde{T}_{i}^\beta \left( \tilde{Y}_{i\gamma \sigma}^\delta \right) + \sum_{\eta=1}^n \tilde{Y}_{i\gamma\sigma}^\eta \tilde{Y}_{i\beta \eta}^\delta - \tilde{T}_{i}^\gamma \left( \tilde{Y}_{i\beta \sigma}^\delta \right)   -    \sum_{\eta=1}^n \tilde{Y}_{i\beta \sigma}^\eta \tilde{Y}_{i\gamma \eta}^\delta - \sum_{\xi=1}^p \tilde{g}_{i\beta\gamma}^\xi \tilde{Y}_{i\xi \sigma}^\delta \right) e_i^\delta\\
&+ \sum_{\sigma=1}^n \sum_{\delta=1}^n \tilde{Y}_{i\beta \lambda}^\sigma \left( \tilde{T}_{i}^\alpha \left( \tilde{Y}_{i\gamma \sigma}^\delta \right) + \sum_{\eta=1}^n \tilde{Y}_{i\gamma\sigma}^\eta \tilde{Y}_{i\alpha \eta}^\delta - \tilde{T}_{i}^\gamma \left( \tilde{Y}_{i\alpha \sigma}^\delta \right)   -    \sum_{\eta=1}^n \tilde{Y}_{i\alpha \sigma}^\eta \tilde{Y}_{i\gamma \eta}^\delta - \sum_{\xi=1}^p \tilde{g}_{i\alpha\gamma}^\xi \tilde{Y}_{i\xi \sigma}^\delta  \right) e_i^\delta \\
&- \sum_{\sigma=1}^n \sum_{\delta=1}^n \tilde{Y}_{i\gamma \lambda}^{\sigma}\left( \tilde{T}_{i}^\alpha \left( \tilde{Y}_{i\beta \sigma}^\delta \right) + \sum_{\eta=1}^n \tilde{Y}_{i\beta\sigma}^\eta \tilde{Y}_{i\alpha \eta}^\delta - \tilde{T}_{i}^\beta \left( \tilde{Y}_{i\alpha \sigma}^\delta \right)   -    \sum_{\eta=1}^n \tilde{Y}_{i\alpha \sigma}^\eta \tilde{Y}_{i\beta \eta}^\delta - \sum_{\xi=1}^p \tilde{g}_{i\alpha\beta}^\xi \tilde{Y}_{i\xi \sigma}^\delta \right) e_i^\delta
\end{align*}}}
We continue the computation. We recall $(\ref{sv10})$. Then we have
{\Small{\begin{align*}
&= \sum_{\delta=1}^n \left[ \left[ \tilde{T}_i^\alpha, \tilde{T}_i^\beta \right] - \sum_{\xi=1}^p \tilde{g}_{i\alpha\beta}^\xi \tilde{T}_i^\xi, \tilde{Y}_{i\gamma \lambda}^\delta    \right] e_i^\delta - \sum_{\delta=1}^n \left[  \left[ \tilde{T}_i^\alpha, \tilde{T}_i^\gamma \right]   - \sum_{\xi=1}^p \tilde{g}_{i\alpha \gamma}^\xi \tilde{T}_i^\xi, \tilde{Y}_{i\beta \lambda}^\delta \right] e_i^\delta + \sum_{\delta=1}^n \left[ \left[ \tilde{T}_i^\beta, \tilde{T}_i^\gamma\right] - \sum_{\xi=1}^p \tilde{g}_{i\beta \gamma}^\xi \tilde{T}_i^\xi, \tilde{Y}_{i\alpha\lambda}^\delta \right] e_i^\delta\\
&-\sum_{\delta=1}^n \sum_{\xi=1}^p \tilde{T}_i^\alpha\left( \tilde{g}_{i\beta\gamma}^\xi \right) \tilde{Y}_{i\xi \lambda}^\delta e_i^\delta + \sum_{\delta=1}^n \sum_{\xi=1}^p \tilde{T}_i^\beta\left( \tilde{g}_{i\alpha \gamma}^\xi \right) \tilde{Y}_{i\xi \lambda}^\delta e_i^\delta - \sum_{\delta=1}^n \sum_{\xi=1}^p \tilde{T}_i^\gamma\left( \tilde{g}_{i\alpha\beta}^\xi \right)\tilde{Y}_{i\xi \lambda}^\delta e_i^\delta \\ 
&+ \sum_{\xi, \sigma=1}^p \sum_{\delta=1}^n \tilde{g}_{i\alpha\beta}^\xi \tilde{g}_{i\xi \gamma}^\sigma \tilde{Y}_{i\sigma \lambda}^\delta e_i^\delta - \sum_{\xi, \sigma=1}^p \sum_{\delta=1}^n \tilde{g}_{i\alpha \gamma}^\xi \tilde{g}_{i\xi\beta}^\sigma \tilde{Y}_{i\sigma \lambda}^\delta e_i^\delta + \sum_{ \xi, \sigma=1}^p \sum_{\delta=1}^n \tilde{g}_{i\beta\gamma}^\xi \tilde{g}_{i\xi\alpha}^\sigma \tilde{Y}_{i\sigma \lambda}^\delta e_i^\delta\\
&= t \sum_{\delta=1}^n \left[ P_i^{\alpha\beta}, R_{i\gamma \lambda}^\delta\right] e_i^\delta- t\sum_{\delta=1}^n \left[ P_i^{\alpha \gamma}, R_{i\beta\lambda}^\delta \right] e_i^\delta + t \sum_{\delta=1}^n \left[ P_i^{\beta \gamma} ,  R_{i\alpha\lambda}^\delta \right] e_i^\delta \\
& + \sum_{\delta=1}^n\sum_{\xi=1}^p\left(  - \tilde{T}_i^\alpha\left( \tilde{g}_{i\beta \gamma}^\xi \right)   + \tilde{T}_i^\beta\left( \tilde{g}_{i\alpha \gamma}^\xi \right) - \tilde{T}_i^\gamma\left( \tilde{g}_{i\alpha\beta}^\xi \right) + \sum_{\sigma=1}^p \tilde{g}_{i\alpha\beta}^\sigma \tilde{g}_{i\sigma \gamma}^\xi - \sum_{\sigma=1}^p \tilde{g}_{i\alpha \gamma}^\sigma \tilde{g}_{i\sigma \beta}^\xi  + \sum_{\sigma=1}^p \tilde{g}_{i\beta\gamma}^\sigma \tilde{g}_{i\sigma \alpha}^\xi   \right)  \tilde{Y}_{i\xi \lambda}^\delta e_i^\delta\\
&=  t \sum_{\delta=1}^n \left[ P_i^{\alpha\beta}, R_{i\gamma \lambda}^\delta\right] e_i^\delta- t\sum_{\delta=1}^n \left[ P_i^{\alpha \gamma}, R_{i\beta\lambda}^\delta \right] e_i^\delta + t \sum_{\delta=1}^n \left[ P_i^{\beta \gamma} ,  R_{i\alpha\lambda}^\delta \right] e_i^\delta + t \sum_{\delta=1}^n \sum_{\xi=1}^p A_{i\alpha \beta\gamma}^\xi R_{i\xi \lambda}^\delta e_i^\delta
\end{align*}}}
We define $\sigma_i\in \Gamma\left( U_i, \mathscr{H}om_{\mathcal{O}_X}\left(\bigwedge^3 T_{\mathcal{F}_0}, T_{\mathcal{F}_0} \right)\right)$ as in $(\ref{sv11})$. Then we have
\begin{align*}
\left\{ \sigma_i\left(T_{0i}^\alpha \wedge T_{0i}^\beta \wedge T_{0i}^\gamma \right), e_i^\lambda \right\}_{G} = \sum_{\xi=1}^p A_{i\alpha\beta\gamma}^\xi \left\{ T_{0i}^\xi, e_i^\lambda \right\}_G = \sum_{\xi=1}^p \sum_{\delta=1}^n  A_{i\alpha \beta\gamma}^\xi R_{i\xi \lambda}^\delta e_i^\delta
\end{align*}

We note that 
\begin{align*}
Q_2^i \left( \tilde{P}_i\right)\left(T_{0i}^\alpha \wedge T_{0i}^\beta \wedge T_{0i}^\gamma\right)\left(e_i^\lambda\right)= \sum_{\delta=1}^n \left[ P_i^{\beta \gamma}, R_{i\alpha \lambda}^\delta     \right]e_i^\delta - \sum_{\delta=1}^n \left[ P_i^{\alpha \gamma}, R_{i\beta \lambda}^\delta     \right]e_i^\delta + \sum_{\delta=1}^n \left[ P_i^{\alpha \beta}, R_{i\gamma \lambda}^\delta     \right]e_i^\delta
\end{align*}
Then we have
\begin{align*}
\nabla_{\mathscr{H}om}^2\left(-S_i\right)\left(T_{0i}^\alpha \wedge T_{0i}^\beta \wedge T_{0i}^\gamma \right )\left(e_i^\lambda\right) + Q_2^i \left( \tilde{P}_i \right)\left( T_{0i}^\alpha \wedge T_{0i}^\beta \wedge T_{0i}^\gamma  \right)\left(e_i^\lambda \right)= -\left\{ \sigma_i\left(T_{0i}^\alpha \wedge T_{0i}^\beta \wedge T_{0i}^\gamma \right), e_i^\lambda \right\}_{G}
\end{align*}
We also recall $(\ref{sv12})$. Hence we have $d_G^2\left( \overline{\left(- S_i, \tilde{P}_i \right)} \right)=0 \in \Gamma\left( U_i, \frac{\mathcal{E}_G^3}{\mathcal{G}_G^3} \right)$. We show that $-\delta\left( \left\{ \overline{\left(- S_i, \tilde{P}_i \right) } \right\} \right)+ d_G^1\left( \left\{\overline{\left( Q_{ij}, - \tilde{W}_{ij} \right) } \right\} \right)=0 \in \Gamma\left( U_{ij}, \frac{\mathcal{E}_G^2}{\mathcal{G}_G^2} \right)$. In fact, first we note that $\left(-S_j, P_j\right)$ on $U_j$ is identified with $\left( -S_j^i, P_j \right)$ on $U_i$ if and only if
\begin{align*}
-S_j^i\left(T_{0i}^\alpha \wedge T_{0i}^\beta\right)\left(e_i^\gamma\right) =  -S_j\left(T_{0i}^\alpha \wedge T_{0i}^\beta\right)\left(e_i^\gamma\right) - \sum_{\eta=1}^p\left[ P_j\left(T_{0i}^\alpha \wedge T_{0i}^\beta \right) , G_{ij}^{\gamma\eta}\right]e_j^\eta
\end{align*}
Then we have
{\Small{\begin{align*}
&t\left(S_j^i - S_i\right)\left(T_{0i}^\alpha \wedge T_{0i}^\beta\right)\left(e_i^\gamma\right)= \sum_{\sigma, \eta=1}^p \sum_{\xi=1}^n r_{0ij}^{\alpha \sigma} r_{0ij}^{\beta \eta} \tilde{H}_{ij}^{\gamma \xi} t S_j\left(T_{0j}^{\sigma}\wedge T_{0j}^\eta\right)\left(e_j^\xi\right) + \sum_{\delta=1}^p \left[t P_j\left(T_{0i}^\alpha \wedge T_{0i}^\beta \right) , G_{ij}^{\gamma\delta}\right]e_j^\delta  - tS_i \left(T_{0i}^\alpha \wedge T_{0i}^\beta \right) \left(e_i^\gamma\right) \\
&=  \sum_{\sigma, \eta=1}^p \sum_{\xi=1}^n \tilde{r}_{ij}^{\alpha \sigma} \tilde{r}_{ij}^{\beta \eta} \tilde{H}_{ij}^{\gamma \xi} t S_{j\sigma\eta}^{\xi \delta} e_j^\delta + \sum_{\delta=1}^n \sum_{\sigma, \eta=1}^p \tilde{r}_{ij}^{\alpha \sigma}\tilde{r}_{ij}^{\beta \eta}\left[t P_j^{\sigma \eta}, \tilde{H}_{ij}^{\gamma \delta} \right]e_j^\delta  - \sum_{\delta, \xi=1}^n \tilde{f}_{ji}\left( tS_{i\alpha\beta}^{\gamma \eta} \right) \tilde{H}_{ij}^{\eta \delta} e_j^\delta\\
&= \sum_{\sigma,\eta=1}^p \sum_{\xi=1}^n \tilde{r}_{ij}^{\alpha \sigma} \tilde{r}_{ij}^{\beta \eta} \tilde{H}_{ij}^{\gamma \xi}\left(\tilde{T}_{j}^\sigma \left( \tilde{Y}_{j\eta \xi}^\delta \right) + \sum_{\lambda=1}^n \tilde{Y}_{j\eta\xi}^\lambda \tilde{Y}_{j\sigma \lambda}^\delta - \tilde{T}_{j}^\eta \left( \tilde{Y}_{j\sigma \xi}^\delta \right)   -    \sum_{\lambda=1}^n \tilde{Y}_{j\sigma \xi}^\lambda \tilde{Y}_{j\eta \lambda}^\delta - \sum_{\lambda=1}^p \tilde{g}_{j\sigma\eta}^\lambda \tilde{Y}_{j\lambda \xi }^\delta \right) e_j^\delta \\
&- \sum_{\delta,\eta=1}^n \left( \tilde{\theta}_{ji}^*\tilde{T}_{i}^\alpha \left( \tilde{f}_{ji}\left(\tilde{Y}_{i\beta \gamma}^\eta \right) \right) + \sum_{\lambda=1}^n \tilde{f}_{ji}\left(\tilde{Y}_{i\beta\gamma}^\lambda\right) \tilde{f}_{ji}\left( \tilde{Y}_{i\alpha \lambda}^\eta \right) - \tilde{\theta}_{ji}^*\tilde{T}_{i}^\beta \left( \tilde{f}_{ji}\left(\tilde{Y}_{i\alpha \gamma}^\eta \right) \right)   -    \sum_{\lambda=1}^n \tilde{f}_{ji}\left(\tilde{Y}_{i\alpha \gamma}^\lambda\right) \tilde{f}_{ji}\left( \tilde{Y}_{i\beta \lambda}^\eta \right) - \sum_{\xi=1}^p \tilde{f}_{ji}\left(\tilde{g}_{i\alpha\beta}^\xi\right) \tilde{f}_{ji}\left( \tilde{Y}_{i\xi \gamma}^\eta \right) \right)\tilde{H}_{ij}^{\eta \delta} e_j^\delta  \\
& + \sum_{\delta=1}^n \sum_{\sigma, \eta=1}^p \tilde{r}_{ij}^{\alpha \sigma}\tilde{r}_{ij}^{\beta \eta}\left[\left[ \tilde{T}_j^\sigma, \tilde{T}_j^\eta\right] , \tilde{H}_{ij}^{\gamma \delta} \right]e_j^\delta - \sum_{\delta=1}^n \sum_{\sigma, \eta,\xi=1}^p \tilde{r}_{ij}^{\alpha \sigma}\tilde{r}_{ij}^{\beta \eta} \tilde{g}_{j\sigma \eta}^\xi \left[ \tilde{T}_j^\xi, \tilde{H}_{ij}^{\gamma \delta} \right]e_j^\delta
\end{align*}}}
We continue the computation. Then we have
{\Small{\begin{align}\label{sv13}
&t\left(S_j^i - S_i\right)\left(T_{0i}^\alpha \wedge T_{0i}^\beta\right)\left(e_i^\gamma\right)\\
&=  \sum_{\sigma,\eta=1}^p \sum_{\xi, \delta=1}^n \tilde{r}_{ij}^{\alpha \sigma} \tilde{r}_{ij}^{\beta \eta} \tilde{H}_{ij}^{\gamma \xi} \tilde{T}_{j}^\sigma \left( \tilde{Y}_{j\eta \xi}^\delta \right) e_j^\delta +\sum_{\sigma,\eta=1}^p \sum_{\xi, \delta,\lambda=1}^n \tilde{r}_{ij}^{\alpha \sigma} \tilde{r}_{ij}^{\beta \eta} \tilde{H}_{ij}^{\gamma \xi} \tilde{Y}_{j\eta\xi}^\lambda \tilde{Y}_{j\sigma \lambda}^\delta e_j^\delta - \sum_{\sigma,\eta=1}^p \sum_{\xi, \delta=1}^n \tilde{r}_{ij}^{\alpha \sigma} \tilde{r}_{ij}^{\beta \eta} \tilde{H}_{ij}^{\gamma \xi} \tilde{T}_{j}^\eta \left( \tilde{Y}_{j\sigma \xi}^\delta \right) e_j^\delta \notag\\
&  -   \sum_{\sigma,\eta=1}^p \sum_{\xi, \delta,\lambda =1}^n \tilde{r}_{ij}^{\alpha \sigma} \tilde{r}_{ij}^{\beta \eta} \tilde{H}_{ij}^{\gamma \xi}\tilde{Y}_{j\sigma \xi}^\lambda \tilde{Y}_{j\eta \lambda}^\delta e_j^\delta - \sum_{\sigma,\eta=1}^p \sum_{\xi, \delta,\lambda=1}^n \tilde{r}_{ij}^{\alpha \sigma} \tilde{r}_{ij}^{\beta \eta} \tilde{H}_{ij}^{\gamma \xi}\tilde{g}_{j\sigma\eta}^\lambda \tilde{Y}_{j\lambda \xi }^\delta e_j^\delta \notag \\
&- \sum_{\delta, \eta=1}^n \sum_{\sigma=1}^n \tilde{r}_{ij}^{\alpha \sigma} \tilde{T}_j^\sigma\left(  \tilde{f}_{ji}\left( \tilde{Y}_{i\beta\gamma}^\eta   \right)   \right) \tilde{H}_{ij}^{\eta \delta} e_j^\delta + t \sum_{ \eta=1}^n \left[ -W_{ij}^\alpha , R_{i\beta \gamma}^\eta \right] e_i^\eta - \sum_{\delta, \eta,\lambda=1}^n \tilde{f}_{ji}\left( \tilde{Y}_{i\beta\gamma}^\lambda \right) \tilde{f}_{ji}\left( \tilde{Y}_{i\alpha \lambda}^\eta \right) \tilde{H}_{ij}^{\eta \delta} e_j^\delta \notag \\
&+ \sum_{\delta, \eta=1}^n \sum_{\tau=1}^p \tilde{r}_{ij}^{\beta \tau} \tilde{T}_j^\tau\left( \tilde{f}_{ji}\left( \tilde{Y}_{i\alpha \gamma}^\eta \right)   \right) \tilde{H}_{ij}^{\eta \delta} e_j^\delta - t \sum_{\eta=1}^n \left[ - W_{ij}^\beta, R_{i\alpha \gamma}^\eta\right] e_i^\eta + \sum_{\delta, \eta, \lambda=1}^n \tilde{f}_{ji}\left( \tilde{Y}_{i\alpha \gamma}^\lambda \right) \tilde{f}_{ji}\left( \tilde{Y}_{i\beta\lambda}^\eta \right) \tilde{H}_{ij}^{\eta \delta} e_j^\delta \notag \\
& + \sum_{\delta, \eta=1}^n \sum_{\xi=1}^p \tilde{f}_{ji}\left( \tilde{g}_{i\alpha\beta}^\xi \right) \tilde{f}_{ji}\left( \tilde{Y}_{i\xi \gamma}^\eta \right) \tilde{H}_{ij}^{\eta \delta} e_j^\delta + \sum_{\delta=1}^n \sum_{\sigma, \eta=1}^p \tilde{r}_{ij}^{\alpha \sigma}\tilde{r}_{ij}^{\beta \eta}\left[\left[ \tilde{T}_j^\sigma, \tilde{T}_j^\eta\right] , \tilde{H}_{ij}^{\gamma \delta} \right]e_j^\delta - \sum_{\delta=1}^n \sum_{\sigma, \eta,\xi=1}^p \tilde{r}_{ij}^{\alpha \sigma}\tilde{r}_{ij}^{\beta \eta} \tilde{g}_{j\sigma \eta}^\xi \left[ \tilde{T}_j^\xi, \tilde{H}_{ij}^{\gamma \delta} \right]e_j^\delta \notag
\end{align}}}
On the other hand, we note that
{\small{\begin{align*}
&t\nabla_{\mathscr{H}om}^1\left(Q_{ij}\right)\left(T_{0i}^\alpha \wedge T_{0i}^\beta \right) \left(e_i^\gamma\right)=t \left\{ T_{0i}^\alpha, Q_{ij}\left(T_{0i}^\beta\right)\right\}_{\mathscr{H}om}\left(e_i^\gamma\right) -  \left\{ T_{0i}^\beta, Q_{ij}\left(T_{0i}^\alpha\right)\right\}_{\mathscr{H}om}\left(e_i^\gamma\right) - t \sum_{\xi=1}^p g_{0i\alpha\beta}^\xi Q_{ij}\left( T_{0i}^\xi    \right)\left(e_i^\gamma\right)\\
&=\left\{ T_{0i}^\alpha, t Q_{ij}\left(T_{0i}^\beta\right)\left(e_i^\gamma\right)\right\}_G - \sum_{\eta=1}^n \tilde{Y}_{i\alpha \gamma}^\eta tQ_{ij}\left(T_{0i}^\beta\right)\left(e_i^\eta\right) - \left\{ T_{0i}^\beta, t Q_{ij}\left(T_{0i}^\alpha\right)\left(e_i^\gamma\right)\right\}_G +\sum_{\delta=1}^n \tilde{Y}_{i\beta \gamma}^\delta t Q_{ij}\left(T_{0i}^\alpha\right)\left(e_i^\delta\right) - t \sum_{\xi=1}^p g_{0i\alpha\beta}^\xi Q_{ij}\left( T_{0i}^\xi    \right)\left(e_i^\gamma\right)\\
&= \sum_{\delta=1}^n\left\{  T_{0i}^\alpha, tQ_{ij}^{\beta \gamma\delta} e_j^\delta   \right\}_G - \sum_{\eta, \delta=1}^n \tilde{Y}_{i\alpha \gamma}^\eta tQ_{ij}^{\beta \eta \delta} e_j^\delta -  \sum_{\delta=1}^n\left\{  T_{0i}^\beta, tQ_{ij}^{\alpha \gamma\delta} e_j^\delta   \right\}_G + \sum_{\eta, \delta=1}^n \tilde{Y}_{i\beta \gamma}^\eta tQ_{ij}^{\alpha \eta \delta} e_j^\delta - \sum_{\xi=1}^p \sum_{\delta=1}^n \tilde{g}_{i\alpha\beta}^\xi t Q_{ij}^{\xi \gamma \delta} e_j^\delta \\
&= \sum_{\delta=1}^n \left[ \tilde{T}_i^\alpha, t Q_{ij}^{\beta \gamma \delta}          \right]e_j^\delta + \sum_{\eta, \delta=1}^n\sum_{\sigma=1}^p \tilde{r}_{ij}^{\alpha \sigma} t Q_{ij}^{\beta \gamma \eta} \tilde{Y}_{j\sigma \eta}^\delta e_j^\delta  - \sum_{\eta, \delta=1}^n \tilde{Y}_{i\alpha \gamma}^\eta tQ_{ij}^{\beta \eta \delta} e_j^\delta - \sum_{\delta=1}^n \left[ \tilde{T}_i^\beta, t Q_{ij}^{\alpha \gamma \delta}          \right]e_j^\delta - \sum_{\eta, \delta=1}^n \sum_{\sigma=1}^p \tilde{r}_{ij}^{\beta \sigma} t Q_{ij}^{\alpha \gamma \eta} \tilde{Y}_{j\sigma \eta}^\delta e_j^\delta\\
& + \sum_{\eta, \delta=1}^n  \tilde{Y}_{i\beta \gamma}^\eta tQ_{ij}^{\alpha \eta \delta} e_j^\delta - \sum_{\xi=1}^p \sum_{\delta=1}^n \tilde{g}_{i\alpha\beta}^\xi t Q_{ij}^{\xi \gamma \delta} e_j^\delta
\end{align*}}}
We continue the computation. Then we have
{\small{\begin{align} \label{sv14}
&t\nabla_{\mathscr{H}om}\left(Q_{ij}\right)\left(T_{0i}^\alpha \wedge T_{0i}^\beta \right) \left(e_i^\gamma\right)\\
&= \sum_{\delta=1}^n\sum_{\sigma=1}^p\tilde{r}_{ij}^{\alpha \sigma} \left[ \tilde{T}_j^\sigma, t Q_{ij}^{\beta \gamma \delta}          \right]e_j^\delta + \sum_{\eta, \delta=1}^n \sum_{\xi=1}^p \tilde{r}_{ij}^{\alpha \xi} t Q_{ij}^{\beta \gamma \eta} \tilde{Y}_{j\xi\eta}^\delta e_j^\delta  - \sum_{\eta, \delta=1}^n \tilde{f}_{ji} \left( \tilde{Y}_{i\alpha \gamma}^\eta \right)  tQ_{ij}^{\beta \eta \delta} e_j^\delta - \sum_{\delta=1}^n \sum_{ \eta =1}^p \tilde{r}_{ij}^{\beta \eta} \left[ \tilde{T}_j^\eta, t Q_{ij}^{\alpha \gamma \delta}          \right]e_j^\delta \notag  \\
&- \sum_{\eta, \delta=1}^n \sum_{\xi=1}^p \tilde{r}_{ij}^{\beta \xi} t Q_{ij}^{\alpha \gamma \eta} \tilde{Y}_{j\xi\eta}^\delta e_j^\delta + \sum_{\eta, \delta=1}^n \tilde{f}_{ji}\left( \tilde{Y}_{i\beta \gamma}^\eta \right) tQ_{ij}^{\alpha \eta \delta} e_j^\delta - \sum_{\xi=1}^p \sum_{\delta=1}^n \tilde{f}_{ji}\left(\tilde{g}_{i\alpha\beta}^\xi \right) t Q_{ij}^{\xi \gamma \delta} e_j^\delta \notag \\
&= \sum_{\delta=1}^n \sum_{\xi=1}^p \tilde{r}_{ij}^{\alpha \xi} \left[ T_j^\xi,  \sum_{\lambda=1}^n \tilde{f}_{ji}\left(\tilde{Y}_{i\beta \gamma}^\lambda \right) \tilde{H}_{ij}^{\lambda \delta}  - \sum_{\sigma=1}^p \tilde{r}_{ij}^{\beta\sigma} \tilde{T}_j^\sigma \left(\tilde{H}_{ij}^{\gamma \delta} \right) - \sum_{\sigma=1}^p \sum_{\lambda=1}^n \tilde{r}_{ij}^{\beta \sigma} \tilde{H}_{ij}^{\gamma \lambda} \tilde{Y}_{j\sigma\lambda}^\delta \right] e_j^\delta \notag \\
&+ \sum_{\eta, \delta=1}^n \sum_{\xi=1}^p \tilde{r}_{ij}^{\alpha \xi} \left(   \sum_{\lambda=1}^n \tilde{f}_{ji}\left(\tilde{Y}_{i\beta \gamma}^\lambda \right) \tilde{H}_{ij}^{\lambda \delta}  - \sum_{\sigma=1}^p \tilde{r}_{ij}^{\beta\sigma} \tilde{T}_j^\sigma \left(\tilde{H}_{ij}^{\gamma \delta} \right) - \sum_{\sigma=1}^p \sum_{\lambda=1}^n \tilde{r}_{ij}^{\beta \sigma} \tilde{H}_{ij}^{\gamma \lambda} \tilde{Y}_{j\sigma\lambda}^\delta   \right) \tilde{Y}_{j\xi \eta}^\delta e_j^\delta \notag \\
&- \sum_{\eta, \delta=1}^n \tilde{f}_{ji}\left( \tilde{Y}_{i\alpha \gamma}^\eta  \right)\left(   \sum_{\lambda=1}^n \tilde{f}_{ji}\left(\tilde{Y}_{i\beta \eta}^\lambda \right) \tilde{H}_{ij}^{\lambda \delta}  - \sum_{\sigma=1}^p \tilde{r}_{ij}^{\beta\sigma} \tilde{T}_j^\sigma \left(\tilde{H}_{ij}^{\eta \delta} \right) - \sum_{\sigma=1}^p \sum_{\lambda=1}^n \tilde{r}_{ij}^{\beta \sigma} \tilde{H}_{ij}^{\eta \lambda} \tilde{Y}_{j\sigma\lambda}^\delta \right) e_j^\delta \notag \\
&- \sum_{\delta=1}^n \sum_{\xi=1}^p \tilde{r}_{ij}^{\beta \xi}\left[ \tilde{T}_j^\xi,  \sum_{\lambda=1}^n \tilde{f}_{ji}\left(\tilde{Y}_{i\alpha \gamma}^\lambda \right) \tilde{H}_{ij}^{\lambda \delta}  - \sum_{\sigma=1}^p \tilde{r}_{ij}^{\alpha\sigma} \tilde{T}_j^\sigma \left(\tilde{H}_{ij}^{\gamma \delta} \right) - \sum_{\sigma=1}^p \sum_{\lambda=1}^n \tilde{r}_{ij}^{\alpha \sigma} \tilde{H}_{ij}^{\gamma \lambda} \tilde{Y}_{j\sigma\lambda}^\delta  \right] e_j^\delta \notag \\
&- \sum_{\eta, \delta=1}^n \sum_{\xi=1}^p \tilde{r}_{ij}^{\beta \xi}\left(  \sum_{\lambda=1}^n \tilde{f}_{ji}\left(\tilde{Y}_{i\alpha \gamma}^\lambda \right) \tilde{H}_{ij}^{\lambda \delta}  - \sum_{\sigma=1}^p \tilde{r}_{ij}^{\alpha\sigma} \tilde{T}_j^\sigma \left(\tilde{H}_{ij}^{\gamma \delta} \right) - \sum_{\sigma=1}^p \sum_{\lambda=1}^n \tilde{r}_{ij}^{\alpha \sigma} \tilde{H}_{ij}^{\gamma \lambda} \tilde{Y}_{j\sigma\lambda}^\delta \right)\tilde{Y}_{j\xi \eta}^\delta e_j^\delta \notag \\
&+ \sum_{\eta, \delta=1}^n \tilde{f}_{ji}\left(\tilde{Y}_{i\beta\gamma}^\eta \right) \left(  \sum_{\lambda=1}^n \tilde{f}_{ji}\left(\tilde{Y}_{i\alpha \eta}^\lambda \right) \tilde{H}_{ij}^{\lambda \delta}  - \sum_{\sigma=1}^p \tilde{r}_{ij}^{\alpha\sigma} \tilde{T}_j^\sigma \left(\tilde{H}_{ij}^{\eta \delta} \right) - \sum_{\sigma=1}^p \sum_{\lambda=1}^n \tilde{r}_{ij}^{\alpha \sigma} \tilde{H}_{ij}^{\eta \lambda} \tilde{Y}_{j\sigma\lambda}^\delta \right) e_j^\delta \notag \\
&- \sum_{\xi=1}^p \sum_{\delta=1}^n \tilde{f}_{ji} \left( \tilde{g}_{i\alpha\beta}^\xi  \right) \left(  \sum_{\lambda=1}^n \tilde{f}_{ji}\left(\tilde{Y}_{i\xi \gamma}^\lambda \right) \tilde{H}_{ij}^{\lambda \delta}  - \sum_{\sigma=1}^p \tilde{r}_{ij}^{\xi\sigma} \tilde{T}_j^\sigma \left(\tilde{H}_{ij}^{\gamma \delta} \right) - \sum_{\sigma=1}^p \sum_{\lambda=1}^n \tilde{r}_{ij}^{\xi \sigma} \tilde{H}_{ij}^{\gamma \lambda} \tilde{Y}_{j\sigma\lambda}^\delta\right) e_j^\delta \notag
\end{align}}}
Then from $(\ref{sv13})$ and $(\ref{sv14})$ we have
{\Small{\begin{align*}
&t\left(S_j^i - S_i\right)\left(T_{0i}^\alpha \wedge  T_{0i}^\beta\right)\left(e_i^\gamma\right)+ t\nabla_{\mathscr{H}om}\left(Q_{ij}\right)\left(T_{0i}^\alpha \wedge T_{0i}^\beta \right) \left(e_i^\gamma\right)\\
&=  \sum_{\sigma,\eta=1}^p \sum_{\xi, \delta=1}^n \tilde{r}_{ij}^{\alpha \sigma} \tilde{r}_{ij}^{\beta \eta} \tilde{H}_{ij}^{\gamma \xi} \tilde{T}_{j}^\sigma \left( \tilde{Y}_{j\eta \xi}^\delta \right) e_j^\delta +\sum_{\sigma,\eta=1}^p \sum_{\xi, \delta,\lambda=1}^n  \cancelto{1}{\tilde{r}_{ij}^{\alpha \sigma} \tilde{r}_{ij}^{\beta \eta} \tilde{H}_{ij}^{\gamma \xi} \tilde{Y}_{j\eta\xi}^\lambda \tilde{Y}_{j\sigma \lambda}^\delta e_j^\delta} - \sum_{\sigma,\eta=1}^p \sum_{\xi, \delta=1}^n \tilde{r}_{ij}^{\alpha \sigma} \tilde{r}_{ij}^{\beta \eta} \tilde{H}_{ij}^{\gamma \xi} \tilde{T}_{j}^\eta \left( \tilde{Y}_{j\sigma \xi}^\delta \right) e_j^\delta\\
&  -   \sum_{\sigma,\eta=1}^p \sum_{\xi, \delta,\lambda =1}^n  \cancelto{2}{\tilde{r}_{ij}^{\alpha \sigma} \tilde{r}_{ij}^{\beta \eta} \tilde{H}_{ij}^{\gamma \xi}\tilde{Y}_{j\sigma \xi}^\lambda \tilde{Y}_{j\eta \lambda}^\delta } e_j^\delta - \sum_{\sigma,\eta=1}^p \sum_{\xi, \delta,\lambda=1}^n \tilde{r}_{ij}^{\alpha \sigma} \tilde{r}_{ij}^{\beta \eta} \tilde{H}_{ij}^{\gamma \xi}\tilde{g}_{j\sigma\eta}^\lambda \tilde{Y}_{j\lambda \xi }^\delta e_j^\delta\\
&- \sum_{\delta, \eta=1}^n \sum_{\sigma=1}^n \bcancel{\tilde{r}_{ij}^{\alpha \sigma} \tilde{T}_j^\sigma\left(  \tilde{f}_{ji}\left( \tilde{Y}_{i\beta\gamma}^\eta   \right)   \right) \tilde{H}_{ij}^{\eta \delta} e_j^\delta } + t \sum_{ \eta=1}^n \left[ -W_{ij}^\alpha , R_{i\beta \gamma}^\eta \right] e_i^\eta - \sum_{\delta, \eta,\lambda=1}^n \cancel{\tilde{f}_{ji}\left( \tilde{Y}_{i\beta\gamma}^\lambda \right) \tilde{f}_{ji}\left( \tilde{Y}_{i\alpha \lambda}^\eta \right) \tilde{H}_{ij}^{\eta \delta} }e_j^\delta\\
&+ \sum_{\delta, \eta=1}^n \sum_{\tau=1}^p \xcancel{ \tilde{r}_{ij}^{\beta \tau} \tilde{T}_j^\tau\left( \tilde{f}_{ji}\left( \tilde{Y}_{i\alpha \gamma}^\eta \right)   \right) \tilde{H}_{ij}^{\eta \delta} }e_j^\delta - t \sum_{\eta=1}^n \left[ - W_{ij}^\beta, R_{i\alpha \gamma}^\eta\right] e_i^\eta + \sum_{\delta, \eta, \lambda=1}^n \cancel{\tilde{f}_{ji}\left( \tilde{Y}_{i\alpha \gamma}^\lambda \right) \tilde{f}_{ji}\left( \tilde{Y}_{i\beta\lambda}^\eta \right) \tilde{H}_{ij}^{\eta \delta}} e_j^\delta \\
& + \sum_{\delta, \eta=1}^n \sum_{\xi=1}^p \cancel{ \tilde{f}_{ji}\left( \tilde{g}_{i\alpha\beta}^\xi \right) \tilde{f}_{ji}\left( \tilde{Y}_{i\xi \gamma}^\eta \right) \tilde{H}_{ij}^{\eta \delta} }e_j^\delta + \sum_{\delta=1}^n \sum_{\sigma, \eta=1}^p \tilde{r}_{ij}^{\alpha \sigma}\tilde{r}_{ij}^{\beta \eta}\left[\left[ \tilde{T}_j^\sigma, \tilde{T}_j^\eta\right] , \tilde{H}_{ij}^{\gamma \delta} \right]e_j^\delta - \sum_{\delta=1}^n \sum_{\sigma, \eta,\xi=1}^p \tilde{r}_{ij}^{\alpha \sigma}\tilde{r}_{ij}^{\beta \eta} \tilde{g}_{j\sigma \eta}^\xi \left[ \tilde{T}_j^\xi, \tilde{H}_{ij}^{\gamma \delta} \right]e_j^\delta \\
&+ \sum_{\delta=1}^n \sum_{\xi=1}^p \tilde{r}_{ij}^{\alpha \xi} \left[ T_j^\xi,  \sum_{\lambda=1}^n  \bcancel{\tilde{f}_{ji}\left(\tilde{Y}_{i\beta \gamma}^\lambda \right) \tilde{H}_{ij}^{\lambda \delta} }  - \sum_{\sigma=1}^p \tilde{r}_{ij}^{\beta\sigma} \tilde{T}_j^\sigma \left(\tilde{H}_{ij}^{\gamma \delta} \right) - \sum_{\sigma=1}^p \sum_{\lambda=1}^n \tilde{r}_{ij}^{\beta \sigma} \tilde{H}_{ij}^{\gamma \lambda} \tilde{Y}_{j\sigma\lambda}^\delta \right] e_j^\delta\\
&+ \sum_{\eta, \delta=1}^n \sum_{\xi=1}^p \tilde{r}_{ij}^{\alpha \xi} \left(   \sum_{\lambda=1}^n \cancelto{3}{ \tilde{f}_{ji}\left(\tilde{Y}_{i\beta \gamma}^\lambda \right) \tilde{H}_{ij}^{\lambda \eta}}  - \sum_{\sigma=1}^p \tilde{r}_{ij}^{\beta\sigma} \tilde{T}_j^\sigma \left(\tilde{H}_{ij}^{\gamma \eta} \right) - \sum_{\sigma=1}^p \sum_{\lambda=1}^n \cancelto{1}{\tilde{r}_{ij}^{\beta \sigma} \tilde{H}_{ij}^{\gamma \lambda} \tilde{Y}_{j\sigma\lambda}^\eta}   \right) \tilde{Y}_{j\xi \eta}^\delta e_j^\delta\\
&- \sum_{\eta, \delta=1}^n \tilde{f}_{ji}\left( \tilde{Y}_{i\alpha \gamma}^\eta  \right)\left(  \cancel{ \sum_{\lambda=1}^n \tilde{f}_{ji}\left(\tilde{Y}_{i\beta \eta}^\lambda \right) \tilde{H}_{ij}^{\lambda \delta}}  - \sum_{\sigma=1}^p \xcancel{ \tilde{r}_{ij}^{\beta\sigma} \tilde{T}_j^\sigma \left(\tilde{H}_{ij}^{\eta \delta} \right) } - \sum_{\sigma=1}^p \sum_{\lambda=1}^n \cancelto{4}{\tilde{r}_{ij}^{\beta \sigma} \tilde{H}_{ij}^{\eta \lambda} \tilde{Y}_{j\sigma\lambda}^\delta  } \right) e_j^\delta\\
&- \sum_{\delta=1}^n \sum_{\xi=1}^p \tilde{r}_{ij}^{\beta \xi}\left[ \tilde{T}_j^\xi,  \sum_{\lambda=1}^n \xcancel{\tilde{f}_{ji}\left(\tilde{Y}_{i\alpha \gamma}^\lambda \right) \tilde{H}_{ij}^{\lambda \delta} } - \sum_{\sigma=1}^p \tilde{r}_{ij}^{\alpha\sigma} \tilde{T}_j^\sigma \left(\tilde{H}_{ij}^{\gamma \delta} \right) - \sum_{\sigma=1}^p \sum_{\lambda=1}^n \tilde{r}_{ij}^{\alpha \sigma} \tilde{H}_{ij}^{\gamma \lambda} \tilde{Y}_{j\sigma\lambda}^\delta  \right] e_j^\delta\\
&- \sum_{\eta, \delta=1}^n \sum_{\xi=1}^p \tilde{r}_{ij}^{\beta \xi}\left(  \sum_{\lambda=1}^n \cancelto{4}{ \tilde{f}_{ji}\left(\tilde{Y}_{i\alpha \gamma}^\lambda \right) \tilde{H}_{ij}^{\lambda \delta} }  - \sum_{\sigma=1}^p \tilde{r}_{ij}^{\alpha\sigma} \tilde{T}_j^\sigma \left(\tilde{H}_{ij}^{\gamma \delta} \right) - \sum_{\sigma=1}^p \sum_{\lambda=1}^n \cancelto{2}{\tilde{r}_{ij}^{\alpha \sigma} \tilde{H}_{ij}^{\gamma \lambda} \tilde{Y}_{j\sigma\lambda}^\eta } \right)\tilde{Y}_{j\xi \eta}^\delta e_j^\delta\\
&+ \sum_{\eta, \delta=1}^n \tilde{f}_{ji}\left(\tilde{Y}_{i\beta\gamma}^\eta \right) \left(  \cancel{ \sum_{\lambda=1}^n \tilde{f}_{ji}\left(\tilde{Y}_{i\alpha \eta}^\lambda \right) \tilde{H}_{ij}^{\lambda \delta} } - \sum_{\sigma=1}^p \bcancel{ \tilde{r}_{ij}^{\alpha\sigma} \tilde{T}_j^\sigma \left(\tilde{H}_{ij}^{\eta \delta} \right)} - \sum_{\sigma=1}^p \sum_{\lambda=1}^n \cancelto{3}{ \tilde{r}_{ij}^{\alpha \sigma} \tilde{H}_{ij}^{\eta \lambda} \tilde{Y}_{j\sigma\lambda}^\delta } \right) e_j^\delta\\
&- \sum_{\xi=1}^p \sum_{\delta=1}^n \tilde{f}_{ji} \left( \tilde{g}_{i\alpha\beta}^\xi  \right) \left(  \cancel{\sum_{\lambda=1}^n \tilde{f}_{ji}\left(\tilde{Y}_{i\xi \gamma}^\lambda \right) \tilde{H}_{ij}^{\lambda \delta} } - \sum_{\sigma=1}^p \tilde{r}_{ij}^{\xi\sigma} \tilde{T}_j^\sigma \left(\tilde{H}_{ij}^{\gamma \delta} \right) - \sum_{\sigma=1}^p \sum_{\lambda=1}^n \tilde{r}_{ij}^{\xi \sigma} \tilde{H}_{ij}^{\gamma \lambda} \tilde{Y}_{j\sigma\lambda}^\delta\right) e_j^\delta
\end{align*}}}
Then we have
{\small{\begin{align*}
&t\left(S_j^i - S_i\right)\left(T_{0i}^\alpha \wedge  T_{0i}^\beta\right)\left(e_i^\gamma\right)+ t\nabla_{\mathscr{H}om}(Q_{ij})\left(T_{0i}^\alpha \wedge T_{0i}^\beta \right) \left(e_i^\gamma\right)\\
&=  \sum_{\sigma,\eta=1}^p \sum_{\xi, \delta=1}^n \tilde{r}_{ij}^{\alpha \sigma} \tilde{r}_{ij}^{\beta \eta} \tilde{H}_{ij}^{\gamma \xi} \tilde{T}_{j}^\sigma \left( \tilde{Y}_{j\eta \xi}^\delta \right) e_j^\delta - \sum_{\sigma,\eta=1}^p \sum_{\xi, \delta=1}^n \tilde{r}_{ij}^{\alpha \sigma} \tilde{r}_{ij}^{\beta \eta} \tilde{H}_{ij}^{\gamma \xi} \tilde{T}_{j}^\eta \left( \tilde{Y}_{j\sigma \xi}^\delta \right) e_j^\delta  - \sum_{\sigma,\eta=1}^p \sum_{\xi, \delta,\lambda=1}^n \tilde{r}_{ij}^{\alpha \sigma} \tilde{r}_{ij}^{\beta \eta} \tilde{H}_{ij}^{\gamma \xi}\tilde{g}_{j\sigma\eta}^\lambda \tilde{Y}_{j\lambda \xi }^\delta e_j^\delta\\
& + t \sum_{ \eta=1}^n \left[ -W_{ij}^\alpha , R_{i\beta \gamma}^\eta \right] e_i^\eta - t \sum_{\eta=1}^n \left[ - W_{ij}^\beta, R_{i\alpha \gamma}^\eta\right] e_i^\eta  \\
& + \sum_{\delta=1}^n \sum_{\sigma, \eta=1}^p \tilde{r}_{ij}^{\alpha \sigma}\tilde{r}_{ij}^{\beta \eta}\left[\left[ \tilde{T}_j^\sigma, \tilde{T}_j^\eta\right] , \tilde{H}_{ij}^{\gamma \delta} \right]e_j^\delta - \sum_{\delta=1}^n \sum_{\sigma, \eta,\xi=1}^p \tilde{r}_{ij}^{\alpha \sigma}\tilde{r}_{ij}^{\beta \eta} \tilde{g}_{j\sigma \eta}^\xi \left[ \tilde{T}_j^\xi, \tilde{H}_{ij}^{\gamma \delta} \right]e_j^\delta \\
&+ \sum_{\delta=1}^n \sum_{\xi=1}^p \tilde{r}_{ij}^{\alpha \xi} \left[ T_j^\xi,   - \sum_{\sigma=1}^p \tilde{r}_{ij}^{\beta\sigma} \tilde{T}_j^\sigma \left(\tilde{H}_{ij}^{\gamma \delta} \right) - \sum_{\sigma=1}^p \sum_{\lambda=1}^n \tilde{r}_{ij}^{\beta \sigma} \tilde{H}_{ij}^{\gamma \lambda} \tilde{Y}_{j\sigma\lambda}^\delta \right] e_j^\delta + \sum_{\eta, \delta=1}^n \sum_{\xi=1}^p \tilde{r}_{ij}^{\alpha \xi} \left(  - \sum_{\sigma=1}^p \tilde{r}_{ij}^{\beta\sigma} \tilde{T}_j^\sigma \left(\tilde{H}_{ij}^{\gamma \eta} \right)   \right) \tilde{Y}_{j\xi \eta}^\delta e_j^\delta\\
&- \sum_{\delta=1}^n \sum_{\xi=1}^p \tilde{r}_{ij}^{\beta \xi}\left[ \tilde{T}_j^\xi,  - \sum_{\sigma=1}^p \tilde{r}_{ij}^{\alpha\sigma} \tilde{T}_j^\sigma \left(\tilde{H}_{ij}^{\gamma \delta} \right) - \sum_{\sigma=1}^p \sum_{\lambda=1}^n \tilde{r}_{ij}^{\alpha \sigma} \tilde{H}_{ij}^{\gamma \lambda} \tilde{Y}_{j\sigma\lambda}^\delta  \right] e_j^\delta - \sum_{\eta, \delta=1}^n \sum_{\xi=1}^p \tilde{r}_{ij}^{\beta \xi}\left(   - \sum_{\sigma=1}^p \tilde{r}_{ij}^{\alpha\sigma} \tilde{T}_j^\sigma \left(\tilde{H}_{ij}^{\gamma \delta} \right)  \right)\tilde{Y}_{j\xi \eta}^\delta e_j^\delta\\
&- \sum_{\xi=1}^p \sum_{\delta=1}^n \tilde{f}_{ji} \left( \tilde{g}_{i\alpha\beta}^\xi  \right) \left(  - \sum_{\sigma=1}^p \tilde{r}_{ij}^{\xi\sigma} \tilde{T}_j^\sigma \left(\tilde{H}_{ij}^{\gamma \delta} \right) - \sum_{\sigma=1}^p \sum_{\lambda=1}^n \tilde{r}_{ij}^{\xi \sigma} \tilde{H}_{ij}^{\gamma \lambda} \tilde{Y}_{j\sigma\lambda}^\delta\right) e_j^\delta
\end{align*}}}
We continue the computation. Then
{\small{\begin{align*}
&= - \sum_{\delta, \sigma=1}^p \sum_{\xi=1}^n \tilde{r}_{ij}^{\alpha \xi} \tilde{T}_j^\xi\left( \tilde{r}_{ij}^{\beta \sigma} \right)\left(\tilde{T}_j^\sigma\left(\tilde{H}_{ij}^{\gamma \delta} \right) +  \sum_{\lambda=1}^n \tilde{H}_{ij}^{\gamma \lambda} \tilde{Y}_{j\sigma \lambda}^\delta  \right) e_j^\delta + \sum_{\delta, \sigma=1}^p \sum_{\xi=1}^n \tilde{r}_{ij}^{\beta \xi} \tilde{T}_j^\xi\left( \tilde{r}_{ij}^{\alpha \sigma } \right)\left(\tilde{T}_j^\sigma\left(\tilde{H}_{ij}^{\gamma \delta} \right) +  \sum_{\lambda=1}^n \tilde{H}_{ij}^{\gamma \lambda} \tilde{Y}_{j\sigma \lambda}^\delta  \right) e_j^\delta \\
&- \sum_{\delta=1}^n \tilde{r}_{ij}^{\alpha \sigma} \tilde{r}_{ij}^{\beta \eta} \tilde{g}_{j\sigma \eta}^\lambda\left( \tilde{T}_j^\lambda \left(\tilde{H}_{ij}^{\gamma \delta} \right) + \sum_{\xi=1}^n \tilde{H}_{ij}^{\gamma \xi} \tilde{Y}_{j\lambda \xi}^\delta    \right) e_j^\delta + \sum_{\xi, \sigma=1}^p \sum_{\delta=1}^n \tilde{f}_{ji} \left( \tilde{g}_{i\alpha\beta}^\xi  \right) \tilde{r}_{ij}^{\xi \sigma} \left(  \tilde{T}_j^\sigma \left(\tilde{H}_{ij}^{\gamma \delta} \right) + \sum_{\lambda=1}^n \tilde{H}_{ij}^{\gamma \lambda} \tilde{Y}_{j\sigma\lambda}^\delta\right) e_j^\delta \\
&+ t \sum_{ \eta=1}^n \left[ -W_{ij}^\alpha , R_{i\beta \gamma}^\eta \right] e_i^\eta - t \sum_{\eta=1}^n \left[ - W_{ij}^\beta, R_{i\alpha \gamma}^\eta\right] e_i^\eta\\
&= - \sum_{\delta=1}^n \sum_{\xi=1}^p t  B_{ij}^{\alpha \beta \xi}  \left( \left[ T_{0j}^\xi , G_{ij}^{\gamma \delta} \right]  + \sum_{\lambda=1}^n G_{ij}^{\gamma \lambda} Y_{0j\xi \lambda}^\delta          \right) e_j^\delta + t \sum_{ \eta=1}^n \left[ -W_{ij}^\alpha , R_{i\beta \gamma}^\eta \right] e_i^\eta - t \sum_{\eta=1}^n \left[ - W_{ij}^\beta, R_{i\alpha \gamma}^\eta\right] e_i^\eta \\
&= - \sum_{\xi=1}^p t B_{ij}^{\alpha \beta \xi } \left\{ T_{0j}^\xi, e_i^\gamma\right\}_G + t \sum_{ \eta=1}^n \left[ -W_{ij}^\alpha , R_{i\beta \gamma}^\eta \right] e_i^\eta - t \sum_{\eta=1}^n \left[ - W_{ij}^\beta, R_{i\alpha \gamma}^\eta\right] e_i^\eta\\
&= - t \left\{ B_{ij} \left(T_{0i}^\alpha \wedge T_{0i}^\beta\right), e_i^\gamma\right\}_G + t \sum_{ \eta=1}^n \left[ -W_{ij}^\alpha , R_{i\beta \gamma}^\eta \right] e_i^\eta - t \sum_{\eta=1}^n \left[ - W_{ij}^\beta, R_{i\alpha \gamma}^\eta\right] e_i^\eta
\end{align*}}}
Here we recall $(\ref{si2})$ and $(\ref{sv15})$. Since we are working on $U_{ij}\subset U_i$, we see that from Part II we have
\begin{align*}
\tilde{P}_i\left(  T_{0i}^\alpha \wedge T_{0i}^\beta\right) - \tilde{P}_j \left( T_{0i}^\alpha \wedge T_{0i}^\beta \right) - \tilde{D}_1\left( - \tilde{W}_{ij} \right)\left( T_{0i}^\alpha \wedge T_{0i}^\beta \right) =  B_{ij}\left( T_{0i}^\alpha \wedge T_{0i}^\beta \right)
\end{align*}
Hence $-\delta\left( \left\{ \overline{\left(- S_i, \tilde{P}_i \right) } \right\} \right)+ d_G^1\left( \left\{\overline{\left( Q_{ij}, - \tilde{W}_{ij} \right) } \right\} \right)=0 \in \Gamma\left( U_{ij}, \frac{\mathcal{E}_G^2}{\mathcal{G}_G^2} \right)$. Next we show that $-\delta\left( \left\{\overline{\left( Q_{ij}, - \tilde{W}_{ij} \right)} \right\} \right) + d_G^0\left(\left\{\left( h_{ijk}, \tilde{d}_{ijk} \right) \right\} \right)=0$.  In fact, first we note that $\left( Q_{jk}, - \tilde{W}_{jk} \right)$ is translated into $\left( Q_{jk}^i, - \tilde{W}_{jk} \right)$ on $U_i$ where
\begin{align*}
Q_{jk}^i\left(T_{0i}^\alpha \right)\left( e_i^\gamma \right)= Q_{jk}\left( T_{0i}^\alpha\right)\left( e_i^\gamma \right) - \sum_{\eta=1}^p \left[ - \tilde{W}_{jk}\left( T_{0i}^\alpha \right) , G_{ij}^{\gamma \eta} \right] e_j^\eta = \sum_{\eta,\delta=1}^n\sum_{\beta=1}^p r_{0ij}^{\alpha\beta} G_{ij}^{\gamma \eta} Q_{jk}^{ \beta \eta\delta} e_k^\delta + \sum_{\eta=1}^n \sum_{\beta=1}^p r_{0ij}^{\alpha\beta}\left[ W_{jk}^\beta, G_{ij}^{\gamma \eta}\right] e_j^\eta
\end{align*}
Then we have
{\small{\begin{align*}
&t\left(Q_{ij}- Q_{ik}+ Q_{jk}^i\right)\left(T_{0i}^\alpha\right)\left(e_i^\gamma\right)= tQ_{ij}\left(T_{0i}^\alpha\right)\left(e_i^\gamma\right)- tQ_{ik}\left(T_{0i}^\alpha\right)\left(e_i^\gamma\right) + \sum_{\beta=1}^p\sum_{\eta=1}^n \tilde{r}_{ij}^{\alpha\beta} \tilde{H}_{ij}^{\gamma \eta} t Q_{jk}\left(T_{0j}^\beta\right)\left(e_j^\eta\right) + \sum_{\eta=1}^n \sum_{\beta=1}^p r_{0ij}^{\alpha \beta} \left[ tW_{jk}^\beta , G_{ij}^{\gamma \eta} \right] e_j^\eta\\
&=\sum_{\eta=1}^n tQ_{ij}^{\alpha \gamma\eta} e_j^\eta - \sum_{\delta=1}^n tQ_{ik}^{\alpha \gamma\delta}e_k^\delta + \sum_{\beta=1}^p\sum_{\delta,\eta=1}^n \tilde{r}_{ij}^{\alpha\beta} \tilde{H}_{ij}^{\gamma \eta} t Q_{jk}^{\beta \eta \delta} e_k^\delta + \sum_{\eta=1}^n \sum_{\beta=1}^p r_{0ij}^{\alpha \beta} \left[ tW_{jk}^\beta , G_{ij}^{\gamma \eta} \right] e_j^\eta\\
&=\sum_{\delta=1}^n\sum_{\eta=1}^n \tilde{f}_{kj}\left( tQ_{ij}^{\alpha \gamma\eta} \right) \tilde{H}_{jk}^{\eta \delta}e_k^\delta  - \sum_{\delta=1}^n tQ_{ik}^{\alpha \gamma\delta}e_k^\delta + \sum_{\beta=1}^p\sum_{\delta, \eta=1}^n \tilde{f}_{kj}\left( r_{ij}^{\alpha\beta}\right)\tilde{f}_{kj}\left( \tilde{H}_{ij}^{\gamma \eta} \right) t Q_{jk}^{\beta \eta \delta} e_k^\delta + \sum_{\eta=1}^n \sum_{\beta=1}^p r_{0ij}^{\alpha \beta} \left[ tW_{jk}^\beta , G_{ij}^{\gamma \eta} \right] e_j^\eta\\
&=\sum_{\delta, \eta=1}^n \tilde{f}_{kj} \left( \sum_{\beta=1}^n \tilde{f}_{ji}\left( \tilde{Y}_{i\alpha \gamma}^\beta\right) \tilde{H}_{ij}^{\beta \eta}- \sum_{\sigma=1}^p \tilde{r}_{ij}^{\alpha \sigma} \tilde{T}_{j}^\sigma \left( \tilde{H}_{ij}^{\gamma \eta} \right)  - \sum_{\beta=1}^p \sum_{\sigma=1}^n \tilde{r}_{ij}^{\alpha\beta} \tilde{H}_{ij}^{\gamma \sigma} \tilde{Y}_{j\beta \sigma}^\eta\right)\tilde{H}_{jk}^{\eta \delta} e_k^\delta  \\
&- \sum_{\delta=1}^n \left(\sum_{\beta=1}^n \tilde{f}_{ki}\left( \tilde{Y}_{i\alpha \gamma}^\beta\right) \tilde{H}_{ik}^{\beta \delta}- \sum_{\sigma=1}^p \tilde{r}_{ik}^{\alpha \sigma} \tilde{T}_k^\sigma\left( \tilde{H}_{ik}^{\gamma \delta} \right) - \sum_{\beta=1}^p \sum_{\eta=1}^n \tilde{r}_{ik}^{\alpha\beta} \tilde{H}_{ik}^{\gamma \eta} \tilde{Y}_{k\beta \eta}^\delta \right) e_k^\delta + \sum_{\eta=1}^n \sum_{\beta=1}^p r_{0ij}^{\alpha \beta} \left[ tW_{jk}^\beta , G_{ij}^{\gamma \eta} \right] e_j^\eta\\
&+ \sum_{\beta=1}^p \sum_{\delta, \eta = 1 }^n \tilde{f}_{kj}\left( \tilde{r}_{ij}^{\alpha\beta} \right) \tilde{f}_{kj}\left(\tilde{H}_{ij}^{\gamma \eta}\right) \left( \sum_{\xi=1}^n  \tilde{f}_{kj}\left(\tilde{Y}_{j\beta \eta}^\xi \right) \tilde{H}_{jk}^{\xi \delta}- \sum_{\sigma=1}^p \tilde{r}_{jk}^{\beta \sigma} \tilde{T}_{k}^\sigma \left( \tilde{H}_{jk}^{\eta \delta} \right) - \sum_{\xi=1}^p \sum_{\sigma=1}^n \tilde{r}_{jk}^{\beta\xi} \tilde{H}_{jk}^{\eta \sigma} \tilde{Y}_{k\xi \sigma}^\delta    \right)  e_k^\delta
\end{align*}}}
Then we have
{\Small{\begin{align*}
&t\left(Q_{ij}- Q_{ik}+ Q_{jk}^i\right)\left(T_{0i}^\alpha\right)\left(e_i^\gamma\right) \\
&= \sum_{\delta, \eta, \beta=1}^n \tilde{f}_{kj}\tilde{f}_{ji}\left(\tilde{Y}_{i\alpha \gamma}^\beta  \right)\tilde{f}_{kj}\left( \tilde{H}_{ij}^{\beta \eta} \right) \tilde{H}_{jk}^{\eta \delta} e_k^\delta - \sum_{\delta, \eta=1}^n \sum_{\sigma=1}^p \tilde{f}_{kj}\left(\tilde{r}_{ij}^{\alpha \sigma} \right) \theta_{kj}^* \tilde{T}_j^\sigma\left( \tilde{f}_{kj}\left(\tilde{H}_{ij}^{\gamma \eta} \right)\right) \tilde{H}_{jk}^{\eta \delta} e_k^\delta \\
& - \sum_{\delta, \eta, \sigma=1}^n \sum_{\beta=1}^p \tilde{f}_{kj}\left(\tilde{r}_{ij}^{\alpha\beta} \right) \tilde{f}_{kj}\left( \tilde{H}_{ij}^{\gamma \sigma}\right) \tilde{f}_{kj}\left( \tilde{Y}_{j\beta \sigma}^\eta \right) \cancel{\tilde{H}_{jk}^{\eta \delta} e_k^\delta } -\sum_{\delta, \beta=1}^n \tilde{f}_{ki}\left( \tilde{Y}_{i\alpha \gamma}^\beta \right) \tilde{H}_{ik}^{\beta \delta} e_k^\delta + \sum_{\delta=1}^n \sum_{\sigma=1}^p \tilde{r}_{ik}^{\alpha \sigma} \tilde{T}_k^\sigma\left( \tilde{H}_{ik}^{\gamma \delta} \right) e_k^\delta + \sum_{\delta,\eta=1}^n \sum_{\beta=1}^p \tilde{r}_{ik}^{\alpha\beta} \tilde{H}_{ik}^{\gamma \eta} \tilde{Y}_{k\beta \eta}^\delta e_k^\delta \\
&- \sum_{\eta=1}^n \sum_{\beta=1}^p r_{0ij}^{\alpha \beta} \left[ tW_{jk}^\beta , G_{ij}^{\gamma \eta} \right] e_j^\eta + \sum_{\beta=1}^p \sum_{\delta, \eta, \xi=1}^n \tilde{f}_{kj}\left(\tilde{r}_{ij}^{\alpha\beta} \right)\tilde{f}_{kj}\left( \tilde{H}_{ij}^{\gamma \eta} \right)\tilde{f}_{kj}\left( \tilde{Y}_{j\beta \eta}^\xi \right) \cancel{ \tilde{H}_{jk}^{\xi \delta} e_k^\delta } - \sum_{\beta, \sigma=1}^p \sum_{\delta , \eta=1}^n \tilde{f}_{kj}\left( \tilde{r}_{ij}^{\alpha\beta} \right) \tilde{f}_{kj}\left( \tilde{H}_{ij}^{\gamma \eta} \right) \tilde{r}_{jk}^{\beta \sigma} \tilde{T}_k^\sigma \left(  \tilde{H}_{jk}^{\eta \delta}  \right)\\
& - \sum_{\beta, \xi=1}^p \sum_{\delta , \eta , \sigma=1}^n \tilde{f}_{kj}\left( \tilde{r}_{ij}^{\alpha\beta} \right) \tilde{f}_{kj}\left( \tilde{H}_{ij}^{\gamma \eta} \right)\tilde{r}_{jk}^{\beta \xi} \tilde{H}_{jk}^{\eta \sigma} \tilde{Y}_{k\xi \sigma}^\delta e_k^\delta
\end{align*}}}
We continue the computation. Since $\tilde{f}_{ij}\tilde{f}_{jk}= \tilde{f}_{ik} + t d_{ijk}$, we have $\tilde{f}_{ki}= \tilde{f}_{kj}\tilde{f}_{ji}+ t d_{ijk}$, so that we have
\begin{align}\label{sv17}
&t\left(Q_{ij}- Q_{ik}+ Q_{jk}^i\right)\left(T_{0i}^\alpha\right)\left(e_i^\gamma\right)\\
&= \sum_{\delta , \eta, \beta=1}^n \tilde{f}_{ki}\left(\tilde{Y}_{i\alpha \gamma}^\beta  \right) \tilde{f}_{kj}\left( \tilde{H}_{ij}^{\beta \eta} \right) \tilde{H}_{jk}^{\eta \delta} e_k^\delta - \sum_{\beta=1}^n t\left[ d_{ijk},  R_{i\alpha\gamma}^\beta  \right] e_i^\beta - \sum_{\delta, \eta=1}^n \sum_{\sigma , \xi=1}^p \tilde{f}_{kj}\left( \tilde{r}_{ij}^{\alpha \sigma} \right) \tilde{r}_{jk}^{\sigma \xi} \tilde{T}_k^\xi\left( \tilde{f}_{kj}\left(\tilde{H}_{ij}^{\gamma \eta}\right) \right) \tilde{H}_{jk}^{\eta \delta} e_k^\delta \notag \\
&-\sum_{\delta, \beta=1}^n \tilde{f}_{ki}\left( \tilde{Y}_{i\alpha \gamma}^\beta \right) \tilde{H}_{ik}^{\beta \delta} e_k^\delta + \sum_{\delta=1}^n \sum_{\sigma=1}^p \tilde{r}_{ik}^{\alpha \sigma} \tilde{T}_k^\sigma\left( \tilde{H}_{ik}^{\gamma \delta} \right) e_k^\delta + \sum_{\delta,\eta=1}^n \sum_{\beta=1}^p \tilde{r}_{ik}^{\alpha\beta} \tilde{H}_{ik}^{\gamma \eta} \tilde{Y}_{k\beta \eta}^\delta e_k^\delta \notag \\
& - \sum_{\beta, \sigma=1}^p \sum_{\delta , \eta=1}^n \tilde{f}_{kj}\left( \tilde{r}_{ij}^{\alpha\beta} \right) \tilde{f}_{kj}\left( \tilde{H}_{ij}^{\gamma \eta} \right) \tilde{r}_{jk}^{\beta \sigma} \tilde{T}_k^\sigma \left(  \tilde{H}_{jk}^{\eta \delta}  \right) - \sum_{\beta, \xi=1}^p \sum_{\delta , \eta , \sigma=1}^n \tilde{f}_{kj}\left( \tilde{r}_{ij}^{\alpha\beta} \right) \tilde{f}_{kj}\left( \tilde{H}_{ij}^{\gamma \eta} \right)\tilde{r}_{jk}^{\beta \xi} \tilde{H}_{jk}^{\eta \sigma} \tilde{Y}_{k\xi \sigma}^\delta e_k^\delta \notag
\end{align}
On the other hand, we note that
{\small{\begin{align} \label{sv18}
&t\nabla_G^0 \left(h_{ijk}\right)\left(T_{0i}^\alpha\right)\left(e_i^\gamma\right)=t \left\{ T_{0i}^\alpha, h_{ijk}\right\}_{\mathscr{H}om}\left(e_i^\gamma\right)=t\left\{ T_{0i}^\alpha, h_{ijk}\left(e_i^\gamma\right)\right\}_G -t h_{ijk}\left(\sum_{\eta=1}^n \tilde{Y}_{i\alpha \gamma}^\eta e_i^\eta   \right)=\left\{ T_{0i}^\alpha, \sum_{\delta=1}^n th_{ijk}^{\gamma \delta} e_k^\delta \right\}_G - \sum_{\eta,\delta=1}^n \tilde{Y}_{i\alpha \gamma}^\eta t h_{ijk}^{\eta \delta} e_k^\delta \\
&= \sum_{\delta=1}^n \left\{ T_{0i}^\alpha , \left( \tilde{H}_{ik}^{\gamma \delta} - \sum_{\beta=1}^n \tilde{f}_{kj}\left( \tilde{H}_{ij}^{\gamma \beta} \right) \tilde{H}_{jk}^{\beta \delta}            \right)        e_k^\delta     \right\}_G - \sum_{\eta, \delta=1}^n \tilde{f}_{ki}\left(\tilde{Y}_{i\alpha \gamma}^\eta\right) \left(  \tilde{H}_{ik}^{\eta \delta} - \sum_{\beta=1}^n \tilde{f}_{kj}\left(\tilde{H}_{ij}^{\eta \beta}  \right) \tilde{H}_{jk}^{\beta \delta}     \right) e_k^\delta \notag \\
&=\sum_{\delta=1}^n \left[ \sum_{\eta, \xi=1}^p\tilde{f}_{kj}\left(r_{ij}^{\alpha \eta} \right)\tilde{r}_{jk}^{\eta \xi} \tilde{T}_{k}^\xi, \tilde{H}_{ik}^{\gamma \delta}- \sum_{\beta=1}^n \tilde{f}_{kj}\left( \tilde{H}_{ij}^{\gamma \beta} \right) \tilde{H}_{jk}^{\beta \delta}\right] e_k^\delta + \sum_{\delta,\eta=1}^n\sum_{\xi=1}^p \tilde{r}_{ik}^{\alpha \xi}\left( \tilde{H}_{ik}^{\gamma \delta}  - \sum_{\beta=1}^n \tilde{f}_{kj} \left( \tilde{H}_{ij}^{\gamma \beta} \right) \tilde{H}_{jk}^{\beta \delta}\right)\tilde{Y}_{k\xi \delta}^\eta e_k^\eta \notag \\
&  - \sum_{\eta, \delta=1}^n \tilde{f}_{ki}\left( \tilde{Y}_{i\alpha \gamma}^\eta\right) \left(  \tilde{H}_{ik}^{\eta \delta} - \sum_{\beta=1}^n \tilde{f}_{kj}\left( \tilde{H}_{ij}^{\eta \beta}\right) \tilde{H}_{jk}^{\beta \delta}     \right) e_k^\delta \notag \\
&= \sum_{\delta=1}^n \sum_{\eta, \xi=1}^p \tilde{f}_{kj}\left(\tilde{r}_{ij}^{\alpha \eta} \right) \tilde{r}_{jk}^{\eta \xi} \tilde{T}_k^\xi\left(  \tilde{H}_{ik}^{\gamma \delta}  \right) e_k^\delta - \sum_{ \delta, \beta=1}^n \sum_{\eta, \xi=1}^p \tilde{f}_{kj}\left(\tilde{r}_{ij}^{\alpha \eta} \right) \tilde{r}_{jk}^{\eta \xi} \tilde{T}_k^\xi\left( \tilde{f}_{kj}\left(\tilde{H}_{ij}^{\gamma \beta} \right) \right) \tilde{H}_{jk}^{\beta \delta} e_k^\delta \notag  \\
& - \sum_{\delta, \beta=1}^n \sum_{\eta, \xi=1}^p \tilde{f}_{kj}\left(\tilde{r}_{ij}^{\alpha \eta} \right) \tilde{r}_{jk}^{\eta \xi} \tilde{f}_{kj}\left( \tilde{H}_{ij}^{\gamma \beta} \right) \tilde{T}_k^\xi\left( \tilde{H}_{jk}^{\beta \delta} \right) e_k^\delta + \sum_{\delta, \eta=1}^n \sum_{\xi=1}^p \tilde{r}_{ik}^{\alpha \xi} \tilde{H}_{ik}^{\gamma \delta} \tilde{Y}_{k\xi \delta}^\eta e_k^\eta- \sum_{\delta, \eta, \beta=1}^n \sum_{\xi=1}^p \tilde{r}_{ik}^{\alpha\xi}\tilde{f}_{kj}\left( \tilde{H}_{ij}^{\gamma \beta} \right)\tilde{H}_{jk}^{\beta \delta} \tilde{Y}_{k\xi \delta}^\eta e_k^\eta \notag \\
&- \sum_{\eta, \delta=1}^n \tilde{f}_{ki}\left( \tilde{Y}_{i\alpha \gamma}^\eta \right) \tilde{H}_{ik}^{\eta \delta} e_k^\delta + \sum_{\eta,\delta, \beta=1}^n \tilde{f}_{ki}\left( \tilde{Y}_{i\alpha\gamma}^\eta \right) \tilde{f}_{kj}\left( \tilde{H}_{ij}^{\eta \beta} \right) \tilde{H}_{jk}^{\beta \delta} e_k^\delta \notag
\end{align} }}
Then from $(\ref{sv17})$ and $(\ref{sv18})$ we have
\begin{align*}
&-t\left(Q_{ij}- Q_{ik}+ Q_{jk}^i\right)\left(T_{0i}^\alpha\right)\left(e_i^\gamma\right) + t\nabla_G^0\left(h_{ijk}\right)\left(T_{0i}^\alpha\right)\left(e_i^\gamma\right)\\
&= -\sum_{\delta , \eta, \beta=1}^n \tilde{f}_{ki}\left(\tilde{Y}_{i\alpha \gamma}^\beta  \right) \tilde{f}_{kj}\left( \tilde{H}_{ij}^{\beta \eta} \right) \tilde{H}_{jk}^{\eta \delta} \cancel{e_k^\delta} +\sum_{\beta=1}^n t\left[ d_{ijk},  R_{i\alpha\gamma}^\beta  \right] e_i^\beta + \sum_{\delta, \eta=1}^n \sum_{\sigma , \xi=1}^p \tilde{f}_{kj}\left( \tilde{r}_{ij}^{\alpha \sigma} \right) \tilde{r}_{jk}^{\sigma \xi} \tilde{T}_k^\xi\left( \tilde{f}_{kj}\left(\tilde{H}_{ij}^{\gamma \eta}\right) \right) \cancel{ \tilde{H}_{jk}^{\eta \delta} e_k^\delta } \\
&+\sum_{\delta, \beta=1}^n \tilde{f}_{ki}\left( \tilde{Y}_{i\alpha \gamma}^\beta \right) \bcancel{ \tilde{H}_{ik}^{\beta \delta} e_k^\delta} - \sum_{\delta=1}^n \sum_{\sigma=1}^p \tilde{r}_{ik}^{\alpha \sigma} \tilde{T}_k^\sigma\left( \tilde{H}_{ik}^{\gamma \delta} \right) e_k^\delta - \sum_{\delta,\eta=1}^n \sum_{\beta=1}^p \tilde{r}_{ik}^{\alpha\beta} \tilde{H}_{ik}^{\gamma \eta} \tilde{Y}_{k\beta \eta}^\delta \bcancel{e_k^\delta } \\
& + \sum_{\beta, \sigma=1}^p \sum_{\delta , \eta=1}^n \tilde{f}_{kj}\left( \tilde{r}_{ij}^{\alpha\beta} \right) \tilde{f}_{kj}\left( \tilde{H}_{ij}^{\gamma \eta} \right) \tilde{r}_{jk}^{\beta \sigma} \tilde{T}_k^\sigma \left(  \tilde{H}_{jk}^{\eta \delta}  \right) \xcancel{ e_k^\delta }+ \sum_{\beta, \xi=1}^p \sum_{\delta , \eta , \sigma=1}^n \tilde{f}_{kj}\left( \tilde{r}_{ij}^{\alpha\beta} \right) \tilde{f}_{kj}\left( \tilde{H}_{ij}^{\gamma \eta} \right)\tilde{r}_{jk}^{\beta \xi} \tilde{H}_{jk}^{\eta \sigma} \tilde{Y}_{k\xi \sigma}^\delta e_k^\delta\\
&+ \sum_{\delta=1}^n \sum_{\eta, \xi=1}^p \tilde{f}_{kj}\left(\tilde{r}_{ij}^{\alpha \eta} \right) \tilde{r}_{jk}^{\eta \xi} \tilde{T}_k^\xi\left(  \tilde{H}_{ik}^{\gamma \delta}  \right) e_k^\delta - \sum_{ \delta, \beta=1}^n \sum_{\eta, \xi=1}^p \tilde{f}_{kj}\left(\tilde{r}_{ij}^{\alpha \eta} \right) \tilde{r}_{jk}^{\eta \xi} \tilde{T}_k^\xi\left( \tilde{f}_{kj}\left(\tilde{H}_{ij}^{\gamma \beta} \right) \right) \cancel{ \tilde{H}_{jk}^{\beta \delta} e_k^\delta }  \\
& - \sum_{\delta, \beta=1}^n \sum_{\eta, \xi=1}^p \tilde{f}_{kj}\left(\tilde{r}_{ij}^{\alpha \eta} \right) \tilde{r}_{jk}^{\eta \xi} \tilde{f}_{kj}\left( \tilde{H}_{ij}^{\gamma \beta} \right) \tilde{T}_k^\xi\left( \tilde{H}_{jk}^{\beta \delta} \right) \xcancel{ e_k^\delta } + \sum_{\delta, \eta=1}^n \sum_{\xi=1}^p \tilde{r}_{ik}^{\alpha \xi} \tilde{H}_{ik}^{\gamma \delta} \tilde{Y}_{k\xi \delta}^\eta \bcancel{e_k^\eta } - \sum_{\delta, \eta, \beta=1}^n \sum_{\xi=1}^p \tilde{r}_{ik}^{\alpha\xi}\tilde{f}_{kj}\left( \tilde{H}_{ij}^{\gamma \beta} \right)\tilde{H}_{jk}^{\beta \delta} \tilde{Y}_{k\xi \delta}^\eta e_k^\eta\\
&- \sum_{\eta, \delta=1}^n \tilde{f}_{ki}\left( \tilde{Y}_{i\alpha \gamma}^\eta \right) \bcancel{ \tilde{H}_{ik}^{\eta \delta} e_k^\delta} + \sum_{\eta,\delta, \beta=1}^n \tilde{f}_{ki}\left( \tilde{Y}_{i\alpha\gamma}^\eta \right) \tilde{f}_{kj}\left( \tilde{H}_{ij}^{\eta \beta} \right) \tilde{H}_{jk}^{\beta \delta} \cancel{e_k^\delta}
\end{align*}
We continue the computation. We recall $(\ref{sv19})$. Then we have
\begin{align*}
&\sum_{\beta, \gamma =1}^p \tilde{f}_{ij}\tilde{f}_{jk}\left(\tilde{r}_{ik}^{\alpha\beta} \right) \tilde{f}_{ij}\left( \tilde{r}_{kj}^{\beta \gamma} \right) \tilde{r}_{ji}^{\gamma \eta}  =  \delta_\alpha^\eta + t E_{ijk}^{\alpha \eta}\\
&\iff \sum_{\beta =1}^p \tilde{f}_{ij}\tilde{f}_{jk}\left(\tilde{r}_{ik}^{\alpha\beta} \right) \tilde{f}_{ij}\left( \tilde{r}_{kj}^{\beta \xi} \right)  =  \tilde{f}_{ij}\left( \tilde{r}_{ij}^{\alpha \xi} \right) + t \sum_{\eta=1}^p E_{ijk}^{\alpha \eta} r_{0ij}^{\eta \xi} \\
&\iff  \tilde{f}_{ij}\tilde{f}_{jk}\left(\tilde{r}_{ik}^{\alpha\gamma} \right)  =  \sum_{\xi=1}^p\tilde{f}_{ij}\left( \tilde{r}_{ij}^{\alpha \xi} \right)\left(\tilde{f}_{ij}\tilde{f}_{jk} \right)\left(\tilde{r}_{jk}^{\xi \gamma} \right) + t \sum_{\eta,\xi=1}^p E_{ijk}^{\alpha \eta} r_{0ij}^{\eta \xi} r_{0jk}^{\xi \gamma}\\ 
&\iff \tilde{f}_{jk}\left( \tilde{r}_{ik}^{\alpha \gamma} \right) = \sum_{\xi=1}^p \tilde{r}_{ij}^{\alpha \xi} \tilde{f}_{jk}\left( \tilde{r}_{jk}^{\xi \gamma} \right) + t \sum_{\eta=1}^p E_{ijk}^{\alpha \eta} r_{0ik}^{\eta \gamma} \\
& \iff \tilde{r}_{ik}^{\alpha \gamma}= \sum_{\xi=1}^p \tilde{f}_{kj}^{\alpha \xi} \left( \tilde{r}_{ij}^{\alpha \xi} \right) \tilde{r}_{jk}^{\xi \gamma} + t \sum_{\eta=1}^p E_{ijk}^{\alpha \eta} r_{0ik}^{\eta \gamma}
\end{align*}
Then from $(\ref{sv16})$ we have
\begin{align*}
&-t\left(Q_{ij}- Q_{ik}+ Q_{jk}^i\right)\left(T_{0i}^\alpha\right)\left(e_i^\gamma\right) + t\nabla_G^0 \left(h_{ijk}\right)\left(T_{0i}^\alpha\right)\left(e_i^\gamma\right)\\
&= \sum_{\beta=1}^n t\left[ d_{ijk}, R_{i\alpha\gamma}^\beta \right] e_i^\beta - \sum_{\delta=1}^n \sum_{\sigma=1}^p \left( \tilde{r}_{ik}^{\alpha \sigma} - \sum_{\eta=1}^p \tilde{f}_{kj}\left( \tilde{r}_{ij}^{\alpha \eta} \right) \tilde{r}_{jk}^{\eta \sigma}   \right) \tilde{T}_k^\sigma\left( \tilde{H}_{ik}^{\gamma \delta} \right) e_k^\delta \\
&- \sum_{\delta, \eta, \beta=1}^n \sum_{\xi=1}^p \left( \tilde{r}_{ik}^{\alpha \xi}   - \sum_{\sigma=1}^p \tilde{f}_{kj}\left( \tilde{r}_{ij}^{\alpha\sigma}\right) \tilde{r}_{jk}^{\sigma \xi} \right) \tilde{f}_{kj}\left( \tilde{H}_{ij}^{\gamma \beta} \right) \tilde{H}_{jk}^{\beta \delta} \tilde{Y}_{k\xi \delta}^\eta e_k^\eta\\
&= \sum_{\beta=1}^n t\left[ \tilde{d}_{ijk}, R_{i\alpha\gamma}^\beta \right] e_i^\beta -  t \sum_{\delta=1}^n \sum_{\sigma, \eta=1}^p E_{ijk}^{\alpha\eta} r_{0ik}^{\eta \sigma} T_{0k}^{\sigma}\left( G_{ik}^{\gamma \delta} \right) e_k^\delta -  t \sum_{\delta, \eta, \sigma=1}^n \sum_{\xi=1}^p E_{ijk}^{\alpha \eta} r_{0ik}^{\eta \xi} G_{ik}^{\gamma \sigma} Y_{0k\xi \sigma}^\delta e_k^\delta \\
&= \sum_{\beta=1}^n t\left[ d_{ijk}, R_{i\alpha\gamma}^\beta \right] e_i^\beta - t \sum_{\eta, \lambda, \delta =1}^n E_{ijk}^{\alpha \eta} R_{i\eta \gamma}^\lambda G_{ik}^{\lambda \delta}e_k^\delta \\
&= \sum_{\beta=1}^n t\left[ d_{ijk}, R_{i\alpha\gamma}^\beta \right] e_i^\beta - t \sum_{\eta, \lambda =1}^n E_{ijk}^{\alpha \eta} R_{i\eta \gamma}^\lambda e_i^\lambda = \sum_{\beta=1}^n t \left[ d_{ijk},  R_{i\alpha \gamma}^\beta\right] e_i^\beta- \left\{ \xi_{ijk}\left(T_{0i}^\alpha\right), e_i^\gamma\right\}_G
\end{align*}

We also note that since we are working on $U_{ijk}\subset U_i$, we have from Part II
\begin{align*}
-\delta\left( - \tilde{W}_{ij}\left( T_{0i}^\alpha \right) \right) + \tilde{D}_0\left( \tilde{d}_{ijk} \right) \left( T_{0i}^\alpha \right) = \xi_{ijk}\left( T_{0i}^\alpha \right)
\end{align*}
This implies that $-\delta\left( \left\{  \overline{ \left( Q_{ij}, - \tilde{W}_{ij} \right) } \right\} \right) + d_G^0\left( \left\{ \left( h_{ijk}  , \tilde{d}_{ijk} \right) \right\} \right)=0 \in \Gamma\left( U_{ij},  \frac{\mathcal{E}_G^1}{\mathcal{G}_G^1} \right)$. It remains to show that $-\delta\left( \left\{ \left( h_{ijk}, \tilde{d}_{ijk} \right) \right\} \right)=0$. In fact, we note that $\left(h_{jkl}, d_{jkl}\right)$ on $U_j$ is identified with $\left( h_{jkl}^i, d_{jkl} \right)$ on $U_i$ where
\begin{align*}
 h_{jkl}^i \left(e_i^\alpha\right) =  h_{jkl}\left(e_i^\alpha \right) +  \sum_{\beta=1}^n \left[ \tilde{d}_{jkl},  G_{ij}^{\alpha\beta}\right]e_j^\beta
\end{align*}
Then we have
{\Small{\begin{align*} 
&t\left( - h_{jkl}^i + h_{ikl}-  h_{ijl} + h_{ijk}   \right)\left(e_i^\alpha\right)\\
& = -\sum_{\beta=1}^p  \sum_{\delta=1}^n \tilde{f}_{lj}\left(\tilde{H}_{ij}^{\alpha \beta} \right)t h_{jkl}^{\beta \delta} e_l^\delta  - \sum_{\eta,\delta=1}^n \left[ t\tilde{d}_{jkl}, G_{ij}^{\alpha \eta} \right] G_{jl}^{\eta \delta} e_l^\delta +\sum_{\delta=1}^n t h_{ikl}^{\alpha\delta} e_l^\delta - \sum_{\delta=1}^n t h_{ijl}^{\alpha \delta} e_l^\delta + \sum_{\eta, \delta=1}^n \tilde{f}_{lk}\left( t h_{ijk}^{\alpha \eta} \right) G_{kl}^{\eta\delta} e_l^\delta\\
&= - \sum_{\beta=1}^p\sum_{\delta=1}^n \tilde{f}_{lj}\left( \tilde{H}_{ij}^{\alpha\beta} \right) \left( \tilde{H}_{jl}^{\beta \delta}- \sum_{\xi=1}^n \tilde{f}_{lk}\left(\tilde{H}_{jk}^{\beta \xi}\right) \tilde{H}_{kl}^{\xi \delta}     \right) e_l^\delta  - \sum_{\eta,\delta=1}^n \left[ t\tilde{d}_{jkl}, G_{ij}^{\alpha \eta} \right] G_{jl}^{\eta \delta} e_l^\delta \\
&+ \sum_{\delta=1}^n  \left( \tilde{H}_{il}^{\alpha \delta}- \sum_{\xi=1}^n \tilde{f}_{lk}\left(\tilde{H}_{ik}^{\alpha \xi}\right) \tilde{H}_{kl}^{\xi \delta}     \right) e_l^\delta - \sum_{\delta=1}^n  \left( \tilde{H}_{il}^{\alpha \delta}- \sum_{\xi=1}^n \tilde{f}_{lj}\left(\tilde{H}_{ij}^{\alpha \xi}\right) \tilde{H}_{jl}^{\xi \delta}     \right) e_l^\delta  + \sum_{\eta, \delta=1}^n  \left( \tilde{f}_{lk}\left( \tilde{H}_{ik}^{\alpha \eta}\right) - \sum_{\xi=1}^n \tilde{f}_{lk} \tilde{f}_{kj}\left(\tilde{H}_{ij}^{\alpha \xi}\right) \tilde{f}_{lk}\left( \tilde{H}_{jk}^{\xi \eta} \right)    \right)\tilde{H}_{kl}^{\eta \delta} e_l^\delta \\
&=\sum_{\beta=1}^p \sum_{\delta, \xi =1 }^n \left( \tilde{f}_{lj}\left( \tilde{H}_{ij}^{\alpha\beta} \right)  -  \tilde{f}_{lk}\tilde{f}_{kj}\left(\tilde{H}_{ij}^{\alpha \beta} \right)     \right) \tilde{f}_{lk}\left( \tilde{H}_{jk}^{\beta \xi} \right) \tilde{H}_{kl}^{\xi \delta} e_l^\delta - \sum_{\eta,\delta=1}^n \left[ t\tilde{d}_{jkl}, G_{ij}^{\alpha \eta} \right] G_{jl}^{\eta \delta} e_l^\delta = \sum_{\beta=1}^p \sum_{\delta =1}^n t \tilde{d}_{jkl}\left( G_{ij}^{\alpha\beta} \right) G_{jl}^{\beta \delta} e_l^\delta - \sum_{\eta,\delta=1}^n \left[ t\tilde{d}_{jkl}, G_{ij}^{\alpha \eta} \right] G_{jl}^{\eta \delta} e_l^\delta\\
&=0
\end{align*}}}
This proves the claim.

Let $\left\{\tilde{\theta}_{ij}' \right\},\left\{ \tilde{T}_i^\alpha \right\}, \left\{ \tilde{r}_{ij}'^{\alpha\beta}\right\}, \left\{ \tilde{g}_{i\alpha\beta}'^\gamma \right\},\left\{ \tilde{H}_{ij}'^{\alpha\beta}\right\}, \left\{ \tilde{Y}_{i\alpha \gamma}'^\beta \right\}$ be another arbitrary collection inducing $\left\{ \theta_{ij}\right\}, \left\{ T_i^\alpha \right\}, \left\{ r_{ij}^{\alpha\beta} \right\}$, $\left\{ g_{i\alpha\beta}^\gamma \right\},\left\{ H_{ij}^{\alpha\beta}\right\}, \left\{ Y_{i\alpha\gamma}^\beta \right\}$. Then we claim that the $2$-cocycle $\beta:=\left(\left\{ \overline{\left(- S_i',  \tilde{P}_i' \right)} \right\}, \left\{ \overline{\left(Q_{ij}'  , - W_{ij}'  \right)} \right\} \left\{ \left(h_{ijk}' , \tilde{d}_{ijk}' \right) \right\} \right)$ associated with $\left\{ \tilde{\theta}_{ij}'\right\}, \left\{ \tilde{T}_i'^\alpha \right\},\left\{ \tilde{r}_{ij}'^{\alpha\beta} \right\}, \left\{ \tilde{g}_{i\alpha\beta}'^\gamma \right\}, \left\{ \tilde{H}_{ij}'^{\alpha\beta}\right\}, \left\{ \tilde{Y}_{i\alpha \gamma}'^\beta \right\}$ is cohomologous to the $2$-cocycle given by $\alpha:=\left(\left\{ \overline{\left( S_i',  \tilde{P}_i' \right)} \right\}, \left\{ \overline{\left(Q_{ij}'  , - W_{ij}', \right)} \right\} \left\{ \left(h_{ijk}' , \tilde{d}_{ijk}' \right) \right\} \right)$ associated with $\left\{ \tilde{\theta}_{ij} \right\}, \left\{ \tilde{T}_i^\alpha \right\},\left\{ \tilde{r}_{ij}^{\alpha\beta} \right\}, \left\{ \tilde{g}_{i\alpha\beta}^\gamma \right\}, \left\{ \tilde{H}_{ij}^{\alpha\beta}\right\}, \left\{ \tilde{Y}_{i\alpha \gamma}^\beta \right\}$. In fact, $\tilde{f}_{ij}'= \tilde{f}_{ij} + t p_{ij}$ for some $p_{ij}\in \Gamma\left( U_{ij}, T_X \right)$ and $\tilde{T}_i'^\alpha = \tilde{T}_i^\alpha + t Y_i^\alpha$ for some $Y_i^\alpha  \in \Gamma\left( U_i, T_X \right)$ and $\tilde{r}_{ij}'^{\alpha\beta}= \tilde{r}_{ij}^{\alpha\beta} +t s_{ij}^{\alpha\beta}$ for some $s_{ij}^{\alpha\beta}\in \Gamma\left( U_{ij}, \mathcal{O}_X \right)$ and $\tilde{g}_{i\alpha\beta}'^\gamma = \tilde{g}_{i\alpha\beta}^\gamma + t e_{i\alpha\beta}^\gamma$ for some $e_{i\alpha\beta}^\gamma \in \Gamma\left( U_i, \mathcal{O}_X \right)$. On the other hand, $\tilde{H}_{ij}'^{\alpha\beta}= H_{ij}^{\alpha\beta} + t H_{ij}'^{\alpha\beta}$  for some $H_{ij}'^{\alpha \beta}\in \Gamma\left( U_{ij}, \mathcal{O}_X \right)$, and $\tilde{Y}_{i\alpha \gamma}'^\beta  = \tilde{Y}_{i\alpha \gamma}^\beta + t Y_{i\alpha \gamma}'^\beta$ for some $Y_{i\alpha \gamma}'^\beta\in \Gamma\left(U_i, \mathcal{O}_X \right)$. We define $\tilde{Y}_i\in \Gamma\left( U_i, \mathscr{H}om_{\mathcal{O}_X}\left( T_{\mathcal{F}_0}, T_X \right) \right), T_{0i}^\alpha \mapsto  Y_i^\alpha$, and define $Y_i' \in \Gamma\left( U_i, \mathscr{H}om_{\mathcal{O}_X}\left( T_{\mathcal{F}_0}, \mathscr{H}om_{\mathcal{O}_X}\left( G, G \right) \right)  \right)$ by
\begin{align*}
Y_i':\Gamma\left( U_i, T_{\mathcal{F}_0}\right) &\to \Gamma\left( U_i, \mathscr{H}om_{\mathcal{O}_X}\left( G, G \right) \right) \\
 T_{0i}^\alpha &\mapsto \left( e_i^\gamma \mapsto \sum_{\delta=1}^n Y_{i\alpha \gamma}'^\delta e_i^\delta \right)
\end{align*}
and we define $H_{ij}'\in \Gamma\left( U_{ij}, \mathscr{H}om_{\mathcal{O}_X}\left( G, G \right) \right)$ by
\begin{align*}
H_{ij}' : \Gamma\left( U_{ij}, G \right) &\to \Gamma\left( U_{ij}, G \right) \\
                        e_i^\alpha &\mapsto \sum_{\beta=1}^n H_{ij}'^{\alpha\beta} e_j^\beta
\end{align*}

We note that as in Part II, we have $\left(\tilde{P}_i'- \tilde{P}_i\right)\left( T_{0i}^\alpha \wedge T_{0i}^\beta \right)= \tilde{D}_1\left( \tilde{Y}_i \right)\left( T_{0i}^\alpha \wedge T_{0i}^\beta \right)-\sum_{\eta=1}^p e_{i\alpha\beta}^\eta T_{0i}^\eta$ and
{\small{\begin{align*}
tS_{i\alpha\beta}'^{\gamma \delta}&= \tilde{T}_{i}'^\alpha\left( \tilde{Y}_{i\beta\gamma}'^\delta \right)+\sum_{\eta=1}^n \tilde{Y}_{i\beta \gamma}'^\eta \tilde{Y}_{i\alpha \eta}'^\delta - \tilde{T}_{i}'^\beta\left( \tilde{Y}_{i\alpha \gamma}'^\delta \right) - \sum_{\eta=1}^n \tilde{Y}_{i\alpha \gamma}'^\eta \tilde{Y}_{i\beta \eta}'^\delta  -  \sum_{\xi=1}^p \tilde{g}_{i\alpha\beta}'^\xi \tilde{Y}_{i\xi\gamma}'^\delta \\
&=\left(\tilde{T}_{i}^\alpha+ t Y_i^\alpha \right)\left( \tilde{Y}_{i\beta\gamma}^\delta + t Y_{i\beta \gamma}'^\delta \right)+\sum_{\eta=1}^n \left(\tilde{Y}_{i\beta \gamma}^\eta + t Y_{i\beta \gamma}'^\eta \right) \left(\tilde{Y}_{i\alpha \eta}^\delta + t Y_{i\alpha \eta}'^\delta \right) - \left(\tilde{T}_{i}^\beta + t Y_i^\beta \right)\left( \tilde{Y}_{i\alpha \gamma}^\delta + t Y_{i\alpha\gamma}'^\delta \right) \\
&- \sum_{\eta=1}^n \left(\tilde{Y}_{i\alpha \gamma}^\eta + Y_{i\alpha \gamma}'^\eta \right) \left(\tilde{Y}_{i\beta \eta}^\delta + t Y_{i\beta \eta}'^\delta \right)  -  \sum_{\xi=1}^p \left(\tilde{g}_{i\alpha\beta}^\xi + t e_{i\alpha \beta}^\xi \right) \left( \tilde{Y}_{i\xi\gamma}^\delta + t Y_{i\xi \gamma}'^\delta \right)\\
&= t S_{i\alpha \beta}^{\gamma \delta}+t T_{0i}^\alpha \left( Y_{i\beta \gamma}'^\delta \right) + t Y_i^\alpha\left( R_{i\beta \gamma}^\delta \right) + t\sum_{\eta=1}^n R_{i\beta \gamma}^\eta Y_{i\alpha \eta}'^\delta + t \sum_{\eta=1}^n Y_{i\beta \gamma}'^\eta R_{i\alpha \eta}^\delta - t T_{0i}^\beta \left( Y_{i\alpha \gamma}'^\delta \right) -t Y_i^\beta\left( R_{i\alpha \gamma}^\delta \right) \\
&- t \sum_{\eta=1}^n R_{i\alpha \gamma}^\eta Y_{i\beta \eta}'^\delta - t \sum_{\eta=1}^n Y_{i\alpha \eta}'^\delta R_{i\beta \eta}^\delta - t\sum_{\xi=1}^p g_{0i\alpha \beta}^\xi Y_{i\xi \gamma}'^\delta - t \sum_{\xi=1}^p e_{i\alpha \beta}^\xi R_{i\xi \gamma}^\delta
\end{align*}}}
We note that
{\small{\begin{align*}
&\nabla_{\mathscr{H}om}^1\left( -Y_i' \right)\left( T_{0i}^\alpha \wedge T_{0i}^\beta \right)\left( e_i^\gamma \right) + Q_1^i\left( \tilde{Y}_i\right)\left( T_{0i}^\alpha \wedge T_{0i}^\beta \right)\left( e_i^\gamma \right)\\
&= -\left\{ T_{0i}^\alpha, Y_i'\left( T_{0i}^\beta \right)\right\}_{\mathscr{H}om}\left( e_i^\gamma \right) + \left\{ T_{0i}^\beta,  Y_i'\left( T_{0i}^\alpha \right)\right\}_{\mathscr{H}om}\left( e_i^\gamma \right) +\sum_{\xi=1}^p g_{0i\alpha\beta}^\xi Y_i'\left( T_{0i}^\xi\right)\left( e_i^\gamma \right) + \sum_{\delta=1}^n \left[\tilde{Y}_i\left( T_{0i}^\beta \right), R_{i\alpha \gamma}^\delta \right] e_i^\delta - \sum_{\delta=1}^n \left[ \tilde{Y}_i\left( T_{0i}^\alpha \right) , R_{i\beta \gamma}^\delta \right] e_i^\delta\\
&= - \sum_{\delta=1}^n \left[T_{0i}^\alpha,  Y_{i\beta \gamma}'^\delta \right] e_i^\delta  - \sum_{\eta, \delta=1}^n Y_{i\beta \gamma}'^{\eta} R_{i\alpha \eta}^\delta e_i^\delta + \sum_{\eta, \delta=1}^n R_{i\alpha \gamma}^\eta Y_{i\beta\eta}'^\delta e_i^\delta + \sum_{\delta=1}^n  \left[ T_{0i}^\beta,  Y_{i\alpha\gamma}'^\delta \right] e_i^\delta  + \sum_{ \eta, \delta=1}^n Y_{i\alpha \gamma}'^\eta R_{i\beta \eta}^\delta e_i^\delta - \sum_{\eta, \delta=1}^n R_{i\beta \gamma}^\eta Y_{i\alpha \eta}'^\delta e_i^\delta \\
& + \sum_{\xi=1}^p \sum_{\delta=1}^n g_{0i\alpha\beta}^\xi Y_{i\xi \gamma}'^\delta e_i^\delta + \sum_{\delta=1}^n \left[ Y_i^\beta , R_{i\alpha \gamma}^\delta \right] e_i^\delta - \sum_{\delta=1}^n \left[ Y_i^\alpha , R_{i\beta \gamma}^\delta \right] e_i^\delta
\end{align*}}}
Then we have
\begin{align*}
\left(- S_i'^\alpha + S_i^\alpha \right)\left(T_{0i}^\alpha \wedge T_{0i}^\beta \right)\left( e_i^\gamma \right) = \nabla_{\mathscr{H}om}^1\left( -Y_i' \right)\left( T_{0i}^\alpha \wedge T_{0i}^\beta \right)\left( e_i^\gamma \right) + Q_1^i\left( \tilde{Y}_i\right)\left( T_{0i}^\alpha \wedge T_{0i}^\beta \right)\left( e_i^\gamma \right) + t \sum_{\xi=1}^p e_{i\alpha\beta}^\xi \left\{ T_{0i}^\xi, e_i^\gamma \right\}_G
\end{align*}

This implies that $d_G^1\left( \left\{  \overline{\left(- Y_i' , \tilde{Y}_i \right)}\right\}\right)=\left\{ \overline{\left( - S_i' + S_i , \tilde{P}_i' - \tilde{P}_i \right)}\right\}$. On the other hand, since we are working on $U_{ij}\subset U_i$, we have as in Part II
\begin{align*}
- W_{ij}'^\alpha+ W_{ij}^\alpha= \tilde{D}_0\left( p_{ij}\right)\left( T_{0i}^\alpha\right) + \sum_{\beta=1}^p r_{0ij}^{\alpha\beta} Y_j^\beta - Y_i^\alpha + \sum_{\beta=1}^p s_{ij}^{\alpha\beta} T_{0j}^\beta
\end{align*}

We note that $\left( -Y_j', \tilde{Y}_j \right)$ on $U_j$ is translated into $\left( -Y_j'^i, \tilde{Y}_j \right)$ on $U_i$ where
\begin{align*}
-Y_j'^i\left( T_{0i}^\alpha \right)\left( e_i^\gamma \right)= -Y_j'\left(T_{0i}^\alpha \right)\left( e_i^\gamma \right)- \sum_{\delta=1}^n \left[ \tilde{Y}_j\left( T_{0i}^\alpha \right), G_{ij}^{\gamma \delta} \right] e_j^\delta = - \sum_{\beta=1}^p\sum_{\eta,\delta=1}^n r_{0ij}^{\alpha\beta} G_{ij}^{\gamma \eta} Y_{j\beta\eta}'^\delta e_j^\delta - \sum_{\beta=1}^p \sum_{\delta=1}^n r_{0ij}^{\alpha\beta} Y_j^\beta\left( G_{ij}^{\gamma \delta} \right) e_j^\delta
\end{align*}
We also note that
{\small{\begin{align*}
t Q_{ij}'^{\alpha \gamma \delta}&= \sum_{\beta=1}^n \tilde{f}_{ji}'\left(\tilde{Y}_{i\alpha \gamma}'^\beta \right) \tilde{H}_{ij}^{\beta \delta}  - \sum_{\beta=1}^p \tilde{r}_{ij}'^{\alpha\beta} \tilde{T}_j'^\beta \left(\tilde{H}_{ij}'^{\gamma \delta} \right)  - \sum_{\beta=1}^p \sum_{\eta=1}^n \tilde{r}_{ij}'^{\alpha \beta} \tilde{H}_{ij}'^{\gamma \eta} \tilde{Y}_{j\beta\eta}'^\delta\\
&= \sum_{\beta=1}^n \left(\tilde{f}_{ji}+ t p_{ji}\right)\left(\tilde{Y}_{i\alpha \gamma}^\beta + t Y_{i\alpha \gamma}'^\beta \right) \cdot \left(\tilde{H}_{ij}^{\beta \delta} + t H_{ij}'^{\beta \delta}\right)  - \sum_{\beta=1}^p \left(\tilde{r}_{ij}^{\alpha\beta} + ts_{ij}^{\alpha\beta}\right)\cdot\left(\tilde{T}_j^\beta + t Y_j^\beta \right)\left(\tilde{H}_{ij}^{\gamma \delta} + t H_{ij}'^{\gamma \delta}\right) \\
&  - \sum_{\beta=1}^p \sum_{\eta=1}^n \left(\tilde{r}_{ij}^{\alpha \beta} + t s_{ij}^{\alpha\beta}\right)\left(\tilde{H}_{ij}^{\gamma \eta} + t H_{ij}'^{\gamma \eta}\right)\left( \tilde{Y}_{j\beta\eta}^\delta + t Y_{j\beta\eta}'^\delta\right)\\
&= t Q_{ij}^{\alpha \gamma \delta} - t \sum_{\beta=1}^n \left[ p_{ij},  R_{i\alpha \gamma}^\beta \right] G_{ij}^{\beta \delta} + t\sum_{\beta=1}^n R_{i\alpha \gamma}^\beta H_{ij}'^{\beta \delta} + t\sum_{\beta=1}^n Y_{i\alpha \gamma}'^\beta G_{ij}^{\beta \delta} - tT_{0i}^\alpha\left( H_{ij}'^{\gamma \delta} \right) -t  \sum_{\beta=1}^p r_{0ij}^{\alpha\beta} Y_j^\beta\left(G_{ij}^{\gamma \delta} \right)\\
&- t\sum_{\beta=1}^p s_{ij}^{\alpha\beta} T_{0j}^\beta\left( G_{ij}^{\gamma \delta} \right) - t\sum_{\beta=1}^p \sum_{\eta=1}^n s_{ij}^{\alpha\beta} G_{ij}^{\gamma \eta} R_{j\beta \eta}^\delta -  t\sum_{\beta=1}^p \sum_{\eta=1}^n r_{0ij}^{\alpha\beta} H_{ij}'^{\gamma \eta} R_{j\beta\eta}^\delta - t \sum_{\beta=1}^p \sum_{\eta=1}^n r_{0ij}^{\alpha\beta} G_{ij}^{\gamma \eta} Y_{j\beta \eta}'^\delta
\end{align*}}}
Then we have
\begin{align*}
&\nabla_{\mathscr{H}om}^0\left( - H_{ij}' \right)\left(T_{0i}^\alpha \right)\left( e_i^\gamma \right) - \sum_{\eta=1}^n \left[ p_{ij}, R_{i\alpha\gamma}^\delta \right]e_i^\delta = -\left\{ T_{0i}^\alpha, H_{ij}' \right\}_{\mathscr{H}om}\left( e_i^\gamma \right)- \sum_{\eta=1}^n \left[ p_{ij}, R_{i\alpha \gamma}^\eta \right] e_i^\eta\\
&= - \left\{ T_{0i}^\alpha, \sum_{\eta=1}^n H_{ij}'^{\gamma \eta} e_j^\eta\right\}_G + \sum_{\eta=1}^n H_{ij}'\left( R_{i\alpha \gamma}^\eta e_i^\eta \right) - \sum_{\eta=1}^n\left[ p_{ij},  R_{i\alpha \gamma}^\eta \right] e_i^\eta\\
&= -\sum_{\delta=1}^n T_{0i}^\alpha\left( H_{ij}'^{\gamma \delta} \right) e_j^\delta- \sum_{\delta=1}^n H_{ij}'^{\gamma \eta} r_{0ij}^{\alpha\beta} R_{j\beta \eta}^\delta e_j^\delta + \sum_{\eta, \delta=1}^n R_{i\alpha \gamma}^\eta H_{ij}'^{\eta \delta} e_j^\delta - \sum_{\eta, \delta=1}^n \left[ p_{ij}, R_{i\alpha \gamma}^\eta \right] G_{ij}^{\eta \delta} e_j^\delta
\end{align*}
Then we have
\begin{align*}
\left( Q_{ij}' - Q_{ij} \right)\left( T_{0i}^\alpha \right) \left( e_i^\gamma \right)= - Y_j'^i\left( T_{0i}^\alpha \right) \left( e_i^\gamma \right) + Y_i\left( T_{0i}^\alpha \right)\left( e_i^\gamma \right) +\nabla_{\mathscr{H}om}^0\left( - H_{ij}' \right)\left(T_{0i}^\alpha \right)\left( e_i^\gamma \right) - \sum_{\eta=1}^n \left[ p_{ij}, R_{i\alpha\gamma}^\delta \right]e_i^\delta  - \sum_{\beta=1}^p s_{ij}^{\alpha\beta}\left\{ T_{0j}^\beta, e_i^\gamma \right\}_G
\end{align*}
This implies that $\delta\left( \left\{ \overline{\left( - Y_i' , \tilde{Y}_i\right) } \right\} \right) + d_G^0\left( \left\{ \left( - H_{ij}', p_{ij} \right) \right\} \right)=0$.
Next we note that
\begin{align*}
t h_{ijk}'^{\alpha\gamma}&=  \tilde{H}_{ik}'^{\alpha \gamma}- \sum_{\beta=1}^n \tilde{f}_{kj}'\left(  \tilde{H}_{ij}'^{\alpha\beta} \right) \tilde{H}_{jk}'^{\beta \gamma} =  \left(\tilde{H}_{ik}^{\alpha \gamma} + t H_{ik}^{\alpha \gamma }\right) - \sum_{\beta=1}^n \left(\tilde{f}_{kj}+ t p_{kj}\right)\left(  \tilde{H}_{ij}^{\alpha\beta} + t H_{ij}'^{\alpha\beta} \right) \left(\tilde{H}_{jk}^{\beta \gamma} + t H_{jk}^{\beta \gamma}\right) \\
&= t h_{ijk}^{\alpha \gamma} + t H_{ik}^{\alpha \gamma} +\left[ p_{jk}, G_{ij}^{\alpha\beta}\right] G_{jk}^{\beta \gamma} - t \sum_{\beta=1}^n H_{ij}'^{\alpha\beta} G_{jk}^{\beta \gamma} - t \sum_{\beta=1}^n G_{ij}^{\alpha\beta} H_{jk}'^{\beta \gamma}
\end{align*}

We note that $\left(- H_{jk}', p_{jk} \right)$ on $U_j$ is translated into $\left(- H_{jk}'^i , p_{jk} \right)$ where
\begin{align*}
- H_{jk}'^i\left( e_i^\alpha \right) = - H_{jk}\left( e_i^\alpha \right) + \sum_{\eta=1}^n \left[ p_{jk}, G_{ij}^{\alpha \eta}\right] e_j^\eta
\end{align*}
Then we have
{\small{\begin{align*}
\left(- H_{ij}' +H_{ik}' - H_{jk}'^i\right) \left( e_i^\alpha \right)& = - \sum_{\eta,\delta=1}^n H_{ij}'^{\alpha \eta} G_{jk}^{\eta \delta} e_k^\delta + \sum_{\delta=1}^n H_{ik}'^{\alpha \delta} e_k^\delta - \sum_{\eta, \delta=1}^n G_{ij}^{\alpha \eta} H_{jk}'^{\eta \delta} e_k^\delta + \sum_{\eta,\delta=1}^n \left[ p_{jk}, G_{ij}^{\alpha \eta }\right] G_{jk}^{\eta \delta} =  \left(h_{ijk}'- h_{ijk}\right)\left( e_i^\alpha \right)
\end{align*}}}
This implies that $\delta\left( \left\{\left( - H_{ij}', p_{ij} \right) \right\}\right)=\left\{ \left( h_{ijk}'- h_{ijk}, \tilde{d}_{ijk}', \tilde{d}_{ijk} \right)\right\}$. Hence $\alpha$ is cohomologous to $\beta$. So given a small extension $e: 0 \to (t) \to \tilde{A} \to A \to 0$ and an infinitesimal simultaneous deformation $\eta$ of $\left( X, T_{\mathcal{F}_0}, G , \nabla_G \right)$ over $A$, we can associate an element $o_\eta(e):=$ the cohomology class of $\alpha \in \mathbb{H}^2\left( X, \mathcal{E}_G^\bullet \right)$. We note that $o_\eta(e)=0$ if and only if there exists a collection $\left\{\tilde{\theta}_{ij}\right\}, \left\{ \tilde{T}_i^\alpha \right\}, \left\{ \tilde{r}_{ij}^{\alpha\beta} \right\}, \left\{ \tilde{g}_{i\alpha\beta}^\gamma \right\}, \left\{ \tilde{H}_{ij}^{\alpha\beta} \right\},\left\{ \tilde{Y}_{i\alpha \gamma}^\beta \right\}$ such that the associated cohomology class $\left( \left\{ \overline{\left( - S_i, \tilde{P}_i\right)} \right\} , \left\{ \overline{\left( Q_{ij} , - \tilde{W}_{ij} \right)} \right\} ,\left\{\left( h_{ijk}, \tilde{d}_{ijk} \right) \right\} \right)$ is $0$. This implies that there exists $\left(\left\{ \overline{\left( \Psi_i, X_i \right)} \right\}, \left\{ \left( L_{ij}, d_{ij} \right) \right\} \right)\in C^0\left( \mathcal{U}, \frac{\mathcal{E}_G^1}{\mathcal{G}_G^1} \right) \bigoplus C^1\left( \mathcal{U}, \mathcal{E}_G \right)$ where $X_i:\Gamma\left( U_i, T_{\mathcal{F}_0} \right)\to \Gamma\left( U_i, T_X \right), T_{0i}^\alpha \mapsto X_i^\alpha$ and $\Psi_i:\Gamma\left( U_i, T_{\mathcal{F}_0} \right)\to \Gamma\left( U_i, \mathscr{H}om_{\mathcal{O}_X}\left( G,  G \right)\right), T_{0i}^\alpha \mapsto \left( e_i^\gamma \mapsto \sum_{\eta=1}^n \Psi_{i\alpha \gamma}^\eta e_i^\eta \right) $ and $L_{ij}:\Gamma\left( U_{ij}, G \right)\to \Gamma\left(  U_{ij}, G\right), e_i^\alpha\mapsto \sum_{\eta=1}^n L_{ij}^{\alpha\beta} e_j^\beta$ and we consider $\left( L_{ij}, d_{ij} \right)$ on $U_{ij}\subset U_i$ such that $d_G^1\left(\overline{\left( \Psi_i, X_i \right)} \right)= \left\{ \overline{\left( -S_i, \tilde{P}_i \right)} \right\}$ and $\delta\left( \overline{\left(\Psi_i, X_i \right)} \right)+d_G^0\left( \left\{\left(L_{ij}, d_{ij} \right) \right\} \right)=\left\{ \overline{\left(  Q_{ij}, - \tilde{W}_{ij} \right)} \right\}$ and $\delta\left( \left\{ L_{ij}, d_{ij}\right\} \right)=\left\{  \left( h_{ijk}, \tilde{d}_{ijk} \right)\right\}$, so that we have
\begin{align}
tP_i^{\alpha\beta}&= \left[ T_{0i}^\alpha, tX_i^\beta\right]- \left[ T_{0i}^\beta, tX_i^\alpha \right]- \sum_{\gamma=1}^p g_{0i\alpha\beta}^\gamma tX_i^\gamma  +t \sum_{\eta=1}^p l_{i\alpha\beta}^\gamma T_{0i}^\gamma\,\,\,\,\,\,\,\,\textnormal{for some}\,\,\,l_{i\alpha\beta}^\gamma \in \Gamma\left( U_i, \mathcal{O}_X \right)\notag \\
\Longrightarrow &\left[ \tilde{T}_i^\alpha - t X_i^\alpha, \tilde{T}_i^\beta - t X_i^\beta \right]  = \sum_{\gamma=1}^p \left(\tilde{g}_{i\alpha\beta}^\gamma + tl_{i\alpha\beta}^\gamma \right)\left(\tilde{T}_i^\gamma - t X_i^\gamma \right)\label{ts5}
\end{align}
and
{\small{\begin{align*}
&-tS_i\left( T_{0i}^\alpha \wedge T_{0i}^\beta \right)\left( e_i^\gamma\right)\\
& = \nabla_{\mathscr{H}om}^1\left(\Psi_i \right)\left(tT_{0i}^\alpha \wedge T_{0i}^\beta \right)\left( e_i^\gamma \right)  +\sum_{\delta=1}^n  \left[ t X_i^\beta,  R_{i\alpha \gamma}^\delta \right] e_i^\delta - \sum_{\delta=1}^n \left[t X_i^\alpha, R_{i\beta \gamma}^\delta \right] e_i^\delta - t \sum_{\xi=1}^p \sum_{\delta=1}^n l_{i\alpha \beta}^\xi R_{i\xi \gamma}^\delta e_i^\delta \\
&= t\left\{ T_{0i}^\alpha, \Psi_i\left(T_{0i}^\beta \right) \right\}_{\mathscr{H}om}\left( e_i^\gamma \right) - t \left\{T_{0i}^\beta , \Psi_i\left( T_{0i}^\alpha \right) \right\}_{\mathscr{H}om}\left( e_i^\gamma \right)- \sum_{\xi=1}^p g_{0i\alpha\beta}^\xi \Psi_i\left( T_{0i}^\xi\right)\left( e_i^\gamma \right) \\
&+\sum_{\delta=1}^n  \left[ t X_i^\beta,  R_{i\alpha \gamma}^\delta \right] e_i^\delta - \sum_{\delta=1}^n \left[t X_i^\alpha, R_{i\beta \gamma}^\delta \right] e_i^\delta - t \sum_{\xi=1}^p \sum_{\delta=1}^n l_{i\alpha \beta}^\xi R_{i\xi \gamma}^\delta e_i^\delta \\
&=t \sum_{\delta=1}^n \left[ T_{0i}^\alpha, \Psi_{i\beta \gamma}^\delta \right] e_i^\delta + t \sum_{\delta, \eta=1}^n  \Psi_{i\beta \gamma}^\eta R_{i\alpha\eta}^\delta e_i^\delta - t\sum_{\eta, \delta=1}^n  R_{i\alpha \gamma}^\eta\Psi_{i\beta \eta}^\delta e_i^\delta - t \sum_{\delta=1}^n \left[ T_{0i}^\beta, \Psi_{i\alpha \gamma}^\delta \right] e_i^\delta - t \sum_{\delta, \eta=1}^n  \Psi_{i\alpha \gamma}^\eta R_{i\beta\eta}^\delta e_i^\delta + t\sum_{\eta, \delta=1}^n  R_{i\beta \gamma}^\eta\Psi_{i\alpha \eta}^\delta e_i^\delta \\
&-\sum_{\xi=1}^p \sum_{\delta=1}^n g_{0i\alpha\beta}^\xi \Psi_{i\xi \gamma}^\delta e_i^\delta +\sum_{\delta=1}^n  \left[ t X_i^\beta,  R_{i\alpha \gamma}^\delta \right] e_i^\delta - \sum_{\delta=1}^n \left[t X_i^\alpha, R_{i\beta \gamma}^\delta \right] e_i^\delta - t \sum_{\xi=1}^p \sum_{\delta=1}^n l_{i\alpha \beta}^\xi R_{i\xi \gamma}^\delta e_i^\delta  \\
\end{align*}}}
Then we have
{\Small{\begin{align}
&-\tilde{T}_{i}^\alpha\left( \tilde{Y}_{i\beta\gamma}^\delta \right)-\sum_{\eta=1}^n \tilde{Y}_{i\beta \gamma}^\eta \tilde{Y}_{i\alpha \eta}^\delta +\tilde{T}_{i}^\beta\left( \tilde{Y}_{i\alpha \gamma}^\delta \right) +\sum_{\eta=1}^n \tilde{Y}_{i\alpha \gamma}^\eta \tilde{Y}_{i\beta \eta}^\delta  +  \sum_{\xi=1}^p \tilde{g}_{i\alpha\beta}^\xi \tilde{Y}_{i\xi\gamma}^\delta \notag \\
&=t \left[ T_{0i}^\alpha, \Psi_{i\beta \gamma}^\delta \right] + t \sum_{ \eta=1}^n  \Psi_{i\beta \gamma}^\eta R_{i\alpha\eta}^\delta  - t\sum_{\eta=1}^n  R_{i\alpha \gamma}^\eta\Psi_{i\beta \eta}^\delta  - t  \left[ T_{0i}^\beta, \Psi_{i\alpha \gamma}^\delta \right]  - t \sum_{ \eta=1}^n  \Psi_{i\alpha \gamma}^\eta R_{i\beta\eta}^\delta + t\sum_{\eta=1}^n  R_{i\beta \gamma}^\eta\Psi_{i\alpha \eta}^\delta  \notag \\
&-\sum_{\xi=1}^p  g_{0i\alpha\beta}^\xi \Psi_{i\xi \gamma}^\delta +  \left[ t X_i^\beta,  R_{i\alpha \gamma}^\delta \right]  -  \left[t X_i^\alpha, R_{i\beta \gamma}^\delta \right]- t \sum_{\xi=1}^p  l_{i\alpha \beta}^\xi R_{i\xi \gamma}^\delta e_i^\delta \notag \\
&\Longrightarrow \left(\tilde{T}_i^\alpha -t X_i^\alpha \right)\left( \tilde{Y}_{i\beta \gamma}^\delta + t \Psi_{i\beta\gamma}^\delta \right) + \sum_{\eta=1}^n \left( \tilde{Y}_{i\beta \gamma}^\eta + t \Psi_{i\beta\gamma}^\eta \right)\left( \tilde{Y}_{i\alpha \eta}^\delta + t \Psi_{i\alpha \eta}^\delta \right) -  \left(\tilde{T}_i^\beta -t X_i^\beta \right)\left( \tilde{Y}_{i\alpha \gamma}^\delta + t \Psi_{i\alpha\gamma}^\delta \right) - \sum_{\eta=1}^n \left( \tilde{Y}_{i\alpha \gamma}^\eta + t \Psi_{i\alpha\gamma}^\eta \right)\left( \tilde{Y}_{i\beta \eta}^\delta + t \Psi_{i\beta \eta}^\delta \right) \label{ts6}\\
&\,\,\,\,\,\,\,\,- \sum_{\xi=1}^p \left( \tilde{g}_{i\alpha\beta}^\xi + t l_{i\alpha\beta}^\xi \right)\left( \tilde{Y}_{i\xi\gamma}^\delta +t \Psi_{i\xi \gamma}^\delta \right) = 0 \notag
\end{align}}}

On the other hand, since $\left( L_{jk}, d_{jk} \right)$ on $U_j$ is translated into $\left( L_{jk}^i, d_{jk}\right)$ on $U_i$ where $L_{jk}^i\left( e_i^\alpha \right)= L_{jk}\left( e_i^\alpha \right) + \sum_{\eta=1}^n \left[ d_{jk}, G_{ij}^{\alpha\eta}\right] e_j^\eta$, we have
{\small{\begin{align}
&t\left(d_{ij}- d_{ik} + d_{jk} \right)= t \tilde{d}_{ijk} = \tilde{f}_{ij}\tilde{f}_{jk}- \tilde{f}_{ik} \Longrightarrow \left(\tilde{f}_{ij} - t d_{ij} \right)\left( \tilde{f}_{jk}- t d_{jk} \right)= \tilde{f}_{ik}- t d_{ik} \label{ts7}\\
&t\left( L_{ij}- L_{ik} + L_{jk}^i\right)\left(e_i^\alpha \right)= t \sum_{\gamma=1}^n h_{ijk}^{\alpha \gamma} e_k^\gamma \notag  \\
&\Longrightarrow t \sum_{\beta,\gamma=1}^n L_{ij}^{\alpha \beta} G_{jk}^{\beta \gamma}e_k^\gamma - t \sum_{\gamma=1}^n L_{ik}^{\alpha\gamma}e_k^\gamma + t  \sum_{\beta=1}^n G_{ij}^{\alpha\beta} L_{jk}^{\beta \gamma} e_k^\gamma + t  \sum_{\eta,\gamma=1}^n \left[ d_{jk}, G_{ij}^{\alpha \eta} \right] G_{jk}^{\eta \gamma} e_k^\gamma = t\sum_{\gamma=1}^n h_{ijk}^{\alpha \gamma} e_k^\gamma \notag \\
&\Longrightarrow \tilde{H}_{ik}^{\alpha \gamma}- \sum_{\beta=1}^n \tilde{f}_{kj}\left( \tilde{H}_{ij}^{\alpha\beta} \right)\tilde{H}_{jk}^{\beta \gamma} = \sum_{\beta=1}^n tL_{ij}^{\alpha\beta} G_{jk}^{\beta \gamma} - tL_{ik}^{\alpha \gamma} + \sum_{\beta=1}^n G_{ij}^{\alpha\beta} tL_{jk}^{\beta \gamma} - \sum_{\eta=1}^n \left[ td_{kj}, G_{ij}^{\alpha \eta}\right] G_{jk}^{\eta \gamma} \notag \\
&\Longrightarrow \left( \tilde{H}_{ik}^{\alpha \gamma} + t L_{ik}^{\alpha \gamma} \right) - \sum_{\beta=1}^n \left( \tilde{f}_{kj} - t d_{kj} \right) \left( \tilde{H}_{ij}^{\alpha\beta} + t L_{ij}^{\alpha\beta} \right) \cdot \left( \tilde{H}_{jk}^{\beta \gamma} + t L_{jk}^{\beta \gamma} \right) = 0 \label{ts8}
\end{align}}}

Let $\Phi_{ij}: U_{ij}\times \textnormal{Spec}\left( \tilde{A} \right)\to U_{ij}\times \textnormal{Spec}\left( \tilde{A} \right)$ be the isomorphism corresponding to $\tilde{f}_{ij} - t d_{ij}$. Then $\Phi_{jk}\Phi_{ij}=\Psi_{ik}$. We note that since $\left(\Psi_j, X_j \right)$ on $U_j$ is translated into $\left(\Psi_j^i, X_j \right)$ where $\Psi_j^i\left(T_{0i}^\alpha \right)\left( e_i^\gamma\right)= \Psi_j\left(T_{0i}^\alpha \right)\left( e_i^\gamma \right)- \sum_{\delta=1}^n \left[ X_j^\alpha, G_{ij}^{\gamma\delta} \right]e_j^\delta = \sum_{\beta=1}^p \sum_{\eta, \delta=1}^n  r_{0ij}^{\alpha\beta} G_{ij}^{\gamma \eta} \Psi_{j\beta \eta}^\delta e_j^\delta - \sum_{\delta=1}^n\sum_{\beta=1}^p r_{0ij}^{\alpha\beta} \left[ X_j^\beta, G_{ij}^{\gamma\delta} \right]e_j^\delta$, we have
{\small{\begin{align}
&-t W_{ij}^\alpha= \sum_{\beta=1}^p r_{0ij}^{\alpha\beta} t X_j^\beta- t X_i^\alpha + \left[ t d_{ij},T_{0i}^\alpha \right] +t \sum_{\beta=1}^p v_{ij}^{\alpha\beta} T_{0j}^\beta\,\,\,\,\,\textnormal{for some}\,\,\, v_{ij}^{\alpha\beta}\in \Gamma\left( U_{ij}, \mathcal{O}_X \right) \notag \\
&\Longrightarrow \Phi_{ji}^*\left( \tilde{T}_i^\alpha - t X_i^\alpha \right)= \sum_{\beta=1}^p \left( \tilde{r}_{ij}^{\alpha\beta} - t v_{ij}^{\alpha\beta} \right)\left( \tilde{T}_j^\beta - t X_j^\beta \right) \label{ts3}\\
& tQ_{ij}\left(T_{0i}^\alpha \right)\left( e_i^\gamma \right)=  \sum_{\beta=1}^p \sum_{\eta, \delta=1}^n  r_{0ij}^{\alpha\beta} G_{ij}^{\gamma \eta} t\Psi_{j\beta \eta}^\delta e_j^\delta - \sum_{\delta=1}^n\sum_{\beta=1}^p r_{0ij}^{\alpha\beta} \left[ tX_j^\beta, G_{ij}^{\gamma\delta} \right]e_j^\delta - \sum_{\delta=1}^n t\Psi_{i\alpha \gamma}^\eta e_i^\delta +\nabla_{\mathscr{H}om}^0\left( tL_{ij} \right)\left( T_{0i}^\alpha \right)\left( e_i^\gamma \right) - \sum_{\delta=1}^n \left[ td_{ij}, R_{i\alpha \gamma}^\delta \right] e_i^\delta \notag \\
&\,\,\,\,\,\,\,\,\,\,\,\,\,\,\,\,\,\,\,\,\,\,\,\,\,\,\,\,\,\,\,\,\,\,\,\,- t \sum_{\beta=1}^p v_{ij}^{\alpha\beta} \left\{ T_{0j}^\beta , e_i^\gamma \right\}_G \notag \\
&= \sum_{\beta=1}^p \sum_{\eta, \delta=1}^n  r_{0ij}^{\alpha\beta} G_{ij}^{\gamma \eta} t\Psi_{j\beta \eta}^\delta e_j^\delta - \sum_{\delta=1}^n \sum_{\beta=1}^p r_{0ij}^{\alpha\beta} \left[ tX_j^\beta, G_{ij}^{\gamma\delta} \right]e_j^\delta - \sum_{\delta=1}^n t\Psi_{i\alpha \gamma}^\eta e_i^\delta + \sum_{\delta=1}^n T_{0i}^\alpha\left(L_{ij}^{\gamma \delta} \right)e_j^\delta + \sum_{\beta=1}^p \sum_{\eta, \delta=1}^n  r_{0ij}^{\alpha\beta}L_{ij}^{\gamma \eta} R_{j\beta \eta}^\delta e_j^\delta  \notag \\
& - \sum_{\eta, \delta=1}^n  R_{i\alpha\gamma}^\eta L_{ij}^{\eta \delta} e_j^\delta - \sum_{\delta=1}^n \left[ td_{ij}, R_{i\alpha \gamma}^\delta \right] e_i^\delta - t \sum_{\beta=1}^p \sum_{\delta=1}^n v_{ij}^{\alpha\beta} \left[ T_{0j}^\beta, G_{ij}^{\gamma \delta} \right] e_j^\delta - t \sum_{\beta=1}^p \sum_{\eta,\delta=1}^n   v_{ij}^{\alpha\beta} G_{ij}^{\gamma \eta} R_{j\beta \eta}^\delta e_j^\delta  \notag \\
&\Longrightarrow \sum_{\beta=1}^n \tilde{f}_{ji}\left(\tilde{Y}_{i\alpha \gamma}^\beta \right) \tilde{H}_{ij}^{\beta \delta}  - \sum_{\beta=1}^p \tilde{r}_{ij}^{\alpha\beta} \tilde{T}_j^\beta \left(\tilde{H}_{ij}^{\gamma \delta} \right)  - \sum_{\beta=1}^p \sum_{\eta=1}^n \tilde{r}_{ij}^{\alpha \beta} \tilde{H}_{ij}^{\gamma \eta} \tilde{Y}_{j\beta\eta}^\delta \notag \\
& =   \sum_{\beta=1}^p \sum_{\eta=1}^n  r_{0ij}^{\alpha\beta} G_{ij}^{\gamma \eta} t\Psi_{j\beta \eta}^\delta  - \sum_{\beta=1}^p r_{0ij}^{\alpha\beta} \left[ tX_j^\beta, G_{ij}^{\gamma\delta} \right] - \sum_{\eta=1}^n t\Psi_{i\alpha \gamma}^\eta G_{ij}^{\eta \delta} +  T_{0i}^\alpha\left(L_{ij}^{\gamma \delta} \right) + \sum_{\beta=1}^p \sum_{\eta=1}^n  r_{0ij}^{\alpha\beta}L_{ij}^{\gamma \eta} R_{j\beta \eta}^\delta     - \sum_{\eta =1}^n  R_{i\alpha\gamma}^\eta L_{ij}^{\eta \delta}  - \sum_{\eta=1}^n\left[ td_{ij}, R_{i\alpha \gamma}^\eta \right] G_{ij}^{\eta \delta}  \notag \\
&- t \sum_{\beta=1}^p \sum_{\delta=1}^n v_{ij}^{\alpha\beta} \left[ T_{0j}^\beta, G_{ij}^{\gamma \delta} \right] e_j^\delta - t \sum_{\beta=1}^p \sum_{\eta,\delta=1}^n   v_{ij}^{\alpha\beta} G_{ij}^{\gamma \eta} R_{j\beta \eta}^\delta e_j^\delta \notag \\
&\Longrightarrow \sum_{\beta=1}^n \left(\tilde{f}_{ji}- t d_{ji}\right)\left(\tilde{Y}_{i\alpha \gamma}^\beta + t \Psi_{i\alpha \gamma}^\beta\right) \cdot \left( \tilde{H}_{ij}^{\beta \delta} + t L_{ij}^{\beta \delta} \right) - \sum_{\beta=1}^p \left(\tilde{r}_{ij}^{\alpha\beta} - t v_{ij}^{\alpha\beta}\right)\left(\tilde{T}_j^\beta- t X_j^\beta \right) \left(\tilde{H}_{ij}^{\gamma \delta} + t L_{ij}^{\gamma \delta} \right) \label{ts2} \\
&\,\,\,\,\,\,\,\,\,  - \sum_{\beta=1}^p \sum_{\eta=1}^n \left(\tilde{r}_{ij}^{\alpha \beta} - t v_{ij}^{\alpha\beta}\right)\left(\tilde{H}_{ij}^{\gamma \eta} + t L_{ij}^{\gamma \eta}\right)\left( \tilde{Y}_{j\beta\eta}^\delta+ t \Psi_{j\beta \eta}^\delta \right)= 0 \notag 
\end{align}}}

Hence from $(\ref{ts5}),(\ref{ts6}),(\ref{ts7}),(\ref{ts8}),(\ref{ts3}),(\ref{ts2})$ we see that $\left\{ \tilde{T}_i^\alpha - t X_i^\alpha \right\},  \left\{ \tilde{f}_{ij}- t d_{ij} \right\}$, $\left\{ \tilde{Y}_{i\alpha \gamma}^\delta + t \Psi_{i\alpha \gamma}^\delta \right\}, \left\{ \tilde{H}_{ij}^{\alpha\beta} + t L_{ij}^{\alpha\beta} \right\}$ defines a lifting of $\eta$. This completes the proof of Proposition \ref{ts1}.

\end{proof}

\appendix

\section{$\nabla_G^{r}\circ \nabla_G^{r-1}=0$} \label{i4}

We show that $\nabla_G^r\circ \nabla_G^{r-1} =0$ for $r\geq 2$ in section \ref{i5}. We keep the notations in section \ref{i5}. In fact, for $\phi\in \mathscr{H}om_{\mathcal{O}_X}\left( \bigwedge^{r-1} T_{\mathcal{F}_0}, G\right)$, and $T_1,..., T_{r+1}\in T_{\mathcal{F}_0}$, we have
\begin{align}
&\nabla_G^{r} \nabla_G^{r-1}\left(\phi\right)\left(T_1,...,T_{r+1}\right) \label{i1}\\
&= \sum_{i=1}^{r+1} (-1)^{i+1} \left\{T_i, \nabla_G^{r-1}\left(\phi\right)\left(T_1,..., \hat{T}_i,...,T_{r+1}\right)\right\}_G+ \sum_{i<j} (-1)^{i+j} \nabla_G^{r-1}\left(\phi\right)\left(\left[T_i,T_j \right], T_1,...,\hat{T}_i,...,\hat{T}_j,...,T_{r+1} \right) \notag
\end{align}

First we compute the part in $\textnormal{(\ref{i1})}$
{\Small{\begin{align}\label{i2}
&\nabla_G^{r-1}\left(\phi\right)\left(T_1,...,T_{i-1}, \hat{T}_i, T_{i+1},...,T_{r+1} \right) \\
& = \sum_{j=1}^{i-1}(-1)^{j+1} \left\{T_j, \phi\left(T_1,...,\hat{T}_j,...,\hat{T}_i,...,T_{r+1}\right) \right\}_G + \sum_{j=i+1}^r (-1)^j \left\{T_j,\phi \left(T_1,...,\hat{T}_i,...,\hat{T}_j,...,T_{r+1}\right)\right\}_G \notag \\
&+ \sum_{j<k<i}(-1)^{j+k}\phi\left( \left[T_j,T_k\right],T_1,..., \hat{T}_j,...,\hat{T}_k,..., \hat{T}_i,...,T_{r+1}\right) +\sum_{j<i<k} (-1)^{j+k+1} \phi\left( \left[T_j,T_k \right], ..., \hat{T}_j,..., \hat{T}_i,..., \hat{T}_k,...,T_{r+1}\right) \notag \\
&+\sum_{i<j < k} (-1)^{j+k} \phi\left( \left[T_j,T_k \right],T_1,...,\hat{T}_i,..., \hat{T}_j,..., \hat{T}_k,...,T_{r+1}\right) \notag
\end{align}}}

Second we compute the part in $\textnormal{(\ref{i1})}$. We note that $i<j$.
{\tiny{\begin{align}\label{i3}
&\nabla_G^{r-1}(\phi)\left(\left[T_i,T_j\right], T_1,...,\hat{T}_i,...,\hat{T}_j,..., T_{r+1}\right)= \left\{\left[T_i,T_j\right], \phi\left(T_1,...,\hat{T}_i,...,\hat{T}_j,..., T_{r+1}\right)\right\}_G \\
&+\sum_{k<i } (-1)^{k} \left\{T_k, \phi\left(\left[T_i,T_j\right],...,\hat{T}_k,...,\hat{T}_i,...,\hat{T}_j,...T_{r+1}\right)\right\}_G +\sum_{i<k<j}(-1)^{k+1}\left\{T_k, \phi\left( \left[T_i,T_j \right],...,\hat{T}_i,..., \hat{T}_k,..., \hat{T}_j,...,T_{r+1}\right)\right\}_G \notag\\
&+\sum_{j<k}(-1)^{k} \left\{T_k, \phi\left( \left[T_i,T_j \right],...,\hat{T}_i,..., \hat{T}_j,..., \hat{T}_k,...,T_{r+1}\right) \right\}_G +\sum_{k<i} (-1)^{1+k+1}\phi\left(\left[ \left[T_i,T_j\right],T_k\right],...,\hat{T}_k,..., \hat{T}_i,...,\hat{T}_j,...,T_{r+1}\right) \notag \\
&+\sum_{i<k<j} (-1)^{1+k}\phi \left(\left[\left[T_i,T_j\right],T_k\right],...,\hat{T}_i,...,\hat{T}_k,...,\hat{T}_j,..., T_{r+1}\right) +\sum_{j<k} (-1)^{1+k-1}\phi \left(\left[\left[T_i,T_j\right],T_k\right],...,\hat{T}_i,...,\hat{T}_j,...,\hat{T}_k,...,T_{r+1}\right)  \notag \\
&+\sum_{k<l<i} (-1)^{k+l}\phi \left(\left[T_k,T_l \right], \left[T_i,T_j \right],...,\hat{T}_k,...,\hat{T}_l,...,\hat{T}_i,...,\hat{T}_j,...,T_{r+1}\right)  + \sum_{k<i<l<j} (-1)^{k+l+1} \phi\left(\left[T_k,T_l \right],\left[T_i,T_j\right],..., \hat{T}_k,..., \hat{T}_i,..., \hat{T}_l,...,\hat{T}_j,..., T_{r+1}\right) \notag \\
&+\sum_{i<k<l<j}(-1)^{k+l}\phi \left( \left[T_k,T_l \right],\left[T_i,T_j \right], ...,\hat{T}_i,...,\hat{T}_k,...,\hat{T}_l,..,\hat{T}_j,...,T_{r+1}\right) +\sum_{i<k<j<l}(-1)^{k+l-1}\phi \left( \left[T_k,T_l \right], \left[T_i,T_j \right],...,\hat{T}_i,...,\hat{T}_k,...,\hat{T}_j,..., \hat{T}_l,...,T_{r+1}\right) \notag \\
&+\sum_{i<j<k<l}(-1)^{k+l}\phi\left( \left[T_k,T_l \right],\left[T_i,T_j \right],...,\hat{T}_i,...,\hat{T}_j,...,\hat{T}_k,....\hat{T}_l,...,T_{r+1}\right) +\sum_{k<i<j<l}(-1)^{k+1+l-1} \phi\left(\left[T_k,T_l \right],\left[T_i,T_j\right],...,\hat{T}_k,...,\hat{T}_i,...,\hat{T}_j,...,\hat{T}_l,...,T_{r+1}\right) \notag
\end{align}}}
We note that the last three lines in $\textnormal{(\ref{i3})}$ are cancelled out. Then from $\textnormal{(\ref{i1})}$ and $\textnormal{(\ref{i2})}$ and $\textnormal{(\ref{i3})}$ we have
{\Small{\begin{align*}
&\nabla_G^r \circ \nabla_G^{r-1}\left( \phi \right)\left( T_1,..., T_{r+1} \right)\\
&= \sum_{j<i} (-1)^{i+j} \left\{T_i, \left\{T_j, \phi\left(T_1,...,\hat{T}_j,...,\hat{T}_i,...,T_{r+1} \right)\right\}_G\right\}_G + \sum_{i<j} (-1)^{i+j+1}\left\{T_i, \left\{T_j,\phi\left(T_1,...,\hat{T}_i,...,\hat{T}_j,...,T_{r+1}\right)\right\}_G\right\}_G \\
&+ \sum_{j<k<i}(-1)^{i+j+k+1}\left\{T_i, \phi \left(\left[T_j,T_k\right],T_1,..., \hat{T}_j,...,\hat{T}_k,..., \hat{T}_i,...,T_{r+1}\right) \right\}_G +\sum_{j<i<k} (-1)^{i+j+k} \left\{T_i, \phi\left( \left[T_j,T_k \right], ..., \hat{T}_j,..., \hat{T}_i,..., \hat{T}_k,...,T_{r+1}\right) \right\}_G\\
&+\sum_{i<j < k} (-1)^{i+j+k+1}\left\{T_i, \phi \left( \left[T_j,T_k \right], T_1,...,\hat{T}_i,..., \hat{T}_j,..., \hat{T}_k,...,T_{r+1}\right)\right\}_G + \sum_{i<j} (-1)^{i+j} \left\{ \left[T_i,T_j \right], \phi\left(T_1,...,\hat{T}_i,...,\hat{T}_j,..., T_{r+1}\right)\right\}_G  \\
&+\sum_{k<i<j  } (-1)^{i+j+k} \left\{T_k, \phi\left(\left[T_i,T_j\right],...,\hat{T}_k,...,\hat{T}_i,...,\hat{T}_j,...T_{r+1}\right)\right\}_G +\sum_{i<k<j}(-1)^{i+j+k+1}\left\{T_k, \phi\left( \left[T_i,T_j \right],...,\hat{T}_i,..., \hat{T}_k,..., \hat{T}_j,...,T_{r+1}\right)\right\}_G\\
&+\sum_{i<j<k}(-1)^{i+j+k}\left\{T_k, \phi\left( \left[T_i,T_j \right],...,\hat{T}_i,..., \hat{T}_j,..., \hat{T}_k,...,T_{r+1}\right)\right\}_G +\sum_{k< i < j} (-1)^{i+j+k}\phi \left( \left[ \left[T_i,T_j \right],T_k \right],...,\hat{T}_k,..., \hat{T}_i,...,\hat{T}_j,...,T_{r+1} \right)\\
&+\sum_{i<k<j} (-1)^{i+j+k+1}\phi\left(\left[ \left[T_i,T_j \right],T_k \right],...,\hat{T}_i,...,\hat{T}_k,...,\hat{T}_j,..., T_{r+1}\right) +\sum_{i<j<k} (-1)^{i+j+k}\phi \left( \left[\left[T_i,T_j\right],T_k\right],...,\hat{T}_i,...,\hat{T}_j,...,\hat{T}_k,...,T_{r+1}\right) = 0 
\end{align*}}}
by the Jacobi identity for the Lie bracket $\left[ - , - \right]$ and the Jacobi identity for the foliated bracket $\left\{ -, - \right\}_G$.

\section{Isomorphism of the second cohomology groups between \v Cech and Dolbeault resolutions of $\mathcal{O}_X^\bullet$}\label{iv21}

Let $\left(X, T_{\mathcal{F}_0}\right)$ be a compact foliated complex manifold with $T_{\mathcal{F}_0}$ locally free. In this appendix, we explicitly describe an isomorphism of the second cohomology groups between \v Cech and Dolbeault resolutions of the complex of sheaves $\mathcal{O}_X^\bullet: \mathcal{O}_X \xrightarrow{\nabla_0^0} \mathscr{H}om_{\mathcal{O}_X}\left( T_{\mathcal{F}_0}, \mathcal{O}_X \right) \xrightarrow{\nabla_0^1} \mathscr{H}om_{\mathcal{O}_X}\left( \bigwedge^2 T_{\mathcal{F}_0}, \mathcal{O}_X  \right) \xrightarrow{\nabla_0^2} \mathscr{H}om_{\mathcal{O}_X}\left( \bigwedge^3 T_{\mathcal{F}_0}, \mathcal{O}_X \right) \xrightarrow{\nabla_0^3} \cdots$.

Let $\left(\left\{ a_{ijk}\right\}, \left\{ b_{ij}\right\} , \left\{ c_i \right\} \right)\in C^2\left(\mathcal{U}, \mathcal{O}_X \right) \bigoplus C^1\left(\mathscr{H}om_{\mathcal{O}_X}\left(T_{\mathcal{F}_0}, \mathcal{O}_X \right) \right)\bigoplus C^2\left(\mathcal{U}, \mathscr{H}om_{\mathcal{O}_X}\left(\bigwedge^2 T_{\mathcal{F}_0} , \mathcal{O}_X \right) \right)$ be a $2$-cocycle in \v Cech resolution of $\mathcal{O}_X^\bullet$ with respect to a Stein open covering $\mathcal{U}=\left\{ U_i \right\}$ of $X$. In other words, $-\delta\left(\left\{a_{ijk} \right\}\right)=0$ and $-\delta\left( \left\{ b_{ij}\right\}\right)+\nabla_0^0\left(\left\{ a_{ijk}\right\} \right)=0$ and $-\delta\left(\left\{ c_i \right\} \right)+\nabla_0^1\left( \left\{ b_{ij}\right\} \right)=0$ and $\nabla_0^2\left(\left\{ c_i \right\} \right)=0$. Since $-\delta\left(\left\{ a_{ijk}\right\} \right)=0$, there exists $\left\{ d_{ij}\right\}\in C^1\left(\mathcal{U}, \mathcal{A}^{0,0} \right)$ such that $\delta\left(\left\{ d_{ij} \right\} \right)= \left\{ a_{ijk}\right\}$. Since $-\delta\left(\left\{\bar{\partial} d_{ij} \right\} \right)=0$, there exists $\left\{ u_i \right\} \in C^0\left(\mathcal{U}, \mathcal{A}^{0,1} \right)$ such that $-\delta\left(\left\{ u_i \right\} \right)= \left\{ \bar{\partial} d_{ij}\right\}$. Then $\left\{\bar{\partial} u_i\right\}\in A^{0,2}\left( X, \mathcal{O}_X \right)$.

Since $\delta\left(\left(\left\{ \nabla_0^0\left(d_{ij}\right)- b_{ij}\right\} \right) \right)=0$, there exists $\left\{ f_i \right\}\in C^0\left(\mathcal{U}, \mathcal{A}^{0,0}\left(\mathscr{H}om_{\mathcal{O}_X}\left( T_{\mathcal{F}_0}, \mathcal{O}_X \right)\right) \right)$ such that $\delta\left(\left\{ f_i \right\} \right)=\left\{ \nabla_0^0\left( d_{ij}\right)- b_{ij}\right\}$. Since $\delta\left(\nabla_0^0\left( u_i \right)+ \bar{\partial} f_i \right)=0$, we have $\left\{\nabla_0^0\left( u_i \right)+ \bar{\partial} f_i \right\} \in A^{0,1}\left(X, \mathscr{H}om_{\mathcal{O}_X}\left( T_{\mathcal{F}_0}, \mathcal{O}_X \right) \right)$. On the other hand, since $\delta\left(\left\{c_i + \nabla_0^1\left(f_i \right)\right\} \right)=0$, we have $\left\{ c_i + \nabla_0^1\left( f_i \right)\right\}\in A^{0,0}\left(X, \mathscr{H}om_{\mathcal{O}_X}\left( \bigwedge^2 T_{\mathcal{F}_0}, \mathcal{O}_X \right) \right)$. Then we claim that $\left( \left\{ \bar{\partial} u_i \right\}, \left\{ \nabla_0^0\left( u_i \right)+ \bar{\partial} f_i \right\},\left\{ c_i+ \nabla_0^1(f_i)\right\}\right)\in A^{0,2}\left(X, \mathcal{O}_X \right)\bigoplus A^{0,1}\left(X, \mathscr{H}om_{\mathcal{O}_X}\left( T_{\mathcal{F}_0}, \mathcal{O}_X\right) \right)$ $\bigoplus A^{0,0}\left(X, \mathscr{H}om_{\mathcal{O}_X}\left( \bigwedge^2 T_{\mathcal{F}_0}, \mathcal{O}_X \right) \right)$ defines a $2$-cocycle in the Dolbeault resolution. In fact, $-\bar{\partial} \bar{\partial} u_i=0$, and $- \bar{\partial}\left( \nabla_0^0 (u_i) + \bar{\partial} f_i \right)+ \nabla_0^0\left(\bar{\partial} u_i \right)=0$ and $-\bar{\partial}\left( c_i + \nabla_0^1(f_i) \right) + \nabla_0^1\left(\nabla_0^0(u_i)+ \bar{\partial} f_i \right)=0$ and $\nabla_0^2\left( c_i + \nabla_0^1(f_i)\right)=0$. Then we define an isomorphism of the second cohomology groups between \v Cech and Dolbeault resolutions by the correspondence
\begin{align*}
\left( \left\{ a_{ijk}\right\}, \left\{ b_{ij}\right\}, \left\{ c_i \right\} \right)\mapsto \left(\left\{ \bar{\partial} u_i \right\} , \left\{ \nabla_0^0\left( u_i\right) + \bar{\partial} f_i \right\}, \left\{ c_i + \nabla_0^1\left( f_i \right) \right\}  \right)
\end{align*}

\bibliographystyle{amsalpha}
\bibliography{References-Rev9}

\end{document}